\documentclass[11pt,reqno]{amsart}
\usepackage[T1]{fontenc}

\usepackage[letterpaper,textwidth=6.8in,textheight=9in,centering,headheight=14pt,headsep=24pt]{geometry}
\usepackage{mathtools,amssymb,mathrsfs,anyfontsize}
\usepackage[nopatch=footnote,expansion=false]{microtype}
\usepackage{enumitem,needspace}

\usepackage[unicode=true,bookmarksnumbered=true]{hyperref}
\usepackage{bookmark}
\bookmarksetup{open,openlevel=1}
\usepackage[nameinlink,noabbrev,capitalise]{cleveref}
\crefname{subsection}{Subsection}{Subsections}
\makeatletter
\renewcommand{\l@section}{\@tocline{1}{2.2pt}{0pt}{2.3em}{\bfseries}}
\renewcommand{\l@subsection}{\@tocline{2}{0pt}{2.3em}{3.3em}{}}
\renewcommand{\subsection}{\@startsection{subsection}{2}{\z@}%
	{1.1\baselineskip plus .3\baselineskip minus .15\baselineskip}%
	{.35\baselineskip}{\normalfont\bfseries}}
\makeatother
\setlist{topsep=4pt,itemsep=2pt,parsep=1pt,leftmargin=2em}
\allowdisplaybreaks[2]
\theoremstyle{plain}
\newtheorem{theorem}{Theorem}[section]
\crefname{theorem}{Theorem}{Theorems}

\newtheorem{proposition}{Proposition}[section]
\crefname{proposition}{Proposition}{Propositions}
\newtheorem{lemma}{Lemma}[section]
\crefname{lemma}{Lemma}{Lemmas}
\newtheorem{corollary}{Corollary}[section]
\crefname{corollary}{Corollary}{Corollaries}
\theoremstyle{definition}
\newtheorem{definition}{Definition}[section]
\crefname{definition}{Definition}{Definitions}
\numberwithin{equation}{section}
\newcommand{\R}{\mathbb R}
\newcommand{\layer}{U_{\mathrm{lay}}}
\newcommand{\dd}{\,d}
\newcommand{\PV}{\operatorname{PV}}
\newcounter{proofclaim}
\AddToHook{env/proof/begin}{\setcounter{proofclaim}{0}}
\newcommand{\claim}[1]{\par\Needspace{3\baselineskip}\noindent
	\stepcounter{proofclaim}\textbf{Claim \Roman{proofclaim}.}\enspace #1\par}
\newcommand{\proofstep}[1]{\par\Needspace{3\baselineskip}\noindent\textbf{#1}\enspace\ignorespaces}
\newcommand{\HH}{\mathcal H}
\newcommand{\A}{\mathcal A}
\newcommand{\E}{\mathcal E}
\newcommand{\D}{\mathcal D}
\newcommand{\M}{\mathcal M}
\newcommand{\sgn}{\operatorname{sgn}}
\newcommand{\supp}{\operatorname{supp}}
\newcommand{\dist}{\operatorname{dist}}
\newcommand{\tr}{\operatorname{tr}}
\newcommand{\Div}{\operatorname{div}}
\newcommand{\step}[1]{\proofstep{#1.}}

\hypersetup{pdftitle={Sharp energy estimates for finite Morse index solutions of the fractional Allen-Cahn equation},
	pdfkeywords={fractional Laplacian, Allen-Cahn equation, Morse index, energy growth, half-Laplacian}}
\title[Sharp energy estimates for finite Morse index solutions]{Sharp energy estimates for finite Morse index solutions\\of the fractional Allen--Cahn equation}

\author[C. Gui]{Changfeng Gui}
\address{Department of Mathematics, University of Macau, Taipa,
	Macau, China.}
\email{changfenggui@um.edu.mo}

\author[J. Jin]{Jiaming Jin}
\address{School of Mathematics and Computer Sciences,
	Nanchang University, Nanchang, China.}
\email{jinjiaming@ncu.edu.cn}

\author[Q. Li]{Qinfeng Li}
\address{School of Mathematics, Hunan University, Changsha, Hunan, China}
\email{liqinfeng1989@gmail.com}

\author[W. Xie]{Weihong Xie}
\address{School of Mathematics and Statistics, HNP-LAMA, Central South University, Changsha, Hunan, China}
\email{wh.xie@csu.edu.cn}

\author[W. Yang]{Wen Yang}
\address{Department of Mathematics, University of Macau, Taipa,
	Macau, China.}
\email{wenyang@um.edu.mo}

\author[M. Zhao]{Mingfeng Zhao}
\address{School of Mathematics, Southwestern University of Finance
	and Economics, Chengdu, China.}
\email{mingfengzhao@swufe.edu.cn}

\begin{document}
	\begin{abstract}
		Let $u$ be a  bounded entire solution of the fractional Allen--Cahn
		equation with finite Morse index. We estimate its total variation, its nonlocal energy and
		the energy of its extension. For $1/2 < s < 1$ in any
		dimension $N \ge 1$, all three quantities are bounded
		by $C(u)R^{N - 1}$ on every ball $ B_{R}(z)$ of
		radius $R \ge 1 $. For $s = 1/2$, the total
		variation and the potential energy are bounded by $CR^{N - 1}$.
		The nonlocal energy and the energy of the extension are bounded by
		$ CR^{N - 1} \log (2R)$. Here $C$ depends only
		on the dimension and an upper bound for the Morse index. At a zero of the solution
		we prove the corresponding lower bounds for large $R$.
	\end{abstract}
	\maketitle
	\begingroup
	\setlength{\parskip}{0pt}
	\linespread{1.015}\small
	\tableofcontents
	\endgroup

	\section{Introduction}\label{sec:1}
	Allen and Cahn~\cite{AllenCahn1979} introduced their equation to describe the motion of
	interfaces in an alloy. We study bounded entire solutions of its fractional analogue
	\begin{equation} \label{eqn:1-1}
		(-\Delta)^{s} u = u - u^{3} \qquad \textnormal{in } \R^{N},
		\qquad N \ge 1, \quad \frac{1}{2} \le s < 1.
	\end{equation}
	By a~classical solution of~\eqref{eqn:1-1} we mean a~continuous
	function~\begin{math} u \end{math} for which the integral in~\eqref{eqn:2-1}, restricted
	to~\begin{math} \lvert Z \rvert > \epsilon \end{math}, converges
	to~\begin{math} u(X) - u(X)^{3} \end{math} as~\begin{math} \epsilon \downarrow 0 \end{math}
	at every~\begin{math} X \in \R^{N} \end{math}. By~\textbf{\cref{lem:2-3}}, every bounded
	classical solution is smooth and satisfies~\begin{math} \lvert u(X) \rvert \le 1 \end{math}
	for~all~\begin{math} X \in \R^{N} \end{math}.
	
	\subsection{Previous results}\label{subsec:1-1}
	Modica and Mortola~\cite{MM1977} and Modica~\cite{Modica1987} related the classical
	Allen--Cahn energy of minimizers to the area of the limiting interface. Caffarelli and
	C\'ordoba~\cite{CaffarelliCordoba1995} studied the uniform convergence of the level sets.
	In the fractional case, the rate of energy growth depends on~\begin{math} s \end{math}. For
	a~bounded global minimizer~\begin{math} u \end{math}, the energy in a~ball of
	radius~\begin{math} R \ge 2 \end{math} has an upper~bound of~order
	\begin{align*}
		\begin{cases}
			R^{N - 2s}, &\textnormal{if }0 < s < 1/2,\\
			R^{N - 1} \log R, &\textnormal{if }s = 1/2,\\
			R^{N - 1}, &\textnormal{if }1/2 < s < 1.
		\end{cases}
	\end{align*}
	We refer to Cabr\'e and Cinti~\cite{CC,CabreCinti} for the sharp energy estimates and to
	Savin and Valdinoci~\cite{SavinValdinociGamma,SavinValdinociDensity} for the density
	estimates and the results on~\begin{math} \Gamma \end{math}-convergence. The limiting
	functional also depends on the exponent. Up~to a~normalizing constant, the limit is the
	classical perimeter when~\begin{math} s \ge 1/2 \end{math} and the fractional perimeter
	of~order~\begin{math} 2s \end{math} when~\begin{math} s < 1/2 \end{math}. For density
	estimates with a~trace term, see~\cite{SireValdinociTrace}. Related estimates and the
	construction of minimizers in periodic media are discussed in~\cite{CDV2016,CV2018}.
	
	For monotone solutions, energy growth is closely related to one-dimensional symmetry. In
	the classical case, De Giorgi's conjecture~\cite{DeGiorgi1979} was proved in~dimension two
	by Ghoussoub and Gui~\cite{GG1998} and in~dimension three by Ambrosio and
	Cabr\'e~\cite{AC2000}. Assuming in addition that the limits in the direction of
	monotonicity are~\begin{math} -1 \end{math} and~\begin{math} 1 \end{math}, Savin proved the
	conjecture up~to dimension eight~\cite{Savin2009}. In
	dimensions~\begin{math} N \ge 9 \end{math}, del Pino, Kowalczyk and Wei~\cite{DPKW2011}
	constructed monotone solutions that are not one-dimensional. For the fractional equation in
	dimension three, see~\cite{CC,CabreCinti} for~\begin{math} 1/2 \le s < 1 \end{math} and
	Dipierro, Farina and Valdinoci~\cite{DFV2017} for~\begin{math} 0 < s < 1/2 \end{math}.
	Cabr\'e and Serra~\cite{CabreSerra2016} also obtained energy estimates and symmetry results
	for sums of fractional Laplacians.
	
	Strictly monotone solutions satisfy a~variational property that is useful for estimating
	the energy. In each bounded domain, such a~solution minimizes the energy among continuous
	competitors that lie between its two limiting translates and agree with it outside the
	domain~\cite[Corollary~1.4]{CabreErnetaFelipe2024}. Stability requires only nonnegativity
	of the second~variation. For~\begin{math} s = 1/2 \end{math}
	and~\begin{math} N \ge 2 \end{math}, Figalli and Serra~\cite[Proposition~1.7]{FS} proved
	that bounded stable solutions of~\eqref{eqn:1-1} satisfy
	\begin{align*}
		\int_{B_{R}} \lvert Du \rvert \dd X &\le CR^{N - 1} \log (2R),\\
		\iint_{(\R^{N} \times \R^{N}) \setminus (B_{R}^{c} \times B_{R}^{c})}
		\frac{\lvert u(X) - u(Y) \rvert^{2}}{\lvert X - Y \rvert^{N + 1}} \dd X \dd Y
		&\le CR^{N - 1}(\log (2R))^{2}
		\qquad \textnormal{for all }R \ge 1.
	\end{align*}
	They also proved that every bounded stable solution in~\begin{math} \R^{3} \end{math} is
	one-dimensional. Gui and Li~\cite{GuiLi2020} estimated the total variation and energy of
	stable solutions throughout the range~\begin{math} 0 < s < 1 \end{math}.
	
	For~\begin{math} 0 < s < 1/2 \end{math}, Cabr\'e, Cinti and
	Serra~\cite{CabreCintiSerra2025} proved sharp energy and density estimates for stable
	solutions and studied the limits of their rescalings. For the~same values
	of~\begin{math} s \end{math} we refer to Wang, Wei and Wu~\cite{WWW2025} for estimates on
	the transition region and the potential energy. For related work on nonlocal minimal
	surfaces see~\cite{CRS2010,CaffarelliValdinoci2011,CSV2019}. The convergence of solutions
	of uniformly bounded energy to stationary nonlocal minimal surfaces was studied
	in~\cite{MillotSireWang2019}. In~dimension three, a~stable cone for the fractional
	perimeter of~order~\begin{math} \alpha = 2s \end{math}, with nonempty boundary of
	class~\begin{math} C^{2} \end{math} away from the~origin, is a~half-space
	if~\begin{math} \alpha \end{math} is sufficiently close to~one~\cite{CCSCones} or
	sufficiently close to~zero~\cite{Tsiamis2026}.
	
	We next recall the results for bounded nonconstant solutions of the classical equation with
	finite Morse~index. In~the~plane, Wang and Wei~\cite{WWEnds2019} proved linear energy growth
	and finiteness of the number of ends. For the construction and description of solutions with
	several ends, see~\cite{DPKPW2010,KLP2012}. In~dimension three Gui, Wang and
	Wei~\cite{GWW2020} studied axially symmetric solutions. The results
	of~\cite{Hu2026,LWWW2026} give quadratic energy growth and finitely many ends without any
	symmetry assumption. Long and Zou~\cite{LongZou2026} obtained the
	upper~bound~\begin{math} CR^{N - 1} \end{math} for~\begin{math} 4 \le N \le 9 \end{math},
	and Gui, Jin, Liu, Wang, Wei and Zhao~\cite{G} proved the~same estimate in all dimensions.
	
	Does the~same bound hold for bounded solutions of~\eqref{eqn:1-1} with finite Morse~index?
	We prove that it does for~\begin{math} 1/2 < s < 1 \end{math}.
	At~\begin{math} s = 1/2 \end{math}, even the one-dimensional layer
	joining~\begin{math} -1 \end{math} and~\begin{math} 1 \end{math} has energy
	in~\begin{math} B_{R} \end{math} of~order \begin{math} R^{N - 1} \log R \end{math}.
	
	\subsection{The Morse index and the two energies}\label{subsec:1-2}
	Throughout the paper, \begin{math} N \end{math} denotes the dimension in~\eqref{eqn:1-1},
	and~\begin{math} n \end{math} is an arbitrary positive integer. We
	set~\begin{math} p = 2s \end{math}. With the unitary Fourier~transform
	\begin{equation*}
		\widehat{\phi}(\xi) = \frac{1}{(2 \pi)^{n/2}}
		\int_{\R^{n}}e^{-iX \cdot \xi} \phi(X) \dd X,
	\end{equation*}
	we have
	\begin{math} \widehat{(-\Delta)^{s} \phi}(\xi) = \lvert \xi \rvert^{p} \widehat{\phi}(\xi) \end{math}
	for~all \begin{math} \phi \in C_{c}^{\infty}(\R^{n}) \end{math}.
	
	For real-valued \begin{math} \phi \in C_{c}^{\infty}(\R^{N}) \end{math}, the quadratic form
	associated with~\eqref{eqn:1-1} is
	\begin{equation} \label{eqn:1-2}
		Q_{u}(\phi) = \int_{\R^{N}} \lvert \xi \rvert^{p} \lvert \widehat{\phi} \rvert^{2} \dd \xi
		-\int_{\R^{N}}(1 - 3u^{2}) \phi^{2} \dd X .
	\end{equation}
	We denote the bilinear form associated with~\eqref{eqn:1-2} by
	\begin{math} Q_{u}(\phi, \psi) \end{math}. The Morse~index of~\begin{math} u \end{math},
	denoted by \begin{math} \mathrm{ind}(u) \end{math}, is
	\begin{align*}
		\mathrm{ind}(u) = \sup \big\{\dim E:\ &E\textnormal{ is a linear subspace of }C_{c}^{\infty}(\R^{N}),\\
		&Q_{u}(\phi) < 0\textnormal{ for all } \phi \in E \setminus \{0\} \big\}.
	\end{align*}
	We call~\begin{math} u \end{math} stable if \begin{math} \mathrm{ind}(u) = 0 \end{math}.
	Thus a~solution~\begin{math} v \end{math} in~\begin{math} \R^{n} \end{math} is stable
	precisely when
	\begin{equation} \label{eqn:1-3}
		\int_{\R^{n}} \lvert \xi \rvert^{p} \lvert \widehat{\phi}(\xi) \rvert^{2} \dd \xi
		\ge \int_{\R^{n}}(1 - 3v^{2}) \phi^{2} \dd X
		\qquad \textnormal{for all } \phi \in C_{c}^{\infty}(\R^{n}; \R).
	\end{equation}
	For a~ball~\begin{math} B \end{math} in~\begin{math} \R^{n} \end{math}, we define the
	potential \begin{math} W_{0} \end{math} and the integration domain
	\begin{math} \mathcal{Q}(B) \end{math} by
	\begin{equation*}
		W_{0}(t) = \frac{(1 - t^{2})^{2}}{4}
		\quad \textnormal{and} \quad
		\mathcal{Q}(B) = (\R^{n} \times \R^{n}) \setminus (B^{c} \times B^{c}).
	\end{equation*}
	The nonlocal energy of~\begin{math} v \end{math} in~\begin{math} B \end{math} is
	\begin{equation} \label{eqn:1-4}
		\E(v; B) = \frac{c_{n, p}}{4} \iint_{\mathcal{Q}(B)}
		\frac{\lvert v(X) - v(Y) \rvert^{2}}{\lvert X - Y \rvert^{n + p}} \dd X \dd Y
		+\int_{B} W_{0}(v) \dd X,
	\end{equation}
	where
	\begin{math} \displaystyle c_{n, p} = \frac{2^{p} \Gamma((n + p)/2)} {\pi^{n/2} \lvert \Gamma(-p/2) \rvert} \end{math}.
	The double integral in~\eqref{eqn:1-4} runs over all pairs \begin{math} (X, Y) \end{math}
	for which at~least one of the points~\begin{math} X \end{math}
	and~\begin{math} Y \end{math} lies in~\begin{math} B \end{math}.
	
	We write~\begin{math} \mathcal{P}v \end{math} for the Poisson extension
	of~\begin{math} v \end{math} to the upper half-space. It is given by
	\begin{math} \mathcal{P}v(X, y) = (P_{y}*v)(X) \end{math}
	for~\begin{math} X \in \R^{n} \end{math} and~\begin{math} y > 0 \end{math}, where
	\begin{equation*}
		P_{y}(X) = \frac{\Gamma((n + p)/2)}{\pi^{n/2} \Gamma(p/2)}
		\frac{y^{p}}{(\lvert X \rvert^{2} + y^{2})^{(n + p)/2}} \quad \textnormal{and} \quad
		d_{p} = \frac{2^{p - 1} \Gamma(p/2)}{\Gamma(1 - p/2)} .
	\end{equation*}
	The energy of~\begin{math} \mathcal{P}v \end{math} in the cylinder
	\begin{math} B \times (0, \infty) \end{math} is
	\begin{equation} \label{eqn:1-5}
		\E_{\mathrm{ext}}(v; B) = \frac{d_{p}}{2}
		\int_{B \times (0, \infty)} y^{1 - p} \lvert D_{X, y} \mathcal{P}v \rvert^{2} \dd X \dd y
		+\int_{B} W_{0}(v) \dd X.
	\end{equation}
	We write
	\begin{equation*}
		K_{n}(Z) = c_{n, p} \lvert Z \rvert^{-n - p}, \qquad K = K_{N}, \qquad
		V_{z}(R) = \int_{B_{R}(z)} \lvert Du \rvert \dd X, \qquad
		\overline{V}(R) = \sup_{z \in \R^{N}} V_{z}(R).
	\end{equation*}
	We denote by~\begin{math} \omega_{j} \end{math} the volume of the unit~ball
	in~\begin{math} \R^{j} \end{math}, with \begin{math} \omega_{0} = 1 \end{math}, and
	write~\begin{math} m = N - 1 \end{math}.
	
	\subsection{Main results}\label{subsec:1-3}
	Our first theorem concerns the range~\begin{math} 1/2 < s < 1 \end{math}.
	
	\begin{theorem} \label{thm:1-1}
		Let~\begin{math} N \ge 1 \end{math} and~\begin{math} 1/2 < s < 1 \end{math}. Suppose
		that~\begin{math} u \end{math} is a~bounded entire classical solution of~\eqref{eqn:1-1}
		with \begin{math} \mathrm{ind}(u) \le I \end{math} for~some nonnegative
		integer~\begin{math} I \end{math}. Then~\begin{math} \lvert u(X) \rvert \le 1 \end{math}
		for~all~\begin{math} X \in \R^{N} \end{math}, and the following estimates hold.
		\begin{enumerate}[label=\textnormal{(\roman*)},leftmargin=2em]
			\item There is a~positive constant~\begin{math} C_{N, s, u} \end{math} such~that
			for~every~\begin{math} z \in \R^{N} \end{math} and~\begin{math} R \ge 1 \end{math},
			\begin{equation} \label{eqn:1-6}
				V_{z}(R) + \int_{B_{R}(z)} (1 - \lvert u \rvert) \dd X + \E(u; B_{R}(z))
				+\E_{\mathrm{ext}}(u; B_{R}(z)) \le C_{N, s, u} R^{N - 1}.
			\end{equation}
			\item For~each \begin{math} 0 < \theta < 1 \end{math} there are positive constants
			\begin{math} c_{N, s, I, \theta} \end{math} and
			\begin{math} R_{N, s, I, \theta} \end{math} such~that, whenever
			\begin{math} \lvert u(z) \rvert \le \theta \end{math},
			\begin{equation} \label{eqn:1-7}
				\min \left\{V_{z}(R), \, \int_{B_{R}(z)} W_{0}(u) \dd X \right\}
				\ge c_{N, s, I, \theta} R^{N - 1}
				\qquad \textnormal{for all }R \ge R_{N, s, I, \theta}.
			\end{equation}
		\end{enumerate}
	\end{theorem}
	
	Both energies contain the potential~term. Hence \eqref{eqn:1-7} shows that the exponent
	in~\eqref{eqn:1-6} is optimal whenever~\begin{math} \lvert u(z) \rvert < 1 \end{math}.
	Let~\begin{math} \layer \end{math} denote the increasing solution of
	\begin{equation} \label{eqn:1-8}
		(-\partial_{t}^{2})^{s} \layer = \layer - \layer^{3}, \qquad \layer(0) = 0, \qquad
		\lim_{t \longrightarrow \pm \infty} \layer(t) = \pm1 .
	\end{equation}
	By~\textbf{\cref{lem:2-4}}, \begin{math} u(X) = \layer(X_{N}) \end{math} is stable and
	satisfies~\begin{math} u(0) = 0 \end{math}. For the relation between the kinetic and
	potential energies of~\begin{math} \layer \end{math},
	see~\cite[Lemma~4.2]{CarballeiraGalantGomezSerrano2026}. For other constructions of entire
	solutions of~\eqref{eqn:1-1}, see \cite{Cinti2013,Cinti2018,FelipeSanzStable2020} for
	saddle-shaped solutions, \cite{FelipeSanzOdd2020,FelipeSanzLayers2021} for solutions odd
	with respect to the Simons cone, and~\cite{ChanLiuWei} for catenoidal solutions. For
	related results on minimal cones and the classical equation, see~\cite{NP2026,PW2013}.
	
	At the endpoint \begin{math} s = 1/2 \end{math} we use the following notation
	for~\begin{math} z \in \R^{N} \end{math} and~\begin{math} R \ge 1 \end{math}.
	\begin{equation*}
		P_{z}(R) = \int_{B_{R}(z)} W_{0}(u) \dd X, \qquad
		D_{z}(R) = \int_{B_{R}(z)}(1 - \lvert u \rvert) \dd X, \qquad \ell(R) = \log (2R).
	\end{equation*}
	
	Our second theorem concerns the sharp estimates at this endpoint.
	\begin{theorem} \label{thm:1-2}
		Let~\begin{math} N \ge 1 \end{math} and~\begin{math} s = 1/2 \end{math}. Suppose
		that~\begin{math} u \end{math} is a~bounded entire classical solution of~\eqref{eqn:1-1}
		with \begin{math} \mathrm{ind}(u) \le I \end{math} for~some nonnegative
		integer~\begin{math} I \end{math}. Then~\begin{math} \lvert u(X) \rvert \le 1 \end{math}
		for~all~\begin{math} X \in \R^{N} \end{math}.
		For~every~\begin{math} z \in \R^{N} \end{math} and~\begin{math} R \ge 1 \end{math}, the
		following estimates hold with~\begin{math} B = B_{R}(z) \end{math}.
		\begin{enumerate}[label=\textnormal{(\roman*)},leftmargin=2em]
			\item There is a~positive constant~\begin{math} C = C(N, I) \end{math} such~that
			\begin{align}
				V_{z}(R) + P_{z}(R) &\le C R^{m}, \label{eqn:1-9}\\
				D_{z}(R) + \E(u; B) + \E_{\mathrm{ext}}(u; B) &\le C R^{m} \ell(R).\label{eqn:1-10}
			\end{align}
			\item For~each \begin{math} 0 < \theta < 1 \end{math} there are positive constants
			\begin{math} c = c(N, I, \theta) \end{math} and
			\begin{math} R_{0} = R_{0}(N, I, \theta) \end{math} such~that, whenever
			\begin{math} \lvert u(z) \rvert \le \theta \end{math}, the following bounds hold
			for~all~\begin{math} R \ge R_{0} \end{math}.
			\begin{align}
				\min \{V_{z}(R), P_{z}(R)\} &\ge c R^{m}, \label{eqn:1-11}\\
				\min \{D_{z}(R), \E(u; B), \E_{\mathrm{ext}}(u; B)\} &\ge c R^{m} \log R.\label{eqn:1-12}
			\end{align}
		\end{enumerate}
	\end{theorem}
	
	To see that these bounds are sharp, consider the layer
	\begin{math} u(X) = \layer(X_{N}) \end{math}, which is stable by~\textbf{\cref{lem:2-4}}.
	Since~\begin{math} u(0) = 0 \end{math}, the lower bounds~\eqref{eqn:1-11}
	and~\eqref{eqn:1-12} show that the powers of~\begin{math} R \end{math} in~\eqref{eqn:1-9}
	and~\eqref{eqn:1-10} are optimal and that the logarithm in~\eqref{eqn:1-10} is necessary.
	
	\subsection{Outline of the proofs}\label{subsec:1-4}
	Following Gui, Jin, Liu, Wang, Wei and Zhao~\cite{G}, we count the intersections of a~line
	with the zero~set by considering each pair of consecutive intersections in~turn. In the
	fractional case we must account for the decay of the layer at~infinity. More~precisely,
	\begin{math} 1 - \lvert \layer(t) \rvert \asymp \lvert t \rvert^{-p} \end{math}
	for~\begin{math} \lvert t \rvert \ge 1 \end{math} by~\textbf{\cref{lem:2-4}}. The nonlocal
	character of the quadratic form also affects how we use the Morse~index. Even for
	\begin{math} \phi, \psi \in C_{c}^{\infty}(\R^{N}) \end{math} with disjoint
	supports,~\eqref{eqn:2-2} gives
	\begin{equation*}
		Q_{u}(\phi, \psi) = - \iint \phi(X) \psi(Y)K(X - Y) \dd X \dd Y .
	\end{equation*}
	
	We use the resolvent and the extension in~\textbf{Sections~\ref{sec:2}--\ref{sec:4}} to
	prove~\eqref{eqn:1-7} and, in~dimension one,~\eqref{eqn:1-6}.
	For~\begin{math} N \ge 2 \end{math} the proof of the upper~bounds reduces to showing that
	\begin{equation*}
		\sup_{z} V_{z}(R) \le C_{u} R^{N - 1} \qquad (R \ge 1).
	\end{equation*}
	In~\textbf{Sections~\ref{sec:5}--\ref{sec:7}} we compare~\begin{math} u \end{math} with
	a~layer at a~point of tangency. This gives estimates for the area and mean~curvature of the
	zero~set and for the interaction between two~graphs. In~\textbf{Section~\ref{sec:8}} we
	prove that the zero~set is a~single graph near a~limiting plane of multiplicity one.
	
	To estimate both the curvature of the graphs on an annulus and the distance between them,
	we introduce in~\textbf{Sections~\ref{sec:9} and~\ref{sec:10}} a~radius defined by chords
	of the zero~set. For~\begin{math} N \ge 4 \end{math} we count consecutive intersections
	in~\textbf{Section~\ref{sec:11}} and integrate over the directions of the lines.
	In~\textbf{Section~\ref{sec:12}} we treat the remaining
	cases~\begin{math} N = 2, 3 \end{math}, completing the proof of~\textbf{\cref{thm:1-1}}.
	
	In~\textbf{Section~\ref{sec:13}} we prove~\textbf{\cref{thm:1-2}}. For the lower
	bounds at~\begin{math} s = 1/2 \end{math}, by integration along lines we have
	\begin{equation*}
		V_{z}(R) \le \pi P_{z}(R + \sqrt{R}) + O(R^{m - \delta}) \qquad (N \ge 2).
	\end{equation*}
	The constant~\begin{math} \pi \end{math} cancels the factor~\begin{math} 1/\pi \end{math}
	in~\eqref{eqn:13-3}. The monotonicity formula~\eqref{eqn:4-7} then yields~\eqref{eqn:1-12}.
	For the upper bounds in dimensions~\begin{math} N \ge 2 \end{math}, we first reduce
	the proof to an estimate of
	\begin{math} J_{z}(R)/(R^{N-1}\log R) \end{math} as~\begin{math} R \to \infty \end{math}
	at a~zero~\begin{math} z \end{math}. In dimension three we use the angular estimate
	directly. For~\begin{math} N \ge 4 \end{math} we compare the gradient of the trace
	with the normals to two level surfaces of the harmonic extension and count pairs of
	points on lines. In the plane we estimate the change of tangent along each zero
	curve and use the Morse~index to bound the number of ends.
	
	Throughout~\textbf{Sections~\ref{sec:2}--\ref{sec:12}} we assume
	that~\begin{math} 1 < p < 2 \end{math} unless stated otherwise. We indicate which estimates
	remain valid for~\begin{math} p = 1 \end{math}. Set
	\begin{equation*}
		q = p + 1, \qquad a = \frac{2}{q}, \qquad e_{0} = 1 - a
		\quad \textnormal{and} \quad \sigma = \frac{p - 1}{2}.
	\end{equation*}
	In~particular, \begin{math} a \sigma = e_{0} \end{math}. We use~\begin{math} C \end{math}
	for a~positive constant that may change from line to line and may depend
	on~\begin{math} N \end{math} and~\begin{math} p \end{math}. We denote the full~gradient
	by~\begin{math} D \end{math} and the gradient in the trace variables
	by~\begin{math} D_{X} \end{math}.
	
	\section{The equation, the resolvent and the one-dimensional solution}\label{sec:2}
	
	In this section we allow \begin{math} 1 \le p < 2 \end{math}. We write
	\begin{equation*}
		A = (-\Delta)^{p/2}, \qquad F(t) = t - t^{3}, \qquad W_{0}'(t) = -F(t).
	\end{equation*}
	
	\subsection{The fractional Laplacian and its resolvent}\label{subsec:2-1}
	For a~function \begin{math} w \in C_{b}^{2}(\R^{n}) \end{math} we recall the singular
	integral representation of the fractional Laplacian~\cite{DNPV2012,Kwasnicki2017},
	\begin{equation} \label{eqn:2-1}
		Aw(X) = \frac{1}{2} \int_{\R^{n}}
		\big(2w(X) - w(X + Z) - w(X - Z) \big)K_{n}(Z) \dd Z, \qquad
		K_{n}(Z) = c_{n, p} \lvert Z \rvert^{-n - p}.
	\end{equation}
	Here~\begin{math} c_{n, p} \end{math} is the constant in~\eqref{eqn:1-4}. For
	\begin{math} \phi \in \mathcal{S}(\R^{n}) \end{math}, set
	\begin{math} \delta_{Z} \phi(X) = \phi(X + Z) - \phi(X) \end{math}. Taylor's formula yields
	\begin{equation*}
		\lVert \delta_{Z}w \rVert_{\infty} \lVert \delta_{Z} \phi \rVert_{1} +
		\lVert \delta_{Z} \delta_{-Z} \phi \rVert_{1} + \lVert \delta_{Z} \delta_{-Z}w \rVert_{\infty}
		\le C_{w, \phi} \min (1, \lvert Z \rvert^{2}).
	\end{equation*}
	Since
	\begin{math} \int_{0}^{1}r^{1 - p} \dd r + \int_{1}^{\infty} r^{-1 - p} \dd r < \infty \end{math},
	we may apply Fubini's theorem and translate the variables to obtain
	\begin{equation} \label{eqn:2-2}
		\int \phi Aw = \int w A \phi
		= \frac{1}{2} \iint K_{n}(Z) \delta_{Z} w(X) \delta_{Z} \phi(X) \dd X \dd Z.
	\end{equation}
	For real-valued \begin{math} \phi \in L^{2}(\R^{n}) \end{math}, Plancherel's theorem, the
	identity
	\begin{math} \int (1 - \cos (\xi \cdot Z))K_{n}(Z) \dd Z = \lvert \xi \rvert^{p} \end{math}
	and Tonelli's theorem yield
	\begin{equation} \label{eqn:2-3}
		\frac{1}{2} \iint K_{n}(X - Y)(\phi(X) - \phi(Y))^{2} \dd X \dd Y
		= \int \lvert \xi \rvert^{p} \lvert \widehat{\phi}(\xi) \rvert^{2} \, d \xi .
	\end{equation}
	For~\begin{math} 1 \le k < n \end{math} and
	\begin{math} Z \in \R^{k} \setminus \{0\} \end{math}, integration in polar coordinates also
	gives
	\begin{equation} \label{eqn:2-4}
		\int_{\R^{n - k}}K_{n}(Z, Y) \dd Y
		= c_{n, p} \pi^{(n - k)/2} \frac{\Gamma((k + p)/2)}{\Gamma((n + p)/2)}
		\lvert Z \rvert^{-k - p} = K_{k}(Z).
	\end{equation}
	
	For the resolvent kernel in dimensions~\begin{math} n \ge 2 \end{math},
	see~\cite[Appendix~C]{FLS2016}. We record the kernel bounds and the derivative estimates
	needed below.
	\begin{lemma} \label{lem:2-1}
		Let~\begin{math} n \ge 1 \end{math}, \begin{math} 1 < p < 2 \end{math}
		and~\begin{math} \lambda > 0 \end{math}. The convolution
		kernel~\begin{math} G_{\lambda} \end{math} of \begin{math} (A + \lambda)^{-1} \end{math}
		is positive and radial, with \begin{math} \int G_{\lambda} = 1/\lambda \end{math}.
		For~\begin{math} r = \lvert X \rvert > 0 \end{math}, we have
		\begin{align*}
			G_{\lambda}(X) &\asymp
			\begin{cases}
				\max \{1, r^{p - n}\}, &\textnormal{if }0 < r \le 1,\\
				r^{-n - p}, &\textnormal{if }r \ge 1,
			\end{cases}\\
			\lvert DG_{\lambda}(X) \rvert &\le Cr^{p - n - 1} \qquad \textnormal{if }0 < r \le 1,\\
			\lvert DG_{\lambda}(X) \rvert + r \lvert D^{2}G_{\lambda}(X) \rvert &\le Cr^{-n - p - 1}
			\qquad \textnormal{if }r \ge 1,
		\end{align*}
		where the constants depend only on~\begin{math} n, p, \lambda \end{math}. In~particular,
		\begin{math} DG_{\lambda} \in L^{1}(\R^{n}) \end{math}.
	\end{lemma}
	
	\begin{proof}
		For~\begin{math} n \ge 2 \end{math}, let~\begin{math} P_{t}^{(n)} \end{math} denote the
		heat~kernel of~\begin{math} A \end{math} and write
		\begin{math} G^{(n)} = G_{\lambda} \end{math} to indicate the dimension. By the heat
		kernel estimates in~\cite[p.~91]{ChenSongXieXie2019}, the kernel with Fourier~multiplier
		\begin{math} \int_{0}^{\infty} e^{-t(\lambda + \lvert \xi \rvert^{p})} \dd t = (\lambda + \lvert \xi \rvert^{p})^{-1} \end{math}
		satisfies
		\begin{align*}
			G^{(n)}(X) &= \int_{0}^{\infty} e^{-\lambda t}P_{t}^{(n)}(X) \dd t
			\asymp \int_{0}^{\infty} \frac{te^{-\lambda t}}{(t^{1/p} + r)^{n + p}} \dd t\\
			&\asymp
			\begin{cases}
				r^{p - n}\displaystyle \int_{0}^{\infty}
				\frac{ve^{-\lambda r^{p}v}}{(1 + v^{1/p})^{n + p}} \dd v \asymp r^{p - n},
				&0 < r \le 1,\\
				r^{-n - p}, &r \ge 1 .
			\end{cases}
		\end{align*}
		In the first~case, we substitute \begin{math} t = r^{p}v \end{math}. The resulting
		integral converges at~infinity because \begin{math} n/p > 1 \end{math}. In the second
		case, we restrict the integral to~\begin{math} t \in [1, 2] \end{math} for the lower~bound
		and use \begin{math} t^{1/p} + r \ge r \end{math} for the upper~bound.
		
		Restricting the multiplier in dimension~\begin{math} n + 2 \end{math}
		to~\begin{math} (\xi, 0, 0) \end{math} amounts to integrating the kernel in the last two
		variables. This gives
		\begin{align*}
			G^{(n)}(r) &= 2 \pi \int_{r}^{\infty} uG^{(n + 2)}(u) \dd u,\\
			D_{i}G^{(n)}(X) &= -2 \pi X_{i} G^{(n + 2)}(r),\\
			D_{ij}G^{(n)}(X) &= -2 \pi \delta_{ij}G^{(n + 2)}(r)
			+4 \pi^{2} X_{i}X_{j}G^{(n + 4)}(r).
		\end{align*}
		By uniqueness of the Fourier~transform and continuity, the first identity holds
		for~all~\begin{math} r > 0 \end{math}. When~\begin{math} n = 1 \end{math} we use this
		identity to define~\begin{math} G^{(1)} \end{math}, whose Fourier~multiplier is then the
		one required. Indeed, in~this~case \begin{math} uG^{(3)}(u) \asymp u^{p - 2} \end{math}
		for~\begin{math} u \le 1 \end{math}, whereas
		\begin{math} uG^{(3)}(u) \asymp u^{-2 - p} \end{math} for~\begin{math} u \ge 1 \end{math}.
		It follows that~\begin{math} G^{(1)} \end{math} is continuous at the~origin and satisfies
		the stated bounds. Iterating the identities gives smoothness away from the~origin and the
		derivative estimates for~\begin{math} G = G^{(n)} \end{math}. In~particular,
		\begin{equation*}
			\lVert DG \rVert_{1} \le C \left(\int_{0}^{1} r^{p - 2} \dd r +
			\int_{1}^{\infty} r^{-p - 2} \dd r \right) < \infty.
		\end{equation*}
		To identify the first distributional derivatives, take
		\begin{math} \psi \in C_{c}^{\infty}(\R^{n}) \end{math} and integrate by parts
		outside~\begin{math} B_{\epsilon} \end{math}. For~\begin{math} n \ge 2 \end{math},
		the absolute value of the boundary term is at most
		\begin{equation*}
			C \lVert \psi \rVert_{\infty} \epsilon^{n - 1} G(\epsilon)
			\le C_{\psi} \epsilon^{p - 1} \to 0 .
		\end{equation*}
		For~\begin{math} n = 1 \end{math}, the absolute value of the sum of the two endpoint terms is
		\begin{math} G(\epsilon) \lvert \psi(\epsilon) - \psi(-\epsilon) \rvert
			\le 2\epsilon G(\epsilon) \lVert \psi' \rVert_{\infty} \to 0 \end{math}.
	\end{proof}
	
	\begin{lemma} \label{lem:2-2}
		Fix~\begin{math} \lambda > 0 \end{math} and, when~\begin{math} p > 1 \end{math},
		let~\begin{math} G_{\lambda} \end{math} be the kernel of~\textbf{\cref{lem:2-1}}. In the
		remaining case~\begin{math} p = 1 \end{math} put
		\begin{math} G_{\lambda} = \int_{0}^{\infty} e^{-\lambda y}P_{y} \dd y \end{math}.
		If~\begin{math} v, f \end{math} are bounded and continuous,
		then~\begin{math} G_{\lambda}*f \end{math} is a distributional solution of
		\begin{math} (A + \lambda)u = f \end{math}. Moreover,
		\begin{equation} \label{eqn:2-5}
			(A + \lambda)v = f \quad \textnormal{pointwise}
			\quad \Longrightarrow \quad v = G_{\lambda}*f
		\end{equation}
		provided the principal value exists everywhere.
	\end{lemma}
	
	\begin{proof}
		In the case~\begin{math} p = 1 \end{math}, the multiplier \begin{math} b(y) \end{math} of
		the harmonic Poisson kernel solves the ordinary differential equation
		\begin{math} b'' = \lvert \xi \rvert^{2}b \end{math} with~\begin{math} b(0) = 1 \end{math}
		and~\begin{math} \lvert b \rvert \le 1 \end{math}. It follows that
		\begin{math} b(y) = e^{-y \lvert \xi \rvert} \end{math}, whence the multiplier
		of~\begin{math} G_{\lambda} \end{math} is
		\begin{math} (\lambda + \lvert \xi \rvert)^{-1} \end{math}. Differentiating the kernel
		for~\begin{math} r = \lvert X \rvert \ge 1 \end{math}, we find
		\begin{equation} \label{eqn:2-6}
			G_{\lambda}(X) + r \lvert DG_{\lambda}(X) \rvert
			\le C r^{-n - 1} \int_{0}^{\infty} y e^{-\lambda y} \dd y
			= C \lambda^{-2}r^{-n - 1}.
		\end{equation}
		In~both ranges of~\begin{math} p \end{math} we have
		\begin{math} G_{\lambda} \ge 0 \end{math} and
		\begin{math} \lVert G_{\lambda} \rVert_{1} = 1/\lambda \end{math}. Let
		\begin{math} \phi \in C_{c}^{\infty} \end{math} and observe that
		\begin{math} g = (A + \lambda) \phi \in L^{1} \end{math} by~\eqref{eqn:2-1}. On taking
		Fourier transforms we find
		\begin{math} \widehat{G_{\lambda}*g} = (\lvert \xi \rvert^{p} + \lambda)^{-1} \widehat{g} = \widehat{\phi} \end{math}.
		We may therefore apply Fubini's theorem to write
		\begin{equation*}
			\int (G_{\lambda}*f)(A + \lambda) \phi = \int f(G_{\lambda}*g) = \int f \phi.
		\end{equation*}
		To prove~\eqref{eqn:2-5}, set \begin{math} u = G_{\lambda}*f \end{math}. Convolution with
		a~smooth, compactly supported mollifier \begin{math} \rho_{\epsilon} \end{math} gives
		\begin{equation*}
			u_{\epsilon} = \rho_{\epsilon}*u, \qquad
			(A + \lambda)u_{\epsilon} = \rho_{\epsilon}*f = f_{\epsilon} .
		\end{equation*}
		The convergence \begin{math} u_{\epsilon} \to u \end{math} is uniform on account of the
		estimate
		\begin{math} \lVert \delta_{H}u \rVert_{\infty} \le \lVert \delta_{H} G_{\lambda} \rVert_{1} \lVert f \rVert_{\infty} \end{math},
		and \begin{math} f_{\epsilon} \to f \end{math} locally uniformly. Assume, to the contrary,
		that \begin{math} v(X_{0}) - u(X_{0}) > 2 \delta > 0 \end{math}. We choose a~cutoff
		\begin{math} 0 \le \chi \le 1 \end{math} in \begin{math} C_{c}^{\infty}(B_{1}) \end{math}
		with~\begin{math} \chi(0) = 1 \end{math} and fix
		\begin{math} M > \lVert v \rVert_{\infty} + \lVert u \rVert_{\infty} \end{math}. For~all
		sufficiently small~\begin{math} \epsilon \end{math} the maximum of
		\begin{math} v - u_{\epsilon} + M \chi((X - X_{0})/R) \end{math} is
		larger~than~\begin{math} M + \delta \end{math} and is attained at a~point
		\begin{math} X_{\epsilon} \in B_{R}(X_{0}) \end{math}. Each of the truncated integrals in
		the definition of~\begin{math} A \end{math} applied to this function is nonnegative there.
		Consequently,
		\begin{equation*}
			\lambda \delta \le \sup_{B_{R}(X_{0})} \lvert f - f_{\epsilon} \rvert
			+MR^{-p} \lVert A \chi \rVert_{\infty} .
		\end{equation*}
		We reach a contradiction by letting first \begin{math} \epsilon \to 0 \end{math} and
		then~\begin{math} R \to \infty \end{math}. The argument applied
		to~\begin{math} -v, -u \end{math} gives the reverse inequality,
		so~that~\begin{math} v = u \end{math}.
	\end{proof}
	
	\subsection{Regularity and finite Morse index}\label{subsec:2-2}
	\begin{lemma} \label{lem:2-3}
		Let~\begin{math} n \ge 1 \end{math}, \begin{math} 1 \le p < 2 \end{math} and denote by
		\begin{math} A = (-\Delta)^{p/2} \end{math} the operator with symbol
		\begin{math} \lvert \xi \rvert^{p} \end{math}. Every bounded classical solution of
		\begin{math} Au = u - u^{3} \end{math} in the whole space
		satisfies~\begin{math} \lvert u \rvert \le 1 \end{math}. It is smooth, with
		\begin{equation*}
			\lVert D^{k}u \rVert_{L^{\infty}(\R^{n})} \le C_{n, p, k}
			\qquad \textnormal{for all }k = 0, 1, 2, \ldots.
		\end{equation*}
		In addition, writing \begin{math} h = \lvert Du \rvert \end{math}, we have
		\begin{equation} \label{eqn:2-7}
			h \le 2G_{1}*(h \mathbf{1}_{\{\lvert u \rvert < \sqrt{2/3}\}}).
		\end{equation}
		From any sequence of such solutions one can extract a~subsequence converging locally in
		each~\begin{math} C^{k} \end{math} norm to an entire solution. If
		\begin{math} \mathrm{ind}(u) \le I \end{math} along the sequence, the~same inequality
		holds for the limit. The constants \begin{math} \pm1 \end{math} are stable solutions and
		the solution~\begin{math} 0 \end{math} has infinite Morse~index.
		
		If~\begin{math} v \end{math} is a~bounded classical solution
		in~\begin{math} \R^{k} \end{math}, with~\begin{math} 1 \le k < n \end{math}, then
		\begin{math} u(x, z) = v(x) \end{math} is a~solution in~\begin{math} \R^{n} \end{math}.
		Stability of~\begin{math} v \end{math} implies stability of~\begin{math} u \end{math}.
	\end{lemma}
	
	\begin{proof}
		Set \begin{math} M = \lVert u \rVert_{\infty} \end{math} and choose
		\begin{math} \lambda > 3M^{2} + 1 \end{math} so~that
		\begin{math} H(t) = (1 + \lambda)t - t^{3} \end{math} is increasing
		on~\begin{math} [-M, M] \end{math}. By~\textbf{\cref{lem:2-2}},
		\begin{equation*}
			u = G_{\lambda}*H(u), \qquad M \le \lambda^{-1}H(M)
			\quad \Longrightarrow \quad M^{3} \le M.
		\end{equation*}
		Thus \begin{math} M \le 1 \end{math}. Set \begin{math} f = 2u - u^{3} \end{math},
		so~that~\begin{math} u = G_{1}*f \end{math}. For~\begin{math} p > 1 \end{math}, we have
		\begin{math} \lVert D(G_{1}*g) \rVert_{\infty} \le \lVert DG_{1} \rVert_{1} \lVert g \rVert_{\infty} \end{math}.
		The derivative is continuous because translations act continuously
		on~\begin{math} L^{1} \end{math}.
		
		For~\begin{math} p = 1 \end{math}, scaling and the cancellation
		\begin{math} \int DP_{y} = 0 \end{math} give
		\begin{align*}
			\lVert \delta_{H} P_{y} \rVert_{1} &\le \min (2, \lvert H \rvert \lVert DP_{y} \rVert_{1})
			\le C \lvert H \rvert^{1/2}y^{-1/2},\\
			\lVert D(P_{y}*g) \rVert_{\infty} &\le [g]_{1/2} \int \lvert DP_{y}(Z) \rvert \, \lvert Z \rvert^{1/2} \dd Z
			= C[g]_{1/2}y^{-1/2}.
		\end{align*}
		Taking into account that
		\begin{math} \int_{0}^{\infty} e^{-y}y^{-1/2} \dd y < \infty \end{math}, we get
		\begin{equation*}
			[G_{1}*g]_{1/2} \le C \lVert g \rVert_{\infty}, \qquad
			\lVert D(G_{1}*g) \rVert_{\infty} \le C[g]_{1/2}
		\end{equation*}
		where the continuity of the derivative in the latter estimate follows by dominated
		convergence. To carry out the induction, assume
		\begin{math} \lVert u \rVert_{C^{k}} \le C_{k} \end{math}. We have
		\begin{math} D^{\alpha} u = G_{1}*D^{\alpha} f \end{math} for~every
		\begin{math} \lvert \alpha \rvert \le k \end{math}. In the
		case~\begin{math} p = 1 \end{math} we first use the former estimate to bound
		the~\begin{math} C^{k, 1/2} \end{math} norm of~\begin{math} u \end{math}, and therefore
		that of~\begin{math} f \end{math}, before using the latter estimate.
		When~\begin{math} p > 1 \end{math} we can use the estimate for the derivative at~once.
		This proves the induction step.
		
		Differentiating \begin{math} u = G_{2}*(3u - u^{3}) \end{math} and writing
		\begin{math} h_{c} = h \mathbf{1}_{\{\lvert u \rvert < \sqrt{2/3}\}} \end{math}, we obtain
		\begin{equation*}
			h \le G_{2}*\big(3(1 - u^{2})h \big) \le G_{2}*h + 2G_{2}*h_{c} .
		\end{equation*}
		Since \begin{math} (1 + (1 + \lvert \xi \rvert^{p})^{-1})(2 + \lvert \xi \rvert^{p})^{-1}
			= (1 + \lvert \xi \rvert^{p})^{-1} \end{math}, we have \begin{math} G_{2} + G_{1}*G_{2} = G_{1} \end{math}.
		Adding the preceding inequality to its convolution with~\begin{math} G_{1} \ge 0 \end{math},
		we obtain
		\begin{equation*}
			h + G_{1}*h \le (G_{2} + G_{1}*G_{2})*(h + 2h_{c}) = G_{1}*h + 2G_{1}*h_{c} .
		\end{equation*}
		Canceling the finite term~\begin{math} G_{1}*h \end{math} proves~\eqref{eqn:2-7}.
		
		By Arzel\`a--Ascoli we have, along a~subsequence, \begin{math} u_{j} \to v \end{math} in
		\begin{math} C^{\infty}_{\mathrm{loc}} \end{math}. Testing against smooth functions of compact
		support and applying dominated convergence we get
		\begin{equation*}
			v = G_{1}*(2v - v^{3}), \qquad
			Q_{u_{j}}(\phi_{i}, \phi_{k}) \longrightarrow Q_{v}(\phi_{i}, \phi_{k}).
		\end{equation*}
		We infer from~\textbf{\cref{lem:2-2}} that~\begin{math} Av = F(v) \end{math} in
		distributions. As \begin{math} v \in C_{b}^{2} \end{math}, we can dominate the integrand
		in~\eqref{eqn:2-1} by
		\begin{math} C \min \{1, \lvert Z \rvert^{2}\}K_{n}(Z) \in L^{1} \end{math}. Thus by
		dominated convergence and~\eqref{eqn:2-2}, the function~\begin{math} Av \end{math} is
		continuous and the equation holds everywhere. Consider any finite~family of test~functions
		for which the limiting matrix is negative definite. The corresponding matrices along the
		sequence are then negative definite for~all large~\begin{math} j \end{math}. This proves
		\begin{math} \mathrm{ind}(v) \le I \end{math}. At the two wells stability follows
		from~\begin{math} F'(\pm1) = -2 \end{math}. On the other hand, given any
		finite-dimensional subspace \begin{math} E \subset C_{c}^{\infty}(\R^{n}) \end{math}, we
		have
		\begin{align*}
			L^{-n}Q_{0}(\phi(\cdot /L))
			&= L^{-p} \int \lvert \xi \rvert^{p} \lvert \widehat{\phi} \rvert^{2} \dd \xi - 1
			\le C_{E} L^{-p} - 1 < 0
		\end{align*}
		for~every~\begin{math} \phi \in E \end{math} such~that
		\begin{math} \lVert \phi \rVert_{2} = 1 \end{math}, provided~\begin{math} L \end{math} is
		sufficiently large. Here we used the compactness of the unit~sphere
		of~\begin{math} E \end{math}. The Morse~index of the zero solution is therefore infinite.
		
		Finally, \eqref{eqn:2-1} and~\eqref{eqn:2-4} give
		\begin{math} (-\Delta_{\R^{n}})^{p/2}u(x, z) = (-\Delta_{\R^{k}})^{p/2}v(x) \end{math}.
		For~any real-valued \begin{math} \Phi \in C_{c}^{\infty}(\R^{n}) \end{math}, we
		apply~\eqref{eqn:1-3} to the test~function \begin{math} \Phi(\cdot, z) \end{math} for the
		stable solution~\begin{math} v \end{math} and integrate in~\begin{math} z \end{math}.
		Plancherel's theorem then gives
		\begin{equation} \label{eqn:2-8}
			\iint F'(v(x)) \Phi(x, z)^{2} \dd x \dd z
			\le \iint \lvert \xi \rvert^{p} \lvert \widehat \Phi(\xi, \eta) \rvert^{2} \, d \xi \, d \eta
			\le \iint \lvert (\xi, \eta) \rvert^{p} \lvert \widehat \Phi(\xi, \eta) \rvert^{2} \, d \xi \, d \eta .
		\end{equation}
	\end{proof}
	
	Let \begin{math} k = \mathrm{ind}(u) < \infty \end{math}. Applying the Gram--Schmidt
	procedure with respect to~\begin{math} -Q_{u} \end{math} on a~maximal negative subspace, we
	obtain \begin{math} \psi_{1}, \ldots, \psi_{k} \in C_{c}^{\infty}(\R^{N}) \end{math} with
	\begin{math} Q_{u}(\psi_{i}, \psi_{j}) = -\delta_{ij} \end{math}. Set
	\begin{math} J_{u} = A - F'(u) \end{math} and
	\begin{math} k_{0}(X) = (1 + \lvert X \rvert)^{-N - p} \end{math}. For
	\begin{math} v \in C_{c}^{\infty} \end{math}, we have
	\begin{align*}
		v^{\perp} &= v + \sum_{i} Q_{u}(v, \psi_{i}) \psi_{i}, \qquad
		Q_{u}(v^{\perp}, \psi_{j}) = 0,\\
		0 \le Q_{u}(v^{\perp}) &= Q_{u}(v) + \sum_{i} Q_{u}(v, \psi_{i})^{2}
	\end{align*}
	by maximality of the negative subspace. Choose~\begin{math} R\ge1 \end{math} so that
	\begin{math} \supp\psi_i\subset B_R \end{math} for every~\begin{math} i \end{math}. By Taylor's formula and~\eqref{eqn:2-1},
	\begin{align*}
		\lVert A\psi_i\rVert_\infty
		&\le C\left(\lVert D^2\psi_i\rVert_\infty\int_0^1 r^{1-p}\dd r
		+\lVert\psi_i\rVert_\infty\int_1^\infty r^{-1-p}\dd r\right)<\infty,\\
		\lvert A\psi_i(X)\rvert
		&=\left\lvert\int_{B_R}\psi_i(Y)K_N(X-Y)\dd Y\right\rvert
		\le C\lVert\psi_i\rVert_1\lvert X\rvert^{-N-p}
		\quad(\lvert X\rvert>2R).
	\end{align*}
	Hence~\begin{math} \lvert J_u\psi_i\rvert\le C_u k_0 \end{math}. By~\eqref{eqn:2-2},
	\begin{math} Q_u(v,\psi_i)=\int v J_u\psi_i \end{math}. Since~\begin{math} k_0\in L^1 \end{math}, we obtain
	\begin{equation} \label{eqn:2-9}
		Q_{u}(v) \ge -\sum_{i} \left\lvert \int v J_{u} \psi_{i} \right\rvert^{2}
		\ge -C_{u} \left(\int k_{0}\lvert v\rvert\right)^2
		\ge -C_{u}\lVert k_0\rVert_1\int k_{0}v^2 .
	\end{equation}
	Since~\begin{math} \lvert\xi\rvert^p\le 1+\lvert\xi\rvert^2 \end{math} and~\begin{math} F'(u) \end{math} is bounded,
	Plancherel's theorem yields
	\begin{equation*}
		\lvert Q_u(v,w)\rvert\le C\lVert v\rVert_{H^1}\lVert w\rVert_{H^1}.
	\end{equation*}
	Then~\eqref{eqn:2-9} holds for compactly supported Lipschitz functions
	by approximation in~\begin{math} H^1 \end{math}. We shall use the following consequence.
	For any~\begin{math} k+1 \end{math} such functions~\begin{math} v_i \end{math}, the~\begin{math} k \end{math} equations
	\begin{equation*}
		\sum_{i=1}^{k+1}a_i\int v_i J_u\psi_j=0,\qquad 1\le j\le k,
	\end{equation*}
	have a~solution~\begin{math} a\ne 0 \end{math}. By~\eqref{eqn:2-9},
	\begin{math} Q_u(\sum_i a_i v_i)\ge 0 \end{math}. In particular the index is unchanged
	if we allow these test functions.
	
	If
	\begin{math} \supp v \subset B_{r} \end{math}
	and~\begin{math} \lvert z \rvert > r \end{math}, then
	\begin{equation*}
		Q_{u(z + \cdot)}(v) \ge -C_{u}(1 + \lvert z \rvert - r)^{-N - p} \lVert v \rVert_{2}^{2}.
	\end{equation*}
	Thus every limit of translates at~infinity is stable, even if the translates are also
	rotated.
	
	\subsection{The one-dimensional solution}\label{subsec:2-3}
	For layer solutions, see Cabr\'e and Sol\`a-Morales~\cite{CabreSola2005}
	for~\begin{math} p = 1 \end{math} and Cabr\'e and Sire~\cite{CabreSire2014,CabreSire2015}
	for~\begin{math} 0 < p < 2 \end{math}. For the variational properties of layers,
	see~\cite{CozziPassalacqua2016,PalatucciSavinValdinoci2013}. For their decay in the case of
	degenerate wells, see~\cite{DePasDipierroValdinoci2026}.
	
	\begin{lemma} \label{lem:2-4}
		For~\begin{math} 1 \le p < 2 \end{math}, there is a~unique increasing
		solution~\begin{math} \layer \end{math} of~\eqref{eqn:1-8}. The
		solution~\begin{math} \layer \end{math} is smooth and odd. It
		satisfies~\begin{math} \layer' > 0 \end{math} in~\begin{math} \R \end{math},
		\begin{math} \displaystyle \int_{\R} \layer'(t) \dd t = 2 \end{math} and
		\begin{equation*}
			\layer'(t) \asymp (1 + \lvert t \rvert)^{-1 - p}, \qquad
			1 - \lvert \layer(t) \rvert \asymp (1 + \lvert t \rvert)^{-p} \qquad \textnormal{for all }t \in \R.
		\end{equation*}
		Every increasing solution with the prescribed limits is a~translate
		of~\begin{math} \layer \end{math}.
		
		For \begin{math} e \in \mathbb{S}^{n - 1} \end{math} and~\begin{math} a \in \R \end{math},
		the solution \begin{math} v(X) = \layer(e \cdot X - a) \end{math} is stable and satisfies
		\begin{equation*}
			\int_{B_{R}(z)} \lvert Dv \rvert \dd X \le 2 \omega_{n - 1}R^{n - 1}
			\qquad \textnormal{for all }z \in \R^{n}\textnormal{ and }R > 0.
		\end{equation*}
	\end{lemma}
	
	\begin{proof}
		Recall that~\begin{math} s = p/2 \end{math}. Choose an even function
		\begin{math} \chi \in C_{c}^{\infty}(\R) \end{math}
		such~that~\begin{math} \chi = 1 \end{math} on~\begin{math} [-2, 2] \end{math}. Then
		\begin{math} f(r) = \chi(r)(r - r^{3}) \end{math} belongs to
		\begin{math} C^{1, 1/2}(\R) \end{math}, with
		\begin{math} 1/2 > \max (0, 1 - 2s) \end{math}. On~\begin{math} [-1, 1] \end{math}, we
		have
		\begin{equation*}
			-\int_{-1}^{r} f(t) \dd t = W_{0}(r), \qquad
			W_{0}(1) = W_{0}(-1) = 0, \qquad W_{0} > 0\ \textnormal{on }(-1, 1).
		\end{equation*}
		We also have~\begin{math} f(\pm1) = 0 \end{math}
		and~\begin{math} f'(\pm1) = -2 \end{math}. We may thus
		apply~\cite[Theorem~2.4]{CabreSire2015} to obtain a~layer~\begin{math} \layer \end{math}
		with~\begin{math} \layer' > 0 \end{math}, unique up~to translations. Its range is
		contained in~\begin{math} (-1, 1) \end{math}, where the equation is precisely the cubic
		one. Conversely, for a nondecreasing solution~\begin{math} v \end{math} with limits
		\begin{math} \pm1 \end{math} we have, by~\textbf{\cref{lem:2-1,lem:2-2,lem:2-3}},
		\begin{equation*}
			v = G_{2}*(3v - v^{3}), \qquad v' = G_{2}*\big(3(1 - v^{2})v'\big) > 0.
		\end{equation*}
		Indeed, \begin{math} G_{2} > 0 \end{math} and the nonnegative factor in the convolution
		has integral \begin{math} [3v - v^{3}]_{-\infty}^{+\infty} = 4 \end{math}. Uniqueness of
		the centered layer gives \begin{math} \layer(t) = -\layer(-t) \end{math}.
		
		By~\textbf{\cref{lem:2-3}}, \begin{math} \layer \end{math} is smooth. The limits
		of~\begin{math} \layer \end{math} at~\begin{math} \pm \infty \end{math} give
		\begin{math} \displaystyle \int_{\R} \layer'(t) \dd t = 2 \end{math}.
		Since~\begin{math} f'(\pm1) = -2 \end{math}, the estimates
		for~\begin{math} \layer' \end{math} and~\begin{math} 1 - \lvert \layer \rvert \end{math}
		follow from~\cite[Theorem~2.7,
		(2.10)--(2.12)]{CabreSire2015} for~\begin{math} \lvert t \rvert > 1 \end{math}. The
		inequalities \begin{math} \layer' > 0 \end{math}
		and~\begin{math} \lvert \layer \rvert < 1 \end{math} give the estimates
		on~\begin{math} [-1, 1] \end{math}.
		
		For stability we use the quadratic identity underlying
		\cite[Proposition~2.2]{FrankSeiringer2008}. The positive
		function~\begin{math} h = \layer' \end{math}
		satisfies~\begin{math} Ah = F'(\layer)h \end{math}.
		Given~\begin{math} \phi \in C_{c}^{\infty}(\R) \end{math}, we test this equation
		with~\begin{math} \phi^{2}/h \in C_{c}^{\infty}(\R) \end{math}. Subtracting the resulting
		identity in~\eqref{eqn:2-2} from~\eqref{eqn:2-3} and expanding the squares yields
		\begin{equation*}
			Q_{\layer}(\phi) = \frac{1}{2} \iint_{\R^{2}} h(t)h(s)
			\left(\frac{\phi(t)}{h(t)} - \frac{\phi(s)}{h(s)} \right)^{2}
			K_{1}(t - s) \dd t \dd s \ge 0 .
		\end{equation*}
		The stability of~\begin{math} v \end{math} follows from~\textbf{\cref{lem:2-3}} and
		invariance under rigid motions. Since
		\begin{math} \lvert Dv(X) \rvert = \layer'(e \cdot X - a) \end{math}, Fubini's theorem
		gives
		\begin{align*}
			\int_{B_{R}(z)} \lvert Dv \rvert \dd X
			&\le \omega_{n - 1}R^{n - 1} \int_{\R} \layer'(t) \dd t
			= 2 \omega_{n - 1}R^{n - 1}.
		\end{align*}
	\end{proof}
	
	\section{The extension, stability and the stress tensor}\label{sec:3}
	
	\subsection{The Poisson extension and the trace inequality}\label{subsec:3-1}
	We use the extension introduced by Caffarelli and Silvestre~\cite{CaffarelliSilvestre2007}.
	For more general operators, see~\cite{StingaTorrea2010}.
	
	\begin{lemma} \label{lem:3-1}
		Assume \begin{math} n \ge 1, \ 1 \le p < 2 \end{math} and let~\begin{math} v \end{math} be
		a~bounded Lipschitz function on~\begin{math} \R^{n} \end{math}. Then
		\begin{equation} \label{eqn:3-1}
			d_{p} \int_{0}^{\infty} y^{1 - p} \lvert D \mathcal{P}v(X, y) \rvert^{2} \dd y
			\le C_{n, p} \int_{\R^{n}}
			\lvert v(X - H) - v(X) \rvert^{2} K_{n}(H) \dd H .
		\end{equation}
	\end{lemma}
	
	\begin{proof}
		For \begin{math} \beta = 1/2 < p \end{math}, scaling gives
		\begin{equation*}
			\lvert DP_{y} \rvert \le CP_{y}/y, \qquad \int DP_{y} = 0, \qquad
			\int (1 + \lvert H \rvert/y)^{\beta} P_{y}(H) \dd H \le C.
		\end{equation*}
		Applying the Cauchy--Schwarz inequality, we obtain
		\begin{align*}
			\lvert D \mathcal{P}v(X, y) \rvert^{2}
			&= \left\lvert \int_{\R^{n}}D_{H, y}P_{y}(H) \big(v(X - H) - v(X) \big) \dd H \right\rvert^{2}\\
			&\le \frac{C}{y^{2}} \int_{\R^{n}}
			\frac{P_{y}(H) \lvert v(X - H) - v(X) \rvert^{2}}{(1 + \lvert H \rvert/y)^{\beta}} \dd H.
		\end{align*}
		We multiply by~\begin{math} y^{1 - p} \end{math} and integrate. Tonelli's theorem
		yields~\eqref{eqn:3-1} because, for~\begin{math} r = \lvert H \rvert > 0 \end{math},
		\begin{align*}
			\int_{0}^{\infty} \frac{y^{\beta - 1} \dd y}{(r + y)^{\beta}(r^{2} + y^{2})^{(n + p)/2}}
			&= r^{-n - p} \int_{0}^{\infty}
			\frac{t^{\beta - 1} \dd t}{(1 + t)^{\beta}(1 + t^{2})^{(n + p)/2}}
			\le C r^{-n - p}.
		\end{align*}
	\end{proof}
	
	\begin{proposition} \label{prop:3-1}
		Suppose that~\begin{math} 1 \le p < 2 \end{math} and
		\begin{math} u \in C_{b}^{2}(\R^{n}) \end{math}, and
		set~\begin{math} U = P_{y}*u \end{math}. Then
		\begin{align*}
			\Div (y^{1 - p}DU) &= 0, \qquad U(\cdot, 0) = u, \qquad
			-d_{p} \lim_{y \downarrow 0}y^{1 - p}U_{y} = Au,\\
			\lvert U_{y} \rvert &\le C \lVert u \rVert_{C^{2}}y^{p - 1} \qquad (0 < y \le 1).
		\end{align*}
		For~every compactly supported Lipschitz function~\begin{math} \Phi \end{math} on the
		closed half-space with trace~\begin{math} \phi \end{math}, we have
		\begin{equation} \label{eqn:3-2}
			\int_{\R^{n}} \lvert \xi \rvert^{p} \lvert \widehat{\phi} \rvert^{2} \dd \xi
			\le d_{p} \int_{\R^{n} \times (0, \infty)} y^{1 - p} \lvert D \Phi \rvert^{2} \dd X \dd y .
		\end{equation}
	\end{proposition}
	
	\begin{proof}
		For the equation with weight and the boundary condition we refer
		to~\cite[Section~2]{CaffarelliSilvestre2007}. We check the constant with our choice of
		normalization. Putting
		\begin{math} \kappa_{n, p} = \Gamma((n + p)/2)/(\pi^{n/2} \Gamma(p/2)) \end{math}, we have
		\begin{math} c_{n, p} = p d_{p} \kappa_{n, p} \end{math} and
		\begin{equation*}
			y^{1 - p} \partial_{y}P_{y}(H)
			= \kappa_{n, p} \frac{p - (n + p)y^{2}/(\lvert H \rvert^{2} + y^{2})}
			{(\lvert H \rvert^{2} + y^{2})^{(n + p)/2}}
			\longrightarrow p \kappa_{n, p} \lvert H \rvert^{-n - p}.
		\end{equation*}
		In the integral we use \begin{math} \int \partial_{y}P_{y} = 0 \end{math} and average the
		values at~\begin{math} H, -H \end{math}. The estimate
		\begin{math} \lvert 2u(X) - u(X + H) - u(X - H) \rvert \le C \lVert u \rVert_{C^{2}} \min (1, \lvert H \rvert^{2}) \end{math}
		allows us to apply dominated convergence. After multiplication
		by~\begin{math} -d_{p} \end{math}, the limit is the symmetric integral in~\eqref{eqn:2-1}.
		Indeed, for~\begin{math} u \in C_{b}^{2} \end{math} the preceding bound is integrable
		against~\begin{math} K_{n} \end{math}. Replacing~\begin{math} H \end{math}
		by~\begin{math} -H \end{math} in half of each truncated integral identifies the limit
		with~\begin{math} Au \end{math}.
		
		For the sharp trace inequality~\eqref{eqn:3-2}, see~\cite[Proposition~3.2]{FL2013}
		for~\begin{math} n = 1 \end{math} and~\cite[(5.7)]{FLS2016}
		for~\begin{math} n \ge 2 \end{math}. With~\begin{math} s = p/2 \end{math}, the constants
		agree because \begin{math} 2^{1 - 2s} \Gamma(1 - s)/\Gamma(s) = 1/d_{p} \end{math}. To
		treat Lipschitz test~functions, we mollify the even extension
		of~\begin{math} \Phi \end{math}. The resulting functions have a~common compact~support and
		uniformly bounded gradients. The gradients converge almost~everywhere and hence in
		\begin{math} L^{2}(y^{1 - p} \dd X \dd y) \end{math}. The traces converge
		in~\begin{math} L^{2} \end{math}, so the conclusion follows by lower semicontinuity of the
		Fourier integral.
	\end{proof}
	
	\subsection{Planar symmetry and the stress tensor}\label{subsec:3-2}
	For symmetry in~the~plane we refer to~\cite{CabreSire2015,SireValdinoci2009}. See also
	\cite{DGPV2026} for monotone solutions and~\cite{HRSV2017} for kernels of compact~support.
	
	\begin{corollary} \label{cor:3-1}
		Let~\begin{math} 1 \le p < 2 \end{math}. If~\begin{math} u \end{math} is a~bounded stable
		solution of~\eqref{eqn:1-1} in~\begin{math} \R^{2} \end{math}, then
		either~\begin{math} u \equiv 1 \end{math}, \begin{math} u \equiv -1 \end{math}, or else
		\begin{math} u(X) = \layer(e \cdot X - b) \end{math} with
		\begin{math} e \in \mathbb{S}^{1} \end{math} and~\begin{math} b \in \R \end{math}. In all
		three cases \begin{math} V_{z}(R) \le 4R \end{math}
		for~every~\begin{math} z \in \R^{2} \end{math} and every~\begin{math} R > 0 \end{math}.
	\end{corollary}
	
	\begin{proof}
		If~\begin{math} u\equiv c \end{math}, then~\begin{math} c-c^3=0 \end{math}. Since~\begin{math} 0 \end{math} has infinite index by
		\textbf{\cref{lem:2-3}}, we have~\begin{math} c=\pm1 \end{math} and~\begin{math} V_z(R)=0 \end{math}.
		
		Suppose~\begin{math} u \end{math} is nonconstant. By~\textbf{\cref{lem:2-3}}, \begin{math} \lvert u\rvert\le1 \end{math}.
		Extend~\begin{math} F \end{math} from~\begin{math} [-2,2] \end{math} to a~smooth function
		of compact support. In the notation of~\cite[Definition~2.3(c)]{CabreSire2015}
		the boundary nonlinearity is~\begin{math} f_{\mathrm{ext}}=(2-p)F/d_p \end{math}.
		Let~\begin{math} U=\mathcal Pu \end{math} and~\begin{math} \phi=\Psi(\cdot,0) \end{math} for
		\begin{math} \Psi\in C_c^1(\overline{\R^3_+}) \end{math}.
		Since~\begin{math} P_y\ge 0 \end{math} and
		\begin{math} \int_{\R^2}P_y=p\int_0^\infty r(1+r^2)^{-1-p/2}\dd r=1 \end{math},
		we have~\begin{math} \lvert U\rvert\le1 \end{math} and
		\begin{math} \lvert D_XU\rvert=\lvert P_y*Du\rvert\le\lVert Du\rVert_\infty \end{math}.
		By~\textbf{\cref{prop:3-1}}, \begin{math} y^{1-p}\lvert U_y\rvert\le C \end{math} for~\begin{math} 0<y\le1 \end{math}.
		Since~\begin{math} 1-p>-1 \end{math}, we can integrate over~\begin{math} y>\epsilon \end{math} and let~\begin{math} \epsilon\downarrow0 \end{math}.
		Then by~\eqref{eqn:3-2} and~\eqref{eqn:2-9} with~\begin{math} k=0 \end{math}, we have
		\begin{align*}
			(2-p)\int y^{1-p}DU\cdot D\Psi
			&=-(2-p)\lim_{\epsilon\downarrow0}\int_{\R^2}
			\epsilon^{1-p}U_y(X,\epsilon)\Psi(X,\epsilon)\dd X\\
			&=\int_{\R^2}f_{\mathrm{ext}}(u)\phi\dd X,\\
			(2-p)\int y^{1-p}\lvert D\Psi\rvert^2-\int_{\R^2}f_{\mathrm{ext}}'(u)\phi^2\dd X
			&\ge\frac{2-p}{d_p}Q_u(\phi)\ge0 .
		\end{align*}
		By~\cite[Theorem~2.12]{CabreSire2015}, for some unit vector~\begin{math} e \end{math} we have
		\begin{equation*}
			u(X)=v(e\cdot X),\qquad v'>0,\qquad
			(-\Delta_{\R})^{p/2}v=v-v^3 .
		\end{equation*}
		By~\textbf{\cref{lem:2-3}}, the limits of~\begin{math} u(\cdot\pm je) \end{math} as~\begin{math} j\to\infty \end{math}
		are stable constants. Since~\begin{math} v \end{math} is strictly increasing,
		\begin{math} v(-\infty)=-1 \end{math} and~\begin{math} v(+\infty)=1 \end{math}. By~\textbf{\cref{lem:2-4}},
		\begin{math} v(t)=\layer(t-b) \end{math} for some~\begin{math} b\in\R \end{math} and~\begin{math} V_z(R)\le 2\omega_1R=4R \end{math}.
	\end{proof}
	
	\begin{lemma} \label{lem:3-2}
		Assume~\begin{math} 1 \le p < 2 \end{math} and let~\begin{math} u \end{math} be a~bounded
		smooth solution of \begin{math} Au = -W_{0}'(u) \end{math}
		in~\begin{math} \R^{n} \end{math}. Set \begin{math} U = \mathcal{P}u \end{math} and define
		the energy density~\begin{math} e \end{math} and the matrix \begin{math} M \end{math} by
		\begin{equation*}
			e(X) = W_{0}(u(X)) + \frac{d_{p}}{2} \int_{0}^{\infty} y^{1 - p} \lvert DU \rvert^{2} \dd y,
			\qquad M(X) = d_{p} \int_{0}^{\infty} y^{1 - p}D_{X}U \otimes D_{X}U \dd y .
		\end{equation*}
		Then, for~every compactly supported \begin{math} H^{1} \end{math} vector
		field~\begin{math} Y \end{math},
		\begin{equation} \label{eqn:3-3}
			\int_{\R^{n}}(eI - M):D_{X}Y \dd X = 0 .
		\end{equation}
	\end{lemma}
	
	\begin{proof}
		By~\textbf{\cref{lem:2-3,prop:3-1}} and scaling, we have
		\begin{align*}
			\lvert D_{X}U \rvert &\le \lVert Du \rVert_{\infty}, \quad \lvert U_{y} \rvert \le Cy^{p - 1} \qquad (0 < y \le 1),\\
			\lvert DU \rvert &\le \lVert u \rVert_{\infty} \lVert DP_{y} \rVert_{1} \le C/y \qquad (y \ge 1).
		\end{align*}
		In~particular \begin{math} e, M \end{math} are bounded. Let us first carry out the
		integrations over~\begin{math} h < y < T \end{math} only. We use the notation
		\begin{math} e_{h, T}, M_{h, T} \end{math} for the corresponding expressions, keeping
		\begin{math} W_{0}(u) \end{math} in the definition of~\begin{math} e_{h, T} \end{math}.
		Summation in~\begin{math} i \end{math} and the equation for the extension give
		\begin{align*}
			y^{1 - p} \Big[\tfrac{1}{2} \partial_{X_{j}} \lvert DU \rvert^{2}
			-\partial_{X_{i}}(U_{X_{i}}U_{X_{j}}) \Big]
			&= \partial_{y} \big(y^{1 - p}U_{y}U_{X_{j}} \big),\\
			\partial_{X_{i}}(e_{h, T} \delta_{ij} - (M_{h, T})_{ij})
			&= d_{p} \big[y^{1 - p}U_{y}U_{X_{j}} \big]_{h}^{T} + W_{0}'(u)u_{X_{j}}.
		\end{align*}
		The contribution of the upper boundary is~\begin{math} O(T^{-1 - p}) \end{math}. On the
		lower boundary \begin{math} y = h \end{math} we have
		\begin{math} d_{p} h^{1 - p}U_{y} \to W_{0}'(u) \end{math} and
		\begin{math} U_{X_{j}} \to u_{X_{j}} \end{math}. We multiply by~\begin{math} Y \end{math}
		and pass to the limit by dominated convergence, thus proving \eqref{eqn:3-3} for
		smooth~\begin{math} Y \end{math}. An approximation in~\begin{math} H^{1} \end{math}
		suffices for the general case.
	\end{proof}
	
	\section{The sharp lower bound and the one-dimensional upper bound}\label{sec:4}
	
	We begin with two local estimates valid for the whole
	range~\begin{math} 1 \le p < 2 \end{math}. We shall use them to prove~\eqref{eqn:1-7} and,
	in~dimension one, \eqref{eqn:1-6}.
	
	\begin{proposition} \label{prop:4-1}
		Let~\begin{math} N \ge 1 \end{math}, \begin{math} 1 \le p < 2 \end{math}, and suppose
		that~\begin{math} u \end{math} is a~bounded classical solution of~\eqref{eqn:1-1} in the
		whole space, with \begin{math} \mathrm{ind}(u) \le I \end{math} for~some nonnegative
		integer~\begin{math} I \end{math}. Then the following hold.
		\begin{enumerate}[label=\textnormal{(\roman*)},leftmargin=2em]
			\item For~every~\begin{math} 0 < \theta < 1 \end{math} the estimates~\eqref{eqn:4-2}
			and~\eqref{eqn:4-3} hold with constants depending only on~\begin{math} N, p, I \end{math}
			and, in~\eqref{eqn:4-2}, also on~\begin{math} \theta \end{math}. In
			dimension~\begin{math} N = 1 \end{math} we have in addition
			\begin{math} \displaystyle \int_{\R} \lvert u' \rvert \dd X \le 2(2I + 1) \end{math}. \item
			For~\begin{math} 1 < p < 2 \end{math}, \begin{math} 0 < \theta < 1 \end{math} and
			\begin{math} \lvert u(z) \rvert \le \theta \end{math}, we have
			\begin{equation*}
				\min \left\{V_{z}(R), \int_{B_{R}(z)}W_{0}(u) \dd X \right\}
				\ge cR^{N - 1} \qquad \textnormal{for all }R \ge R_{0}.
			\end{equation*}
			Here~\begin{math} c > 0 \end{math} and~\begin{math} R_{0} \end{math} depend only on
			\begin{math} N, p, I, \theta \end{math}. Under the~same assumptions,
			if~\begin{math} N \ge 2 \end{math}, then for~every sufficiently
			large~\begin{math} t \end{math}, with the threshold depending only on
			\begin{math} N, p, I, \theta \end{math}, there is a~point
			\begin{math} X \in B_{2t}(z) \setminus \overline{B}_{t}(z) \end{math}
			such~that~\begin{math} u(X) = 0 \end{math}. \item If~\begin{math} 1 < p < 2 \end{math},
			then~\eqref{eqn:4-6} holds and the constant in~\eqref{eqn:4-6} depends only
			on~\begin{math} N, p, I \end{math}. For~\begin{math} N = 1 \end{math}
			and~\begin{math} 1 < p < 2 \end{math}, we also have
			\begin{equation*}
				\int_{\R}(1 - \lvert u \rvert) \dd X + \E(u; \R) + \E_{\mathrm{ext}}(u; \R) \le C_{p, I}.
			\end{equation*}
		\end{enumerate}
	\end{proposition}
	
	\subsection{Stability in disjoint cylinders and local estimates}\label{subsec:4-1}
	\begin{proof}
		Set~\begin{math} U = P_{y}*u \end{math} and
		\begin{math} \dd \omega = d_{p} y^{1 - p} \dd X \dd y \end{math}. For compactly supported
		Lipschitz functions on the closed upper half-space, define
		\begin{equation*}
			Q_{E}(\Psi) = \int \lvert D \Psi \rvert^{2} \dd \omega -
			\int_{\R^{N}}(1 - 3u^{2})\Psi(X, 0)^{2} \dd X .
		\end{equation*}
		Combining~\eqref{eqn:3-2} and~\eqref{eqn:2-9} with
		\begin{math} k = \mathrm{ind}(u) \end{math}, we obtain
		\begin{equation*}
			Q_{E}(\Psi) \ge Q_{u}(\Psi(\cdot, 0))
			\ge -\sum_{j = 1}^{k} \left\lvert \int \Psi(X, 0)J_{u} \psi_{j}(X) \dd X \right\rvert^{2} .
		\end{equation*}
		We call~\begin{math} B_{L}(x) \end{math} stable in the extension
		if~\begin{math} Q_{E} \ge 0 \end{math} on test~functions supported in
		\begin{math} B_{L}(x) \times [0, \infty) \end{math}. We claim that of
		any~\begin{math} I + 1 \end{math} disjoint balls at~least one has this property. Indeed,
		otherwise each of the corresponding cylinders would admit a~test
		function~\begin{math} \Psi_{i} \end{math} with negative quadratic form. We could
		choose~\begin{math} a \ne 0 \end{math} in such a~way that for
		\begin{math} \Psi = \sum_{i} a_{i}\Psi_{i} \end{math} the~\begin{math} k \le I \end{math}
		integrals above all vanish. As the supports are disjoint we would have
		\begin{math} 0 \le Q_{E}(\Psi) = \sum_{i} a_{i}^{2}Q_{E}(\Psi_{i}) < 0 \end{math}, which
		is impossible.
		
		Let \begin{math} J_{i} = U_{X_{i}} = P_{y}*u_{X_{i}} \end{math}. By~\textbf{\cref{lem:2-3}},
		\begin{equation*}
			\lvert 2u_{X_{i}}(X) - u_{X_{i}}(X + Z) - u_{X_{i}}(X - Z) \rvert
			\le C \min \{1, \lvert Z \rvert^{2}\}.
		\end{equation*}
		Hence we can differentiate~\eqref{eqn:2-1} under the integral to obtain
		\begin{math} A u_{X_{i}} = \partial_{X_{i}}Au = F'(u)u_{X_{i}} \end{math}.
		By~\textbf{\cref{prop:3-1}} applied to~\begin{math} u_{X_{i}} \end{math} and integration by
		parts, \begin{math} Q_{E}(J_{i}, \Phi) = 0 \end{math} for~every Lipschitz test
		function~\begin{math} \Phi \end{math} with compact~support, where
		\begin{math} Q_{E}(\cdot, \cdot) \end{math} is the associated bilinear form. Given
		a~compactly supported Lipschitz cutoff~\begin{math} \eta \end{math}, we choose
		\begin{math} \Phi = J_{i} \eta^{2} \end{math}. The identity
		\begin{math} \lvert D(J_{i} \eta) \rvert^{2} - DJ_{i} \cdot D(J_{i} \eta^{2}) = J_{i}^{2} \lvert D \eta \rvert^{2} \end{math}
		then gives
		\begin{equation} \label{eqn:4-1}
			Q_{u}(u_{X_{i}} \eta(\cdot, 0))
			\le Q_{E}(J_{i} \eta)
			= \int J_{i}^{2} \lvert D \eta \rvert^{2} \dd \omega .
		\end{equation}
		
		\step{Uniform local estimates}
		Unless indicated otherwise, constants in this proof may depend
		on~\begin{math} N, p, I \end{math}. By~\textbf{\cref{lem:2-3}}, the family of solutions of
		index at~most~\begin{math} I \end{math} is compact in
		\begin{math} C^{\infty}_{\mathrm{loc}} \end{math} and does not contain \begin{math} 0 \end{math}.
		Thus, for~every \begin{math} 0 < \theta < 1 \end{math}, there exist
		\begin{math} r_{\theta}, c_{\theta} > 0 \end{math} such~that
		\begin{equation} \label{eqn:4-2}
			\mathbf{1}_{\{\lvert u(X) \rvert \le \theta \}} \le c_{\theta}^{-1}V_{X}(r_{\theta}).
		\end{equation}
		Indeed, if~\eqref{eqn:4-2} were false, we could translate the solutions and
		apply~\textbf{\cref{lem:2-3}} to obtain
		\begin{equation*}
			\lvert u_{j}(0) \rvert \le \theta, \qquad \int_{B_{j}} \lvert Du_{j} \rvert < 1/j, \qquad
			u_{j} \to v \quad \textnormal{in }C^{1}_{\mathrm{loc}} .
		\end{equation*}
		Then~\begin{math} Dv = 0 \end{math} and~\begin{math} \lvert v(0) \rvert < 1 \end{math}, so
		\begin{math} v \equiv 0 \end{math}. This contradicts
		\begin{math} \mathrm{ind}(v) \le I \end{math}.
		
		Recall that~\begin{math} q = p + 1 \end{math}.
		Set~\begin{math} h = \lvert Du \rvert \end{math} and
		\begin{math} Z = \{X \in \R^{N}:u(X) = 0\} \end{math}. We claim that
		\begin{equation} \label{eqn:4-3}
			1 - \lvert u(X) \rvert \le C(1 + \dist (X, Z))^{-p}, \qquad
			h(X) \le C(1 + \dist (X, Z))^{-q}.
		\end{equation}
		Suppose first that~\begin{math} v \ge 0 \end{math} is an entire solution of index
		at~most~\begin{math} I \end{math}. By~\textbf{\cref{lem:2-3}}, a~sequence of translates
		converges to a~solution~\begin{math} v_{0} \end{math} satisfying
		\begin{math} v_{0}(0) = \min v_{0} = \inf v = :a \end{math}. At the minimum, we have
		\begin{equation*}
			0 \le a - a^{3} = Av_{0}(0) = \int_{\R^{N}}(a - v_{0}(Y))K_{N}(Y) \dd Y \le 0 .
		\end{equation*}
		It follows that \begin{math} v_{0} \equiv a = 1 \end{math} since~\begin{math} 0 \end{math}
		has infinite index. Hence \begin{math} v \equiv 1 \end{math}. Consequently,
		\begin{math} u > 0 \end{math} in~\begin{math} B_{r_{0}}(X) \end{math}
		implies~\begin{math} u(X) \ge 9/10 \end{math} for~some
		fixed~\begin{math} r_{0} \ge 1 \end{math}. Otherwise, we could take a~sequence of such
		balls with radii tending to~infinity. Translating their centers to the~origin would give
		a~nonnegative limit whose value there is at~most~\begin{math} 9/10 \end{math}.
		
		It is enough by symmetry to consider~\begin{math} u(X) > 0 \end{math}. Write
		\begin{math} r = \dist (X, Z) > 2r_{0} \end{math}. There is nothing to prove if
		\begin{math} Z = \varnothing \end{math}, since then~\begin{math} u \equiv 1 \end{math}
		and~\begin{math} r = \infty \end{math}. In the other case the
		function~\begin{math} v = 1 - u \end{math} satisfies
		\begin{math} 0 \le v \le 1/10 \end{math} in~\begin{math} B_{r/2}(X) \end{math}.
		In~particular we have there \begin{math} -v + 3v^{2} - v^{3} \le 0 \end{math} and
		\begin{math} h_{c} = h \mathbf{1}_{\{\lvert u \rvert < \sqrt{2/3}\}} = 0 \end{math}. We now
		use~\eqref{eqn:2-5} and~\eqref{eqn:2-7} together with the estimates on the kernels
		in~\textbf{\cref{lem:2-1}} and~\eqref{eqn:2-6} to deduce
		\begin{align*}
			v(X) + h(X) &\le \big[G_{1}*(-v + 3v^{2} - v^{3} + 2h_{c}) \big](X)\\
			&\le C \int_{\lvert Y \rvert \ge r/2}G_{1}(Y) \dd Y \le Cr^{-p}.
		\end{align*}
		Suppose now that~\begin{math} r > 4r_{0} \end{math}. The estimate just proved
		bounds~\begin{math} v \end{math} and~\begin{math} h \end{math}
		by~\begin{math} Cr^{-p} \end{math} everywhere in~\begin{math} B_{r/2}(X) \end{math}. In
		the formula \begin{math} Du = G_{2}*D(3u - u^{3}) \end{math} we integrate by parts in the
		complement of this ball. Recalling that~\begin{math} 2p \ge q \end{math}, we find
		\begin{align*}
			h(X) &\le 3 \lVert G_{2} \rVert_{1} \sup_{B_{r/2}(X)}(1 - u^{2})h
			+C \left(r^{N - 1}r^{-N - p} + \int_{r/2}^{\infty} t^{-p - 2} \dd t \right)\\
			&\le C(r^{-2p} + r^{-q}) \le C'r^{-q}.
		\end{align*}
		For bounded~\begin{math} r \end{math}, the conclusion follows
		from~\textbf{\cref{lem:2-3}}.
		
		\subsection{The one-dimensional case}\label{subsec:4-2}
		If \begin{math} \lvert u(z) \rvert \le \theta \end{math}, the uniform bound
		on~\begin{math} u' \end{math} gives a~radius~\begin{math} r > 0 \end{math} such~that
		\begin{math} \lvert u \rvert \le (1 + \theta)/2 \end{math} on
		\begin{math} (z - r, z + r) \end{math}. The resulting lower~bound for the potential
		energy, together with~\eqref{eqn:4-2}, proves (ii) for~\begin{math} N = 1 \end{math}.
		
		In estimating \begin{math} \displaystyle \int_{\R} \lvert u' \rvert \end{math} we may
		suppose~\begin{math} u \end{math} to be nonconstant.
		Put~\begin{math} V = U_{x} \end{math}.
		\claim{In the open upper half-plane~\(V\) has at most~\begin{math} I + 1 \end{math} nodal domains.} We follow the argument of Frank and
		Lenzmann~\cite{FL2013} for the nodal domains of the extension and the counting argument
		of~\cite[\S\S2--4]{HJM}. Here we have to cut off at~infinity, as we do not know a~priori
		that \begin{math} u' \in L^{1}(\R) \end{math}. We recall from~\eqref{eqn:4-1} and its
		proof that \begin{math} Q_{E}(V, \Phi) = 0 \end{math} for~all compactly supported
		Lipschitz test~functions. Also \begin{math} V \end{math} is bounded and locally Lipschitz
		up~to~\begin{math} y = 0 \end{math}, as~follows by applying~\textbf{\cref{prop:3-1}}
		to~\begin{math} u' \end{math}. On each component~\begin{math} \Omega_{i} \end{math} of
		\begin{math} \{V \ne 0, \ y > 0\} \end{math} put
		\begin{math} V_{i} = V \mathbf{1}_{\Omega_{i}} \end{math} and extend it to the boundary by
		continuity. A~segment which leaves the component must pass through a~zero. The function so
		defined is thus locally Lipschitz and its weak derivative is
		\begin{math} \mathbf{1}_{\Omega_{i}}DV \end{math} almost~everywhere. For
		\begin{math} r = (x^{2} + y^{2})^{1/2} \end{math} and~\begin{math} R > 1 \end{math} put
		\begin{math} \chi_{R} = \min \{1, (\log (R^{2}/r))_{+}/\log R\} \end{math}. We can use
		\begin{math} \chi_{R}^{2}V_{i} \end{math} as a~test function and obtain,
		for~\begin{math} 1 \le p < 2 \end{math},
		\begin{align*}
			Q_{E}(\chi_{R}V_{i}) &= \int V_{i}^{2} \lvert D \chi_{R} \rvert^{2} \dd \omega \\
			&\le \frac{C}{(\log R)^{2}} \int_{0}^{\pi}(\sin \varphi)^{1 - p} \dd \varphi
			\int_{R}^{R^{2}}r^{-p} \dd r \le \frac{C'}{\log R} \longrightarrow 0.
		\end{align*}
		There are no cross terms between different indices \begin{math} i \end{math}, even on the
		boundary. Indeed, about any boundary point where the trace is nonzero there is a
		neighborhood in the half-plane on which the sign is constant.
		
		Suppose now that~\begin{math} V \end{math} has at~least~\begin{math} I + 2 \end{math}
		nodal domains. Take a~vector with~\begin{math} \lvert a \rvert = 1 \end{math}
		in~\begin{math} \R^{I + 1} \end{math} in such a~way that
		\begin{math} W = \sum_{i = 1}^{I + 1}a_{i}V_{i} \end{math} satisfies the orthogonality
		conditions \begin{math} \int W(x, 0)J_{u} \psi_{j}(x) \dd x = 0 \end{math}
		for~\begin{math} 1 \le j \le k \end{math}. For
		\begin{math} \Phi \in C_{c}^{\infty}(\R \times (0, \infty)) \end{math}
		and~\begin{math} \tau \in \R \end{math} we have, since the trace
		of~\begin{math} \Phi \end{math} vanishes and
		\begin{math} J_{u} \psi_{j} \in L^{1} \end{math},
		\begin{align*}
			Q_{E}(\chi_{R}W + \tau \Phi) &\ge
			-\sum_{j = 1}^{k} \left\lvert \int (\chi_{R} W)(x, 0)J_{u} \psi_{j}(x) \dd x \right\rvert^{2} = -o(1),\\
			Q_{E}(\chi_{R} W) &= \sum_{i} a_{i}^{2}Q_{E}(\chi_{R} V_{i}) \longrightarrow 0 .
		\end{align*}
		Letting \begin{math} R \to \infty \end{math} gives
		\begin{math} 2 \tau Q_{E}(W, \Phi) + \tau^{2} Q_{E}(\Phi) \ge 0 \end{math}
		for~every~\begin{math} \tau \end{math}. It follows that
		\begin{math} Q_{E}(W, \Phi) = 0 \end{math}, or equivalently,
		\begin{math} \Div (y^{1 - p}DW) = 0 \end{math} in the open half-plane.
		Since~\begin{math} W \end{math} vanishes on the omitted component, interior analytic
		regularity for elliptic equations implies~\begin{math} W \equiv 0 \end{math},
		contradicting \begin{math} \lvert a \rvert = 1 \end{math}. This proves~\textbf{Claim~I}.
		
		\claim{The function~\(u'\) changes sign at most~\(2I\) times on~\(\R\).}
		Otherwise, we could choose~\begin{math} 2I + 2 \end{math} points in increasing order at
		which the values of~\begin{math} u' \end{math} are nonzero and alternate in sign. By
		continuity, each~point lies in the closure of exactly one nodal domain
		of~\begin{math} V \end{math}. Grouping the points by component gives a monochromatic
		noncrossing partition, as~in the proof of~\cite[Theorem 4.1]{HJM}, because arcs in
		distinct components cannot cross in the upper half-plane. By~\cite[Lemma 3.5]{HJM}, this
		partition has at~least~\begin{math} I + 2 \end{math} blocks, contradicting
		\textbf{Claim~I}. This proves~\textbf{Claim~II}. For~any finite ordered partition of
		a~bounded interval, discard the zero increments and group consecutive increments of
		the~same sign. By the mean~value theorem, there are at~most~\begin{math} 2I + 1 \end{math}
		groups, each contributing at~most two to the variation. Taking the supremum over
		partitions and intervals gives, for~all~\begin{math} 1 \le p < 2 \end{math},
		\begin{equation} \label{eqn:4-4}
			\int_{\R} \lvert u' \rvert \le 2(2I + 1).
		\end{equation}
		
		\subsection{Local energy estimates and zeros in annuli}\label{subsec:4-3}
		Let~\begin{math} N \ge 1 \end{math} and~\begin{math} 1 \le p < 2 \end{math}. Recall the
		energy density~\begin{math} e \end{math} from~\textbf{\cref{lem:3-2}} and set
		\begin{align*}
			\Gamma(X) &= \int_{\R^{N}} \lvert \delta_{H}u(X) \rvert^{2}K(H) \dd H, \quad
			z_{u} = 1 - u^{2}, \quad f = \mathbf{1}_{\{\lvert u \rvert \le 1/\sqrt{2}\}} + \Gamma .
		\end{align*}
		We have \begin{math} A(u^{2}) = 2uAu - \Gamma \end{math} and
		\begin{math} 0 \le z_{u} \le 1 \end{math}. Applying~\eqref{eqn:2-5} with the continuous
		right-hand side \begin{math} (A + 1)z_{u} \end{math} and using the positivity
		of~\begin{math} G_{1} \end{math}, we obtain
		\begin{equation} \label{eqn:4-5}
			Az_{u} = \Gamma - 2u^{2}z_{u}, \qquad (A + 1)z_{u} \le f, \qquad
			0 \le z_{u} \le G_{1}*f .
		\end{equation}
		
		Assume now that~\begin{math} 1 < p < 2 \end{math} and set
		\begin{equation*}
			\mathcal{C} = \{\lvert u \rvert < \sqrt{2/3}\}, \qquad h_{c} = h \mathbf{1}_{\mathcal{C}},
			\qquad L_{0}(H) = \frac{\lvert H \rvert^{2 - N - p}}{1 + \lvert H \rvert}, \qquad L_{T} = L_{0} \mathbf{1}_{B_{T}}.
		\end{equation*}
		We claim that
		\begin{equation} \label{eqn:4-6}
			h + e + z_{u} + \Gamma \le C L_{T}*h_{c} + CT^{-p}
			\qquad (1 \le T \le \infty).
		\end{equation}
		By~\textbf{\cref{lem:2-1}}, \begin{math} G_{1} \le C L_{0} \end{math}.
		Since~\begin{math} L_{0} \end{math} is decreasing
		in~\begin{math} \lvert H \rvert \end{math} and
		\begin{math} \max \{\lvert H \rvert, \lvert Z - H \rvert \} \ge \lvert Z \rvert/2 \end{math},
		we have
		\begin{align*}
			\lVert L_{0} \rVert_{1} &\le C \left(\int_{0}^{1} r^{1 - p} \dd r + \int_{1}^{\infty} r^{-p} \dd r \right) < \infty,\\
			(L_{0}*L_{0})(Z) &\le 2 \lVert L_{0} \rVert_{1}L_{0}(Z/2) \le C L_{0}(Z).
		\end{align*}
		Let \begin{math} r = T/3 \ge \max (1, r_{1/\sqrt{2}}) \end{math}.
		Since~\begin{math} h_{c} \end{math} and~\begin{math} f \end{math} are bounded and
		\begin{math} \int_{\lvert H \rvert > r}(K + G_{1}) \dd H \le C r^{-p} \end{math}, it
		follows from~\eqref{eqn:2-7} and~\eqref{eqn:4-5} that
		\begin{align*}
			h &\le C L_{r}*h_{c} + Cr^{-p}, \qquad z_{u} \le C L_{r}*f + Cr^{-p}.
		\end{align*}
		For~\begin{math} \lvert H \rvert < r \end{math}, we use
		\begin{math} \lvert \delta_{H}u \rvert^{2} \le C \min (1, \lvert H \rvert) \lvert H \rvert \int_{0}^{1} h(X + tH) \dd t \end{math}.
		The change of variables \begin{math} Z = tH \end{math} gives
		\begin{align*}
			\Gamma(X) &\le Cr^{-p}
			+C \int_{\lvert Z \rvert < r} \lvert Z \rvert^{1 - N - p}h(X + Z)
			\int_{0}^{1}t^{p - 1} \min (1, \lvert Z \rvert/t) \dd t \dd Z\\
			&\le Cr^{-p} + C(L_{r}*h)(X) \int_{0}^{1}t^{p - 2} \dd t .
		\end{align*}
		By~\eqref{eqn:4-2},
		\begin{math} \mathbf{1}_{\{\lvert u \rvert \le 1/\sqrt{2}\}} \le C \mathbf{1}_{B_{r_{1/\sqrt{2}}}}*h \le C L_{r}*h \end{math}.
		It follows that
		\begin{align*}
			f &\le C L_{r}*L_{r}*h_{c} + Cr^{-p},\\
			z_{u} &\le C L_{r}*L_{r}*L_{r}*h_{c} + Cr^{-p}.
		\end{align*}
		The support condition and the preceding convolution bound give
		\begin{math} L_{r}^{*j} \le C L_{T} \end{math} for~\begin{math} 1 \le j \le 3 \end{math}.
		Combining this with the estimate \begin{math} e \le z_{u}^{2}/4 + C \Gamma \end{math}
		from~\textbf{\cref{lem:3-1}} proves~\eqref{eqn:4-6}. For
		bounded~\begin{math} T \end{math}, we increase~\begin{math} C \end{math} if~necessary.
		Using \begin{math} 1 - \lvert u \rvert \le 1 - u^{2} \end{math}, the symmetry of the double
		integral in~\eqref{eqn:1-4} and the definition \eqref{eqn:1-5}, we deduce
		from~\eqref{eqn:4-6} with~\begin{math} T = \infty \end{math} that
		\begin{align*}
			&\int_{B_{R}(z)}(1 - \lvert u \rvert) \dd X + \E(u; B_{R}(z)) + \E_{\mathrm{ext}}(u; B_{R}(z))\\
			& \quad \le C \int_{B_{R}(z)} \big(1 - u^{2} + \Gamma + e \big) \dd X\\
			& \quad \le C \int_{\R^{N}}L_{0}(H) \int_{B_{R}(z - H)}h(X) \dd X \dd H
			\le C \lVert L_{0} \rVert_{1} \sup_{x \in \R^{N}}V_{x}(R).
		\end{align*}
		When~\begin{math} N = 1 \end{math}, assertion (iii) follows from~\eqref{eqn:4-4} by
		monotone convergence on letting \begin{math} R \to \infty \end{math}.
		
		\claim{Let~\( 1 < p < 2 \), \( N \ge 2 \) and \( \lvert u(z)\rvert \le \theta \). Then for all
			sufficiently large~\begin{math} t \end{math} there is in
			\begin{math} B_{2t}(z) \setminus \overline{B}_{t}(z) \end{math} at~least one zero
			of~\begin{math} u \end{math}.} We fix~\begin{math} z \end{math} such~that
		\begin{math} \lvert u(z) \rvert \le \theta \end{math}. In any
		dimension~\begin{math} N \ge 1 \end{math} put
		\begin{math} r = (\lvert X - z \rvert^{2} + y^{2})^{1/2} \end{math},
		\begin{math} P(t) = \int_{B_{t}(z)}W_{0}(u) \end{math} and
		\begin{math} J(t) = \frac{1}{2} \int_{r < t} \lvert DU \rvert^{2} \dd \omega + P(t) \end{math}.
		We recall the identity at the end of the proof of~\cite[Proposition~3.2]{CabreCinti},
		valid for~\begin{math} 1 \le p < 2 \end{math}. We shall need the endpoint as~well. In the
		notation used there we have~\begin{math} 2s = p \end{math}, the coefficient in the
		conormal derivative is~\begin{math} d_{p} \end{math},
		and~\begin{math} G = W_{0} \end{math} on~\begin{math} [-1, 1] \end{math}. Indeed, we can
		extend~\begin{math} W_{0} \end{math} smoothly as a~nonnegative function, constant off
		\begin{math} [-2, 2] \end{math} and unchanged in a neighborhood
		of~\begin{math} [-1, 1] \end{math}. The negative of its derivative is then of class
		\begin{math} C^{1, 1/2} \end{math}, and by~\textbf{\cref{prop:3-1}} the bounded Poisson
		extension satisfies the boundary equation of that paper. After translation of the center
		the identity reads
		\begin{equation} \label{eqn:4-7}
			(t^{p - N}J(t))'
			= p \, t^{p - N - 1}P(t) + d_{p} t^{p - N}
			\int_{r = t, \, y > 0} y^{1 - p} \lvert \partial_{r}U \rvert^{2} \dd \HH^{N} .
		\end{equation}
		We return to the case~\begin{math} N \ge 2 \end{math}
		and~\begin{math} 1 < p < 2 \end{math}. By the uniform bound on the gradient we have
		\begin{math} \lvert u \rvert \le (1 + \theta)/2 \end{math} in a~ball of fixed radius
		about~\begin{math} z \end{math}, whence
		\begin{math} t^{p - N}J(t) \ge J(1) \ge c_{\theta} \end{math}
		for~\begin{math} t \ge 1 \end{math}. On integrating~\eqref{eqn:4-6}
		over~\begin{math} B_{t}(z) \end{math} and taking~\begin{math} T = bt \end{math}
		with~\begin{math} b \ge 1 \end{math}, we find
		\begin{align} \label{eqn:4-8}
			\begin{split}
				J(t) + V_{z}(t) &\le C \int_{B_{(1 + b)t}(z) \cap \mathcal{C}}h
				+C b^{-p}t^{N - p}\\
				&\le C \min \{V_{z}((1 + b)t), P((1 + b)t)\} + C b^{-p}t^{N - p}.
			\end{split}
		\end{align}
		The second~inequality uses \begin{math} h \le C \end{math} and
		\begin{math} W_{0}(u) \ge 1/36 \end{math} on~\begin{math} \mathcal{C} \end{math}.
		Choose~\begin{math} b \end{math} so~that \begin{math} Cb^{-p} \le c_{\theta}/2 \end{math}.
		Rescaling \begin{math} t \end{math}, we obtain
		\begin{math} \min \{V_{z}(t), P(t)\} \ge c'_{\theta} t^{N - p} \end{math}
		for~\begin{math} t \ge t_{0} \end{math}. Integrating~\eqref{eqn:4-7}
		from~\begin{math} t_{0} \end{math} to~\begin{math} t \end{math} now yields
		\begin{equation*}
			t^{p - N}J(t) \ge p \int_{t_{0}}^{t} r^{p - N - 1}P(r) \dd r
			\ge c \log (t/t_{0}) \qquad \textnormal{for all }t \ge t_{0},
		\end{equation*}
		with constants depending only on \begin{math} N, p, I, \theta \end{math}.
		
		Suppose that the annulus \begin{math} B_{2t}(z) \setminus \overline{B}_{t}(z) \end{math}
		contains no zero. Then, on
		\begin{math} A_{t} = \{5t/4 \le \lvert X - z \rvert \le 7t/4\} \end{math}, we have
		\begin{math} \dist (X, \{u = 0\}) \ge t/4 \end{math}. By~\eqref{eqn:4-3},
		\begin{math} h_{c} \end{math} vanishes on~\begin{math} B_{t/8}(X) \end{math} for~all
		sufficiently large~\begin{math} t \end{math}. Applying~\eqref{eqn:4-6}
		with~\begin{math} T = t/8 \end{math} gives \begin{math} e(X) \le Ct^{-p} \end{math}
		on~\begin{math} A_{t} \end{math}. For the stress tensor
		\begin{math} \mathcal{T} = e \, {\mathrm{Id}} - M \end{math} of~\textbf{\cref{lem:3-2}}, we
		have \begin{math} 0 \le \tr M \le 2(e - W_{0}(u)) \end{math}
		and~\begin{math} M \ge 0 \end{math}. Consequently,
		\begin{equation*}
			\lvert \mathcal{T} \rvert \le Ce, \qquad \tr \mathcal{T}
			\ge (N - 2)e + 2W_{0}(u) \ge N W_{0}(u).
		\end{equation*}
		Choose a~smooth cutoff~\begin{math} \chi \ge 0 \end{math} equal
		to~\begin{math} 1 \end{math} on~\begin{math} [0, 5/4] \end{math} and
		to~\begin{math} 0 \end{math} on~\begin{math} [7/4, \infty) \end{math}.
		Applying~\eqref{eqn:3-3} with
		\begin{math} Y = (X - z) \chi(\lvert X - z \rvert/t) \end{math} gives
		\begin{equation*}
			N P(t) \le \int \chi \tr \mathcal{T}
			= -\int_{A_{t}} \frac{\lvert X - z \rvert}{t} \chi'(\lvert X - z \rvert/t)
			\mathcal{T}[\widehat{X - z}, \widehat{X - z}]
			\le C \int_{A_{t}} e \le Ct^{N - p}.
		\end{equation*}
		On the other hand \eqref{eqn:4-8}, applied with~\begin{math} b = 1 \end{math}, gives
		\begin{math} J(t/2) \le C P(t) + Ct^{N - p} \le C't^{N - p} \end{math}. For sufficiently
		large~\begin{math} t \end{math} this is incompatible with the logarithmic lower~bound.
		This proves~\textbf{Claim~III}.
		
		\subsection{The lower bound in dimensions two and above}\label{subsec:4-4}
		\claim{Let~\(1 < p < 2\), \(N \ge 2\) and~\(u(x) = 0\), and assume stability in
			the extension in~\begin{math} B_{L}(x) \end{math}. Then for~all sufficiently
			large~\begin{math} L \end{math} we have
			\begin{equation*}
				V_{x}(L/2) \ge cL^{N - 1}, \qquad
				\int_{B_{L}(x)} W_{0}(u) \ge cL^{N - 1}.
		\end{equation*}}
		Taking~\eqref{eqn:4-8} with~\begin{math} t = L/2 \end{math}
		and~\begin{math} b = 1 \end{math}, we see that
		\begin{equation*}
			V_{x}(L/2) \le C \int_{B_{L}(x)} W_{0}(u) \dd X + CL^{N - p}.
		\end{equation*}
		It remains, in view of~\begin{math} N - p < N - 1 \end{math}, to prove the first
		inequality. Write~\begin{math} m = N - 1 \end{math}. As we saw in the proof
		of~\textbf{Claim~III}, \begin{math} V_{x}(t) \ge c_{0} t^{N - p} \end{math}
		for~all~\begin{math} t \ge t_{*} \end{math}. Fix~\begin{math} b \ge 1 \end{math}
		in~\eqref{eqn:4-8} large~enough that \begin{math} Cb^{-p} \le c_{0}/2 \end{math} and
		put~\begin{math} A = 16(1 + b) \end{math}. We take for~\begin{math} \rho \end{math}
		a~point of minimum of \begin{math} r^{-m}V_{x}(r) \end{math}
		in~\begin{math} [t_{*}, L/2] \end{math}. In case \begin{math} \rho \le At_{*} \end{math}
		we already have \begin{math} \rho^{-m}V_{x}(\rho) \ge c_{0}(At_{*})^{1 - p} \end{math}. We
		may thus consider the other case and put~\begin{math} t = \rho/A \end{math}
		and~\begin{math} M = V_{x}(t) \end{math}. By the choice of the minimum and the inclusion
		of the balls we have
		\begin{equation*}
			M \le V_{x}(\rho) \le A^{m}M, \qquad
			\frac{V_{x}(L/2)}{(L/2)^{m}} \ge \frac{V_{x}(\rho)}{\rho^{m}} \ge \frac{M}{A^{m}t^{m}}.
		\end{equation*}
		It remains to show that~\begin{math} M \ge ct^{m} \end{math}. Write
		\begin{math} \ell = (1 + b)t \end{math}, \begin{math} B_{r} = B_{r}(x) \end{math} and
		\begin{math} E = B_{\ell} \cap \mathcal{C} \end{math}. By~\eqref{eqn:4-8}
		and~\eqref{eqn:4-2}, for~all sufficiently large~\begin{math} t_{*} \end{math}, we have
		\begin{equation*}
			\int_{E} h \ge c_{1} M, \qquad
			\lvert E \rvert \le C \int_{B_{\ell}} V_{X}(r_{\sqrt{2/3}}) \dd X
			\le C' V_{x}(2 \ell) \le C'' M .
		\end{equation*}
		Set~\begin{math} G = \lvert D_{X}U \rvert \end{math} and define
		\begin{math} \nu = D_{X}U/G \end{math} on~\begin{math} \{G > 0\} \end{math}. There we have
		\begin{math} \sum_{i} \lvert DJ_{i} \rvert^{2} - \lvert DG \rvert^{2} = G^{2} \lvert D \nu \rvert^{2} \end{math}.
		The derivatives on the left vanish almost~everywhere on~\begin{math} \{G = 0\} \end{math},
		where we define the right-hand side to be zero. Choose
		a~cutoff~\begin{math} \eta \end{math} supported in
		\begin{math} B_{4 \ell} \times [0, 4 \ell) \end{math}, equal to~\begin{math} 1 \end{math}
		on \begin{math} B_{2 \ell} \times [0, 2 \ell] \end{math} and satisfying
		\begin{math} \lvert D \eta \rvert \le C/\ell \end{math}. Since
		\begin{math} 16 \ell = \rho \le L/2 \end{math}, we may use stability together
		with~\eqref{eqn:4-1} and~\eqref{eqn:4-6} with~\begin{math} T = 4 \ell \end{math} to obtain
		\begin{align}\label{eqn:4-9}
			\begin{split}
				\int_{B_{2 \ell} \times (0, 1)}G^{2} \lvert D_{X} \nu \rvert^{2} \dd \omega
				&\le \sum_{i} Q_{E}(J_{i} \eta) - Q_{E}(G \eta)
				\le \int G^{2} \lvert D \eta \rvert^{2} \dd \omega \\
				&\le C \ell^{-2} \int_{B_{4 \ell}}e
				\le C \ell^{-2} \big(V_{x}(8 \ell) + \ell^{N - p} \big)\\
				&\le C't^{-2}M .
			\end{split}
		\end{align}
		For~\begin{math} 0 < y \le 1 \end{math} we use the bound on the Hessian and the fact
		that~\begin{math} p > 1 \end{math} to get
		\begin{align*}
			\lvert G(X, y) - h(X) \rvert &\le Cy \int \lvert Z \rvert P_{1}(Z) \dd Z \le Cy,\\
			\int_{B_{2 \ell}}G(\cdot, y) &\le V_{x}(4 \ell)
			+C \ell^{N} \int_{\lvert H \rvert > 2 \ell}P_{y}(H) \dd H
			\le CM + C \ell^{N - p} \le C'M .
		\end{align*}
		We may therefore fix~\begin{math} a \in (0, 1) \end{math} so small that
		\begin{math} \int_{E} G(\cdot, y) \ge c_{1} M - CaM \ge c_{1} M/2 \end{math}
		whenever~\begin{math} 0 < y < a \end{math}. Taking the weighted average in~\eqref{eqn:4-9}
		over~\begin{math} (0, a) \end{math} with respect to
		\begin{math} d_{p}y^{1 - p} \end{math}, we can choose a~height~\begin{math} y \end{math}
		in this interval for which
		\begin{equation*}
			\int_{B_{2 \ell}}G^{2} \lvert D_{X} \nu \rvert^{2} \le Ct^{-2}M .
		\end{equation*}
		
		Fix this \begin{math} y \end{math} and choose \begin{math} 0 \le \chi \le 1 \end{math} in
		\begin{math} C_{c}^{\infty}(B_{2 \ell}) \end{math} with~\begin{math} \chi = 1 \end{math}
		on~\begin{math} B_{\ell} \end{math} and
		\begin{math} \lvert D \chi \rvert \le C/t \end{math}. For~each regular level set
		\begin{math} M_{v} = \{U(\cdot, y) = v\} \end{math}, the divergence theorem gives
		\begin{align*}
			\int_{M_{v} \cap B_{\ell}}G^{2} \dd \HH^{m}
			&\le \int_{\{U < v\}}\Div_{X}(\chi G D_{X}U) \dd X\\
			&\le C \int_{B_{2 \ell}}(G^{2}/t + G \lvert D_{X}^{2}U \rvert) \dd X \le CM .
		\end{align*}
		The vector field~\begin{math} G D_{X}U \end{math} is~\begin{math} C^{1} \end{math} even
		where~\begin{math} G = 0 \end{math}. Set~\begin{math} r = m/(m - 1) \end{math}
		for~\begin{math} m > 1 \end{math} and~\begin{math} r = \infty \end{math}
		for~\begin{math} m = 1 \end{math}. We use the inequality
		\begin{equation*}
			\lVert f \rVert_{L^{r}(M_{v})} \le C \int_{M_{v}}(\lvert \nabla_{M_{v}}f \rvert + \lvert H \rvert f) \dd \HH^{m},
			\qquad f = \chi G^{2} ,
		\end{equation*}
		where~\begin{math} H \end{math} denotes the mean~curvature
		of~\begin{math} M_{v} \end{math}. For~\begin{math} m > 1 \end{math}, this is the
		Michael--Simon inequality~\cite{MichaelSimon1973}. For~\begin{math} m = 1 \end{math}, we
		integrate \begin{math} \lvert \nabla_{M_{v}}f \rvert \end{math} on each noncompact
		component starting from a~point outside the support of the function. On a~closed
		component~\begin{math} \gamma \end{math}, the turning theorem gives
		\begin{equation*}
			\max_{\gamma} f \le \min_{\gamma} f + \int_{\gamma} \lvert \nabla_{\gamma} f \rvert
			\le \frac{1}{2 \pi} \int_{\gamma} \lvert H \rvert f + \int_{\gamma} \lvert \nabla_{\gamma} f \rvert .
		\end{equation*}
		Since~\begin{math} G \le C \end{math}, H\"older's inequality with exponents
		\begin{math} r, m \end{math} yields
		\begin{align*}
			\int_{M_{v} \cap B_{\ell}}G^{4} \dd \HH^{m}
			&\le \lVert f \rVert_{L^{r}(M_{v})}
			\left(\int_{M_{v} \cap B_{\ell}}G^{2m} \dd \HH^{m} \right)^{1/m}\\
			&\le CM^{1/m} \int_{M_{v} \cap B_{2 \ell}}
			G^{2}(t^{-1} + \lvert D_{X} \nu \rvert) \dd \HH^{m} .
		\end{align*}
		Here we have used
		\begin{math} \lvert H \rvert \le \sqrt{m} \, \lvert D_{X} \nu \rvert \end{math} and,
		for~every unit~tangent vector~\begin{math} \tau \end{math}, the identity
		\begin{math} \partial_{\tau} G = \nu \cdot D_{X}^{2}U \, \tau = G \tau \cdot D_{\nu} \nu \end{math}.
		Integrating in~\begin{math} v \end{math} and applying Sard's theorem and the coarea
		formula, we obtain
		\begin{align*}
			cM \le \frac{(\int_{E} G)^{5}}{\lvert E \rvert^{4}}
			&\le \int_{B_{\ell}}G^{5}
			\le CM^{1/m} \int_{B_{2 \ell}}G^{3}(t^{-1} + \lvert D_{X} \nu \rvert)\\
			&\le CM^{1/m} \left(\frac{M}{t} +
			\left(\int_{B_{2 \ell}}G^{4} \right)^{1/2}
			\left(\int_{B_{2 \ell}}G^{2} \lvert D_{X} \nu \rvert^{2} \right)^{1/2} \right)
			\le C' \frac{M^{1 + 1/m}}{t} .
		\end{align*}
		Thus \begin{math} M \ge ct^{m} \end{math}, which proves~\textbf{Claim~IV}.
		
		To prove (ii) for~\begin{math} N \ge 2 \end{math}, let
		\begin{math} j = 0, \ldots, I \end{math} and set
		\begin{math} t_{j} = 4^{-j - 1}R \end{math}. By~\textbf{Claim~III}, for~all sufficiently
		large~\begin{math} R \end{math} there is a~point~\begin{math} x_{j} \end{math} such~that
		\begin{equation*}
			u(x_{j}) = 0, \qquad t_{j} < \lvert x_{j} - z \rvert < 2t_{j}.
		\end{equation*}
		Every \begin{math} X \in B_{t_{j}/8}(x_{j}) \end{math} satisfies
		\begin{math} 7t_{j}/8 < \lvert X - z \rvert < 17t_{j}/8 \end{math}. Since
		\begin{math} 17t_{j + 1}/8 < 7t_{j}/8 \end{math}, the~\begin{math} I + 1 \end{math} balls
		are pairwise disjoint and lie in~\begin{math} B_{R}(z) \end{math}. At~least one of them is
		stable in the extension. Applying~\textbf{Claim~IV} to this ball with
		\begin{math} L = t_{j}/8 \ge 4^{-I - 1}R/8 \end{math} gives
		\begin{equation*}
			\min \left\{V_{z}(R), \int_{B_{R}(z)} W_{0}(u) \dd X \right\}
			\ge cL^{N - 1} \ge c \left(\frac{4^{-I - 1}}{8} \right)^{N - 1}R^{N - 1}.
		\end{equation*}
		This completes the proof of the proposition.
	\end{proof}
	
	\section{Local estimates and comparison with a one-dimensional solution}\label{sec:5}
	Throughout~\textbf{Sections~\ref{sec:5}--\ref{sec:12}}, we assume
	that~\begin{math} N \ge 2 \end{math}. The constants may depend on the fixed
	solution~\begin{math} u \end{math}. They remain unchanged if we apply the~same rigid motion
	to~\begin{math} u \end{math} and to the center of the weight~\begin{math} k_{0} \end{math}.
	
	\subsection{The direction of the gradient and the total variation}\label{subsec:5-1}
	\begin{definition} \label{def:5-1}
		We use the following notation for a~bounded entire solution~\begin{math} v \end{math} of
		Morse~index at~most~\begin{math} I \end{math}. Unless a~sequence of solutions is under
		consideration, we take~\begin{math} v \end{math} to be either~\begin{math} u \end{math}
		itself or a~function obtained from~\begin{math} u \end{math} by a~rigid motion. We put
		\begin{math} A_{n} = (-\Delta_{\R^{n}})^{p/2} \end{math}
		and~\begin{math} Q = Q_{v} \end{math}, with the convention in~\eqref{eqn:2-9}
		that~\begin{math} C_{v} = 0 \end{math} if~\begin{math} v \end{math} is stable. Recall
		from~\textbf{\cref{lem:2-3}} that~\begin{math} \lvert v \rvert \le 1 \end{math} and that
		the derivatives of~\begin{math} v \end{math} of every order are bounded.
		
		Given~\begin{math} b > 0 \end{math}, we put
		\begin{align*}
			w = Dv, \qquad g = \lvert w \rvert, \qquad \nu = g \dd X, \qquad V_{x}(r) = \nu(B_{r}(x)),\\
			Z = \{v = 0\}, \qquad S = Z \cap \{g > 0\}, \qquad S_{b} = Z \cap \{g \ge b\}.
		\end{align*}
		At points where~\begin{math} g(X) > 0 \end{math}, we orient the level set by the
		unit~vector~\begin{math} \mathbf{n}(X) \end{math} given by
		\begin{math} \mathbf{n}(X) = w(X)/g(X) \end{math}. At points
		where~\begin{math} g(X) = 0 \end{math}, we assign an arbitrary fixed unit~vector
		to~\begin{math} \mathbf{n}(X) \end{math}. On the regular part \begin{math} S \end{math} of
		the zero~set, we denote the shape operator by
		\begin{math} A = D_{S} \mathbf{n} \end{math}, the mean~curvature
		by~\begin{math} H = \tr A \end{math}, and the element of area by
		\begin{math} dS = d \mathcal{H}^{m} \end{math}. We let~\begin{math} A \end{math} act as
		zero on the normal space. All tensor norms are Hilbert--Schmidt norms unless otherwise
		indicated. To measure the variation in the direction of the gradient, we introduce the
		measure~\begin{math} \A \end{math} given off the diagonal by
		\begin{equation} \label{eqn:5-1}
			d \mathcal{A}(X, Y) = K_{N}(X - Y)(g(X)g(Y) - w(X) \cdot w(Y)) \dd X \dd Y.
		\end{equation}
		We assign measure zero to the diagonal. Indeed,
		\begin{align*}
			0 \le 2(g(X)g(Y) - w(X) \cdot w(Y))
			&= \lvert w(X) - w(Y) \rvert^{2} - \lvert g(X) - g(Y) \rvert^{2}\\
			&\le C \min \{1, \lvert X - Y \rvert^{2}\},
		\end{align*}
		so \begin{math} \A \end{math} is locally finite because
		\begin{math} \int_{0}^{1}r^{1 - p} \dd r < \infty \end{math}. We also set
		\begin{math} \mu = \HH^{m}\lfloor S_{b} \end{math}, where we will
		choose~\begin{math} b > 0 \end{math} sufficiently small. In calculations involving the
		layer profile, we write~\begin{math} U = \layer \end{math}
		and~\begin{math} h = U' \end{math}. When working with~\begin{math} u \end{math} and its
		extension, we write~\begin{math} h = \lvert Du \rvert = g \end{math} and
		\begin{math} U = \mathcal{P}u \end{math}.
	\end{definition}
	
	\begin{lemma} \label{lem:5-1}
		Let~\begin{math} v \end{math} be as~in~\textbf{\cref{def:5-1}} and
		let~\begin{math} h = \layer' \end{math}. The constants
		\begin{equation} \label{eqn:5-2}
			J = 4c_{1, p}, \qquad
			\kappa = \frac{1}{2} \int_{\R^{2}} \int_{\R^{m}}
			h(t)h(s) x_{1}^{2} K(x, t - s) \dd x \dd t \dd s
		\end{equation}
		are both finite and positive. The second moments in the tangential variables are given by
		\begin{equation} \label{eqn:5-3}
			\int_{\R^{m}} x_{i} x_{j} K(x, t) \dd x
			= \delta_{ij} \frac{c_{1, p}}{p - 1} \lvert t \rvert^{1 - p},
			\qquad 1 \le i, j \le m, \quad t \ne 0 .
		\end{equation}
		If, in addition, \begin{math} \mathcal{A} \end{math} vanishes
		and~\begin{math} 0 \in Z \end{math}, the solution is a~layer. More~precisely, there is
		a~unit vector~\begin{math} e \end{math} for which
		\begin{math} v(X) = U(e \cdot X) \end{math} at every~\begin{math} X \in \R^{N} \end{math}.
	\end{lemma}
	
	\begin{proof}
		Symmetry reduces the computation in~\eqref{eqn:5-3} to that of a~single diagonal term
		\begin{math} I(t) = \int x_{1}^{2}K(x, t) \dd x \end{math}, the mixed terms being zero. We
		use the identity \begin{math} \int_{\R^{m}}K(x, t) \dd x = K_{1}(t) \end{math}
		from~\eqref{eqn:2-4} and integrate by parts in the first coordinate. The boundary integral
		on \begin{math} \partial B_{R}^{m} \end{math} is \begin{math} O_{t}(R^{1 - p}) \end{math},
		and we obtain in~the~limit
		\begin{align*}
			0 &= \int_{\R^{m}} \partial_{x_{1}} \big[x_{1}(\lvert x \rvert^{2} + t^{2})K(x, t) \big] \dd x\\
			&= (m - N + 2 - p)I(t) + t^{2}K_{1}(t) = (1 - p)I(t) + c_{1, p} \lvert t \rvert^{1 - p}.
		\end{align*}
		This proves~\eqref{eqn:5-3}. Since~\begin{math} h > 0 \end{math},
		\begin{math} h \in L^{1} \cap L^{\infty} \end{math}
		and~\begin{math} 1 - p > -1 \end{math}, we have
		\begin{math} 0 < \kappa < \infty \end{math}.
		
		Suppose that~\begin{math} \A = 0 \end{math} and~\begin{math} v(0) = 0 \end{math}.
		By~\eqref{eqn:4-2}, some point~\begin{math} P \end{math}
		satisfies~\begin{math} g(P) > 0 \end{math}. Continuity in~\eqref{eqn:5-1} then gives, for
		\begin{math} e = \mathbf{n}(P) \end{math},
		\begin{equation*}
			w(X) \cdot e = g(X) \quad \Longrightarrow \quad Dv(X) = g(X)e,
			\qquad v(X) = v_{0}(e \cdot X).
		\end{equation*}
		Since~\begin{math} \lvert v \rvert \le 1 \end{math} and~\begin{math} g(P) > 0 \end{math},
		\begin{math} P \end{math} cannot be an extremum of~\begin{math} v \end{math}. Thus
		\begin{math} \lvert v(P) \rvert < 1 \end{math}, so \begin{math} 3(1 - v^{2})g \end{math} is
		positive near~\begin{math} P \end{math} and nonnegative everywhere.
		By~\textbf{\cref{lem:2-1,lem:2-2}}, \begin{math} G_{2} > 0 \end{math} and
		\begin{equation*}
			g = \partial_{e} v = G_{2}*\big(3(1 - v^{2})g \big) > 0 .
		\end{equation*}
		Hence \begin{math} Z = e^{\perp} \end{math}. It follows from~\eqref{eqn:4-3} that
		\begin{math} v_{0}(\pm \infty) = \pm1 \end{math}, and from~\eqref{eqn:2-4}
		and~\textbf{\cref{lem:2-4}} that~\begin{math} v_{0} = U \end{math}.
	\end{proof}
	
	\step{The angular integral}
	For applications of the linearized equation to stability estimates,
	see~\cite{FS,GuiLi2020,SireValdinoci2009}. Let~\begin{math} 1 \le p < 2 \end{math},
	\begin{math} w = Du \end{math}, \begin{math} h = \lvert w \rvert \end{math},
	\begin{math} U = \mathcal{P}u \end{math}, and
	\begin{math} \dd \omega = d_{p} y^{1 - p} \dd X \dd y \end{math}. For~every nonnegative
	compactly supported Lipschitz function~\begin{math} \eta \end{math}
	on~\begin{math} \R^{N} \end{math}, combining~\eqref{eqn:2-3}, \eqref{eqn:5-1},
	and~\eqref{eqn:4-1} gives
	\begin{equation} \label{eqn:5-4}
		Q_{u}(h \eta) + \iint \eta(X) \eta(Y) \dd \A(X, Y)
		= \sum_{i} Q_{u}(w_{i} \eta)
		\le \int \lvert D_{X}U \rvert^{2} \lvert D \eta \rvert^{2} \dd \omega .
	\end{equation}
	The equality follows by cancellation of the squared terms, since
	\begin{math} \sum_{i} w_{i}^{2} = h^{2} \end{math}. To prove the inequality,
	apply~\eqref{eqn:4-1} with \begin{math} \eta(X) \chi(y/T) \end{math},
	where~\begin{math} \chi \end{math} is smooth, equals one on~\begin{math} [0, 1] \end{math},
	and vanishes on~\begin{math} [2, \infty) \end{math}. By~\eqref{eqn:3-1} and the bounds
	on~\begin{math} u, Du \end{math}, the term containing~\begin{math} \chi' \end{math} is
	at~most
	\begin{math} CT^{-2} \int_{\supp \eta \times (0, \infty)} \lvert D_{X}U \rvert^{2} \dd \omega = o(1) \end{math}.
	Dominated convergence applies to the remaining term.
	
	Fix~\begin{math} s > 0 \end{math} and~\begin{math} r \ge 1 \end{math}. Let
	\begin{math} 0 \le \zeta \le 1 \end{math} be a~Lipschitz cutoff equal to~one
	on~\begin{math} B_{s}(z) \end{math} and zero outside~\begin{math} B_{s + r}(z) \end{math},
	with \begin{math} \lvert D \zeta \rvert \le C/r \end{math}. Combining~\eqref{eqn:5-4}
	and~\eqref{eqn:3-1} gives, for~\begin{math} 1 \le p < 2 \end{math},
	\begin{equation} \label{eqn:5-5}
		Q_{u}(h \zeta) + \A(B_{s}(z)^{2})
		\le C r^{-2} \int_{B_{s + r}(z)} \Gamma .
	\end{equation}
	Here~\begin{math} \Gamma \end{math} is defined in~\textbf{\cref{subsec:4-3}}.
	For~\begin{math} 1 < p < 2 \end{math} we have~\begin{math} e \ge 0 \end{math}
	by~\textbf{\cref{lem:3-2}}. Applying~\eqref{eqn:4-6} with~\begin{math} T = r \end{math} and
	using \begin{math} \lVert L_{r} \rVert_{1} \le \lVert L_{0} \rVert_{1} < \infty \end{math},
	we obtain
	\begin{equation*}
		\int_{B_{s + r}(z)} \Gamma
		\le C \left(V_{z}(s + 2r) + (s + r)^{N} r^{-p} \right).
	\end{equation*}
	We treat the case~\begin{math} p = 1 \end{math} in~\textbf{\cref{subsec:13-1}}.
	
	\begin{lemma} \label{lem:5-2}
		Let~\begin{math} 1 \le p < 2 \end{math} and~\begin{math} N \ge 2 \end{math}.
		For~\begin{math} 0 < b \le s \end{math} and~\begin{math} \tau \in \R \end{math},
		\begin{equation*}
			V_{z}(s) \le \frac{C}{b} \int_{B_{s + 2b}(z)} \lvert u - \tau \rvert
			+C \big(s^{N}b^{p} \A(B_{s + 2b}(z)^{2}) \big)^{1/2}.
		\end{equation*}
		In~particular, for~\begin{math} 0 < b \le t \end{math} we have
		\begin{equation} \label{eqn:5-6}
			V_{z}(t/\sqrt{N})^{2}
			\le C \left(t^{2N}b^{-2} + t^{N}b^{p} \A(B_{t}(z)^{2}) \right).
		\end{equation}
	\end{lemma}
	
	\begin{proof}
		Let~\begin{math} \varphi \ge 0 \end{math} be a~smooth function of integral one supported
		in~\begin{math} B_{1} \end{math}. For a~center \begin{math} a \in B_{s + b}(z) \end{math}
		we write \begin{math} \varphi_{a}(X) = b^{-N} \varphi((X - a)/b) \end{math}. An
		integration by parts in the term involving the scalar product of the gradients
		in~\eqref{eqn:5-1} gives
		\begin{align*}
			\left(\int \varphi_{a} h \right)^{2}
			&= \left\lvert \int (u - \tau)D \varphi_{a} \right\rvert^{2}
			+ \iint \frac{\varphi_{a}(X) \varphi_{a}(Y)}{K(X - Y)} \dd \A(X, Y)\\
			&\le C b^{-2N - 2} \left(\int_{B_{b}(a)} \lvert u - \tau \rvert \right)^{2}
			+C b^{p - N} \A(B_{b}(a)^{2}).
		\end{align*}
		In averaging this inequality over the centers, we use the facts that
		\begin{math} \int_{B_{s + b}(z)} \varphi_{a}(X) \dd a = 1 \end{math}
		on~\begin{math} B_{s}(z) \end{math} and that
		\begin{math} \int_{B_{s + b}(z)} \mathbf{1}_{B_{b}(a)}(X) \dd a \le C b^{N} \mathbf{1}_{B_{s + 2b}(z)}(X) \end{math}.
		We first take square roots and then integrate with respect to~\begin{math} a \end{math},
		applying Cauchy--Schwarz to the second~term. This yields
		\begin{align*}
			V_{z}(s) &\le \frac{C}{b} \int_{B_{s + 2b}(z)} \lvert u - \tau \rvert
			+C b^{(p - N)/2}s^{N/2}
			\left(\int_{B_{s + b}(z)} \A(B_{b}(a)^{2}) \dd a \right)^{1/2}.
		\end{align*}
		Fubini's theorem bounds the last integral by
		\begin{math} C b^{N} \A(B_{s + 2b}(z)^{2}) \end{math}, proving the first assertion. To
		obtain~\eqref{eqn:5-6}, take \begin{math} s = t/\sqrt{N} \end{math}
		and~\begin{math} \tau = 0 \end{math} in the first assertion and
		replace~\begin{math} b \end{math} by \begin{math} b/(8 \sqrt{N}) \end{math}. It then
		suffices to note that \begin{math} s + b/(4 \sqrt{N}) \le 5t/(4 \sqrt{N}) < t \end{math}
		and use the bound~\begin{math} \lvert u \rvert \le 1 \end{math}
		from~\textbf{\cref{lem:2-3}}.
	\end{proof}
	
	Suppose now that~\begin{math} 1 < p < 2 \end{math}, \begin{math} N \ge 3 \end{math}
	and~\begin{math} r \ge 1 \end{math}. A~covering argument gives
	\begin{math} \overline{V}(3 \sqrt{N} r) \le C_{N} \overline{V}(r) \end{math}.
	In~\eqref{eqn:5-6} take \begin{math} t = \sqrt{N} r \end{math}
	and~\begin{math} b = r^{a} \end{math}. We estimate the angular integral by~\eqref{eqn:5-5}
	with both radii equal to~\begin{math} t \end{math}. Since~\begin{math} 0\le\zeta\le1 \end{math}, by~\eqref{eqn:2-9}
	and~\textbf{\cref{lem:2-3}} we have
	\begin{equation*}
		-Q_u(h\zeta)\le C_u\left(\int k_0 h\zeta\right)^2
		\le C_u\lVert k_0\rVert_1^2\lVert h\rVert_\infty^2=:E_u<\infty.
	\end{equation*}
	For stable solutions we may take~\begin{math} E_u=0 \end{math}. Then
	\begin{align*}
		\overline{V}(r)^{2} &\le C r^{2N - 2a}
		+C r^{N + ap} \left[r^{-2} \big(\overline{V}(r) + r^{N - p} \big) + E_{u} \right]\\
		&\le C(1 + E_{u})r^{2(N - a)} + Cr^{N - a} \overline{V}(r),
	\end{align*}
	where the last~inequality uses \begin{math} ap = 2 - a \end{math},
	\begin{math} p>a \end{math} and~\begin{math} N\ge2+a \end{math}. For~\begin{math} X=r^{a-N}\overline V(r) \end{math} we have
	\begin{math} X^2\le C(1+E_u)+CX\le X^2/2+C'(1+E_u) \end{math}.
	Since~\begin{math} N-a=m+e_0 \end{math}, we obtain
	\begin{equation} \label{eqn:5-7}
		\overline V(r)\le C(N,p,I)(1+\sqrt{E_u})r^{m+e_0}\qquad (r\ge1).
	\end{equation}
	
	\subsection{Comparison at a point of tangency}\label{subsec:5-2}
	
	\Needspace{5\baselineskip}
	\begin{lemma} \label{lem:5-3}
		Let~\begin{math} N \ge 2 \end{math} and~\begin{math} m = N - 1 \end{math}.
		Let~\begin{math} v \end{math} be a~solution as~in~\textbf{\cref{def:5-1}} of Morse~index
		at~most~\begin{math} I \end{math}, and let~\begin{math} U \end{math} be the centered layer
		from~\textbf{\cref{lem:2-4}}. In orthonormal coordinates
		\begin{math} X = (x, t) \in \R^{m} \times \R \end{math}, suppose
		that~\begin{math} v(0) = 0 \end{math} and that~\begin{math} v < 0 \end{math} in
		\begin{math} B_{R}(-R e_{N}) \end{math} for~some sufficiently
		large~\begin{math} R \end{math}. Set
		\begin{equation*}
			P = R(v - U(t)), \qquad \langle X \rangle = (1 + \lvert X \rvert^{2})^{1/2}, \qquad
			k_{0}(X) = (1 + \lvert X \rvert)^{-N - p}.
		\end{equation*}
		Here we have centered the weight~\begin{math} k_{0} \end{math} of~\eqref{eqn:2-9} at the
		point of tangency. For the positive~part of the difference we have the tail estimate
		\begin{equation*}
			\int_{\lvert X \rvert > L} P_{+} k_{0} \dd X \le C L^{1 - p} \qquad (L \ge 1).
		\end{equation*}
		For the full difference and its derivatives of any integer
		order~\begin{math} j \ge 0 \end{math}, we have
		\begin{equation} \label{eqn:5-8}
			\int \lvert D^{j}P \rvert k_{0} \dd X + \sup k_{0} \lvert D^{j}P \rvert \le C_{j}.
		\end{equation}
		In~particular, the~origin is a~regular zero and we have
		\begin{math} Dv(0)/g(0) = e_{N} \end{math} and
		\begin{math} \lvert A(0) \rvert \le C/R \end{math}. The lower threshold
		for~\begin{math} R \end{math} and the constants in these estimates may be chosen uniformly
		for fixed~\begin{math} N, p, I \end{math}, apart from the additional dependence
		of~\begin{math} C_{j} \end{math} on~\begin{math} j \end{math}.
	\end{lemma}
	
	\begin{proof}
		\proofstep{Construction of the comparison function.}
		Our construction uses \textbf{\cref{lem:2-3,lem:2-4}} and the decay
		estimate~\eqref{eqn:4-3}. Put \begin{math} Y = -R e_{N}/2 \end{math}
		and~\begin{math} r = \lvert X - Y \rvert \end{math}. We remove the singularity
		of~\begin{math} r \end{math} at~\begin{math} Y \end{math} by introducing a~smooth radial
		function~\begin{math} \rho \end{math} which agrees with~\begin{math} r \end{math} except
		in~\begin{math} B_{R/8}(Y) \end{math}. By rescaling a~fixed smooth function we may arrange
		that~\begin{math} \rho = r \end{math} for~\begin{math} r \ge R/8 \end{math},
		\begin{math} 0 \le \rho \le R/8 \end{math} for~\begin{math} r < R/8 \end{math},
		\begin{math} \lvert D \rho \rvert \le C \end{math}, and
		\begin{math} \lvert D^{2} \rho \rvert \le C/R \end{math}. We shall compare the solution
		with the family of functions indexed by \begin{math} R/4 \le \ell \le R/2 \end{math} and
		given by
		\begin{equation*}
			\mathcal{B}_{\ell}(X) = U(\rho(X) - \ell) + M/R.
		\end{equation*}
		
		We claim that
		\begin{math} \lvert A_{N} U(\rho - \ell) - F(U(\rho - \ell)) \rvert \le C/R \end{math}.
		Suppose first that~\begin{math} r \ge R/8 \end{math}, so~that
		\begin{math} \lvert D \rho(X) \rvert = 1 \end{math}. Replacing the argument of
		\begin{math} U(\rho - \ell) \end{math} by its affine approximation gives the planar
		solution whose value at~\begin{math} X + Z \end{math} is
		\begin{math} U(\rho(X) - \ell + D \rho(X) \cdot Z) \end{math}. By Taylor's formula,
		\begin{equation*}
			\lvert \rho(X + Z) - \rho(X) - D \rho(X) \cdot Z \rvert
			\le \frac{1}{2} \lVert D^{2} \rho \rVert_{\infty} \lvert Z \rvert^{2} \le C \lvert Z \rvert^{2}/R.
		\end{equation*}
		Since~\begin{math} \lVert U'\rVert_{\infty}\le C \end{math}, by~\eqref{eqn:2-1} the error for~\begin{math} \lvert Z\rvert<1 \end{math}
		is at most~\begin{math} CR^{-1}\int_0^1 b^{1-p}\dd b=C/((2-p)R) \end{math}. To estimate the
		contribution from an annulus \begin{math} b \le \lvert Z \rvert \le 2b \end{math}
		with~\begin{math} b \ge 1 \end{math}, write
		\begin{math} s = \rho(X) - \ell + D \rho(X) \cdot Z \end{math} and
		\begin{math} \eta = Cb^{2}/R \end{math}. Recalling
		that~\begin{math} \int h = 2 \end{math}, we integrate first along lines parallel
		to~\begin{math} D \rho(X) \end{math} and bound the error on this annulus by
		\begin{equation*}
			C b^{m - N - p} \int_{\R}[U(s + \eta) - U(s - \eta)] \dd s
			= 4C b^{m - N - p} \eta \le CR^{-1}b^{1 - p}.
		\end{equation*}
		Summing over~\begin{math} b = 2^{j} \end{math}, \begin{math} j \ge 0 \end{math}, we obtain
		a~total error of~order~\begin{math} O(R^{-1}) \end{math}.
		
		In the remaining case~\begin{math} r < R/8 \end{math}, the argument of the profile is
		bounded above by~\begin{math} -c R \end{math}
		throughout~\begin{math} B_{R/32}(X) \end{math}. On this ball the profile differs
		from~\begin{math} -1 \end{math} by at~most~\begin{math} C R^{-p} \end{math}, and we claim
		that the second derivatives of the composition are~\begin{math} O(R^{-1}) \end{math}.
		Indeed, we estimate the difference quotient of~\begin{math} U' \end{math} with
		step~\begin{math} R^{-q/2} \end{math} using the decay
		\begin{math} U' = O(R^{-q}) \end{math} and the uniform bound
		on~\begin{math} U''' \end{math}. This gives
		\begin{math} \lvert U'' \rvert \le C R^{-q/2} \end{math}, and the claim follows
		from~\begin{math} q/2 > 1 \end{math} and the chain rule. The symmetric differences at
		distances less~than one contribute \begin{math} O(R^{-1}) \end{math}. The oscillation of
		the profile up~to distance~\begin{math} R/32 \end{math}, the kernel tail beyond
		\begin{math} R/32 \end{math} and the nonlinear term
		\begin{math} F(U(\rho - \ell)) \end{math} each contribute
		\begin{math} O(R^{-p}) \end{math}.
		
		\proofstep{Location of the point of contact.}
		Denote the preceding error bound by~\begin{math} C_{0}/R \end{math}. We fix
		\begin{math} M > 2C_{0} + 1 \end{math} before taking~\begin{math} R \end{math} large
		enough that~\begin{math} M/R < 1/20 \end{math}. For the residual
		\begin{math} E_{\ell} = A_{N} \mathcal{B}_{\ell} - F(\mathcal{B}_{\ell}) \end{math} the
		mean~value theorem gives \begin{math} \lvert E_{\ell} \rvert \le C_{M}/R \end{math}. Since
		\begin{math} F'(t) = 1 - 3t^{2} \le -1 \end{math}
		for~\begin{math} \lvert t \rvert \ge 0.85 \end{math}, we obtain at points where
		\begin{math} \lvert U(\rho - \ell) \rvert \ge 0.9 \end{math}
		\begin{align*}
			E_{\ell} &\ge -C_{0}/R + F(U(\rho - \ell)) - F(U(\rho - \ell) + M/R)\\
			&\ge (M - C_{0})/R > 0.
		\end{align*}
		We first verify \begin{math} \mathcal{B}_{R/4} > v \end{math}. Points
		with~\begin{math} r \le 3R/8 \end{math} lie in the ball where the solution is negative and
		are at~least~\begin{math} R/8 \end{math} from its boundary, so
		\begin{math} v \le -1 + C R^{-p} \end{math} by~\eqref{eqn:4-3}. Elsewhere we have
		\begin{math} U(\rho - R/4) \ge 1 - C R^{-p} \end{math}.
		For~\begin{math} r \ge R \end{math} the~same bound holds with~\begin{math} R/4 \end{math}
		replaced by any admissible~\begin{math} \ell \end{math}, so the comparison remains strict
		in this region. Increase~\begin{math} \ell \end{math} until the first contact or until it
		reaches~\begin{math} R/2 \end{math}, whichever comes first. Throughout this process
		\begin{math} w_{0} = \mathcal{B}_{\ell} - v \ge 0 \end{math}. At a~point of contact we
		have \begin{math} E_{\ell} = A_{N} w_{0} \le 0 \end{math}. The sign estimate then gives
		\begin{math} \lvert U(\rho - \ell) \rvert < 0.9 \end{math}, whence
		\begin{math} \lvert \rho - \ell \rvert \le C \end{math} and thus
		\begin{math} \lvert r - \ell \rvert \le C \end{math}.
		
		To estimate the difference near contact, we choose~\begin{math} \lambda \end{math} large
		enough that the pointwise equation gives
		\begin{equation*}
			w_{0} - C/R \le (A_{N} + \lambda)w_{0} \le C w_{0} + C/R.
		\end{equation*}
		Indeed, the zeroth-order coefficient is
		\begin{math} \lambda + \int_{0}^{1} F'(v + \tau w_{0}) \, d \tau \end{math}. We can
		choose~\begin{math} \lambda \end{math} so~that this coefficient is at~least one and
		uniformly bounded above, since
		\begin{math} \lvert v \rvert, \lvert \mathcal{B}_{\ell} \rvert \le 2 \end{math}.
		By~\textbf{\cref{lem:2-1,lem:2-2}} the resolvent kernel is positive and has mass
		\begin{math} 1/\lambda \end{math}. Convolving both inequalities with it and iterating the
		upper estimate, we obtain
		\begin{equation*}
			G_{\lambda}*w_{0} \le w_{0} + C/R, \qquad
			w_{0} \le C G_{\lambda}*w_{0} + C/R \le C' G_{\lambda}^{*N}*w_{0} + C'/R .
		\end{equation*}
		We recall the kernel bounds needed here. For fixed~\begin{math} \lambda > 0 \end{math} we
		have
		\begin{equation*}
			k_{0} \le C G_{\lambda}, \qquad G_{\lambda}^{*N} \le C k_{0}, \qquad
			(G_{\lambda} + \lvert DG_{\lambda} \rvert + k_{0})*k_{0} \le Ck_{0} .
		\end{equation*}
		The first bound follows from~\textbf{\cref{lem:2-1}}, which gives
		\begin{math} G_{\lambda} \ge c k_{0} \end{math} and also
		\begin{math} G_{\lambda} \in L^{N/(N - 1)} \end{math} since~\begin{math} p > 1 \end{math}.
		Young's inequality gives the second bound on bounded sets. At~infinity we use the fact
		that \begin{math} \max_{i} \lvert X_{i} \rvert \ge \lvert X \rvert/N \end{math} whenever
		\begin{math} \sum_{i = 1}^{N}X_{i} = X \end{math}. The two~estimates read
		\begin{align*}
			\lVert G_{\lambda}^{*N} \rVert_{\infty} &\le \lVert G_{\lambda} \rVert_{N/(N - 1)}^{N},\\
			G_{\lambda}^{*N}(X) &\le N \lVert G_{\lambda} \rVert_{1}^{N - 1}
			\sup_{\lvert Y \rvert \ge \lvert X \rvert/N}G_{\lambda}(Y) \le C k_{0}(X) \qquad (\lvert X \rvert \ge N).
		\end{align*}
		For the third bound we write
		\begin{math} H = G_{\lambda} + \lvert DG_{\lambda} \rvert + k_{0} \end{math}. We know
		that~\begin{math} H \in L^{1} \end{math} and that~\begin{math} H \le Ck_{0} \end{math}
		outside~\begin{math} B_{1} \end{math}. Splitting the convolution
		at~\begin{math} \lvert Z \rvert = \lvert X \rvert/2 \end{math}
		for~\begin{math} \lvert X \rvert > 2 \end{math}, we obtain
		\begin{align*}
			(H*k_{0})(X)
			&\le k_{0}(X/2) \lVert H \rVert_{1} + C k_{0}(X/2) \lVert k_{0} \rVert_{1} \le C' k_{0}(X).
		\end{align*}
		On~\begin{math} \lvert X \rvert \le 2 \end{math} we use instead the uniform bound
		\begin{math} \lVert H \rVert_{1} \lVert k_{0} \rVert_{\infty} \end{math}.
		
		Whenever \begin{math} w_{0}(Z_{0}) \le C'/R \end{math}, the first resolvent inequality
		at~\begin{math} Z_{0} \end{math} controls the weighted integral below. Inserting this
		bound into the iterated inequality gives the local supremum estimate as~well. More
		precisely,
		\begin{equation*}
			\int k_{0}(X - Z_{0})w_{0}(X) \dd X \le C''/R, \qquad
			\sup_{B_{d}(Z_{0})}w_{0} \le C_{d, C'}/R
		\end{equation*}
		for~each fixed~\begin{math} d > 0 \end{math}. In passing to the supremum we used
		\begin{math} k_{0}(X - Z') \le C_{d} k_{0}(X - Z_{0}) \end{math} for
		\begin{math} \lvert Z' - Z_{0} \rvert \le d \end{math}.
		
		At any point of contact~\begin{math} Z_{0} \end{math} we have proved that
		\begin{math} \big\lvert \lvert Z_{0} - Y \rvert - \ell \big\rvert \le C_{1} \end{math} for
		a~fixed~\begin{math} C_{1} \end{math}. On the ray from~\begin{math} Y \end{math}
		through~\begin{math} Z_{0} \end{math} we choose~\begin{math} X_{*} \end{math} at distance
		\begin{math} \ell + C_{*}/R \end{math} from the center.
		Provided~\begin{math} R > C_{*} \end{math}, the preceding local estimate yields
		\begin{math} R w_{0}(X_{*}) \le C_{2} \end{math}
		with~\begin{math} d = C_{1} + 2 \end{math} and with a~bound independent
		of~\begin{math} C_{*} \end{math}. We are therefore free to choose
		\begin{math} C_{*} > 2C_{2}/U'(0) \end{math}, in which case for
		large~\begin{math} R \end{math} we obtain
		\begin{equation*}
			Rv(X_{*}) = RU(C_{*}/R) + M - Rw_{0}(X_{*}) \ge C_{*}U'(0)/2 + M - C_{2} > 0 .
		\end{equation*}
		It follows that
		\begin{math} R \le \lvert X_{*} + Re_{N} \rvert \le R/2 + \ell + C_{*}/R \end{math}. In the
		absence of contact, \begin{math} \ell = R/2 \end{math}. Thus in~either case
		\begin{math} 0 \le R/2 - \ell \le C_{*}/R \end{math}. In~particular,
		\begin{math} w_{0}(0) = U(R/2 - \ell) + M/R \le C/R \end{math}.
		
		\proofstep{Estimates for the difference.}
		For~\begin{math} \lvert X \rvert \le R/32 \end{math}, we have
		\begin{equation*}
			0 \le R(\mathcal{B}_{\ell} - U(t)) \le M + R\{U(t + C(1 + \lvert x \rvert^{2})/R) - U(t)\}.
		\end{equation*}
		This follows from the identity
		\begin{math} r - (R/2 + t) = \lvert x \rvert^{2}/(r + R/2 + t) \end{math}. Since
		\begin{math} P = R(\mathcal{B}_{\ell} - U) - R w_{0} \end{math}
		and~\begin{math} w_{0} \ge 0 \end{math}, the integral
		of~\begin{math} P_{+} k_{0} \end{math} over
		\begin{math} \{b \le \lvert X \rvert \le 2b\} \cap B_{R/32} \end{math},
		for~\begin{math} b \ge 1 \end{math}, is at~most
		\begin{math} C b^{-p} + C b^{m + 2 - N - p} \le C b^{1 - p} \end{math} by integration
		in~\begin{math} t \end{math} as~above. Outside the ball we
		use~\begin{math} \lvert P \rvert \le 2R \end{math} to bound the remaining integral over
		\begin{math} \lvert X \rvert > L \end{math} by
		\begin{math} C R \max (R/32, L)^{-p} \le C L^{1 - p} \end{math}. Summing over dyadic
		annuli yields the asserted tail bound for~\begin{math} P_{+} \end{math}, while
		on~\begin{math} \lvert X \rvert \le 1 \end{math} the pointwise estimate
		gives~\begin{math} P_{+} \le C \end{math}. For the negative~part we need only consider the
		ball of radius~\begin{math} R/32 \end{math}, where
		\begin{math} P_{-} \le Rw_{0} \end{math}. The estimate for~\begin{math} w_{0} \end{math}
		at~\begin{math} Z_{0} = 0 \end{math} gives
		\begin{math} \int Rw_{0} k_{0} \le C \end{math}. Adding the estimates for the positive and
		negative parts yields \begin{math} \int \lvert P \rvert k_{0} \le C \end{math}.
		
		To prove~\eqref{eqn:5-8}, set \begin{math} a = 3 - v^{2} - vU - U^{2} \end{math}
		and~\begin{math} W = k_{0}* \lvert P \rvert \end{math}. The coefficient in the convolution
		identity \begin{math} P = G_{2}*(aP) \end{math} satisfies
		\begin{math} \lVert D^{j}a \rVert_{\infty} \le C_{j} \end{math}.
		For~\begin{math} j = 0 \end{math} we iterate the identity.
		For~\begin{math} j \ge 1 \end{math} we proceed by induction on the order of
		differentiation. This gives
		\begin{align*}
			\lvert P \rvert &\le C G_{2}^{*N}* \lvert P \rvert \le CW,\\
			\lvert D^{j}P \rvert &\le C_{j} \lvert DG_{2} \rvert*\sum_{i < j} \lvert D^{i}P \rvert
			\le C_{j} \lvert DG_{2} \rvert*W \le C_{j} W .
		\end{align*}
		We may differentiate because all derivatives of~\begin{math} P \end{math} are bounded for
		fixed~\begin{math} R \end{math}. For the convolution on the right we use
		\begin{math} k_{0}*k_{0} \le Ck_{0} \end{math} and
		\begin{math} k_{0}(X)k_{0}(X - Z) \le Ck_{0}(Z) \end{math}, which give
		\begin{equation*}
			\int W k_{0} + \sup_{X} k_{0}(X)W(X) \le C \int \lvert P \rvert k_{0} \le C .
		\end{equation*}
		
		Since~\begin{math} U'(0) > 0 \end{math}, we have for~all large~\begin{math} R \end{math}
		that \begin{math} v_{t}(0) = U'(0) + O(R^{-1}) > 0 \end{math}. The zero~set is
		consequently smooth near the~origin. On this set the squared distance
		to~\begin{math} -R e_{N} \end{math} has a~local minimum at the~origin, so the
		tangent~plane is horizontal and \begin{math} Dv(0)/g(0) = e_{N} \end{math}. The
		restriction of~\begin{math} A(0) \end{math} to this plane is given by
		\begin{math} D_{x}^{2}v(0)/v_{t}(0) \end{math} and has
		norm~\begin{math} O(R^{-1}) \end{math} in view of~\eqref{eqn:5-8}
		with~\begin{math} j = 2 \end{math}.
	\end{proof}
	
	\subsection{The linearized equation at the one-dimensional solution}\label{subsec:5-3}
	For the study of the linearized equation we write
	\begin{math} X = (x, t) \in \R^{m} \times \R \end{math},
	\begin{math} U = \layer \end{math}, \begin{math} h = U' \end{math},
	\begin{math} G = G_{2} \end{math}, and \begin{math} B(t) = 3(1 - U(t)^{2}) \end{math}. We
	fix a~mollifier \begin{math} 0 \le \omega \in C_{c}^{\infty}(B_{1}) \end{math} of integral
	one and denote its translates and dilates by
	\begin{math} \omega_{r, Y}(X) = r^{-N} \omega((X - Y)/r) \end{math}.
	
	\begin{lemma}\label{lem:5-4}
		Suppose that~\begin{math} w = G*f \end{math},
		\begin{math} \int k_{0} \lvert f \rvert + \sup k_{0} \lvert f \rvert \le C_{0} \end{math}, and
		\begin{math} \lvert f - Bw \rvert \le \eta \langle X \rangle^{2(N + p)} \end{math}. For
		\begin{math} J_{*} = 3N + 12 \end{math}, \begin{math} \lvert \alpha \rvert = 3 \end{math},
		and \begin{math} 0 < r, \lambda \le 1 \end{math}, we have
		\begin{equation}\label{eqn:5-9}
			\lvert \langle w, D_{x}^{\alpha} \omega_{r, Y} \rangle \rvert
			\le C \langle Y \rangle^{J_{*}}r^{-N/2 - 3}
			(\eta \lambda^{-M} + \lambda^{2 - p}),
		\end{equation}
		where~\begin{math} M \ge 1 \end{math} depends only on~\begin{math} N, p \end{math},
		and~\begin{math} C \end{math} may also depend on~\begin{math} C_{0}, \omega \end{math}.
	\end{lemma}
	
	\begin{proof}
		Set \begin{math} g = D_{x}^{\alpha} \omega_{r, Y} \end{math}.
		Let~\begin{math} \Pi_{\lambda} \end{math} denote convolution in~\begin{math} x \end{math}
		with \begin{math} \lambda^{m} k(\lambda x) \end{math}, where~\begin{math} k \end{math} is
		a~Schwartz function whose multiplier is smooth and even, equals one
		on~\begin{math} B_{1}^{m} \end{math}, and vanishes
		outside~\begin{math} B_{2}^{m} \end{math}. The convolution estimate in the proof
		of~\textbf{\cref{lem:5-3}} gives \begin{math} G*k_{0} \le Ck_{0} \end{math}. Tonelli's
		theorem and~\textbf{\cref{lem:2-1}} then yield
		\begin{align*}
			\int k_{0} \lvert w \rvert &\le \int (G*k_{0}) \lvert f \rvert \le C \int k_{0} \lvert f \rvert,\\
			k_{0}(X)(G* \lvert f \rvert)(X) &\le C \lVert G \rVert_{1} \sup k_{0} \lvert f \rvert + C \int k_{0} \lvert f \rvert.
		\end{align*}
		For the second~estimate, observe that~\begin{math} \lvert X - Z \rvert \le 1 \end{math}
		implies \begin{math} k_{0}(X) \le Ck_{0}(Z) \end{math}.
		For~\begin{math} \lvert X - Z \rvert > 1 \end{math}, we use
		\begin{math} k_{0}(X)G(X - Z) \le Ck_{0}(X)k_{0}(X - Z) \le Ck_{0}(Z) \end{math}.
		Write~\begin{math} Y = (y, s) \end{math}. Since
		\begin{math} \int_{\R^{m}} \omega_{r, Y}(x, t) \dd x \le C/r \end{math},
		\begin{align*}
			\lvert \Pi_{\lambda} g(x, t) \rvert
			&\le C \lambda^{m + 3}r^{-1} \langle \lambda(x - y) \rangle^{-N - p}
			\mathbf{1}_{\{\lvert t - s \rvert \le r\}}\\
			&\le C \lambda^{2 - p}r^{-1} \langle Y \rangle^{N + p} k_{0}(X).
		\end{align*}
		This controls the low-frequency term
		\begin{math} \langle w, \Pi_{\lambda} g \rangle \end{math}. For
		\begin{math} \phi = g - \Pi_{\lambda} g \end{math}, we have
		\begin{math} \widehat{\phi} = 0 \end{math} on
		\begin{math} \lvert \xi \rvert < \lambda \end{math}. Young's inequality gives
		\begin{align*}
			\lVert \langle X \rangle^{J_{*}} \phi \rVert_{2}
			&\le C \left(1 + \int \langle z/\lambda \rangle^{J_{*}} \lvert k(z) \rvert \dd z \right)
			\lVert \langle X \rangle^{J_{*}}g \rVert_{2}\\
			&\le C \lambda^{-J_{*}}r^{-N/2 - 3} \langle Y \rangle^{J_{*}}.
		\end{align*}
		
		We choose a~radial
		function~\begin{math} 0 \le \chi \in C_{c}^{\infty}(B_{1}^{m}) \end{math} equal to~one
		on~\begin{math} B_{1/2}^{m} \end{math} and modify the symbol at low horizontal
		frequencies. For \begin{math} \zeta = (\xi, \tau) \end{math}, put
		\begin{align*}
			m_{\lambda}(\zeta) &= (\tau^{2} + \lvert \xi \rvert^{2} + \lambda^{2} \chi(\xi/\lambda))^{p/2},
			&L_{\lambda} &= m_{\lambda}(-iD) + 2 - B(t).
		\end{align*}
		The quadratic form at the layer~\begin{math} U \end{math} is nonnegative
		by~\textbf{\cref{lem:2-4}}. We apply this inequality to the real and imaginary parts
		of~\begin{math} v(x, \cdot) \end{math} for
		\begin{math} v \in C_{c}^{\infty}(\R^{N}) \end{math}, integrate
		in~\begin{math} x \end{math}, and use Plancherel's theorem. By density,
		for~every~\begin{math} v \in H^{p}(\R^{N}) \end{math} we obtain
		\begin{align*}
			Q &:= \langle L_{\lambda} v, v \rangle
			\ge \int (m_{\lambda} - \lvert \tau \rvert^{p}) \lvert \widehat{v} \rvert^{2}
			\ge c \lambda^{2} \int_{\lvert \tau \rvert \le 4} \lvert \widehat{v} \rvert^{2},\\
			4^{p} \int_{\lvert \tau \rvert > 4} \lvert \widehat{v} \rvert^{2}
			&\le \int m_{\lambda} \lvert \widehat{v} \rvert^{2} \le Q + \lVert v \rVert_{2}^{2} .
		\end{align*}
		For the second~estimate we have used \begin{math} 2 - B \ge -1 \end{math}. For the first,
		observe that when~\begin{math} \lvert \tau \rvert \le 4 \end{math} we have
		\begin{math} m_{\lambda} - \lvert \tau \rvert^{p} \ge \frac{p}{2} \int_{0}^{\lambda^{2}/4} (\tau^{2} + s)^{p/2 - 1} \dd s \ge c \lambda^{2} \end{math}.
		Combining the estimates gives
		\begin{math} \lVert v \rVert_{2}^{2} \le C \lambda^{-2}Q \end{math}. We now apply the
		spectral theorem to~\begin{math} L_{\lambda} \end{math}, which is self-adjoint with
		domain~\begin{math} H^{p} \end{math}. Using
		\begin{math} m_{\lambda} \ge \lvert \zeta \rvert^{p} \end{math}, we obtain
		\begin{equation*}
			\lVert L_{\lambda}^{-1} \phi \rVert_{H^{p}}
			\le C(\lVert \phi \rVert_{2} + \lVert L_{\lambda}^{-1} \phi \rVert_{2})
			\le C \lambda^{-2} \lVert \phi \rVert_{2}.
		\end{equation*}
		The commutation of \begin{math} L_{\lambda}^{-1} \end{math} with horizontal Fourier
		projections shows that \begin{math} \psi = L_{\lambda}^{-1} \phi \end{math} satisfies
		\begin{math} (A_{N} + 2) \psi = \phi + B \psi \end{math}, or equivalently
		\begin{math} \psi = G*(\phi + B \psi) \end{math}. To estimate the moments
		of~\begin{math} \psi \end{math} we conjugate by a~plane wave, writing
		\begin{math} L(a) = m_{\lambda}(-iD - a) + 2 - B(t) \end{math} for the conjugated
		operator. For~\begin{math} \lvert a \rvert \le 1 \end{math} this gives
		\begin{align*}
			e^{ia \cdot X} \psi &= L(a)^{-1}(e^{ia \cdot X} \phi), &
			\partial L^{-1} &= -L^{-1}(\partial L)L^{-1},\\
			\lvert \partial_{a}^{\beta} m_{\lambda}(\zeta - a) \rvert
			&\le C_{\beta} \lambda^{-M_{\beta}} \langle \zeta \rangle^{p} .
		\end{align*}
		Indeed, for~\begin{math} \lvert a \rvert \le 1 \end{math} the argument of the
		power~\begin{math} p/2 \end{math} is at~least~\begin{math} \lambda^{2}/4 \end{math}, and
		is comparable to~\begin{math} \langle \zeta \rangle^{2} \end{math}
		when~\begin{math} \lvert \zeta \rvert \ge 2 \end{math}. Each of its derivatives
		of~order~\begin{math} j \end{math} is bounded
		by~\begin{math} C_{j} \lambda^{-j} \langle \zeta \rangle^{2} \end{math}. The chain rule gives
		the displayed estimate at every order. Thus~\begin{math} L(a) \end{math} depends smoothly
		on~\begin{math} a \end{math} near~zero as a~bounded operator
		\begin{math} H^{p} \to L^{2} \end{math}. For
		\begin{math} \lvert \beta \rvert \le J_{*} \end{math} we apply the formula for the
		derivative of the inverse repeatedly and use the estimate at~\begin{math} a = 0 \end{math}
		to obtain
		\begin{math} \lVert \partial_{a}^{\beta} L^{-1}(0) \rVert_{L^{2} \to H^{p}} \le C \lambda^{-M_{0}} \end{math}.
		Differentiating the first identity in the sense of distributions, we find for
		\begin{math} \lvert \alpha \rvert \le J_{*} \end{math}
		\begin{align*}
			(iX)^{\alpha} \psi
			&= \sum_{\beta \le \alpha}\binom{\alpha}{\beta}
			\big(\partial_{a}^{\beta} L^{-1} \big)(0) \big((iX)^{\alpha - \beta} \phi \big),\\
			\lVert \langle X \rangle^{J_{*}} \psi \rVert_{2}
			&\le C \lambda^{-M_{0}} \lVert \langle X \rangle^{J_{*}} \phi \rVert_{2} .
		\end{align*}
		Since \begin{math} 4(N + p) - 2J_{*} < -N \end{math}, the bound
		on~\begin{math} G* \lvert f \rvert \end{math} allows us to apply Fubini's theorem and
		Cauchy--Schwarz to obtain
		\begin{align*}
			\lvert \langle w, \phi \rangle \rvert
			&= \lvert \langle f, G*(\phi + B \psi) \rangle - \langle Bw, \psi \rangle \rvert \\
			&= \lvert \langle f - Bw, \psi \rangle \rvert
			\le C \eta \lVert \langle X \rangle^{J_{*}} \psi \rVert_{2} .
		\end{align*}
		This proves~\eqref{eqn:5-9} with \begin{math} M = M_{0} + J_{*} \end{math}.
	\end{proof}
	
	We next derive an estimate in the~\begin{math} t \end{math} variable. Set
	\begin{equation*}
		H(t) = \int_{\R^{m}}G(x, t) \dd x, \qquad
		J_{2}(t) = \tfrac{1}{2} \int_{\R^{m}}x_{1}^{2} G(x, t) \dd x, \qquad
		\mathcal{T} f = H*(Bf), \qquad \rho = Bh .
	\end{equation*}
	By~\textbf{\cref{lem:2-1,lem:2-4}}, we have
	\begin{equation*}
		H(t) \asymp h(t) \asymp \langle t \rangle^{-q}, \qquad
		0 < J_{2}(t) \le C \langle t \rangle^{1 - p}, \qquad
		0 < \rho(t) \le C \langle t \rangle^{-1 - 2p}.
	\end{equation*}
	For~\begin{math} \lvert t \rvert \ge 1 \end{math}, make the substitution
	\begin{math} x = \lvert t \rvert z \end{math}.
	For~\begin{math} \lvert t \rvert \le 1 \end{math}, the upper~bounds follow from
	\begin{math} \int_{0}^{1} r^{p - 2} \dd r + \int_{1}^{\infty} r^{-p} \dd r < \infty \end{math}.
	For the lower~bound on~\begin{math} H \end{math}, it suffices to integrate over
	\begin{math} 1 < \lvert x \rvert < 2 \end{math}. By~\eqref{eqn:2-5},
	\begin{math} U = G*(3U - U^{3}) \end{math}. Since~\begin{math} G \in L^{1} \end{math} and the
	functions~\begin{math} U, U' \end{math} are bounded, we may differentiate with respect
	to~\begin{math} t \end{math} to obtain \begin{math} h = G*(Bh) = H*(Bh) \end{math}. Using the
	evenness of~\begin{math} H \end{math}, we apply Tonelli's theorem first to
	\begin{math} \lvert f \rvert \end{math} and then extend the resulting identity by linearity
	to~\begin{math} f \end{math}. Thus
	\begin{equation*}
		\mathcal{T} h = h, \qquad
		\int \rho \, \mathcal{T} f = \int B f(H*\rho) = \int \rho f
		\qquad (f \in L^{1}(\rho \dd t)).
	\end{equation*}
	With \begin{math} a_{f} = (\int \rho f)/(\int \rho h) \end{math}, we claim that
	\begin{equation}\label{eqn:5-10}
		\int \rho \lvert f - a_{f} h \rvert \le C \int \rho \lvert f - \mathcal{T} f \rvert.
	\end{equation}
	Indeed, \begin{math} H(t - s) \ge c h(t)h(s) \end{math} because
	\begin{math} \langle t - s \rangle \le 2 \langle t \rangle \langle s \rangle \end{math}. Setting
	\begin{math} g = f - a_{f}h \end{math} gives \begin{math} \int \rho g = 0 \end{math}. Hence
	\begin{align*}
		\lvert \mathcal{T} g(t) \rvert
		&\le \int \big(H(t - s) - c h(t)h(s) \big)B(s) \lvert g(s) \rvert \dd s,\\
		\int \rho \lvert \mathcal{T} g \rvert &\le \left(1 - c \int \rho h \right) \int \rho \lvert g \rvert.
	\end{align*}
	Since \begin{math} g - \mathcal{T} g = f - \mathcal{T} f \end{math}, this
	proves~\eqref{eqn:5-10}.
	
	\Needspace{5\baselineskip}
	\begin{lemma} \label{lem:5-5}
		If a real-valued continuous function~\begin{math} u \end{math} satisfies
		\begin{equation*}
			u = G*(Bu), \qquad \lvert u(X) \rvert \le C \langle X \rangle^{2},
		\end{equation*}
		then \begin{math} u(x, t) = h(t)P(x) \end{math} for a~harmonic
		polynomial~\begin{math} P \end{math} of degree at~most two
		on~\begin{math} \R^{m} \end{math}.
	\end{lemma}
	
	\begin{proof}
		Since \begin{math} B(t) \le C \langle t \rangle^{-p} \end{math},
		\begin{equation*}
			\int_{R < \lvert X \rvert < 2R} \langle X \rangle^{-N - p}B(t) \lvert u(X) \rvert \dd X
			\le C R^{2 - N - p}R^{m} \lVert B \rVert_{1} = CR^{1 - p} \quad (R \ge 1).
		\end{equation*}
		The condition \begin{math} p > 1 \end{math} gives
		\begin{math} \sum_{j \ge 0}2^{j(1 - p)} < \infty \end{math}, and we also have the
		pointwise~bound
		\begin{math} k_{0} \lvert Bu \rvert \le C \langle X \rangle^{2 - N - p} \le C \end{math}.
		Consequently the hypotheses of~\textbf{\cref{lem:5-4}} hold
		with~\begin{math} f = Bu \end{math}, \begin{math} w = u \end{math},
		and~\begin{math} \eta = 0 \end{math}. We let \begin{math} \lambda \downarrow 0 \end{math}
		for fixed~\begin{math} r, Y \end{math} and obtain
		\begin{math} D_{x}^{3}(u*\check \omega_{r}) = 0 \end{math}, where
		\begin{math} \check \omega_{r}(X) = r^{-N} \omega(-X/r) \end{math}. These mollifications
		are polynomials of degree at~most two in~\begin{math} x \end{math} and converge locally
		uniformly to~\begin{math} u \end{math} as~\begin{math} r \downarrow 0 \end{math}. We can
		thus write
		\begin{math} u = \sum_{\lvert \alpha \rvert \le 2}x^{\alpha} a_{\alpha}(t) \end{math}. The
		coefficient bounds
		\begin{math} \lvert a_{\alpha}(t) \rvert \le C \langle t \rangle^{2 - \lvert \alpha \rvert} \end{math}
		follow on rescaling \begin{math} x = \langle t \rangle z \end{math} and using the
		equivalence of norms on the space of polynomials of degree at~most two.
		
		To identify the coefficients, recall from~\eqref{eqn:5-10} that the fixed points
		of~\begin{math} \mathcal{T} \end{math} in \begin{math} L^{1}(\rho \dd t) \end{math} are
		multiples of~\begin{math} h \end{math}. Each
		coefficient~\begin{math} a_{\alpha} \end{math} belongs to this space, since
		\begin{math} \langle t \rangle^{2} \rho(t) \le C \langle t \rangle^{1 - 2p} \end{math}. Using
		the symmetry of~\begin{math} G \end{math} in the exact Taylor~expansion with respect
		to~\begin{math} x \end{math}, we can write the equation as
		\begin{align*}
			u(x, t) &= \int_{\R} H(t - s)B(s)u(x, s) \dd s
			+\int_{\R} J_{2}(t - s)B(s) \Delta_{x} u(x, s) \dd s .
		\end{align*}
		The estimates on \begin{math} a_{\alpha}, H, J_{2} \end{math} ensure absolute convergence
		of both integrals. Comparison of the coefficients of the nonconstant monomials gives
		\begin{math} \mathcal{T} a_{\alpha} = a_{\alpha} \end{math} for
		\begin{math} 1 \le \lvert \alpha \rvert \le 2 \end{math}, whence
		\begin{math} u = hP + a_{0} \end{math} with~\begin{math} P(0) = 0 \end{math}. We now
		compare the constant terms and integrate the resulting equation against the invariant
		weight, obtaining
		\begin{align*}
			a_{0} - \mathcal{T} a_{0} &= (\Delta_{x} P) \, J_{2}*(Bh),\\
			0 = \int Bh(a_{0} - \mathcal{T} a_{0}) &= (\Delta_{x} P) \int Bh \, \big(J_{2}*(Bh) \big).
		\end{align*}
		The last integral is finite and positive. Hence \begin{math} \Delta_{x} P = 0 \end{math},
		so the constant coefficient is itself a~fixed point
		and~\begin{math} a_{0} = ch \end{math}.
	\end{proof}
	
	\subsection{Mean curvature at a point of tangency}\label{subsec:5-4}
	\Needspace{5\baselineskip}
	\begin{lemma} \label{lem:5-6}
		Let~\begin{math} v \end{math} be as~in~\textbf{\cref{def:5-1}} and suppose
		that~\begin{math} z \in Z \end{math}, \begin{math} \lvert e \rvert = 1 \end{math} and the
		open~ball \begin{math} B_{R}(z + R e) \end{math} contains no zeros. For~all sufficiently
		large~\begin{math} R \end{math} the point of tangency is regular. Its unit~normal directed
		into the ball is~\begin{math} e \end{math}, and the corresponding mean~curvature satisfies
		\begin{equation} \label{eqn:5-11}
			H_{e}(z) \le C R^{-1 - \gamma}
		\end{equation}
		for~some \begin{math} \gamma > 0 \end{math} depending only
		on~\begin{math} N, p \end{math}. Here~\begin{math} H_{e} \end{math} is the trace of the
		tangential derivative of the local unit~normal that equals~\begin{math} e \end{math} at
		the point of contact. We also have \begin{math} \lvert A(z) \rvert \le C/R \end{math} and
		\begin{math} \lvert g(z) - U'(0) \rvert \le C/R \end{math}, where~\begin{math} U \end{math}
		is the profile in~\textbf{\cref{lem:2-4}}. The constant~\begin{math} C \end{math} and the
		required lower~bound on~\begin{math} R \end{math} may depend
		on~\begin{math} N, p, I \end{math}.
	\end{lemma}
	
	\begin{proof}
		By a~rigid motion and, if~necessary, a~change of sign, we may assume
		that~\begin{math} z = 0 \end{math}, \begin{math} e = -e_{N} \end{math}
		and~\begin{math} v < 0 \end{math} in the ball. These operations preserve both the equation
		and the index~bound. Regularity and the bounds for~\begin{math} A, g \end{math} follow
		from~\textbf{\cref{lem:5-3}}. In the coordinates \begin{math} X = (x, t) \end{math} we
		write~\begin{math} P = R(v - U) \end{math} and~\begin{math} h = U' \end{math}.
		
		\step{The third derivatives in~\(x\)}
		Subtracting the equations for~\begin{math} v, U \end{math}, we see that
		\begin{equation*}
			P = G*f, \qquad f = D_{0}P, \qquad
			D_{0} = 3 - v^{2} - vU - U^{2} \in [0, 3], \qquad f - BP = -(v + 2U)P^{2}/R .
		\end{equation*}
		By~\eqref{eqn:5-8} we may take~\begin{math} \eta = C/R \end{math} in~\eqref{eqn:5-9}. The
		value of~\begin{math} D_{x}^{3}P \end{math} at the center differs from its average against
		the mollifier in~\begin{math} B_{r}(Y) \end{math} by at~most
		\begin{math} r \sup_{B_{1}(Y)} \lvert D^{4}P \rvert \end{math}. Thus
		\begin{equation*}
			\lvert D_{x}^{3}P(Y) \rvert \le C \langle Y \rangle^{J_{*}}
			\left[r^{-N/2 - 3}(R^{-1} \lambda^{-M} + \lambda^{2 - p}) + r \right].
		\end{equation*}
		Let
		\begin{equation*}
			\alpha_{0} = \frac{2 - p}{(M + 2 - p)(N/2 + 4)}, \qquad
			\lambda = R^{-1/(M + 2 - p)}, \qquad r = R^{-\alpha_{0}} .
		\end{equation*}
		With this choice, \begin{math} R^{-1} \lambda^{-M} = \lambda^{2 - p} = r^{N/2 + 4} \end{math}.
		Set~\begin{math} T = R^{\delta} \end{math} with
		\begin{math} 0 < \delta < \alpha_{0}/(J_{*} + 8) \end{math}.
		Since~\begin{math} 2(N + p) < J_{*} \end{math} and \begin{math} 0 < \alpha_{0} < 1 \end{math}, we
		obtain
		\begin{equation*}
			\sup_{B_{4T}} \lvert D_{x}^{3}P \rvert \le C T^{J_{*}}R^{-\alpha_{0}} \le C T^{-8},
			\qquad \sup_{B_{4T}} \lvert f - BP \rvert
			\le C T^{2(N + p)}/R \le C T^{-8},
		\end{equation*}
		by~\eqref{eqn:5-8} and the formula for~\begin{math} f - BP \end{math}.
		
		\step{The quadratic term}
		Put~\begin{math} b(t) = P(0, t) \end{math} and \begin{math} c(t) = \Delta_{x} P(0, t) \end{math}.
		For~\begin{math} d > 0 \end{math}, restrict these functions
		to~\begin{math} [-d, d] \end{math} and extend them by~zero, denoting the extensions
		by~\begin{math} b_{d} \end{math} and~\begin{math} c_{d} \end{math}, respectively.
		For~\begin{math} 1 \le d \le T \end{math}, let~\begin{math} Q_{t} \end{math} be the
		quadratic Taylor polynomial of~\begin{math} P(d x, t) \end{math}
		at~\begin{math} x = 0 \end{math}. Then
		\begin{align*}
			\lvert b(t) \rvert + d^{2} \lvert c(t) \rvert
			&= \lvert Q_{t}(0) \rvert + \lvert \Delta Q_{t}(0) \rvert \le C \lVert Q_{t} \rVert_{L^{1}(B_{1}^{m})}\\
			&\le C d^{-m} \int_{\lvert x \rvert \le d} \lvert P(x, t) \rvert \dd x + CT^{-8}d^{3}
			\qquad (\lvert t \rvert \le d).
		\end{align*}
		The first~inequality follows from the equivalence of norms in finite dimensions and the
		second from the bound on the third derivatives. Integrating and using~\eqref{eqn:5-8}
		together with~\begin{math} N - m = 1 \end{math}, we find
		\begin{equation*}
			\lVert b_{d} \rVert_{1} + d^{2} \lVert c_{d} \rVert_{1}
			\le C d^{N + p - m} \int \lvert P \rvert k_{0} + C T^{-8}d^{4} \le C d^{q} .
		\end{equation*}
		We claim that the trace satisfies
		\begin{equation*}
			\lvert c(t) - \mathcal{T} c_{T}(t) \rvert \le CT^{-2} \qquad (\lvert t \rvert \le T/2).
		\end{equation*}
		To prove this estimate, set~\begin{math} d = T/4 \end{math} and consider the centered
		difference
		\begin{equation*}
			\Delta_{d} P(x, s) = d^{-2} \sum_{i = 1}^{m}
			\big(P(x + de_{i}, s) + P(x - de_{i}, s) - 2P(x, s) \big).
		\end{equation*}
		For \begin{math} \lvert x \rvert, \lvert s \rvert \le T \end{math}, Taylor's formula yields
		\begin{align*}
			\lvert \Delta_{d}P(x, s) - c(s) \rvert
			&\le C(d + \lvert x \rvert) \sup_{B_{4T}} \lvert D_{x}^{3}P \rvert \le CT^{-7},\\
			\lvert \Delta_{d}f(x, s) - B(s)c(s) \rvert
			&\le CT^{-7} + Cd^{-2} \sup_{B_{4T}} \lvert f - BP \rvert \le C'T^{-7}.
		\end{align*}
		For \begin{math} \lvert x \rvert \le d \end{math} and
		\begin{math} \lvert t \rvert \le T/2 \end{math}, we have
		\begin{equation*}
			P(x, t) = \int_{\lvert s \rvert \le T} \int_{\lvert y \rvert \le T}
			G(y, t - s)f(x - y, s) \dd y \dd s + O(1).
		\end{equation*}
		On the omitted region we have \begin{math} \lvert (y, t - s) \rvert \ge T/2 \end{math} and
		\begin{math} \lvert (x - y, s) \rvert \le 3 \lvert (y, t - s) \rvert \end{math}.
		Hence~\textbf{\cref{lem:2-1}} and~\eqref{eqn:5-8} bound the error by
		\begin{math} C \int k_{0} \lvert P \rvert \end{math}. Applying~\begin{math} \Delta_{d} \end{math}
		at~\begin{math} x = 0 \end{math} and extending the integral in~\begin{math} y \end{math}
		over all of~\begin{math} \R^{m} \end{math} in the main term, we obtain
		\begin{align*}
			\lvert c(t) - \mathcal{T} c_{T}(t) \rvert
			&\le C \left(T^{-7}(1 + \lVert G \rVert_{1}) + d^{-2}
			+ \lVert c_{T} \rVert_{1} \int_{\lvert y \rvert > T} \lvert y \rvert^{-N - p} \dd y \right)\\
			&\le C \left(T^{-7} + T^{-2} + T^{q - 2}T^{-q} \right) \le C'T^{-2}.
		\end{align*}
		
		On the complementary region~\begin{math} \lvert t \rvert > T/2 \end{math}, we use
		\begin{math} \rho(t) \le C T^{-1 - 2p} \end{math} and
		\begin{math} \lVert c_{T} \rVert_{1} + \lVert \mathcal{T} c_{T} \rVert_{1} \le C T^{p - 1} \end{math}.
		Combining these bounds with the estimate on the inner interval, we apply~\eqref{eqn:5-10}
		with \begin{math} a_{*} = a_{c_{T}} \end{math} and obtain
		\begin{align*}
			\int \rho \lvert c_{T} - a_{*}h \rvert &\le C(T^{-2} + T^{-1 - 2p}T^{p - 1}) \le CT^{-2},\\
			\lvert c(0) - a_{*}h(0) \rvert &\le CT^{-2} + \int H(-s)B(s) \lvert c_{T} - a_{*}h \rvert (s) \dd s
			\le C'T^{-2},
		\end{align*}
		where we used \begin{math} H \le Ch \end{math} in the last step.
		
		\step{The sign of the trace}
		Set \begin{math} \ell = \sqrt{T} \end{math} and suppose that
		\begin{math} \lvert t \rvert \le \ell/2 \end{math}. In
		\begin{math} b(t) = (G*(D_{0}P))(0, t) \end{math} the contribution from the complement of
		\begin{math} \{\lvert x \rvert \le T, \ \lvert s \rvert \le \ell\} \end{math} is bounded
		above by
		\begin{math} C \int_{\lvert X \rvert \ge \ell}k_{0}P_{+} \le C \ell^{1 - p} \end{math} in
		view of~\textbf{\cref{lem:5-3}} and the fact that~\begin{math} D_{0} \ge 0 \end{math}. In
		the interior we replace \begin{math} D_{0}P \end{math} by~\begin{math} BP \end{math} and
		expand to second order in~\begin{math} x \end{math}. Radial symmetry cancels the odd and
		mixed terms, leaving only the trace~\begin{math} c(s) \end{math} of the quadratic part.
		These cancellations hold also on~\begin{math} \lvert x \rvert > T \end{math}. We can
		therefore integrate the Taylor polynomial over all of~\begin{math} \R^{m} \end{math} at
		a~cost of at~most
		\begin{equation*}
			C \left(T^{-q} \lVert b_{\ell} \rVert_{1} + T^{1 - p} \lVert c_{\ell} \rVert_{1} \right)
			\le C \left((\ell/T)^{q} + (\ell/T)^{p - 1} \right).
		\end{equation*}
		Taylor's remainder contributes at~most
		\begin{math} CT^{-8}T^{3} \lVert G \rVert_{1} \end{math}. For the trace~term, the uniform
		bound~\begin{math} J_{2} \le C \end{math} on the interval gives
		\begin{equation*}
			\left\lvert \int_{-\ell}^{\ell} J_{2}(t - s)B(s)(c(s) - a_{*}h(s)) \dd s \right\rvert
			\le C \ell^{q} \int \rho \lvert c_{T} - a_{*}h \rvert
			\le C \ell^{q - 4} \le C \ell^{1 - p}.
		\end{equation*}
		In the last~inequality we used \begin{math} q - 4 = p - 3 \le 1 - p \end{math}. Collecting
		these bounds, we find
		\begin{equation*}
			b_{\ell}(t) - \mathcal{T} b_{\ell}(t)
			\le a_{*} \int_{-\ell}^{\ell} J_{2}(t - s) \rho(s) \dd s + C \ell^{1 - p}.
		\end{equation*}
		We multiply this inequality by~\begin{math} \rho(t) \end{math} and integrate over
		\begin{math} \lvert t \rvert \le \ell/2 \end{math}. The integral of the left-hand side over
		all of~\begin{math} \R \end{math} vanishes, while the contribution from the complement
		satisfies
		\begin{equation*}
			\int_{\lvert t \rvert > \ell/2} \rho \lvert b_{\ell} - \mathcal{T} b_{\ell} \rvert
			\le C \ell^{-1 - 2p} \lVert b_{\ell} \rVert_{1} \le C \ell^{-p}.
		\end{equation*}
		The coefficient of~\begin{math} a_{*} \end{math} is bounded below by
		\begin{math} \iint_{[-1, 1]^{2}} \rho(t)J_{2}(t - s) \rho(s) \dd s \dd t > 0 \end{math}. It
		follows that \begin{math} a_{*} \ge -C \ell^{1 - p} \end{math} and hence
		\begin{math} c(0) \ge -C \ell^{1 - p} \end{math}. Since
		\begin{math} v_{t}(0) = h(0) + O(R^{-1}) > 0 \end{math}, we obtain
		\begin{equation*}
			H_{-e_{N}}(0) = - \frac{\Delta_{x} v(0)}{v_{t}(0)}
			= - \frac{c(0)}{Rv_{t}(0)} \le C R^{-1 - \delta(p - 1)/2}.
		\end{equation*}
	\end{proof}
	
	\Needspace{5\baselineskip}
	\begin{corollary} \label{cor:5-1}
		Let~\begin{math} v \end{math} be as~in~\textbf{\cref{def:5-1}}, with Morse~index
		at~most~\begin{math} I \end{math}, and write
		\begin{math} X = (x, t) \in \R^{m} \times \R \end{math}. Suppose that, near
		\begin{math} P = (x_{0}, \phi(x_{0})) \in Z \end{math}, all zeros lie on or above the
		graph of a~\begin{math} C^{2} \end{math} function~\begin{math} \phi \end{math} with
		\begin{math} \lvert D \phi(x_{0}) \rvert \le 1 \end{math}. Define
		\begin{equation*}
			\nu_{0} = \frac{(-D \phi(x_{0}), 1)}{\sqrt{1 + \lvert D \phi(x_{0}) \rvert^{2}}},
			\qquad
			B(z) = \frac{\mathrm{Id}}{\sqrt{1 + \lvert z \rvert^{2}}} -
			\frac{z \otimes z}{(1 + \lvert z \rvert^{2})^{3/2}}.
		\end{equation*}
		Suppose that \begin{math} B_{r}(P - r \nu_{0}) \subset \{v < 0\} \end{math} for~some
		sufficiently large~\begin{math} r \end{math}. Then the zero~set
		near~\begin{math} P \end{math} is a~smooth graph~\begin{math} t = f(x) \end{math}.
		For~\begin{math} \gamma>0 \end{math} as in~\textbf{\cref{lem:5-6}}, we have at~\begin{math} x_0 \end{math}
		\begin{equation} \label{eqn:5-12}
			\begin{aligned}
				B(D \phi):D^{2} \phi &\le C r^{-1 - \gamma},\\
				\lvert D^{2}f \rvert &\le C \big(\lvert D^{2} \phi \rvert + r^{-1 - \gamma} \big).
			\end{aligned}
		\end{equation}
		With~\begin{math} U \end{math} denoting the centered layer from~\textbf{\cref{lem:2-4}},
		we also have
		\begin{equation} \label{eqn:5-13}
			\lvert v(P + Y) - U(\nu_{0} \cdot Y) \rvert \le C r^{-1} \langle Y \rangle^{N + p}
			\qquad \textnormal{for all }Y \in \R^{N}.
		\end{equation}
		For fixed~\begin{math} N, p, I \end{math}, the constants are uniform over all such graphs
		and solutions.
	\end{corollary}
	
	\begin{proof}
		After translating \begin{math} P \end{math} to the~origin and rotating
		\begin{math} \nu_{0} \end{math} to~\begin{math} e_{N} \end{math}, we
		apply~\textbf{\cref{lem:5-3}} and~\eqref{eqn:5-8} with~\begin{math} j = 0 \end{math}.
		Returning to the original coordinates, we obtain~\eqref{eqn:5-13} and
		\begin{math} Dv(P) = g(P) \nu_{0} \end{math}. In~particular
		\begin{math} Dv(P) \cdot e_{N} > 0 \end{math}, and the implicit function theorem
		represents the zero~set near~\begin{math} P \end{math} as a~smooth
		graph~\begin{math} t = f(x) \end{math}. As~\begin{math} f - \phi \end{math} has a~local
		minimum at~\begin{math} x_{0} \end{math}, we obtain
		\begin{equation*}
			Df(x_{0}) = D \phi(x_{0}), \qquad E = D^{2}f(x_{0}) - D^{2} \phi(x_{0}) \ge 0.
		\end{equation*}
		
		We orient the graph by the downward unit~normal
		\begin{math} n = (Df, -1)/\sqrt{1 + \lvert Df \rvert^{2}} \end{math} pointing into the ball
		where the solution is negative, and extend~\begin{math} n \end{math} independently
		of~\begin{math} t \end{math}. The identity~\begin{math} \lvert n \rvert = 1 \end{math}
		implies \begin{math} n \cdot D_{n} n = 0 \end{math}, so the divergence
		of~\begin{math} n \end{math} equals its tangential divergence. We can therefore
		use~\eqref{eqn:5-11} of~\textbf{\cref{lem:5-6}} to write
		\begin{equation*}
			B(D \phi):D^{2}f
			= \Div_{x} \frac{Df}{\sqrt{1 + \lvert Df \rvert^{2}}}
			= H_{-\nu_{0}}(P) \le C r^{-1 - \gamma}.
		\end{equation*}
		The eigenvalues of~\begin{math} B(D \phi) \end{math} lie
		in~\begin{math} [2^{-3/2}, 1] \end{math}. Consequently,
		\begin{equation*}
			2^{-3/2} \lvert E \rvert \le 2^{-3/2} \tr E
			\le B(D \phi):E \le C r^{-1 - \gamma} - B(D \phi):D^{2} \phi .
		\end{equation*}
		This proves both inequalities in~\eqref{eqn:5-12}.
	\end{proof}

	\section{The first variation and mean curvature of the zero set}\label{sec:6}
	In this section we take~\begin{math} v = u \end{math} in~\textbf{\cref{def:5-1}}.
	
	\subsection{The diameter of the tangent balls}\label{subsec:6-1}
	\begin{definition} \label{def:6-1}
		For~\begin{math} z \in S \end{math}, define the diameter~\begin{math} D(z) \end{math} by
		\begin{equation} \label{eqn:6-1}
			D(z) = \inf_{y \in Z, \ y \ne z}
			\frac{\lvert y - z \rvert^{2}}{\lvert \mathbf{n}(z) \cdot (y - z) \rvert}.
		\end{equation}
		We interpret both the infimum of the empty set and any quotient with zero denominator
		as~\begin{math} +\infty \end{math}. On~\begin{math} Z \setminus S \end{math} we
		set~\begin{math} D = 0 \end{math}. We also define
		\begin{equation} \label{eqn:6-2}
			L(X) = \inf_{z \in Z} \big(1 + D(z) + \lvert X - z \rvert \big), \qquad
			\M_{x}(t) = 1 + \sup_{1 \le s \le t} s^{-m} V_{x}(s) \quad \textnormal{for all }t \ge 1.
		\end{equation}
		We write~\begin{math} D_{1} = 1 + D \end{math} and, for~\begin{math} P \in S \end{math},
		set \begin{math} N_{P} = \mathbf{n}(P) \end{math} and
		\begin{math} \Pi = I - N_{P} \otimes N_{P} \end{math}.
	\end{definition}
	
	\Needspace{5\baselineskip}
	\begin{lemma} \label{lem:6-1}
		Let~\begin{math} D \end{math} and~\begin{math} L \end{math} be
		as~in~\textbf{\cref{def:6-1}}. Then~\begin{math} D \end{math} is Borel measurable.
		For~each~\begin{math} z \in S \end{math}, \begin{math} D(z) > 0 \end{math} is the supremum
		of the common diameters of pairs of open balls tangent at~\begin{math} z \end{math}, one
		on each~side of the zero~set, with neither ball containing a~zero. At singular zeros we
		retain the convention \begin{math} D = 0 \end{math}. If~\begin{math} D(z) \end{math} is
		infinite at one regular zero, then~\begin{math} u \end{math} is a~planar layer
		and~\begin{math} D \end{math} is infinite on all of~\begin{math} Z \end{math}. Hence
		finiteness of~\begin{math} L \end{math} implies that~\begin{math} D \end{math} is finite
		at every~zero. At regular zeros the absolute values of the principal curvatures are
		bounded by~\begin{math} 2/D \end{math}. If~\begin{math} L \end{math} is finite at one
		point, it is finite everywhere. In this case~\begin{math} L \ge 1 \end{math}
		and~\begin{math} L \end{math} is 1-Lipschitz. For~all~\begin{math} \ell, r > 0 \end{math}
		we have
		\begin{equation*}
			\mathcal{H}^{m}\{z \in S \cap B_{r}(x): D(z) \ge \ell\}
			\le C(r^{m} + r^{N}/\ell).
		\end{equation*}
		For~\begin{math} D(z) \end{math} sufficiently large, we
		have~\begin{math} z \in S_{b} \end{math} for~each fixed
		\begin{math} 0 < b < U'(0)/2 \end{math}, where~\begin{math} U \end{math} is the centered
		layer in~\textbf{Lemma~\ref{lem:2-4}}.
	\end{lemma}
	
	\begin{proof}
		By~\textbf{\cref{lem:2-3}} and the implicit function theorem, the regular
		zero~set~\begin{math} S \end{math} is locally a~smooth graph. Denote the centered layer
		by~\begin{math} U \end{math}. For~each~\begin{math} y \in Z \end{math} the strict sublevel
		sets of the quotient in~\eqref{eqn:6-1} are open in
		\begin{math} S \setminus \{y\} \end{math}. Their unions over~\begin{math} y \end{math} are
		the strict sublevel sets of~\begin{math} D \end{math} on~\begin{math} S \end{math},
		proving Borel measurability. Taylor's formula on the graph gives
		\begin{math} \lvert \mathbf{n}(z) \cdot (y - z) \rvert \le C_{z} \lvert y - z \rvert^{2} \end{math}
		for~\begin{math} y \in Z \end{math} near~\begin{math} z \end{math}. Elsewhere the quotient
		in~\eqref{eqn:6-1} is at~least~\begin{math} \lvert y - z \rvert \end{math}, so
		\begin{math} D(z) > 0 \end{math}.
		
		To relate the quotient to the tangent balls, we compute for~\begin{math} d > 0 \end{math}
		and \begin{math} y \in Z \setminus \{z\} \end{math}
		\begin{equation*}
			\left\lvert y - z \mp \frac{d}{2} \mathbf{n}(z) \right\rvert^{2} - \frac{d^{2}}{4}
			= \lvert y - z \rvert^{2} \mp d \mathbf{n}(z) \cdot (y - z).
		\end{equation*}
		The two open balls therefore contain no zeros precisely
		when~\begin{math} d \le D(z) \end{math}. If we let~\begin{math} y \end{math} tend
		to~\begin{math} z \end{math} along a~principal direction with curvature
		\begin{math} \kappa_{i} \end{math}, Taylor's formula gives
		\begin{equation*}
			\frac{\lvert \kappa_{i} \rvert}{2}
			= \lim_{y \longrightarrow z} \frac{\lvert \mathbf{n}(z) \cdot (y - z) \rvert}{\lvert y - z \rvert^{2}}
			\le \frac{1}{D(z)}.
		\end{equation*}
		The solution~\begin{math} v \end{math} in~\textbf{\cref{def:5-1}} satisfies
		\begin{math} v(z - t \mathbf{n}(z)) = -tg(z) + o(t) < 0 \end{math} for~all sufficiently
		small~\begin{math} t > 0 \end{math}. Since the lower ball is connected and contains no
		zeros, \begin{math} v < 0 \end{math} throughout that ball. By~\textbf{\cref{lem:5-3}} we
		have, for \begin{math} 1 \ll d \le D(z) \end{math},
		\begin{equation*}
			\lvert g(z) - U'(0) \rvert +
			\sup_{Y} \frac{\lvert v(z + Y) - U(\mathbf{n}(z) \cdot Y) \rvert}{\langle Y \rangle^{N + p}}
			\le C/d .
		\end{equation*}
		If~\begin{math} D(z) = \infty \end{math}, we let~\begin{math} d \to \infty \end{math} and
		obtain \begin{math} v(z + Y) = U(\mathbf{n}(z) \cdot Y) \end{math}
		for~every~\begin{math} Y \end{math}. Undoing the rigid motion shows
		that~\begin{math} u \end{math} is a~layer. All chords are then tangential and
		\begin{math} D = L = \infty \end{math} on~\begin{math} Z \end{math}. If
		\begin{math} L(X_{0}) < \infty \end{math}, we have
		\begin{math} 1 \le L(X) \le L(X_{0}) + \lvert X - X_{0} \rvert \end{math}
		by~\eqref{eqn:6-2}. Interchanging \begin{math} X \end{math}
		and~\begin{math} X_{0} \end{math} yields the Lipschitz bound.
		
		To prove the area estimate, consider the map
		\begin{math} F(z, t) = z + t \mathbf{n}(z) \end{math} for
		\begin{math} z \in S \cap B_{r}(x) \end{math} with~\begin{math} D(z) \ge \ell \end{math}
		and \begin{math} \lvert t \rvert < \min (\ell, r)/4 \end{math}. By~\eqref{eqn:6-1},
		for~every \begin{math} y \in Z \setminus \{z\} \end{math} we have
		\begin{align*}
			\lvert F(z, t) - y \rvert^{2} - \lvert F(z, t) - z \rvert^{2}
			&\ge (1 - 2 \lvert t \rvert/\ell) \lvert y - z \rvert^{2} > 0.
		\end{align*}
		Thus \begin{math} z \end{math} is the unique zero nearest
		to~\begin{math} F(z, t) \end{math}, so \begin{math} F \end{math} is injective. The
		curvature estimate bounds the Jacobian of~\begin{math} F \end{math} from below
		by~\begin{math} 2^{-m} \end{math}. Since the image of~\begin{math} F \end{math} lies
		in~\begin{math} B_{2r}(x) \end{math}, applying the area~formula in a~countable family of
		coordinate charts gives
		\begin{equation*}
			2^{-m - 1} \min (\ell, r) \, \mathcal{H}^{m}\{z \in S \cap B_{r}(x):D(z) \ge \ell\}
			\le \lvert B_{2r}(x) \rvert,
		\end{equation*}
		which proves the area estimate.
	\end{proof}
	
	\subsection{Comparison of area and total variation}\label{subsec:6-2}
	Recall that \begin{math} \mu = \HH^{m}\lfloor S_{b} \end{math}.
	
	\begin{proposition} \label{prop:6-1}
		Fix \begin{math} 0 < b < \layer'(0)/4 \end{math}. There exists
		\begin{math} \varepsilon_{*} > 0 \end{math} such~that
		for~every~\begin{math} r \ge 2 \end{math},
		\begin{equation} \label{eqn:6-3}
			\mu(B_{r}(z)) \le C V_{z}(2r), \qquad
			V_{z}(r) \le C \mu(B_{2r}(z)) + C r^{m - \varepsilon_{*}}.
		\end{equation}
		Suppose that the~\begin{math} C^{1} \end{math} scalar test
		function~\begin{math} f \end{math} and the~\begin{math} C^{2} \end{math} vector
		field~\begin{math} X \end{math} are supported in~\begin{math} B_{R}(z) \end{math},
		with~\begin{math} R \ge 2 \end{math}, and satisfy
		\begin{math} \lvert f \rvert + R \lvert Df \rvert + \lvert DX \rvert + R \lvert D^{2}X \rvert \le 1 \end{math}.
		There exist constants~\begin{math} C_{0} \ge 2 \end{math}
		and~\begin{math} \delta > 0 \end{math}, independent of the center, the radius and the test
		functions, for which
		\begin{equation} \label{eqn:6-4}
			\left\lvert \int f g - 2 \int f \dd \mu \right\rvert+
			\left\lvert \int \Pi:DX \dd \mu \right\rvert \le
			C R^{-\delta}(V_{z}(C_{0}R) + R^{m}).
		\end{equation}
		The constants are uniform for stable solutions. After
		decreasing~\begin{math} \delta \end{math} if~necessary, we also have, for~some
		\begin{math} c > 0 \end{math},
		\begin{equation*}
			\mu \big(B_{R}(z) \cap \{D < cR^{1/[40(N + 2)]}\} \big)
			\le C R^{-\delta} \big(V_{z}(C_{0}R) + R^{m} \big).
		\end{equation*}
	\end{proposition}
	
	\begin{proof}
		We begin with the first~inequality in~\eqref{eqn:6-3}.
		Fix~\begin{math} b < U'(0)/4 \end{math} as~in the statement,
		where~\begin{math} U = \layer \end{math} is the layer in~\textbf{\cref{lem:2-4}}.
		Throughout the proof, write~\begin{math} h = U' \end{math},
		\begin{math} B_{r} = B_{r}(z) \end{math}, and \begin{math} V(r) = V_{z}(r) \end{math}.
		Choose \begin{math} \rho \in (0, 1/4) \end{math} so~that
		\begin{math} 2 \rho \lVert D^{2}v \rVert_{\infty} \le b/2 \end{math}.
		For~\begin{math} P \in S_{b} \end{math}, we have
		\begin{math} \partial_{N_{P}}v \ge b/2 \end{math}
		in~\begin{math} B_{2 \rho}(P) \end{math}. The zeros in this ball therefore form a~graph of
		bounded slope over their projection. It follows that
		\begin{equation*}
			\mu(B_{2 \rho}(P)) \le C_{b} \rho^{m}
			\le C_{b, \rho} \int_{B_{\rho}(P)}g .
		\end{equation*}
		We sum over a~maximal disjoint family of~\begin{math} \rho \end{math}-balls with centers
		in \begin{math} S_{b} \cap B_{r} \end{math}. This proves the first~inequality and at
		the~same time bounds~\begin{math} \mu \end{math} uniformly on balls of radius one.
		
		\proofstep{An estimate for the stress tensor.}
		Write \begin{math} \mathcal{T} = eI - M \end{math} for the stress tensor
		of~\begin{math} u = v \end{math} as~in~\textbf{\cref{lem:3-2}}. The
		identity~\eqref{eqn:3-3} and the pointwise inequality
		\begin{math} \lvert M \rvert \le \tr M \le 2e \end{math} give
		\begin{equation} \label{eqn:6-5}
			\int \mathcal{T}:DX = 0, \qquad \lvert \mathcal{T} \rvert \le C e .
		\end{equation}
		To estimate the tensor away from the zero~set, we use~\eqref{eqn:4-6} with
		\begin{math} h_{c} = g \mathbf{1}_{\{\lvert v \rvert < \sqrt{2/3}\}} \end{math}
		and~\begin{math} T = 2R \end{math}. In view of~\eqref{eqn:4-3}, the support
		of~\begin{math} h_{c} \end{math} lies within a~fixed distance
		of~\begin{math} Z \end{math}. Hence, whenever \begin{math} \dist (Y, Z) > 6l \end{math}
		and~\begin{math} l \end{math} is sufficiently large, we have
		\begin{equation*}
			g(Y) + \lvert \mathcal{T}(Y) \rvert \le C R^{-p}
			+C \int_{l < \lvert H \rvert < 2R} L_{0}(H)g(Y - H) \dd H .
		\end{equation*}
		If~\begin{math} Y \in B_{2R} \end{math} and~\begin{math} \lvert H \rvert < 2R \end{math},
		then \begin{math} Y - H \in B_{4R} \end{math}. Tonelli's theorem therefore gives
		\begin{equation} \label{eqn:6-6}
			\int_{B_{2R} \cap \{\dist (\cdot, Z) > 6l\}}
			(g + \lvert \mathcal{T} \rvert)
			\le C R^{N - p} + C V(4R) \int_{l}^{\infty} t^{-p} \dd t
			\le C_{p}(R^{N - p} + l^{1 - p}V(4R)).
		\end{equation}
		
		\proofstep{Computation of the stress tensor for a planar layer.}
		Integrating the Poisson kernel as~in~\eqref{eqn:2-4} gives
		\begin{math} \int_{\R^{m}}P_{y}(x, t) \dd x = P_{y}^{(1)}(t) \end{math}.
		Let~\begin{math} e_{U}, M_{U} \end{math} denote the one-dimensional quantities
		from~\textbf{\cref{lem:3-2}}. Since
		\begin{math} \mathcal{C}_{U} = \{\lvert U \rvert < \sqrt{2/3}\} \end{math} is bounded, we
		can apply~\eqref{eqn:4-6} with~\begin{math} T = \infty \end{math},
		\begin{math} N = 1 \end{math}, and
		\begin{math} L_{0}(t) = \lvert t \rvert^{1 - p}/(1 + \lvert t \rvert) \in L^{1}(\R) \end{math}
		to obtain
		\begin{equation*}
			0 \le M_{U}(t) \le 2e_{U}(t)
			\le C \big(L_{0}*(U' \mathbf{1}_{\mathcal{C}_{U}}) \big)(t)
			\le C'(1 + \lvert t \rvert)^{-p}.
		\end{equation*}
		By~\eqref{eqn:3-3}, \begin{math} (e_{U} - M_{U})' = 0 \end{math}.
		Since~\begin{math} p > 1 \end{math}, both functions are integrable, so
		\begin{math} e_{U} = M_{U} \end{math} almost~everywhere. For a~layer with
		normal~\begin{math} e_{\mathrm{n}} \end{math}, we obtain
		\begin{align*}
			\mathcal{T}_{U}(t) &= e_{U}(t)(I - e_{\mathrm{n}} \otimes e_{\mathrm{n}}),\\
			\int_{\R} \mathcal{T}_{U}(t) \dd t
			&= \sigma_{p}(I - e_{\mathrm{n}} \otimes e_{\mathrm{n}}), \qquad
			\sigma_{p} = \int_{\R} e_{U}(t) \dd t > 0 .
		\end{align*}
		
		\proofstep{Comparison with the planar layer near a regular zero.}
		We make the comparison on two scales, \begin{math} r = R^{1/[40(N + 2)]} \end{math} and
		\begin{math} l = r^{1/[8(N + 2)]} \end{math}. Let~\begin{math} \lambda_{i} \end{math} be
		a~smooth partition of unity subordinate to the balls of radius~\begin{math} 3l \end{math}
		with centers on the lattice \begin{math} (l/\sqrt{N})\mathbb{Z}^{N} \end{math}, chosen
		so~that \begin{math} \lvert D \lambda_{i} \rvert \le C/l \end{math}. Among the balls meeting
		\begin{math} B_{R} \end{math}, those at distance~\begin{math} > 6l \end{math}
		from~\begin{math} Z \end{math} have already been treated in~\eqref{eqn:6-6}. For~each
		remaining ball choose a~zero~\begin{math} P_{i} \end{math} within
		distance~\begin{math} 10l \end{math} of its center. Discard the indices for which
		\begin{math} \A(B_{10r}(P_{i})^{2}) > R^{-1/2} \end{math}. The area estimate on unit balls
		and the bound~\begin{math} e + g \le C \end{math} give an error of
		at~most~\begin{math} Cl^{N} \end{math} for~each discarded index. To sum these errors, we
		use the overlap bound
		\begin{math} \sum_{i} \mathbf{1}_{B_{10r}(P_{i})} \le C(r/l)^{N} \mathbf{1}_{B_{2R}} \end{math}.
		Combining~\eqref{eqn:5-5} (with both radii equal to~\begin{math} 2R \end{math})
		with~\eqref{eqn:2-9}, we bound the sum over the discarded indices by
		\begin{align*}
			C l^{N} R^{1/2} \sum_{i} \A(B_{10r}(P_{i})^{2})
			&\le C r^{N} R^{1/2} \big[R^{-2}(V_{z}(6R) + R^{N - p}) + C_{u} \big]\\
			&\le C(1 + C_{u}) R^{-\delta}(V_{z}(CR) + R^{m}).
		\end{align*}
		Here~\begin{math} C_{u} \end{math} is the error constant in~\eqref{eqn:2-9} and vanishes for
		stable solutions. Since \begin{math} r^{N} R^{1/2} = R^{1/2 + N/[40(N + 2)]} \end{math}
		and~\begin{math} m \ge 1 \end{math}, we may take~\begin{math} \delta = 1/4 \end{math} in this
		estimate. For~each retained index we have~\begin{math} g \ge 2b \end{math} on
		\begin{math} Z \cap B_{5r}(P_{i}) \end{math} for~all sufficiently
		large~\begin{math} R \end{math}. Otherwise we could translate a~sequence of zeros
		violating this bound to the~origin and extract a~smooth limit. Fatou's lemma would give
		\begin{math} \A_{\infty}(B_{s}^{2}) = 0 \end{math} for~every~\begin{math} s \end{math},
		while \begin{math} g_{\infty}(0) \le 2b < \layer'(0) \end{math}, contrary to
		\textbf{\cref{lem:5-1}}. Consider two~points in~\begin{math} B_{4r}(P_{i}) \end{math} with
		gradient lengths~\begin{math} \ge b \end{math} and unit gradient directions
		a~distance~\begin{math} \beta > 0 \end{math} apart. On the balls of
		radius~\begin{math} c_{b} \beta \end{math} about these points the gradients have length
		at~least~\begin{math} b/2 \end{math} and their directions stay
		at~least~\begin{math} \beta/2 \end{math} apart by~\textbf{\cref{lem:2-3}}. Integration
		over the product of the two~balls gives
		\begin{equation*}
			c r^{-N - p} \beta^{2N + 2} \le \A(B_{10r}(P_{i})^{2}) \le R^{-1/2}
			= r^{-20(N + 2)}.
		\end{equation*}
		Since \begin{math} N + p - 20(N + 2) < -4(2N + 2) \end{math}, this gives
		\begin{math} \beta \le Cr^{-4} \end{math}. Within the ball all crossings along a~line
		parallel to~\begin{math} N_{P_{i}} \end{math} are increasing, so each such line crosses
		at~most once. We lift straight segments from~\begin{math} P_{i} \end{math} to obtain
		a~graph~\begin{math} \phi \end{math} on the disk of radius~\begin{math} 3r \end{math} with
		\begin{math} \lvert D \phi \rvert \le Cr^{-4} \end{math}. This slope~bound keeps the lifts
		in~\begin{math} B_{4r}(P_{i}) \end{math}, and the lower~bound on the gradient ensures
		their continuation. Implicit differentiation and~\textbf{\cref{lem:2-3}} give a~uniform
		bound on~\begin{math} D^{3} \phi \end{math}. Taking difference quotients
		of~\begin{math} D \phi \end{math} with step~\begin{math} r^{-2} \end{math} on the disk of
		radius~\begin{math} 2r \end{math}, we find
		\begin{equation*}
			\lVert D^{2} \phi \rVert_{\infty} \le C(r^{-4}/r^{-2} + r^{-2} \lVert D^{3} \phi \rVert_{\infty})
			\le Cr^{-2} = o(1/r).
		\end{equation*}
		Take \begin{math} Q \in Z \cap B_{r}(P_{i}) \end{math} and
		\begin{math} Q' \in Z \setminus \{Q\} \end{math}. When
		\begin{math} \lvert Q' - Q \rvert < r/2 \end{math}, both~points lie on the graph, so
		Taylor's formula applies. For the remaining chords the Cauchy--Schwarz inequality
		suffices. We obtain
		\begin{align*}
			\frac{\lvert \mathbf{n}(Q) \cdot (Q' - Q) \rvert}{\lvert Q' - Q \rvert^{2}}
			\le \begin{cases}
				C r^{-2}, & \lvert Q' - Q \rvert < r/2,\\
				2/r, & \lvert Q' - Q \rvert \ge r/2.
			\end{cases}
		\end{align*}
		By~\eqref{eqn:6-1}, \begin{math} D(Q) \ge cr \end{math} on
		\begin{math} Z \cap B_{r}(P_{i}) \end{math}. In~particular, the bound holds
		at~\begin{math} P_{i} \end{math} and throughout the cell,
		since~\begin{math} 13l < r \end{math}. By~\textbf{\cref{lem:6-1}}, the
		set~\begin{math} \{D < cr\} \end{math} is measurable, and its area
		in~\begin{math} B_{R} \end{math} is bounded by the sum over the discarded cells.
		Put~\begin{math} P = P_{i} \end{math}, \begin{math} e = N_{P} \end{math},
		\begin{math} t = (Y - P) \cdot e \end{math} and \begin{math} w_{*}(Y) = v(Y) - U(t) \end{math}.
		By~\textbf{\cref{lem:6-1}}, the ball \begin{math} B_{cr/2}(P - (cr/2)e) \end{math} contains
		no zeros. Since \begin{math} v(P - he) = -hg(P) + o(h) < 0 \end{math} for
		small~\begin{math} h > 0 \end{math}, we have~\begin{math} v < 0 \end{math} throughout this
		ball. We may therefore apply~\textbf{\cref{lem:5-3}}. Recalling that
		\begin{math} r = l^{8(N + 2)} \end{math}, we obtain
		\begin{equation*}
			\lVert w_{*} \rVert_{C^{1}(B_{2l^{4}}(P))}
			\le C r^{-1}(1 + 2l^{4})^{N + p} \le C l^{-4}
		\end{equation*}
		since \begin{math} 4(N + p) + 4 < 8(N + 2) \end{math}. For a~point in the cell,
		\begin{math} \lvert Y - P \rvert \le 13l \end{math}. We split the integral for the energy
		density of the difference at distance~\begin{math} l^{4} \end{math} and
		use~\begin{math} \lvert w_{*} \rvert \le 2 \end{math} in the outer part to obtain
		\begin{equation*}
			\Gamma_{w_{*}}(Y)
			\le C l^{-8} \int_{0}^{\infty} \min (1, s^{2})s^{-1 - p} \dd s
			+C \int_{l^{4}}^{\infty} s^{-1 - p} \dd s
			\le C l^{-4p}.
		\end{equation*}
		Applying~\eqref{eqn:3-1}, we see that the \begin{math} L^{2}(d_{p}y^{1 - p}dy) \end{math}
		norm of \begin{math} D \mathcal{P}w_{*}(Y, \cdot) \end{math} is
		at~most~\begin{math} C l^{-2p} \end{math}. The analogous norms for the two solutions are
		uniformly bounded. To compare their tensor products we use
		\begin{math} \lvert a \otimes a - b \otimes b \rvert \le (\lvert a \rvert + \lvert b \rvert) \lvert a - b \rvert \end{math}
		and the Cauchy--Schwarz inequality in~\begin{math} y \end{math}. The Lipschitz bound
		for~\begin{math} W_{0} \end{math} then gives
		\begin{equation*}
			\lvert g(Y) - h(t) \rvert + \lvert \mathcal{T}(Y) - \mathcal{T}_{U}(t) \rvert
			\le C(l^{-4} + l^{-2p}).
		\end{equation*}
		The error integrated over one cell is at~most
		\begin{math} Cl^{N}(l^{-4} + l^{-2p}) \le Cl^{m} l^{1 - p} \end{math}. Along each
		normal~line we replace \begin{math} \lambda_{i} f \end{math} and
		\begin{math} \lambda_{i} DX \end{math} by their values at~\begin{math} t = 0 \end{math}.
		Per unit of projected area the resulting error is at~most
		\begin{equation*}
			C \int_{0}^{\infty} \min (1, t/l)(1 + t)^{-p} \dd t
			\le C_{p} \left(l^{-1} \int_{0}^{l} (1 + t)^{1 - p} \dd t + l^{1 - p} \right)
			\le C'_{p} l^{1 - p}.
		\end{equation*}
		Both products are bounded by one and have slope at~most~\begin{math} C/l \end{math}. Their
		support projects onto a~set of measure~\begin{math} O(l^{m}) \end{math}.
		
		The normal integrals are~\begin{math} 2 \end{math} and
		\begin{math} \sigma_{p}(I - e \otimes e) \end{math}, respectively. We pass from the~plane
		to the zero~set, replacing the fixed projection by~\begin{math} \Pi \end{math}. The
		area~formula bounds the resulting error by \begin{math} C l^{m} r^{-4} \end{math}. Indeed,
		in addition to the slope~bound, we have a~height bound
		of~\begin{math} C lr^{-4} \end{math} on the disk of radius~\begin{math} 14l \end{math},
		and no~other sheet meets the support. To count the cells we use
		\begin{math} V_{P}(20l) \ge c l^{m} \end{math}, which follows by comparing derivatives
		along the normal lines for~\begin{math} \lvert t \rvert \le 1 \end{math}. The balls
		\begin{math} B_{20l}(P_{i}) \end{math} have bounded overlap by construction of the
		lattice. Summing over the cells, we find
		\begin{align*}
			&\left\lvert \int f \, d \nu - 2 \int f \, d \mu \right\rvert
			+ \left\lvert \int \mathcal{T}:DX - \sigma_{p} \int \Pi:DX \, d \mu \right\rvert
			\\
			& \qquad \le C(l^{1 - p}V(6R) + R^{N - p}) + C R^{-\delta}(V(C_{0}R) + R^{m}).
		\end{align*}
		Combining this with~\eqref{eqn:6-5} and reducing \begin{math} \delta \end{math}
		if~necessary gives~\eqref{eqn:6-4}. For the second~inequality in~\eqref{eqn:6-3}, choose
		an integer~\begin{math} k \end{math} with~\begin{math} k \delta > 2 \end{math} and set
		\begin{math} r_{i} = (1 + i/k)r \end{math}. We cover~\begin{math} B_{r_{i}}(x) \end{math}
		by balls of radius~\begin{math} r/(4kC_{0}) \end{math} and use~\eqref{eqn:6-4} with
		cutoffs supported in the concentric balls of twice~the~radius. Summing over the cover
		gives, for large~\begin{math} r \end{math},
		\begin{equation*}
			V_{x}(r_{i}) \le C_{k} \mu(B_{2r}(x))
			+C_{k} r^{-\delta} \big(V_{x}(r_{i + 1}) + r^{m} \big).
		\end{equation*}
		After iteration, the uniform gradient~bound gives
		\begin{math} C_{k} r^{-k \delta}V_{x}(2r) \le C'_{k} r^{m - 1} \end{math} for the last
		variation term. We can therefore take
		\begin{math} \varepsilon_{*} = \min (\delta, 1) \end{math}, increasing the constant
		if~necessary for bounded radii.
	\end{proof}
	
	\subsection{Propagation of bounds on total variation}\label{subsec:6-3}
	Recall the definition
	\begin{math} \M_{x}(t) = 1 + \sup_{1 \le v \le t}v^{-m}V_{x}(v) \end{math}. For a~smooth
	nonincreasing cutoff~\begin{math} \varphi \end{math} equal to~one
	on~\begin{math} [0, 1] \end{math} and zero on~\begin{math} [2, \infty) \end{math}, write
	\begin{equation*}
		c_{\varphi} = \int_{\R^{m}} \varphi(\lvert x \rvert) \dd x, \quad
		\Theta_{z}(t) = (c_{\varphi} t^{m})^{-1} \int \varphi(\lvert P - z \rvert/t) \dd \mu, \quad
		E_{z}(t) = 1 + (\Lambda t)^{-m}V_{z}(\Lambda t).
	\end{equation*}
	Choose~\begin{math} \Lambda \end{math} so~that \begin{math} \Lambda \ge 5C_{0} \end{math} and
	take~\begin{math} \delta > 0 \end{math} as~in~\eqref{eqn:6-4}. For fixed
	\begin{math} 0 < b < \layer'(0)/4 \end{math} and~\begin{math} \varphi \end{math}, the constants
	in~\eqref{eqn:6-7}--\eqref{eqn:6-9}, including \begin{math} \Lambda \end{math},
	\begin{math} \delta \end{math} and~\begin{math} C_{1} > 0 \end{math}, can be chosen uniformly
	over all stable solutions and over all rigid motions and sign changes of a~fixed solution
	of finite Morse~index. Indeed, the argument uses only~\textbf{\cref{lem:2-3,prop:6-1}} and
	the definition of~\begin{math} D \end{math}, all of which are invariant under these
	transformations. The first~inequality below holds
	for~every~\begin{math} x \in \R^{N} \end{math} and every~\begin{math} t \ge 2 \end{math}.
	The second holds for~\begin{math} z \in S \end{math} and
	\begin{math} 2 \le t \le d \le D(z) \end{math}.
	\begin{equation} \label{eqn:6-7}
		t \Theta_{x}'(t) \ge -Ct^{-\delta} E_{x}(t), \qquad
		\lvert t \Theta_{z}'(t) \rvert \le C(t/d + t^{-\delta})E_{z}(t).
	\end{equation}
	Write~\begin{math} v = \lvert P - z \rvert/t \end{math} and define the
	unit~vector~\begin{math} e \end{math} by
	\begin{math} e = (P - z)/\lvert P - z \rvert \end{math}. For the test field
	\begin{math} X(P) = \varphi(v)(P - z) \end{math}, we have
	\begin{equation*}
		\Pi:DX = m \varphi(v) + v \varphi'(v)(1 - \lvert N_{P} \cdot e \rvert^{2}),
		\qquad
		c_{\varphi} t \Theta'_{z}(t)
		= -t^{-m} \int (m \varphi(v) + v \varphi'(v)) \dd \mu .
	\end{equation*}
	Since \begin{math} \supp X \subset \overline{B}_{2t}(z) \subset B_{3t}(z) \end{math} and
	\begin{math} \lvert DX \rvert + 3t \lvert D^{2}X \rvert \le C \end{math}, we may
	apply~\eqref{eqn:6-4} in~\begin{math} B_{3t}(z) \end{math} to~\begin{math} X/C \end{math}.
	Our choice \begin{math} \Lambda \ge 5C_{0} \end{math} gives
	\begin{equation*}
		c_{\varphi} t \Theta_{z}'(t)
		= t^{-m} \int -v \varphi'(v)
		\lvert N_{P} \cdot \widehat{P - z} \rvert^{2} \dd \mu + O(t^{-\delta}E_{z}(t)).
	\end{equation*}
	Since~\begin{math} \varphi \end{math} is nonincreasing, the integral on the right is
	nonnegative. This proves the first~inequality in~\eqref{eqn:6-7}. For the second, note that
	at a~regular center~\begin{math} z \end{math} we have
	\begin{math} \lvert (P - z) \cdot N_{z} \rvert \le \lvert P - z \rvert^{2}/D(z) \end{math}.
	Taking \begin{math} Y = \varphi(v/2)((P - z) \cdot N_{z})N_{z} \end{math} gives
	\begin{equation*}
		\Pi:DY = \varphi(v/2) \lvert \Pi N_{z} \rvert^{2} +
		\frac{\varphi'(v/2)}{2t} \big((P - z) \cdot N_{z} \big)(\Pi e \cdot N_{z}).
	\end{equation*}
	The last~term is bounded by~\begin{math} Ct/D(z) \end{math} on its support. We
	apply~\eqref{eqn:6-4} to~\begin{math} Y/C \end{math} in~\begin{math} B_{5t}(z) \end{math},
	which is permissible since \begin{math} \supp Y \subset \overline{B}_{4t}(z) \end{math}. This
	gives
	\begin{equation*}
		t^{-m} \int_{B_{2t}(z)} \lvert \Pi N_{z} \rvert^{2} \dd \mu
		\le C(t/D(z) + t^{-\delta})E_{z}(t).
	\end{equation*}
	Since
	\begin{math} \lvert N_{P} - (N_{P} \cdot N_{z})N_{z} \rvert = \lvert \Pi N_{z} \rvert \end{math},
	for \begin{math} 0 < \lvert P - z \rvert < 2t \end{math} we have
	\begin{equation*}
		\lvert N_{P} \cdot e \rvert^{2} \le 2 \lvert \Pi N_{z} \rvert^{2} + 2 \lvert N_{z} \cdot e \rvert^{2}
		\le 2 \lvert \Pi N_{z} \rvert^{2} + 8t^{2}/D(z)^{2} .
	\end{equation*}
	This proves the second~estimate for~\begin{math} t \le D(z) \end{math}, where we have
	bounded \begin{math} t^{-m} \mu(B_{4t}(z)) \end{math} by~\begin{math} CE_{z}(t) \end{math}
	using~\eqref{eqn:6-3}. Integrating the inequalities in~\eqref{eqn:6-7} yields
	\begin{align}
		\M_{y}(R/2) &\le C(1 + R^{-m} V_{x}(R)) \qquad \textnormal{for all } \lvert x - y \rvert \le R/2, \ R \ge 2, \label{eqn:6-8}\\
		\M_{z}(h_{0}) &\le C, \quad h_{0} = d \exp (-C_{1} \sqrt{\log (2 + M)}),
		\qquad M = 1 + d^{-m}V_{z}(d) .\label{eqn:6-9}
	\end{align}
	In~\eqref{eqn:6-9} we assume that~\begin{math} z \in S \end{math} and
	\begin{math} 1 \ll d \le D(z) \end{math}. To prove the first assertion, note
	that~\eqref{eqn:6-3} gives
	\begin{math} s^{-m}V_{y}(s) \le C \Theta_{y}(2s) + Cs^{-\varepsilon_{*}} \end{math}. For
	\begin{math} 2s \le T/\Lambda \end{math} and~\begin{math} s \ge t_{0} \end{math}, we have
	\begin{equation*}
		\Theta_{y}(2s) \le \Theta_{y}(T/\Lambda)
		+C\M_{y}(T) \int_{2s}^{\infty} v^{-\delta} \frac{\dd v}{v}
		\le CT^{-m}V_{y}(T) + Ct_{0}^{-\delta}\M_{y}(T).
	\end{equation*}
	For \begin{math} 2s > T/\Lambda \end{math} and~\begin{math} s \le T \end{math} we have
	directly \begin{math} s^{-m}V_{y}(s) \le (2\Lambda)^{m} T^{-m}V_{y}(T) \end{math} by
	monotonicity. For~\begin{math} s < t_{0} \end{math} we use
	\begin{math} \lVert Du \rVert_{\infty} \le C \end{math}. Taking the supremum
	over~\begin{math} 1 \le s \le T \end{math} and choosing~\begin{math} t_{0} \end{math} so
	large that \begin{math} Ct_{0}^{-\delta} < 1/2 \end{math}, we can absorb the last~term and
	obtain \begin{math} \M_{y}(T) \le C(1 + T^{-m}V_{y}(T)) \end{math}. In view of
	\begin{math} B_{R/2}(y) \subset B_{R}(x) \end{math}, setting
	\begin{math} T = R/2 \end{math} proves~\eqref{eqn:6-8}.
	
	To prove~\eqref{eqn:6-9}, set \begin{math} A_{0} = 2\Lambda \end{math} and let
	\begin{math} A_{0}t_{0} \le t \le d/A_{0} \end{math}. Integration of~\eqref{eqn:6-7}
	from~\begin{math} t_{0} \end{math} to~\begin{math} 2s \end{math} for
	\begin{math} t_{0} \le s \le t \end{math}, followed by the comparison of variation and area
	in~\eqref{eqn:6-3}, yields
	\begin{align*}
		\M_{z}(t) &\le C + C \int_{t_{0}}^{2t}(v/d + v^{-\delta})E_{z}(v) \frac{\dd v}{v}\\
		&\le C + Ct_{0}^{-\delta}\M_{z}(t) + C(t/d + t^{-\delta})\M_{z}(A_{0}t).
	\end{align*}
	In the second~inequality we split the integral at~\begin{math} v = t/\Lambda \end{math} and
	take \begin{math} Ct_{0}^{-\delta} < 1/2 \end{math}. When
	\begin{math} t = d/A_{0}^{j} \ge \sqrt{d} \end{math}, the coefficient of the term at the
	larger scale is bounded by \begin{math} C'A_{0}^{-j \min (1, \delta)} \end{math} because
	\begin{math} t \ge A_{0}^{j} \end{math}. Thus, writing
	\begin{math} M_{j} = \M_{z}(d/A_{0}^{j}) \end{math} and
	\begin{math} \alpha = \min (1, \delta) \end{math}, we have the recurrence
	\begin{math} M_{j} \le C + C'A_{0}^{-j \alpha}M_{j - 1} \end{math}. Iterating, we find
	\begin{equation*}
		M_{j} \le C \sum_{i = 0}^{j - 1}(C')^{i} A_{0}^{-\alpha i(i + 1)/2}
		+(C')^{j} A_{0}^{-\alpha j(j + 1)/2} M_{0} .
	\end{equation*}
	The sum on the right is bounded independently of~\begin{math} j \end{math}. We have already
	seen that~\begin{math} M_{0} \le CM \end{math}, where~\begin{math} M \le 1 + Cd \end{math}
	by the gradient~bound. We now choose
	\begin{math} j = \lceil C_{2} \sqrt{\log (2 + M)}\rceil \end{math}.
	Taking~\begin{math} C_{2} \end{math} sufficiently large keeps the last~term bounded. This
	choice is admissible at every step, since
	\begin{math} j \le (\log d)/(2 \log A_{0}) \end{math} for large~\begin{math} d \end{math}.
	Taking~\begin{math} C_{1} \end{math} sufficiently large that
	\begin{math} h_{0} \le d/A_{0}^{j} \end{math} now proves~\eqref{eqn:6-9}.
	
	\subsection{Estimates for derivatives along rotations}\label{subsec:6-4}
	
	In the notation of~\textbf{\cref{def:5-1}}, we also allow ourselves to change the sign
	of~\begin{math} v \end{math}. We denote the derivative of the layer
	by~\begin{math} h = U' \end{math} and the index~bound by
	\begin{math} I_{\mathrm{ind}} \end{math} whenever~\begin{math} I \end{math} stands for
	a~length. We choose the rotation in~\eqref{eqn:6-10} so as to cancel the first~variation of
	the normal at~\begin{math} P \end{math}.
	
	\Needspace{5\baselineskip}
	\begin{lemma} \label{lem:6-2}
		Let~\begin{math} b > 0 \end{math} and \begin{math} 0 \le \theta < 1 \end{math} be given.
		With the notation of~\textbf{\cref{def:5-1}}, fix
		a~point~\begin{math} P \in S_{b} \end{math} and write
		\begin{math} n = \mathbf{n}(P) \end{math}, \begin{math} C_{0} = A(P) \end{math}, and
		\begin{math} \Pi = I - n \otimes n \end{math}. For~\begin{math} Y = X - P \end{math}, we
		introduce the vector field~\begin{math} B_{P}(X) \end{math} given by
		\begin{equation} \label{eqn:6-10}
			B_{P}(X) = \Pi w(X) - C_{0} \big(\Pi Y (n \cdot w(X)) - \Pi w(X)(n \cdot Y) \big).
		\end{equation}
		Let~\begin{math} \Gamma \end{math} be a~smooth transverse graph of zeros
		through~\begin{math} P \end{math} over a~disk of radius~\begin{math} 2D \end{math}
		centered at the projection of this point. Suppose that the slope of the graph is
		at~most~\begin{math} \delta \end{math} and that every~zero
		in~\begin{math} B_{D}(P) \end{math} lies on the graph. By transversality we mean that the
		vertical derivative of the solution never vanishes on the graph. Write
		\begin{equation*}
			T_{\theta}(P, D) = \sup_{X \in \Gamma \cap \overline{B}_{D}(P)}
			\frac{\lvert B_{P}(X) \rvert}{g(X)(1 + \lvert X - P \rvert)^{2 - \theta}}, \qquad
			J_{D}(P) = (1 + D \lvert C_{0} \rvert) D^{-q}.
		\end{equation*}
		For sufficiently small~\begin{math} \delta \end{math} and sufficiently
		large~\begin{math} D \end{math} we have
		\begin{equation*}
			\sup_{\lvert Y \rvert \le D/2} \frac{\lvert B_{P}(P + Y) \rvert}{(1 + \lvert Y \rvert)^{2 - \theta}}
			\le C(T_{\theta}(P, D) + J_{D}(P)).
		\end{equation*}
		Given~\begin{math} \epsilon > 0 \end{math}, we may further reduce the upper~bound on the
		slope and raise the lower~bound on~\begin{math} D \end{math} so~that
		\begin{equation} \label{eqn:6-11}
			\lvert \nabla_{S} H(P) \rvert \le \epsilon T_{0}(P, D) + C_{\epsilon} J_{D}(P).
		\end{equation}
		The constants and the restrictions on slope and radius may depend also
		on~\begin{math} b, \theta \end{math} and, for the last estimate,
		on~\begin{math} \epsilon \end{math}.
		
		The next two assertions hold at any~\begin{math} P \in S_{b} \end{math} without any
		restriction on the other zeros. Translate~\begin{math} P \end{math} to the~origin,
		write~\begin{math} B_{*} = B_{P} \end{math} and \begin{math} V = 3(1 - v^{2}) \end{math},
		and let~\begin{math} G = G_{2} \end{math} be the kernel of
		\begin{math} (A_{N} + 2)^{-1} \end{math}. We have
		\begin{math} B_{*} = G*(VB_{*}) \end{math}. Moreover, whenever
		\begin{math} 2 \le b_{0} \le D \end{math},
		\begin{math} \lvert Y_{0} \rvert \le D \end{math} and
		\begin{math} \lvert Y - Y_{0} \rvert \le b_{0}/2 \end{math}, the tail satisfies
		\begin{equation} \label{eqn:6-12}
			\max_{0 \le i \le 2}
			\left\lvert D_{Y}^{i} \int_{\lvert Y' - Y_{0} \rvert > b_{0}} G(Y - Y')V(Y')B_{*}(Y') \dd Y' \right\rvert
			\le C_{N, p}(1 + D \lvert C_{0} \rvert) b_{0}^{-q}.
		\end{equation}
	\end{lemma}
	
	\begin{proof}
		\proofstep{The equation for the rotated derivatives.}
		Translate~\begin{math} P \end{math} to the~origin and use the notation
		\begin{math} B_{*}, V, G \end{math} of the lemma. By~\textbf{\cref{lem:2-1,lem:2-2}} we
		have \begin{math} v = G*(3v - v^{3}) \end{math} with
		\begin{math} G, DG \in L^{1} \end{math} and
		\begin{math} G + \lvert Z \rvert \lvert DG \rvert \le C \lvert Z \rvert^{-N - p} \end{math}
		for~\begin{math} \lvert Z \rvert \ge 1 \end{math}. The Hessian formula
		in~\textbf{\cref{lem:2-1}} yields
		\begin{math} \lvert D^{2}G(Z) \rvert \le C \lvert Z \rvert^{-N - 2 - p} \end{math} in
		the~same region.
		
		For~each unit~tangent vector~\begin{math} a \end{math} the symmetry
		of~\begin{math} C_{0} \end{math} gives
		\begin{equation*}
			a \cdot B_{*}(Y) = (a + J_{a}Y) \cdot Dv(Y), \qquad
			J_{a} = (C_{0}a) \otimes n - n \otimes (C_{0}a).
		\end{equation*}
		Here~\begin{math} J_{a} \end{math} is skew-symmetric, with
		\begin{math} \lvert J_{a} \rvert \le 2 \lvert C_{0} \rvert \le C_{b} \end{math}
		by~\textbf{\cref{lem:2-3}}. Denote by~\begin{math} \Phi_{\tau} \end{math} the flow of
		isometries generated by the vector field above and set
		\begin{math} f = 3v - v^{3} \end{math}. Since the kernel is radial,
		\begin{math} v \circ \Phi_{\tau} = G*(f \circ \Phi_{\tau}) \end{math}. The derivative of
		the composition on the right with respect to the flow parameter is bounded by
		\begin{math} C_{b}(1 + \lvert Y \rvert) \end{math}
		for~\begin{math} \lvert \tau \rvert \le 1 \end{math}. This bound is integrable against
		every translate of~\begin{math} G \end{math} since~\begin{math} p > 1 \end{math}.
		Differentiating under the integral sign at~zero, we obtain
		\begin{equation*}
			B_{*} = G*(VB_{*}), \qquad
			a \cdot (VB_{*}) = (a + J_{a}Y) \cdot Df .
		\end{equation*}
		In the tail integral of~\eqref{eqn:6-12}, we use the second identity to move the
		derivative from~\begin{math} f \end{math} to the kernel.
		For~\begin{math} t = \lvert Y' - Y_{0} \rvert \ge b_{0} \end{math} the length of the
		generating vector field is at~most
		\begin{math} C(1 + D \lvert C_{0} \rvert + t \lvert C_{0} \rvert) \end{math}.
		When~\begin{math} i = 0 \end{math}, we integrate by parts
		against~\begin{math} 3v - v^{3} \end{math}. The field is divergence-free
		since~\begin{math} \tr J_{a} = 0 \end{math}. On the sphere of
		radius~\begin{math} t \end{math} the boundary term is bounded by
		\begin{math} C t^{-1 - p}(1 + D \lvert C_{0} \rvert + t \lvert C_{0} \rvert) \end{math} and
		hence tends to~zero at~infinity. The integral containing~\begin{math} DG \end{math} and
		the two integrals for~\begin{math} i = 1, 2 \end{math} are each bounded by
		\begin{equation*}
			C \int_{b_{0}}^{\infty} t^{-2 - p}(1 + D \lvert C_{0} \rvert + t \lvert C_{0} \rvert) \dd t
			\le C(1 + D \lvert C_{0} \rvert) b_{0}^{-q}.
		\end{equation*}
		Here we used \begin{math} b_{0} \lvert C_{0} \rvert \le D \lvert C_{0} \rvert \end{math}. In
		the case~\begin{math} i = 0 \end{math} it is the integration by parts that gives the extra
		factor~\begin{math} b_{0}^{-1} \end{math}.
		
		\proofstep{Limits of the rotated derivatives.}
		For the first two estimates we keep the index bound~\begin{math} I_{\mathrm{ind}} \end{math} fixed.
		Consider a~sequence with~\begin{math} \delta_{j}\to 0 \end{math} and~\begin{math} D=D_j\to\infty \end{math}. We take points
		\begin{math} Y_{j} \in B_{D} \end{math} such~that
		\begin{math} s_{j} = D - \lvert Y_{j} \rvert \to \infty \end{math}. For
		\begin{math} \alpha_{j} > 0 \end{math} write
		\begin{math} \beta_{j}(Z) = B_{*}(Y_{j} + Z)/\alpha_{j} \end{math} and
		\begin{math} V_{j}(Z) = V(Y_{j} + Z) \end{math}, and assume
		\begin{equation*}
			\lvert \beta_{j}(Z) \rvert \le C(1 + \lvert Z \rvert)^{2} \quad (\lvert Z \rvert \le s_{j}/2), \qquad
			(1 + D \lvert C_{0} \rvert)s_{j}^{-q} = o(\alpha_{j}).
		\end{equation*}
		Write the graph in translated coordinates \begin{math} Z = (x, t) \end{math}
		as~\begin{math} t = f_{j}(x) \end{math}. A~point with
		\begin{math} \lvert Z \rvert \le s_{j}/2 \end{math} lies at distance at~least
		\begin{math} \min \{s_{j}/2, \lvert t - f_{j}(x) \rvert/\sqrt{1 + \delta_{j}^{2}}\} \end{math}
		from the zero~set. Using~\eqref{eqn:4-3} and integrating first in the vertical direction,
		we obtain for \begin{math} 1 \le r \le s_{j}/2 \end{math}
		\begin{align*}
			\int_{B_{r}}V_{j} &\le C r^{m} \int_{\R}(1 + \lvert t \rvert)^{-p} \dd t + C r^{N}s_{j}^{-p} \le C r^{m},\\
			\int_{r < \lvert Z \rvert < \min (2r, s_{j}/2)} \frac{V_{j} \lvert \beta_{j} \rvert}{\lvert Z \rvert^{N + p}} \dd Z
			&\le C r^{m + 2 - N - p} = C r^{1 - p}.
		\end{align*}
		Take a~smooth cutoff~\begin{math} \chi_{R} \end{math} equal to~one
		on~\begin{math} B_{R} \end{math} and zero outside~\begin{math} B_{2R} \end{math}. We sum
		over the annuli with~\begin{math} r = 2^{i}R \end{math}, \begin{math} i \ge 0 \end{math},
		and apply~\eqref{eqn:6-12} outside~\begin{math} B_{s_{j}/2} \end{math}. For
		fixed~\begin{math} R > 2M + 2 \end{math} we obtain
		\begin{equation*}
			\lVert \beta_{j} - G*(\chi_{R} V_{j} \beta_{j}) \rVert_{C^{2}(B_{M})}
			\le C R^{1 - p} + o(1).
		\end{equation*}
		Appealing to~\textbf{\cref{lem:2-3}}, we pass to a~subsequence for which
		\begin{math} v(Y_{j} + \cdot) \to v_{\infty} \end{math} smoothly on compact sets. The
		integrability \begin{math} DG \in L^{1} \end{math} gives a~uniform bound on the first
		derivatives of the localized convolutions on each fixed~ball. Using the preceding estimate
		and the Arzel\`a--Ascoli theorem, we obtain \begin{math} \beta_{j} \to \beta \end{math}
		locally uniformly along a~further subsequence. To pass to the derivatives, we use the
		following identity for~\begin{math} i = 1, 2 \end{math}
		\begin{equation*}
			D^{i}(G*(\chi_{R} V_{j} \beta_{j})) = DG*D^{i - 1}(\chi_{R} V_{j} \beta_{j}).
		\end{equation*}
		Suppose~\begin{math} \beta_{j} \end{math} converges in
		\begin{math} C^{i - 1}_{\mathrm{loc}} \end{math}. For fixed~\begin{math} R \end{math} the
		convolutions on the right then converge uniformly, so the tail bound gives
		\begin{equation*}
			\limsup_{j, k \to \infty} \lVert D^{i} \beta_{j} - D^{i} \beta_{k} \rVert_{L^{\infty}(B_{M})}
			\le 2C R^{1 - p}.
		\end{equation*}
		We let~\begin{math} R \to \infty \end{math}, first for~\begin{math} i = 1 \end{math} and
		then for~\begin{math} i = 2 \end{math}. This proves convergence in
		\begin{math} C^{2}_{\mathrm{loc}} \end{math} to a~function satisfying
		\begin{math} \beta = G*(3(1 - v_{\infty}^{2}) \beta) \end{math} and
		\begin{math} \lvert \beta(Z) \rvert \le C(1 + \lvert Z \rvert)^{2} \end{math}.
		
		When \begin{math} \lvert f_{j}(0) \rvert \to \infty \end{math}, we obtain
		\begin{math} v_{\infty}^{2} = 1 \end{math} from~\eqref{eqn:4-3}, and the limiting equation
		gives~\begin{math} \beta = 0 \end{math}. In the remaining case we pass to a~subsequence
		with \begin{math} f_{j}(0) \to t_{0} \end{math} and choose
		\begin{math} L_{j} \to \infty \end{math} so~that
		\begin{math} L_{j}/s_{j} + \delta_{j}L_{j} \to 0 \end{math}. The point
		\begin{math} (0, f_{j}(0) - L_{j}) \end{math} is at distance
		at~most~\begin{math} L_{j} \end{math} from the zero~set. The nearest zero therefore
		belongs to the graph, and writing it as \begin{math} (x_{j}, f_{j}(x_{j})) \end{math} we
		find
		\begin{equation*}
			\lvert x_{j} \rvert^{2} + (L_{j} + f_{j}(x_{j}) - f_{j}(0))^{2} \le L_{j}^{2}, \qquad
			\lvert x_{j} \rvert \le 2L_{j} \delta_{j} \to 0.
		\end{equation*}
		The tangent ball has radius~\begin{math} L_{j} + o(1) \end{math} and its outward
		unit~normal at contact tends to~\begin{math} e_{N} \end{math}. Applying~\eqref{eqn:5-8} to
		the solutions and~\textbf{\cref{lem:5-5}} to each~component
		of~\begin{math} \beta \end{math}, we obtain
		\begin{equation*}
			v_{\infty} = \pm U(t - t_{0}), \qquad \beta = h(t - t_{0})P(x), \quad
			\Delta_{x} P = 0, \quad \deg P \le 2 .
		\end{equation*}
		
		\proofstep{The growth estimate.}
		We introduce the weighted maximum
		\begin{equation*}
			M_{\theta} = \max_{\lvert Y \rvert \le D} \left(1 - \frac{\lvert Y \rvert}{D} \right)^{q}
			\frac{\lvert B_{*}(Y) \rvert}{(1 + \lvert Y \rvert)^{2 - \theta}} .
		\end{equation*}
		If the growth estimate fails, we can choose a~sequence with
		\begin{math} \delta_{j} \to 0 \end{math}, \begin{math} D_{j} \to \infty \end{math} and
		\begin{math} M_{\theta}/(T_{\theta} + J_{D}) \to \infty \end{math}. At
		a~maximizer~\begin{math} Y_{j} \end{math} put
		\begin{math} \alpha_{j} = \lvert B_{*}(Y_{j}) \rvert \end{math}. By maximality,
		\begin{align*}
			\frac{(1 + D \lvert C_{0} \rvert)s_{j}^{-q}}{\alpha_{j}}
			&= \frac{J_{D}}{M_{\theta}(1 + \lvert Y_{j} \rvert)^{2 - \theta}} \to 0,\\
			\lvert \beta_{j}(Z) \rvert &\le 2^{q}(1 + \lvert Z \rvert)^{2 - \theta} \qquad (\lvert Z \rvert \le s_{j}/2).
		\end{align*}
		Since \begin{math} \alpha_{j} \le C(1 + D \lvert C_{0} \rvert) \end{math}, the first
		relation implies \begin{math} s_{j} \to \infty \end{math}. The compactness argument above
		now applies. By the normalization \begin{math} \lvert \beta(0) \rvert = 1 \end{math} the
		limit cannot vanish identically, so only the case of a~limiting plane remains. For
		fixed~\begin{math} x \end{math} the graph estimate at
		\begin{math} Q_{j} = Y_{j} + (x, f_{j}(x)) \end{math} gives
		\begin{equation*}
			\frac{\lvert B_{*}(Q_{j}) \rvert}{\alpha_{j}}
			\le C \frac{T_{\theta}}{M_{\theta}} \left(\frac{s_{j}}{D} \right)^{q}
			\left(\frac{1 + \lvert Q_{j} \rvert}{1 + \lvert Y_{j} \rvert} \right)^{2 - \theta} \to 0 .
		\end{equation*}
		Passing to the limit yields~\begin{math} h(0)P(x) = 0 \end{math}
		for~every~\begin{math} x \end{math}, in contradiction with
		\begin{math} \lvert \beta(0) \rvert = 1 \end{math}.
		
		\proofstep{Proof of~\eqref{eqn:6-11}.}
		In tangent coordinates with last basis vector~\begin{math} n \end{math}, we have
		\begin{math} (B_{*})_{i} = v_{i} - \sum_{j = 1}^{m}(C_{0})_{ij}(x_{j}v_{t} - tv_{j}) \end{math}.
		At the~origin we have~\begin{math} v_{j} = 0 \end{math}
		for~\begin{math} j \le m \end{math}, as~well as~\begin{math} v_{t} = g \end{math} and
		\begin{math} D_{i} \mathbf{n} = C_{0} e_{i} \end{math}. Differentiation therefore gives
		\begin{equation*}
			\partial_{t}(B_{*})_{i} = v_{it} = \partial_{i} g, \qquad
			\Delta_{x}(B_{*})_{i} = \sum_{j = 1}^{m} v_{ijj} - 2(C_{0}e_{i}) \cdot Dv_{t}
			= \partial_{i} \big((I - \mathbf{n} \otimes \mathbf{n}):D^{2}v \big).
		\end{equation*}
		The last derivative equals \begin{math} \partial_{i}(gH) \end{math}, so at the~origin we
		have \begin{math} g \nabla_{S} H = (\Delta_{x} - H \partial_{t})B_{*} \end{math}.
		If~\eqref{eqn:6-11} failed for~some \begin{math} \epsilon > 0 \end{math}, we could take
		\begin{math} \delta_{j} \to 0 \end{math}, \begin{math} D_{j} \to \infty \end{math},
		\begin{math} Y_{j} = 0 \end{math} and
		\begin{math} \alpha_{j} = \lvert \nabla_{S} H(0) \rvert > \epsilon T_{0} + jJ_{D} \end{math}.
		The growth estimate with~\begin{math} \theta = 0 \end{math} would then yield
		\begin{equation*}
			\lvert \beta_{j}(Z) \rvert \le C_{\epsilon}(1 + \lvert Z \rvert)^{2} \quad (\lvert Z \rvert \le D/2),
			\qquad J_{D}/\alpha_{j} \le 1/j .
		\end{equation*}
		In~this~case the limiting~plane passes through the~origin. The slope
		bound~\begin{math} \delta_{j} \end{math} implies
		\begin{math} \min_{\pm} \lvert n_{j} \pm e_{N} \rvert \le C \delta_{j} \end{math} there. We
		pass to a~subsequence along which the orthogonal changes to tangent coordinates converge
		to \begin{math} (x, t) \mapsto (Ox, \pm t) \end{math} with~\begin{math} O \end{math}
		orthogonal. The evenness of~\begin{math} h \end{math} and the identity
		\begin{math} \Delta_{x}(P \circ O) = (\Delta_{x} P) \circ O \end{math} show that the limit
		in tangent coordinates is still of the form \begin{math} h(t)P(x) \end{math} with
		\begin{math} \Delta_{x} P = 0 \end{math}. We use convergence in
		\begin{math} C^{2}_{\mathrm{loc}} \end{math} and the bound
		\begin{math} \lvert H(0) \rvert \le C_{b} \end{math} in the formula for the tangential
		gradient of the mean~curvature to deduce
		\begin{equation*}
			b \le g(0) = \lvert (\Delta_{x} - H(0) \partial_{t}) \beta_{j}(0) \rvert \to 0
		\end{equation*}
		since \begin{math} \Delta_{x} P = 0 \end{math} and~\begin{math} h'(0) = 0 \end{math}. This
		contradicts the lower~bound on the gradient at the~origin.
	\end{proof}
	
	\subsection{Third derivatives of a local graph}\label{subsec:6-5}
	To estimate the third derivatives of the graphing function, we rescale the disk to unit
	radius and apply~\eqref{eqn:6-11}.
	
	\Needspace{5\baselineskip}
	\begin{lemma} \label{lem:6-3}
		In the notation of~\textbf{\cref{def:5-1}}, fix~\begin{math} b > 0 \end{math},
		\begin{math} M \ge 1 \end{math} and \begin{math} k > \max \{2, m\} \end{math}, and
		put~\begin{math} \theta = m/k \end{math}. On the horizontal
		disk~\begin{math} B_{r}^{m} \end{math} of radius~\begin{math} r \ge 1 \end{math}, consider
		a~smooth graph~\begin{math} \Gamma \end{math} of zeros given by
		a~function~\begin{math} f \end{math}. We assume that~\begin{math} g \ge b \end{math} on
		the graph, that the slope is bounded by~\begin{math} \delta \end{math} and that
		\begin{math} r \lvert D^{2} f \rvert \le M \end{math}. We also assume that there is
		a~radius~\begin{math} 1 \le I \le r \end{math} with the following property. For~every
		point of the graph over~\begin{math} B_{3r/4}^{m} \end{math}, all zeros in the ball of
		radius~\begin{math} I \end{math} centered at that point belong to the graph.
		
		In the variables \begin{math} y = x/r \end{math} the rescaled graph is given by
		\begin{math} \varphi(y) = f(ry)/r \end{math}. On
		\begin{math} \Sigma = r^{-1} \Gamma \end{math} let~\begin{math} A_{\Sigma} \end{math}
		and~\begin{math} H_{\Sigma} \end{math} denote the shape operator and the mean~curvature
		for the transported normal. We regard functions on~\begin{math} \Sigma \end{math} as
		functions of~\begin{math} y \end{math} by means of the graph parametrization and take all
		Lebesgue norms on the indicated disks in the~\begin{math} y \end{math} variables. Put
		\begin{align*}
			E = \lVert D^{3} \varphi \rVert_{L^{2}(B_{1}^{m})} + \lVert \lvert D^{2} \varphi \rvert^{2} \rVert_{L^{2}(B_{1}^{m})},
			\qquad Z_{*} = r^{2} I^{-q},\\
			B_{*} = \lVert D^{2} \varphi \rVert_{L^{\infty}(B_{1}^{m})}, \qquad
			B_{2} = \lVert D^{2} \varphi \rVert_{L^{2}(B_{1}^{m})} .
		\end{align*}
		For sufficiently small~\begin{math} \delta \end{math} we have the interior estimate
		\begin{equation} \label{eqn:6-13}
			\lVert D^{3} \varphi \rVert_{L^{k}(B_{1/2}^{m})} +
			\lVert \lvert D^{2} \varphi \rvert^{2} \rVert_{L^{k}(B_{1/2}^{m})}
			\le C(\min (E, B_{*}, B_{2}) + Z_{*}).
		\end{equation}
		Moreover, for~each~\begin{math} \epsilon > 0 \end{math}, if~\begin{math} \delta \end{math}
		is sufficiently small depending also on~\begin{math} \epsilon \end{math}, then
		\begin{equation} \label{eqn:6-14}
			\lVert \nabla_{\Sigma} H_{\Sigma} \rVert_{L^{2}(B_{1/4}^{m})} \le
			\epsilon \big(\lVert \nabla_{\Sigma} A_{\Sigma} \rVert_{L^{2}(B_{1}^{m})}
			+ \lVert \lvert A_{\Sigma} \rvert^{2} \rVert_{L^{2}(B_{1}^{m})} \big) + C_{\epsilon} Z_{*}.
		\end{equation}
		If~\begin{math} I = r/4 \end{math} and~\begin{math} \Gamma_{a} \end{math} denotes the
		portion of the graph over~\begin{math} B_{a}^{m} \end{math}, then
		\begin{equation} \label{eqn:6-15}
			\sup_{\Gamma_{r/4}} \lvert A \rvert^{2}
			\le C r^{-m} \int_{\Gamma_{r}} \lvert A \rvert^{2} \dd S + C r^{-2p}.
		\end{equation}
		Finally, let~\begin{math} P \end{math} be the zero over the center of the disk.
		If~\begin{math} I \end{math} is sufficiently large, the
		function~\begin{math} B_{P} \end{math} of~\textbf{\cref{lem:6-2}} satisfies
		\begin{equation*}
			\lvert B_{P}(P + Y) \rvert \le C r^{-2 + \theta}(B_{*} + Z_{*})(1 + \lvert Y \rvert)^{2 - \theta}
			\qquad \textnormal{for all } \lvert Y \rvert \le I/64.
		\end{equation*}
		The constants in these estimates may depend also on~\begin{math} b, M, k \end{math} and,
		where indicated, on~\begin{math} \epsilon \end{math}.
	\end{lemma}
	
	\begin{proof}
		\proofstep{Estimate of the derivative of the mean curvature.}
		We follow the notation of~\textbf{\cref{def:5-1,lem:6-2}}. Since only absolute values
		enter the estimates, we may orient the graph so~that
		\begin{equation*}
			H_{\Sigma} = a^{ij}(D \varphi) \varphi_{ij}, \qquad
			a(z) = (1 + \lvert z \rvert^{2})^{-1/2} \left(\mathrm{Id} - \frac{z \otimes z}{1 + \lvert z \rvert^{2}} \right).
		\end{equation*}
		In graph coordinates the metric and the covariant second fundamental form are
		\begin{math} \mathrm{Id} + D \varphi \otimes D \varphi \end{math} and
		\begin{math} \pm D^{2} \varphi/\sqrt{1 + \lvert D \varphi \rvert^{2}} \end{math},
		respectively. Since the Christoffel symbols are
		\begin{math} \Gamma^{a}_{ij} = \varphi_{a} \varphi_{ij}/(1 + \lvert D \varphi \rvert^{2}) \end{math},
		the usual formulas for covariant differentiation give
		\begin{math} \lvert A_{\Sigma} \rvert \asymp \lvert D^{2} \varphi \rvert \end{math} and
		\begin{align*}
			\lvert D^{3} \varphi \rvert &\le C \big(\lvert \nabla_{\Sigma} A_{\Sigma} \rvert + \lvert A_{\Sigma} \rvert^{2} \big),\\
			\lvert \nabla_{\Sigma} A_{\Sigma} \rvert &\le C \big(\lvert D^{3} \varphi \rvert + \lvert D^{2} \varphi \rvert^{2} \big).
		\end{align*}
		Since \begin{math} a(0) = \mathrm{Id} \end{math} and~\begin{math} Da(0) = 0 \end{math}, we
		have \begin{math} \lvert a(D \varphi) - \mathrm{Id} \rvert \le C \delta^{2} \end{math} and
		\begin{math} \lvert Da(D \varphi) \rvert \le C \delta \end{math}. Differentiating the
		formula for~\begin{math} H_{\Sigma} \end{math} gives
		\begin{equation*}
			\lvert D \Delta \varphi \rvert \le C \lvert \nabla_{\Sigma} H_{\Sigma} \rvert + C \delta^{2} \lvert D^{3} \varphi \rvert +
			C \delta \lvert D^{2} \varphi \rvert^{2}.
		\end{equation*}
		Set
		\begin{math} U_{*} = \lvert D^{3} \varphi \rvert + \lvert D^{2} \varphi \rvert^{2} \end{math}.
		
		Given~\begin{math} \eta > 0 \end{math}, we claim that if the slope is sufficiently small,
		then for~all \begin{math} 1/4 \le s < t \le 3/4 \end{math} we have
		\begin{equation*}
			\lVert \nabla_{\Sigma} H_{\Sigma} \rVert_{k, s}
			\le \eta \lVert U_{*} \rVert_{k, t} + C_{\eta}(t - s)^{-q}Z_{*},
			\qquad \lVert w \rVert_{k, t} := \lVert w \rVert_{L^{k}(B_{t}^{m})}.
		\end{equation*}
		For \begin{math} y_{0} \in B_{s}^{m} \end{math}, set
		\begin{math} X(y) = (y, \varphi(y)) \end{math}, \begin{math} P = rX(y_{0}) \end{math},
		\begin{math} Q = rX(y) \end{math}, \begin{math} \Delta X = X(y) - X(y_{0}) \end{math}, and
		\begin{math} D = (t - s)I/16 \end{math}. Then
		\begin{math} 1 + D \lvert A(P) \rvert \le C_{M} \end{math} and
		\begin{math} r^{2}J_{D} \le C_{M}(t - s)^{-q}Z_{*} \end{math}.
		If~\begin{math} D \le D_{0} \end{math}, the regularity bounds in~\textbf{\cref{lem:2-3}}
		and the lower~bound~\begin{math} g \ge b \end{math} give
		\begin{equation*}
			\lvert \nabla_{\Sigma} H_{\Sigma} \rvert = r^{2} \lvert \nabla_{S} H \rvert \le C_{b} r^{2}
			= C_{b}(16D)^{q}(t - s)^{-q} Z_{*} \le C_{b, D_{0}}(t - s)^{-q} Z_{*} .
		\end{equation*}
		For~\begin{math} D > D_{0} \end{math} with~\begin{math} D_{0} \end{math} sufficiently
		large, \eqref{eqn:6-11} reduces the claim to estimating
		\begin{math} r^{2}T_{0}(P, D) \end{math} in \begin{math} L^{k}(B_{s}^{m}) \end{math}.
		
		Set \begin{math} n(y) = \mathbf{n}(Q) \end{math},
		\begin{math} n_{0} = n(y_{0}) \end{math},
		\begin{math} \Pi_{0} = \mathrm{Id} - n_{0} \otimes n_{0} \end{math},
		and~\begin{math} A_{0} = rA(P) \end{math}. By~\eqref{eqn:6-10},
		\begin{equation*}
			\mathcal{B}(y) = \frac{B_{P}(Q)}{g(Q)}
			= \Pi_{0} n(y) - A_{0} \big[\Delta X(n_{0} \cdot n(y)) - n(y)(n_{0} \cdot \Delta X) \big].
		\end{equation*}
		The identities \begin{math} Dn(y_{0}) = A_{0}DX(y_{0}) \end{math} and
		\begin{math} n_{0} \cdot DX(y_{0}) = 0 \end{math} imply
		\begin{math} \mathcal{B}(y_{0}) = D \mathcal{B}(y_{0}) = 0 \end{math}. The product rule
		gives
		\begin{align*}
			\lvert Dn \rvert &\le C \lvert D^{2} \varphi \rvert, \qquad \lvert D^{2} n \rvert \le C U_{*},\\
			\lvert D^{2} \mathcal{B} \rvert &\le C_{M} \big(U_{*} + \lvert A_{0} \rvert \, \lvert D^{2} \varphi \rvert \big).
		\end{align*}
		Choose~\begin{math} m < j < k \end{math} and set
		\begin{math} F(y_{0}) = (\mathcal{M}(\mathbf{1}_{B_{t}^{m}}U_{*}^{j})(y_{0}))^{1/j} \end{math},
		where~\begin{math} \mathcal{M} \end{math} denotes the centered Hardy--Littlewood maximal
		operator. For \begin{math} 0 < d = \lvert y - y_{0} \rvert \le D/r \end{math}, we have
		\begin{math} B = B_{2d}^{m}(y_{0}) \subset B_{t}^{m} \end{math} and
		\begin{math} \lvert A_{0} \rvert^{2} \le C U_{*}(y_{0}) \le C F(y_{0}) \end{math}. Applying
		Morrey's inequality to~\begin{math} D \mathcal{B} \end{math} gives
		\begin{align*}
			\lvert \mathcal{B}(y) \rvert &\le C d^{2 - m/j} \lVert D^{2} \mathcal{B} \rVert_{L^{j}(B)}\\
			&\le C_{M} d^{2} \big(F(y_{0}) + \lvert A_{0} \rvert F(y_{0})^{1/2} \big) \le C_{M} d^{2} F(y_{0}).
		\end{align*}
		Since \begin{math} \lvert P - Q \rvert \ge rd \end{math}
		and~\begin{math} k/j > 1 \end{math}, the preceding bound and the maximal inequality give
		\begin{equation*}
			r^{2} T_{0}(P, D) \le C_{M} F(y_{0}), \qquad
			\lVert F \rVert_{k, s}^{j} \le C_{k, j} \lVert U_{*} \rVert_{k, t}^{j} .
		\end{equation*}
		Choosing~\begin{math} \epsilon \end{math} sufficiently small in~\eqref{eqn:6-11} proves
		the claim.
		\proofstep{The interior estimate.}
		Put \begin{math} K_{*} = \min (E, B_{*}, B_{2}) \end{math} and write
		\begin{math} w = D \varphi - P_{1} \end{math}, choosing the affine
		map~\begin{math} P_{1} \end{math} so~that
		\begin{math} \int_{B_{t}^{m}}w = \int_{B_{t}^{m}}Dw = 0 \end{math}. Poincar¨¦'s inequality
		gives
		\begin{align*}
			\lVert w \rVert_{2, t} + \lVert Dw \rVert_{2, t}
			&\le C \min \{\lVert D^{3} \varphi \rVert_{2, t}, B_{2}\} \le C'K_{*},\\
			\lVert \lvert D^{2} \varphi \rvert^{2} \rVert_{k, s}
			&\le C \big(2M \lVert D^{3} \varphi \rVert_{k, s} + \min (E, MB_{2}) \big).
		\end{align*}
		For the second~inequality we also used
		\begin{math} \lvert D(\lvert D^{2} \varphi \rvert^{2}) \rvert \le 2M \lvert D^{3} \varphi \rvert \end{math}.
		
		For the terms containing derivatives of the cutoff we use local interpolation.
		Write~\begin{math} h_{0} = t - s \end{math}, \begin{math} v_{0} = (s + t)/2 \end{math} and
		\begin{math} \rho = \epsilon h_{0}/16 \end{math}, with
		\begin{math} 0 < \epsilon < 1 \end{math}. If \begin{math} a + \rho < b \le t \end{math},
		cover~\begin{math} B_{a}^{m} \end{math} by a~family of balls of
		radius~\begin{math} \rho \end{math} in~\begin{math} B_{b}^{m} \end{math} with bounded
		overlap. On each~ball we apply Poincar¨¦'s inequality and estimate the mean by
		the~\begin{math} L^{2} \end{math} norm. Summing over the balls and using
		\begin{math} \ell^{2} \subset \ell^{k} \end{math}, we obtain
		\begin{equation*}
			\lVert f \rVert_{k, a} \le C \rho \lVert Df \rVert_{k, b} + C \rho^{-m/2} \lVert f \rVert_{2, b}.
		\end{equation*}
		Applying this estimate successively to~\begin{math} w \end{math}
		and~\begin{math} Dw \end{math} on the disks of radii
		\begin{math} v_{0}, (t + v_{0})/2, t \end{math} and using the preceding bounds, we find
		\begin{equation*}
			\lVert Dw \rVert_{k, v_{0}} + \rho^{-1} \lVert w \rVert_{k, v_{0}}
			\le C \rho \lVert D^{3} \varphi \rVert_{k, t} + C \rho^{-1 - m/2}K_{*} .
		\end{equation*}
		Choose a~cutoff \begin{math} \chi \in C_{c}^{\infty}(B_{v_{0}}^{m}) \end{math} equal
		to~one on~\begin{math} B_{s}^{m} \end{math} with
		\begin{math} \lvert D^{i} \chi \rvert \le C h_{0}^{-i} \end{math}
		for~\begin{math} 0 \le i \le 2 \end{math}. The Calder¨®n--Zygmund
		inequality~\cite[Theorem~9.9]{GT}, immediate when~\begin{math} m = 1 \end{math}, gives
		\begin{align*}
			\lVert D^{3} \varphi \rVert_{k, s}
			&\le C \lVert \Delta(\chi w) \rVert_{k, v_{0}}\\
			&\le C \big(\lVert D \Delta \varphi \rVert_{k, v_{0}} + h_{0}^{-1} \lVert Dw \rVert_{k, v_{0}}
			+h_{0}^{-2} \lVert w \rVert_{k, v_{0}} \big)\\
			&\le C \lVert D \Delta \varphi \rVert_{k, v_{0}}
			+C \epsilon \lVert D^{3} \varphi \rVert_{k, t} + C_{\epsilon} h_{0}^{-2 - m/2}K_{*} .
		\end{align*}
		Combining this bound with the estimates for \begin{math} D \Delta \varphi \end{math} and
		\begin{math} \nabla_{\Sigma} H_{\Sigma} \end{math} at radii
		\begin{math} v_{0}, t \end{math} and setting
		\begin{math} a_{0} = \max \{2 + m/2, q\} \end{math}, we obtain
		\begin{equation*}
			\lVert U_{*} \rVert_{k, s} \le C_{M}(\delta + \eta + \epsilon) \lVert U_{*} \rVert_{k, t}
			+C_{\epsilon, \eta} h_{0}^{-a_{0}}(K_{*} + Z_{*}).
		\end{equation*}
		We first choose \begin{math} \epsilon, \eta \end{math} sufficiently small and then
		take~\begin{math} \delta \end{math} small~enough that the coefficient of the first~term on
		the right is at~most \begin{math} 2^{-a_{0} - 1} \end{math}. We can now take
		\begin{math} t = (s + 3/4)/2 \end{math} and pass to the weighted supremum to obtain
		\begin{equation*}
			Y = \sup_{1/2 \le s < 3/4}(3/4 - s)^{a_{0}} \lVert U_{*} \rVert_{k, s}
			\le Y/2 + C(K_{*} + Z_{*}).
		\end{equation*}
		By smoothness, \begin{math} Y < \infty \end{math}. We can therefore absorb the first~term
		on the right, which proves~\eqref{eqn:6-13}.
		
		To estimate \begin{math} \nabla_{\Sigma} H_{\Sigma} \end{math} in the smaller disk, we
		return to our claim with \begin{math} s = 1/4, t = 1/2 \end{math}. Here we are free to
		choose~\begin{math} \eta \end{math} independently of the preceding argument and as small
		as needed. Applying H\"older's inequality and~\eqref{eqn:6-13}, and using the metric
		comparisons, we obtain
		\begin{equation*}
			\lVert \nabla_{\Sigma} H_{\Sigma} \rVert_{2, 1/4}
			\le C \eta E + C_{\eta} Z_{*}
			\le C'\eta \left(\lVert \nabla_{\Sigma} A_{\Sigma} \rVert_{2, 1}
			+ \lVert \lvert A_{\Sigma} \rvert^{2} \rVert_{2, 1} \right) + C_{\eta} Z_{*} .
		\end{equation*}
		The constant~\begin{math} C' \end{math} is independent of~\begin{math} \eta \end{math}, so
		choosing this parameter sufficiently small gives~\eqref{eqn:6-14}.
		
		We return to the center of the graph and take~\begin{math} y_{0} = 0 \end{math},
		\begin{math} Q = rX(y) \end{math} and \begin{math} d = \lvert y \rvert \le 1/4 \end{math}.
		Combining~\eqref{eqn:6-13} and the bound
		\begin{math} \lvert A_{0} \rvert \le C M \end{math} with Morrey's inequality gives
		\begin{equation*}
			\lvert \mathcal{B}(y) \rvert \le C d^{2 - \theta} \lVert D^{2} \mathcal{B} \rVert_{k, 1/2}
			\le C d^{2 - \theta}(B_{*} + Z_{*}).
		\end{equation*}
		The distance estimate \begin{math} \lvert P - Q \rvert \ge rd \end{math} now allows us to
		conclude that
		\begin{equation*}
			T_{\theta}(P, I/32) \le C r^{-2 + \theta}(B_{*} + Z_{*}), \qquad
			J_{I/32} \le C I^{-q} = C r^{-2}Z_{*} .
		\end{equation*}
		Applying~\textbf{\cref{lem:6-2}} with exponent~\begin{math} \theta \end{math} proves the
		last assertion.
		
		When~\begin{math} I = r/4 \end{math}, we have
		\begin{math} Z_{*} = 4^{q} r^{2 - q} \end{math} and
		\begin{math} \lvert D^{2} \varphi \rvert \asymp r \lvert A \rvert \end{math}. Morrey's
		inequality and~\eqref{eqn:6-13} give
		\begin{align*}
			r \sup_{\Gamma_{r/4}} \lvert A \rvert
			&\le C \big(\lVert D^{2} \varphi \rVert_{L^{2}(B_{1})}
			+ \lVert D^{3} \varphi \rVert_{L^{k}(B_{1/2})} \big)\\
			&\le C r \left(r^{-m} \int_{\Gamma_{r}} \lvert A \rvert^{2} \right)^{1/2} + Cr^{2 - q}.
		\end{align*}
		Dividing by~\begin{math} r \end{math} and squaring gives~\eqref{eqn:6-15},
		since~\begin{math} 1 - q = -p \end{math}.
	\end{proof}
	
	\subsection{The equation for the mean curvature}\label{subsec:6-6}
	
	\Needspace{5\baselineskip}
	\begin{lemma} \label{lem:6-4}
		We use the notation and sign convention of~\textbf{\cref{def:5-1}}.
		Fix~\begin{math} b > 0 \end{math} and~\begin{math} M \ge 1 \end{math}, and
		let~\begin{math} R \end{math} be sufficiently large. Suppose
		that~\begin{math} 0 \in S_{b} \end{math} and
		\begin{math} \mathbf{n}(0) = e_{N} \end{math}. Assume that a~smooth graph of
		zeros~\begin{math} (x, f(x)) \end{math} over~\begin{math} B_{R}^{m} \end{math} passes
		through the~origin, contains every~zero in~\begin{math} B_{R}^{N} \end{math}, and
		satisfies~\begin{math} g \ge b \end{math} on the entire graph and
		\begin{math} R \sup \lvert D^{2} f \rvert \le M \end{math}. Then
		\begin{equation} \label{eqn:6-16}
			\lvert H(0) \rvert \le C_{N, p, I_{\mathrm{ind}}, b, M} R^{-p}.
		\end{equation}
		Along any such sequence with~\begin{math} R \to \infty \end{math} and
		\begin{math} R \sup \lvert D^{2} f \rvert \to 0 \end{math}, we have, for~each fixed
		\begin{math} \lambda \in (0, 1) \end{math},
		\begin{equation} \label{eqn:6-17}
			\kappa H(0) = 2 \int_{\lvert (x, s) \rvert > \lambda R}
			K(x, s)(\sgn (s) - v(x, s)) \dd x \dd s + o(R^{-p}),
		\end{equation}
		where~\begin{math} \kappa \end{math} is as~in~\textbf{\cref{lem:5-1}}. For~every fixed
		\begin{math} \lambda \in (0, 1) \end{math} the mean~curvature also satisfies
		\begin{equation} \label{eqn:6-18}
			\lvert H(0) \rvert \le C \int_{\lvert (x, t) \rvert > \lambda R}
			K(x, t) \big(1 - \sgn (t)v(x, t) \big) \dd x \dd t
			+ C R^{-p} \big(R \sup \lvert D^{2} f \rvert + R^{1 - p} \big).
		\end{equation}
		Here the constant~\begin{math} C \end{math} may also depend
		on~\begin{math} \lambda \end{math}.
	\end{lemma}
	
	\begin{proof}
		\proofstep{Comparison with the tangent layer.}
		We take \begin{math} \theta = (2 - p)/2 \end{math}, so~that
		\begin{math} k = m/\theta > \max \{2, m\} \end{math}. The constants may also depend
		on~\begin{math} b, M \end{math}. Only the final comparison of cutoffs
		involves~\begin{math} \lambda \end{math}. On the tangent~space
		write~\begin{math} C_{0} = A(0) \end{math}
		and~\begin{math} c = \lvert C_{0} \rvert \end{math}, and
		let~\begin{math} B = B_{0} \end{math} be the field in~\textbf{\cref{lem:6-2}}. We put
		\begin{math} d = R \sup \lvert D^{2} f \rvert + R^{2 - q} \end{math}
		and~\begin{math} r = \eta R \end{math}, fixing \begin{math} 0 < \eta < 1/16 \end{math}
		so~that \begin{math} 2 \eta M \le \min (1/4, \delta) \end{math},
		where~\begin{math} \delta \end{math} is the slope~bound in~\textbf{\cref{lem:6-3}} for
		these parameters.
		
		We take~\begin{math} R \end{math} large~enough that~\begin{math} r/2 \end{math} exceeds
		the minimum isolation radius in~\textbf{\cref{lem:6-3}}. We check the hypotheses of that
		lemma on the disk of radius~\begin{math} 2r \end{math}
		with~\begin{math} I = r/2 \end{math}. The condition \begin{math} Df(0) = 0 \end{math}
		gives \begin{math} \lvert Df(x) \rvert \le 2 \eta M \end{math} throughout the disk. At
		a~graph point over \begin{math} \lvert x \rvert < 3r/2 \end{math}, the ball of
		radius~\begin{math} I \end{math} projects into~\begin{math} B_{2r}^{m} \end{math}, and the
		ball itself lies in~\begin{math} B_{R}^{N} \end{math} for
		small~\begin{math} \eta \end{math} in view of the height bound
		\begin{math} \lvert f(x) \rvert \le M \lvert x \rvert^{2}/(2R) \end{math}. Every~zero in the
		ball therefore lies on the graph. In the rescaled variables we have
		\begin{equation*}
			B_{*} \le 2r \sup \lvert D^{2}f \rvert, \qquad
			Z_{*} = (2r)^{2}(r/2)^{-q} = 2^{2 + q}r^{2 - q}, \qquad B_{*} + Z_{*} \le C_{\eta} d.
		\end{equation*}
		Recalling that~\begin{math} I/64 = r/128 \end{math}, we obtain from the last estimate of
		the lemma, for~\begin{math} \lvert Y \rvert \le r/128 \end{math},
		\begin{equation*}
			\lvert B(Y) \rvert \le C L(1 + \lvert Y \rvert)^{2 - \theta}, \qquad
			L = d R^{-2 + \theta}, \qquad c \le C d/R.
		\end{equation*}
		We now fix the scale \begin{math} l = \eta R/2^{16} \end{math} and denote the restriction
		to the normal axis by \begin{math} v_{0}(t) = v(0, t) \end{math}. We
		take~\begin{math} R \end{math} large~enough that~\begin{math} l \ge 4 \end{math} and use
		\begin{math} C_{0} = -D^{2}f(0) \end{math} to obtain
		\begin{math} 10lc \le 10 \eta M/2^{16} < 1/2 \end{math}. We deduce from~\eqref{eqn:4-3}
		that whenever \begin{math} \lvert (x, s) \rvert \le r/128 \end{math},
		\begin{equation*}
			g(x, s) \le C(1 + \lvert s - f(x) \rvert)^{-q}, \qquad
			V(x, s) := 3(1 - v(x, s)^{2}) \le C(1 + \lvert s - f(x) \rvert)^{-p}.
		\end{equation*}
		Indeed, set
		\begin{math} m_{0} = \lVert Df \rVert_{L^{\infty}(B_{2r}^{m})} \le 2 \eta M \end{math}.
		For~\begin{math} \lvert z \rvert < 2r \end{math}, we have
		\begin{equation*}
			\lvert s - f(x) \rvert \le \lvert s - f(z) \rvert + m_{0} \lvert x - z \rvert
			\le (1 + m_{0}^{2})^{1/2} \lvert (x, s) - (z, f(z)) \rvert.
		\end{equation*}
		All other zeros lie at distance at~least~\begin{math} r \end{math} from the point under
		consideration. Taking the sign of the crossing into account, we obtain
		\begin{math} \lvert v_{0}'(t) \rvert \le C(1 + \lvert t \rvert)^{-q} \end{math} and
		\begin{math} \lvert v_{0}(t) - \sgn (t) \rvert \le C(1 + \lvert t \rvert)^{-p} \end{math}
		for~\begin{math} \lvert t \rvert \le 10l \end{math}. Every other
		zero~\begin{math} Y = (x, s) \end{math} in~\begin{math} B_{R}^{N} \end{math} satisfies
		\begin{math} \lvert s \rvert \le M \lvert x \rvert^{2}/(2R) \end{math}, while
		\begin{math} \lvert s \rvert \le \lvert Y \rvert^{2}/R \end{math} outside this ball. Thus
		\begin{math} D(0) \ge \min (1, 2/M)R \end{math} by~\eqref{eqn:6-1}.
		Applying~\textbf{\cref{lem:5-3,lem:6-1}} to the tangent ball in the negative phase with
		radius \begin{math} \frac{1}{2} \min (1, 2/M)R \end{math} gives
		\begin{equation*}
			\lvert v_{0}'(t) - h(t) \rvert \le C R^{-1}(1 + \lvert t \rvert)^{N + p}.
		\end{equation*}
		
		We next refine the estimate for~\begin{math} B \end{math}. We claim that for
		\begin{math} \lvert Y \rvert = \lvert (x, s) \rvert \le r/512 \end{math},
		\begin{equation*}
			\lvert B(Y) \rvert + \lvert DB(Y) \rvert
			\le C L \left[1 + (1 + \lvert Y \rvert)^{2 - \theta}(1 + \lvert s - f(x) \rvert)^{-p} \right].
		\end{equation*}
		To prove this, use~\begin{math} B = G*(VB) \end{math}
		with~\begin{math} G = G_{2} \end{math}, as~in~\textbf{\cref{lem:6-2}}. For the
		contribution from outside~\begin{math} B_{r/128} \end{math}, apply~\eqref{eqn:6-12}
		with~\begin{math} Y_{0} = 0 \end{math}, \begin{math} b_{0} = r/128 \end{math},
		and~\begin{math} D = r/2 \end{math}. Both this contribution and its derivative are bounded
		by \begin{math} C(1 + rc)b_{0}^{-q} \le C_{\eta} R^{-q} \le C_{\eta} L \end{math}, since
		\begin{math} d \ge R^{2 - q} \end{math}.
		
		In the region where \begin{math} \lvert Y' \rvert \le r/128 \end{math} and
		\begin{math} \lvert Y' \rvert \le 2(1 + \lvert Y \rvert) \end{math}, use the preceding bound
		on~\begin{math} B \end{math} and convolve \begin{math} V \end{math}
		with~\begin{math} G + \lvert DG \rvert \end{math}. When
		\begin{math} \lvert Y' - Y \rvert \le \lvert s - f(x) \rvert/4 \end{math}, apply the
		vertical decay estimate and the slope~bound. On the complement, the integral of the kernel
		is bounded by \begin{math} C(1 + \lvert s - f(x) \rvert)^{-p} \end{math}. Each remaining
		dyadic~annulus of radius~\begin{math} \varrho \end{math} contributes at~most
		\begin{math} CL \varrho^{-N - p} \varrho^{2 - \theta} \varrho^{m} = CL \varrho^{1 - p - \theta} \end{math},
		since integration in the vertical direction gives
		\begin{math} \displaystyle \int_{B_{\varrho} \cap B_{r/128}}V \le C \varrho^{m} \end{math}
		for~\begin{math} \varrho \ge 1 \end{math}. The resulting series converges.
		
		Fix a~smooth cutoff~\begin{math} \chi \end{math} on~\begin{math} [0, \infty) \end{math}
		satisfying \begin{math} 0 \le \chi \le 1 \end{math}, equal to~one
		on~\begin{math} [0, 1] \end{math} and vanishing on~\begin{math} [2, \infty) \end{math}. We
		write \begin{math} a_{*} = \lvert (x, s - t) \rvert \end{math} and denote the error in the
		expansion about the normal axis by
		\begin{equation*}
			E(x, s) = v(x, s) - v_{0}(s) - D_{x}v(0, s) \cdot x
			- \frac{1}{2} x \cdot C_{0} x \, v_{0}'(s).
		\end{equation*}
		With the linear~term subtracted, Taylor's formula gives
		\begin{math} \lvert E(x, s) \rvert \le C \lvert x \rvert^{2} \end{math}, which ensures
		absolute convergence. On each annulus in~\begin{math} a_{*} \end{math} the linear~term
		integrates to~zero by reflection in~\begin{math} x \end{math}. We claim that
		\begin{equation*}
			\left\lvert \int_{-l}^{l} v_{0}'(t) \iint \chi(a_{*}/l)K(x, s - t) E(x, s) \dd x \dd s \dd t \right\rvert
			\le C \big(L R^{2 - p - \theta} + c^{2}R^{2 - p} \big).
		\end{equation*}
		\proofstep{The quadratic term and the error on each shell.}
		We decompose the kernel dyadically in~\begin{math} a_{*} \end{math}. Taking differences of
		smooth radial cutoffs gives a~partition of unity subordinate to the annuli
		\begin{math} \varrho/2 \le a_{*} \le 2 \varrho \end{math}.
		Let~\begin{math} K_{\varrho} \end{math} denote the corresponding piece of
		\begin{math} \chi(a_{*}/l)K(x, s - t) \end{math}. The cutoff restricts the sum to
		\begin{math} \varrho \le 4l \end{math}, and we have
		\begin{equation*}
			\lvert K_{\varrho} \rvert + \varrho \lvert \partial_{s} K_{\varrho} \rvert \le C \varrho^{-N - p}.
		\end{equation*}
		Set \begin{math} T_{s} = (\mathrm{Id} + s C_{0})^{-1} \end{math},
		\begin{math} t_{*} = 1 + \lvert t \rvert \end{math},
		\begin{math} \alpha = 2 - \theta - p > 0 \end{math},
		\begin{math} I_{t} = [t - 2 \varrho, t + 2 \varrho] \end{math}, and
		\begin{math} \lambda_{\varrho} = \min (1, \varrho) \end{math}. In what follows,
		\begin{math} \lVert  \cdot \rVert_{1} \end{math} denotes the norm
		in~\begin{math} L^{1}(I_{t}) \end{math}.
		Since~\begin{math} \lvert t \rvert \le l \end{math} and
		\begin{math} \varrho \le 4l \end{math}, for
		\begin{math} \lvert z \rvert \le 2 \varrho \end{math}
		and~\begin{math} s \in I_{t} \end{math} we have
		\begin{math} \lvert (z, s) \rvert < r/512 \end{math}. Thus
		\begin{align*}
			\lVert v_{s}(z, \cdot) \rVert_{1} &\le C \lambda_{\varrho}, \qquad
			\lVert T_{s} \rVert_{\mathrm{op}} \le 2, \quad
			\lVert T_{s} - \mathrm{Id} \rVert_{\mathrm{op}} \le 2c \lvert s \rvert,\\
			\lVert B(z, \cdot) \rVert_{1} &\le CL(\varrho^{2 - \theta} + \varrho t_{*}^{\alpha})
			& &(\varrho \ge 1),\\
			\lvert B(z, s) \rvert + \lvert DB(z, s) \rvert &\le CL t_{*}^{\alpha} & &(\varrho < 1).
		\end{align*}
		To see the estimates for the last two~terms, observe first that
		\begin{math} t_{*} > 10 \max (1, \varrho) \end{math} implies
		\begin{math} \lvert s - f(z) \rvert \ge t_{*}/2 \end{math}. In the remaining range,
		if~\begin{math} \varrho \ge 1 \end{math}, we integrate the bound
		\begin{math} CL[1 + C \varrho^{2 - \theta}(1 + \lvert s - f(z) \rvert)^{-p}] \end{math}
		with respect to~\begin{math} s \end{math}. If instead \begin{math} \varrho < 1 \end{math},
		then~\begin{math} t_{*} \le 10 \end{math} in this range and the pointwise estimate follows
		at~once.
		
		We integrate \begin{math} D_{x}v = T_{s}(B + C_{0}xv_{s}) \end{math} along the horizontal
		segment from the axis, keeping the linear~term separate. This gives
		\begin{align*}
			v(x, s) - v_{0}(s) &= x \cdot T_{s} B(0, s) + R_{1}(x, s)
			+\int_{0}^{1} \tau x \cdot T_{s} C_{0}x \, v_{s}(\tau x, s) \dd \tau,\\
			R_{1}(x, s) &= \int_{0}^{1} x \cdot T_{s} \big(B(\tau x, s) - B(0, s) \big) \dd \tau .
		\end{align*}
		For \begin{math} \lvert x \rvert \le 2 \varrho \end{math} the difference in the second line
		is bounded by \begin{math} 2 \sup_{z} \lVert B(z, \cdot) \rVert_{1} \end{math}
		in~\begin{math} L^{1}(I_{t}) \end{math} when~\begin{math} \varrho \ge 1 \end{math}.
		Otherwise we use the pointwise~bound
		\begin{math} 2 \varrho \sup \lvert DB \rvert \end{math}. For the remainder and the full
		increment this gives
		\begin{align*}
			\lVert R_{1}(x, \cdot) \rVert_{1} &\le C E_{\varrho}, \qquad
			E_{\varrho} = L\begin{cases}
				\varrho^{3 - \theta} + \varrho^{2} t_{*}^{\alpha}, &\varrho \ge 1,\\
				\varrho^{3} t_{*}^{\alpha}, &\varrho < 1,
			\end{cases}\\
			W_{\varrho} &= \sup_{\lvert x \rvert \le 2 \varrho} \lVert v(x, \cdot) - v_{0} \rVert_{1}
			\le C(\lambda_{\varrho}^{-1}E_{\varrho} + c \varrho^{2} \lambda_{\varrho}).
		\end{align*}
		The linear~term \begin{math} D_{x}v(0, s) \cdot x \end{math} cancels in the error.
		Replacing~\begin{math} T_{s} \end{math} by~\begin{math} \mathrm{Id} \end{math} in the last
		integral of the expansion costs at~most
		\begin{math} Cc^{2} \varrho^{2}(t_{*} + \varrho) \lambda_{\varrho} \end{math}
		in~\begin{math} L^{1}(I_{t}) \end{math}. Since
		\begin{math} \int_{0}^{1} \tau \dd \tau = 1/2 \end{math}, subtracting the quadratic term
		leaves a~difference involving \begin{math} v_{s}(\tau x, s) - v_{0}'(s) \end{math}. We
		integrate this difference by parts in~\begin{math} s \end{math} and obtain
		\begin{align*}
			\left\lvert \int K_{\varrho}(v_{s}(\tau x, s) - v_{0}'(s)) \dd s \right\rvert
			&\le C \varrho^{-N - p - 1}W_{\varrho},\\
			\left\lvert \iint K_{\varrho} E(x, s) \dd x \dd s \right\rvert
			&\le C \varrho^{-1 - p} \big(E_{\varrho} + c^{2} \varrho^{2}(t_{*} + \varrho) \lambda_{\varrho}
			+c \varrho W_{\varrho} \big).
		\end{align*}
		We now use \begin{math} c \varrho/\lambda_{\varrho} \le C \end{math} and the moment bound
		\begin{math} \int_{-l}^{l} t_{*} \lvert v_{0}'(t) \rvert \dd t \le C \end{math}. On
		integrating against~\begin{math} \lvert v_{0}' \rvert \end{math}, we find that the
		contribution of a~single annulus is bounded by
		\begin{align*}
			C\begin{cases}
				L \varrho^{2 - p - \theta} + c^{2} \varrho^{2 - p}, &\varrho \ge 1,\\
				(L + c^{2})\varrho^{2 - p}, &\varrho < 1.
			\end{cases}
		\end{align*}
		We sum these bounds over the dyadic values of~\begin{math} \varrho \end{math} to obtain
		\begin{equation*}
			C(L + c^{2}) \sum_{\varrho < 1} \varrho^{2 - p}
			+C \sum_{1 \le \varrho \le 4l} \big(L \varrho^{2 - p - \theta} + c^{2} \varrho^{2 - p} \big)
			\le C(LR^{2 - p - \theta} + c^{2}R^{2 - p}).
		\end{equation*}
		The last~inequality uses the positivity of both exponents. Recalling that
		\begin{math} L = dR^{-2 + \theta} \end{math} and~\begin{math} c \le C d/R \end{math}, we
		see that the error is bounded by \begin{math} C(d + d^{2})R^{-p} \end{math} and hence
		is~\begin{math} o(R^{-p}) \end{math} whenever~\begin{math} d \to 0 \end{math}.
		
		\proofstep{The normal equation.}
		Before integrating in the normal direction, we modify the restriction of the solution to
		the axis by setting
		\begin{math} w_{l}(t) = \eta_{0}(t/l)v_{0}(t) + (1 - \eta_{0}(t/l)) \sgn (t) \end{math},
		where~\begin{math} \eta_{0} \end{math} is a~fixed smooth even cutoff, equal to~one
		on~\begin{math} \lvert t \rvert \le 3 \end{math} and to~zero
		on~\begin{math} \lvert t \rvert \ge 4 \end{math}. For this function we have the identity
		\begin{equation*}
			\int w_{l}'(A_{1} w_{l} - F(w_{l})) = 0.
		\end{equation*}
		The contribution of the nonlinearity vanishes, since
		\begin{math} \int w_{l}'F(w_{l}) = W_{0}(-1) - W_{0}(1) = 0 \end{math}. To treat the other
		term, fix a~translation \begin{math} b' \end{math} and put
		\begin{math} \delta w(t) = w_{l}(t + b') - w_{l}(t) \end{math}. Translating the variable
		of integration in the last~term on the first line, we obtain
		\begin{align*}
			&\int w_{l}'(t) \big(2w_{l}(t) - w_{l}(t + b') - w_{l}(t - b') \big) \dd t\\
			& \qquad = \int \big(w_{l}'(t + b') - w_{l}'(t) \big) \delta w(t) \dd t
			= \frac{1}{2} \int \frac{d}{dt}(\delta w(t))^{2} \dd t = 0 .
		\end{align*}
		The difference vanishes at both~ends. The absolute integral in the first line is bounded
		by \begin{math} C \lVert w_{l}' \rVert_{1} \min (1, \lvert b' \rvert^{2}) \end{math}, which
		is integrable against \begin{math} K_{1}(b') \, db' \end{math}
		since~\begin{math} p < 2 \end{math}.
		
		For~\begin{math} \lvert t \rvert \ge l/2 \end{math}, the estimates along the axis and the
		properties of the cutoff give
		\begin{math} \lvert w_{l} - \sgn (t) \rvert + l \lvert w_{l}' \rvert \le Cl^{-p} \end{math}.
		Since \begin{math} \lVert w_{l}''' \rVert_{\infty} \le C \end{math}, we obtain,
		for~\begin{math} \lvert t \rvert \ge 3l/4 \end{math},
		\begin{equation*}
			\lvert w_{l}''(t) \rvert \le l \lvert w_{l}'(t + l^{-1}) - w_{l}'(t) \rvert + C/l \le C'/l .
		\end{equation*}
		For~\begin{math} \lvert t \rvert \ge l \end{math} we split the integral of the second
		difference at~\begin{math} 1 \end{math} and~\begin{math} l/4 \end{math} to obtain
		\begin{equation*}
			\lvert A_{1}w_{l}(t) - F(w_{l}(t)) \rvert
			\le C \left(l^{-1} \int_{0}^{1} z^{1 - p} \dd z +
			l^{-p} \int_{1}^{l/4}z^{-1 - p} \dd z +
			\int_{l/4}^{\infty} z^{-1 - p} \dd z + l^{-p} \right)
			\le C'/l .
		\end{equation*}
		As~\begin{math} w_{l}' = 0 \end{math} outside~\begin{math} [-4l, 4l] \end{math},
		integrating the bound on the derivative gives
		\begin{math} \int_{\lvert t \rvert > l} \lvert w_{l}' \rvert \le Cl^{-p} \end{math}.
		On~\begin{math} [-l, l] \end{math} we use the equation
		\begin{math} F(w_{l}(t)) = A_{N} v(0, t) \end{math}. Separating these two regions in the
		integral identity yields
		\begin{align*}
			\int_{-l}^{l} v_{0}'(t)(A_{N} v(0, t) - A_{1} w_{l}(t)) \dd t
			&= \int_{\lvert t \rvert > l}w_{l}'(A_{1}w_{l} - F(w_{l})) \dd t\\
			&= O(R^{-p - 1}).
		\end{align*}
		For~\begin{math} \lvert t \rvert \le l \end{math} we write the difference of the two
		operators as
		\begin{equation*}
			\PV \iint K(x, s - t)(w_{l}(s) - v(x, s)) \dd x \dd s
		\end{equation*}
		by applying~\eqref{eqn:2-4} first to the symmetric second differences of the lift
		of~\begin{math} w_{l} \end{math}. On the support of~\begin{math} \chi(a_{*}/l) \end{math}
		we may use \begin{math} w_{l}(s) = v_{0}(s) \end{math} and expand about the axis. The odd
		linear~term integrates to~zero for~each symmetric truncation. Up~to the error estimated on
		the dyadic annuli, integration in the normal direction gives the local contribution
		\begin{math} -\kappa_{R} H(0) \end{math}, where
		\begin{equation*}
			\kappa_{R} = \frac{1}{2} \int_{-l}^{l} v_{0}'(t) \int
			\chi(a_{*}/l)K(x, s - t)x_{1}^{2} v_{0}'(s) \dd x \dd s \dd t.
		\end{equation*}
		By tangential symmetry we may replace \begin{math} x \cdot C_{0} x \end{math} by
		\begin{math} x_{1}^{2} \tr C_{0} = x_{1}^{2} H(0) \end{math} under the integral. The minus
		sign reflects the order of subtraction in \begin{math} w_{l}(s) - v(x, s) \end{math}.
		
		\proofstep{Convergence of the coefficient.}
		The integrand is supported where~\begin{math} \lvert t \rvert \le l \end{math}
		and~\begin{math} \lvert s \rvert \le 3l \end{math}. With
		\begin{math} w_{*}(t) = (1 + \lvert t \rvert)^{-q} \end{math}, the estimates along the axis
		give \begin{math} \lvert v_{0}' \rvert + h \le Cw_{*} \end{math}
		on~\begin{math} [-3l, 3l] \end{math}. Integration in the tangential variables using
		\eqref{eqn:5-3} gives an integrable majorant, since
		\begin{equation*}
			\iint w_{*}(t)w_{*}(s) \lvert s - t \rvert^{1 - p} \dd s \dd t
			\le \lVert w_{*} \rVert_{1} \left(\frac{2 \lVert w_{*} \rVert_{\infty}}{2 - p} + \lVert w_{*} \rVert_{1} \right).
		\end{equation*}
		We know that~\begin{math} v_{0}' \to h \end{math} locally uniformly. It follows by
		dominated convergence that \begin{math} \kappa_{R} \to \kappa \end{math}, with the limit
		given by~\eqref{eqn:5-2}. As the estimates are uniform in the choice of the graph, we have
		\begin{math} \kappa_{R} \ge \kappa/2 \end{math} once \begin{math} R \end{math} is
		sufficiently large.
		
		\proofstep{The exterior term.}
		To estimate the remaining part of the normal integral, write
		\begin{math} K_{l} = (1 - \chi(\lvert  \cdot \rvert/l))K \end{math} and put
		\begin{equation*}
			\mathcal{P}_{l} = \int_{-l}^{l} v_{0}'(t) \iint K_{l}(x, s - t)
			(w_{l}(s) - v(x, s)) \dd x \dd s \dd t .
		\end{equation*}
		In view of \begin{math} R^{-1} \le R^{1 - p} \le d \end{math}, we can combine the error in
		the normal equation with the sum of the errors over the annuli to obtain
		\begin{equation*}
			\lvert \kappa_{R} H(0) - \mathcal{P}_{l} \rvert
			\le C R^{-p}(d + d^{2}) \le C' R^{-p}d .
		\end{equation*}
		Since \begin{math} \lVert K_{l} \rVert_{1} \le Cl^{-p} \end{math} and
		\begin{math} \displaystyle \int_{-l}^{l} \lvert v_{0}' \rvert \le C \end{math}, we have the
		required bound on the exterior integral. Recalling
		that~\begin{math} d \le M + 1 \end{math} and dividing by the coefficient, which satisfies
		\begin{math} \kappa_{R} \ge \kappa/2 \end{math}, we obtain~\eqref{eqn:6-16}.
		
		For~\eqref{eqn:6-17} we need the leading term of \begin{math} \mathcal{P}_{l} \end{math}.
		Before replacing~\begin{math} \kappa_{R} \end{math} by its limit, we estimate the
		truncated kernel as~follows
		\begin{equation*}
			\lVert DK_{l} \rVert_{1} + \sup_{s} \int_{\R^{m}}K_{l}(x, s) \dd x \le C l^{-1 - p}.
		\end{equation*}
		Indeed, scaling gives \begin{math} K_{l}(X) = l^{-N - p} \mathcal{K}(X/l) \end{math},
		where \begin{math} \mathcal{K} = (1 - \chi(\lvert  \cdot \rvert))K \end{math} vanishes
		near the~origin and
		\begin{math} \lvert \mathcal{K} \rvert + \lvert D \mathcal{K} \rvert \le C(1 + \lvert X \rvert)^{-N - p} \end{math}.
		The error in replacing \begin{math} K_{l}(x, s - t) \end{math}
		by~\begin{math} K_{l}(x, s) \end{math} in the exterior integral is at~most
		\begin{math} 2 \lVert DK_{l} \rVert_{1} \int_{-l}^{l} \lvert t v_{0}'(t) \rvert \dd t \le Cl^{-1 - p} \end{math}
		since~\begin{math} q > 2 \end{math}. We may then replace~\begin{math} w_{l}(s) \end{math}
		by~\begin{math} \sgn (s) \end{math} at a~cost of at~most
		\begin{math} Cl^{-1 - p} \lVert w_{l} - \sgn \rVert_{1} \end{math}, which
		is~\begin{math} O(l^{-1 - p}) \end{math} since~\begin{math} p > 1 \end{math}. Integrating
		in the normal direction and using
		\begin{math} \displaystyle \int_{-l}^{l} v_{0}' = v_{0}(l) - v_{0}(-l) = 2 + O(l^{-p}) \end{math},
		we obtain
		\begin{equation*}
			\mathcal{P}_{l} = 2 \iint K_{l}(x, s)
			(\sgn (s) - v(x, s)) \dd x \dd s + O(l^{-1 - p}).
		\end{equation*}
		
		To compare the cutoffs, put \begin{math} d_{0} = R \sup \lvert D^{2} f \rvert \end{math}
		and rescale by \begin{math} (x, s) = R(y, t) \end{math}. The cutoffs agree outside the
		annulus
		\begin{equation*}
			\min (l/R, \lambda) \le \lvert (y, t) \rvert \le b_{*} := \max (2l/R, \lambda) < 1 .
		\end{equation*}
		On this annulus the product of the kernel and the volume factor is bounded by a~constant
		times~\begin{math} R^{-p} \end{math}. By Taylor's formula, all zeros in the rescaled
		unit~ball lie in the strip \begin{math} \lvert t \rvert \le d_{0}/2 \end{math}.
		For~\begin{math} \lvert t \rvert > d_{0} \end{math} the horizontal segment from the point
		to the axis thus lies in a~single phase. In the original variables the distance from such
		a~point to the zero~set is at~least
		\begin{math} R \min (\lvert t \rvert/2, 1 - b_{*}) \end{math}. Hence on the whole annulus
		we have
		\begin{equation*}
			\lvert \sgn (t) - v(Ry, Rt) \rvert
			\le 2 \mathbf{1}_{\{\lvert t \rvert \le d_{0}\}} + C_{b_{*}}(1 + R \lvert t \rvert)^{-p}.
		\end{equation*}
		Integrating this bound, we find that changing the cutoff introduces an error of
		\begin{math} O_{\lambda}(R^{-p}(d_{0} + R^{-1})) \end{math}, since
		\begin{math} \displaystyle \int_{0}^{1}(1 + Rt)^{-p} \dd t \le 1/(R(p - 1)) \end{math}.
		Denoting by~\begin{math} J_{\lambda} \end{math} the integral in~\eqref{eqn:6-17} without
		the factor of~two and recalling that \begin{math} d = d_{0} + R^{1 - p} \end{math}, we
		arrive at
		\begin{equation*}
			\lvert \kappa_{R} H(0) - 2J_{\lambda} \rvert
			\le C_{\lambda} R^{-p}(d + R^{-1}) \le C'_{\lambda} R^{-p}d .
		\end{equation*}
		For~\begin{math} t \ne 0 \end{math} the identity
		\begin{math} \lvert \sgn (t) - v(x, t) \rvert = 1 - \sgn (t)v(x, t) \end{math} allows us to
		take absolute values and use \begin{math} \kappa_{R} \ge \kappa/2 \end{math} to
		obtain~\eqref{eqn:6-18}. Under the additional assumption
		\begin{math} R \sup \lvert D^{2}f \rvert \to 0 \end{math} we
		have~\begin{math} d = o(1) \end{math}. It follows that
		\begin{math} (\kappa_{R} - \kappa)H(0) = o(R^{-p}) \end{math} by~\eqref{eqn:6-16}, and we
		obtain~\eqref{eqn:6-17} on replacing the coefficient by its limit.
	\end{proof}
	
	\section{Normal coordinates and the interaction of parallel sheets}\label{sec:7}
	
	We turn to the quadratic form, using the estimates of~\textbf{Section~\ref{sec:6}}. We
	write~\begin{math} U = \layer \end{math} and~\begin{math} h = U' \end{math}. The
	coefficient~\begin{math} \kappa \end{math} is the~same in~both local terms.
	
	\subsection{Normal coordinates near a regular zero}\label{subsec:7-1}
	\Needspace{5\baselineskip}
	\begin{lemma} \label{lem:7-1}
		Suppose that~\begin{math} L \end{math}, defined in~\textbf{\cref{def:6-1}}, is finite.
		For~\begin{math} P \in Z \end{math} with~\begin{math} l = L(P) \end{math} sufficiently
		large we have \begin{math} g(P) \ge h(0)/2 \end{math}. Take orthonormal coordinates with
		origin \begin{math} P \end{math} and last vector~\begin{math} \mathbf{n}(P) \end{math}.
		There is a~constant~\begin{math} c_{0} > 0 \end{math} such~that the zero~set contains
		a~graph through~\begin{math} P \end{math} over the disk of
		radius~\begin{math} 4c_{0}l \end{math}, and every~zero in
		\begin{math} B_{3c_{0}l}(P) \end{math} belongs to this graph. Its defining
		function~\begin{math} f \end{math}
		satisfies~\begin{math} \lvert Df \rvert \le 1/10 \end{math} and
		\begin{math} \lvert D^{2}f \rvert \le C/l \end{math}. By
		decreasing~\begin{math} c_{0} \end{math} we can make the upper~bound
		for~\begin{math} \lvert Df \rvert \end{math} arbitrarily small. Moreover, for~any fixed
		\begin{math} 0 < \theta < \min (1/2, 2 - p) \end{math}
		and~\begin{math} k = m/\theta \end{math}, we have
		\begin{equation*}
			\lVert \varphi - \varphi(0) \rVert_{W^{3, k}(B_{1}^{m})} \le C, \qquad
			\varphi(x) = f(c_{0} l x)/(c_{0} l), \qquad
			\lvert H(P) \rvert \le C l^{-p}.
		\end{equation*}
		Here we choose~\begin{math} c_{0} \end{math} sufficiently small for the
		given~\begin{math} \theta \end{math}. The function~\begin{math} B_{P} \end{math}
		from~\textbf{\cref{lem:6-2}} satisfies, on each fixed
		ball~\begin{math} B_{M}(P) \end{math} and for~all sufficiently
		large~\begin{math} l \end{math},
		\begin{equation*}
			\lvert B_{P} \rvert \le C_{M} l^{-2 + \theta}.
		\end{equation*}
		If \begin{math} X = P + t \mathbf{n}(P) \end{math} and
		\begin{math} \lvert t \rvert \le c_{0} l \end{math}, then~\begin{math} P \end{math} is the
		unique zero nearest to~\begin{math} X \end{math}. In these coordinates the volume element
		is \begin{math} J_{P}(t) \dd t \, dS(P) \end{math}, where
		\begin{math} J_{P}(t) = \det(\mathrm{Id} + t A(P)) = 1 + O(\lvert t \rvert/l) \end{math} on
		the tangent~space. Moreover, \begin{math} g(X) \le C(1 + \lvert t \rvert)^{-q} \end{math}.
		For~\begin{math} h = U' \end{math} and every~\begin{math} Y \in \R^{N} \end{math}, we have
		\begin{equation} \label{eqn:7-1}
			\lvert Dv(P + Y) - h(Y \cdot \mathbf{n}(P)) \mathbf{n}(P) \rvert \le C l^{-1} \langle Y \rangle^{N + p}.
		\end{equation}
	\end{lemma}
	
	\begin{proof}
		Recall the definition of~\begin{math} L \end{math}. For~every
		\begin{math} Q \in Z \cap B_{l/4}(P) \end{math}, \textbf{\cref{lem:6-1}} gives
		\begin{equation*}
			D(Q) \ge L(Q) - 1 \ge 3l/4 - 1 \ge l/2.
		\end{equation*}
		Thus \begin{math} Q \end{math} is regular and, by transversality,
		\begin{math} v < 0 \end{math} in \begin{math} B_{l/8}(Q - (l/8) \mathbf{n}(Q)) \end{math}.
		Applying~\eqref{eqn:5-8} with~\begin{math} j = 1 \end{math} at~\begin{math} Q \end{math}
		proves~\eqref{eqn:7-1} at each such point, in~particular at~\begin{math} P \end{math}.
		Hence \begin{math} g(Q) \ge h(0)/2 \end{math} for~all sufficiently
		large~\begin{math} l \end{math} and, by~\textbf{\cref{lem:6-1}},
		\begin{math} \lVert A(Q) \rVert_{\mathrm{op}} \le 2/D(Q) \le 4/l \end{math}.
		
		To construct the graph, we lift the radial segments of length
		at~most~\begin{math} 4c_{0}l \end{math} in~\begin{math} T_{P}S \end{math} by the implicit
		function theorem. We continue each lift until the angle between the normal
		and~\begin{math} \mathbf{n}(P) \end{math} reaches \begin{math} \pi/4 \end{math} or the
		lift~\begin{math} \gamma \end{math} leaves \begin{math} B_{l/4}(P) \end{math}. As long as
		neither occurs, we have
		\begin{align*}
			\mathrm{length}(\gamma) &\le 4 \sqrt{2} \, c_{0}l < l/4,\\
			\mathrm{length}(\mathbf{n} \circ \gamma)
			&\le (4/l) \, \mathrm{length}(\gamma)
			\le 32c_{0} < \arctan (1/10)
		\end{align*}
		for sufficiently small~\begin{math} c_{0} \end{math}. Neither stopping condition can
		therefore occur. Since~\begin{math} g \ge h(0)/2 \end{math}, the implicit function theorem
		gives both continuation of the lift to the endpoint and smooth dependence on it. The
		resulting graph satisfies \begin{math} \lvert Df \rvert \le \tan (32c_{0}) \end{math} by
		the angle estimate.
		
		Lifting a~horizontal vector~\begin{math} w \end{math} to
		\begin{math} \hat{w} = (w, Df \cdot w) \end{math} and evaluating the second fundamental
		form on this vector, we obtain
		\begin{equation*}
			\lvert D^{2}f[w, w] \rvert = \sqrt{1 + \lvert Df \rvert^{2}} \, \lvert \langle A \hat{w}, \hat{w} \rangle \rvert
			\le (4/l)(1 + \lvert Df \rvert^{2})^{3/2} \lvert w \rvert^{2}.
		\end{equation*}
		Every~zero in~\begin{math} B_{3c_{0}l}(P) \end{math} has the~same horizontal projection as
		some point~\begin{math} Q \end{math} on the graph and lies within
		\begin{math} 3c_{0}l + (3/10)c_{0}l \end{math} of~\begin{math} Q \end{math}. If the zero
		differed from~\begin{math} Q \end{math}, then~\eqref{eqn:6-1} applied to the vertical
		chord would give \begin{math} D(Q) \le 2(3 + 3/10)c_{0}l < l/2 \end{math}, a
		contradiction.
		
		We apply~\textbf{\cref{lem:6-3}} with~\begin{math} r = 2c_{0}l \end{math},
		\begin{math} I = c_{0}l/2 \end{math} and~\begin{math} b = h(0)/2 \end{math}. The bound on
		the rescaled Hessian is uniform for small~\begin{math} c_{0} \end{math}, so we may
		decrease~\begin{math} c_{0} \end{math} until the slope hypothesis holds.
		For~\begin{math} \lvert x \rvert \le 3r/4 \end{math} the ball of
		radius~\begin{math} I \end{math} centered at~\begin{math} (x, f(x)) \end{math} projects
		into the disk of radius~\begin{math} r \end{math}. It lies
		in~\begin{math} B_{3c_{0}l}(P) \end{math} since
		\begin{math} \lvert f(x) \rvert \le \lvert x \rvert/10 \end{math}. This verifies the
		isolation hypothesis. In the notation of the lemma,
		\begin{equation*}
			B_{*} \le Cr/l, \qquad Z_{*} = r^{2} I^{-q} = 4^{q} r^{2 - q} = o(1).
		\end{equation*}
		Rescaling the estimate on the disk of half the radius by a~factor of~two gives the
		asserted Sobolev bound. The last assertion of the~same lemma bounds the
		quantity~\begin{math} B_{P} \end{math} defined in~\textbf{\cref{lem:6-2}}, since for~all
		sufficiently large scales we have~\begin{math} M < I/64 \end{math}. On the disk of
		radius~\begin{math} c_{0}l \end{math} the graph also satisfies the hypotheses
		of~\textbf{\cref{lem:6-4}}, so
		\begin{math} \lvert H(P) \rvert \le C(c_{0}l)^{-p} \end{math}.
		
		Finally, let \begin{math} X = P + t \mathbf{n}(P) \end{math} with
		\begin{math} \lvert t \rvert \le c_{0}l < D(P)/4 \end{math}. For~each
		\begin{math} Q \in Z \setminus \{P\} \end{math}, estimate~\eqref{eqn:6-1} gives
		\begin{equation*}
			\lvert X - Q \rvert^{2} - t^{2} \ge (1 - 2 \lvert t \rvert/D(P)) \lvert P - Q \rvert^{2} > 0.
		\end{equation*}
		In~particular, \begin{math} P \end{math} is the unique nearest zero. Differentiating
		\begin{math} P \mapsto P + t \mathbf{n}(P) \end{math} along the surface
		gives~\begin{math} I + t A(P) \end{math}, so the curvature bound
		of~\textbf{\cref{lem:6-1}} yields
		\begin{equation*}
			J_{P}(t) = \prod_{i = 1}^{m}(1 + t \lambda_{i}) = 1 + O(\lvert t \rvert/l) > 0,
			\qquad \lvert t \lambda_{i} \rvert \le 4 \lvert t \rvert/l .
		\end{equation*}
		We also have \begin{math} \dist (X, Z) = \lvert t \rvert \end{math}, and hence
		by~\eqref{eqn:4-3} we obtain \begin{math} g(X) \le C(1 + \lvert t \rvert)^{-q} \end{math}.
	\end{proof}
	
	\subsection{Local terms and interactions between sheets}\label{subsec:7-2}
	\Needspace{5\baselineskip}
	\begin{lemma} \label{lem:7-2}
		Assume that~\begin{math} L \end{math} is finite and adopt the normal coordinates
		of~\textbf{\cref{lem:7-1}}. Given~\begin{math} \epsilon > 0 \end{math}, we
		take~\begin{math} c > 0 \end{math} sufficiently small and then
		choose~\begin{math} T \end{math} sufficiently large in terms of
		\begin{math} \epsilon, c, \theta \end{math}. Write
		\begin{math} U_{T}^{S} = \{P \in Z:L(P) > T\} \end{math}. We consider the pairs
		\begin{math} X = P + t \mathbf{n}(P) \end{math} and
		\begin{math} Y = Q + s \mathbf{n}(Q) \end{math} for which
		\begin{equation*}
			P, Q \in U_{T}^{S}, \qquad \lvert t \rvert \le cL(P), \quad \lvert s \rvert \le cL(Q),
			\quad \lvert X - Y \rvert \le c \min (L(X), L(Y)).
		\end{equation*}
		Then every locally Lipschitz function~\begin{math} f \end{math}
		on~\begin{math} U_{T/2}^{S} \end{math} satisfies
		\begin{equation} \label{eqn:7-2}
			\frac{1}{2} \iint K(X - Y)g(X)g(Y)(f(P) - f(Q))^{2} \dd X \dd Y
			\le (\kappa + \epsilon) \int_{U_{T/2}^{S}} \lvert \nabla_{S} f \rvert^{2} \, dS.
		\end{equation}
		The integral on the left is taken over the specified pairs or any measurable subset of
		them. There also exists a~fixed~\begin{math} M < \infty \end{math} depending on
		\begin{math} p, N, \epsilon \end{math} such~that every
		\begin{math} P \in U_{T}^{S} \end{math} satisfies
		\begin{equation} \label{eqn:7-3}
			\int_{\lvert t \rvert \le M} g(X)J_{P}(t)
			\int_{\lvert Y - P \rvert \le 3M} K(X - Y)g(Y)(1 - \mathbf{n}(X) \cdot \mathbf{n}(Y)) \dd Y \dd t
			\ge (\kappa - \epsilon) \lvert A(P) \rvert^{2} - C_{\epsilon} L(P)^{-4 + 2 \theta},
		\end{equation}
		where \begin{math} X = P + t \mathbf{n}(P) \end{math} and~\begin{math} \theta \end{math}
		is fixed as~in~\textbf{\cref{lem:7-1}}.
	\end{lemma}
	
	\begin{proof}
		We begin by writing the density in normal coordinates. We recall
		from~\textbf{\cref{lem:6-1}} that~\begin{math} L \end{math}
		is~\begin{math} 1 \end{math}-Lipschitz. With the notation of~\textbf{\cref{lem:7-1}}, we
		put \begin{math} G_{P}(t) = J_{P}(t)g(X) \end{math}
		on~\begin{math} \lvert t \rvert \le cL(P) \end{math}
		and~\begin{math} G_{P}(t) = 0 \end{math} elsewhere.
		For~\begin{math} l = L(P) > T \end{math} and
		\begin{math} w_{q}(t) = (1 + \lvert t \rvert)^{-q} \end{math} the bounds on the Jacobian
		and the gradient give
		\begin{math} \lvert J_{P}(t) - 1 \rvert \le C \lvert t \rvert/l \end{math} and
		\begin{math} G_{P}(t) \le Cw_{q}(t) \end{math} on this interval. Combining these bounds
		with~\eqref{eqn:7-1} along the normal, where \begin{math} Y = t \mathbf{n}(P) \end{math},
		we obtain
		\begin{equation*}
			G_{P}(t) \le H_{T}(t) := \min \{Cw_{q}(t), \, h(t) + CT^{-1}(1 + \lvert t \rvert)^{N + 2 + p}\}.
		\end{equation*}
		By~\textbf{\cref{lem:2-4}} we can choose the constant
		so~that~\begin{math} Cw_{q} \ge h \end{math}. We then
		have~\begin{math} H_{T} \to h \end{math} pointwise. After integration in the tangential
		variables,~\eqref{eqn:5-3} bounds the integrand
		by~\begin{math} Cw_{q}(t)w_{q}(s) \lvert t - s \rvert^{1 - p} \end{math}.
		Since~\begin{math} w_{q} \in L^{1} \cap L^{\infty} \end{math}
		and~\begin{math} \int_{0}^{1} r^{1 - p} \dd r = 1/(2 - p) \end{math}, this majorant is integrable.
		Dominated convergence gives
		\begin{equation*}
			\frac{1}{2} \int H_{T}(t)H_{T}(s) \int_{\R^{m}}
			\xi_{1}^{2} K(\xi, t - s) \, d \xi \dd t \dd s \longrightarrow \kappa.
		\end{equation*}
		
		\proofstep{Proof of~\eqref{eqn:7-2}.}
		Put~\begin{math} b = \lvert P - Q \rvert \end{math}. The restrictions on the pair, together
		with the Lipschitz estimate for~\begin{math} L \end{math}, imply
		\begin{equation*}
			b \le cl + c(1 + c)l + c(l + b), \qquad
			b \le \frac{3c + c^{2}}{1 - c} \, l \le 4cl
		\end{equation*}
		for sufficiently small~\begin{math} c \end{math}. Take~\begin{math} c \end{math}
		small~enough that~\begin{math} 8c < c_{0} \end{math}, with~\begin{math} c_{0} \end{math}
		as~in~\textbf{\cref{lem:7-1}}. Write~\begin{math} Q = \exp_{P}(\xi) \end{math} in geodesic
		coordinates, where~\begin{math} \lvert \xi \rvert \le 8cl \end{math}. We integrate along
		the geodesic~\begin{math} \gamma(u) = \exp_{P}(u \xi) \end{math}
		for~\begin{math} 0 \le u \le 1 \end{math}. The length~bound keeps the geodesic in
		a~compact subset of the graph, so it exists up~to time one.
		
		The differential of the endpoint map differs from the ambient inclusion
		by~\begin{math} O(c) \end{math}. Its surface Jacobian is~\begin{math} 1 + O(c) \end{math}.
		
		To see this, vary the initial velocity in the direction~\begin{math} \eta \end{math}. The
		Jacobi field~\begin{math} J \end{math} of this variation has initial
		data~\begin{math} J(0) = 0, \ J'(0) = \eta \end{math}. In a~parallel frame it satisfies
		\begin{equation*}
			J(u) = u \eta - \int_{0}^{u}(u - v) \mathcal{K}(v)J(v) \dd v, \qquad
			\lVert \mathcal{K} \rVert_{\infty} \le C \lvert \xi \rvert^{2}/l^{2}
		\end{equation*}
		where the bound on the curvature term follows from the Gauss equation and the uniform
		estimate for the second fundamental form. For small~\begin{math} c \end{math} the integral
		equation gives \begin{math} \sup \lvert J \rvert \le 2 \lvert \eta \rvert \end{math}, whence
		\begin{math} J(1) = \eta + O(c^{2} \lvert \eta \rvert) \end{math} in this frame. In ambient
		coordinates each parallel unit~vector changes by at~most
		\begin{math} C \lvert \xi \rvert/l \end{math}, again by the bound on the second fundamental
		form.
		
		The projection of the endpoint map onto the initial tangent~plane is therefore the
		identity plus a~function vanishing at~zero with Lipschitz constant
		at~most~\begin{math} C c \end{math}. For small~\begin{math} c \end{math} the projected map
		is injective. Applying the contraction mapping theorem on the closed~disk of
		radius~\begin{math} 8cl \end{math}, we find that the image contains the disk of
		radius~\begin{math} 4cl \end{math}. This justifies the parametrization for~every pair in
		the integral. We also have
		\begin{equation*}
			\lvert Y - X \rvert \ge (1 - Cc)(\lvert \xi \rvert^{2} + (s - t)^{2})^{1/2}
		\end{equation*}
		since \begin{math} Q - P = \xi + O(c \lvert \xi \rvert) \end{math},
		\begin{math} \mathbf{n}(Q) - \mathbf{n}(P) = O(\lvert \xi \rvert/l) \end{math}
		and~\begin{math} \lvert s \rvert \le 2cl \end{math}.
		
		Along the geodesic joining~\begin{math} \gamma(0) = P \end{math}
		to~\begin{math} \gamma(1) = Q \end{math}, Cauchy--Schwarz gives, for
		almost~every~\begin{math} (P, \xi) \end{math},
		\begin{align*}
			\lvert f(Q) - f(P) \rvert^{2}
			&= \left\lvert \int_{0}^{1} \langle \nabla_{S} f(\gamma(u)), \dot \gamma(u) \rangle \dd u \right\rvert^{2}\\
			&\le \int_{0}^{1} \lvert \langle \nabla_{S} f(\gamma(u)), \dot \gamma(u) \rangle \rvert^{2} \dd u.
		\end{align*}
		Here \begin{math} f \circ \gamma \end{math} is absolutely continuous. To justify the chain
		rule, recall that~\begin{math} f \end{math} is differentiable almost~everywhere
		on~\begin{math} S \end{math} and that the geodesic flow preserves
		\begin{math} dS(P) \dd \xi \end{math}. By Fubini's theorem the chain rule holds for
		almost~every~\begin{math} u \end{math} along the geodesic corresponding to almost~every
		initial pair~\begin{math} (P, \xi) \end{math}.
		
		We verify the invariance of the measure in local position and covector coordinates
		\begin{math} (x, p) \end{math}. In these coordinates the Hamiltonian of the geodesic flow
		is \begin{math} \mathcal{H}(x, p) = \frac{1}{2} g^{ij}(x)p_{i} p_{j} \end{math}, and the
		corresponding vector field has divergence
		\begin{equation*}
			\sum_{i} \left(\partial_{x_{i}} \partial_{p_{i}} \mathcal{H}
			-\partial_{p_{i}} \partial_{x_{i}} \mathcal{H} \right) = 0.
		\end{equation*}
		For \begin{math} p_{i} = g_{ij} \xi^{j} \end{math}, write
		\begin{math} \dd \xi_{\mathrm{coord}} \end{math} for Lebesgue measure in the components
		\begin{math} \xi^{j} \end{math} and~\begin{math} \dd \xi \end{math} for Euclidean volume
		on~\begin{math} T_{P}S \end{math}. Then
		\begin{equation*}
			\dd x \dd p = \det(g_{ij}) \dd x \dd \xi_{\mathrm{coord}}
			= \big(\sqrt{\det(g_{ij})} \dd x \big)
			\big(\sqrt{\det(g_{ij})} \dd \xi_{\mathrm{coord}} \big) = \dd S(P) \dd \xi .
		\end{equation*}
		Hence the flow preserves \begin{math} \dd S(P) \dd \xi \end{math} wherever defined. It is
		injective by uniqueness, and the speed is constant.
		
		The distance estimate bounds the kernel by \begin{math} (1 + Cc)K(\xi, s - t) \end{math},
		and each normal density is bounded by~\begin{math} H_{T} \end{math}. For
		fixed~\begin{math} u \end{math} we change variables from~\begin{math} (P, \xi) \end{math}
		to \begin{math} (R, \eta) = (\gamma(u), \dot \gamma(u)) \end{math}.
		Since~\begin{math} L \end{math} is~\begin{math} 1 \end{math}-Lipschitz, we have
		\begin{math} L(R) \ge L(P) - 8cl \ge (1 - 8c)l > T/2 \end{math} for
		small~\begin{math} c \end{math}. Nonnegativity allows us to integrate over the entire
		tangent~space at each~point. Rotational symmetry and the convergence of the second~moment
		then give the upper~bound
		\begin{align*}
			&\frac{1 + Cc}{2} \int_{U_{T/2}^{S}} \int_{\R^{2}}H_{T}(t)H_{T}(s)
			\int_{T_{R}S} K(\eta, s - t) \lvert \nabla_{S} f(R) \cdot \eta \rvert^{2} \dd \eta \dd t \dd s \, dS(R)\\
			& \qquad = (1 + Cc)(\kappa + o_{T \to \infty}(1))
			\int_{U_{T/2}^{S}} \lvert \nabla_{S} f \rvert^{2} \, dS.
		\end{align*}
		We choose~\begin{math} c \end{math} small and then~\begin{math} T \end{math} large to
		obtain~\eqref{eqn:7-2}.
		
		\proofstep{Proof of~\eqref{eqn:7-3}.}
		Write \begin{math} Y = P + y + s \mathbf{n}(P) \end{math} with~\begin{math} y \end{math}
		tangential. We first integrate over the region
		\begin{math} \lvert t \rvert, \lvert s \rvert, \lvert y \rvert \le M \end{math},
		\begin{math} \lvert (y, s - t) \rvert \ge \tau > 0 \end{math}, where both profile
		derivatives have a~positive lower~bound. It follows from~\eqref{eqn:7-1} that
		\begin{math} g(X) = h(t) + O_{M}(1/l) \end{math} and
		\begin{math} g(Y) = h(s) + O_{M}(1/l) \end{math}, and that both normals differ
		from~\begin{math} \mathbf{n}(P) \end{math} by~\begin{math} O_{M}(1/l) \end{math}.
		With~\begin{math} \Pi \end{math} the orthogonal projection onto the tangent~plane
		at~\begin{math} P \end{math}, the rotation identity and~\textbf{\cref{lem:7-1}} give
		\begin{equation*}
			\Pi \mathbf{n}(Y) = A(P)y + O_{M}(l^{-2 + \theta}), \qquad
			\Pi \mathbf{n}(X) = O_{M}(l^{-2 + \theta}).
		\end{equation*}
		Dividing~\eqref{eqn:6-10} by~\begin{math} g(Y) \end{math}, we see that the two errors in
		the factor multiplying \begin{math} A(P) \end{math} are
		each~\begin{math} O_{M}(1/l) \end{math}. Since
		\begin{math} \lvert A(P) \rvert \le C/l \end{math}, we obtain
		\begin{equation*}
			1 - \mathbf{n}(X) \cdot \mathbf{n}(Y) \ge \frac{1}{2} \lvert \Pi(\mathbf{n}(X) - \mathbf{n}(Y)) \rvert^{2}
			\ge \frac{1 - \eta}{2} \lvert A(P)y \rvert^{2} - C_{M, \eta} l^{-4 + 2 \theta}.
		\end{equation*}
		On this region~\begin{math} g(X)J_{P}(t)g(Y) \ge (1 - \eta)h(t)h(s) \end{math} for
		large~\begin{math} T \end{math}, since~\begin{math} h \end{math} has a~positive minimum
		on~\begin{math} [-M, M] \end{math}. Write~\begin{math} \kappa_{M, \tau} \end{math} for the
		integral in~\eqref{eqn:5-2} defining~\begin{math} \kappa \end{math}, restricted to this
		region. By rotational symmetry in~\begin{math} y \end{math}, the left side
		of~\eqref{eqn:7-3} is at~least
		\begin{equation*}
			(1 - \eta)^{2} \kappa_{M, \tau} \lvert A(P) \rvert^{2}
			- C_{M, \tau, \eta}l^{-4 + 2 \theta}.
		\end{equation*}
		Indeed, the kernel is integrable here since~\begin{math} \tau > 0 \end{math}, and all
		omitted contributions are nonnegative. By monotone convergence we may
		choose~\begin{math} M \end{math} large and~\begin{math} \tau \end{math} small
		so~that~\begin{math} \kappa_{M, \tau} > \kappa - \epsilon/2 \end{math}.
		Taking~\begin{math} \eta \end{math} small and then~\begin{math} T \end{math} large
		gives~\eqref{eqn:7-3}.
	\end{proof}
	
	\proofstep{Interaction between different sheets.}
	For the classical Allen--Cahn equation, see~\cite{ChodoshMantoulidis2020,WWLayers2019} for
	estimates of the curvature and the distance between neighboring sheets. For stable nonlocal
	minimal hypersurfaces, see~\cite{CDSV,DSTV2026} for estimates of the distance between
	sheets as the order of the perimeter tends to~one. In equation~\eqref{eqn:1-1}, even pairs
	of points in disjoint coordinate neighborhoods contribute to the~same double integral.

	\Needspace{5\baselineskip}
	\begin{lemma} \label{lem:7-3}
		We use the notation of~\textbf{\cref{def:5-1}} with~\begin{math} N \ge 2 \end{math}. Let
		\begin{math} \mathfrak{m}(X, Y) = \mathfrak{m}(Y, X) \end{math} take values
		in~\begin{math} [0, 1] \end{math}. Assume that \begin{math} \mathfrak{m} = 1 \end{math}
		for \begin{math} \lvert X - Y \rvert \le c_{1} \ell(X) \end{math}, that the cutoff vanishes
		for \begin{math} \lvert X - Y \rvert \ge c_{2} \ell(X) \end{math}, and that
		\begin{math} \lvert D_{Y} \mathfrak{m} \rvert \le C_{0}/\ell(X) \end{math}, where
		\begin{math} 0 < c_{1} < c_{2} \end{math} and~\begin{math} \ell \ge 1 \end{math}. Assume
		also that~\begin{math} \mathfrak{m} \end{math} is locally Lipschitz off the diagonal. The
		derivative bound holds for~each fixed~\begin{math} X \end{math} and
		almost~every~\begin{math} Y \end{math}. Define
		\begin{equation} \label{eqn:7-4}
			\begin{aligned}
				S_{\mathfrak{m}}(X) &= \int (1 - \mathfrak{m}(X, Y))K(X - Y) \mathbf{n}(X) \cdot w(Y) \dd Y,\\
				U_{\mathfrak{m}}[\zeta](X) &= \int (1 - \mathfrak{m}(X, Y))K(X - Y)g(Y)\zeta(Y) \dd Y,\\
				C_{\mathfrak{m}}(X) &= \int \mathfrak{m}(X, Y)K(X - Y)g(Y)(1 - \mathbf{n}(X) \cdot \mathbf{n}(Y)) \dd Y.
			\end{aligned}
		\end{equation}
		Set \begin{math} C_{\mathfrak{m}} = 0 \end{math} when~\begin{math} g = 0 \end{math}. Then
		\begin{equation} \label{eqn:7-5}
			\lvert S_{\mathfrak{m}}(X) \rvert
			\le \left\lvert \int (1 - \mathfrak{m}(X, Y))K(X - Y)w(Y) \dd Y \right\rvert
			\le C \ell(X)^{-q},
		\end{equation}
		where~\begin{math} C \end{math} depends only on
		\begin{math} N, p, c_{1}, c_{2}, C_{0} \end{math}. Moreover, for~every nonnegative
		compactly supported Lipschitz function~\begin{math} \zeta \end{math},
		\begin{equation} \label{eqn:7-6}
			\begin{aligned}
				&\int g(X) \Big\{\zeta(X)^{2} C_{\mathfrak{m}}(X) +
				\zeta(X) \big(U_{\mathfrak{m}}[\zeta](X) - \zeta(X) S_{\mathfrak{m}}(X) \big) \Big\} \dd X\\
				& \qquad \le \frac{1}{2} \iint \mathfrak{m}(X, Y)K(X - Y)g(X)g(Y)
				(\zeta(X) - \zeta(Y))^{2} \dd X \dd Y\\
				& \qquad \quad + C_{v} \int k_{0}(X)g(X)^{2} \zeta(X)^{2} \dd X .
			\end{aligned}
		\end{equation}
		Here \begin{math} k_{0}(X) = (1 + \lvert X \rvert)^{-N - p} \end{math}
		and~\begin{math} C_{v} \end{math} denotes the constant in~\eqref{eqn:2-9}
		for~\begin{math} v \end{math}. If \begin{math} v(X) = \pm u(OX + z) \end{math}
		with~\begin{math} O \end{math} orthogonal, a~change of variables allows us to
		use~\begin{math} C_{u} k_{0}(OX + z) \end{math} in place of~\begin{math} C_{v} k_{0}(X) \end{math}.
	\end{lemma}
	
	\begin{proof}
		With \begin{math} \ell = \ell(X) \end{math} fixed, we integrate by parts
		in~\begin{math} Y \end{math}. Since~\begin{math} \lvert v \rvert \le 1 \end{math}, the
		boundary term is bounded by~\begin{math} CT^{-q} \end{math} on
		\begin{math} \partial B_{T}(X) \end{math}. Passing to the limit in the radius, we obtain
		\begin{align*}
			\lvert S_{\mathfrak{m}}(X) \rvert
			&\le \left\lvert \int (1 - \mathfrak{m})K Dv(Y) \dd Y \right\rvert
			\le \int \lvert D_{Y}[(1 - \mathfrak{m})K] \rvert \dd Y\\
			&\le C \int_{c_{1} \ell}^{\infty}
			\big(r^{-2 - p} + \ell^{-1}r^{-1 - p} \big) \dd r \le C \ell^{-q}.
		\end{align*}
		There is no inner boundary term, since \begin{math} (1 - \mathfrak{m})K \end{math}
		vanishes in a neighborhood of~\begin{math} X \end{math}.
		
		We next subtract the identity
		\begin{math} \sum_{i} Q_{v}(w_{i}, w_{i} \zeta^{2}) = 0 \end{math} from
		\begin{math} Q_{v}(g \zeta) \end{math}. This identity follows from the linearized equation
		\begin{math} A_{N}w_{i} = F'(v)w_{i} \end{math} and extends to Lipschitz test~functions
		by~\eqref{eqn:2-2} and approximation. By~\eqref{eqn:2-3}, the difference is the integral
		against~\begin{math} K/2 \end{math} of either of the following two expressions. With
		\begin{math} b = g(X)g(Y) - w(X) \cdot w(Y) \end{math},
		\begin{math} \zeta_{X} = \zeta(X) \end{math} and
		\begin{math} \zeta_{Y} = \zeta(Y) \end{math}, we have
		\begin{align*}
			&g(X)g(Y)(\zeta_{X} - \zeta_{Y})^{2} - b(\zeta_{X}^{2} + \zeta_{Y}^{2})\\
			& \qquad = w(X) \cdot w(Y)(\zeta_{X}^{2} + \zeta_{Y}^{2})
			-2g(X)g(Y)\zeta_{X}\zeta_{Y} .
		\end{align*}
		We multiply the first expression by~\begin{math} \mathfrak{m} \end{math} and the second by
		\begin{math} 1 - \mathfrak{m} \end{math} before integrating their sum
		against~\begin{math} K/2 \end{math}. Symmetry makes the two diagonal contributions in each
		integral equal. We thus obtain the first~term on the right of~\eqref{eqn:7-6} minus its
		left-hand side. The bound~\eqref{eqn:2-9} applied to~\begin{math} g \zeta \end{math} now
		yields~\eqref{eqn:7-6}.
		
		The splitting is legitimate because all terms in the first line are absolutely integrable
		against~\begin{math} K \end{math}. Indeed,
		\begin{math} 2b \le \lvert w(X) - w(Y) \rvert^{2} \end{math}, and~\begin{math} w \end{math}
		is bounded and Lipschitz by~\textbf{\cref{lem:2-3}}. In the second line the factor
		\begin{math} 1 - \mathfrak{m} \end{math} vanishes for
		\begin{math} \lvert X - Y \rvert \le c_{1} \end{math}, while the test~function has compact
		support. For fixed~\begin{math} g(X) > 0 \end{math} we can divide the bound
		on~\begin{math} b \end{math} by~\begin{math} g(X) \end{math} to see that
		\begin{math} C_{\mathfrak{m}}(X) \end{math} is finite. At points
		where~\begin{math} g(X) = 0 \end{math}, we have~\begin{math} b \end{math} identically zero
		as a~function of~\begin{math} Y \end{math}.
	\end{proof}
	
	\subsection{Limits consisting of parallel planes}\label{subsec:7-3}
	
	\Needspace{5\baselineskip}
	\begin{definition} \label{def:7-1}
		In the notation of~\textbf{\cref{def:5-1,def:6-1}}, consider
		a~sequence~\begin{math} v_{j} \end{math} obtained from the fixed solution by rigid motions
		and possible changes of sign, chosen so~that~\begin{math} v_{j}(0) = 0 \end{math} and
		\begin{math} \mathbf{n}_{j}(0) = e_{N} \end{math}. Given
		\begin{math} d_{j} \to \infty \end{math}, we say that the sequence has a \emph{flat
			stack} at scale~\begin{math} d_{j} \end{math} if the following two conditions hold.
		
		\begin{itemize}
			\item For~every compact~set \begin{math} K \subset \R^{N} \end{math}, we have
			\begin{math} \inf_{P \in Z_{j} \cap d_{j} K}D_{j}(P) \to \infty \end{math}.
			
			\item The rescaled zero~sets converge graphically to a~locally finite~family of
			horizontal planes at distinct heights \begin{math} \lambda_{i} \end{math}. More
			precisely, consider any closed cylinder
			\begin{math} \{\lvert x \rvert \le R, \, -T \le t \le T\} \end{math} in the rescaled
			coordinates with \begin{math} \pm T \ne \lambda_{i} \end{math}
			for~all~\begin{math} i \end{math}. For~all sufficiently large~\begin{math} j \end{math},
			the entire rescaled zero~set in this cylinder consists of disjoint graphs over the base
			disk, one for~each~\begin{math} \lambda_{i} \end{math}
			with~\begin{math} \lvert \lambda_{i} \rvert < T \end{math}. The graphing function
			for~\begin{math} \lambda_{i} \end{math} converges in~\begin{math} C^{2} \end{math} to
			that constant. The central~graph passes through the~origin and corresponds to height
			zero.
		\end{itemize}
		
		Let~\begin{math} V(t) \end{math} equal~\begin{math} +1 \end{math} just above zero
		and~\begin{math} -1 \end{math} just below zero, with a~change of sign at each successive
		height in~either direction. Its values at the heights themselves are arbitrary.
		For~\begin{math} t > 0 \end{math}, define the functions~\begin{math} F_{\pm} \end{math}
		and the numbers \begin{math} X_{\pm}, Y_{\pm} \end{math} by
		\begin{equation} \label{eqn:7-7}
			F_{\pm}(t) = (1 \mp V(\pm t))/2, \quad
			X_{\pm} = p \int_{0}^{\infty} F_{\pm}(t)t^{-1 - p} \dd t, \quad
			Y_{\pm} = q \int_{0}^{\infty} F_{\pm}(t)t^{-1 - q} \dd t.
		\end{equation}
	\end{definition}
	
	\Needspace{5\baselineskip}
	\begin{lemma} \label{lem:7-4}
		Suppose that the sequence satisfies~\textbf{\cref{def:7-1}}.
		Write~\begin{math} d = d_{j} \end{math} and take~\begin{math} J, \kappa \end{math}
		as~in~\eqref{eqn:5-2}. Then
		\begin{equation} \label{eqn:7-8}
			\kappa d^{p} H_{j}(0)\  \longrightarrow \ (J/p)(X_{+} - X_{-}).
		\end{equation}
		Let the cutoff and the integrals be as~in~\textbf{\cref{lem:7-3}}.
		For~\begin{math} X = (0, t) \end{math} with~\begin{math} \lvert t \rvert \le M \end{math}
		and fixed~\begin{math} M \end{math}, suppose that
		\begin{math} \mathfrak{m}(X, \cdot) \end{math} equals one at distances
		at~most~\begin{math} c d \end{math} and vanishes at distances greater
		than~\begin{math} c'd \end{math}, where
		\begin{math} 0 < c < c' < \min_{\lambda_{i} \ne 0} \lvert \lambda_{i} \rvert \end{math}.
		Assume that its Lipschitz constant is at~most~\begin{math} C/d \end{math}. We take the
		minimum of the empty family to be \begin{math} +\infty \end{math}. Let
		\begin{math} \zeta_{j} \ge 0 \end{math} be bounded Borel functions and
		let~\begin{math} b_{j} > 0 \end{math} be given. On the central~graph, assume that
		for~every fixed~\begin{math} B > 0 \end{math},
		\begin{align*}
			\sup_{\substack{P\textnormal{ on the central graph}, \, \lvert P \rvert \le B d\\ \lvert r \rvert \le B}}
			\left\lvert \frac{\zeta_{j}(P + r \mathbf{n}_{j}(P))}{b_{j}} - 1 \right\rvert \longrightarrow 0 .
		\end{align*}
		On one further graph of limiting~height \begin{math} \lambda_{*} \ne 0 \end{math}, we
		impose the one-sided condition obtained by replacing the absolute value in the preceding
		limit by the negative~part. We take the supremum over an empty set to be zero. Under these
		assumptions,
		\begin{equation} \label{eqn:7-9}
			\begin{aligned}
				&\liminf_{j \longrightarrow \infty} \frac{d^{q}}{b_{j}^{2}}
				\int_{-M}^{M} g_{j}(X)J_{0, j}(t) \, \zeta_{j}(X)
				\big(U_{\mathfrak{m}}[\zeta_{j}](X) - \zeta_{j}(X) S_{\mathfrak{m}}(X) \big) \dd t\\
				& \qquad \ge \frac{J}{2} \left(\int_{-M}^{M} h(t) \dd t \right)
				(\lvert \lambda_{*} \rvert^{-q} + Y_{+} + Y_{-}).
			\end{aligned}
		\end{equation}
		Here \begin{math} J_{0, j}(t) = \det(\mathrm{Id} + t A_{j}(0)) \end{math}, with the
		determinant taken on the tangent~space.
	\end{lemma}
	
	\begin{proof}
		\proofstep{Proof of~\eqref{eqn:7-8}.}
		We claim that \begin{math} v_{j}(d \, \cdot) \end{math} tends to~\begin{math} V \end{math}
		locally in~\begin{math} L^{1} \end{math} and pointwise off the limiting planes. The
		graphical description of the regular zero~set ensures that the vertical crossings are
		transverse. The orientation \begin{math} \mathbf{n}_{j}(0) = e_{N} \end{math} fixes the
		sign of the crossing on the central~graph, where the solution increases through zero. The
		sign alternates at each subsequent crossing along a~vertical line. Off the limiting planes
		the distance to the zero~set in the original variables tends to~infinity. The pointwise
		assertion follows from~\eqref{eqn:4-3} and the local one by dominated convergence.
		
		By~\textbf{\cref{def:7-1}}, if the radius of the disk is a sufficiently small fixed
		multiple of~\begin{math} d \end{math}, the central~graph contains all zeros in the
		corresponding ball and converges in~\begin{math} C^{2} \end{math} upon rescaling. The
		uniform positive lower~bound for the gradient on this graph follows
		from~\textbf{\cref{lem:5-3}}, so we may apply~\textbf{\cref{lem:6-4}}.
		
		Making the change of variables \begin{math} X = dZ \end{math} in the exterior integral
		in~\eqref{eqn:6-17}, we obtain the factor
		\begin{math} d^{N}d^{-N - p} = d^{-p} \end{math}. The integrability
		of~\begin{math} K \end{math} away from the~origin allows us to pass to the limit by
		dominated convergence. We can then include the omitted ball in the domain of integration,
		since \begin{math} \sgn (t) = V(t) \end{math} almost~everywhere in that ball. Using
		\begin{math} \sgn (\pm t) - V(\pm t) = \pm2F_{\pm}(t) \end{math}
		for~\begin{math} t > 0 \end{math} away from the~plane heights and integrating in the
		horizontal variables by~\eqref{eqn:2-4}, we find
		\begin{align*}
			\lim_{j} \kappa d^{p} H_{j}(0)
			&= 2 \int_{\R} \big(\sgn (t) - V(t) \big)K_{1}(t) \dd t\\
			&= 4c_{1, p} \int_{0}^{\infty} \big(F_{+}(t) - F_{-}(t) \big)t^{-1 - p} \dd t
			= \frac{J}{p}(X_{+} - X_{-}).
		\end{align*}
		
		\proofstep{Cancellation on the central plane.}
		For~\begin{math} X = (0, t) \end{math} with~\begin{math} \lvert t \rvert \le M \end{math},
		write~\begin{math} Z = (x, s) \end{math} and introduce the rescaled kernel and the
		contribution of the central~plane by setting
		\begin{equation*}
			k_{j}(Z) = (1 - \mathfrak{m}(X, dZ))K(Z - X/d), \qquad
			I_{j} = 2 \int_{\R^{m}} k_{j}(x, 0) \dd x .
		\end{equation*}
		The estimates below hold uniformly in~\begin{math} X \end{math}. In~particular, the
		assumptions on the cutoff give
		\begin{equation*}
			k_{j} = 0\textnormal{ on }B_{c/2}, \qquad
			\lvert k_{j}(Z) \rvert + (1 + \lvert Z \rvert) \lvert Dk_{j}(Z) \rvert \le C(1 + \lvert Z \rvert)^{-N - p}.
		\end{equation*}
		Using \begin{math} \mathbf{n}_{j}(X) = e_{N} + o(1) \end{math}
		from~\textbf{\cref{lem:5-3}} and the relation \begin{math} q = p + 1 \end{math}, we
		integrate by parts in the rescaled variables to obtain
		\begin{align*}
			d^{q} S_{\mathfrak{m}}(X)
			&= - \int v_{j}(dZ) \, \mathbf{n}_{j}(X) \cdot Dk_{j}(Z) \dd Z\\
			&= - \int V(s) \partial_{s} k_{j}(Z) \dd Z + o(1)
			= I_{j} - \int \Psi(s) \partial_{s} k_{j}(Z) \dd Z + o(1),
		\end{align*}
		where \begin{math} \Psi = V - \sgn \end{math}. In this integration by parts the boundary
		term at radius~\begin{math} B \end{math} is~\begin{math} O(B^{-q}) \end{math}. The error
		made on replacing~\begin{math} v_{j}(dZ) \end{math} by~\begin{math} V(s) \end{math} is
		bounded by
		\begin{equation*}
			C \int \lvert v_{j}(dZ) - V(s) \rvert (1 + \lvert Z \rvert)^{-N - q} \dd Z = o(1).
		\end{equation*}
		At almost~every point of \begin{math} \{\Psi \ne 0\} \end{math} we have
		\begin{math} \lvert s \rvert \ge \min_{\lambda_{i} \ne 0} \lvert \lambda_{i} \rvert > c' \end{math},
		so \begin{math} k_{j} = K(\cdot -X/d) \end{math} for~all sufficiently
		large~\begin{math} j \end{math}. Passing to the limit by dominated convergence and using
		\begin{math} \Psi(\pm s) = \mp2F_{\pm}(s) \end{math} for~\begin{math} s > 0 \end{math}, we
		obtain
		\begin{align*}
			- \int \Psi(s) \partial_{s} k_{j}(Z) \dd Z
			&= -\int_{\R} \Psi(s)K_{1}'(s) \dd s + o(1)\\
			&= -2q c_{1, p} \int_{0}^{\infty}(F_{+}(s) + F_{-}(s))s^{-1 - q} \dd s + o(1)\\
			&= -2c_{1, p}(Y_{+} + Y_{-}) + o(1).
		\end{align*}
		
		For a~lower bound on the unsigned term it suffices to integrate along the normals to the
		two~graphs of limiting heights \begin{math} \lambda = 0, \lambda_{*} \end{math}.
		Restricting to \begin{math} \lvert x \rvert, \lvert r \rvert \le B \end{math} for
		fixed~\begin{math} B \end{math}, we use the parametrization
		\begin{equation*}
			P_{j}(x) = d(x, f_{j}(x)), \qquad Y = P_{j}(x) + r \mathbf{n}_{j}(P_{j}(x)).
		\end{equation*}
		For large~\begin{math} j \end{math} we have~\begin{math} D_j(P_j(x))\ge 5B \end{math} on both graphs.
		For every other zero~\begin{math} Q \end{math}, by~\eqref{eqn:6-1} we have
		\begin{equation*}
			\lvert Y-Q\rvert^2-r^2
			\ge\left(1-\frac{2\lvert r\rvert}{5B}\right)\lvert P_j(x)-Q\rvert^2>0.
		\end{equation*}
		Hence~\begin{math} P_j(x) \end{math} is the unique zero nearest to~\begin{math} Y \end{math}. The two parametrizations
		are injective and their images are disjoint. Moreover,
		\begin{math} \lvert P_{j}(x) \rvert \le d(B + \lvert \lambda_{*} \rvert + 1) \end{math}
		for~all sufficiently large~\begin{math} j \end{math}, so the hypotheses
		on~\begin{math} \zeta_{j} \end{math} apply with
		\begin{math} B + \lvert \lambda_{*} \rvert + 1 \end{math} in place
		of~\begin{math} B \end{math}. The convergence of the graphs and~\textbf{\cref{lem:5-3}}
		give
		\begin{align*}
			d^{-m} \dd Y &= \sqrt{1 + \lvert Df_{j} \rvert^{2}}\det(\mathrm{Id} + r A_{j}(P_{j})) \dd x \dd r
			= (1 + o_{B}(1)) \dd x \dd r,\\
			g_{j}(Y) &= h(r) + o_{B}(1), \qquad \zeta_{j}(Y)/b_{j} \ge 1 - o_{B}(1),\\
			k_{j}(Y/d) &= k_{j}(x, \lambda) + o_{B}(1).
		\end{align*}
		Here \begin{math} o_{B}(1) \to 0 \end{math} as~\begin{math} j \to \infty \end{math}
		for~each fixed~\begin{math} B \end{math}. Recalling
		that~\begin{math} q + m = N + p \end{math} and using
		\begin{math} \zeta_{j} \ge 0 \end{math} to discard the rest of the integral, we obtain
		\begin{align*}
			\frac{d^{q}}{b_{j}}U_{\mathfrak{m}}[\zeta_{j}](X)
			&\ge \int_{-B}^{B} h(r) \dd r
			\int_{\lvert x \rvert \le B} \big(k_{j}(x, 0) + k_{j}(x, \lambda_{*}) \big) \dd x - o_{B}(1)\\
			&\ge I_{j} + 2c_{1, p} \lvert \lambda_{*} \rvert^{-q} - CB^{-p} - o_{B}(1).
		\end{align*}
		For the second~inequality we have used
		\begin{math} \int_{-B}^{B} h = 2 + O(B^{-p}) \end{math}, the uniform decay
		of~\begin{math} k_{j} \end{math} and the identity
		\begin{math} \int_{\R^{m}} k_{j}(x, \lambda_{*}) \dd x = K_{1}(\lambda_{*} - t/d) \end{math}.
		
		Subtracting the signed term cancels \begin{math} I_{j} \end{math}. In view of
		\begin{math} d^{q} S_{\mathfrak{m}} = O(1) \end{math} and
		\begin{math} \zeta_{j}(X)/b_{j} = 1 + o(1) \end{math}, we may pass to the limit first
		as~\begin{math} j \to \infty \end{math} and then as~\begin{math} B \to \infty \end{math}.
		We obtain
		\begin{equation*}
			\liminf_{j} \inf_{\lvert t \rvert \le M} \frac{d^{q}}{b_{j}}
			\big(U_{\mathfrak{m}}[\zeta_{j}](X) - \zeta_{j}(X) S_{\mathfrak{m}}(X) \big)
			\ge 2c_{1, p} \big(\lvert \lambda_{*} \rvert^{-q} + Y_{+} + Y_{-} \big).
		\end{equation*}
		Integrating gives~\eqref{eqn:7-9}, since
		\begin{math} g_{j}(X)J_{0, j}(t)\zeta_{j}(X)/b_{j} \to h(t) \end{math} uniformly and
		\begin{math} 2c_{1, p} = J/2 \end{math}.
	\end{proof}
	
	\section{Stationary limits and convergence to a plane}\label{sec:8}
	We prove that a~stable solution vanishing at the~origin is a~layer if its area density
	at~infinity is at~most one. We then apply this result to limits of translates of a~fixed
	solution of finite Morse~index. As~before, we
	write~\begin{math} h = \lvert Du \rvert \end{math}.
	
	\subsection{Stationary limits and the case of density one}\label{subsec:8-1}
	For the classical equation, see~\cite{HutchinsonTonegawa2000,TonegawaWickramasekera2012}
	for the convergence and regularity of the limiting varifolds,
	\cite{Guaraco2018,Mantoulidis} for the min-max construction,
	and~\cite{ChodoshMantoulidis2020,Gaspar2020,Hiesmayr2018} for the spectrum, index, and
	multiplicity. For nonlocal minimal surfaces on closed manifolds,
	see~\cite{CaselliFloritSimonSerra}.
	
	Fix \begin{math} 0 < b < \layer'(0)/4 \end{math}. Let~\begin{math} u_{j} \end{math} be
	either stable solutions or functions obtained from a~single solution of finite Morse~index
	by rigid motions and changes of sign. In~both
	cases,~\textbf{\cref{prop:4-1,prop:6-1,subsec:6-3}} allow us to choose the constants
	in~\eqref{eqn:6-3}--\eqref{eqn:6-4} and \eqref{eqn:6-7}--\eqref{eqn:6-9} independently
	of~\begin{math} j \end{math}. Write
	\begin{math} \mu_{j} = \HH^{m}\lfloor S_{b}(u_{j}) \end{math} and let
	\begin{math} r_{j} \to \infty \end{math}. Suppose that on an open~set
	\begin{math} \Omega \subset \R^{N} \end{math} we have, for~every compact~set
	\begin{math} K \subset \Omega \end{math},
	\begin{equation*}
		r_{j}^{-m} \int_{r_{j}K} \lvert Du_{j} \rvert \le C_{K}.
	\end{equation*}
	For~each continuous, compactly supported function~\begin{math} \psi \end{math} on the space
	of pairs consisting of a~point and an unoriented \begin{math} m \end{math}-plane, define
	the measure~\begin{math} V_{j} \end{math} by
	\begin{equation*}
		V_{j}(\psi) = r_{j}^{-m} \int \psi(P/r_{j}, T_{P}S) \dd \mu_{j}(P).
	\end{equation*}
	Cover~\begin{math} K \end{math} by finitely many balls \begin{math} B_{i} \end{math} with
	\begin{math} 2B_{i}\Subset\Omega \end{math}. Estimate~\eqref{eqn:6-3} gives, for~all
	sufficiently large~\begin{math} j \end{math},
	\begin{equation*}
		r_{j}^{-m} \mu_{j}(r_{j} K)
		\le C \sum_{i} r_{j}^{-m} \int_{2r_{j} B_{i}} \lvert Du_{j} \rvert \le C_{K}'.
	\end{equation*}
	By compactness of the space of unoriented \begin{math} m \end{math}-planes, a~subsequence
	of~\begin{math} V_{j} \end{math} converges weakly on compact subsets to
	a~measure~\begin{math} V \end{math}. Denote the weight measure of~\begin{math} V \end{math}
	by~\begin{math} \lVert V \rVert \end{math}. In~\eqref{eqn:6-4}, use the test
	functions~\begin{math} f(P/r_{j}) \end{math} and \begin{math} r_{j}X(P/r_{j}) \end{math},
	each divided by a sufficiently large constant depending only on~\begin{math} f \end{math}
	and~\begin{math} X \end{math}. Letting \begin{math} j \to \infty \end{math} gives
	\begin{equation*}
		\int T:DX(x) \dd V(x, T) = 0, \qquad
		\int f \dd \lVert V \rVert = \lim_{j} \frac{1}{2r_{j}^{m}} \int f(P/r_{j}) \lvert Du_{j}(P) \rvert \dd P,
	\end{equation*}
	where~\begin{math} T \end{math} also denotes the orthogonal projection onto the
	corresponding plane. We first take~\begin{math} f \end{math} smooth
	and~\begin{math} X \end{math} of class~\begin{math} C^{2} \end{math}, using a~partition of
	unity on balls whose~\begin{math} C_{0} \end{math}-fold enlargements are compactly
	contained in~\begin{math} \Omega \end{math}. The local bounds on the measures allow us to
	extend the two identities by approximation to \begin{math} f \in C_{c}(\Omega) \end{math}
	and \begin{math} X \in C_{c}^{1}(\Omega, \R^{N}) \end{math}. The first identity expresses
	the stationarity of~\begin{math} V \end{math}.
	
	To identify the support, suppose first that \begin{math} P_{j} \in Z_{j} \end{math} and
	\begin{math} P_{j}/r_{j} \to z \in \Omega \end{math}. For~each sufficiently
	small~\begin{math} s > 0 \end{math} we take a~cutoff
	\begin{math} f \in C_{c}^{\infty}(B_{s}(z)) \end{math} satisfying
	\begin{math} 0 \le f \le 1 \end{math} and~\begin{math} f = 1 \end{math}
	on~\begin{math} B_{3s/4}(z) \end{math}. We then obtain from~\textbf{\cref{prop:4-1}} and
	the second identity above
	\begin{equation*}
		\lVert V \rVert (B_{s}(z)) \ge \int f \dd \lVert V \rVert
		\ge \liminf_{j} \frac{1}{2r_{j}^{m}} \int_{B_{sr_{j}/2}(P_{j})} \lvert Du_{j} \rvert \dd P
		\ge c s^{m} .
	\end{equation*}
	Conversely, every neighborhood of \begin{math} z \in \supp \lVert V \rVert \end{math} meets
	\begin{math} r_{j}^{-1}Z_{j} \end{math} for~all sufficiently
	large~\begin{math} j \end{math}, since~\begin{math} \mu_{j} \end{math} is supported
	on~\begin{math} Z_{j} \end{math}.
	
	Fix a~point~\begin{math} z \end{math} in the support. To see that its density is at~least
	one, take~\begin{math} s > 0 \end{math} sufficiently small. The rescaled area
	in~\begin{math} B_{s}(z) \end{math} stays bounded away from~zero.
	By~\textbf{\cref{prop:6-1}} applied at radius~\begin{math} sr_{j} \end{math}, the part
	where \begin{math} D < c(sr_{j})^{1/[40(N + 2)]} \end{math} has rescaled area at~most
	\begin{equation*}
		C (sr_{j})^{-\delta}
		\big(r_{j}^{-m}V_{r_{j} z}(C_{0}sr_{j}) + s^{m} \big) = o(1).
	\end{equation*}
	As~\begin{math} s \downarrow 0 \end{math}, we pass to a~diagonal subsequence and choose
	zeros~\begin{math} P_{j} \end{math} such~that \begin{math} P_{j}/r_{j} \to z \end{math} and
	\begin{math} D_{j}(P_{j}) \to \infty \end{math}. By~\textbf{\cref{lem:6-1}} with
	\begin{math} d_{j} = \min \{j, D_{j}(P_{j})\} \end{math}, we
	have~\begin{math} u_{j} < 0 \end{math} in the tangent ball
	\begin{math} B_{d_{j}/2}(P_{j} - d_{j} \mathbf{n}(P_{j})/2) \end{math}. Indeed, the ball
	contains no zeros and \begin{math} \partial_{\mathbf{n}}u_{j}(P_{j}) > 0 \end{math}. In
	normal coordinates at~\begin{math} P_{j} \end{math}, the comparison
	estimate~\eqref{eqn:5-8} and the regularity bounds of~\textbf{\cref{lem:2-3}} give smooth
	convergence to the centered layer on compact sets. The vertical derivative of the layer has
	a~positive minimum on each closed~ball. Hence in any smaller ball the zeros form a~single
	graph that converges smoothly to the~plane. On this graph~\begin{math} g > b \end{math}
	for~all large~\begin{math} j \end{math}. In~particular,
	\begin{math} \Theta_{P_{j}}(B) \to 1 \end{math} for~each
	fixed~\begin{math} B \ge 2 \end{math}.
	
	We denote the density of the limit with cutoff~\begin{math} \varphi \end{math} by
	\begin{equation*}
		\Theta_{V, z}(\rho) = (c_{\varphi} \rho^{m})^{-1}
		\int \varphi(\lvert x - z \rvert/\rho) \, d \lVert V \rVert (x).
	\end{equation*}
	Fix a~sufficiently small~\begin{math} \rho > 0 \end{math}. The local variation estimate on
	\begin{math} B_{2\Lambda \rho r_{j}}(P_{j}) \end{math} together with~\eqref{eqn:6-8} gives
	\begin{math} E_{P_{j}}(t) \le C_{\rho} \end{math} throughout the interval
	\begin{math} B \le t \le \rho r_{j} \end{math}. We integrate~\eqref{eqn:6-7} over this
	interval and pass to the weak~limit of~\begin{math} V_{j} \end{math} to obtain
	\begin{equation*}
		\Theta_{V, z}(\rho)
		= \lim_{j} \Theta_{P_{j}}(\rho r_{j})
		\ge 1 - C_{\rho} \int_{B}^{\infty} t^{-1 - \delta} \dd t
		= 1 - (C_{\rho}/\delta) B^{-\delta}.
	\end{equation*}
	The passage to the limit is justified by \begin{math} P_{j}/r_{j} \to z \end{math}, which
	gives uniform convergence of the translated cutoffs on a~common compact~set. Letting
	\begin{math} B \to \infty \end{math} gives
	\begin{math} \Theta_{V, z}(\rho) \ge 1 \end{math}.
	
	Set \begin{math} \theta_{z}(r) = \lVert V \rVert (B_{r}(z))/(\omega_{m} r^{m}) \end{math}.
	For \begin{math} \overline{B}_{2r}(z) \subset \Omega \end{math}, the monotonicity formula
	for stationary varifolds~\cite[p.~122]{Ma} and Fubini's theorem give
	\begin{equation*}
		\theta_{z}(r) \le \Theta_{V, z}(r)
		= \frac{\omega_{m}}{c_{\varphi}} \int_{1}^{2}(-\varphi'(v))v^{m} \theta_{z}(rv) \dd v
		\le \theta_{z}(2r),
	\end{equation*}
	since \begin{math} \omega_{m} \int_{1}^{2}(-\varphi'(v))v^{m} \dd v = c_{\varphi} \end{math}.
	Thus, for \begin{math} z \in \supp \lVert V \rVert \end{math} and
	\begin{math} \overline{B}_{r}(z) \subset \Omega \end{math},
	choosing~\begin{math} \rho < r/2 \end{math} sufficiently small gives
	\begin{math} 1 \le \Theta_{V, z}(\rho) \le \theta_{z}(2 \rho) \le \theta_{z}(r) \end{math}.
	
	\proofstep{The case of density one.}
	Now suppose that \begin{math} \Omega = \R^{N} \end{math},
	\begin{math} 0 \in \supp \lVert V \rVert \end{math}, and
	\begin{math} \Theta_{V, 0}(r) \le 1 \end{math} for~every~\begin{math} r > 0 \end{math}. The
	inclusion \begin{math} B_{R}(z) \subset B_{R + \lvert z \rvert}(0) \end{math} gives, for
	\begin{math} z \in \supp \lVert V \rVert \end{math} and~\begin{math} R > r \end{math},
	\begin{equation*}
		1 \le \Theta_{V, z}(r/2) \le \theta_{z}(r) \le \theta_{z}(R)
		\le (1 + \lvert z \rvert/R)^{m} \theta_{0}(R + \lvert z \rvert) \le (1 + \lvert z \rvert/R)^{m} .
	\end{equation*}
	Letting~\begin{math} R \to \infty \end{math} gives
	\begin{math} \theta_{z}(r) = 1 \end{math}. Equality therefore holds in the monotonicity
	formula, i.e.,
	\begin{equation*}
		\int_{B_{b}(z) \setminus B_{a}(z)}
		\frac{\lvert (I - T)(x - z) \rvert^{2}}{\lvert x - z \rvert^{m + 2}} \dd V(x, T)
		= \omega_{m} \big(\theta_{z}(b) - \theta_{z}(a) \big) = 0
		\qquad \textnormal{for all }0 < a < b.
	\end{equation*}
	Take rational radii and let the centers range over a~countable dense subset of the support.
	Then \begin{math} \supp \lVert V \rVert \subset x + T \end{math}
	for~\begin{math} V \end{math}-almost~every~\begin{math} (x, T) \end{math}. If the affine
	span of the support had dimension~\begin{math} k < m \end{math}, we could cover the support
	in any fixed~ball by~\begin{math} O_{R}(r^{-k}) \end{math} balls of
	radius~\begin{math} r \end{math} centered on the support. This would give
	\begin{math} \lVert V \rVert (B_{R}) \le C_{R} r^{m - k} \to 0 \end{math}. Thus the affine
	span is an~\begin{math} m \end{math}-plane~\begin{math} \Pi \end{math}
	and~\begin{math} x + T = \Pi \end{math} almost~everywhere. Testing stationarity
	with~\begin{math} X = \psi a \end{math} for~\begin{math} a \in \Pi \end{math} gives
	\begin{math} \int \partial_{a} \psi \dd \lVert V \rVert = 0 \end{math}. Hence
	\begin{math} \lVert V \rVert \end{math} is invariant under translations
	along~\begin{math} \Pi \end{math}. Since \begin{math} \theta_{0}(1) = 1 \end{math}, we have
	\begin{math} \lVert V \rVert = \HH^{m}\lfloor\Pi \end{math}.
	
	\subsection{Classification at density one}\label{subsec:8-2}
	For improvement of flatness in nonlocal phase transitions, we refer
	to~\cite{DipierroSerraValdinoci2020,Savin2018Nonlocal,Savin2019Half}. In the classical
	case, convergence of stable transition layers to a~plane of integer multiplicity is studied
	in~\cite{LiuSheet2026}. Given a~unit vector~\begin{math} \nu \end{math}, write
	\begin{equation*}
		C_{\nu}(l, h) = \{x + t \nu:x \in \nu^{\perp}, \ \lvert x \rvert < l, \ \lvert t \rvert < h\}.
	\end{equation*}
	
	\begin{proposition} \label{prop:8-1}
		Suppose that~\begin{math} u \end{math} is stable, \begin{math} u(0) = 0 \end{math}, and
		\begin{math} \displaystyle\limsup_{r \to \infty} \Theta_{0}(r) \le 1 \end{math}.
		Then~\begin{math} u \end{math} is a~layer.
	\end{proposition}
	
	\begin{proof}
		The case~\begin{math} N = 2 \end{math} follows from~\textbf{\cref{cor:3-1}}. Assume now
		that~\begin{math} N \ge 3 \end{math}. Since~\begin{math} \varphi = 1 \end{math}
		on~\begin{math} [0, 1] \end{math}, we have for~all sufficiently
		large~\begin{math} r \end{math}
		\begin{equation*}
			\mu(B_{r}) \le c_{\varphi}r^{m} \Theta_{0}(r) \le 2c_{\varphi}r^{m},
			\qquad V_{0}(r) \le C \mu(B_{2r}) + Cr^{m - \varepsilon_{*}} \le C'r^{m}
		\end{equation*}
		by~\eqref{eqn:6-3}. Given any sequence~\begin{math} r_{k} \to \infty \end{math}, we apply
		these bounds on each ball~\begin{math} B_{Ar_{k}} \end{math} and extract a~stationary
		limit~\begin{math} V \end{math} on~\begin{math} \R^{N} \end{math}
		by~\textbf{\cref{subsec:8-1}}. Since~\begin{math} u(0) = 0 \end{math}, we have
		\begin{math} 0 \in \supp \lVert V \rVert \end{math}. Testing the weak convergence against
		\begin{math} \varphi(\lvert X \rvert/t) \end{math} gives,
		for~every~\begin{math} t > 0 \end{math},
		\begin{equation*}
			\Theta_{V, 0}(t) = \lim_{k} \Theta_{0}(tr_{k}) \le 1.
		\end{equation*}
		The density-one case in~\textbf{\cref{subsec:8-1}} shows that~\begin{math} V \end{math} is
		a~plane~\begin{math} \nu^{\perp} \end{math} of weight one. By the characterization of the
		support, all zeros in \begin{math} C_{\nu}(2r_{k}, 2r_{k}) \end{math} satisfy
		\begin{math} \lvert P \cdot \nu \rvert = o(r_{k}) \end{math}.
		
		\proofstep{Comparison of tangent balls.}
		In the chosen coordinates, write~\begin{math} d = m \end{math} and
		\begin{math} C(l, h) = C_{e_{N}}(l, h) \end{math}. We follow the argument
		of~\cite[Sections~5--6]{Savin2018Nonlocal}. Let~\begin{math} \gamma \end{math} be
		as~in~\textbf{\cref{lem:5-6}} and choose
		\begin{math} 1/(1 + \gamma) < \alpha < 1 \end{math}. Consider cylinders centered at
		zeros~\begin{math} Z_{k} \end{math} with
		\begin{math} \lvert Z_{k} \rvert \le C l_{k} \end{math}. Use coordinates
		\begin{math} (x, t) \in \R^{d} \times \R \end{math} centered
		at~\begin{math} Z_{k} \end{math} with axis \begin{math} \nu_{k} \end{math}. Suppressing
		the index~\begin{math} k \end{math}, assume that
		\begin{equation*}
			\theta \ge \theta_{*} > 0, \qquad \varepsilon = \theta/l \to 0, \qquad
			\{u = 0\} \cap C(l, l) \subset C(l, \theta).
		\end{equation*}
		Denote by~\begin{math} \sigma_{\pm} \end{math} the signs of~\begin{math} u \end{math} on
		the respective caps \begin{math} t = \pm \theta \end{math}. Assume further that
		for~every~\begin{math} \lvert x \rvert < l \end{math},
		\begin{equation*}
			B_{\varrho} \big((x, \pm (\theta + \varrho)) \big) \subset \{\sigma_{\pm} u > 0\},
			\qquad T = l^{2}/\theta, \qquad \varrho = T^{\alpha}.
		\end{equation*}
		It follows that \begin{math} \varrho/T \to 0 \end{math} and
		\begin{math} T \varrho^{-1 - \gamma} = T^{-\delta_{0}} \to 0 \end{math}, where
		\begin{math} \delta_{0} = \alpha(1 + \gamma) - 1 \end{math}.
		
		Suppose that over \begin{math} B_{bl}(x_{0}) \subset B_{l}^{d} \end{math} the
		graph~\begin{math} t = \phi(x) \end{math} lies below all zeros
		in~\begin{math} C(l, l) \end{math} and satisfies
		\begin{math} \lvert \phi \rvert + l \lvert D \phi \rvert + l^{2} \lvert D^{2} \phi \rvert \le C \theta \end{math}.
		For fixed~\begin{math} 0 < b \le 1 \end{math} and~\begin{math} 0 < \rho < 1 \end{math}, we
		claim that for~every \begin{math} 0 < r \le \rho \varrho \end{math},
		\begin{equation*}
			B_{r}(C_{r}) \subset \{\sigma_{-}u > 0\}, \qquad
			C_{r} = (x_{0}, \phi(x_{0})) - rn, \qquad
			n = \frac{(-D \phi(x_{0}), 1)}{\sqrt{1 + \lvert D \phi(x_{0}) \rvert^{2}}}.
		\end{equation*}
		Indeed, every point~\begin{math} (x, t) \end{math} in this ball projecting
		into~\begin{math} B_{bl}(x_{0}) \end{math} satisfies
		\begin{equation*}
			t < \phi(x_{0}) + D \phi(x_{0}) \cdot (x - x_{0}) - \frac{\lvert x - x_{0} \rvert^{2}}{2r}
			\le \phi(x),
		\end{equation*}
		since \begin{math} r \lVert D^{2} \phi \rVert_{\infty} \le C \varrho/T = o(1) \end{math}.
		If~\begin{math} \lvert t \rvert < l/2 \end{math}, the vertical segment from this point
		to~\begin{math} t = -3l/4 \end{math} contains no zero. This proves the claim when
		\begin{math} \varrho \le bl/16 \end{math}.
		
		In the remaining case, \begin{math} \theta = o(\varrho) \end{math}. Since
		\begin{math} \lvert (C_{r})_{x} - x_{0} \rvert \le Cr \varepsilon = o(l) \end{math}, the
		solution in the original ball centered at
		\begin{math} A = ((C_{r})_{x}, -\theta - \varrho) \end{math} has sign
		\begin{math} \sigma_{-} \end{math}. Writing \begin{math} C_{r} - A = Le_{t} \end{math}, we
		obtain
		\begin{equation*}
			L = \varrho - r + \delta \ge (1 - \rho)\varrho/2, \qquad
			\delta = \theta + \phi(x_{0}) + r(1 - n_{t}) = O(\theta).
		\end{equation*}
		For~any
		\begin{math} (x, t) = C_{r} + v \in B_{r}(C_{r}) \setminus B_{\varrho}(A) \end{math}, we
		have
		\begin{align*}
			\varrho^{2} &\le \lvert v + Le_{t} \rvert^{2} < (\varrho + \delta)^{2} - 2L(r - v_{t}),\\
			0 < r - v_{t} &\le C_{\rho} \theta, \qquad
			\lvert v_{x} \rvert^{2} \le 2r(r - v_{t}) \le C_{\rho} \varrho \theta = o(l^{2}),\\
			t &= \phi(x_{0}) + r(1 - n_{t}) - (r - v_{t}) = O_{\rho}(\theta).
		\end{align*}
		Thus \begin{math} \lvert x - x_{0} \rvert < bl \end{math}
		and~\begin{math} \lvert t \rvert < l/2 \end{math}, as~required. Reflection gives the
		corresponding comparison from above.
		
		\proofstep{Contacts with paraboloids.}
		For~\begin{math} \lvert z \rvert < 1 \end{math}, define
		\begin{equation*}
			\Gamma^{\pm} = \{(z, h):0 \le h \le 2 \varepsilon, \ 
			u(lz, \pm (\theta - lh)) = 0\}.
		\end{equation*}
		Both sets are relatively closed and contain \begin{math} (0, \varepsilon) \end{math}. We
		write~\begin{math} D_{A}^{\pm} \end{math} for the projections of the points where
		a~paraboloid \begin{math} h = c - A \lvert z - y \rvert^{2}/2 \end{math}
		with~\begin{math} \lvert y \rvert \le 1 \end{math} touches the corresponding set from
		below, subject to the restriction \begin{math} \lvert z \rvert \le 3/4 \end{math} on the
		contact point. Here the paraboloid must lie below the set in its entirety. We fix
		\begin{math} 0 < c_{-} < c_{+} \end{math} and verify, for the range of openings
		\begin{math} c_{-} \varepsilon \le A \le c_{+} \varepsilon \end{math}, property (P)
		of~\cite[Definition~6.1]{Savin2016FlatSets}.
		
		For~\begin{math} \Gamma^{-} \end{math} we write the supporting paraboloid in the original
		coordinates as
		\begin{math} \phi(x) = lc - \theta - A \lvert x - ly \rvert^{2}/(2l) \end{math}. At a~point
		of contact~\begin{math} x_{0} \end{math} its height and derivatives satisfy
		\begin{equation*}
			\lvert \phi(x_{0}) \rvert \le \theta, \qquad \lvert D \phi(x_{0}) \rvert \le 7A/4, \qquad
			\lvert D^{2} \phi \rvert = \sqrt{d} \, A/l .
		\end{equation*}
		We can therefore use the tangent ball comparison on \begin{math} B_{l/8}(x_{0}) \end{math}
		with~\begin{math} r = \varrho/2 \end{math}. Applying~\textbf{\cref{cor:5-1}}
		to~\begin{math} -\sigma_{-}u \end{math} gives a~smooth graph of
		zeros~\begin{math} t = g(x) \end{math} near the contact point. In rescaled coordinates the
		Hessian satisfies, by \eqref{eqn:5-12},
		\begin{equation*}
			l \lvert D^{2}g(x_{0}) \rvert \le C(\sqrt{d} \, A + \varepsilon T^{-\delta_{0}})
			\le C(\sqrt{d} + 1)A .
		\end{equation*}
		By continuity, the estimate with twice the constant holds in a neighborhood of the contact
		point. This proves (P) with~\begin{math} \Lambda \end{math} independent
		of~\begin{math} c_{\pm} \end{math} for~all sufficiently large~\begin{math} k \end{math}.
		Reflection gives (P) for~\begin{math} \Gamma^{+} \end{math}. At a~contact point of
		physical height~\begin{math} s_{\pm} \end{math}, estimate~\eqref{eqn:5-13} yields,
		for~each fixed~\begin{math} a > 0 \end{math},
		\begin{equation*}
			u(x, s_{\pm} \mp a) = -\sigma_{\pm} \layer(a) + O_{a}(\varepsilon^{2} + \varrho^{-1}).
		\end{equation*}
		
		Let~\begin{math} B = B_{l/2}^{d} \end{math}. By~\cite[Proposition~6.2 and
		Remark~6.3]{Savin2016FlatSets}, for~every sufficiently
		small~\begin{math} \mu > 0 \end{math} there exists
		\begin{math} M = M(d, \Lambda, \mu) \ge 1 \end{math} such~that, for~any fixed positive
		multiple \begin{math} H \end{math} of~\begin{math} \varepsilon \end{math},
		\begin{align*}
			\Gamma^{-} \cap (B_{1/2}^{d} \times [0, H]) \ne \emptyset
			\  \Longrightarrow \
			\begin{cases}
				\lvert B \cap lD^{-}_{MH} \rvert \ge (1 - \mu) \lvert B \rvert,\\
				s_{-} \le -\theta + 8lMH .
			\end{cases}
		\end{align*}
		Property (P) holds on~\begin{math} [H, MH] \end{math} because
		\begin{math} H/\varepsilon \end{math} and~\begin{math} M \end{math} are fixed. For the
		radial barrier in~\cite[Lemma~6.6]{Savin2016FlatSets}, we may take the exponent
		\begin{math} \alpha_{0} = 2\Lambda + 2 \end{math}. Indeed, for
		\begin{math} w = \lvert x \rvert^{-\alpha_{0} - 2} \ge 1 \end{math} the required strict inequality
		follows from
		\begin{equation*}
			(\alpha_{0} + 1)w - 1 - \Lambda(1 + w)
			= (\Lambda + 3)(w - 1) + 2 > 0 .
		\end{equation*}
		The height estimate is exactly~\cite[Remark~6.3]{Savin2016FlatSets}
		after the change of variables~\begin{math} s_{-}=lh-\theta \end{math}.
		
		\proofstep{The signs of the two caps.}
		For the original sequence~\begin{math} r_{k} \end{math} with limiting
		plane~\begin{math} \nu^{\perp} \end{math}, we take
		\begin{equation*}
			Z_{k} = 0, \qquad l = r_{k}, \qquad \nu_{k} = \nu, \qquad
			\theta = \max \{l^{\alpha}, \, 2 \sup_{Z \cap C_{\nu}(2l, 2l)} \lvert t \rvert \}.
		\end{equation*}
		The relations \begin{math} \theta = o(l) \end{math} and
		\begin{math} \varrho/l \le l^{-(1 - \alpha)^{2}} \end{math} ensure that the tangent balls
		lie in the two regions free of zeros, as~required above. In the cylinder
		\begin{math} Q = B \times (-l/2, l/2) \end{math} we obtain from the convergence
		in~\textbf{Subsection~\ref{subsec:8-1}} and the decay estimate~\eqref{eqn:4-3},
		respectively,
		\begin{equation*}
			\int_{Q} \lvert Du \rvert = 2 \lvert B \rvert + o(l^{d}), \qquad
			u(x, \pm l/2) = \sigma_{\pm} + o(1) \quad (x \in B),
		\end{equation*}
		where for the first~estimate we use that the limiting~plane meets the rescaled boundary in
		a~set of zero~\begin{math} d \end{math}-dimensional measure, and for the second that both
		end disks are at distance at~least~\begin{math} l/4 \end{math} from the zero~set.
		
		Suppose the two signs agree. We may assume that both are negative. Taking
		\begin{math} H = \varepsilon \end{math} and~\begin{math} \mu < 1/4 \end{math}, we obtain
		lower contacts over a~subset of the base of measure at~least
		\begin{math} (1 - \mu) \lvert B \rvert \end{math}. We now fix~\begin{math} a > 0 \end{math}
		so~that \begin{math} \layer(a) > 3/4 \end{math}. At each of these contacts we have
		\begin{math} u(x, s_{-} + a) \ge 2/3 \end{math} for~all large~\begin{math} k \end{math}.
		Estimating the variation along the corresponding vertical lines and then integrating over
		the base, we find
		\begin{align*}
			\int_{-l/2}^{l/2} \lvert \partial_{t}u(x, t) \rvert \dd t
			&\ge 2u(x, s_{-} + a) - u(x, -l/2) - u(x, l/2) \ge 10/3 - o(1),\\
			2 + o(1) &= \frac{1}{\lvert B \rvert} \int_{Q} \lvert Du \rvert \ge (1 - \mu)(10/3 - o(1)),
		\end{align*}
		a contradiction.
		
		\proofstep{Reduction of the height.}
		Consider now any sequence of the preceding cylinders for which
		\begin{math} \sigma_{\pm} = \pm1 \end{math}. The two limits on~\begin{math} Q \end{math}
		still hold. Indeed, from every subsequence we can extract one along
		which~\begin{math} Z_{k}/l_{k} \end{math} and the coordinate frames converge, while the
		measures at scale~\begin{math} l_{k} \end{math} converge to a~plane of weight one. This
		plane contains \begin{math} B_{1}^{d} \times \{0\} \end{math} in the limiting coordinates.
		Each vertical line over the base meets a~zero with
		\begin{math} \lvert t \rvert/l < \varepsilon \end{math}, and every limit of rescaled zeros
		belongs to the~plane. Writing \begin{math} a_{-} = \max \{-a, 0\} \end{math}, we infer
		from the two limits that
		\begin{equation} \label{eqn:8-1}
			2 \int_{Q}(\partial_{t}u)_{-} \le
			\int_{Q} \lvert Du \rvert - \int_{B} \big(u(x, l/2) - u(x, -l/2) \big) \dd x = o(l^{d}).
		\end{equation}
		
		To find the upper contacts, we minimize on~\begin{math} \Gamma^{+} \end{math} the function
		\begin{math} h + 8 \varepsilon \lvert z - y \rvert^{2} \end{math}
		for~each~\begin{math} \lvert y \rvert \le 1/16 \end{math}. At
		\begin{math} (0, \varepsilon) \end{math} this function is at~most
		\begin{math} 33 \varepsilon/32 \end{math}, whereas
		on~\begin{math} \lvert z \rvert \ge 1/2 \end{math} it is bounded below by
		\begin{math} 8(7/16)^{2} \varepsilon > 33 \varepsilon/32 \end{math}.
		Applying~\cite[Lemma~6.5]{Savin2016FlatSets} with
		\begin{math} A = 16 \varepsilon \end{math}, we find that in the original coordinates the
		upper contacts project onto a~set \begin{math} E_{+} \subset B \end{math} with
		\begin{math} \lvert E_{+} \rvert \ge c l^{d} \lvert B_{1/16}^{d} \rvert = \mu_{0} \lvert B \rvert \end{math}.
		At these contacts the heights satisfy \begin{math} s_{+} \ge -\theta/2 \end{math}.
		
		Choose \begin{math} \mu < \mu_{0}/2 \end{math} sufficiently small and set
		\begin{math} \omega = 1/(32M) \end{math}. Since
		\begin{math} M = M(d, \Lambda, \mu) \end{math}, the choice
		of~\begin{math} \omega \end{math} is independent of~\begin{math} \theta_{*} \end{math}.
		Suppose that a~zero in~\begin{math} C(l, l) \end{math} over~\begin{math} B \end{math}
		satisfies \begin{math} t \le -(1 - \omega) \theta \end{math}. Apply the lower contact
		estimate with \begin{math} H = \omega \varepsilon \end{math}. Intersecting the projections
		of the lower and upper contact sets, we obtain
		\begin{equation*}
			E = B \cap lD^{-}_{MH} \cap E_{+}, \qquad
			\lvert E \rvert \ge \tfrac{1}{2} \mu_{0} \lvert B \rvert, \qquad s_{-} \le -3 \theta/4 .
		\end{equation*}
		Set \begin{math} a = \theta_{*}/16 \end{math}. Then
		\begin{math} s_{-} + a < s_{+} - a \end{math} throughout~\begin{math} E \end{math}.
		Integrating vertically between these heights, we find
		\begin{align*}
			\int_{Q}(\partial_{t}u)_{-}
			&\ge \int_{E} \big(u(x, s_{-} + a) - u(x, s_{+} - a) \big) \dd x\\
			&\ge (2 \layer(a) - o(1)) \lvert E \rvert,
		\end{align*}
		contrary to~\eqref{eqn:8-1}. To justify this integration, consider
		on~\begin{math} \overline{B} \end{math} the functions
		\begin{equation*}
			s_{-}(x) = \min \{t \in [-\theta, \theta]:u(x, t) = 0\}, \qquad
			s_{+}(x) = \max \{t \in [-\theta, \theta]:u(x, t) = 0\}
		\end{equation*}
		giving the heights of the lower and upper contacts, respectively, wherever they occur.
		Since the zero~set is closed, the minimum is lower semicontinuous and the maximum is upper
		semicontinuous. The projections of the contact sets are compact before we intersect them
		with~\begin{math} B \end{math}. Indeed, the vertices and contact points lie in closed
		balls, and the supporting inequalities persist in~the~limit.
		
		Applying the~same argument to~\begin{math} -u(x, -t) \end{math} gives the opposite bound.
		Thus \begin{math} \lvert t \rvert < (1 - \omega) \theta \end{math} for~all zeros
		over~\begin{math} B \end{math} in~\begin{math} C(l, l) \end{math}. We now take
		\begin{equation*}
			l' = l/4, \qquad \theta' = (1 - \omega) \theta, \qquad
			\varrho' = [16(1 - \omega)]^{-\alpha} \varrho
		\end{equation*}
		so~that \begin{math} \varrho'/\varrho < 1 \end{math}.
		For~\begin{math} \lvert x \rvert < l' \end{math} the disk~\begin{math} B_{l'}(x) \end{math}
		lies in~\begin{math} B \end{math}. On this disk, comparison with the planes
		\begin{math} t = \pm \theta' \end{math} gives the required signs in the new tangent balls.
		
		\proofstep{The limiting graph.}
		Fix any zero \begin{math} (x_{0}, t_{0}) \end{math} in~\begin{math} C(l, l) \end{math}
		with \begin{math} \lvert x_{0} \rvert \le l/2 \end{math}. Center the cylinder at this zero
		and set~\begin{math} l' = l/4 \end{math} and \begin{math} \theta' = 2 \theta \end{math}.
		If \begin{math} \lvert x - x_{0} \rvert < l' \end{math}, then
		\begin{math} B_{l'}(x) \subset B_{l}^{d} \end{math}. The~same comparison applies on this
		disk because \begin{math} \lvert t - t_{0} \rvert < 2 \theta \end{math} at~all zeros of the
		original cylinder and \begin{math} \varrho' = 32^{-\alpha} \varrho \end{math}. Reducing
		the height~\begin{math} j \end{math} times about the new center, we obtain
		\begin{equation*}
			l_{j} = 4^{-j - 1}l, \qquad \theta_{j} = 2(1 - \omega)^{j} \theta, \qquad
			\lvert x - x_{0} \rvert < l_{j}\  \Longrightarrow \ \lvert t - t_{0} \rvert < \theta_{j}
		\end{equation*}
		for~every zero in the original cylinder. For fixed~\begin{math} j \end{math} the iteration
		is valid because \begin{math} 2 \theta < l_{j} \end{math} for~all
		large~\begin{math} k \end{math}, the heights satisfy
		\begin{math} \theta_{j} \ge 2(1 - \omega)^{j} \theta_{*} \end{math}, and the new center
		lies within \begin{math} C_{j} l_{j} \end{math} of the~origin. The estimate is uniform in
		the center, as the argument applies to any sequence of centers.
		
		We write~\begin{math} K_{k} \end{math} for the image of the zero~set
		in~\begin{math} C(l, l) \end{math} under the map
		\begin{math} (x, t) \mapsto (x/l, t/\theta) \end{math}, restricted to
		\begin{math} \overline{B}_{1/2}^{d} \times [-1, 1] \end{math}. Its projection covers the
		base. For two~points \begin{math} (z, h), (z', h') \end{math} in any Hausdorff limit
		of~\begin{math} K_{k} \end{math}, we obtain from the preceding estimate, for~each
		fixed~\begin{math} j \end{math},
		\begin{equation*}
			\lvert z - z' \rvert < 4^{-j - 1} \quad \Longrightarrow \quad
			\lvert h - h' \rvert \le 2(1 - \omega)^{j}.
		\end{equation*}
		Thus the limit is the graph of a~single continuous function~\begin{math} f \end{math}, and
		along the subsequence in question we have
		\begin{equation*}
			f(0) = 0, \qquad \lvert f \rvert \le 1, \qquad
			\sup_{(z, h) \in K_{k}} \lvert h - f(z) \rvert \to 0 .
		\end{equation*}
		
		Let~\begin{math} P \in C^{2} \end{math} touch \begin{math} f \end{math} strictly from
		below at~\begin{math} z_{0} \end{math} on the closed~ball
		\begin{math} \overline{B}_{b}(z_{0}) \subset B_{1/2}^{d} \end{math}. In view of the strict
		contact, the convergence to the graph gives
		\begin{align*}
			a_{k} = \min_{\substack{(z, h) \in K_{k}\\ \lvert z - z_{0} \rvert \le b}}(h - P(z))
			= h_{k} - P(z_{k}) \to 0, \qquad z_{k} \to z_{0} .
		\end{align*}
		Returning to the original coordinates, we find that the graph of
		\begin{math} \phi(x) = \theta(P(x/l) + a_{k}) \end{math} touches the zero~set from below
		at~\begin{math} lz_{k} \end{math} and satisfies the comparison bounds on
		\begin{math} B_{bl/2}(lz_{k}) \end{math}. Taking~\begin{math} r = \varrho/2 \end{math} in
		the tangent ball comparison and multiplying \eqref{eqn:5-12} by~\begin{math} T \end{math},
		we obtain
		\begin{equation*}
			B(\varepsilon DP(z_{k})):D^{2}P(z_{k}) \le CT^{-\delta_{0}}
			\quad \Longrightarrow \quad \Delta P(z_{0}) \le 0 ,
		\end{equation*}
		where~\begin{math} B(\cdot) \end{math} is the matrix in~\textbf{\cref{cor:5-1}}.
		Reflection gives \begin{math} \Delta P(z_{0}) \ge 0 \end{math} for contact from above. We
		may dispense with strict contact by adding
		\begin{math} \pm \epsilon \lvert z - z_{0} \rvert^{2} \end{math} with the appropriate sign
		and then letting \begin{math} \epsilon \downarrow 0 \end{math}. To see that these
		inequalities imply harmonicity, we take~\begin{math} v \end{math} harmonic in an arbitrary
		interior ball~\begin{math} B_{r}(y) \end{math} with boundary
		values~\begin{math} f \end{math}. For either sign, a~positive maximum of
		\begin{math} \pm (f - v) - \epsilon(r^{2} - \lvert z - y \rvert^{2}) \end{math} would
		contradict the corresponding test inequality, since
		\begin{math} \Delta(\epsilon(r^{2} - \lvert z - y \rvert^{2})) = -2d \epsilon \end{math}.
		It follows that~\begin{math} f = v \end{math}.
		
		\proofstep{Improvement of flatness and iteration.}
		We return to the cylinders centered at the~origin and use the interior estimates for
		harmonic functions to choose \begin{math} \eta \in (0, 1/16) \end{math} so small that
		\begin{equation*}
			\sup_{\lvert z \rvert \le 4 \eta} \lvert f(z) - Df(0) \cdot z \rvert
			\le C \eta^{2} \le \eta^{3/2}/8 .
		\end{equation*}
		We put \begin{math} \xi = \varepsilon Df(0) \end{math},
		\begin{math} l' = \eta l \end{math}, and
		\begin{math} \theta' = \eta^{3/2} \theta \end{math}. The convergence to the graph then
		shows that every~zero in the original cylinder over~\begin{math} B_{4l'} \end{math}
		satisfies \begin{math} \lvert t - \xi \cdot x \rvert \le \theta'/4 \end{math}. The cylinder
		of radius and half-height~\begin{math} l' \end{math} with axis
		\begin{math} (-\xi, 1)/\sqrt{1 + \lvert \xi \rvert^{2}} \end{math} lies
		in~\begin{math} C(2l', 2l') \end{math}. The planes of the new comparison caps,
		\begin{equation*}
			t = \xi \cdot x \pm \theta' \sqrt{1 + \lvert \xi \rvert^{2}}, \qquad \lvert \xi \rvert \le C \varepsilon,
		\end{equation*}
		bound the zeros of the original cylinder from above and below
		over~\begin{math} B_{4l'} \end{math}. Since the projection of each cap point satisfies
		\begin{math} \lvert x \rvert \le l' + \theta' \le 2l' \end{math}, we can apply the tangent
		ball comparison on \begin{math} B_{l'}(x) \subset B_{4l'} \end{math} with
		\begin{math} \varrho' = \eta^{\alpha/2} \varrho \end{math}. This gives the desired
		improvement for \begin{math} \theta \ge \theta_{*} \end{math} and
		\begin{math} \theta/l \le \varepsilon_{1}(u, \theta_{*}) \end{math} with some
		\begin{math} \varepsilon_{1} > 0 \end{math}. Indeed, failure of such a~uniform choice
		would furnish a~sequence of counterexamples with \begin{math} \theta/l \to 0 \end{math},
		whereas the argument just given yields the improvement along a~subsequence.
		
		Starting with the original cylinders, we orient the axis so~that
		\begin{math} \sigma_{\pm} = \pm1 \end{math}, as the caps have opposite signs. We have
		\begin{math} l_{0} = r_{k} \to \infty \end{math},
		\begin{math} \theta_{0} \ge l_{0}^{\alpha} \end{math}, and
		\begin{math} \theta_{0}/l_{0} \to 0 \end{math}. At the first step for which
		\begin{math} \theta_{i} < \theta_{*} \end{math}, the iteration gives
		\begin{equation*}
			\theta_{i} = \eta^{3i/2} \theta_{0}, \qquad
			\frac{\theta_{i}}{l_{i}} = \eta^{i/2} \frac{\theta_{0}}{l_{0}}, \qquad
			l_{i} = l_{0} \left(\frac{\theta_{i}}{\theta_{0}} \right)^{2/3}
			\ge \eta l_{0}^{1/3} \theta_{*}^{2/3} \to \infty .
		\end{equation*}
		Letting \begin{math} \theta_{*} \downarrow 0 \end{math}, we choose a~diagonal sequence along
		which the axes converge. Every point off the limiting~plane eventually lies on the side of
		the prescribed sign. Writing~\begin{math} \nu \end{math} for the limiting normal, we
		obtain \begin{math} B_{r}(-r \nu) \subset \{u < 0\} \end{math}
		for~all~\begin{math} r > 0 \end{math}. It follows from~\textbf{\cref{lem:5-3}} that
		\begin{equation*}
			\lvert u(Y) - \layer(\nu \cdot Y) \rvert \le C r^{-1}(1 + \lvert Y \rvert)^{N + p}
			\longrightarrow 0 \qquad \textnormal{as }r \to \infty .
		\end{equation*}
	\end{proof}
	
	\subsection{The scale of a graph near a limiting plane}\label{subsec:8-3}
	We return to the fixed solution~\begin{math} u \end{math} of finite Morse~index. Assume
	that~\begin{math} 1 < p < 2 \end{math} and~\begin{math} N \ge 2 \end{math}, and
	write~\begin{math} m = N - 1 \end{math}, \begin{math} q = p + 1 \end{math},
	and~\begin{math} h = \lvert Du \rvert \end{math}. In the definitions of
	\begin{math} \mu = \HH^{m}\lfloor S_{b} \end{math} and~\begin{math} \Theta_{z} \end{math},
	we use the~same constant \begin{math} 0 < b < \layer'(0)/4 \end{math}
	as~in~\textbf{\cref{prop:6-1}}.
	\step{Reduction to a contradiction}
	Given~\begin{math} y \end{math} and~\begin{math} r \ge 1 \end{math}, set
	\begin{math} R = 2(r + \lvert y \rvert) \end{math}. By~\eqref{eqn:6-8}, we have
	\begin{math} r^{-m}V_{y}(r) \le \M_{y}(R/2) \le C(1 + R^{-m}V_{0}(R)) \end{math}. Thus
	failure of the uniform upper~bound implies
	\begin{equation} \label{eqn:8-2}
		\sup_{R \ge 1} R^{-m}V_{0}(R) = \infty .
	\end{equation}
	We first record a~consequence of~\eqref{eqn:8-2}. For~any sequence of
	points~\begin{math} y_{j} \end{math} and any sequence of radii
	\begin{math} r_{j} \to \infty \end{math},
	\begin{equation} \label{eqn:8-3}
		V_{y_{j}}(r_{j}) \le C r_{j}^{m} \quad \Longrightarrow \quad
		\lvert y_{j} \rvert \to \infty.
	\end{equation}
	If this implication failed, then \begin{math} \lvert y_{j} \rvert \le r_{j}/2 \end{math}
	along a~subsequence, and~\eqref{eqn:6-8} with \begin{math} x = y_{j}, \ y = 0 \end{math}
	would give \begin{math} \M_{0}(r_{j}/2) \le C' \end{math}. As
	\begin{math} r_{j} \to \infty \end{math}, this bound is incompatible with~\eqref{eqn:8-2}.
	
	In view of~\eqref{eqn:2-9} and~\eqref{eqn:8-3}, the variation bound ensures that every
	local limit of \begin{math} u(y_{j} + \cdot) \end{math} is stable. Even when we translate
	or rotate the balls, \begin{math} y_{j} \end{math} denotes the center in the original
	coordinates.
	
	We also deduce from~\eqref{eqn:8-2} that~\begin{math} L < \infty \end{math}. In~fact,
	if~\begin{math} L = \infty \end{math}, then either \begin{math} Z = \varnothing \end{math}
	or~\begin{math} u \end{math} is a~layer, by~\textbf{\cref{lem:6-1}}. In the absence of
	zeros, \eqref{eqn:6-3} yields \begin{math} V_{0}(r) \le Cr^{m - \varepsilon_{*}} \end{math}
	for~\begin{math} r \ge 2 \end{math}, while for a~layer we have
	\begin{math} V_{0}(r) \le 2 \omega_{m} r^{m} \end{math} by~\textbf{\cref{lem:2-4}}. Both
	bounds contradict \eqref{eqn:8-2}.
	\step{Point selection and exclusion of short chords}
	Assume~\eqref{eqn:8-2}. Let~\begin{math} r_{j} \to \infty \end{math} and suppose the
	rescaled measures of~\textbf{\cref{subsec:8-1}} converge in
	a~ball~\begin{math} \Omega \end{math} to a~plane of weight one. We assume the variation
	bounds of that subsection on every compact subset of~\begin{math} \Omega \end{math}. We
	claim that in each relatively compact subball we have~\begin{math} D \ge c r_{j} \end{math}
	at every~zero and that the rescaled zero~sets converge locally as a~single graph
	in~\begin{math} C^{2} \end{math}.
	
	Suppose the diameter~bound fails on some subball. We enlarge this subball slightly, keeping
	it compactly contained in the ball of convergence, and denote
	by~\begin{math} \delta_{j}(P) \end{math} the distance from~\begin{math} P \end{math} to the
	boundary of the larger ball in the original coordinates. Among the zeros in the larger ball
	we choose~\begin{math} y_{j} \end{math} so~that
	\begin{math} D_{1}(y_{j})/\delta_{j}(y_{j}) \end{math} is at~most twice the infimum of
	\begin{math} D_{1}/\delta_{j} \end{math} over those zeros. With this choice we have
	\begin{math} l_{j} = D_{1}(y_{j}) = o(\delta_{j}(y_{j})) \end{math} and consequently
	\begin{math} l_{j} = o(r_{j}) \end{math}. Moreover, for~each
	fixed~\begin{math} K > 0 \end{math} and every~zero
	\begin{math} P \in B_{K l_{j}}(y_{j}) \end{math} we obtain
	\begin{equation*}
		D_{1}(P) \ge \frac{1}{2} l_{j} \, \frac{\delta_{j}(P)}{\delta_{j}(y_{j})}
		\ge \frac{1}{2} l_{j}(1 - Kl_{j}/\delta_{j}(y_{j})) \ge l_{j}/4
	\end{equation*}
	for~all sufficiently large~\begin{math} j \end{math}. For a~point
	\begin{math} X \in B_{K l_{j}}(y_{j}) \end{math} we consider first the zeros
	\begin{math} P \in B_{(K + 1)l_{j}}(y_{j}) \end{math}. The~same estimate
	with~\begin{math} K \end{math} replaced by~\begin{math} K + 1 \end{math} gives
	\begin{math} D_{1}(P) \ge l_{j}/4 \end{math}, while for~every other
	zero~\begin{math} P \end{math} we have
	\begin{math} \lvert X - P \rvert \ge l_{j} \end{math}. Taking the infimum in the definition
	of~\begin{math} L \end{math}, we obtain \begin{math} L(X) \ge l_{j}/4 \end{math}.
	
	The characterization of the support allows us to pass to a~subsequence along which the
	rescaled centers converge to a~point of the limiting~plane. We
	choose~\begin{math} \tau > 0 \end{math} so small that the enlarged balls used below all lie
	in the original ball. In view of the bound
	\begin{math} V_{y_{j}}(2\Lambda \tau r_{j}) \le C r_{j}^{m} \end{math}, we deduce
	from~\eqref{eqn:6-8} that
	\begin{math} \M_{y_{j}}(\Lambda \tau r_{j}) \le C_{\tau} \end{math}.
	Writing~\begin{math} a_{j} \to a \end{math} for the rescaled positions
	of~\begin{math} y_{j} \end{math} and using the fact that~\begin{math} a \end{math} lies on
	the limiting plane~\begin{math} \Pi_{*} \end{math}, we obtain
	\begin{equation*}
		\Theta_{y_{j}}(\tau r_{j}) \longrightarrow
		\frac{1}{c_{\varphi} \tau^{m}} \int_{\Pi_{*}}
		\varphi(\lvert P - a \rvert/\tau) \dd \HH^{m}(P) = 1 .
	\end{equation*}
	In passing to the limit we have used the uniform convergence of the translated cutoffs on
	a~common compact~set of bounded rescaled area. We can now integrate \eqref{eqn:6-7} to
	obtain, for \begin{math} 2 \le t \le \tau r_{j} \end{math},
	\begin{equation} \label{eqn:8-4}
		\Theta_{y_{j}}(t) \le \Theta_{y_{j}}(\tau r_{j})
		+C \int_{t}^{\tau r_{j}}s^{-1 - \delta} \dd s
		\le 1 + o_{j}(1) + C't^{-\delta}.
	\end{equation}
	After passing to a~subsequence we have two~cases to consider.
	
	\proofstep{Case I. The sequence~\(l_{j}\) is bounded.}
	By~\eqref{eqn:8-3} we have \begin{math} \lvert y_{j} \rvert \to \infty \end{math}. Along
	a~further subsequence, \begin{math} u(y_{j} + \cdot) \end{math} converges smoothly on
	compact sets to a~solution~\begin{math} v \end{math}. By~\eqref{eqn:2-9}, the
	limit~\begin{math} v \end{math} is stable. It satisfies~\begin{math} v(0) = 0 \end{math}
	and \begin{math} V_{0}^{v}(t) \le Ct^{m} \end{math}
	for~every~\begin{math} t \ge 1 \end{math}. Fix a sufficiently
	large~\begin{math} t \end{math} and apply~\eqref{eqn:6-4} to the translates and
	to~\begin{math} v \end{math}. This gives
	\begin{equation*}
		\left\lvert \Theta_{y_{j}}(t) -
		\frac{\int \varphi(\lvert X \rvert/t)h(y_{j} + X) \dd X}{2c_{\varphi} t^{m}} \right\rvert
		\le Ct^{-\delta}
	\end{equation*}
	and the~same estimate for~\begin{math} v \end{math} at the~origin. As the gradient
	integrals converge, these estimates and~\eqref{eqn:8-4} give
	\begin{math} \Theta^{v}_{0}(t) \le 1 + C''t^{-\delta} \end{math}. Letting
	\begin{math} t \to \infty \end{math} and applying~\textbf{\cref{prop:8-1}}, we conclude
	that~\begin{math} v \end{math} is a~layer. Thus in any fixed~ball the zeros form a~single
	graph for~all sufficiently large~\begin{math} j \end{math}. Its Hessian tends uniformly
	to~zero on compact subdisks.
	
	\proofstep{Case II. We have \( l_{j} \to \infty \).}
	For~each fixed~\begin{math} K > 0 \end{math} we have
	\begin{math} 2Kl_{j} < \Lambda \tau r_{j} \end{math} for~all sufficiently
	large~\begin{math} j \end{math}. Hence by~\eqref{eqn:6-3},
	\begin{equation*}
		l_{j}^{-m} \mu(B_{Kl_{j}}(y_{j})) \le C l_{j}^{-m}V_{y_{j}}(2Kl_{j}) \le C_{\tau, K}.
	\end{equation*}
	By~\textbf{\cref{subsec:8-1}} we may pass to a~subsequence with a~stationary limit at
	scale~\begin{math} l_{j} \end{math}. Since~\begin{math} y_{j} \end{math} is a~zero, the~origin
	lies in the support of the limit. For~every~\begin{math} \lambda > 0 \end{math},
	\eqref{eqn:8-4} gives
	\begin{math} \Theta_{V, 0}(\lambda) = \lim_{j} \Theta_{y_{j}}(\lambda l_{j}) \le 1 \end{math}. The
	limit is therefore a~plane of weight one.
	
	The following compactness argument applies at any
	scale~\begin{math} s_{j} \to \infty \end{math} for which \begin{math} L(P) \ge c s_{j} \end{math}
	at the zeros in question. Fix \begin{math} 0 < \theta < \min \{1/2, 2 - p\} \end{math},
	\begin{math} k = m/\theta \end{math} and~\begin{math} 0 < c' < c_{0} c \end{math} in
	\textbf{\cref{lem:7-1}}. For the tangent graph~\begin{math} f \end{math}
	at~\begin{math} P \end{math}, put~\begin{math} r = c's_{j} \end{math},
	\begin{math} a = r/(c_{0}L(P)) \le 1 \end{math} and \begin{math} f_{r}(x) = f(rx)/r \end{math}. In
	terms of \begin{math} \varphi(x) = f(c_{0}L(P)x)/(c_{0}L(P)) \end{math}, we have
	\begin{equation*}
		f_{r}(x) = a^{-1} \varphi(ax), \qquad
		\lVert D^{3} f_{r} \rVert_{L^{k}(B_{1}^{m})}
		= a^{2 - m/k} \lVert D^{3} \varphi \rVert_{L^{k}(B_{a}^{m})} \le C.
	\end{equation*}
	The~same lemma gives uniform bounds on the first two derivatives.
	As~\begin{math} k > m \end{math}, Morrey's inequality yields compactness
	in~\begin{math} C^{2} \end{math} on smaller disks. The graph contains every~zero
	in~\begin{math} B_{r}(P) \end{math}. We apply this argument
	with~\begin{math} s_{j} = l_{j} \end{math}, using~\begin{math} L \ge l_{j}/4 \end{math}
	on~\begin{math} B_{Kl_{j}}(y_{j}) \end{math}.
	
	The characterization of the support places every limiting disk in~the~plane. Conversely,
	each~point of the~plane is a~limit of rescaled zeros. For~all
	large~\begin{math} j \end{math} the charts at these zeros project onto a~fixed neighborhood
	of the point. Finitely many such neighborhoods cover any compact~disk. Two distinct zeros
	in a~fixed compact ball with the~same projection would approach one another as they
	approach the~plane. They would eventually lie in a~single isolated chart,
	where~\begin{math} C^{1} \end{math} convergence makes the projection injective. The local
	graphs therefore agree on overlaps and give a~single graph over the disk.
	
	In~both cases, center the coordinates at~\begin{math} y_{j} \end{math} and divide lengths
	by~\begin{math} l_{j} \end{math}. A~chord whose quotient in the original coordinates is
	at~most~\begin{math} 2 l_{j} \end{math} now has length at~most two. All zeros over the disk
	in question lie on one graph~\begin{math} f_{j} \end{math} with
	\begin{math} \lVert D^{2} f_{j} \rVert_{\infty} = o(1) \end{math}. This estimate also holds
	in the bounded case since \begin{math} 1 \le l_{j} \le C \end{math}. For a~chord with
	rescaled endpoints \begin{math} P = (x, f_{j}(x)) \end{math} and
	\begin{math} Q = (x', f_{j}(x')) \end{math}, Taylor's formula gives
	\begin{equation} \label{eqn:8-5}
		\frac{\lvert (Q - P) \cdot N_{P} \rvert}{\lvert Q - P \rvert^{2}}
		= \frac{\lvert f_{j}(x') - f_{j}(x) - Df_{j}(x) \cdot (x' - x) \rvert}
		{\sqrt{1 + \lvert Df_{j}(x) \rvert^{2}} \, \lvert Q - P \rvert^{2}}
		\le \frac{1}{2} \lVert D^{2} f_{j} \rVert_{\infty} = o(1).
	\end{equation}
	This rules out any chord issuing from the center with rescaled quotient at~most two. Such
	a~chord exists, however, since \begin{math} D(y_{j}) = l_{j} - 1 \end{math} and the centers
	are regular for large~\begin{math} j \end{math}. We have thus proved
	\begin{math} D \ge c r_{j} \end{math}.
	
	Applying~\eqref{eqn:6-2} on a~slightly larger subball
	gives~\begin{math} L \ge c'r_{j} \end{math} on the smaller one.
	Taking~\begin{math} s_{j} = r_{j} \end{math} in the compactness argument above
	yields~\begin{math} C^{2} \end{math} convergence at the original scale, even
	when~\begin{math} L/r_{j} \end{math} is unbounded.
	
	If the limit is a~plane of weight one on \emph{every} fixed rescaled ball, then
	\begin{math} D/r_{j} \to \infty \end{math} at zeros whose rescaled positions remain
	bounded. Indeed, for~any fixed~\begin{math} A > 0 \end{math}, a~chord of rescaled quotient
	at~most~\begin{math} A \end{math} has rescaled length at~most~\begin{math} A \end{math}.
	Applying~\eqref{eqn:8-5} on the larger disk containing the chord excludes this possibility.
	For convergence in a~single ball, the~same argument excludes these chords whenever the
	larger disk lies in that ball.
	
	\subsection{Comparison of the two radii}\label{subsec:8-4}
	
	Throughout this subsection we assume~\eqref{eqn:8-2}
	and~\begin{math} L < \infty \end{math}. We shall use the following observation twice.
	Consider points~\begin{math} z_{j} \in S \end{math} and radii
	\begin{math} r_{j} \to \infty \end{math} for which
	\begin{math} r_{j}/D(z_{j}) \to 0 \end{math} and
	\begin{math} \M_{z_{j}}(\Lambda \lambda r_{j}) \le C_{\lambda} \end{math} for~each
	fixed~\begin{math} \lambda > 0 \end{math}. For fixed~\begin{math} B \ge 2 \end{math} and
	large~\begin{math} j \end{math}, integration of~\eqref{eqn:6-7} gives
	\begin{align*}
		\lvert \Theta_{z_{j}}(\lambda r_{j}) - \Theta_{z_{j}}(B) \rvert
		&\le C_{\lambda} \int_{B}^{\lambda r_{j}}
		\left(\frac{t}{D(z_{j})} + t^{-\delta} \right) \frac{\dd t}{t}\\
		&\le C'_{\lambda} \big(\lambda r_{j}/D(z_{j}) + B^{-\delta} \big).
	\end{align*}
	In normal coordinates, \textbf{\cref{lem:6-1,lem:5-3}} give convergence
	on~\begin{math} B_{2B} \end{math} in~\begin{math} C^{2} \end{math} to the layer. Since
	\begin{math} \layer'(0) > 2b \end{math}, the zeros in the support of the cutoff lie on
	a~single graph converging to the tangent~plane in~\begin{math} C^{1} \end{math}. Hence
	\begin{math} \Theta_{z_{j}}(B) \to 1 \end{math}. For~each fixed~\begin{math} A > 0 \end{math} the
	hypothesis on \begin{math} \M_{z_{j}}(2\Lambda A r_{j}) \end{math} gives a~uniform bound for
	\begin{math} r_{j}^{-m}V_{z_{j}}(2Ar_{j}) \end{math}. By~\textbf{\cref{subsec:8-1}} every
	subsequence has a~further subsequence with a~stationary limit~\begin{math} V \end{math}.
	Passing to the limit in the cutoff integral, first as~\begin{math} j \to \infty \end{math}
	and then as~\begin{math} B \to \infty \end{math}, we obtain
	\begin{math} \Theta_{V, 0}(\lambda) = 1 \end{math}
	for~every~\begin{math} \lambda > 0 \end{math}. At scale~\begin{math} r_{j} \end{math}, it
	follows from~\textbf{\cref{subsec:8-1,subsec:8-3}} that the limit is a~plane of weight one
	and that the diameters satisfy
	\begin{equation*}
		P_{j} \in Z, \quad \lvert P_{j} - z_{j} \rvert \le C r_{j}
		\quad \Longrightarrow \quad D(P_{j})/r_{j} \to \infty .
	\end{equation*}
	\begin{lemma} \label{lem:8-1}
		Assume that~\eqref{eqn:8-2} holds and that~\begin{math} L \end{math} is finite.
		For~\begin{math} z \in S \end{math} and \begin{math} 1 \ll d \le D(z) \end{math}, write
		\begin{math} M = 1 + d^{-m}V_{z}(d) \end{math}. Then
		\begin{equation} \label{eqn:8-6}
			L(z) \ge c d \exp (-C \sqrt{\log (2 + M)}), \qquad
			D_{1}(z) \le C_{\beta} L(z)^{1 + \beta} \quad \textnormal{for all } \beta > 0.
		\end{equation}
		With a~larger constant the second~estimate holds throughout~\begin{math} Z \end{math}.
	\end{lemma}
	
	\begin{proof}
		By~\textbf{\cref{lem:2-4}} we may take \begin{math} b = \layer'(0)/8 > 0 \end{math} in
		\textbf{\cref{subsec:6-3}}. We use~\begin{math} h_{0} \end{math} from~\eqref{eqn:6-9}. The
		gradient estimate in~\textbf{\cref{lem:2-3}} yields
		\begin{math} V_{z}(d) \le C d^{N} \end{math}, whence \begin{math} M \le 1 + Cd \end{math}
		and in~particular \begin{math} h_{0} \to \infty \end{math}
		as~\begin{math} d \to \infty \end{math}. If the bound
		\begin{math} L(z) \ge c h_{0} \end{math} were false, we could choose a~sequence along
		which \begin{math} L(z_{j}) = o(h_{0}) \end{math}. For the intermediate scale
		\begin{math} r_{j} = \sqrt{L(z_{j})h_{0}} \end{math} we then have
		\begin{math} r_{j} \to \infty \end{math} and \begin{math} r_{j} = o(h_{0}) \end{math}, so
		\eqref{eqn:6-9} gives \begin{math} \M_{z_{j}}(\Lambda \lambda r_{j}) \le C \end{math}
		for~every fixed~\begin{math} \lambda > 0 \end{math} and all sufficiently
		large~\begin{math} j \end{math}. Since \begin{math} h_{0} \le D(z_{j}) \end{math}, the
		conclusion at the start of this subsection applies. This contradicts \eqref{eqn:6-2},
		which provides zeros~\begin{math} P_{j} \in Z \end{math} satisfying
		\begin{equation*}
			1 + D(P_{j}) + \lvert P_{j} - z_{j} \rvert \le 2L(z_{j}) = o(r_{j}).
		\end{equation*}
		
		By~\textbf{\cref{lem:6-1}}, we have~\begin{math} D(z) < \infty \end{math}. To prove the
		second~inequality for large~\begin{math} D(z) \end{math},
		take~\begin{math} d = D(z) \end{math} and use~\begin{math} M \le 1 + Cd \end{math}.
		For~any~\begin{math} \beta > 0 \end{math}, the inequality
		\begin{math} C \sqrt{\log (3 + Cd)} \le \frac{\beta}{1 + \beta} \log d + C_{\beta} \end{math}
		gives \begin{math} L(z) \ge c_{\beta} d^{1/(1 + \beta)} \end{math}. This proves the
		estimate for large~\begin{math} d \end{math}. For bounded~\begin{math} d \end{math}, it
		follows from~\begin{math} L \ge 1 \end{math}.
	\end{proof}
	
	\begin{lemma} \label{lem:8-2}
		Assume~\eqref{eqn:8-2} and~\begin{math} L < \infty \end{math}. There are constants
		\begin{math} C_{*}, c_{*} > 0 \end{math} such~that whenever~\begin{math} r \end{math} is
		sufficiently large, \begin{math} z \in Z \end{math},
		and~\begin{math} D(z) \le 2r \end{math}, we have
		\begin{equation*}
			\mu \{y \in B_{C_{*}r}(z):D(y) \le C_{*}r\} \ge c_{*} r^{m}.
		\end{equation*}
		Moreover, if \begin{math} M = 1 + r^{-m}V_{x}(r) \end{math} is sufficiently large, then
		\begin{equation} \label{eqn:8-7}
			\mu \{y \in B_{2r}(x):D(y) \le r/\sqrt{M}\} \ge c_{*} M r^{m}.
		\end{equation}
	\end{lemma}
	
	\begin{proof}
		If the first assertion fails, there are sequences \begin{math} z_{j} \end{math}
		and~\begin{math} r_{j} \end{math} such~that \begin{math} D(z_{j}) \le 2r_{j} \end{math},
		\begin{math} r_{j} \to \infty \end{math}, and
		\begin{equation*}
			\mu(B_{jr_{j}}(z_{j}) \cap \{D \le jr_{j}\}) = o(r_{j}^{m}).
		\end{equation*}
		Fix~\begin{math} A \ge 1 \end{math}. For~\begin{math} j \ge 2A \end{math}, the inclusion
		\begin{math} B_{2Ar_{j}}(z_{j}) \subset B_{jr_{j}}(z_{j}) \end{math} allows us to use the
		preceding area~bound on the part of the smaller ball where the diameter is small. We
		apply~\textbf{\cref{lem:6-1}} to the complementary region,
		where~\begin{math} D > jr_{j} \end{math}, and obtain
		\begin{equation*}
			\mu(B_{2Ar_{j}}(z_{j})) \le o(r_{j}^{m})
			+C \big((2Ar_{j})^{m} + (2Ar_{j})^{N}/(jr_{j}) \big) \le C_{A} r_{j}^{m} .
		\end{equation*}
		In view of~\eqref{eqn:6-3} we thus have
		\begin{math} V_{z_{j}}(Ar_{j}) \le C_{A} r_{j}^{m} \end{math}. On the other hand,
		applying~\textbf{\cref{prop:4-1}} at radius~\begin{math} r_{j}/2 \end{math} and
		using~\eqref{eqn:6-3} gives \begin{math} \mu(B_{r_{j}}(z_{j})) \ge c r_{j}^{m} \end{math}.
		The portion where~\begin{math} D \le jr_{j} \end{math} has area
		\begin{math} o(r_{j}^{m}) \end{math}, so we can select
		\begin{math} y_{j} \in B_{r_{j}}(z_{j}) \end{math} with
		\begin{math} D(y_{j}) > jr_{j} \end{math}. For~any
		fixed~\begin{math} \lambda > 0 \end{math}, we use the upper~bound
		for~\begin{math} V_{z_{j}} \end{math} with
		\begin{math} A = 2 + 2\Lambda \lambda \end{math} and apply~\eqref{eqn:6-8} to obtain
		\begin{math} \M_{y_{j}}(\Lambda \lambda r_{j}) \le C_{\lambda} \end{math}. We may
		therefore use the argument at the beginning of this subsection with
		centers~\begin{math} y_{j} \end{math}. Since
		\begin{math} \lvert z_{j} - y_{j} \rvert < r_{j} \end{math}, it gives
		\begin{math} D(z_{j})/r_{j} \to \infty \end{math}, contradicting
		\begin{math} D(z_{j}) \le 2r_{j} \end{math}.
		
		For the second assertion, note that
		\begin{math} M \le 1 + \omega_{N} \lVert Du \rVert_{\infty} r \end{math}
		by~\textbf{\cref{lem:2-3}}. Thus for large~\begin{math} M \end{math} we
		have~\begin{math} r \ge 2 \end{math} and \begin{math} r/\sqrt{M} \ge 1 \end{math}.
		By~\eqref{eqn:6-3} we obtain \begin{math} \mu(B_{2r}(x)) \ge cMr^{m} \end{math}. The part of
		this ball where the diameter is large contributes only a lower-order term. Indeed,
		by~\textbf{\cref{lem:6-1}} the area where \begin{math} D > r/\sqrt{M} \end{math} is
		at~most \begin{math} C(1 + \sqrt{M})r^{m} \end{math}. Subtracting this upper~bound
		gives~\eqref{eqn:8-7}.
	\end{proof}
	
	\begin{lemma} \label{lem:8-3}
		Suppose that~\eqref{eqn:8-2} holds and~\begin{math} L < \infty \end{math}, with the
		notation of~\textbf{\cref{def:5-1,def:6-1}}. There are constants
		\begin{math} T_{*}, M_{*}, C_{*}, c_{*} > 0 \end{math} such~that
		for~every~\begin{math} P \in Z \end{math} with \begin{math} D = D(P) \ge T_{*} \end{math},
		writing \begin{math} X = P + t \mathbf{n}(P) \end{math} and using the Jacobian
		from~\textbf{Lemma~\ref{lem:7-1}}, we have
		\begin{equation} \label{eqn:8-8}
			\int_{\lvert t \rvert \le M_{*}}g(X)J_{P}(t) \int_{B_{C_{*}D}(P)}
			K(X - Y)g(Y)(1 - \mathbf{n}(X) \cdot \mathbf{n}(Y)) \dd Y \dd t
			\ge c_{*} \big(\lvert A(P) \rvert^{2} + D^{-q} \big).
		\end{equation}
	\end{lemma}
	
	\begin{proof}
		By translation, take the zero in question to be the~origin. We consider a~sequence along
		which \begin{math} D = d \to \infty \end{math} and put
		\begin{math} N_{0} = \mathbf{n}(0) \end{math}. As~before, set
		\begin{math} \mathbf{n}(X) = w(X)/h(X) \end{math} wherever \begin{math} h > 0 \end{math}
		and take an arbitrary unit~vector at the remaining points. For
		points~\begin{math} X = tN_{0} \end{math} on the normal~line,
		write~\begin{math} J(t) \end{math} for the normal Jacobian and put
		\begin{equation*}
			I_{d} = \int_{-M_{*}}^{M_{*}} h(X)J(t)
			\int_{B_{100d}} K(X - Y)(h(Y) - \mathbf{n}(X) \cdot w(Y)) \dd Y \dd t .
		\end{equation*}
		The positivity of~\begin{math} \kappa \end{math} follows from~\eqref{eqn:5-2}. We may
		therefore use~\textbf{\cref{lem:7-2}} to choose~\begin{math} M_{*} \end{math} so large
		that
		\begin{math} I_{d} \ge (\kappa/2) \lvert A(0) \rvert^{2} - C L(0)^{-4 + 2 \theta} \end{math}.
		Taking~\begin{math} \theta, \beta \end{math} such~that
		\begin{math} (4 - 2 \theta)/(1 + \beta) > q \end{math}, we see from~\eqref{eqn:8-6} that
		the error is~\begin{math} o(d^{-q}) \end{math}. It remains to prove that
		\begin{math} I_{d} \ge c d^{-q} \end{math}.
		
		Suppose to the contrary that \begin{math} d^{q} I_{d} \to 0 \end{math} along a~sequence.
		On the interval~\begin{math} \lvert t \rvert \le 1 \end{math} the tangent ball comparison
		gives the uniform estimates \begin{math} h(X)J(t) \ge c \end{math} and
		\begin{math} \mathbf{n}(X) = N_{0} + o(1) \end{math}. For
		\begin{math} W_{d} = \int_{B_{100d}}Du \end{math} the divergence theorem yields
		\begin{math} \lvert W_{d} \rvert \le \lvert \partial B_{100d} \rvert \le C d^{m} \end{math}.
		Using the lower~bound \begin{math} K(X - Y) \ge c d^{-N - p} \end{math} on the domain of
		integration, we obtain
		\begin{equation*}
			0 \le d^{-m} \int_{-1}^{1} (V_{0}(100d) - \mathbf{n}(X) \cdot W_{d}) \dd t
			\le C d^{q} I_{d} = o(1).
		\end{equation*}
		In~particular, \begin{math} V_{0}(100d) \le C d^{m} \end{math}.
		Replacing~\begin{math} \mathbf{n}(X) \end{math} by~\begin{math} N_{0} \end{math} in the
		normalized integral introduces an error of~\begin{math} o(1) \end{math}. Thus
		\begin{math} \displaystyle \int_{B_{100d}}(h - N_{0} \cdot Du) = o(d^{m}) \end{math}.
		Passing to a~subsequence, we may assume that~\begin{math} N_{0} \to n \end{math} and
		\begin{math} u(d \, \cdot)\rightharpoonup^{*} v \end{math} in
		\begin{math} L^{\infty}(B_{100}) \end{math}. The bound
		\begin{math} d^{-m}V_{0}(100d) \le C \end{math} holds on every smaller ball as~well. Cover
		a~compact set \begin{math} K \subset B_{100} \end{math} by finitely many balls
		\begin{math} B_{i} \end{math} with \begin{math} 2B_{i} \subset B_{100} \end{math}.
		Then~\eqref{eqn:6-3} gives
		\begin{equation*}
			d^{-m} \mu(dK) \le C \sum_{i} d^{-m} \int_{2dB_{i}}h \le C_{K}.
		\end{equation*}
		We may therefore extract a~stationary limit~\begin{math} V \end{math}
		in~\begin{math} B_{100} \end{math} with weight
		\begin{math} \lambda = \lVert V \rVert \end{math}. By~\textbf{\cref{subsec:8-1}}, for~every
		\begin{math} \psi \in C_{c}^{1}(B_{100}) \end{math} we have
		\begin{align*}
			2 \int \psi \dd \lambda
			&= \lim_{d \to \infty}d^{-m} \int \psi(Y/d)N_{0} \cdot Du(Y) \dd Y
			= - \int v \, \partial_{n} \psi .
		\end{align*}
		Since the~origin is a~zero, \begin{math} 0 \in \supp \lambda \end{math}.
		By~\textbf{\cref{subsec:8-1}} we have \begin{math} \lambda(B_{r}) \ge \omega_{m} r^{m} \end{math}
		for~\begin{math} 0 < r < 100 \end{math}. Take
		\begin{math} \psi = (40^{2} - \lvert X \rvert^{2})_{+}^{2} \end{math} and apply this bound
		to its superlevel sets. Integrating along lines parallel to~\begin{math} n \end{math}
		gives
		\begin{equation*}
			2 \int_{n^{\perp}} \psi \dd \HH^{m} \le 2 \int \psi \dd \lambda
			= - \int v \, \partial_{n} \psi \le \int \lvert \partial_{n} \psi \rvert
			= 2 \int_{n^{\perp}} \psi \dd \HH^{m} .
		\end{equation*}
		Since~\begin{math} \lvert v \rvert \le 1 \end{math}, equality throughout implies
		\begin{equation*}
			0 = \int_{B_{40}}4(40^{2} - \lvert X \rvert^{2}) \lvert X \cdot n \rvert
			(1 - v(X) \sgn (X \cdot n)) \dd X.
		\end{equation*}
		Hence \begin{math} v(X) = \sgn (X \cdot n) \end{math} almost~everywhere
		in~\begin{math} B_{40} \end{math} and
		\begin{math} 2 \lambda = \partial_{n} v = 2 \HH^{m}\lfloor n^{\perp} \end{math} there.
		Testing the stationarity of~\begin{math} V \end{math} with
		\begin{math} \psi(X)(X \cdot n)n \end{math}, we find
		\begin{math} \int \psi(X) \lvert Tn \rvert^{2} \dd V(X, T) = 0 \end{math},
		so~that~\begin{math} T \end{math} is almost~everywhere the orthogonal projection
		onto~\begin{math} n^{\perp} \end{math}. We can now apply~\textbf{\cref{subsec:8-3}} to
		obtain convergence of the rescaled zeros as a~single graph
		in~\begin{math} C^{2} \end{math} on~\begin{math} B_{5} \end{math}. For this
		graph~\eqref{eqn:8-5} rules out any chord issuing from the center with rescaled quotient
		at~most two, in contradiction with~\begin{math} D(0)/d = 1 \end{math}. This proves the
		lower~bound \begin{math} I_{d} \ge c d^{-q} \end{math} and, together with the curvature
		estimate, gives~\eqref{eqn:8-8}.
	\end{proof}
	
	\begin{corollary} \label{cor:8-1}
		For~each fixed~\begin{math} T \end{math} there exist constants
		\begin{math} M_{T}, c_{T} > 0 \end{math} such~that
		whenever~\begin{math} L(x) \le T \end{math} we have
		\begin{math} \A(B_{M_{T}}(x)^{2}) \ge c_{T} \end{math}.
	\end{corollary}
	
	\begin{proof}
		If the assertion failed, there would be a~sequence of points~\begin{math} x_{j} \end{math}
		such~that \begin{math} L(x_{j}) \le T \end{math} and
		\begin{math} \A(B_{j}(x_{j})^{2}) < 1/j \end{math}. We choose
		zeros~\begin{math} z_{j} \end{math} satisfying
		\begin{math} \lvert x_{j} - z_{j} \rvert + D_{1}(z_{j}) \le 2T \end{math}. By compactness,
		a~subsequence of \begin{math} u(z_{j} + \cdot) \end{math} converges smoothly on compact
		sets. Fix~\begin{math} R \end{math}. Since
		\begin{math} B_{R}(z_{j}) \subset B_{j}(x_{j}) \end{math} for~all
		large~\begin{math} j \end{math}, Fatou's lemma shows that the limit has zero angular
		variation in~\begin{math} B_{R}^{2} \end{math}. The radius was arbitrary, so
		\textbf{\cref{lem:5-1}} identifies the limit as a~layer. We have
		\begin{math} \layer'(0) > 0 \end{math} by~\textbf{\cref{lem:2-4}}. On any fixed~disk, the
		implicit function theorem now gives a~single graph of regular zeros for~all sufficiently
		large~\begin{math} j \end{math}. Its Hessian tends uniformly to~zero. By~\eqref{eqn:8-5}
		no chord of quotient at~most~\begin{math} 2T + 1 \end{math} can then issue
		from~\begin{math} z_{j} \end{math}, contrary to \begin{math} D(z_{j}) \le 2T \end{math}.
	\end{proof}
	
	\subsection{Parallel planes at the scale of the diameter}\label{subsec:8-5}
	\begin{definition} \label{def:8-1}
		A~sequence with central zeros~\begin{math} z_{j} \end{math} is \emph{flat at the diameter}
		if \begin{math} 0 < D_{j} = D(z_{j}) < \infty \end{math},
		\begin{math} D_{j} \to \infty \end{math}, and, after recentering and dividing lengths
		by~\begin{math} D_{j} \end{math}, the zero~sets converge to a~locally finite~family of
		parallel planes. In orthonormal coordinates with these planes horizontal, we require
		graphical convergence as~in the second item of~\textbf{\cref{def:7-1}} and regularity of
		all zeros on the graphs. In~particular, on each compact~set there
		is~\begin{math} a > 0 \end{math} such~that for~all large~\begin{math} j \end{math}, every
		zero within rescaled distance~\begin{math} a \end{math} of a~graph point in that set lies
		on the~same graph. Indeed, in a~larger cylinder the finitely many limiting heights are
		distinct and the graphs converge uniformly.
	\end{definition}
	
	\begin{lemma} \label{lem:8-4}
		In the notation of~\textbf{\cref{def:5-1,def:6-1,def:8-1}}, suppose that the sequence is
		flat at the diameter. After translation and rotation, we may assume that the central zero
		is~\begin{math} 0 \end{math} and \begin{math} \mathbf{n}(0) = e_{N} \end{math}.
		A~subsequence then forms a~flat stack in the sense of~\textbf{Definition~\ref{def:7-1}} at
		scale~\begin{math} D_{j} \end{math}. The smallest absolute value among the nonzero heights
		of the limiting planes is one. Moreover, on each fixed rescaled disk of the central~graph,
		we have the uniform limits
		\begin{equation*}
			D/D_{j} \to 1, \qquad L/D_{j} \to 1.
		\end{equation*}
		On each fixed rescaled disk of any other graph with limiting
		height~\begin{math} \lambda \ne 0 \end{math}, the bound
		\begin{math} \limsup D/D_{j} \le \lvert \lambda \rvert \end{math} holds uniformly. The
		diameters of the zeros tend uniformly to~infinity on compact sets in the rescaled
		coordinates. The sequence remains flat at the diameter if we choose new centers on
		a~bounded rescaled disk of the central~graph and rescale by their respective diameters.
		
		Let \begin{math} \Gamma:(0, 1] \to [1, \infty) \end{math} be smooth and nonincreasing,
		with \begin{math} \Gamma(s) \ge 1/s \end{math}. Suppose it
		equals~\begin{math} 1/s \end{math} near~zero and is constant with
		value~\begin{math} G \end{math} near one. If~\begin{math} z \end{math} lies on one of the
		specified disks of the central~graph, then
		\begin{align*}
			\frac{1}{D_{j}} \inf_{\substack{y \in Z\\y \ne z}}
			\lvert y - z \rvert \Gamma \left(\frac{\lvert \mathbf{n}(z) \cdot (y - z) \rvert}{\lvert y - z \rvert} \right)
			\longrightarrow G \qquad \textnormal{as }j \to \infty.
		\end{align*}
		For chords tangent at~\begin{math} z \end{math} we assign the value infinity to the
		expression under the infimum. Suppose a~sequence of chords attains the infimum up~to an
		error of~\begin{math} o(D_{j}) \end{math}. Then the length of the chord divided
		by~\begin{math} D_{j} \end{math} tends to~one. The absolute value of the cosine of its
		angle with~\begin{math} \mathbf{n}(z) \end{math} also tends to~one.
	\end{lemma}
	
	\begin{proof}
		Write~\begin{math} d = D_{j} \end{math}. By graphical convergence, the central normals
		converge along a~subsequence to~one of the two vertical unit~vectors. After a~fixed
		reflection if~necessary, we can send these normals to~\begin{math} e_{N} \end{math} by
		rotations tending to the identity. The graphs still converge on each smaller cylinder.
		
		Fix a~zero~\begin{math} P \end{math} in a~compact set in the rescaled coordinates. By
		isolation, every chord from this point of length less~than~\begin{math} ad \end{math} ends
		on the~same graph. For these chords,~\eqref{eqn:8-5} implies that the quotient divided
		by~\begin{math} d \end{math} tends uniformly to~infinity. For the remaining chords this
		ratio is at~least~\begin{math} a \end{math}. Hence~\begin{math} D(P) \ge c d \end{math},
		and the limiting planes satisfy the conditions in~\textbf{\cref{def:7-1}}.
		
		Consider any sequence of chords for which the rescaled quotients stay bounded. Their
		rescaled lengths are then bounded as~well. Eventually the two endpoints lie on different
		graphs, since otherwise Taylor's theorem would give a~subsequence along which the rescaled
		quotient tends to~infinity. Suppose the chords join the central~graph to a~graph of
		limiting height~\begin{math} a' \ne 0 \end{math}. If the rescaled horizontal displacements
		converge to~\begin{math} v \end{math}, the rescaled quotients converge
		to~\begin{math} (\lvert v \rvert^{2} + \lvert a' \rvert^{2})/\lvert a' \rvert \end{math}.
		
		Taking vertical chords from the~origin gives~\begin{math} \lvert a' \rvert \ge 1 \end{math}
		for~each of the other planes. Chords from the~origin with
		quotient~\begin{math} d + o(d) \end{math} converge along a~subsequence to a~chord ending
		on one of these planes. Hence~\begin{math} \lvert a' \rvert = 1 \end{math} for at~least one
		of them. The~same calculation for initial points at bounded rescaled distance from
		the~origin gives~\begin{math} D/d \to 1 \end{math} locally uniformly on the central~graph.
		For~each other graph we obtain~\begin{math} \limsup D/d \le \lvert a' \rvert \end{math} by
		taking vertical chords to the central~graph. In the infimum
		defining~\begin{math} L \end{math} at a~point of the central~graph, each other graph
		contributes at~least its distance from that point. Thus~\begin{math} L/d \to 1 \end{math}
		on the central~graph.
		
		Recenter at a~point~\begin{math} z'_{j} \end{math} on the central~graph with
		\begin{math} \lvert z'_{j} - z_{j} \rvert = O(d) \end{math}. The rescaled coordinates
		change by
		\begin{equation*}
			X \longmapsto \frac{d}{D(z'_{j})}
			\left(X - \frac{z'_{j} - z_{j}}{d} \right).
		\end{equation*}
		The dilation factor tends to~one, and the translation vectors remain bounded with normal
		components tending to~zero. Every subsequence thus has a~further subsequence for which the
		limiting translation is parallel to the central~plane and preserves every limiting~plane.
		The full sequence has the~same graphical limit, with a~uniform isolation radius on each
		compact~set.
		
		Finally, let~\begin{math} s \end{math} denote the absolute value of the cosine of the
		angle between a~chord from the central~graph and the normal at its initial~point. If
		\begin{math} \lvert y - z \rvert \Gamma(s)/d \end{math} is bounded, then
		\begin{math} \lvert y - z \rvert = O(d) \end{math}, and the other endpoint cannot lie on
		the~same graph since \begin{math} \Gamma(s) \ge 1/s \end{math}. Along a~subsequence with
		limiting height~\begin{math} a' \end{math} and horizontal displacement
		\begin{math} v \end{math} in rescaled coordinates, we have
		\begin{equation*}
			\liminf_{j} \frac{\lvert y - z \rvert}{d} \Gamma(s)
			\ge G \sqrt{\lvert v \rvert^{2} + \lvert a' \rvert^{2}} \ge G .
		\end{equation*}
		For a~vertical chord to a~nearest plane,
		\begin{math} \lvert y - z \rvert/d \to 1 \end{math} and~\begin{math} s \to 1 \end{math}, so
		its rescaled cost tends to~\begin{math} G \end{math}. Equality in the preceding bound
		requires \begin{math} \lvert a' \rvert = 1 \end{math} and~\begin{math} v = 0 \end{math}.
		Both assertions hold uniformly for points on the central~graph at bounded rescaled
		distance from the~origin.
	\end{proof}
	
	In the following sections, we write~\begin{math} v = u \end{math},
	\begin{math} w = Dv \end{math}, and~\begin{math} g = \lvert w \rvert \end{math}. In formulas
	involving the layer, we use~\begin{math} U = \layer \end{math}
	and~\begin{math} h = U' \end{math}. We take \begin{math} 0 < b < U'(0)/4 \end{math}, set
	\begin{math} \mu = \HH^{m}\lfloor S_{b} \end{math}, and assume
	that~\begin{math} L \end{math} is finite. For
	\begin{math} Q \in Z \cap B_{cL(P)}(P) \end{math} and~\begin{math} 0 < c < 1/2 \end{math},
	\textbf{\cref{lem:6-1}} gives
	\begin{equation*}
		1 + D(Q) \ge L(Q) \ge (1 - c)L(P).
	\end{equation*}
	Thus for \begin{math} L(P) \ge T_{0}' \end{math} sufficiently large
	and~\begin{math} c \end{math} sufficiently small, \textbf{\cref{lem:6-1,lem:7-1}} give an
	isolated graph in this ball on which~\begin{math} g(Q) \ge 2b \end{math},
	\begin{math} \lvert A(Q) \rvert \le C/L(P) \end{math} and
	\begin{math} \lvert H(Q) \rvert \le C L(P)^{-p} \end{math}. With~\begin{math} c_{0} \end{math}
	as~in~\textbf{\cref{lem:7-1}}, choose \begin{math} 0 < c_{*} < \min \{c_{0}, 1/4\} \end{math} small
	enough for these estimates to hold. We define the local curvature bound by
	\begin{align*}
		A^\#(P) =
		\begin{cases}
			\sup_{Z \cap B_{c_{*}L(P)}(P)} \lvert A \rvert, & L(P) \ge T_{0}',\\
			0, &L(P) < T_{0}',
		\end{cases}
		\qquad P \in S_{b} .
	\end{align*}
	We take all surface derivatives covariantly with respect to the induced metric and use the
	Hilbert--Schmidt norm for tensors.
	
	\section{The two-point radius and its differential inequality}\label{sec:9}
	Throughout this section, \begin{math} N \ge 4 \end{math},
	\begin{math} m = N - 1 \end{math}, and~\begin{math} u \end{math} is the fixed solution
	satisfying \eqref{eqn:8-2} as~in~\textbf{\cref{subsec:8-3}}. Following \cite{OpenAI}, we
	multiply the length \begin{math} \ell \end{math} of a~chord by
	a~function~\begin{math} \Gamma(s) \end{math} of the absolute normal cosine
	\begin{math} s \end{math} at its first endpoint. For a~minimizing chord, we rescale so~that
	\begin{math} \ell \Gamma(s) = 1 \end{math}.
	
	\subsection{First and second variations of a penalized chord}\label{subsec:9-1}
	\Needspace{5\baselineskip}
	\begin{lemma} \label{lem:9-1}
		Given \begin{math} 0 < \epsilon < 1/10 \end{math}, there exist constants
		\begin{math} 0 < \delta_{2} < \delta_{1} < \epsilon/8 \end{math} and
		\begin{math} 1 \le G \le 1 + \epsilon \end{math}, together with a~smooth nonincreasing
		function~\begin{math} \Gamma \end{math} on~\begin{math} (0, 1] \end{math}, such~that
		\begin{equation*}
			1 \le s \Gamma(s) \le G, \qquad
			\Gamma(s) = 1/s \quad \textnormal{if }s \le 1 - \delta_{1}, \qquad
			\Gamma(s) = G \quad \textnormal{if }s \ge 1 - \delta_{2}.
		\end{equation*}
		Let~\begin{math} X, Y \end{math} be points on two smooth hypersurfaces
		in~\begin{math} \R^{N} \end{math}, one on each surface, with
		\begin{math} Y - X = \ell e \end{math} and~\begin{math} \lvert e \rvert = 1 \end{math}.
		Choose the unit~normal~\begin{math} \mathbf{n} \end{math} at~\begin{math} X \end{math}
		so~that \begin{math} s = \mathbf{n} \cdot e > 0 \end{math}, and assume that
		\begin{math} \ell \Gamma(s) = 1 \end{math}. Set
		\begin{math} A = D_{\Sigma} \mathbf{n} \end{math}, \begin{math} H = \tr A \end{math},
		\begin{math} a = \lvert A \rvert \end{math}, and
		\begin{math} b = e - s \mathbf{n} \end{math}, where~\begin{math} \lvert A \rvert \end{math}
		denotes the Hilbert--Schmidt norm. Assume that
		\begin{math} \lVert A \rVert_{\mathrm{op}} \le 2 \end{math}. Define
		\begin{equation*}
			Z_{*} = (\Gamma - s \Gamma')e + \Gamma' \mathbf{n}, \qquad M = -Z_{*}/\lvert Z_{*} \rvert.
		\end{equation*}
		Assume that~\begin{math} M \end{math} is normal to the target surface, and denote the
		corresponding trace of the shape operator by~\begin{math} H_{y} \end{math}. Suppose that
		a~positive function~\begin{math} d \end{math} on the source surface admits a second-order
		expansion at~\begin{math} X \end{math} and satisfies~\begin{math} d(X) = 1 \end{math}.
		For~every pair of unit-speed geodesics \begin{math} X(t), Y(t) \end{math} on the
		respective surfaces through~\begin{math} X, Y \end{math}, assume that near~zero
		\begin{equation*}
			d(X(t)) \le \lvert w(t) \rvert \Gamma \left(\frac{\mathbf{n}(X(t)) \cdot w(t)}{\lvert w(t) \rvert} \right),
			\qquad w(t) = Y(t) - X(t) + E(t),
		\end{equation*}
		where the twice differentiable error may depend on the paths and
		satisfies~\begin{math} E(0) = 0 \end{math} and
		\begin{math} \lvert E'(0) \rvert + \lvert E''(0) \rvert \le \varepsilon_{0} \le 1 \end{math}.
		Here \begin{math} \mathbf{n}(X(t)) \end{math} denotes the local continuation
		of~\begin{math} \mathbf{n} \end{math}. Then at~\begin{math} X \end{math} we have
		\begin{equation} \label{eqn:9-1}
			\Delta \log d \le (1 + \epsilon)a^{2} - \epsilon(1 - s^{2}) + \mathcal{T} + C_{\Gamma} \varepsilon_{0}s^{-4},
		\end{equation}
		where
		\begin{equation*}
			\mathcal{T} = \lvert Z_{*} \rvert H_{y} + (Z_{*} \cdot \mathbf{n})H + \ell \Gamma' b \cdot \nabla H .
		\end{equation*}
		If \begin{math} s \ge 1 - \delta_{2} \end{math} and
		\begin{math} \varepsilon_{0} = 0 \end{math}, we also have
		\begin{math} \Delta \log d \le \mathcal{T} \end{math}.
	\end{lemma}
	
	\begin{proof}
		Let~\begin{math} \chi \end{math} be a~smooth nonincreasing function equal
		to~\begin{math} 1 \end{math} on~\begin{math} (-\infty, 0] \end{math} and
		to~\begin{math} 0 \end{math} on~\begin{math} [1, \infty) \end{math}. For
		\begin{math} 0 < \delta_{1} < \epsilon/8 \end{math} and~\begin{math} B > 1 \end{math}, set
		\begin{math} \Gamma(1 - \delta_{1}) = (1 - \delta_{1})^{-1} \end{math} and
		\begin{align*}
			\xi &= B^{-1} \log \frac{\delta_{1}}{1 - s}, \qquad
			\Gamma' = -s^{-2} \chi(\xi), \qquad \delta_{2} = \delta_{1}e^{-B},\\
			(1 - s) \Gamma'' &= 2(1 - s)s^{-3} \chi(\xi) - \frac{\chi'(\xi)}{Bs^{2}}.
		\end{align*}
		Then~\begin{math} \Gamma = 1/s \end{math} for \begin{math} s \le 1 - \delta_{1} \end{math}
		and~\begin{math} \Gamma = G \end{math} for \begin{math} s \ge 1 - \delta_{2} \end{math}.
		Since \begin{math} \Gamma' \ge -1/s^{2} \end{math}, we have
		\begin{math} \Gamma \ge 1/s \end{math}, \begin{math} (s \Gamma)' \ge 0 \end{math}, and
		\begin{math} G \le (1 - \delta_{1})^{-1} \end{math}. For
		\begin{math} s > 1 - \delta_{1} \end{math}, we obtain
		\begin{math} 0 \le (1 - s) \Gamma'' \le C(\delta_{1} + B^{-1}) \end{math}.
		
		Set \begin{math} c_{1} = \Gamma - s \Gamma' \end{math} and
		\begin{math} \omega = Z_{*}/\lvert Z_{*} \rvert \end{math}. Since
		\begin{math} Z_{*} \cdot e = \Gamma > 0 \end{math} and
		\begin{math} \mathbf{n} \cdot e > 0 \end{math}, we have
		\begin{math} \omega \ne - \mathbf{n} \end{math}. Reflection across
		\begin{math} (\mathbf{n} + \omega)^{\perp} \end{math} maps
		\begin{math} \mathbf{n} \end{math} to~\begin{math} M \end{math} and takes an orthonormal
		frame~\begin{math} (v_{i}) \end{math} at~\begin{math} X \end{math} to an orthonormal
		frame~\begin{math} (v_{i}') \end{math} at~\begin{math} Y \end{math}, where
		\begin{equation*}
			u_{i} = v_{i}' - v_{i} = -(b \cdot v_{i})R, \qquad
			R = \frac{c_{1}}{\lvert Z_{*} \rvert} \frac{\mathbf{n} + \omega}{1 + \mathbf{n} \cdot \omega}.
		\end{equation*}
		Along the geodesics just chosen, let~\begin{math} F_{i}(t) \end{math} be the cost computed
		with~\begin{math} E = 0 \end{math}, and put
		\begin{math} q_{0} = \sum_{i} F_{i}'(0)v_{i} \end{math} and
		\begin{math} T = \sum_{i} F_{i}''(0) \end{math}. We continue
		\begin{math} \Gamma \end{math} as a~constant to the right of~\begin{math} 1 \end{math}.
		Differentiating \begin{math} F(\mathbf{n}, w) = \lvert w \rvert \Gamma(s) \end{math} in the
		direction \begin{math} (\dot{\mathbf{n}}, \dot w) = (v, u) \end{math}, we find
		\begin{align*}
			d \ell &= e \cdot u, \qquad de = P_{e^{\perp}}u/\ell, \qquad
			ds = e \cdot v + (\mathbf{n} - se) \cdot u/\ell,\\
			dF &= Z_{*} \cdot u + \Gamma' w \cdot v, \qquad
			dZ_{*} = \frac{c_{1}}{\ell}P_{e^{\perp}}u
			+\Gamma'v + \Gamma''(\mathbf{n} - se)ds,\\
			D^{2}F[(v, u), (v, u)] &= \frac{c_{1}}{\ell} \lvert P_{e^{\perp}}u \rvert^{2}
			+2 \Gamma' u \cdot v + \ell \Gamma''(ds)^{2} .
		\end{align*}
		By normalization, \begin{math} s/G \le \ell \le s \end{math}. Substituting this and the
		bounds \begin{math} \lvert \Gamma^{(j)} \rvert \le C_{\Gamma} s^{-1 - j} \end{math}
		for~\begin{math} 0 \le j \le 2 \end{math} into the formulas above gives
		\begin{align*}
			\lvert ds \rvert &\le \lvert v \rvert + G \lvert u \rvert/s, \qquad
			\lvert DF \rvert \le C_{\Gamma} s^{-2}, \qquad \lvert D^{2}F \rvert \le C_{\Gamma} s^{-4}.
		\end{align*}
		To account for the error on the~\begin{math} i \end{math}-th branch, put
		\begin{math} \xi_{i} = (Av_{i}, u_{i}) \end{math} and
		\begin{math} \rho_{i} = (0, E_{i}'(0)) \end{math}. The corrections to the first and second
		derivatives are
		\begin{align*}
			Z_{*} \cdot E_{i}'(0) &= O_{\Gamma}(\varepsilon_{0}s^{-2}),\\
			Z_{*} \cdot E_{i}''(0) + 2D^{2}F[\xi_{i}, \rho_{i}] + D^{2}F[\rho_{i}, \rho_{i}]
			&= O_{\Gamma}(\varepsilon_{0}s^{-4}),
		\end{align*}
		respectively, since \begin{math} \lvert \xi_{i} \rvert \le 4 \end{math} and
		\begin{math} \lvert \rho_{i} \rvert \le \varepsilon_{0} \le 1 \end{math}. At contact the
		perturbed cost and~\begin{math} d \end{math} have the~same first~derivative along each
		geodesic, and their difference has nonnegative second~derivative. Summing over the frame
		yields
		\begin{align*}
			\nabla d &= q_{0} + O_{\Gamma}(\varepsilon_{0}s^{-2}), \qquad \lvert q_{0} \rvert \le C_{\Gamma} s^{-2},\\
			\Delta \log d &= \Delta d - \lvert \nabla d \rvert^{2}
			\le T - \lvert q_{0} \rvert^{2} + C_{\Gamma} \varepsilon_{0}s^{-4}.
		\end{align*}
		The geodesic equation and Codazzi's identity give
		\begin{equation*}
			\sum_{i}(Y_{i}'' - X_{i}'') = -H_{y} M + H \mathbf{n}, \qquad
			\Delta_{\Sigma} \mathbf{n}
			= \sum_{i, j}(\nabla_{i} A_{ij})v_{j} - a^{2} \mathbf{n} = \nabla H - a^{2} \mathbf{n} .
		\end{equation*}
		Using \begin{math} Z_{*} \cdot v_{i}' = 0 \end{math} and
		\begin{math} u_{i} = -(b \cdot v_{i})R \end{math}, we obtain
		\begin{align*}
			q_{0} &= (-c_{1} \mathrm{Id} + \ell \Gamma' A)b,\\
			T - \mathcal{T} &= -\ell \Gamma's a^{2}
			+ \frac{c_{1}}{\ell} \lvert b \rvert^{2} \lvert P_{e^{\perp}}R \rvert^{2} - 2 \Gamma' R \cdot Ab\\
			& \quad +\ell \Gamma'' \left\lvert Ab - \ell^{-1}((\mathbf{n} - se) \cdot R)b \right\rvert^{2}.
		\end{align*}
		If \begin{math} s \le 1 - \delta_{1} \end{math}, then~\begin{math} \ell = s \end{math},
		\begin{math} \omega = 2se - \mathbf{n} \end{math}, and~\begin{math} R = 2e \end{math}.
		Thus
		\begin{align*}
			q_{0} &= -(2 \mathrm{Id} + A)b/s, \qquad
			\mathcal{T} = \frac{H_{y} - (1 - 2s^{2})H - s b \cdot \nabla H}{s^{2}},\\
			T &= \mathcal{T} + a^{2} + s^{-2}(4b \cdot Ab + 2 \lvert Ab \rvert^{2}),\\
			T - \lvert q_{0} \rvert^{2} &= \mathcal{T} + a^{2} + s^{-2}(\lvert Ab \rvert^{2} - 4 \lvert b \rvert^{2}).
		\end{align*}
		The bounds \begin{math} \lVert A \rVert_{\mathrm{op}} \le 2 \end{math},
		\begin{math} \lvert b \rvert \le 1 \end{math}, and~\begin{math} s \le 1 \end{math} give
		\begin{equation*}
			s^{-2}(\lvert Ab \rvert^{2} - 4 \lvert b \rvert^{2})
			\le \epsilon(\lvert Ab \rvert^{2} - 4 \lvert b \rvert^{2})
			\le \epsilon a^{2} - \epsilon \lvert b \rvert^{2} .
		\end{equation*}
		
		If \begin{math} s > 1 - \delta_{1} \end{math}, then~\begin{math} c_{1} \le C \end{math},
		\begin{math} \omega = \mathbf{n} + O(\lvert b \rvert) \end{math},
		and~\begin{math} R \end{math} is a~bounded multiple of
		\begin{math} \mathbf{n} + \omega \end{math}. Consequently,
		\begin{equation*}
			\lvert P_{e^{\perp}}R \rvert + \lvert P_{\mathbf{n}^{\perp}}R \rvert \le C \lvert b \rvert, \qquad
			\lvert (\mathbf{n} - se) \cdot R \rvert \le \lvert b \rvert \, \lvert P_{e^{\perp}}R \rvert \le C \lvert b \rvert^{2}.
		\end{equation*}
		Using \begin{math} 0 \le \Gamma'' \lvert b \rvert^{2} \le C(\delta_{1} + B^{-1}) \end{math},
		\begin{math} -\ell \Gamma' s \le 1 \end{math}, and~\begin{math} c_{1} \ge 1 \end{math}, we
		obtain
		\begin{align*}
			T - \mathcal{T} &\le (1 + C(\delta_{1} + B^{-1}))a^{2} + C a \lvert b \rvert^{2} + C \lvert b \rvert^{4},\\
			\lvert q_{0} \rvert^{2} &\ge \tfrac{1}{2} c_{1}^{2} \lvert b \rvert^{2} - \ell^{2} \lvert \Gamma' \rvert^{2} \lvert Ab \rvert^{2}
			\ge \tfrac{1}{2} \lvert b \rvert^{2} - C \delta_{1} a^{2} .
		\end{align*}
		Since
		\begin{math} C a \lvert b \rvert^{2} \le \epsilon a^{2}/2 + C_{\epsilon} \lvert b \rvert^{4} \end{math}
		and \begin{math} \lvert b \rvert^{2} \le 2 \delta_{1} \end{math},
		choosing~\begin{math} \delta_{1} \end{math} sufficiently small
		and~\begin{math} B \end{math} sufficiently large gives
		\begin{equation*}
			T - \lvert q_{0} \rvert^{2} \le \mathcal{T} + (1 + \epsilon)a^{2} - \tfrac{1}{4} \lvert b \rvert^{2} .
		\end{equation*}
		This proves~\eqref{eqn:9-1}. If \begin{math} s \ge 1 - \delta_{2} \end{math}, then
		\begin{math} R = (\mathbf{n} + e)/(1 + s) \end{math}, and hence
		\begin{equation*}
			T - \lvert q_{0} \rvert^{2} - \mathcal{T}
			= G^{2} \lvert b \rvert^{2} \left(\frac{1 - s^{2}}{(1 + s)^{2}} - 1 \right)
			= -2G^{2}s(1 - s) \le 0.
		\end{equation*}
	\end{proof}
	
	\subsection{Construction of a regularized surface}\label{subsec:9-2}
	
	To control the derivatives of the mean~curvature in~\eqref{eqn:9-1}, we replace selected
	graphs by minimal graphs. These derivatives are unnecessary
	when~\begin{math} \Gamma \end{math} is constant near every minimizing direction.
	
	\Needspace{5\baselineskip}
	\begin{lemma} \label{lem:9-2}
		Assume that~\begin{math} L \end{math} is finite in the notation
		of~\textbf{\cref{def:5-1,def:6-1}}. Let~\begin{math} \Gamma \end{math},
		\begin{math} G \end{math}, and~\begin{math} \delta_{2} \end{math} be
		as~in~\textbf{\cref{lem:9-1}}. There exists a~smooth positive
		function~\begin{math} L_{s} \end{math} on the ambient space satisfying
		\begin{math} L/2 \le L_{s} \le 2L \end{math} and
		\begin{math} \lvert D^{k} L_{s} \rvert \le C_{k} L^{1 - k} \end{math}
		for~\begin{math} k \ge 1 \end{math}. There also exists a~proper continuous injection
		\begin{math} T:Z \to \R^{N} \end{math} that agrees with the identity wherever
		\begin{math} L \end{math} is below a~fixed large constant and restricts to a~smooth
		embedding on~\begin{math} S \end{math}. Write \begin{math} \widetilde{S} = T(S) \end{math}
		and \begin{math} T(z) = z + \zeta(z) \end{math}. Denote the corresponding unit~normal,
		shape operator, and mean~curvature by \begin{math} \widetilde{\mathbf{n}} \end{math},
		\begin{math} \widetilde{A} \end{math}, and~\begin{math} \widetilde{H} \end{math},
		respectively. There exist constants \begin{math} 0 < \sigma_{0} \le (p - 1)/2 \end{math}
		and~\begin{math} c > 0 \end{math} such~that, for~all sufficiently
		large~\begin{math} l = L(z) \end{math},
		\begin{equation} \label{eqn:9-2}
			\begin{aligned}
				\lvert \zeta \rvert/l + \lvert \nabla_{S} \zeta \rvert + \lvert \widetilde{\mathbf{n}}(Tz) - \mathbf{n}(z) \rvert &\le C l^{1 - p},\\
				l \lvert \nabla_{S}^{2} \zeta \rvert + l \lvert \widetilde{A}(Tz) - A(z) \rvert &\le C l^{-\sigma_{0}},\\
				\lvert \widetilde{H}(Tz) \rvert &\le C l^{-p}.
			\end{aligned}
		\end{equation}
		Here we take intrinsic derivatives of each ambient component of the displacement. The
		bound \begin{math} \lvert \zeta(z) \rvert \le C L(z)^{2 - p} \end{math} holds on all
		of~\begin{math} Z \end{math}. For large~\begin{math} l \end{math}, after
		decreasing~\begin{math} c \end{math} if~necessary, there is a~single graph over the
		tangent~disk of radius~\begin{math} 2cl \end{math} at~\begin{math} Tz \end{math} with
		slope at~most~\begin{math} 1/2 \end{math} that contains
		\begin{math} T(Z) \cap B_{cl}(Tz) \end{math}. When~\begin{math} L \end{math} ranges over
		a~fixed bounded interval of sufficiently large values,
		\begin{math} \widetilde{S} \end{math} is locally a~graph over a~disk of uniform radius,
		with uniform bounds on all derivatives of any fixed order. The radius and the bounds may
		depend on the interval. Moreover, for~each~\begin{math} z \end{math}
		with~\begin{math} l \end{math} sufficiently large, at~least one of the following two
		assertions holds.
		
		\begin{enumerate}
			\item Throughout \begin{math} \widetilde{S} \cap B_{c l}(Tz) \end{math},
			\begin{equation*}
				l^{1 + i} \lvert \nabla_{\widetilde{S}}^{i} \widetilde{H} \rvert \le C l^{-\sigma_{0}}, \qquad i = 1, 2.
			\end{equation*}
			\item Every original chord from~\begin{math} z \end{math} with penalized cost at~most
			\begin{math} (G + \eta)D(z) \end{math} has absolute normal cosine at~least
			\begin{math} 1 - \delta_{2}/4 \end{math}, for~some
			fixed~\begin{math} \eta > 0 \end{math}. The cost is defined
			as~in~\textbf{\cref{lem:8-4}}.
		\end{enumerate}
		
		Finally, along any sequence that is flat at the diameter in the sense
		of~\textbf{\cref{def:8-1}}, the map \begin{math} T \end{math} leaves every point
		of~\begin{math} Z \end{math} within distance~\begin{math} cD(z) \end{math} of the central
		zero~\begin{math} z \end{math} fixed, once the index is sufficiently large.
	\end{lemma}
	
	\begin{proof}
		
		\proofstep{Construction of the local graphs.}
		We fix a~small number~\begin{math} \rho > 0 \end{math} and a~large
		number~\begin{math} l_{0} \end{math}. For~each~\begin{math} k \ge 0 \end{math} we choose,
		among the zeros at the corresponding scale, a~maximal
		\begin{math} \rho 2^{k} l_{0}/8 \end{math}-separated family~\begin{math} z_{i} \end{math}
		with \begin{math} 2^{k} l_{0} \le l_{i} = L(z_{i}) < 2^{k + 1}l_{0} \end{math}. Recall
		from~\textbf{\cref{lem:6-1}} that
		\begin{math} \lvert L(X) - l_{i} \rvert \le \lvert X - z_{i} \rvert \end{math}. The overlap
		of the balls \begin{math} B_{10 \rho l_{i}}(z_{i}) \end{math} is bounded. Indeed,
		\begin{math} l_{i} \asymp L(X) \end{math} for~all the balls containing a~given
		point~\begin{math} X \end{math}, so we may compare their volumes. We shall use the smaller
		balls \begin{math} B_{\rho l_{i}/2}(z_{i}) \end{math} to cover
		\begin{equation*}
			\mathcal{U} = \{X:L(X) > 2l_{0}, \ \dist (X, Z) < \rho L(X)/20\}.
		\end{equation*}
		If we take a~zero~\begin{math} P \end{math} nearest to
		\begin{math} X \in \mathcal{U} \end{math}, then~\begin{math} L(P) > l_{0} \end{math}. The
		maximality of our family at the scale of this zero gives an
		index~\begin{math} i \end{math} for which
		\begin{equation*}
			\lvert X - z_{i} \rvert \le \lvert X - P \rvert + \lvert P - z_{i} \rvert
			\le \rho(l_{i} + \lvert X - z_{i} \rvert)/20 + \rho l_{i}/8 < \rho l_{i}/2,
		\end{equation*}
		where we have absorbed the distance term on the right in the last~inequality. Normalizing
		smooth cutoffs for the smaller balls with supports in
		\begin{math} B_{\rho l_{i}}(z_{i}) \end{math}, we obtain a~partition of unity
		\begin{math} \{\chi_{i}\} \end{math} satisfying
		\begin{math} \lvert D^{k} \chi_{i} \rvert \le C_{k} L^{-k} \end{math}. If we allow all
		points as centers and take~\begin{math} l_{0} = 1 \end{math}, the~same construction gives
		a~partition of unity on~\begin{math} \R^{N} \end{math} because
		\begin{math} L \ge 1 \end{math}. The weighted average of the values
		of~\begin{math} L \end{math} at the centers then satisfies all the estimates required
		of~\begin{math} L_{s} \end{math}.
		
		We represent the zero~set as the graph of~\begin{math} f_{i} \end{math} over the tangent
		disk of radius~\begin{math} 10 \rho l_{i} \end{math} at~\begin{math} z_{i} \end{math},
		with \begin{math} n_{i} = \mathbf{n}(z_{i}) \end{math} as vertical axis. We deduce
		from~\textbf{\cref{lem:7-1}} and Morrey's inequality that, in units
		of~\begin{math} l_{i} \end{math}, the \begin{math} C^{2, \lambda} \end{math} norm of this
		graph is bounded whenever \begin{math} 0 < \lambda < 1 - m/k \end{math},
		where~\begin{math} k > m \end{math} is the exponent in that lemma. Since
		\begin{math} f_{i}(0) = \lvert Df_{i}(0) \rvert = 0 \end{math}, we may rescale the disk to
		unit radius and obtain, with
		\begin{math} P(q) = q/\sqrt{1 + \lvert q \rvert^{2}} \end{math},
		\begin{equation*}
			\lVert f_{i} \rVert_{C^{2, \lambda}} \le C \rho, \qquad
			\lVert \Div P(Df_{i}) \rVert_{\infty} \le C \rho l_{i}^{1 - p}.
		\end{equation*}
		For \begin{math} \mathcal{F}(f, h) = \Div P(D(f + h)) \end{math}, we have
		\begin{math} D_{h} \mathcal{F}(0, 0) = \Delta:C_{0}^{2, \lambda} \to C^{0, \lambda} \end{math},
		where the subscript denotes zero boundary values. This map is invertible
		by~\cite[Theorem~6.14]{GT}. The implicit function theorem therefore gives a~minimal graph
		\begin{math} f_{i}^{0} = f_{i} + h \end{math} with
		\begin{math} \lVert f_{i}^{0} \rVert_{C^{2, \lambda}} \le C \rho \end{math}. Since
		\begin{align*}
			\Delta h = {} &-\Div P(Df_{i}) + (I - DP(Df_{i}^{0})):D^{2}h\\
			&+[DP(Df_{i}) - DP(Df_{i}^{0})]:D^{2} f_{i},
		\end{align*}
		the zero-boundary estimate on the unit~ball~\cite[Lemma~9.17]{GT} gives
		\begin{equation*}
			\lVert h \rVert_{C^{1}} \le C \lVert h \rVert_{W^{2, k}} \le C' \lVert \Delta h \rVert_{L^{k}}
			\le C''\rho(l_{i}^{1 - p} + \lVert h \rVert_{W^{2, k}}).
		\end{equation*}
		Absorbing the last~term gives
		\begin{math} \lVert h \rVert_{C^{1}} \le C \rho l_{i}^{1 - p} \end{math}.
		
		\proofstep{The choice of graphs.}
		We choose~\begin{math} \eta > 0 \end{math} so small that
		\begin{math} G/(G + \eta) > 1 - \delta_{2}/8 \end{math}. In a~chart with
		\begin{math} l_{i} \ge 4l_{0} \end{math} we replace the original graph by the minimal
		graph if property~2 fails at some zero within
		distance~\begin{math} 5 \rho l_{i} \end{math} of~\begin{math} z_{i} \end{math}. In this
		case we take \begin{math} f_{i}^{*} = f_{i}^{0} \end{math}, whereas in all other cases we
		keep \begin{math} f_{i}^{*} = f_{i} \end{math}.
		
		Consider a~sequence flat at the diameter and write~\begin{math} D_{*} = D(z) \end{math}.
		By~\textbf{\cref{lem:8-4}}, for~\begin{math} 20 \rho < 1/2 \end{math} all zeros
		\begin{math} y \in B_{20 \rho D_{*}}(z) \end{math} lie on the central~graph and
		\begin{equation*}
			D(y)/D_{*} \to 1, \qquad L(y)/D_{*} \to 1
		\end{equation*}
		uniformly over these zeros. A~chord from such a~zero of cost at~most
		\begin{math} (G + \eta)D(y) \end{math} has length at~most
		\begin{math} (1 + \eta/G)D(y) \end{math}. By~\textbf{\cref{def:7-1,def:8-1}}, the rescaled
		central graphs converge in~\begin{math} C^{2} \end{math} to a~plane. If both endpoints of
		a~chord~\begin{math} w \end{math} lie on the~same~graph, then~\eqref{eqn:8-5} gives
		\begin{equation*}
			s = \frac{\lvert \mathbf{n}(y) \cdot w \rvert}{\lvert w \rvert}
			\le o(1) \frac{\lvert w \rvert}{D_{*}}, \qquad
			\frac{\lvert w \rvert \Gamma(s)}{D_{*}}
			\ge \frac{\lvert w \rvert}{sD_{*}} \longrightarrow \infty .
		\end{equation*}
		The other endpoint must therefore lie on a~different graph. The normal~component of the
		chord has magnitude at~least~\begin{math} (1 - o(1))D_{*} \end{math}. Thus the absolute
		value of the cosine of the angle with the normal is
		at~least~\begin{math} (1 - o(1))G/(G + \eta) > 1 - \delta_{2}/4 \end{math}, proving
		property~2 throughout the ball.
		
		If~\begin{math} \lvert X - z \rvert \le \rho D_{*} \end{math}
		and~\begin{math} \chi_{i}(X) \ne 0 \end{math},
		then~\begin{math} l_{i} \le 2D_{*} \end{math}
		and~\begin{math} B_{5 \rho l_{i}}(z_{i}) \subset B_{20 \rho D_{*}}(z) \end{math}. We may
		therefore take~\begin{math} f_{i}^{*} = f_{i} \end{math} in every chart that contributes
		near the central zero.
		
		\proofstep{Construction and estimates of the map \(T\).}
		Returning to the original coordinates, we define
		\begin{equation*}
			b_{i}^{*}(X) = (X - z_{i}) \cdot n_{i} - f_{i}^{*}(\pi_{i}(X - z_{i})), \quad
			B^{*} = \sum_{i} \chi_{i} b_{i}^{*}, \qquad E = \sum_{i} \chi_{i} n_{i}
		\end{equation*}
		on~\begin{math} \mathcal{U} \end{math}, where~\begin{math} \pi_{i} \end{math} is the
		horizontal projection in the~\begin{math} i \end{math}-th chart. For a~fixed
		point~\begin{math} z \end{math} with \begin{math} l = L(z) > 5l_{0}/2 \end{math}, we
		use~\begin{math} l \end{math} as our unit of length and denote
		by~\begin{math} Z_{0} \end{math} a parametrization of the original graph
		near~\begin{math} z \end{math}. The charts that contribute here satisfy
		\begin{math} \lvert z - z_{i} \rvert \le 2 \rho l_{i} \end{math},
		\begin{math} l_{i} \asymp l \end{math}, and
		\begin{math} \lvert n_{i} - \mathbf{n}(z) \rvert \le C \rho \end{math}. Combining the
		estimate for~\begin{math} h \end{math} with those for the partition of unity, we find in
		these units that
		\begin{align*}
			\lVert b_{i}^{*} \circ Z_{0} \rVert_{C^{1}} + \lVert B^{*} \circ Z_{0} \rVert_{C^{1}} &\le C l^{1 - p},\\
			\lVert B^{*} \rVert_{C^{2, \lambda}} + \lVert E \rVert_{C^{3}} &\le C, \qquad
			DB^{*}(Z_{0}) \cdot E(Z_{0}) \ge 1 - C(\rho + l^{1 - p}).
		\end{align*}
		Indeed, the composition \begin{math} b_{i}^{*} \circ Z_{0} \end{math} equals
		\begin{math} f_{i} - f_{i}^{*} \end{math} in the~\begin{math} i \end{math}-th chart. To
		differentiate the sum we use \begin{math} Db_{i}^{*} = n_{i} + O(\rho) \end{math} and the
		estimate \begin{math} \sum_{i} b_{i}^{*} D \chi_{i} = O_{\rho}(l^{1 - p}) \end{math} on the
		original graph. We can choose~\begin{math} c_{1} \end{math} small and
		then~\begin{math} l_{0} \end{math} so large that
		throughout~\begin{math} \lvert t \rvert \le c_{1} \end{math} we have
		\begin{equation*}
			\partial_{t} B^{*}(Z_{0} + tE(Z_{0})) \ge 1/2, \qquad
			\lvert B^{*}(Z_{0}) \rvert < c_{1}/2 .
		\end{equation*}
		The equation \begin{math} B^{*}(Z_{0} + \widehat{\tau} E(Z_{0})) = 0 \end{math} therefore
		has a~unique root in this interval, with
		\begin{math} \lVert \widehat{\tau} \rVert_{C^{2, \lambda}} \le C \end{math} by implicit
		differentiation. Set~\begin{math} Z_{1} = Z_{0} + \widehat{\tau} E(Z_{0}) \end{math}.
		Integrating along the segment joining the two~points gives
		\begin{equation*}
			\widehat{\tau} \int_{0}^{1} DB^{*}(Z_{0} + t \widehat{\tau} E(Z_{0})) \cdot E(Z_{0}) \dd t
			= -B^{*}(Z_{0}).
		\end{equation*}
		The integral is at~least~\begin{math} 1/2 \end{math} and has
		bounded~\begin{math} C^{1} \end{math} norm.
		Consequently~\begin{math} \lVert \widehat{\tau} \rVert_{C^{1}} \le Cl^{1 - p} \end{math}. On
		a~smaller disk we estimate the second derivatives by taking first differences
		of~\begin{math} D \widehat{\tau} \end{math} with
		step~\begin{math} t = l^{-(p - 1)/(1 + \lambda)} \end{math}. This gives
		\begin{equation*}
			\lVert D^{2} \widehat{\tau} \rVert_{\infty} \le C(l^{1 - p}/t + t^{\lambda})
			\le Cl^{-\sigma_{0}}, \qquad \sigma_{0} = (p - 1) \lambda/(1 + \lambda).
		\end{equation*}
		In the original coordinates we set~\begin{math} Tz = z + l \widehat{\tau} E(z) \end{math},
		keeping~\begin{math} l \end{math} fixed in each chart. The definitions agree on overlaps
		since~\begin{math} l \widehat{\tau} \end{math} is the unique small root
		of~\begin{math} B^{*}(z + tE(z)) = 0 \end{math} in these coordinates. The bounds on the
		Christoffel symbols give the~same estimates for the intrinsic derivatives of the scaled
		displacement.
		
		If \begin{math} 5l_{0}/2 < l < 3l_{0} \end{math}, then
		\begin{math} l_{i} < 4l_{0} \end{math} in every active chart. Thus
		\begin{math} B^{*}(z) = 0 \end{math}, and we may extend~\begin{math} T \end{math} by the
		identity to smaller scales. Along sequences flat at the diameter, our choice of graphs
		ensures that~\begin{math} T \end{math} also agrees with the identity near the central
		zero.
		
		To prove injectivity, suppose that \begin{math} l = L(z) \ge 5l_{0}/2 \end{math} and
		\begin{math} \lvert Tz' - Tz \rvert \le cl \end{math}. By the displacement estimate the
		original distance \begin{math} b = \lvert z' - z \rvert \end{math} satisfies
		\begin{equation*}
			b \le cl + C(l + b)^{2 - p}, \qquad
			\frac{b}{l + b} \le c + C l^{1 - p} \le \frac{3}{2} c.
		\end{equation*}
		With~\begin{math} c \end{math} small and~\begin{math} l_{0} \end{math} sufficiently large
		we have~\begin{math} b \le 2cl \end{math}, so both~points lie on the graph
		of~\textbf{\cref{lem:7-1}}. In aligned coordinates the projection of its image onto the
		tangent~plane at~\begin{math} Tz \end{math} is the identity plus a~map of Lipschitz
		constant~\begin{math} O(l^{1 - p}) \end{math}. By contraction on the disk of
		radius~\begin{math} 4cl \end{math}, the projection is injective there and its image
		contains the disk of radius~\begin{math} 2cl \end{math}. The moved graph has slope
		at~most~\begin{math} 1/2 \end{math} if we decrease~\begin{math} c \end{math}. This proves
		global injectivity as~well, since at~least one of~two distinct points with the~same image
		must have moved. Properness follows from
		\begin{math} \lvert \zeta(z) \rvert \le C(L(0) + \lvert z \rvert)^{2 - p} \end{math}
		and~\begin{math} 2 - p < 1 \end{math}.
		
		For the scaled parametrizations \begin{math} Z_{a} \end{math},
		\begin{math} a = 0, 1 \end{math}, we write
		\begin{math} g_{a} = (DZ_{a})^{\mathsf T}DZ_{a} \end{math} and choose the normals
		\begin{math} \mathbf{n}_{a} \end{math} consistently. Extending the scaled shape operator
		by~zero on the normal, we obtain the ambient matrix
		\begin{equation*}
			DZ_{a} g_{a}^{-1} \big[- \mathbf{n}_{a} \cdot \partial_{ij}Z_{a} \big]_{ij}
			g_{a}^{-1}(DZ_{a})^{\mathsf T}.
		\end{equation*}
		The metric and the normal change by~\begin{math} O(l^{1 - p}) \end{math}, so the preceding
		estimates bound the change in this matrix by \begin{math} O(l^{-\sigma_{0}}) \end{math}.
		When~\begin{math} L \end{math} ranges over a~fixed bounded interval of large values,
		implicit differentiation bounds all derivatives of the original graphs on smaller disks.
		Indeed, by~\textbf{\cref{lem:2-3,lem:2-4,lem:7-1}} the derivatives
		of~\begin{math} u \end{math} are bounded and
		\begin{math} \lvert Du \rvert \ge \layer'(0)/2 > 0 \end{math} there. For the moved graphs the
		corresponding bounds follow from interior regularity for minimal graphs and the inequality
		\begin{math} DB^{*} \cdot E \ge 1/4 \end{math} along the segments.
		
		At~\begin{math} X = Tz \end{math} we write~\begin{math} \Pi \end{math} for the projection
		onto the tangent~plane of the moved surface. In units of~\begin{math} l \end{math} the
		estimates we need for~each active index~\begin{math} i \end{math} are
		\begin{equation*}
			\lvert b_{i}^{*}(X) \rvert + \lvert \Pi Db_{i}^{*}(X) \rvert \le C l^{1 - p}, \qquad
			\lvert \tr (\Pi D^{2} b_{i}^{*}(X)) \rvert \le C l^{1 - p}.
		\end{equation*}
		For the first~estimate we use the~\begin{math} C^{1} \end{math} bounds on
		\begin{math} b_{i}^{*} \circ Z_{0} \end{math} and~\begin{math} Z_{1} - Z_{0} \end{math}.
		For the trace estimate we observe that the level surface
		of~\begin{math} b_{i}^{*} \end{math} through the point is a~translate of the chosen graph,
		with scaled mean~curvature \begin{math} O(l^{1 - p}) \end{math}. Its tangent projection
		differs from~\begin{math} \Pi \end{math} by only \begin{math} O(l^{1 - p}) \end{math}, and
		the required estimate follows in view of
		\begin{math} \lvert D^{2} b_{i}^{*} \rvert \le C \end{math}. Applying the product rule to
		the defining function, we obtain
		\begin{equation*}
			\tr (\Pi D^{2} B^{*})
			= \sum_{i} \left(\chi_{i} \tr (\Pi D^{2}b_{i}^{*})
			+2\Pi D \chi_{i} \cdot \Pi Db_{i}^{*}
			+b_{i}^{*} \tr (\Pi D^{2} \chi_{i}) \right).
		\end{equation*}
		Since \begin{math} \lvert DB^{*} \rvert \ge 1/4 \end{math}, the scaled mean~curvature
		\begin{math} H_{*} = \tr (\Pi D^{2}B^{*})/\lvert DB^{*} \rvert \end{math}
		is~\begin{math} O(l^{1 - p}) \end{math}.
		
		If property~2 fails at~\begin{math} z \end{math} and~\begin{math} l \end{math} is large,
		then every chart active within distance~\begin{math} 2cl \end{math}
		of~\begin{math} Tz \end{math} satisfies
		\begin{math} \lvert z - z_{i} \rvert < 5 \rho l_{i} \end{math} and
		\begin{math} l_{i} \ge 4l_{0} \end{math} for sufficiently small~\begin{math} c \end{math}.
		All the graphs chosen there are minimal. Interior estimates and the
		equation~\begin{math} B^{*} = 0 \end{math} then bound all scaled derivatives of the moved
		graph. For \begin{math} a(t) = H_{*}(x + tv) \end{math} in these coordinates,
		with~\begin{math} \lvert v \rvert = 1 \end{math} and
		\begin{math} h = l^{-(p - 1)/4} \end{math}, Taylor's formula gives
		\begin{align*}
			2h a'(0) &= a(h) - a(-h) + O(h^{3}),\\
			h^{2}a''(0) &= a(h) + a(-h) - 2a(0) + O(h^{4}).
		\end{align*}
		Thus
		\begin{math} \lvert DH_{*} \rvert + \lvert D^{2}H_{*} \rvert \le C(l^{1 - p}/h^{2} + h^{2}) \le C l^{-(p - 1)/2} \end{math}
		on a~smaller disk. Since \begin{math} \sigma_{0} \le (p - 1)/2 \end{math}, comparison of
		the metrics proves property~1.
	\end{proof}
	
	\subsection{The two-point radius}\label{subsec:9-3}
	\Needspace{5\baselineskip}
	We now define the radius to which we will apply~\textbf{\cref{lem:9-1}}. For short chords,
	we move both endpoints by~\begin{math} T \end{math}. For long chords, we move only the
	first endpoint.
	\begin{definition} \label{def:9-1}
		We use the notation of~\textbf{\cref{def:5-1,def:6-1}} and assume
		that~\begin{math} L \end{math} is finite. By~\textbf{\cref{lem:6-1}},
		\begin{math} D \end{math} is then finite on~\begin{math} Z \end{math}.
		Let~\begin{math} \Gamma \end{math} and~\begin{math} T \end{math} be
		as~in~\textbf{\cref{lem:9-1,lem:9-2}}, respectively. Choose a sufficiently small
		constant~\begin{math} c_{0} > 0 \end{math} and a~smooth nonincreasing
		cutoff~\begin{math} \chi \end{math} equal to~one on~\begin{math} [0, 1] \end{math} and
		zero on~\begin{math} [2, \infty) \end{math}. For~\begin{math} X = Tz \end{math}
		with~\begin{math} l = L(z) \end{math} above a~fixed large threshold, define
		\begin{equation*}
			r(X) = c_{0} L_{s}(X), \qquad
			Y_{X}(y) = y + \chi(\lvert X - y \rvert/r(X))\zeta(y) \quad \textnormal{for all }y \in Z,
		\end{equation*}
		where \begin{math} \zeta(y) = T(y) - y \end{math}. For~\begin{math} y \ne z \end{math},
		define the chord~length, direction, absolute normal cosine, and two-point radius by
		\begin{equation} \label{eqn:9-3}
			\begin{aligned}
				\ell &= \lvert Y_{X}(y) - X \rvert, \qquad e = (Y_{X}(y) - X)/\ell,\\
				s &= \lvert \widetilde{\mathbf{n}}(X) \cdot e \rvert, \qquad
				d(z) = \inf_{y \in Z \setminus \{z\}} \ell \Gamma(s).
			\end{aligned}
		\end{equation}
		If~\begin{math} \ell = 0 \end{math} or~\begin{math} s = 0 \end{math}, we set the cost
		equal to~\begin{math} +\infty \end{math}. We use the convention
		\begin{math} \inf \varnothing = +\infty \end{math}. Wherever \begin{math} L \end{math}
		does not exceed the chosen threshold, we set~\begin{math} d \end{math} equal to~one. Write
		\begin{math} \widetilde{d}(Tz) = d(z) \end{math} and set
		\begin{math} U_{d} = \log \widetilde{d} \end{math} wherever
		\begin{math} 0 < \widetilde{d} < \infty \end{math}. In the region where the construction
		applies, we call a~chord active if its distinct endpoints attain the infimum. An active
		chord is a~plateau chord if \begin{math} s \ge 1 - \delta_{2} \end{math}.
	\end{definition}
	
	\Needspace{5\baselineskip}
	\begin{lemma} \label{lem:9-3}
		We use the notation of~\textbf{\cref{def:5-1,def:6-1}}. Suppose
		that~\begin{math} c_{0} \end{math} in~\textbf{\cref{def:9-1}} is sufficiently small and
		that the lower~bound on the scale is sufficiently large. Then for~all sufficiently
		large~\begin{math} l = L(z) \end{math} we have
		\begin{equation} \label{eqn:9-4}
			(1 - o(1))D(z) \le d(z) \le (G + o(1))D(z), \qquad
			d(z) \lVert \widetilde{A}(Tz) \rVert_{\mathrm{op}} \le 2.
		\end{equation}
		The~\begin{math} o(1) \end{math} terms are uniform
		as~\begin{math} l \to \infty \end{math}. The infimum is attained either on an active chord
		or in a~tangent direction on the moved surface in which the normal curvature has magnitude
		\begin{math} 2/d \end{math}. For sufficiently large~\begin{math} L \end{math}, the
		function~\begin{math} U_{d} \end{math} is locally semiconcave in smooth coordinates
		on~\begin{math} \widetilde{S} \end{math}. Its superlevel sets at sufficiently large levels
		are closed in the ambient space. On each fixed bounded interval of large values, its
		gradient is uniformly bounded almost~everywhere. The radius is Borel measurable
		on~\begin{math} Z \end{math}.
		
		Whenever property~2 of~\textbf{\cref{lem:9-2}} holds for sufficiently
		large~\begin{math} l \end{math}, all minimizing contacts are plateau chords. Every plateau
		chord at large~\begin{math} l \end{math} satisfies
		\begin{math} \lvert X - y \rvert > 2r(X) \end{math}. Thus
		\begin{math} Y_{X'}(y') = y' \end{math} for nearby pairs \begin{math} (X', y') \end{math}
		and \begin{math} \lvert X - y \rvert = d(z)/G \end{math}. For a~sequence flat at the
		diameter as~in~\textbf{\cref{def:8-1}}, we have \begin{math} d(z)/D(z) \to G \end{math}.
		Eventually every contact is a~plateau chord, and the absolute normal cosines converge
		uniformly to~one.
	\end{lemma}
	
	\begin{proof}
		\proofstep{Comparison of~\(d\) with~\(D\).}
		By~\textbf{\cref{lem:6-1}} and~\eqref{eqn:8-6}, we have
		\begin{math} l \le 1 + D(z) \le C_{\beta} l^{1 + \beta} \end{math}
		for~every~\begin{math} \beta > 0 \end{math}. Since
		\begin{math} L(X) = l + O(l^{2 - p}) \end{math}, it follows that
		\begin{math} r = r(X) \asymp c_{0}l \end{math}. Take~\begin{math} c_{0} \end{math} so
		small that~\begin{math} B_{10r}(X) \end{math} lies in the charts
		of~\textbf{\cref{lem:7-1,lem:9-2}} and, under property~1, in the ball specified there.
		
		We denote the smooth odd extension of~\begin{math} 1/\Gamma \end{math}
		by~\begin{math} \Lambda \end{math}, so~that \begin{math} \Lambda(s) = s \end{math} near
		zero. In terms of the original chord~length
		\begin{math} a = \lvert y - z \rvert > 0 \end{math} and normal cosine
		\begin{math} s_{y} = \lvert \mathbf{n}(z) \cdot (y - z) \rvert/a \end{math}, we claim
		\begin{equation*}
			\ell \asymp a, \qquad \lvert s - s_{y} \rvert \le Cl^{1 - p}, \qquad
			\left\lvert \frac{\Lambda(s)}{\ell} - \frac{\Lambda(s_{y})}{a} \right\rvert
			\le C l^{-1 - \sigma_{0}} = o(1/D(z)).
		\end{equation*}
		When~\begin{math} a \ge r/2 \end{math}, the change in the chord
		is~\begin{math} O(l^{2 - p}) \end{math} because the cutoff involves
		\begin{math} \zeta(y) \end{math} only where~\begin{math} L(y) \asymp l \end{math}. We
		deduce from~\eqref{eqn:9-2} that
		\begin{equation*}
			\lvert s - s_{y} \rvert \le C(l^{1 - p} + l^{2 - p}/a), \qquad
			\left\lvert \frac{\Lambda(s)}{\ell} - \frac{\Lambda(s_{y})}{a} \right\rvert
			\le C_{\Gamma}(l^{1 - p}/a + l^{2 - p}/a^{2}).
		\end{equation*}
		For~\begin{math} a < r/2 \end{math} we have~\begin{math} Y_{X}(y) = Ty \end{math}, so both
		endpoints move under the~same map. The bound
		\begin{math} \lvert \zeta(y) - \zeta(z) \rvert \le C l^{1 - p}a \end{math} gives the first
		two~estimates. To compare the reciprocal costs we work in units
		of~\begin{math} l \end{math} and parametrize the original graph
		by~\begin{math} F \end{math} with~\begin{math} F(x) = z/l \end{math}. Writing
		\begin{math} \delta F = F(x + tv) - F(x) \end{math}
		for~\begin{math} \lvert v \rvert = 1 \end{math}, we obtain from Taylor's formula
		\begin{equation*}
			\frac{\mathbf{n} \cdot \delta F}{\lvert \delta F \rvert^{2}}
			= \frac{\int_{0}^{1}(1 - b) \mathbf{n} \cdot D^{2}F(x + btv)[v, v] \dd b}
			{\lvert \int_{0}^{1} DF(x + btv)v \dd b \rvert^{2}}.
		\end{equation*}
		The denominator stays bounded away from~zero on the moved graph. In view
		of~\eqref{eqn:9-2} and the bounds on the scaled Christoffel symbols, each integral changes
		by \begin{math} O(l^{-\sigma_{0}}) \end{math}. Both cosines
		are~\begin{math} O(c_{0}) \end{math}, so \begin{math} \Lambda \end{math} acts as the
		identity at both values. Multiplying by~\begin{math} 1/l \end{math} to return to the
		original units proves the claim.
		
		Using \begin{math} s/G \le \Lambda(s) \le s \end{math} for~\begin{math} s \ge 0 \end{math}
		and taking suprema over the targets, we obtain
		\begin{equation*}
			\frac{1}{GD} - o(1/D) \le \frac{1}{d} \le \frac{1}{D} + o(1/D).
		\end{equation*}
		The distances~\begin{math} a \end{math} stay bounded along a~minimizing sequence.
		Since~\begin{math} Z \end{math} is closed, the targets have a~subsequence converging to
		a~point of this set. In each unit~tangent direction~\begin{math} v \end{math}, Taylor's
		formula
		gives~\begin{math} \frac{1}{2} \lvert \langle \widetilde{A} v, v \rangle \rvert \end{math} for
		the limit of the reciprocal cost on the diagonal. It follows
		that~\begin{math} \lVert \widetilde{A} \rVert_{\mathrm{op}} \le 2/d \end{math}. If contact
		occurs on the diagonal with limiting direction~\begin{math} v \end{math},
		then~\begin{math} \lvert \langle \widetilde{A} v, v \rangle \rvert = 2/d \end{math}. This
		proves~\eqref{eqn:9-4} and the alternatives for contact.
		
		The comparison of reciprocal costs also shows that any chord of cost
		at~most~\begin{math} (G + o(1))D \end{math} has penalized cost
		at~most~\begin{math} (G + o(1))D \end{math} in the original coordinates. Under property~2
		we deduce \begin{math} s \ge 1 - \delta_{2}/4 - o(1) > 1 - \delta_{2} \end{math}, ruling
		out diagonal contact. A~plateau chord has length
		\begin{math} \ell = d/G \ge c l/G \end{math}. If
		\begin{math} \lvert X - y \rvert \le 2r(X) \end{math}, we would
		have~\begin{math} L(y) \asymp l \end{math} and
		\begin{equation*}
			\ell \le 2r(X) + \lvert \zeta(y) \rvert \le C c_{0} l + C l^{2 - p} < c l/G
		\end{equation*}
		for~\begin{math} c_{0} \end{math} small and~\begin{math} l \end{math} large. This
		contradicts the lower~bound on the chord~length, so the cutoff vanishes near the pair.
		Along flat sequences, the~same comparison and~\textbf{\cref{lem:8-4}}
		give~\begin{math} d/D \to G \end{math} and~\begin{math} s \to 1 \end{math} uniformly for
		asymptotically minimizing chords.
		
		\proofstep{Local semiconcavity.}
		On a~smaller chart, write \begin{math} r_{0} = 1/\widetilde{d} \end{math} as the supremum
		of the signed functions
		\begin{math} \pm \Lambda(\widetilde{\mathbf{n}} \cdot e)/\ell \end{math}. First consider
		targets separated from the center. With~\begin{math} y \end{math} fixed, shrink the chart
		so~that~\begin{math} \ell \end{math} stays bounded away from~zero. The first two
		derivatives in~\begin{math} X \end{math} are then uniformly bounded because the cutoff
		varies only where~\begin{math} L(y) \asymp l \end{math}.
		
		For nearby targets we use a parametrization~\begin{math} F_{1} \end{math} of the moved
		surface on~\begin{math} B_{3a} \end{math}, taking~\begin{math} a \end{math} small~enough
		that the cutoff is one between any two~points of this patch and
		\begin{math} \Lambda(s) = s \end{math} for the corresponding cosines.
		Given~\begin{math} x \in B_{a/2} \end{math}, we include all the targets
		\begin{math} y \end{math} with \begin{math} Ty \in F_{1}(B_{a}) \end{math} by considering
		the family~\begin{math} F_{1}(x + tv) \end{math},
		where~\begin{math} \lvert v \rvert = 1 \end{math} and~\begin{math} 0 < t \le 2a \end{math}.
		Each member remains admissible as we hold \begin{math} t, v \end{math} fixed and vary
		\begin{math} x \end{math}. After cancellation of~\begin{math} t^{2} \end{math} in the
		Taylor quotient, the~\begin{math} C^{4} \end{math} bounds of~\textbf{\cref{lem:9-2}}
		control both derivatives uniformly down to~\begin{math} t = 0 \end{math}. On a~smaller
		source chart the two families together account for~every target, and the bounds are
		uniform on bounded intervals of large~\begin{math} d \end{math} by~\eqref{eqn:8-6}
		and~\eqref{eqn:9-4}.
		
		Near any given point~\begin{math} x_{0} \end{math} the uniform derivative bounds allow us
		to omit from the supremum all functions whose value at the point is below
		\begin{math} r_{0}(x_{0})/2 \end{math}. The remaining functions~\begin{math} g \end{math}
		are uniformly positive in this neighborhood, so
		\begin{equation*}
			U_{d}(x) - C \lvert x \rvert^{2} = \inf_{g}\{- \log g(x) - C \lvert x \rvert^{2}\}
		\end{equation*}
		is concave for~all sufficiently large~\begin{math} C \end{math}, being an infimum of
		concave functions. We obtain the asserted gradient~bound from the~same estimates.
		Extending \begin{math} d \end{math} by one outside the region of construction gives
		a~Borel function. By~\eqref{eqn:8-6} and~\eqref{eqn:9-4}, sufficiently high superlevel
		sets stay uniformly away from the boundary of this region. Continuity and properness
		of~\begin{math} T \end{math} imply that these sets are closed.
	\end{proof}
	
	\subsection{The logarithmic inequality and the mean curvature terms}\label{subsec:9-4}
	
	We use~\textbf{\cref{lem:9-1}} for distinct endpoints and Simons' identity at a~tangent
	contact. With \begin{math} A = D_{S} \mathbf{n} \end{math},
	\begin{math} A_{ij} = - \langle \mathbf{n}, \partial_{ij}F \rangle \end{math},
	and~\begin{math} H = \tr A \end{math}, the formulas
	of~\cite[Lemma~2.1(i)--(ii)]{Huisken1984} read in an orthonormal frame
	\begin{equation} \label{eqn:9-5}
		(\Delta_{S} A)_{ij} = \nabla_{i} \nabla_{j} H + H(A^{2})_{ij} - \lvert A \rvert^{2} A_{ij},
	\end{equation}
	\begin{equation} \label{eqn:9-6}
		\frac{1}{2} \Delta_{S} \lvert A \rvert^{2} = \lvert \nabla_{S} A \rvert^{2} - \lvert A \rvert^{4} +
		H \tr A^{3} + \langle A, \nabla_{S}^{2}H \rangle.
	\end{equation}
	
	\Needspace{5\baselineskip}
	\begin{lemma} \label{lem:9-4}
		We use the notation of~\textbf{\cref{def:5-1,def:6-1,def:9-1}}. Given
		\begin{math} 0 < \epsilon < 1/10 \end{math}, choose~\begin{math} \Gamma \end{math}
		as~in~\textbf{\cref{lem:9-1}} with~\begin{math} \epsilon \end{math} replaced
		by~\begin{math} \epsilon/8 \end{math}, and apply~\textbf{\cref{lem:9-2,lem:9-3}}. For
		sufficiently large~\begin{math} l = L(z) \end{math}, with~\begin{math} X = Tz \end{math},
		we have
		\begin{equation} \label{eqn:9-7}
			\Delta_{\widetilde{S}} U_{d}(X)
			\le (1 + \epsilon) \lvert A(z) \rvert^{2} + \mathcal{R}(z)
		\end{equation}
		in the sense of distributions, where the right-hand side is a~density with respect to area
		on~\begin{math} \widetilde{S} \end{math}. If there are no active plateau chords, set
		\begin{math} \mathcal{R} = 0 \end{math}. Otherwise,
		define~\begin{math} \mathcal{R} \end{math} by
		\begin{equation} \label{eqn:9-8}
			\mathcal{R}(z) = \frac{G}{d(z)}
			\left(\lvert \widetilde{H}(X) \rvert + \sup_{y} (H_{M_{y}}(y))_{+} \right), \qquad
			M_{y} = \frac{X - y}{\lvert X - y \rvert},
		\end{equation}
		where the supremum is taken over all such plateau targets. Each target is a~regular zero
		of the original solution, \begin{math} M_{y} \end{math} is a~unit normal there,
		and~\begin{math} H_{M_{y}} \end{math} is the trace of the corresponding shape operator.
		Every such target satisfies
		\begin{align*}
			\lvert g(y) - U'(0) \rvert &\le C/d(z), \qquad (H_{M_{y}}(y))_{+} \le C d(z)^{-1 - \gamma},\\
			D(y) &\le (1 + o(1))d(z)/G,
		\end{align*}
		for~some \begin{math} \gamma > 0 \end{math}, uniformly
		as~\begin{math} l \to \infty \end{math}, where~\begin{math} U \end{math} is the layer
		in~\textbf{\cref{lem:2-4}}. The function~\begin{math} \mathcal{R} \end{math} is locally
		bounded and Borel measurable.
	\end{lemma}
	
	\begin{proof}
		The function~\begin{math} C \lvert x \rvert^{2} - U_{d} \end{math} is convex on each smaller
		convex coordinate disk if~\begin{math} C \end{math} is sufficiently large,
		by~\textbf{\cref{lem:9-3}}. Alexandrov's theorem~\cite[Theorem~3.2 and the paragraph
		following it]{DePhilippisFigalli2014} implies that~\begin{math} U_{d} \end{math} admits a
		second-order expansion almost~everywhere, with
		\begin{equation*}
			D^{2} U_{d} = (D^{2} U_{d})_{\mathrm{a.e.}} \dd x - \mathcal{M}, \qquad
			\mathcal{M} \ge 0 \quad \text{singular}.
		\end{equation*}
		Since the first derivatives are locally bounded, the singular part of the Laplacian with
		respect to the area measure is
		\begin{math} - \sqrt{\det g} \, g^{ij} \mathcal{M}_{ij} \le 0 \end{math}. It therefore
		suffices to bound the trace at points of second-order expansion, where the Hessian of
		every smooth upper support dominates that of the function.
		
		Fix~\begin{math} z \end{math} with~\begin{math} l = L(z) \end{math} sufficiently large.
		Use bars to denote quantities obtained by dividing all lengths and the radius
		by~\begin{math} d = d(z) \end{math}. Write \begin{math} \omega = 1 + d/l \end{math} and
		\begin{math} \tau = \min \{\sigma_{0}, p - 1, \gamma \} \end{math},
		with~\begin{math} \gamma \end{math} as~in~\textbf{\cref{lem:5-6}}. By~\eqref{eqn:8-6},
		\eqref{eqn:9-2}, and~\eqref{eqn:9-4},
		\begin{align*}
			\omega^{5} l^{-\tau} &= o(1), \qquad
			\lVert \overline{\widetilde{A}} \rVert_{\mathrm{op}} \le 2,\\
			d \lvert \widetilde{A} - A \rvert + d \lvert \widetilde{H} \rvert &\le C \omega l^{-\tau}.
		\end{align*}
		In the case of a~tangent contact, or of a~chord with
		\begin{math} s < 1 - \delta_{2} \end{math}, we infer from~\textbf{\cref{lem:9-3}} that
		property~1 of~\textbf{\cref{lem:9-2}} must hold. On the whole ball specified in that
		property we thus have
		\begin{equation*}
			\lvert \bar{\nabla}^{i} \overline{\widetilde{H}} \rvert =
			d^{1 + i} \lvert \nabla_{\widetilde{S}}^{i} \widetilde{H} \rvert
			\le C \omega^{1 + i}l^{-\tau}, \qquad i = 1, 2.
		\end{equation*}
		
		\proofstep{Case I. The endpoints of the chord are distinct.}
		We first~estimate the target at each such \begin{math} z \end{math}, without
		differentiating \begin{math} d \end{math}. We orient the source by the normal
		\begin{math} \mathbf{n}_{*} \end{math} for which
		\begin{math} \mathbf{n}_{*} \cdot e = s > 0 \end{math}. With~\begin{math} X \end{math}
		fixed, the minimality of the chord cost means that the image of the map
		\begin{math} y' \mapsto Y_{X}(y') \end{math}, \begin{math} y' \in Z \end{math}, does not
		meet the open~set
		\begin{equation*}
			\{X + t e': \lvert e' \rvert = 1, \ \mathbf{n}_{*} \cdot e' > 0, \ 0 < t < d/\Gamma(\mathbf{n}_{*} \cdot e')\}.
		\end{equation*}
		The coincident target~\begin{math} X \end{math} belongs to the boundary of this set. After
		normalization the boundary is a~smooth compact embedded hypersurface fixed up~to rigid
		motions. Indeed, near the~origin it coincides with the sphere
		\begin{math} \lvert w \rvert^{2} = \mathbf{n}_{*} \cdot w \end{math} in the displacement
		variable~\begin{math} w \end{math}, and elsewhere it is a~smooth positive radial graph.
		The tubular neighborhood theorem now supplies interior tangent balls of uniformly positive
		radius. Differentiating at the point of contact, we find that the inward unit~normal is
		\begin{math} M = -Z_{*}/\lvert Z_{*} \rvert \end{math}, where
		\begin{math} Z_{*} = (\Gamma - s \Gamma')e + \Gamma' \mathbf{n}_{*} \end{math}. With this
		choice of normal we write~\begin{math} H_{M} \end{math} for the trace of the shape
		operator of the frozen target surface. If the target is unchanged near the contact, this
		is the original trace at~\begin{math} y \end{math}.
		
		In the case \begin{math} \lvert X - y \rvert \ge 4r(X) \end{math}, we reduce the radius of
		the interior tangent ball to
		\begin{equation*}
			r' = \min \{c_{\Gamma} d, \lvert X - y \rvert/8\} \ge c l,
		\end{equation*}
		where~\begin{math} c_{\Gamma} d \end{math} denotes the uniform radius obtained above.
		Every point of this smaller ball lies at distance at~least
		\begin{math} 3 \lvert X - y \rvert/4 > 2r(X) \end{math} from~\begin{math} X \end{math}. The
		targets there are consequently unchanged, so the ball is free of original zeros. We may
		now apply~\textbf{\cref{lem:5-6}} to conclude that~\begin{math} y \end{math} is regular
		and \begin{math} (H_{M}(y))_{+} \le C(r')^{-1 - \gamma} \end{math}. On the plateau we have
		\begin{math} \lvert X - y \rvert = d/G \ge 4r(X) \end{math} and hence
		\begin{math} r' \ge c d \end{math}.
		
		On the plateau \begin{math} M = -e = M_{y} \end{math}. Applying \textbf{\cref{lem:5-6}}
		with~\begin{math} R = r' \end{math} gives both the gradient and the curvature estimates in
		the statement. To estimate the diameter, recall that
		\begin{math} \zeta(z) = Tz - z \end{math}. Substituting the bounds
		\begin{math} \lvert y - z \rvert \le \ell + \lvert \zeta(z) \rvert \end{math} and
		\begin{math} \lvert M_{y} \cdot (z - y) \rvert \ge \ell - \lvert \zeta(z) \rvert \end{math}
		into the original chord quotient at~\begin{math} y \end{math}, we obtain
		\begin{equation*}
			D(y) \le \frac{(\ell + \lvert \zeta(z) \rvert)^{2}}{\ell - \lvert \zeta(z) \rvert}
			= \ell(1 + o(1)) = (1 + o(1))d/G.
		\end{equation*}
		In the remaining case \begin{math} \lvert X - y \rvert < 4r(X) \end{math} we write
		\begin{math} k = \chi(\lvert X - y \rvert/r(X)) \end{math}. Throughout the transition
		region we have \begin{math} \lvert X - y \rvert \asymp r(X) \asymp l \end{math},
		\begin{math} \lvert Dr \rvert \le C \end{math}, and
		\begin{math} \lvert D^{2}r \rvert \le C/l \end{math}, so differentiation gives
		\begin{math} \lvert D^{j}k \rvert \le C l^{-j} \end{math}
		for~\begin{math} j = 1, 2 \end{math} jointly in~\begin{math} X, y \end{math}. Working in
		units of~\begin{math} l \end{math}, we compare the original
		parametrization~\begin{math} F \end{math} with the target parametrization
		\begin{math} F_{*} = F + k \zeta/l \end{math} for fixed~\begin{math} X \end{math}. They
		satisfy
		\begin{equation*}
			\lvert DF_{*} - DF \rvert \le Cl^{1 - p}, \qquad \lvert D^{2}F_{*} - D^{2}F \rvert \le C l^{-\tau}
		\end{equation*}
		by~\eqref{eqn:9-2}. The first bound shows that~\begin{math} F_{*} \end{math} is an
		immersion, and tangency allows us to choose~\begin{math} M \end{math} as its normal at the
		contact. The inverse metrics and the consistently oriented normals differ
		by~\begin{math} O(l^{1 - p}) \end{math}. Taking the trace and
		using~\textbf{\cref{lem:7-1}}, we obtain
		\begin{equation*}
			l \lvert H_{M} \rvert = \lvert g_{*}^{ij} M \cdot \partial_{ij} F_{*} \rvert
			\le l \lvert H(y) \rvert + C l^{-\tau} \le C' l^{-\tau}.
		\end{equation*}
		
		At a~point~\begin{math} X \end{math} of second-order expansion, choose unit-speed
		geodesics on the source and the frozen target. The target geodesic lifts to a~curve
		\begin{math} y(t) \end{math} on the original surface
		with~\begin{math} \lvert y'(0) \rvert \le 2 \end{math} by metric comparison. Varying
		\begin{math} X \end{math} along the source geodesic introduces the error
		\begin{equation*}
			E(t) = [k(X(t), y(t)) - k(X, y(t))]\zeta(y(t)).
		\end{equation*}
		The derivatives of the error at~zero vanish outside the transition region
		\begin{math} r(X) \le \lvert X - y \rvert \le 2r(X) \end{math}. Within this region we have
		\begin{align*}
			E' &= k_{X}[X']\zeta,\\
			E'' &= (k_{XX}[X', X'] + 2k_{Xy}[X', y'] + k_{X}[X''])\zeta +
			2 k_{X}[X']D_{S} \zeta[y'].
		\end{align*}
		Since~\begin{math} \lvert X'' \rvert \le 2/d \end{math},
		\begin{math} \lvert \zeta \rvert \le Cl^{2 - p} \end{math}, and
		\begin{math} \lvert D_{S} \zeta \rvert \le Cl^{1 - p} \end{math}, the rescaled error
		\begin{math} E(dt)/d \end{math} satisfies
		\begin{align*}
			\lvert E' \rvert + d \lvert E'' \rvert
			&\le C \big((l^{-1} + d/l^{2})l^{2 - p} + (d/l)l^{1 - p} \big)\\
			&\le C'\omega l^{1 - p} = :\varepsilon_{0} .
		\end{align*}
		In the transition region, \begin{math} cl \le \ell = d/\Gamma(s) \le ds \end{math}. Hence
		\begin{math} \varepsilon_{0}s^{-4} \le C \omega^{5}l^{1 - p} = o(1) \end{math}. Elsewhere,
		\begin{math} \varepsilon_{0} = 0 \end{math}. By definition, the costs along these curves
		are upper supports.
		
		For a~plateau chord we have~\begin{math} \Gamma = G \end{math},
		\begin{math} M = -e \end{math}, and \begin{math} \varepsilon_{0} = 0 \end{math}. The last
		assertion of~\textbf{\cref{lem:9-1}} therefore gives
		\begin{equation*}
			\bar{\Delta} U_{d} \le G(\bar{H}_{M} + s \overline{\widetilde{H}}_{\mathbf{n}_{*}})
			\le d^{2} \mathcal{R}(z).
		\end{equation*}
		Suppose now that \begin{math} s < 1 - \delta_{2} \end{math}. As long as
		\begin{math} \ell \ge r(X)/4 \end{math}, we have
		\begin{math} 1/s \le d/\ell \le C \omega \end{math}. In~both intervals
		of~\textbf{\cref{lem:9-1}} the coefficient of~\begin{math} \bar{H}_{M} \end{math} is
		positive, so only an upper~bound for the target trace is needed. We can therefore bound
		the trace terms from above by
		\begin{equation*}
			C_{\Gamma} s^{-2} \big((\bar{H}_{M})_{+} + \lvert \overline{\widetilde{H}} \rvert
			+ \lvert \bar{\nabla} \overline{\widetilde{H}} \rvert \big)
			\le C_{\Gamma} \omega^{4} l^{-\tau} = o(1).
		\end{equation*}
		
		When~\begin{math} \ell < r(X)/4 \end{math}, the estimate
		\begin{math} s \le G \ell/d \end{math} shows that the cosine is small. We cannot have
		\begin{math} \lvert X - y \rvert \ge 2r(X) \end{math}, as this would give
		\begin{math} \ell = \lvert X - y \rvert \end{math} in contradiction to the length~bound.
		Hence~\begin{math} L(y) \asymp l \end{math} and
		\begin{equation*}
			\lvert X - y \rvert \le \ell + \lvert \zeta(y) \rvert \le r(X)/4 + C l^{2 - p} < r(X).
		\end{equation*}
		Both endpoints now lie on the~same moved graph, with~\begin{math} s = \ell/d \end{math}.
		The target normal \begin{math} M = \mathbf{n}_{*} - 2se \end{math} agrees with the
		orientation continued from the source. In normalized coordinates over the tangent~plane
		at~\begin{math} X \end{math} the endpoints project to~\begin{math} 0 \end{math}
		and~\begin{math} sb \end{math}, where \begin{math} b = e - s \mathbf{n}_{*} \end{math}.
		The graph extends over the segment joining these points by~\textbf{\cref{lem:9-2}}. We
		write~\begin{math} h_{*} \end{math} for the normalized trace of the graph. Both the graph
		Hessian and the connection coefficients are~\begin{math} O(d/l) \end{math}, whence
		\begin{equation*}
			\lvert D^{2} h_{*} \rvert \le C \big(\lvert \bar{\nabla}^{2} h_{*} \rvert + (d/l) \lvert \bar{\nabla} h_{*} \rvert \big)
			\le C(d/l)^{3} l^{-\sigma_{0}}.
		\end{equation*}
		In these tangent coordinates \begin{math} D h_{*} = \bar{\nabla} h_{*} \end{math} at the
		center, so we can write the trace quotient in the reflection formula as
		\begin{equation*}
			2h_{*}(0)
			+ \frac{h_{*}(s b) - h_{*}(0) - s \, b \cdot D h_{*}(0)}{s^{2}}
			= 2h_{*}(0) + \int_{0}^{1} (1 - t)D^{2}h_{*}(t s b)[b, b] \dd t .
		\end{equation*}
		The integral representation shows that the quotient is uniformly
		\begin{math} o(1) \end{math} even as~\begin{math} s \end{math} tends to~zero, for
		\begin{math} (d/l)^{3} l^{-\sigma_{0}} = o(1) \end{math}
		and~\begin{math} \lvert b \rvert \le 1 \end{math}.
		
		Off the plateau, \begin{math} 1 - s^{2} \ge \delta_{2} \end{math}.
		Combining~\eqref{eqn:9-1} for~\begin{math} \epsilon/8 \end{math} with the curvature
		comparison gives
		\begin{align*}
			\bar{\Delta} U_{d}
			&\le (1 + \epsilon/8)d^{2} \lvert \widetilde{A}(X) \rvert^{2}
			-(\epsilon/8)(1 - s^{2}) + o(1)\\
			&\le (1 + \epsilon/8)d^{2} \lvert A(z) \rvert^{2} - (\epsilon/8) \delta_{2} + o(1)
			\le (1 + \epsilon)d^{2} \lvert A(z) \rvert^{2} .
		\end{align*}
		
		\proofstep{Case II. The radius is attained in a tangent direction.}
		Work in normalized coordinates at a~point of second-order expansion. The extremal
		direction~\begin{math} v_{1} \end{math} satisfies
		\begin{math} \lvert \langle \overline{\widetilde{A}}v_{1}, v_{1} \rangle \rvert = 2 \end{math}
		and is therefore a~principal direction by~\eqref{eqn:9-4}. Choose the sign of
		\begin{math} S_{*} = \pm \overline{\widetilde{A}} \end{math} so~that
		\begin{math} S_{*}v_{1} = \lambda v_{1} \end{math}
		with~\begin{math} \lambda = 2 \end{math}. In a~geodesic frame write
		\begin{math} h_{0} = \tr S_{*} \end{math} and
		\begin{math} b_{i} = (\bar \nabla_{i} S_{*})_{11} \end{math}, and let
		\begin{math} \mathbf{n}_{0} \end{math} denote the chosen normal. The unit-speed geodesic
		with \begin{math} \gamma'(0) = v_{1} \end{math} has initial normal acceleration
		\begin{math} -\lambda \mathbf{n}_{0} \end{math} and satisfies
		\begin{math} \gamma'''(0) \cdot \mathbf{n}_{0} = -b_{1} \end{math}. Since
		\begin{math} \Gamma(s) = 1/s \end{math} for small~\begin{math} s \end{math}, minimality of
		the chord cost gives
		\begin{equation*}
			2 \ge \frac{-2 \mathbf{n}_{0} \cdot (\gamma(t) - \gamma(0))}
			{\lvert \gamma(t) - \gamma(0) \rvert^{2}}
			= \lambda + \tfrac{1}{3} t b_{1} + O(t^{2}).
		\end{equation*}
		As the inequality holds for both signs of~\begin{math} t \end{math}, we must
		have~\begin{math} b_{1} = 0 \end{math}. Identifying \begin{math} b \end{math} with its
		tangent~vector, we construct a~smooth unit field~\begin{math} V \end{math}
		such~that~\begin{math} V(X) = v_{1} \end{math},
		\begin{math} \bar \nabla_{1}V = b/(2 \lambda) \end{math}, and
		\begin{math} \bar \nabla_{i}V = 0 \end{math} for~\begin{math} i > 1 \end{math} at the
		point~\begin{math} X \end{math}. For this it suffices to normalize an affine field in the
		geodesic frame. Writing \begin{math} f = S_{*}(V, V) \end{math} and
		using~\begin{math} \lvert V \rvert = 1 \end{math} and the relation
		\begin{math} (\bar \nabla_{1} S_{*})_{1j} = b_{j} \end{math} furnished by Codazzi's
		identity, we find at~\begin{math} X \end{math}
		\begin{align*}
			\bar{\nabla} f &= b, \qquad
			\langle \bar{\Delta} V, V \rangle = - \lvert \bar{\nabla} V \rvert^{2},\\
			\bar{\Delta} f &= (\bar{\Delta} S_{*})_{11} + 4b \cdot \bar \nabla_{1} V
			+2 \langle (S_{*} - \lambda \mathrm{Id}) \bar \nabla_{1} V, \bar \nabla_{1} V \rangle \\
			&\ge (\bar{\Delta} S_{*})_{11} + \frac{2 \lvert b \rvert^{2}}{\lambda}
			-4 \lambda \frac{\lvert b \rvert^{2}}{4 \lambda^{2}}
			= (\bar{\Delta} S_{*})_{11} + \frac{\lvert \bar{\nabla} f \rvert^{2}}{\lambda}.
		\end{align*}
		Here \begin{math} S_{*} \ge -\lambda \mathrm{Id} \end{math} by~\eqref{eqn:9-4}. It also
		follows from~\eqref{eqn:9-4} that the product of~\begin{math} f \end{math} and the
		normalized radius is at~most two, with equality at~\begin{math} X \end{math}.
		Since~\begin{math} f > 0 \end{math} nearby, \begin{math} \log (2/f) \end{math} touches the
		logarithm of the normalized radius from above. By~\eqref{eqn:9-5},
		\begin{align*}
			\bar{\Delta} U_{d}
			&\le -\bar{\Delta} f/\lambda + \lvert \bar{\nabla} f \rvert^{2}/\lambda^{2}\\
			&\le \lvert S_{*} \rvert^{2} - \lambda h_{0} - \bar \nabla_{11}h_{0}/\lambda
			= d^{2} \lvert A(z) \rvert^{2} + o(1).
		\end{align*}
		Since \begin{math} d \lvert A(z) \rvert \ge 2 - o(1) \end{math}, we obtain~\eqref{eqn:9-7}
		on dividing by~\begin{math} d^{2} \end{math}.
		
		Locally the plateau targets lie in a~compact set separated from~\begin{math} X \end{math}.
		Continuity of the cost and of~\begin{math} d \end{math} shows that limits of plateau pairs
		are plateau pairs. The gradient estimate keeps~\begin{math} \lvert Du(y) \rvert \end{math}
		bounded away from~zero at the target, so~\begin{math} H_{M_{y}}(y) \end{math} varies
		continuously on these pairs. The sources with a~plateau target form a~relatively closed
		set. On this set, passage to a~convergent subsequence of maximizing targets gives upper
		semicontinuity of~\begin{math} \mathcal{R} \end{math}.
		As~\begin{math} \mathcal{R} \end{math} is nonnegative, the extension by~zero remains upper
		semicontinuous and is therefore locally bounded and Borel measurable.
	\end{proof}
	
	\Needspace{5\baselineskip}
	\begin{lemma} \label{lem:9-5}
		Under the hypotheses of~\textbf{\cref{lem:9-4}}, consider active plateau chords
		with~\begin{math} L(z) \end{math} sufficiently large. For~each original
		target~\begin{math} y \end{math} and each choice of
		unit~normal~\begin{math} M_{y} \end{math}, there is at~most one source
		\begin{math} X = Tz = y + \ell M_{y} \end{math}
		with~\begin{math} \ell = d(z)/G \end{math}. Locally these incidences lie on a~smooth graph
		of the source over the target, with surface Jacobian
		\begin{equation*}
			J_{\mathrm{inc}} = \frac{\lvert \det(\mathrm{Id} + \ell A_{M_{y}}(y)) \rvert}{s},
			\qquad s = \lvert \widetilde{\mathbf{n}}(X) \cdot M_{y} \rvert \ge 1 - \delta_{2},
		\end{equation*}
		where~\begin{math} A_{M_{y}} \end{math} denotes the shape operator for the
		normal~\begin{math} M_{y} \end{math}. We have
		\begin{equation} \label{eqn:9-9}
			\mathrm{Id} + \ell A_{M_{y}}(y) \ge 0, \qquad
			J_{\mathrm{inc}} \le \frac{(1 + \ell H_{M_{y}}(y)/m)^{m}}{s}
			\le \frac{1 + C_{m} \ell^{-\gamma}}{1 - \delta_{2}},
		\end{equation}
		with~\begin{math} \gamma \end{math} as~in~\textbf{\cref{lem:9-4}}. For
		\begin{math} H_{M_{y}}(y) > 0 \end{math} the projection onto the
		target~\begin{math} y \end{math} is one-to-one. Let~\begin{math} \mathcal{B} \end{math} be
		a~Borel subset of these positive incidences, \begin{math} E \end{math} its target
		projection, and~\begin{math} X = \Phi(y) \end{math} the corresponding source. Then
		for~every nonnegative Borel function~\begin{math} a \end{math}
		on~\begin{math} \mathcal{B} \end{math},
		\begin{equation*}
			\int_{\widetilde{S}}
			\sum_{\{y: \, (X, y) \in \mathcal{B}\}} a(X, y) \, d \widetilde{S}(X)
			= \int_{E} a(\Phi(y), y)J_{\mathrm{inc}}(y) \, dS(y).
		\end{equation*}
		The sum is understood almost~everywhere.
	\end{lemma}
	
	\begin{proof}
		Suppose two sources satisfy \begin{math} X_{i} = Tz_{i} = y + \ell_{i} M_{y} \end{math}
		with \begin{math} \ell_{1} < \ell_{2} \end{math}. If
		\begin{math} \lvert X_{2} - X_{1} \rvert < cL(z_{1}) \end{math}, the slope~bound
		of~\begin{math} 1/2 \end{math} in~\textbf{\cref{lem:9-2}} would imply
		\begin{equation*}
			1 - \delta_{2} \le \frac{\lvert \widetilde{\mathbf{n}}(X_{1}) \cdot (X_{2} - X_{1}) \rvert}
			{\lvert X_{2} - X_{1} \rvert} \le \frac{1/2}{\sqrt{1 + 1/4}} = \frac{1}{\sqrt{5}},
		\end{equation*}
		a contradiction. We must therefore have
		\begin{math} \ell_{2} - \ell_{1} \ge c L(z_{1}) \end{math}, while \eqref{eqn:9-4} gives
		\begin{math} L(z_{1}) \le C\ell_{1} \end{math}. We now use~\begin{math} z_{1} \end{math}
		as a~competing target at~\begin{math} X_{2} \end{math}, observing that
		\begin{equation*}
			\lvert Y_{X_{2}}(z_{1}) - X_{1} \rvert \le \lvert \zeta(z_{1}) \rvert = o(L(z_{1})).
		\end{equation*}
		At~\begin{math} X_{2} \end{math} the cost of a~chord in the
		direction~\begin{math} -M_{y} \end{math} is~\begin{math} G \end{math} times its length. As
		the derivative of the cost with respect to the displacement is bounded for cosines greater
		than~\begin{math} 1/2 \end{math}, comparison with the competitor
		\begin{math} z_{1} \end{math} yields
		\begin{equation*}
			G\ell_{2} = d(z_{2}) \le G(\ell_{2} - \ell_{1}) + o(L(z_{1})) < G\ell_{2} .
		\end{equation*}
		This contradiction forces the lengths, and hence the sources, to coincide. Of the two
		possible orientations at~most one gives positive mean~curvature.
		
		Substituting \begin{math} X = y + \ell M_{y} \end{math} into a~local defining function for
		the moved surface determines \begin{math} \ell \end{math} smoothly,
		since~\begin{math} s > 0 \end{math} ensures transversality. We differentiate and project
		the source tangent~plane onto~\begin{math} M_{y}^{\perp} \end{math}. The Jacobian of this
		projection is~\begin{math} s \end{math}, so we obtain
		\begin{align*}
			D \Phi[w] &= (\mathrm{Id} + \ell A_{M_{y}})w + D \ell[w]M_{y},\\
			sJ_{\mathrm{inc}} &= \lvert \det(\mathrm{Id} + \ell A_{M_{y}}) \rvert.
		\end{align*}
		Along a unit-speed geodesic \begin{math} y(t) \end{math} on the target with initial
		tangent \begin{math} w \end{math}, the chord~length
		\begin{math} \ell(t) = \lvert y(t) - X \rvert \end{math}
		satisfies~\begin{math} \ell'(0) = 0 \end{math}. The target is unchanged near the contact
		and \begin{math} \Gamma' = \Gamma'' = 0 \end{math} even at the end of the plateau.
		Minimality of the chord cost therefore gives
		\begin{equation*}
			0 \le \frac{\ell}{G}(\ell(t) \Gamma(s(t)))''(0)
			= \ell \ell''(0) = 1 + (y - X) \cdot y''(0)
			= \langle (\mathrm{Id} + \ell A_{M_{y}})w, w \rangle .
		\end{equation*}
		The arithmetic--geometric mean inequality and the upper~bound
		on~\begin{math} H_{M_{y}} \end{math} in~\textbf{\cref{lem:9-4}} now give~\eqref{eqn:9-9}.
		
		Cover~\begin{math} \mathcal{B} \end{math} by countably many Lipschitz graph charts and
		assign each pair to the first chart containing it. The graph~representation shows that the
		target projections of the resulting pieces are Borel, and uniqueness makes them disjoint.
		Applying the area~formula with multiplicities on each piece and summing gives the integral
		identity.
	\end{proof}
	
	\section{Fourth moment estimates on annuli}\label{sec:10}
	
	Throughout this section, write~\begin{math} h = \lvert Du \rvert \end{math} and set
	\begin{math} \mathbf{n} = Du/h \end{math} wherever \begin{math} h > 0 \end{math}. We denote
	the derivative of the layer by~\begin{math} \layer' \end{math}.
	Where~\begin{math} h = 0 \end{math}, we may take~\begin{math} \mathbf{n} \end{math} to be
	any unit~vector. We write~\begin{math} \zeta \end{math} for the test~function
	and~\begin{math} Tz - z \end{math} for the displacement.
	
	\begin{proposition} \label{prop:10-1}
		Let~\begin{math} N \ge 4 \end{math} and~\begin{math} L(0) < \infty \end{math}. Fix
		\begin{math} 0 < b < \layer'(0)/4 \end{math} and write
		\begin{math} h = \lvert Du \rvert \end{math}. Assume that~\eqref{eqn:8-2} holds and that
		for~some constants \begin{math} K_{*}, R \ge 1 \end{math}
		and~\begin{math} 0 < u_{0} < 1 \end{math} we have
		\begin{equation*}
			V_{0}(t) \le K_{t} t^{m}, \qquad K_{t} = K_{*} \max \{1, (t/R)^{u_{0}}\}
			\qquad \textnormal{for all }t \ge 1.
		\end{equation*}
		Let \begin{math} \mu = \HH^{m}\lfloor S_{b} \end{math}. In
		defining~\begin{math} A^\# \end{math}, choose the constant in the radius of the coordinate
		neighborhood sufficiently small and the lower~bound on the scale sufficiently large, both
		depending only on the solution. Put
		\begin{math} \mathcal{P} = \lvert A \rvert^{4} + \lvert \nabla_{S} A \rvert^{2} + L^{-2q} \end{math}.
		Then there is a~constant~\begin{math} C_{u} > 0 \end{math} such~that
		\begin{equation*}
			\int_{\{s/2 < \lvert X \rvert < 3s\}} \big(\mathcal{P} + (A^\#)^{4} \big) \dd \mu
			\le C_{u} K_{s} s^{m - 4} \qquad \textnormal{for all }s \ge 1.
		\end{equation*}
		The bound is uniform in~\begin{math} K_{*}, R, s \end{math}.
	\end{proposition}
	
	\begin{proof}
		We first estimate~\begin{math} L^{-2q} \end{math} in terms of the two-point radius and
		then deduce the curvature estimate from~\eqref{eqn:9-6}. Since
		\begin{math} s^{m - 4} = s^{-1} \end{math} for~\begin{math} m = 3 \end{math}, both tests
		require a~weight that is small near the~origin.
		
		\subsection{The radial weight and the contribution of the Morse index}\label{subsec:10-1}
		As~\begin{math} 1 < p < 2 \end{math}, we may take
		\begin{math} \beta = (1 + p)/4 \end{math} so~that \begin{math} 1 < 2 \beta < p \end{math}.
		With \begin{math} B_{0} \ge \max \{2, L(0)\} \end{math} to be fixed below, we introduce
		the weights
		\begin{equation*}
			\rho(X) = (B_{0}^{2} + \lvert X \rvert^{2})^{1/2}, \qquad
			\omega(v) = \min \{(v/s)^{\beta}, (s/v)^{N}\}, \qquad W = \omega(\rho).
		\end{equation*}
		If~\begin{math} s < 2B_{0} \end{math}, the conclusion follows from the area estimate on
		a~fixed ball and the boundedness of \begin{math} A, \nabla_{S} A, A^\# \end{math}
		on~\begin{math} S_{b} \end{math}. We may therefore assume
		that~\begin{math} s \ge 2B_{0} \end{math}. The Lipschitz constant
		of~\begin{math} L \end{math} is at~most one, so
		\begin{math} L \le L(0) + \lvert X \rvert \le 2 \rho \end{math}. The definition
		of~\begin{math} W \end{math} gives \begin{math} \lvert DW \rvert \le NW/\rho \end{math}
		almost~everywhere. Let \begin{math} \phi:[1, \infty) \to (0, 1] \end{math} be
		nonincreasing with~\begin{math} \phi(1) = 1 \end{math}. Assume that
		\begin{math} t \mapsto \log \phi(e^{t}) \end{math} is Lipschitz
		on~\begin{math} [0, \infty) \end{math} with Lipschitz constant
		at~most~\begin{math} 3/2 \end{math}. Taking logarithms in the definitions of the weights
		gives
		\begin{equation} \label{eqn:10-1}
			\frac{\omega(v_{1})^{2} \phi(t_{1})^{2}}{\omega(v_{2})^{2} \phi(t_{2})^{2}}
			\le \max \{v_{1}/v_{2}, v_{2}/v_{1}\}^{2N} \max \{1, t_{2}/t_{1}\}^{3} .
		\end{equation}
		We will specify \begin{math} \phi \end{math} later. Unless otherwise stated, the constants
		in the estimates below are independent of~\begin{math} \phi \end{math}. Set
		\begin{equation*}
			\mathcal{B}_{s} = s^{m - 4} + \int W^{2} \rho^{-4} \dd \mu .
		\end{equation*}
		Applying~\eqref{eqn:2-9} to~\begin{math} h \zeta \end{math}, we estimate the contribution
		of the Morse~index in~\eqref{eqn:7-6} by
		\begin{equation} \label{eqn:10-2}
			C_{u} \int (1 + \lvert X \rvert)^{-N - p}h^{2} \zeta^{2} \dd X
			\le C_{u, B_{0}}s^{-2 \beta} \le C_{u, B_{0}}s^{m - 4}
		\end{equation}
		for~every \begin{math} 0 \le \zeta \le C W \end{math}. Indeed, \begin{math} h \end{math}
		is bounded, \begin{math} W \le (\rho/s)^{\beta} \end{math},
		\begin{math} \int_{1}^{\infty} r^{2 \beta - p - 1} \dd r = (p - 2 \beta)^{-1} \end{math},
		and~\begin{math} 2 \beta > 1 \end{math}.
		
		\step{Estimates near and away from the zero set}
		Fix~\begin{math} 0 < \theta < \min (1/2, 2 - p) \end{math} as~in~\textbf{\cref{lem:7-1}}
		and take~\begin{math} M_{*}, T_{*} \end{math} as~in~\textbf{\cref{lem:8-3}}.
		By~\textbf{\cref{lem:6-1}}, we may increase~\begin{math} T_{*} \end{math}
		so~that~\begin{math} T_{*} > 4M_{*} \end{math} and~\begin{math} h \ge 2b \end{math} at
		every~zero with~\begin{math} D \ge T_{*} \end{math}. Write~\begin{math} D_{1} = 1 + D \end{math}
		and set
		\begin{align*}
			f_{0} &= W \phi(D_{1}), \qquad w_{e} = W \phi(L),\\
			E &= \int f_{0}^{2}(\lvert A \rvert^{2} + D_{1}^{-q}) \dd \mu, \qquad
			J_{0} = \int f_{0}^{2} \rho^{-2} \dd \mu .
		\end{align*}
		Unless otherwise indicated, we integrate with respect to~\begin{math} \mu \end{math} over
		all of~\begin{math} S_{b} \end{math}. These integrals are finite by the decay of the
		weights at~infinity, the area~bound on unit balls and the curvature bound
		on~\begin{math} S_{b} \end{math}.
		
		If~\begin{math} L(X) \le U \end{math}, choose~\begin{math} z \in Z \end{math} such~that
		\begin{math} \lvert X - z \rvert + D_{1}(z) \le U + 1 \end{math}. Take
		\begin{math} r = \max \{U + 1, r_{*}\} \end{math}, where~\begin{math} r_{*} \end{math} is large
		enough to apply~\textbf{\cref{lem:8-2}}. Since~\begin{math} D(z) \le r \end{math}, we
		obtain
		\begin{equation*}
			\mu \big(B_{(C_{*} + 1)r}(X) \cap \{D \le C_{*}r\} \big) \ge c_{*}r^{m} .
		\end{equation*}
		On this set we have \begin{math} W(P) \ge c_{U} W(X) \end{math} by~\eqref{eqn:10-1} and
		\begin{math} \phi(D_{1}(P)) \ge D_{1}(P)^{-3/2} \ge (1 + C_{*}r)^{-3/2} \end{math}. It follows
		that
		\begin{equation*}
			W(X)^{2} \le C_{U} \int_{B_{(C_{*} + 1)r}(X)} f_{0}^{2}D_{1}^{-q} \dd \mu .
		\end{equation*}
		Fubini's theorem and the uniform bound for~\begin{math} \mu \end{math} on unit balls now
		give
		\begin{equation} \label{eqn:10-3}
			\int_{\{L \le U\}}W^{2}(\dd X + \dd \mu) \le C_{U} E.
		\end{equation}
		We claim that away from the zero~set, for~\begin{math} j = 2, q \end{math},
		\begin{math} c > 0 \end{math} and all sufficiently large~\begin{math} U \end{math},
		\begin{equation} \label{eqn:10-4}
			\int_{\{L > U, \ \dist (X, Z) \ge cL\}} w_{e}^{2} L^{-j}h \dd X
			\le C_{c} U^{1 - j}E + C_{c, \phi}s^{m - 4}
		\end{equation}
		provided \begin{math} \phi(t)^{2} \le C_\phi t^{-q} \end{math}, as will be the case for
		the weight chosen below. Consider first the region
		\begin{math} L \le \delta \rho \end{math}, where~\begin{math} \delta \end{math} is small
		and fixed. In each band \begin{math} t < L \le 2t \end{math} choose a~maximal
		\begin{math} t \end{math}-separated family~\begin{math} X_{i} \end{math}.
		By~\eqref{eqn:6-2}, for each~\begin{math} i \end{math} there is a~zero
		\begin{math} z_{i} \end{math} such~that
		\begin{equation*}
			\lvert X_{i} - z_{i} \rvert + D_{1}(z_{i})
			\le L(X_{i}) + t/2 \le 5t/2 .
		\end{equation*}
		Since~\begin{math} D(z_{i}) < 4t \end{math}, by~\textbf{\cref{lem:8-2}}
		at~\begin{math} z_{i} \end{math} with radius~\begin{math} 2t \end{math}, we have
		\begin{equation*}
			\mu(B_{Ct}(X_{i}) \cap \{D_{1} \le Ct\})
			\ge c_{*}(2t)^{m}, \qquad C = 2C_{*} + 3 .
		\end{equation*}
		We take
		\begin{math} C \delta < 1/2 \end{math} so~that
		\begin{math} \rho \asymp \rho(X_{i}) \end{math} on the enlarged balls. Writing
		\begin{math} W_{i} = W(X_{i}) \phi(t) \end{math}, we deduce from~\eqref{eqn:4-3}
		and~\eqref{eqn:10-1} that
		\begin{align*}
			\int_{B_{t}(X_{i}) \cap \{t < L \le 2t, \ \dist (X, Z) \ge cL\}}w_{e}^{2} L^{-j}h \dd X
			&\le C_{c} W_{i}^{2} t^{N - q - j},\\
			\int_{B_{Ct}(X_{i})}f_{0}^{2}D_{1}^{-q} \dd \mu
			&\ge c'' W_{i}^{2} t^{m - q}.
		\end{align*}
		The ratio of the first integral to the second is \begin{math} O_{c}(t^{1 - j}) \end{math}.
		Since the balls have bounded overlap at each~scale, summing
		over~\begin{math} t = 2^{k}U \end{math}, \begin{math} k \ge 0 \end{math}, gives the bound
		\begin{math} C_{c} U^{1 - j}E \end{math}. In the region
		\begin{math} L > \delta \rho \end{math}, we use \begin{math} h \le C_{c} L^{-q} \end{math}
		away from~\begin{math} Z \end{math} and the inequality~\begin{math} 2q + j > 5 \end{math}
		to bound the integral by
		\begin{align*}
			C_{c, \phi, \delta} \int W^{2} \rho^{-5} \dd X
			&\le C'_{c, \phi, \delta}s^{N - 5}
			\sum_{k \ge 0}(2^{-k(N - 5 + 2 \beta)} + 2^{-k(N + 5)})\\
			&\le C''_{c, \phi, \delta}s^{m - 4},
		\end{align*}
		since \begin{math} N - 5 + 2 \beta > 0 \end{math}.
		
		\step{A covering estimate}
		Write~\begin{math} d = D(z) \end{math} for~\begin{math} z \in S_{b} \end{math} and set
		\begin{math} M_{j} = 1 + (jd)^{-m}V_{z}(jd) \end{math}. Fix
		\begin{math} 0 < \eta < q - 2 \end{math}. For \begin{math} \alpha = q, 2q \end{math} and
		any locally bounded Borel function \begin{math} \psi \ge D_{1}^{-\alpha} \end{math},
		define
		\begin{equation*}
			P_{j}(\psi, \alpha) = d^{\alpha - m} \int_{B_{2jd}(z) \cap \{D_{1} \le jd\}}
			(D_{1}/d)^{\eta} \psi \dd \mu, \qquad j = 1, 2, \ldots.
		\end{equation*}
		If~\begin{math} d \ge 2 \end{math} and~\begin{math} M_{j} \end{math} is sufficiently
		large, \eqref{eqn:8-7} gives
		\begin{align*}
			P_{j}(\psi, \alpha) &\ge j^{\eta - \alpha} d^{-m}
			\mu(B_{2jd}(z) \cap \{D \le jd/\sqrt{M_{j}}\}) \ge c_{j} M_{j}.
		\end{align*}
		It follows that
		\begin{math} M_{1} \le j^{m}M_{j} \le C_{j}(1 + P_{j}(\psi, \alpha)) \end{math}.
		
		For dyadic \begin{math} t, K \ge 1 \end{math}, consider the region
		\begin{equation*}
			F_{t, K} = \{2 \le d \le \rho/(16j), \quad t \le d < 2t, \quad
			K \le P_{j}(\psi, \alpha) < 2K\}.
		\end{equation*}
		Choose a~maximal \begin{math} t \end{math}-separated family~\begin{math} z_{i} \end{math} in
		this region and put \begin{math} W_{i} = W(z_{i}) \phi(t) \end{math}. The first~estimate
		in~\eqref{eqn:8-6} applies for~\begin{math} d \ge d_{0} \end{math}
		provided~\begin{math} d_{0} \end{math} is sufficiently large.
		For~\begin{math} 2 \le d < d_{0} \end{math} the~same estimate follows from
		\begin{math} L \ge 1 \ge d/d_{0} \end{math}. Thus on~\begin{math} F_{t, K} \end{math} we have
		\begin{math} L^{-\alpha} \le C_{j}t^{-\alpha} \exp (C \sqrt{\log (2 + K)}) \le C'_{j}t^{-\alpha} \sqrt{K} \end{math}.
		The part of the surface with~\begin{math} D \ge t \end{math}
		inside~\begin{math} B_{t}(z_{i}) \end{math} has area
		at~most~\begin{math} Ct^{m} \end{math} by~\textbf{\cref{lem:6-1}}. Since
		\begin{math} \rho \asymp \rho(z_{i}) \end{math} throughout
		\begin{math} B_{4jt}(z_{i}) \end{math}, estimate~\eqref{eqn:10-1} gives
		\begin{align*}
			\int_{F_{t, K} \cap B_{t}(z_{i})} f_{0}^{2} L^{-\alpha} \dd \mu
			&\le C_{j} W_{i}^{2} t^{m - \alpha} \sqrt{K},\\
			\int_{B_{4jt}(z_{i}) \cap \{D_{1} \le 2jt\}}f_{0}^{2}(D_{1}/t)^{\eta} \psi \dd \mu
			&\ge c_{j} W_{i}^{2} t^{m - \alpha}K.
		\end{align*}
		We sum these estimates using the bounded overlap of the enlarged balls for
		fixed~\begin{math} j, t, K \end{math}. For the sum over scales we use
		\begin{math} \sum_{t \ge D_{1}/(2j)}(D_{1}/t)^{\eta} \le C_{j, \eta} \end{math}. Summing
		first in~\begin{math} i, t \end{math} and then over~\begin{math} K \ge K_{0} \end{math},
		we conclude that
		\begin{equation*}
			\int_{\{2 \le d \le \rho/(16j), \, P_{j}(\psi, \alpha) \ge K_{0}\}}
			f_{0}^{2} L^{-\alpha} \dd \mu
			\le C_{j} K_{0}^{-1/2} \int f_{0}^{2} \psi \dd \mu
		\end{equation*}
		for~every dyadic \begin{math} K_{0} \ge 1 \end{math} and
		every~\begin{math} \psi \end{math} for which the integral on the right is finite. Next
		consider the region \begin{math} d \ge \delta \rho \end{math}
		with~\begin{math} \delta > 0 \end{math} fixed. Given
		\begin{math} 0 < \xi < q - 2 \end{math}, choose~\begin{math} \nu > 0 \end{math}
		sufficiently small that \begin{math} q/(1 + \nu) > 2 + \xi \end{math}. Since
		\begin{math} D_{1} \le C_{\nu} L^{1 + \nu} \end{math}, we obtain
		\begin{equation*}
			L^{-\alpha} \le C_{\delta} \rho^{-(2 + \xi) \alpha/q}.
		\end{equation*}
		Now take \begin{math} \psi = D_{1}^{-\alpha} \end{math},
		\begin{math} j = K_{0} = 1 \end{math}, and~\begin{math} \delta = 1/16 \end{math}. In the
		remaining region, either~\begin{math} d < 2 \end{math} or
		\begin{math} P_{1}(\psi, \alpha) < 1 \end{math}. In the latter case,
		\begin{math} M_{1} \le C(1 + P_{1}) \le 2C \end{math}
		whenever~\begin{math} d \ge 2 \end{math}, and hence \begin{math} L \ge cD_{1} \end{math}
		by~\eqref{eqn:8-6}. Thus
		\begin{equation} \label{eqn:10-5}
			\int f_{0}^{2} L^{-\alpha} \dd \mu \le C \int f_{0}^{2}
			(D_{1}^{-\alpha} + \rho^{-(2 + \xi) \alpha/q}) \dd \mu .
		\end{equation}
		This estimate also holds for~\begin{math} \phi = 1 \end{math}. In~particular, setting
		\begin{math} \alpha = q \end{math} gives
		\begin{equation*}
			\int f_{0}^{2} L^{-q} \dd \mu \le C(E + J_{0}).
		\end{equation*}
		
		Let \begin{math} 0 \le e \le C L^{-q} \end{math} be a~measurable function that may depend
		on \begin{math} s, B_{0}, \phi \end{math}. Suppose
		that~\begin{math} d^{q} e \to 0 \end{math} along every sequence that is flat at the
		diameter in the sense of~\textbf{\cref{def:8-1}} and satisfies
		\begin{math} d, B_{0} \to \infty \end{math} and~\begin{math} d/\rho \to 0 \end{math}, even
		when the parameters vary. Given~\begin{math} \tau > 0 \end{math},
		set~\begin{math} \alpha = q \end{math} and
		\begin{math} \psi = D_{1}^{-q} + \lvert A \rvert^{2} \end{math}.
		For~each~\begin{math} j \end{math}, on the set
		\begin{math} \{2 \le d \le \rho/(16j)\} \end{math}, choose~\begin{math} B'_{j} \end{math}
		so large that
		\begin{equation} \label{eqn:10-6}
			P_{j}(\psi, q) \le B'_{j}, \qquad M_{j} \le B_{j} = C_{j}(1 + B'_{j})
		\end{equation}
		except on a~set where the integral of~\begin{math} f_{0}^{2}e \end{math} is at~most
		\begin{math} C_{j}(B'_{j})^{-1/2}E \le \tau 2^{-j}E/2 \end{math}. The constants are
		independent of \begin{math} s, B_{0}, \phi \end{math}.
		
		\subsection{Limiting planes and comparison of neighboring sheets}\label{subsec:10-2}
		We claim that there exists an integer~\begin{math} n \ge 2 \end{math} such~that, whenever
		\begin{math} d, B_{0} \ge n \end{math}, \begin{math} d \le \rho/(16n) \end{math}, and the
		preceding bounds hold for~every~\begin{math} j \le n \end{math}, we have
		\begin{math} e \le \tau D_{1}^{-q}/4 \end{math}. Otherwise, choose a counterexample
		for~each~\begin{math} n \end{math}. Translate~\begin{math} z \end{math} to the~origin and
		rotate its normal to~\begin{math} e_{N} \end{math}, retaining the original radial weight.
		For~each fixed~\begin{math} j \end{math}, the bounds hold eventually. In view of
		\begin{math} M_{j} \le B_{j} \end{math} and~\eqref{eqn:6-3}, both the total variation and
		the area are locally bounded after rescaling.
		
		On every fixed ball~\begin{math} B_{j} \end{math} in the rescaled variables, we deduce
		from~\eqref{eqn:10-6} that
		\begin{equation} \label{eqn:10-7}
			\begin{aligned}
				d^{2 - m} \int_{B_{jd}} \lvert A \rvert^{2} \dd \mu &\longrightarrow 0,\\
				d^{-m} \mu(B_{jd} \cap \{D_{1} < \delta d\}) &\le C_{j} \delta^{q - \eta}
				\qquad \textnormal{for all }0 < \delta < 1.
			\end{aligned}
		\end{equation}
		To prove the first assertion, take~\begin{math} J' > j \end{math} and
		apply~\eqref{eqn:10-6} on the part where the diameter is small. On the rest we use
		\begin{math} \lvert A \rvert \le 2 \sqrt{m}/D \end{math}
		for~\begin{math} D_{1} > J'd \end{math}. This gives
		\begin{align*}
			d^{2 - m} \int_{B_{jd}} \lvert A \rvert^{2} \dd \mu
			&\le d^{2 - m + \eta}
			\int_{B_{J'd} \cap \{D_{1} \le J'd\}}(D_{1}/d)^{\eta} \lvert A \rvert^{2} \dd \mu
			+ C d^{2 - m} \frac{\mu(B_{jd})}{(J'd)^{2}}\\
			&\le B'_{J'}d^{2 - q + \eta} + C_{j}/(J')^{2} .
		\end{align*}
		Let~\begin{math} d \to \infty \end{math} and then~\begin{math} J' \to \infty \end{math}.
		This proves the first assertion since \begin{math} 2 - q + \eta < 0 \end{math}. The second
		follows from the inequality
		\begin{math} (D_{1}/d)^{\eta} D_{1}^{-q} \ge d^{-q} \delta^{\eta - q} \end{math} wherever
		\begin{math} D_{1} < \delta d \end{math}.
		
		Write \begin{math} \Pi_{P} = \mathrm{Id} - \mathbf{n}(P) \otimes \mathbf{n}(P) \end{math}
		for the tangent projection. In the translated coordinates
		\begin{math} L(0) \le 1 + d \end{math}, and~\begin{math} L \end{math}
		is~\begin{math} 1 \end{math}-Lipschitz. By these bounds and the local area estimates, we
		may pass to a~subsequence such~that on compact sets
		\begin{equation*}
			d^{-m}(P \mapsto (P/d, \Pi_{P}))_\#\mu \rightharpoonup V, \qquad
			L(d \, \cdot)/d \longrightarrow \Lambda_{0} \quad \text{locally uniformly}.
		\end{equation*}
		Let \begin{math} \nu = \lVert V \rVert \end{math} be the weight measure of the limiting
		varifold. By~\textbf{\cref{subsec:8-1}}, \begin{math} \supp \nu \end{math} consists
		precisely of the limits of rescaled zeros, and
		\begin{math} \nu(B_{r}(x)) \ge \omega_{m} r^{m} \end{math}
		for~\begin{math} x \in \supp \nu \end{math} and~\begin{math} 0 < r < 1 \end{math}.
		
		Set \begin{math} K = \supp \nu \cap \{\Lambda_{0} = 0\} \end{math} and fix an
		integer~\begin{math} j \ge 2 \end{math}. For \begin{math} P \in S_{b} \cap B_{jd} \end{math},
		estimate~\eqref{eqn:6-8} with~\begin{math} R = 2jd \end{math} gives
		\begin{equation*}
			\M_{P}(jd) \le C \big(1 + (2jd)^{-m}V_{0}(2jd) \big) = CM_{2j} \le C_{j} .
		\end{equation*}
		Applying~\eqref{eqn:8-6} at radius \begin{math} r = \min \{D(P), d\} \end{math}
		when~\begin{math} r \end{math} is large and using~\begin{math} L \ge 1 \end{math} for
		bounded~\begin{math} r \end{math}, we obtain
		\begin{math} L(P) \ge c_{j} \min \{D_{1}(P), d\} \end{math}.
		Fix~\begin{math} 0 < 4 \delta < c_{j} \end{math}. By local uniform convergence,
		\begin{math} \Lambda_{0}(P/d) < 3 \delta \end{math} implies
		\begin{math} D_{1}(P) < 4 \delta d/c_{j} \end{math} for~all sufficiently
		large~\begin{math} d \end{math}. By the lower bound for open sets under weak
		convergence of measures and~\eqref{eqn:10-7}, we have
		\begin{equation*}
			\nu(B_{j} \cap \{\Lambda_{0} < 3 \delta \})
			\le \liminf_{d \to \infty}d^{-m} \mu(B_{jd} \cap \{D_{1} < 4 \delta d/c_{j}\})
			\le C_{j} \delta^{q - \eta}.
		\end{equation*}
		In~particular, \begin{math} \nu(K) = 0 \end{math}. Take a~maximal family
		of~\begin{math} n_{\delta} \end{math} disjoint balls of
		radius~\begin{math} \delta < 1 \end{math} centered in~\begin{math} K \cap B_{j - 1} \end{math}.
		Since~\begin{math} \Lambda_{0} \end{math} is~\begin{math} 1 \end{math}-Lipschitz, these
		balls lie in the open~set just considered. Doubling their radii gives a~cover
		of~\begin{math} K \cap B_{j - 1} \end{math}, and we have
		\begin{equation*}
			n_{\delta} \omega_{m} \delta^{m} \le C_{j} \delta^{q - \eta}, \qquad
			n_{\delta}(4 \delta)^{m - 1} \le C'_{j} \delta^{q - \eta - 1} \longrightarrow 0 .
		\end{equation*}
		Since~\begin{math} j \end{math} was arbitrary, \begin{math} \HH^{m - 1}(K) = 0 \end{math}.
		Near each~point of the support where \begin{math} \Lambda_{0} > 0 \end{math}, the
		approximating zeros satisfy~\begin{math} L \asymp d \end{math}
		and~\begin{math} h \ge 2b \end{math}. By isolation and the rescaled
		\begin{math} W^{3, k} \end{math} estimate in~\textbf{\cref{lem:7-1}}
		with~\begin{math} k > m \end{math}, these zeros form a~single
		graph~\begin{math} \Sigma_{d} \end{math} in rescaled coordinates. Passing to
		a~subsequence, we obtain local convergence in~\begin{math} C^{2} \end{math}. On each
		smaller disk,~\eqref{eqn:10-7} gives
		\begin{equation*}
			\int_{\Sigma_{d}} \lvert A_{\Sigma_{d}} \rvert^{2} \dd S
			= d^{2 - m} \int_{d\Sigma_{d}} \lvert A \rvert^{2} \dd \mu \longrightarrow 0 .
		\end{equation*}
		The limiting~graph is thus a~flat disk of multiplicity one. In~particular, we obtain such
		a~disk at the~origin, where \begin{math} M_{1} \le B_{1} \end{math} and~\eqref{eqn:8-6}
		imply \begin{math} \Lambda_{0}(0) > 0 \end{math}.
		
		Let~\begin{math} \Pi \end{math} be the~plane containing one such disk. Since
		\begin{math} \HH^{m - 1}(K) = 0 \end{math}, the complement
		\begin{math} \Pi \setminus K \end{math} is path connected. To see this, fix two~points in
		the complement and project \begin{math} K \cap \Pi \end{math} radially from each. Both
		centers lie outside~\begin{math} K \end{math}, so each image has
		zero~\begin{math} (m - 1) \end{math}-dimensional measure on the unit~sphere
		of~\begin{math} \Pi \end{math}. Integrating in polar coordinates, we see that for
		almost~every point of~\begin{math} \Pi \end{math}, both segments joining it to the chosen
		points are disjoint from~\begin{math} K \end{math}.
		
		The set of points where~\begin{math} \supp \nu \end{math} agrees locally
		with~\begin{math} \Pi \end{math} is open and closed in
		\begin{math} \Pi \setminus K \end{math}. To see that it is closed, let a~sequence of such
		points converge to a~point outside~\begin{math} K \end{math}. Near the limit the support
		is a~single flat disk, which must lie in~\begin{math} \Pi \end{math}. Thus
		\begin{math} \Pi \subset \supp \nu \end{math}, and~\begin{math} V \end{math} has
		multiplicity one on this plane since \begin{math} \nu(K) = \HH^{m}(K) = 0 \end{math}.
		
		Two nonparallel planes would intersect in an~\begin{math} (m - 1) \end{math}-plane
		contained in~\begin{math} K \end{math}, contrary to the Hausdorff measure estimate. Only
		finitely many planes meet \begin{math} B_{j} \end{math}, since each contributes at~least
		the area of a~unit disk in~\begin{math} B_{j + 1} \end{math}. These parallel planes
		account for~all of~\begin{math} V \end{math} because \begin{math} \nu(K) = 0 \end{math}.
		On a~compact set, cover the planes by finitely many balls whose doubles each meet only one
		plane. In these balls,~\textbf{\cref{subsec:8-3}} gives~\begin{math} D \ge c d \end{math}
		at the zeros and~\begin{math} C^{2} \end{math} convergence of a~single isolated graph over
		each plane. By~\textbf{\cref{lem:6-1}} we also have~\begin{math} h \ge 2b \end{math} on
		the graphs for~all large~\begin{math} d \end{math}. This is flatness at the diameter as
		defined in~\textbf{\cref{def:8-1}}.
		
		Since~\begin{math} d/\rho \to 0 \end{math} and \begin{math} B_{0} \to \infty \end{math},
		the assumed decay of the error along sequences flat at the diameter contradicts
		\begin{math} d^{q}e > (\tau/4)(d/D_{1})^{q} \end{math}. This proves the claim for~some
		integer~\begin{math} n \end{math}. On the region \begin{math} d \ge \rho/(16n) \end{math},
		comparing powers as~in~\eqref{eqn:10-5} gives
		\begin{math} e \le C_{n} \rho^{-2 - \xi} \end{math}. This region therefore contributes
		at~most \begin{math} C_{n} B_{0}^{-\xi}J_{0} \le (\tau/4)J_{0} \end{math} for
		large~\begin{math} B_{0} \end{math}. Summing over the exceptional sets and their
		complement gives, for~all sufficiently large~\begin{math} U, B_{0} \end{math},
		\begin{equation} \label{eqn:10-8}
			\int_{\{L > U\}}f_{0}^{2} e \dd \mu \le \tau(E + J_{0}).
		\end{equation}
		In this estimate \begin{math} L > U \ge n + 1 \end{math}
		ensures~\begin{math} d \ge n \end{math}, while the factor~\begin{math} 16n \end{math}
		allows both radial comparisons on every enlarged ball used in the finitely many tests.
		
		\step{Comparison of the test function on two neighboring sheets}
		We use~\textbf{\cref{lem:9-4}} with \begin{math} \epsilon = \lambda = 1/100 \end{math}
		and~\textbf{\cref{lem:9-1}} with~\begin{math} \epsilon/8 \end{math} in place
		of~\begin{math} \epsilon \end{math}. Let~\begin{math} T \end{math} be the map
		in~\textbf{\cref{lem:9-2}}. To distinguish the penalized radius
		from~\begin{math} d = D(z) \end{math}, we denote the radius in~\eqref{eqn:9-3}
		by~\begin{math} d_{\Gamma} \end{math} and the constant value
		of~\begin{math} \Gamma \end{math} near one by~\begin{math} G_{\Gamma} \end{math}. The
		minimum scale in this construction can be fixed independently
		of~\begin{math} \tau \end{math} and the cutoff parameters below. We choose it so large
		that \begin{math} d_{\Gamma} \ge 1 \end{math} above this scale and set
		\begin{math} d_{\Gamma} = 1 \end{math} below it. With these conventions we define
		\begin{equation*}
			f(z) = W(Tz) \phi(d_{\Gamma}(z)), \qquad S(U) = Z \cap \{L > U\}.
		\end{equation*}
		The displacement estimate~\eqref{eqn:9-2} gives
		\begin{math} \lvert Tz - z \rvert \le C L(z)^{2 - p} \end{math}, whence
		\begin{math} \rho(Tz)/\rho(z) = 1 + O(B_{0}^{1 - p}) \end{math}. To see that
		\begin{math} d_{\Gamma} \asymp D_{1} \end{math}, we use~\eqref{eqn:9-4} for
		large~\begin{math} L \end{math} and~\eqref{eqn:8-6} on bounded scales. The uniform
		comparison \begin{math} f \asymp f_{0} \end{math} now follows from~\eqref{eqn:10-1}. The
		constants in this comparison depend neither on~\begin{math} \tau \end{math} nor on the
		length of the interval where~\begin{math} \phi = 1 \end{math}. Write
		\begin{math} A_{f}, P_{f}, I_{f}, G_{f} \end{math} for the integrals
		over~\begin{math} S(U) \end{math} of
		\begin{math} f^{2} \lvert A \rvert^{2}, f^{2} \lvert H \rvert/D, f^{2} D^{-q}, \lvert \nabla_{S} f \rvert^{2} \end{math},
		respectively. The first three are finite by~\eqref{eqn:10-5}, in view of the estimate
		\begin{math} \lvert H \rvert/D \le CL^{-p}/D \le CL^{-q} \end{math}
		on~\begin{math} L > U \end{math}.
		
		Choose~\begin{math} c > 0 \end{math} so small that~\textbf{\cref{lem:7-1}} applies up~to
		normal height~\begin{math} 10cL(z) \end{math}. After fixing
		\begin{math} 0 < \eta < c/100 \end{math}, take~\begin{math} T_{b} \end{math} large~enough
		for the chart and radius estimates to hold on~\begin{math} S(T_{b}/8) \end{math}. From now
		on~\begin{math} \eta \end{math} denotes this cutoff parameter. The inner~tube consists of
		the points \begin{math} X = z + t \mathbf{n}(z) \end{math} with
		\begin{math} z \in S(T_{b}) \end{math} and
		\begin{math} \lvert t \rvert \le cL(z) \end{math}. Let~\begin{math} \chi \end{math} be
		a~smooth nonincreasing cutoff equal to~one on~\begin{math} [0, 1] \end{math} and zero
		on~\begin{math} [2, \infty) \end{math}. We define
		\begin{equation*}
			\mathfrak{m}(X, Y) = \chi \left(\frac{\lvert X - Y \rvert}{\eta \min (L(X), L(Y))} \right).
		\end{equation*}
		We verify the hypotheses of~\textbf{\cref{lem:7-3}} with~\begin{math} \ell = L \end{math}.
		By the Lipschitz continuity of the scale, the cutoff equals one whenever
		\begin{math} \lvert X - Y \rvert \le \eta L(X)/2 \end{math}. In the transition region, put
		\begin{math} \ell_{0} = \min (L(X), L(Y)) \end{math}. Then
		\begin{math} L(X) \le (1 + 2 \eta)\ell_{0} \end{math}, whence
		\begin{equation*}
			\lvert D_{Y} \mathfrak{m} \rvert \le \lVert \chi' \rVert_{\infty}
			\left(\frac{1}{\eta \ell_{0}} + \frac{\lvert X - Y \rvert}{\eta \ell_{0}^{2}} \right)
			\le C_{\eta}/L(X) \quad \textnormal{a.e.}
		\end{equation*}
		
		For \begin{math} X = z + t \mathbf{n}(z) \end{math} with~\begin{math} L(z) > T_{b}/2 \end{math} and
		\begin{math} \lvert t \rvert < 2cL(z) \end{math}, define
		\begin{equation*}
			\alpha(X) = \psi(L(z)/T_{b}) \chi(\lvert t \rvert/(cL(z))), \qquad
			\zeta(X) = w_{e}(X) + \alpha(X)(f(z) - w_{e}(X)),
		\end{equation*}
		where~\begin{math} \psi \end{math} is smooth, \begin{math} 0 \le \psi \le 1 \end{math},
		\begin{math} \psi = 0 \end{math} on~\begin{math} [0, 1/2] \end{math}
		and~\begin{math} \psi = 1 \end{math} on~\begin{math} [1, \infty) \end{math}. Outside this
		larger tube, set~\begin{math} \alpha = 0 \end{math} and~\begin{math} \zeta = w_{e} \end{math}.
		Thus \begin{math} \zeta(X) = f(z) \end{math} in the inner~tube.
		By~\textbf{\cref{lem:7-1,lem:9-3}}, the projection and~\begin{math} f \end{math} are
		locally Lipschitz. Since \begin{math} L(X) \asymp L(z) \end{math}, the feet of a~convergent
		sequence stay bounded and the gradient at these feet stays bounded away from~zero. The
		normal coordinates therefore extend across the boundary of the larger tube,
		where~\begin{math} \alpha \end{math} vanishes. It follows
		that~\begin{math} \zeta \end{math} is locally Lipschitz. In this
		tube~\begin{math} L \le 2 \rho \end{math} implies
		\begin{math} \rho(X) \asymp \rho(Tz) \end{math} and
		\begin{math} d_{\Gamma}(z) \ge c'L(X) \end{math}. By~\eqref{eqn:10-1},
		\begin{equation*}
			0 \le \zeta(X) \le Cw_{e}(X) \le CW(X).
		\end{equation*}
		Writing \begin{math} X = z + t \mathbf{n}(z) \end{math} and
		\begin{math} P(z) = \lvert H(z) \rvert/D(z) \end{math}, we use the rows in~\eqref{eqn:7-4}
		to define, for \begin{math} z \in S(T_{b}) \end{math},
		\begin{equation*}
			I(z) = \int_{-cL(z)}^{cL(z)}h(X)J_{z}(t)
			\left(\frac{U_{\mathfrak{m}}[\zeta](X)}{f(z)}
			-S_{\mathfrak{m}}(X) \right) \dd t .
		\end{equation*}
		The integral is measurable because the integrand is Borel in normal coordinates. The
		estimate for the signed row and the normal decay in~\textbf{\cref{lem:7-1}} yield
		\begin{math} I(z) \ge -C_{\eta, c}L(z)^{-q} \end{math}.
		
		Consider a~sequence flat at the diameter with~\begin{math} d/\rho \to 0 \end{math}. From
		any subsequence we can extract a~flat stack by~\textbf{\cref{lem:8-4}}. We work along this
		further subsequence. The radial weight ratios tend uniformly to~one on each fixed rescaled
		ball. On the central sheet \begin{math} d_{\Gamma}/d \to G_{\Gamma} \end{math}
		by~\textbf{\cref{lem:8-4,lem:9-3}}. A~nearest neighboring sheet has absolute height one in
		the rescaled variables. On each fixed rescaled disk in that sheet,
		\begin{math} D(y)/d \le 1 + o(1) \end{math} and \begin{math} L(y) \to \infty \end{math}
		uniformly. Hence \begin{math} d_{\Gamma}(y)/d \le G_{\Gamma} + o(1) \end{math},
		and~\eqref{eqn:10-1} gives the one-sided estimate
		\begin{equation*}
			\frac{f(y)}{f(z)} \ge (1 - o(1))
			\min \{1, (d_{\Gamma}(z)/d_{\Gamma}(y))^{3/2}\} \ge 1 - o(1).
		\end{equation*}
		On the central sheet the comparison holds in~both directions, so
		\begin{math} f(y)/f(z) \to 1 \end{math}. Over either disk, each fixed normal interval
		eventually lies in the inner~tube. For fixed~\begin{math} M \end{math}, on the normal
		interval \begin{math} \lvert t \rvert \le M \end{math} at the center we
		have~\begin{math} L(X)/d \to 1 \end{math} uniformly.
		Thus~\begin{math} \mathfrak{m} \end{math} equals one for
		\begin{math} \lvert X - Y \rvert \le \eta d/3 \end{math} and vanishes for
		\begin{math} \lvert X - Y \rvert \ge 3 \eta d \end{math},
		where~\begin{math} 3 \eta < 1 \end{math}. We also have
		\begin{math} d \lvert D_{Y} \mathfrak{m} \rvert \le C_{\eta} d/L(X) \le 2C_{\eta} \end{math}
		almost~everywhere. We can now apply~\textbf{\cref{lem:7-4}}
		to~\begin{math} \zeta \end{math}, normalizing by~\begin{math} f(z) \end{math}. For the
		phases defined in~\eqref{eqn:7-7}, the limits \eqref{eqn:7-8} and~\eqref{eqn:7-9} give
		\begin{equation*}
			\kappa d^{q} P(z) \to (J/p) \lvert X_{+} - X_{-} \rvert, \qquad
			\liminf d^{q} I(z) \ge J(1 + Y_{+} + Y_{-}).
		\end{equation*}
		To prove the lower~bound in the second limit, first restrict
		to~\begin{math} \lvert t \rvert \le M \end{math}. Here
		\begin{math} \zeta(X) = f(z) \end{math}, so the normalized integrand in~\eqref{eqn:7-9}
		coincides with the integrand defining~\begin{math} I(z) \end{math}. For
		larger~\begin{math} \lvert t \rvert \end{math} we may drop the nonnegative unsigned term.
		By~\textbf{\cref{lem:7-3,lem:7-1}}, the loss from the signed term, multiplied
		by~\begin{math} d^{q} \end{math}, is at~most
		\begin{equation*}
			C(d/L(z))^{q} \int_{\lvert t \rvert > M}(1 + \lvert t \rvert)^{-q} \dd t = O(M^{1 - q}).
		\end{equation*}
		We now let~\begin{math} M \to \infty \end{math} and use
		\begin{math} (J/2) \int_{\R} \layer' = J \end{math}.
		Since~\begin{math} F_{\pm} = 0 \end{math} on~\begin{math} (0, 1) \end{math} and
		\begin{math} 2p - q/t \ge p - 1 > 0 \end{math} for~\begin{math} t \ge 1 \end{math}, the
		definitions in~\eqref{eqn:7-7} give
		\begin{equation*}
			2X_{\pm} - Y_{\pm}
			= \int_{1}^{\infty} F_{\pm}(t)(2p - q/t)t^{-1 - p} \dd t
			\le \int_{1}^{\infty} (2p - q/t)t^{-1 - p} \dd t = 1 .
		\end{equation*}
		Hence
		\begin{equation*}
			1 + Y_{+} + Y_{-} \ge \max \{1, 2 \lvert X_{+} - X_{-} \rvert \}
			\ge \lambda + (1 - \lambda)2 \lvert X_{+} - X_{-} \rvert.
		\end{equation*}
		We have proved that
		\begin{math} e = [(1 - \lambda)2p \kappa P + \lambda J D^{-q} - I]_{+} \end{math}
		satisfies~\begin{math} d^{q} e \to 0 \end{math} along the further subsequence, hence along
		the original sequence. In~general \begin{math} e \le C L^{-q} \end{math} by the
		lower~bound for~\begin{math} I \end{math} and the estimate
		\begin{math} P \le CL^{-p}/D \end{math}. Extend~\begin{math} e \end{math} by~zero
		on~\begin{math} L \le T_{b} \end{math}. Since \begin{math} f \asymp f_{0} \end{math},
		applying~\eqref{eqn:10-8} with the tolerance divided by the fixed comparison factor yields
		\begin{equation} \label{eqn:10-9}
			\int_{S(U)}f^{2} I \dd S \ge
			(1 - \lambda)2p \kappa P_{f} + \lambda J I_{f} - \tau(E + J_{0}).
		\end{equation}
		
		\subsection{Integration of the mean curvature terms}\label{subsec:10-3}
		We estimate the two endpoint contributions to the integral
		of~\begin{math} \mathcal{R} \end{math} in~\eqref{eqn:9-8} over the image
		of~\begin{math} S(V_{*}) \end{math} under \begin{math} T \end{math},
		taking~\begin{math} V_{*} \ge U \end{math} sufficiently large. The surface Jacobian
		\begin{math} J_{T} \end{math} of~\begin{math} T \end{math} satisfies, by~\eqref{eqn:9-2},
		\begin{math} J_{T} = 1 + O(L^{1 - p}) \end{math}. At the source we must estimate the error
		\begin{equation*}
			e = \left(J_{T} \, \frac{G_{\Gamma} \lvert \widetilde{H}(Tz) \rvert}{d_{\Gamma}(z)}
			-P(z) \right)_{+} \le C L^{-q}.
		\end{equation*}
		Along sequences that are flat at the diameter, \begin{math} T \end{math} is locally the
		identity, \begin{math} L/d \to 1 \end{math}, and
		\begin{math} d_{\Gamma}/d \to G_{\Gamma} \end{math}, so
		\begin{math} d^{q} e \to 0 \end{math}. We extend the error by~zero on bounded scales.
		Estimate~\eqref{eqn:10-8} then bounds the contribution from the source by
		\begin{math} P_{f} + (\tau/3)(E + J_{0}) \end{math}, with the tolerance adjusted to
		account for~\begin{math} f/f_{0} \end{math}.
		
		Every active plateau chord from~\begin{math} Tz \end{math} has length
		\begin{math} \ell = d_{\Gamma}(z)/G_{\Gamma} \end{math}. If
		\begin{math} \ell \ge \delta \rho(Tz) \end{math}, then~\textbf{\cref{lem:9-4}} gives
		\begin{equation*}
			\ell^{-1} \sup_{y}(H_{M_{y}}(y))_{+}
			\le C \ell^{-2 - \gamma} \le C_{\delta} B_{0}^{-\gamma} \rho(z)^{-2}.
		\end{equation*}
		The contribution of all such long chords is therefore bounded by
		\begin{math} C_{\delta} B_{0}^{-\gamma}J_{0} \end{math}. Suppose instead that
		\begin{math} \ell < \delta \rho(Tz) \end{math}. Every target~\begin{math} y \end{math}
		then lies in~\begin{math} S_{b} \end{math} for large~\begin{math} V_{*} \end{math} and
		satisfies, uniformly as \begin{math} V_{*} \to \infty \end{math},
		\begin{equation*}
			\lvert Ty - y \rvert = o(\ell), \quad D(y) \le (1 + o(1))\ell, \quad
			d_{\Gamma}(y) \le (1 + o(1))d_{\Gamma}(z).
		\end{equation*}
		The bound on the diameter follows from~\textbf{\cref{lem:9-4}}. As
		\begin{math} L(y) \le 1 + D(y) \end{math}, the displacement estimate~\eqref{eqn:9-2} gives
		the bound \begin{math} C(1 + \ell)^{2 - p} \end{math}. For the comparison of radii it
		suffices to consider subsequences on which either \begin{math} L(y) \to \infty \end{math}
		or the scale remains bounded. In the former case we use~\eqref{eqn:9-4} together with
		\begin{math} G_{\Gamma} \ell = d_{\Gamma}(z) \end{math}. If~\begin{math} L(y) \end{math}
		is bounded, \eqref{eqn:8-6} bounds~\begin{math} d_{\Gamma}(y) \end{math} while
		\begin{math} \ell \to \infty \end{math}. We also have
		\begin{math} \lvert \rho(Ty) - \rho(Tz) \rvert \le (1 + o(1))\ell \end{math}, so
		\eqref{eqn:10-1} yields
		\begin{equation*}
			\frac{f(z)^{2}}{f(y)^{2}}
			\le (1 - 2 \delta)^{-2N}(1 + o(1)).
		\end{equation*}
		We first choose~\begin{math} \delta \end{math} small, then~\begin{math} V_{*} \end{math}
		large, so~that this ratio is at~most \begin{math} 1 + \epsilon/10 \end{math}. To bound the
		positive~part of the supremum, we sum over the targets \begin{math} y \end{math}
		with~\begin{math} H_{M_{y}} > 0 \end{math}. By~\textbf{\cref{lem:9-5}}, the integral of
		this sum over the images of the sources is bounded by the integral
		in~\begin{math} y \end{math} of
		\begin{equation*}
			f(z)^{2} \frac{H_{M_{y}}(y)}{\ell} \, J_{\mathrm{inc}}(y),
		\end{equation*}
		where~\begin{math} Tz \end{math} is the unique source associated with this target.
		On~\begin{math} L(y) > U \end{math} the integrand is at~most
		\begin{equation*}
			f(y)^{2}P(y) \, \frac{f(z)^{2}}{f(y)^{2}}
			\frac{D(y)}{\ell} \, J_{\mathrm{inc}}(y)
			\le (1 + \epsilon) f(y)^{2}P(y).
		\end{equation*}
		Indeed, \begin{math} H_{M_{y}}(y) = \lvert H(y) \rvert \end{math} for positive incidences
		because \begin{math} M_{y} = \pm \mathbf{n}(y) \end{math}. The product of the last three
		factors is at~most
		\begin{math} (1 + \epsilon/10)^{3}/(1 - \epsilon/8) < 1 + \epsilon \end{math}
		by~\eqref{eqn:9-9}, after increasing \begin{math} V_{*} \end{math} if~necessary.
		For~\begin{math} L(y) \le U \end{math} we use the boundedness of the mean~curvature
		on~\begin{math} S_{b} \end{math} and the estimates \begin{math} \ell \ge cV_{*} \end{math}
		and \begin{math} f(y) \le C W(y) \end{math}. By~\eqref{eqn:10-3} the contribution is
		at~most~\begin{math} C_{U}E/V_{*} \end{math}. The two errors can thus be made small by
		increasing first \begin{math} V_{*} \end{math} and then~\begin{math} B_{0} \end{math}.
		
		For \begin{math} v = \log (d_{\Gamma} \circ T^{-1}) \end{math}, the differential
		inequality~\eqref{eqn:9-7} on large scales reads
		\begin{math} \Delta_{\widetilde{S}}v \le Q \end{math} with
		\begin{math} Q(Tz) = (1 + \epsilon) \lvert A(z) \rvert^{2} + \mathcal{R}(z) \end{math}. We
		choose~\begin{math} B \end{math} large~enough that \begin{math} d_{\Gamma} > B \end{math}
		implies~\begin{math} L > V_{*} \end{math}. Using the Jacobian bound
		\begin{math} (1 + \epsilon)J_{T} \le 1 + 2 \epsilon \end{math} and adding the
		contributions from the two endpoints, we find
		\begin{equation} \label{eqn:10-10}
			\int_{\{v > \log B\}} (f \circ T^{-1})^{2} Q \dd \widetilde{S}
			\le (1 + 2 \epsilon) A_{f} + (2 + \epsilon) P_{f} + \tau(E + J_{0}).
		\end{equation}
		
		\step{The second moment of the local kernel and passage to the limit}
		We first show that the local kernel with cutoff~\begin{math} \mathfrak{m} \end{math}
		satisfies the uniform second~moment bound
		\begin{equation} \label{eqn:10-11}
			\sup_{X} \int \mathfrak{m}(X, Y) K(X - Y) \lvert X - Y \rvert^{2} h(Y) \dd Y \le C .
		\end{equation}
		Indeed, for \begin{math} 1 \le r \le 2 \eta L(X) \end{math}, the Lipschitz bound
		on~\begin{math} L \end{math} gives \begin{math} D(P) \ge L(X) - 2r - 1 \end{math} on
		\begin{math} Z \cap B_{2r}(X) \end{math}. For sufficiently
		large~\begin{math} r \end{math}, this lower~bound is at~least~\begin{math} r \end{math}
		because \begin{math} \eta \end{math} is small. By~\textbf{\cref{lem:6-1}}
		and~\eqref{eqn:6-3},
		\begin{equation*}
			\mu(B_{2r}(X)) \le C(r^{m} + r^{N}/r), \qquad V_{X}(r) \le Cr^{m} .
		\end{equation*}
		For bounded~\begin{math} r \ge 1 \end{math} the uniform bound on~\begin{math} h \end{math}
		suffices. Integrating in polar coordinates
		on~\begin{math} \lvert X - Y \rvert \le 1 \end{math} and summing over dyadic shells of
		outer radii \begin{math} r = 2^{-j}2 \eta L(X) \ge 1 \end{math} on the complement, we
		obtain the bound
		\begin{equation*}
			C \int_{0}^{1} t^{1 - p} \dd t + C \sum_{r} r^{-N - p + 2}r^{m}
			\le \frac{C}{2 - p} + \frac{C}{1 - 2^{1 - p}}.
		\end{equation*}
		
		Suppose that \begin{math} \mathfrak{m}(X, Y) > 0 \end{math},
		\begin{math} X = P + t \mathbf{n}(P) \end{math} with~\begin{math} l = L(P) \end{math}
		sufficiently large, and~\begin{math} \lvert t \rvert \le 2cl \end{math}.
		For~each~\begin{math} X' \in [X, Y] \end{math}, a~nearest zero~\begin{math} P' \end{math}
		satisfies
		\begin{align*}
			\lvert X' - P' \rvert \le \lvert X' - P \rvert &\le (2c + 2 \eta(1 + 2c))l,\\
			L(P') \ge l - \lvert P' - P \rvert &\ge l - 2 \lvert X' - P \rvert \ge (1 - 5c)l.
		\end{align*}
		In~particular, \begin{math} \lvert X' - P' \rvert \le 3cL(P') \end{math} because
		\begin{math} \eta < c/100 \end{math} and~\begin{math} c \end{math} is small. It follows
		from~\textbf{\cref{lem:7-1}} that the nearest zero~\begin{math} P' \end{math} is regular
		and unique. At normal height~\begin{math} t' \end{math} the derivative of the projection
		has norm bounded by
		\begin{math} \lVert (\mathrm{Id} + t'A(P'))^{-1} \rVert_{\mathrm{op}} \le 2 \end{math}.
		
		To extend \eqref{eqn:7-6} to nonnegative locally Lipschitz
		functions~\begin{math} \zeta \le CW \end{math}, we apply it first to
		\begin{math} \chi_{n} \zeta \end{math} with
		\begin{math} \chi_{n}(X) = \chi(\rho(X)/n) \end{math}. Since
		\begin{math} \int hW^{2} \dd X < \infty \end{math} and
		\begin{math} \lvert S_{\mathfrak{m}} \rvert \le C_{\eta} L^{-q} \end{math}, we may apply
		Fatou's lemma to the nonnegative terms and dominated convergence to the signed term and
		to~\eqref{eqn:10-2}. If the difference integral is finite, write
		\begin{math} \dd \nu = \mathfrak{m} K h(X)h(Y) \dd X \dd Y \end{math} and
		\begin{math} \delta f = f(X) - f(Y) \end{math}. Then~\eqref{eqn:10-11} gives
		\begin{align*}
			\lVert \delta(\chi_{n} \zeta) - \delta \zeta \rVert_{L^{2}(\nu)}
			&\le \lVert (1 - \chi_{n}(X)) \delta \zeta \rVert_{L^{2}(\nu)}
			+ \lVert \zeta(Y) \delta \chi_{n} \rVert_{L^{2}(\nu)}\\
			&\le o(1) + C n^{-1} \Big(\int h \zeta^{2} \dd X \Big)^{1/2} \to 0 .
		\end{align*}
		
		\subsection{The difference integral and the choice of weights}\label{subsec:10-4}
		On any fixed region \begin{math} L \le K_{0} \end{math}, we
		take~\begin{math} \phi = 1 \end{math} over the entire range of arguments, including the
		values of~\begin{math} d_{\Gamma} \end{math} at the feet where the cutoff is active. These
		values are bounded in terms of~\begin{math} K_{0} \end{math}. The bound on the derivative
		of the projection and the estimate
		\begin{math} \lvert Tz - X \rvert \le C_{K_{0}} \end{math} give
		\begin{equation*}
			\lvert \zeta - W \rvert + \lvert D \zeta \rvert \le C_{K_{0}} W/B_{0} \quad \textnormal{a.e.}
		\end{equation*}
		Differentiating~\begin{math} \alpha \end{math} gives no larger error, since
		\begin{math} \lvert \log (\rho(Tz)/\rho(X)) \rvert \le C_{K_{0}}/B_{0} \end{math} controls
		the factor \begin{math} f(z) - w_{e}(X) \end{math}. Consider a~pair with
		\begin{math} \mathfrak{m} > 0 \end{math}. If the smaller scale is
		at~most~\begin{math} 4U \end{math}, then~\begin{math} L \le 10U \end{math} throughout the
		segment joining the two~points. Taking~\begin{math} K_{0} \ge 12U \end{math} and
		mollifying locally, we obtain the bound
		\begin{math} C_{U} W(X) \lvert X - Y \rvert/B_{0} \end{math} for the difference between the
		endpoint values of the test~function. By~\eqref{eqn:10-11} and~\eqref{eqn:10-3}, the
		contribution of all such pairs to the difference integral is at~most
		\begin{math} C_{U} B_{0}^{-2}E \end{math}.
		
		Suppose now that both scales exceed~\begin{math} 4U \end{math}. If either endpoint lies in
		the enlarged tube, the projection estimate gives normal coordinates along the entire
		segment. At each~point of the segment the scale at the foot
		exceeds~\begin{math} 2U \end{math}, and the normal height is
		at~most~\begin{math} 3c \end{math} times that scale. Denote the feet of the two endpoints
		by~\begin{math} z, z' \end{math}. The derivative bound for the projection gives
		\begin{math} \lvert \alpha(X) - \alpha(Y) \rvert \le C_{c} \lvert X - Y \rvert/L(X) \end{math}.
		To isolate the difference along the surface, we write
		\begin{align*}
			\zeta(X) - \zeta(Y) &= \alpha(X)(f(z) - f(z')) + \mathscr{E}(X, Y),\\
			\mathscr{E}(X, Y) &= (1 - \alpha(X))(w_{e}(X) - w_{e}(Y))\\
			& \quad +(\alpha(X) - \alpha(Y))(f(z') - w_{e}(Y)).
		\end{align*}
		When both~points lie outside the enlarged tube, the remainder is just the difference of
		the values of~\begin{math} w_{e} \end{math}. Using
		\begin{math} \lvert D \log w_{e} \rvert \le N/\rho + 3/(2L) \end{math} and, where
		applicable, \begin{math} f(z') \le C w_{e}(X) \end{math}, we estimate the absolute value
		of the remainder in~both cases by
		\begin{equation*}
			C_{c} w_{e}(X) \lvert X - Y \rvert L(X)^{-1}
			\mathbf{1}_{\{\dist (X, Z) \ge cL(X)/3\}}.
		\end{equation*}
		Indeed, if \begin{math} \dist (X, Z) < cL(X)/3 \end{math}, then the choice
		\begin{math} \eta < c/100 \end{math} places both endpoints in the inner~tube, where the
		cutoff equals one. By~\eqref{eqn:10-11} and~\eqref{eqn:10-4}
		with~\begin{math} j = 2 \end{math}, the integral of the squared remainder is at~most
		\begin{math} C_{c} U^{-1}E + C_{c, \phi}s^{m - 4} \end{math}. For the difference along the
		surface we apply~\eqref{eqn:7-2} with~\begin{math} T = 2U \end{math} and chart
		factor~\begin{math} 3c \end{math}. The resulting gradient integral
		equals~\begin{math} G_{f} \end{math} because \begin{math} U_{T/2}^{S} = S(U) \end{math}
		and~\begin{math} f \end{math} is locally Lipschitz there.
		
		Given~\begin{math} \delta' > 0 \end{math}, choose the tolerance
		\begin{math} \eta' > 0 \end{math} in this estimate and the
		constant~\begin{math} a > 0 \end{math} in the inequality
		\begin{math} (x + y)^{2} \le (1 + a)x^{2} + (1 + 1/a)y^{2} \end{math} so~that
		\begin{math} (1 + a)(\kappa + \eta') \le \kappa + \delta' \end{math}. We then
		take~\begin{math} c, \eta \end{math} small, then~\begin{math} T_{b}, U \end{math} large
		and finally~\begin{math} B_{0} \end{math} large. Including the
		factor~\begin{math} 1/2 \end{math}, we bound the full difference integral by
		\begin{equation*}
			(\kappa + \delta')G_{f} + \delta'E + C_{c, \phi, \delta'}s^{m - 4}.
		\end{equation*}
		
		\step{The contribution from bounded scales}
		On the left of~\eqref{eqn:7-6} we first restrict \begin{math} X \end{math} to the inner
		normal intervals over~\begin{math} S(U) \end{math}. To estimate
		\begin{math} C_{\mathfrak{m}} \end{math} from below we retain the fixed ranges
		of~\eqref{eqn:7-3}, which lie in these intervals with
		\begin{math} \mathfrak{m} = 1 \end{math} for~all sufficiently
		large~\begin{math} U \end{math}. Their contribution is at~least
		\begin{math} (\kappa - \delta')A_{f} - \delta'E \end{math}, because
		\begin{math} 4 - 2 \theta > q \end{math} and~\eqref{eqn:8-6} imply
		\begin{math} L^{-4 + 2 \theta} = o(D^{-q}) \end{math}.
		Since~\begin{math} \zeta(X) = f(z) \end{math} on these intervals, the other two~terms
		integrate to \begin{math} \int_{S(U)}f^{2} I \dd S \end{math}. We apply~\eqref{eqn:10-9} with
		tolerance \begin{math} \delta' \end{math}.
		
		Every remaining point~\begin{math} X \end{math} with~\begin{math} L(X) > 2U \end{math}
		satisfies \begin{math} \dist (X, Z) \ge (c/2)L(X) \end{math}. Otherwise a~nearest zero
		would satisfy~\begin{math} L(z) > U \end{math} and the normal segment from this zero to
		the point would lie in the inner~tube. At these points~\begin{math} X \end{math} the loss
		from the signed term is bounded by
		\begin{math} C_{c, \eta} U^{1 - q}E + C_{c, \eta, \phi}s^{m - 4} \end{math} in view
		of~\textbf{\cref{lem:7-3}} and~\eqref{eqn:10-4} with~\begin{math} j = q \end{math}.
		
		We are left with the set~\begin{math} \mathcal{O} \end{math} of points satisfying
		\begin{math} L(X) \le 2U \end{math} outside the inner intervals
		over~\begin{math} S(U) \end{math}. Choose~\begin{math} H_{0} \end{math} large compared
		with~\begin{math} U \end{math}, and abbreviate
		\begin{math} \zeta_{X} = \zeta(X) \end{math} and~\begin{math} h_{X} = h(X) \end{math},
		with the~same convention at~\begin{math} Y \end{math}. For
		\begin{math} \lvert X - Y \rvert \le H_{0} \end{math}, adding the three terms in the
		integrand on the left of~\eqref{eqn:7-6} gives
		\begin{equation*}
			\zeta_{X}^{2} \dd \A(X, Y)
			+(1 - \mathfrak{m})K(X - Y)h_{X}h_{Y}\zeta_{X}(\zeta_{Y} - \zeta_{X}) \dd X \dd Y .
		\end{equation*}
		The second integral has absolute value at~most
		\begin{math} C_{U, H_{0}, \eta} E/B_{0} \end{math} by the estimate on bounded scales with
		\begin{math} K_{0} > 2U + H_{0} + 2 \end{math}, together with~\eqref{eqn:10-3} and the
		identity \begin{math} 1 - \mathfrak{m} = 0 \end{math} for
		\begin{math} \lvert X - Y \rvert < \eta \end{math}. Beyond
		distance~\begin{math} H_{0} \end{math}, we have \begin{math} \mathfrak{m} = 0 \end{math}
		and can discard the nonnegative unsigned term. For the signed term we
		use~\begin{math} \lvert Du \rvert \le C \end{math} to obtain
		\begin{equation*}
			\int_{\lvert X - Y \rvert > H_{0}} K(X - Y) \lvert Du(Y) \rvert \dd Y
			\le C \int_{H_{0}}^{\infty} r^{-1 - p} \dd r = C'H_{0}^{-p}.
		\end{equation*}
		On~\begin{math} \mathcal{O} \end{math} the signed term therefore contributes a~loss of
		at~most \begin{math} C_{U} H_{0}^{-p} E \end{math}.
		
		For~\begin{math} P \in S_{b} \end{math} with~\begin{math} D(P) < T_{*} \end{math} we
		have~\begin{math} L(P) \le 1 + T_{*} \end{math}. Hence~\textbf{\cref{cor:8-1}} gives constants
		\begin{math} r_{0}, a_{0} > 0 \end{math}, independent of~\begin{math} U \end{math}, such~that
		\begin{math} \A(B_{r_{0}}(P)^{2}) \ge a_{0} \end{math} for~all such points.
		Choose~\begin{math} U \end{math} so large that \begin{math} 1 + T_{*} + r_{0} < (1 - c)U \end{math}.
		This ensures that \begin{math} B_{r_{0}}(P) \subset \mathcal{O} \end{math}, since the excluded
		normal intervals all lie in~\begin{math} \{L > (1 - c)U\} \end{math}.
		For~\begin{math} H_{0} > 2r_{0} \end{math}, the curvature bound on~\begin{math} S_{b} \end{math}
		and~\begin{math} f_{0} \le W \end{math} give
		\begin{align*}
			\int_{\{D < T_{*}\}}f_{0}^{2}(\lvert A \rvert^{2} + D_{1}^{-q}) \dd \mu
			&\le C \int_{\{D < T_{*}\}}W(P)^{2} \A(B_{r_{0}}(P)^{2}) \dd \mu(P)\\
			&\le C'\int_{\{X \in \mathcal{O}, \, \lvert X - Y \rvert \le H_{0}\}}
			W(X)^{2} \dd \A(X, Y).
		\end{align*}
		For the second~inequality, fix~\begin{math} X, Y \end{math}. Every
		center~\begin{math} P \end{math} whose ball contains both~points lies
		in~\begin{math} B_{r_{0}}(X) \end{math}. On this ball
		\begin{math} W(P) \asymp W(X) \end{math} by~\eqref{eqn:10-1}, and
		\begin{math} \mu(B_{r_{0}}(X)) \le C_{r_{0}} \end{math}. On~\begin{math} \mathcal{O} \end{math}
		the estimate for bounded scales gives \begin{math} \zeta_{X} \ge W(X)/2 \end{math}.
		
		When~\begin{math} D \ge T_{*} \end{math} and~\begin{math} L \le U \end{math}, consider the
		normal intervals \begin{math} \lvert t \rvert \le M_{*} \end{math}
		in~\textbf{\cref{lem:8-3}}. By uniqueness of the foot, these intervals are disjoint from
		those over~\begin{math} S(U) \end{math}. On each of them
		\begin{math} X \in \mathcal{O} \end{math} since \begin{math} U + M_{*} \le 2U \end{math}.
		As~\begin{math} D \le C_{U} \end{math} here, we take
		\begin{math} H_{0} > C_{*}C_{U} + M_{*} \end{math}. Using
		\begin{math} W(X) \asymp W(z) \ge f_{0}(z) \end{math} and~\eqref{eqn:8-8} in the injective
		change to normal coordinates, we obtain
		\begin{equation*}
			\int_{\{D \ge T_{*}, \, L \le U\}} f_{0}^{2}(\lvert A \rvert^{2} + D_{1}^{-q}) \dd \mu
			\le C \int_{\{X \in \mathcal{O}, \, \lvert X - Y \rvert \le H_{0}\}}W(X)^{2} \dd \A(X, Y).
		\end{equation*}
		The constant is independent of~\begin{math} U \end{math}. We average the two lower~bounds
		and write
		\begin{equation*}
			E_{\le U} =
			\int_{\{L \le U\}}f_{0}^{2}(\lvert A \rvert^{2} + D_{1}^{-q}) \dd \mu .
		\end{equation*}
		We divide by~\begin{math} \kappa \end{math} and apply~\eqref{eqn:10-2}. Provided that the
		auxiliary constants are sufficiently small compared with
		\begin{math} \tau \min (1, \kappa) \end{math}, we obtain
		\begin{align}
			&c_{\mathrm{res}}E_{\le U} + (1 - \tau)A_{f} +
			(1 - \lambda)2pP_{f} + \lambda(J/\kappa)I_{f} \notag\\
			& \qquad \le (1 + \tau)G_{f} + \tau(E + J_{0}) + C_{u, B_{0}, \phi, \tau}s^{m - 4}.
			\label{eqn:10-12}
		\end{align}
		We fixed~\begin{math} T_{*} \end{math} and the radii in~\textbf{\cref{cor:8-1}} before
		choosing~\begin{math} \tau \end{math}, so the constant
		\begin{math} c_{\mathrm{res}} > 0 \end{math} is independent of~\begin{math} \tau \end{math}.
		Once the small constants are fixed, we choose \begin{math} c, \eta, T_{b} \end{math} and
		then~\begin{math} U, H_{0} \end{math}. Finally, we take the interval on
		which~\begin{math} \phi = 1 \end{math} sufficiently long and then
		increase~\begin{math} B_{0} \end{math}. For this estimate we require
		\begin{math} \phi(t)^{2} \le C_\phi t^{-q} \end{math} as~in~\eqref{eqn:10-4}. Only the
		additive error may depend on~\begin{math} C_\phi \end{math}. At this stage we still allow
		\begin{math} G_{f} = +\infty \end{math}.
		
		\step{Choice of the function~\(\phi\)}
		In~\eqref{eqn:10-10}, choose~\begin{math} B \end{math} large~enough to include the
		preceding interval on which~\begin{math} \phi = 1 \end{math}. Set
		\begin{math} t_{0} = \log (2B) \end{math}. For \begin{math} 0 < \beta_{0} < q/2 \end{math}
		and~\begin{math} t_{1} > t_{0} \end{math}, define
		\begin{math} F(t) = \phi(e^{t}) \end{math} by
		\begin{align*}
			- \log F(t) =
			\begin{cases}
				0, &0 \le t \le t_{0},\\
				\beta_{0}(t - t_{0}), &t_{0} < t \le t_{1},\\
				\beta_{0}(t_{1} - t_{0}) + (q/2)(t - t_{1}), &t > t_{1}.
			\end{cases}
		\end{align*}
		Then \begin{math} \phi(t)^{2} \asymp_\phi t^{-q} \end{math}
		for~all~\begin{math} t \ge 1 \end{math}. The bound
		\begin{math} 0 \le -F' \le (q/2)F \end{math} gives
		\begin{align*}
			M(t) &= \int_{t}^{\infty} \lvert F'(a) \rvert^{2} \dd a
			\le \frac{q}{2} \int_{t}^{\infty} - F(a)F'(a) \dd a
			= \frac{q}{4} F(t)^{2} ,\\
			M(t_{0}) &= \int_{0}^{t_{1} - t_{0}} \beta_{0}^{2} e^{-2 \beta_{0} a} \dd a
			+ \frac{q}{4} F(t_{1})^{2}\\
			&= \frac{\beta_{0}}{2} +
			\left(\frac{q}{4} - \frac{\beta_{0}}{2} \right)e^{-2 \beta_{0}(t_{1} - t_{0})} .
		\end{align*}
		Set \begin{math} \eta_{n} = W \chi(\rho/n) \end{math} and
		let~\begin{math} \chi_{B} \end{math} increase smoothly from~zero to~one on
		\begin{math} [\log B, t_{0}] \end{math}. We test
		\begin{math} \Delta_{\widetilde{S}}v \le Q \end{math} with
		\begin{math} \eta_{n}^{2} \chi_{B}(v)M(v) \end{math}. By the closedness of the high
		superlevel sets in~\textbf{\cref{lem:9-3}}, this test is Lipschitz and compactly
		supported. Local boundedness of~\begin{math} Q, \nabla v \end{math} justifies smoothing in
		charts. We integrate with respect to area on the image surface. Since
		\begin{math} M' = - \lvert F' \rvert^{2} \end{math} away
		from~\begin{math} t_{0}, t_{1} \end{math} and~\begin{math} \nabla v = 0 \end{math}
		almost~everywhere on \begin{math} \{v = t_{0}\} \cup \{v = t_{1}\} \end{math}, the
		Lipschitz chain rule gives
		\begin{align*}
			\int_{v > t_{0}} \eta_{n}^{2} \lvert \nabla F(v) \rvert^{2}
			&\le \int \eta_{n}^{2} \chi_{B} M Q + \int \eta_{n}^{2} \chi_{B}'M \lvert \nabla v \rvert^{2}
			+2 \int \eta_{n} \chi_{B} M \nabla \eta_{n} \cdot \nabla v\\
			&\le \frac{q}{4} \int_{v > \log B}(f \circ T^{-1})^{2}Q + C_{B} M(t_{0})E\\
			& \quad +2 \int_{v > t_{0}} \eta_{n} M(v) \lvert \nabla \eta_{n} \rvert \lvert \nabla v \rvert.
		\end{align*}
		For the second~inequality, note first that
		\begin{math} \lvert \nabla \eta_{n} \rvert \le C_{N} W/\rho \end{math}. In the band
		\begin{math} \log B < v \le t_{0} \end{math}, we have~\begin{math} M = M(t_{0}) \end{math}
		and the bound \begin{math} D_{1} + \lvert \nabla v \rvert \le C_{B} \end{math}
		from~\textbf{\cref{lem:9-3}}. We also have
		\begin{math} \int_{\mathrm{band}} W^{2} \dd \widetilde{S} \le C_{B} E \end{math}
		by~\eqref{eqn:10-3} and the area comparison. The constant~\begin{math} C_{B} \end{math}
		does not depend on \begin{math} \beta_{0}, t_{1} \end{math}, since
		\begin{math} \phi(D_{1}) \ge D_{1}^{-3/2} \end{math}. Thus we may
		choose~\begin{math} \beta_{0} \end{math} small and then~\begin{math} t_{1} \end{math}
		large so~that \begin{math} C_{B} M(t_{0}) \le \tau \end{math}.
		For~\begin{math} v > t_{0} \end{math}, the inequality
		\begin{math} \lvert F' \rvert \ge \beta_{0} F \end{math} gives
		\begin{math} M \le q F \lvert F' \rvert/(4 \beta_{0}) \end{math}. Young's inequality then
		yields
		\begin{equation*}
			2 \eta_{n} M(v) \lvert \nabla \eta_{n} \rvert \lvert \nabla v \rvert
			\le \delta \eta_{n}^{2} \lvert \nabla F(v) \rvert^{2}
			+ \frac{q^{2}}{16 \delta \beta_{0}^{2}}F(v)^{2} \lvert \nabla \eta_{n} \rvert^{2} .
		\end{equation*}
		In view of \begin{math} f \asymp f_{0} \end{math} and
		\begin{math} \rho(Tz) \asymp \rho(z) \end{math}, we have
		\begin{math} \int_{v > t_{0}} F(v)^{2} \lvert \nabla \eta_{n} \rvert^{2} \dd \widetilde{S} \le C J_{0} \end{math}.
		We absorb the first~term on the right and apply Fatou's lemma
		as~\begin{math} n \to \infty \end{math}. On~\begin{math} S(U) \end{math} we have
		\begin{math} f = (W F(v)) \circ T \end{math}, whence
		\begin{equation*}
			G_{f} \le (1 + o_{B}(1))(1 + \delta)
			\int_{\{v > t_{0}\}}W^{2} \lvert \nabla F(v) \rvert^{2} \dd \widetilde{S}
			+ C_{\delta} J_{0} .
		\end{equation*}
		Indeed, the contribution from differentiating \begin{math} W \end{math} is at~most
		\begin{math} C_{\delta} J_{0} \end{math} over the entire region by~\eqref{eqn:10-1}. The
		derivative of~\begin{math} F(v) \end{math} vanishes almost~everywhere outside the set
		where \begin{math} d_{\Gamma} > 2B \end{math}. On this set,
		\begin{math} L \to \infty \end{math} uniformly as~\begin{math} B \to \infty \end{math},
		and~\eqref{eqn:9-2} controls both the differential of~\begin{math} T \end{math} and the
		area ratio. We can now combine these bounds with~\eqref{eqn:10-10} to conclude that
		\begin{equation*}
			G_{f} \le (q/4 + 2 \epsilon) \big[(1 + 2 \epsilon)A_{f} +
			(2 + \epsilon)P_{f} \big] + C \tau E + C_{\tau, \phi}J_{0} .
		\end{equation*}
		In~particular, \begin{math} G_{f} < \infty \end{math}. To see the dependence of the
		coefficient on the parameters, observe that the change of variables gives an upper~bound
		of \begin{math} (1 + o_{B}(1))(1 + \delta)(q/4)/(1 - \delta) \end{math}. We first
		take~\begin{math} \delta \end{math} small and then~\begin{math} B \end{math} large, before
		fixing \begin{math} \beta_{0}, t_{1} \end{math}. We have
		\begin{math} q/4 + 2 \epsilon < 0.77 \end{math} because \begin{math} q < 3 \end{math}.
		Substituting the estimate for~\begin{math} G_{f} \end{math} into~\eqref{eqn:10-12}, we
		find that for \begin{math} 0 < \tau \le 1/100 \end{math} the two remaining coefficients
		admit the respective lower~bounds
		\begin{align*}
			1 - \tau - (1 + \tau)0.77(1.02) &> 0.19,\\
			1.98p - (1 + \tau)0.77(2.01) &> 0.41.
		\end{align*}
		With \begin{math} c' = \min (c_{\mathrm{res}}, 0.19, 0.41, \lambda J/\kappa) > 0 \end{math}, we
		thus arrive at
		\begin{equation*}
			c'(E_{\le U} + A_{f} + P_{f} + I_{f})
			\le C \tau E + C_{\tau, \phi}J_{0} + C_{u, B_{0}, \phi, \tau}s^{m - 4}.
		\end{equation*}
		We have \begin{math} E \le C'(E_{\le U} + A_{f} + I_{f}) \end{math} since
		\begin{math} f \asymp f_{0} \end{math}. We may therefore take~\begin{math} \tau \end{math}
		small~enough at the outset to ensure \begin{math} CC'\tau \le c'/2 \end{math},
		as~\begin{math} C, C', c' \end{math} are independent of all subsequent choices.
		In~particular, none of the parameters depends on~\begin{math} s \end{math}. Now
		\begin{math} \phi(t)^{2} \end{math} is bounded above and below by positive multiples
		of~\begin{math} t^{-q} \end{math}, so
		\begin{math} f_{0}^{2}D_{1}^{-q} \asymp_\phi W^{2}D_{1}^{-2q} \end{math}. By the
		Cauchy--Schwarz inequality,
		\begin{math} J_{0} \le C_\phi(\int W^{2}D_{1}^{-2q} \dd \mu)^{1/2} (\int W^{2} \rho^{-4} \dd \mu)^{1/2} \end{math}.
		We deduce that
		\begin{equation*}
			X_{0} := \int W^{2}D_{1}^{-2q} \dd \mu
			\le C E \le C(J_{0} + s^{m - 4}) \le C X_{0}^{1/2} \mathcal{B}_{s}^{1/2}
			+ C s^{m - 4}.
		\end{equation*}
		Since \begin{math} s^{m - 4} \le \mathcal{B}_{s} \end{math}, an application of Young's
		inequality yields \begin{math} X_{0} + E \le C \mathcal{B}_{s} \end{math}. We now
		use~\begin{math} \phi = 1 \end{math} and~\begin{math} \alpha = 2q \end{math}
		in~\eqref{eqn:10-5}, observing that
		\begin{math} \rho^{-4 - 2 \xi} \le \rho^{-4} \end{math} in the second~term. This gives
		\begin{equation} \label{eqn:10-13}
			\int W^{2}L^{-2q} \dd \mu
			+\int_{\{L \le U'\}} W^{2}(\dd X + \dd \mu) \le C_{U'} \mathcal{B}_{s}
		\end{equation}
		for~every fixed~\begin{math} U' \end{math}. To bound the last integral we have used
		\eqref{eqn:10-3} with the final choice of~\begin{math} \phi \end{math}.
		
		\subsection{Estimates for the curvature and its derivatives}\label{subsec:10-5}
		In this step, \begin{math} \epsilon > 0 \end{math} denotes a~new tolerance depending on
		the dimension. For example, \begin{math} \epsilon = 1/(4(m + 2)) \end{math} satisfies
		\begin{math} (1 + \epsilon)^{2}(m + 1)/(m + 2) < 1 \end{math}. To obtain a~strict
		inequality between the coefficients of the gradient terms, we decompose the symmetric
		Codazzi tensor \begin{math} T = \nabla A \end{math} into its trace-free part and the
		tensor
		\begin{equation*}
			T^{1}_{ijk} = (H_{i} \delta_{jk} + H_{j} \delta_{ik} + H_{k} \delta_{ij})/(m + 2),
			\qquad \lvert T^{1} \rvert^{2} = 3 \lvert \nabla H \rvert^{2}/(m + 2).
		\end{equation*}
		Put \begin{math} T^{0} = T - T^{1} \end{math}. Where~\begin{math} A \ne 0 \end{math},
		let~\begin{math} B^{0} \end{math} be the trace-free part
		of~\begin{math} A/\lvert A \rvert \end{math}. Bourguignon's
		inequality~\cite[Lemma 2.1]{Ca}, applied at the~origin to the affine trace-free Codazzi
		tensor \begin{math} B^{0}_{jk} + \sum_{i} x_{i} T^{0}_{ijk} \end{math}, gives
		\begin{equation*}
			\sum_{i} \langle T^{0}_{i \cdot \cdot}, A/\lvert A \rvert \rangle^{2}
			\le \frac{m}{m + 2} \lvert B^{0} \rvert^{2} \lvert T^{0} \rvert^{2} .
		\end{equation*}
		The left side vanishes when~\begin{math} B^{0} = 0 \end{math}.
		Using~\begin{math} \lvert B^{0} \rvert \le 1 \end{math} and the orthogonality
		\begin{math} T^{0} \perp T^{1} \end{math}, we combine the two contractions by means of the
		inequality
		\begin{math} \lvert a + b \rvert^{2} \le (1 + 1/m) \lvert a \rvert^{2} + (m + 1) \lvert b \rvert^{2} \end{math}
		to obtain
		\begin{align*}
			\lvert \nabla \lvert A \rvert \rvert^{2}
			&\le (1 + 1/m) \frac{m}{m + 2} \lvert T^{0} \rvert^{2} + (m + 1) \lvert T^{1} \rvert^{2}\\
			&\le \frac{m + 1}{m + 2} \lvert \nabla A \rvert^{2} + C_{m} \lvert \nabla H \rvert^{2} .
		\end{align*}
		On the set where~\begin{math} A = 0 \end{math}, the weak gradient
		of~\begin{math} \lvert A \rvert \end{math} vanishes almost~everywhere. We
		apply~\eqref{eqn:7-6} with~\begin{math} f = W \psi \lvert A \rvert \end{math} and
		\begin{math} \psi = \psi_{0}(L/U) \end{math}, where~\begin{math} \psi_{0} \end{math}
		increases smoothly from~zero to~one on~\begin{math} [1, 2] \end{math}. For
		large~\begin{math} U \end{math} we extend the test~function in the tube
		of~\textbf{\cref{lem:7-1}} by
		\begin{align*}
			\zeta(X) &= \chi_{X} f(P), \qquad \chi_{X} = \chi(\lvert t \rvert/(cL(P))),\\
			X &= P + t \mathbf{n}(P), \qquad L(P) > U/2, \quad \lvert t \rvert < 2cL(P).
		\end{align*}
		The foot is unique, and the extension by~zero is locally Lipschitz because
		\begin{math} f = 0 \end{math} for~\begin{math} L(P) \le U \end{math}
		and~\begin{math} \chi_{X} = 0 \end{math}
		at~\begin{math} \lvert t \rvert = 2cL(P) \end{math}.
		Given~\begin{math} \eta > 0 \end{math}, we take~\begin{math} c \end{math} small and choose
		\begin{math} \eta_{\mathrm{cut}} < c/100 \end{math} in the definition
		of~\begin{math} \mathfrak{m} \end{math}. In the tube we have
		\begin{math} \rho(X) \asymp \rho(P) \end{math} and hence
		\begin{math} \zeta \le CW \end{math}, so the exhaustion argument and~\eqref{eqn:10-2}
		apply. We omit the nonnegative term containing \begin{math} U_{\mathfrak{m}} \end{math}.
		The estimate in~\textbf{\cref{lem:7-3}} and the normal decay bound the loss from the
		signed term by \begin{math} C \int f^{2} L^{-q} \dd S \end{math}. On the fixed ranges
		of~\eqref{eqn:7-3} we have \begin{math} \chi_{X} = \mathfrak{m} = 1 \end{math} wherever
		\begin{math} f \ne 0 \end{math} for~all sufficiently large~\begin{math} U \end{math}. The
		angular term therefore contributes at~least
		\begin{equation*}
			(\kappa - \eta) \int f^{2} \lvert A \rvert^{2} \dd S - C_{\eta} \int f^{2} L^{-4 + 2 \theta} \dd S .
		\end{equation*}
		
		For~each pair contributing to the difference integral, the projection estimate following
		\eqref{eqn:10-11} gives feet \begin{math} P, Q \end{math} with scales
		above~\begin{math} U/2 \end{math} and normal heights at~most~\begin{math} 3c \end{math}
		times the corresponding scales. We write
		\begin{align*}
			\zeta(X) - \zeta(Y) &= \chi_{X}(f(P) - f(Q)) + f(Q)(\chi_{X} - \chi_{Y}),\\
			\lvert \chi_{X} - \chi_{Y} \rvert &\le C_{c} \frac{\lvert X - Y \rvert}{L(Q)}
			\mathbf{1}_{\{\lvert Y - Q \rvert \ge cL(Q)/2\}}.
		\end{align*}
		The indicator occurs because both cutoffs equal one at smaller heights.
		Applying~\eqref{eqn:7-2} to the first~term with minimum scale~\begin{math} U/2 \end{math}
		and chart factor~\begin{math} 3c \end{math}, we bound its contribution, including the loss
		from squaring, by
		\begin{math} (\kappa + 2 \eta) \int \lvert \nabla_{S} f \rvert^{2} \dd S \end{math}. For
		the second~term we combine~\eqref{eqn:10-11} with decay in the normal direction to obtain
		\begin{equation*}
			C_{\eta, c} f^{2} L^{-2} \int_{\lvert t \rvert \ge cL/2}(1 + \lvert t \rvert)^{-q} \dd t
			\le C'_{\eta, c}f^{2}L^{-1 - q}
		\end{equation*}
		per unit area at~\begin{math} Q \end{math}. Combining these bounds, we obtain
		\begin{equation*}
			(\kappa - \eta) \int f^{2} \lvert A \rvert^{2} \dd S
			\le (\kappa + 2 \eta) \int \lvert \nabla_{S} f \rvert^{2} \dd S
			+ C_{\eta} \int f^{2}(L^{-4 + 2 \theta} + L^{-q} + L^{-q - 1}) \dd S + C \mathcal{B}_{s} .
		\end{equation*}
		Since \begin{math} 4 - 2 \theta > q \end{math} and
		\begin{math} \lvert \nabla W \rvert \le NW/\rho \end{math}, we can control the error terms
		arising from the expansion of~\begin{math} \nabla f \end{math} outside the fixed band
		\begin{math} L \le 2U \end{math} by the inequality
		\begin{equation*}
			\lvert A \rvert^{2}(L^{-q} + \rho^{-2})
			\le \eta' \lvert A \rvert^{4} + C_{\eta'}(L^{-2q} + \rho^{-4}).
		\end{equation*}
		In the band \begin{math} L \le 2U \end{math} we use the uniform bound
		for~\begin{math} A \end{math} on~\begin{math} S_{b} \end{math}, along with
		\begin{math} \int_{\{L \le 2U\}}W^{2} \dd \mu \le C_{U} \mathcal{B}_{s} \end{math}
		from~\eqref{eqn:10-13}. Denote by~\begin{math} a > 0 \end{math} the loss in squaring
		\begin{math} \nabla f \end{math}. We first take~\begin{math} \eta, a \end{math} small and
		then choose~\begin{math} \eta' \end{math} sufficiently small that
		\begin{equation*}
			\frac{(\kappa + 2 \eta)(1 + a)}
			{\kappa - \eta - C_{\eta, a} \eta'} \le 1 + \epsilon .
		\end{equation*}
		We can now absorb the errors and invoke~\eqref{eqn:10-13} to conclude that
		\begin{equation*}
			\int W^{2} \lvert A \rvert^{4} \dd \mu
			\le (1 + \epsilon) \int W^{2} \lvert \nabla_{S} \lvert A \rvert \rvert^{2} \dd \mu +
			C_{\epsilon} \mathcal{B}_{s} .
		\end{equation*}
		To integrate \eqref{eqn:9-6}, we put~\begin{math} a_{1} = W \psi \end{math} and introduce
		an additional cutoff at~infinity. The function~\begin{math} a_{1} \end{math} vanishes near
		the boundary of~\begin{math} S_{b} \end{math}, so we may integrate by parts and use
		\begin{math} \Div_{S} A = \nabla_{S} H \end{math} to obtain
		\begin{align*}
			\int a_{1}^{2} \lvert \nabla_{S} A \rvert^{2}
			&= \int a_{1}^{2} \bigl(\lvert A \rvert^{4} - H \tr (A^{3}) + \lvert \nabla_{S} H \rvert^{2}\bigr)\\
			& \quad +2 \int a_{1} A(\nabla_{S} a_{1}, \nabla_{S} H)
			-2 \int a_{1} \langle \nabla_{\nabla_{S} a_{1}}A, A \rangle .
		\end{align*}
		The area~bound on unit balls and the derivative bounds on~\begin{math} S_{b} \end{math}
		justify removal of the outer cutoff by dominated convergence.
		Choose~\begin{math} 0 < \eta < 1 \end{math} so~that
		\begin{math} (1 + 2 \eta)/(1 - \eta) \le 1 + \epsilon \end{math}. By Young's inequality the
		absolute value of the last line is at~most
		\begin{equation*}
			\eta \int a_{1}^{2} (\lvert \nabla_{S} A \rvert^{2} + \lvert \nabla_{S} H \rvert^{2})
			+ \frac{2}{\eta} \int \lvert \nabla_{S} a_{1} \rvert^{2} \lvert A \rvert^{2}.
		\end{equation*}
		On~\begin{math} L > 2U \end{math} we have~\begin{math} a_{1} = W \end{math}. Hence
		\begin{align*}
			\lvert H \tr (A^{3}) \rvert
			&\le \eta \lvert A \rvert^{4} + C_{\eta} L^{-4p},\\
			\frac{2}{\eta} \lvert \nabla_{S} a_{1} \rvert^{2} \lvert A \rvert^{2}
			&\le \frac{2N^{2}}{\eta}W^{2} \rho^{-2} \lvert A \rvert^{2}
			\le W^{2} \big(\eta \lvert A \rvert^{4} + N^{4} \eta^{-3} \rho^{-4} \big).
		\end{align*}
		Thus the coefficient of~\begin{math} \lvert A \rvert^{4} \end{math} is
		at~most~\begin{math} 1 + 2 \eta \end{math} before division
		by~\begin{math} 1 - \eta \end{math}. Since~\begin{math} 4p > 2q \end{math},
		\eqref{eqn:10-13} and the definition of~\begin{math} \mathcal{B}_{s} \end{math} control
		the remaining errors. On~\begin{math} S_{b} \end{math} we differentiate the identity
		\begin{math} A = h^{-1}\Pi D^{2}u \, \Pi \end{math} with
		\begin{math} \Pi = \mathrm{Id} - \mathbf{n} \otimes \mathbf{n} \end{math} to obtain
		\begin{equation*}
			\lvert A \rvert + \lvert \nabla_{S} A \rvert \le C_{N} \big(b^{-1}(\lvert D^{2}u \rvert + \lvert D^{3}u \rvert)
			+b^{-2} \lvert D^{2}u \rvert^{2} \big) \le C_{b} .
		\end{equation*}
		We can therefore apply~\eqref{eqn:10-13} to the terms on the band
		\begin{math} L \le 2U \end{math} as~well.
		
		To prove the two remaining estimates, we work on tangent graphs
		\begin{math} \Gamma_{r} \end{math} of radius~\begin{math} r = cL(P) \end{math} at points
		with~\begin{math} L(P) \end{math} large. According to~\textbf{\cref{lem:7-1}} both the
		slope and \begin{math} r \lvert D^{2} f_{\mathrm{graph}} \rvert \end{math}
		are~\begin{math} O(c) \end{math}. Over~\begin{math} B_{3r/4}^{m} \end{math} we may use the
		isolation radius~\begin{math} r/4 \ge 1 \end{math}. Indeed, for
		small~\begin{math} c \end{math}, every~zero at distance
		less~than~\begin{math} r/4 \end{math} from such a~point belongs to the chart
		of~\textbf{\cref{lem:7-1}} and projects into~\begin{math} B_{r}^{m} \end{math}. For~each
		dyadic band choose a~maximal family of~\begin{math} ct/20 \end{math}-separated centers
		in~\begin{math} t \le L < 2t \end{math}. The disks~\begin{math} \Gamma_{r/8} \end{math}
		cover this band, while the larger graphs
		\begin{math} \Gamma_{r} \subset B_{4ct}(P) \end{math} have bounded overlap uniformly
		in~\begin{math} c \le 1/100 \end{math}. This follows by volume comparison,
		as~\begin{math} L \asymp t \end{math} on each~graph. We also
		have~\begin{math} W \asymp W(P) \end{math} uniformly, in view of
		\begin{math} L(P) \le 2 \rho(P) \end{math}.
		
		Squaring \eqref{eqn:6-14} and rescaling by~\begin{math} r^{m - 4} \end{math}, we find that
		for~any \begin{math} \delta_{0} > 0 \end{math} and all sufficiently
		small~\begin{math} c \end{math},
		\begin{equation*}
			\int_{\Gamma_{r/4}} \lvert \nabla_{S} H \rvert^{2} \dd S
			\le \delta_{0} \int_{\Gamma_{r}}(\lvert \nabla_{S} A \rvert^{2} + \lvert A \rvert^{4}) \dd S
			+C_{\delta_{0}} r^{m - 4}(r^{2}(r/4)^{-q})^{2} .
		\end{equation*}
		We bound the error by
		\begin{math} C_{\delta_{0}, c} \int_{\Gamma_{r}}L^{-2q} \dd S \end{math}, multiply
		by~\begin{math} W(P)^{2} \end{math} and sum over the covering.
		Here~\begin{math} \delta_{0} \end{math} is chosen small compared
		with~\begin{math} \delta \end{math} before we fix~\begin{math} c \end{math}.
		Writing~\begin{math} I, D_{*}, Y \end{math} for the integrals of
		\begin{math} \lvert A \rvert^{4}, \lvert \nabla_{S} A \rvert^{2}, \lvert \nabla_{S} H \rvert^{2} \end{math},
		respectively, with weight~\begin{math} W^{2} \end{math}, we can now express the three
		estimates as
		\begin{align*}
			I &\le (1 + \epsilon) \frac{m + 1}{m + 2}D_{*} + C_{m}Y + C_{\epsilon} \mathcal{B}_{s},\\
			D_{*} &\le (1 + \epsilon)I + C_{\epsilon}(Y + \mathcal{B}_{s}),\\
			Y &\le \delta(I + D_{*}) + C_{\delta} \mathcal{B}_{s} .
		\end{align*}
		With~\begin{math} \epsilon \end{math} chosen as~above, substitution of the second
		inequality into the first leaves the positive coefficient
		\begin{math} 1 - (1 + \epsilon)^{2}(m + 1)/(m + 2) \end{math}
		on~\begin{math} I \end{math}. The first two inequalities therefore give
		\begin{math} I + D_{*} \le C_{0}(Y + \mathcal{B}_{s}) \end{math}. Taking
		\begin{math} \delta = 1/(2C_{0}) \end{math} in the third and absorbing the resulting term
		yields \begin{math} I + D_{*} \le C \mathcal{B}_{s} \end{math}.
		
		With the~same isolation radius~\begin{math} r/4 \end{math}, we combine~\eqref{eqn:6-15}
		with the Cauchy--Schwarz inequality. Since~\begin{math} 4p > 2q \end{math}, we obtain
		\begin{equation*}
			r^{m} \sup_{\Gamma_{r/4}} \lvert A \rvert^{4}
			\le C \left(\int_{\Gamma_{r}} \lvert A \rvert^{4} \dd S + r^{m - 4p} \right)
			\le C_{c} \int_{\Gamma_{r}}(\lvert A \rvert^{4} + L^{-2q}) \dd S .
		\end{equation*}
		We take~\begin{math} c_{*} \end{math} small compared with~\begin{math} c \end{math}
		and~\begin{math} T_{0}' \end{math} large in the definition
		of~\begin{math} A^\# \end{math}. By isolation, all the zeros entering the supremum
		for~\begin{math} A^\# \end{math} on~\begin{math} \Gamma_{r/8} \end{math} then lie
		in~\begin{math} \Gamma_{r/4} \end{math}. As
		\begin{math} \lvert \Gamma_{r/8} \rvert \le Cr^{m} \end{math}, summation with the~same
		weights gives \begin{math} \int W^{2}(A^\#)^{4} \dd \mu \le C \mathcal{B}_{s} \end{math}.
		\step{Completion of the proof}
		The area comparison and our hypothesis on the total variation imply
		\begin{math} \mu(B_{2t}(0)) \le C K_{t} t^{m} \end{math}
		for~every~\begin{math} t \ge 1 \end{math}. For~\begin{math} t \le s \end{math} we have
		\begin{math} K_{t} \le K_{s} \end{math}, whereas for~\begin{math} t > s \end{math} we have
		\begin{math} K_{t} \le (t/s)^{u_{0}}K_{s} \end{math}. Summing over the dyadic annuli
		in~\begin{math} \rho \end{math}, we obtain
		\begin{equation*}
			\mathcal{B}_{s} \le C K_{s} s^{m - 4}
			\left(1 + \sum_{i \ge 0}2^{-i(m - 4 + 2 \beta)}
			+\sum_{i \ge 0}2^{i(m - 4 + u_{0} - 2N)} \right)
			\le C'K_{s} s^{m - 4}.
		\end{equation*}
		The inequalities \begin{math} m - 4 + 2 \beta > 0 \end{math} and
		\begin{math} m - 4 + u_{0} - 2N < 0 \end{math} ensure convergence of the two series. On
		the annulus in the statement we have~\begin{math} W \ge 4^{-N} \end{math}, and the
		proposition follows.
	\end{proof}
	
	\section{Counting consecutive crossings in dimensions four and above}\label{sec:11}
	
	We begin with two~estimates that hold for~\begin{math} N \ge 2 \end{math}
	and~\begin{math} L < \infty \end{math}. For~\begin{math} N \ge 4 \end{math}, we then derive
	a contradiction to~\eqref{eqn:8-2} by averaging over consecutive intersections of a~line
	with~\begin{math} Z \end{math}. As~before, \begin{math} h = \lvert Du \rvert \end{math},
	\begin{math} N_{P} = \mathbf{n}(P) = Du(P)/h(P) \end{math} on~\begin{math} S \end{math} and
	\begin{math} \dd S = \dd \HH^{m} \end{math}.
	
	\subsection{The force of the exterior phase}\label{subsec:11-1}
	Assume~\begin{math} L < \infty \end{math} and write
	\begin{math} \nu = \nu(P) = N_{P} \end{math}. By~\textbf{\cref{lem:2-3}},
	\begin{math} \lvert u \rvert \le 1 \end{math}. For~\begin{math} Y \in \R^{N} \end{math} and
	a~regular footpoint \begin{math} P \end{math}, set
	\begin{equation*}
		r = \lvert Y - P \rvert, \qquad t = (Y - P) \cdot \nu, \qquad
		F_{P}(Y) = 1 - \sgn (t)u(Y) \ge 0 .
	\end{equation*}
	Let~\begin{math} \zeta \end{math} be a~smooth nondecreasing function equal to~zero
	on~\begin{math} [0, 1] \end{math} and to~one on~\begin{math} [2, \infty) \end{math}. We
	take~\begin{math} c_{*} \end{math} as~in the definition of~\begin{math} A^\# \end{math} at
	the end of~\textbf{\cref{sec:8}}. Since~\begin{math} c_{*} < c_{0} \end{math}, the graph in
	\textbf{\cref{lem:7-1}} contains all zeros in \begin{math} B_{c_{*}L(P)}(P) \end{math} for
	sufficiently large~\begin{math} L(P) \end{math}. Choose
	\begin{math} 0 < 10 \lambda < c_{*} \end{math} and put
	\begin{align*}
		\eta_{P}(Y) &= \zeta(r/(\lambda L(P))), \qquad
		\mathcal{R}(P) = L^{-q - \sigma} + A^\# L^{-p},\\
		\D(P) &= \int \eta_{P}(Y)K(Y - P) \frac{\lvert t \rvert}{r^{2}}F_{P}(Y) \dd Y,
		\qquad L = L(P), \quad A^\# = A^\#(P).
	\end{align*}
	We use these functions only at points where~\begin{math} L \end{math} is sufficiently
	large.
	
	\begin{lemma} \label{lem:11-1}
		Suppose that~\begin{math} N \ge 2 \end{math} and~\begin{math} L < \infty \end{math}.
		Let~\begin{math} v \ge 0 \end{math} be a~Lipschitz function compactly supported in the
		regular region where~\begin{math} L \end{math} is sufficiently large, and
		let~\begin{math} g > 0 \end{math} be measurable. If
		\begin{math} L \le C_{1} k g \end{math} on the support of~\begin{math} v \end{math}
		for~some \begin{math} k \ge 2 \end{math}, then
		\begin{equation} \label{eqn:11-1}
			\int \lvert H \rvert v^{2} \dd S \le C \int
			\left[g \lvert \nabla_{S} v \rvert^{2} + g v^{2}(\D + g^{-q}) \right] \dd S
			+C_{k} \int g v^{2} \mathcal{R} \dd S .
		\end{equation}
		The first constant is independent of~\begin{math} k \end{math}
		when~\begin{math} C_{1} \end{math} is fixed.
	\end{lemma}
	
	\begin{proof}
		For~\begin{math} P \in \supp v \end{math}, we first show that~\eqref{eqn:6-18} implies
		\begin{equation} \label{eqn:11-2}
			\lvert H(P) \rvert \le C \int \eta_{P} K F_{P} \dd Y +
			C L^{-p}(L A^\# + L^{1 - p}).
		\end{equation}
		Indeed, take~\begin{math} R' = cL \end{math} in~\textbf{\cref{lem:7-1}} with
		\begin{math} 4 \lambda < c < c_{*}/2 \end{math}. At every point~\begin{math} Q \end{math} of this
		graph over the disk of radius~\begin{math} R' \end{math}, it follows
		from~\textbf{\cref{lem:6-1,lem:7-1,lem:2-4}} that
		\begin{equation*}
			L(Q) \ge L(P) - \lvert Q - P \rvert \ge (1 - 2c)L(P),
			\qquad \lvert Du(Q) \rvert \ge \layer'(0)/2 > 0.
		\end{equation*}
		Moreover, \begin{math} R' \sup \lvert D^{2}f \rvert \le C L A^\# \end{math}. The cutoff
		ratio \begin{math} 2 \lambda/c \end{math} in~\eqref{eqn:6-18} restricts the integral to
		\begin{math} r > 2 \lambda L \end{math}, where~\begin{math} \eta_{P} = 1 \end{math}. For
		\begin{math} 0 < c_{1} < c_{2} < c_{*}/2 \end{math}, consider the graph over the larger disk of
		radius~\begin{math} c_{*}L \end{math}. The part of the graph over the disk of
		radius~\begin{math} 3c_{*}L/4 \end{math} lies in~\begin{math} B_{c_{*}L}(P) \end{math}.
		Taylor's formula gives \begin{math} \lvert f \rvert \le C L^{2} A^\# \end{math}.
		If~\begin{math} r < c_{2}L \end{math} and
		\begin{math} \lvert t \rvert > 2C L^{2}A^\# \end{math}, the ball
		\begin{math} B_{\lvert t \rvert/4}(Y) \end{math} lies in
		\begin{math} B_{3c_{*}L/4}(P) \end{math} and is disjoint from the graph. By isolation,
		\begin{math} \dist (Y, Z) \ge \lvert t \rvert/4 \end{math} and
		\begin{math} \sgn u(Y) = \sgn (t) \end{math}. Integrating first over the strip
		\begin{math} \lvert t \rvert \le 2C L^{2} A^\# \end{math} and then applying~\eqref{eqn:4-3}
		on its complement, we find
		\begin{align} \label{eqn:11-3}
			\int_{c_{1} L < r < c_{2} L}F_{P} \dd Y
			&\le C L^{m} \left(L^{2} A^\# + \int_{0}^{\infty}(1 + a)^{-p} \dd a \right)
			\le C L^{N}(L A^\# + L^{-1}).
		\end{align}
		
		With~\begin{math} Y \end{math} fixed, write~\begin{math} Z = P - Y \end{math} and
		\begin{math} Z^{T} = Z + t \nu \end{math}. We have
		\begin{math} \Div_{S} Z^{T} = m + tH \end{math} and
		\begin{math} \nabla_{S} t = -A Z^{T} \end{math}, whence
		\begin{equation*}
			\Div_{S}(KZ^{T}) = K \big(-q + (N + p)t^{2}/r^{2} + tH \big).
		\end{equation*}
		To differentiate \begin{math} F_{P} \end{math}, we first regularize the sign function in
		the strip \begin{math} \lvert t \rvert \le \epsilon \end{math}, with derivative bounded
		by~\begin{math} C/\epsilon \end{math}. We take
		\begin{math} \epsilon < \lambda L/2 \end{math}. The support of
		\begin{math} \nabla_{S} \eta_{P} \end{math} lies in the annulus
		\begin{math} \lambda L \le r \le 2 \lambda L \end{math}, where
		\begin{math} \lvert \nabla_{S} \eta_{P} \rvert \le C/L \end{math}. Estimating the quadratic
		term by
		\begin{math} \lvert t \rvert^{2} \le g \lvert t \rvert + r^{2} \mathbf{1}_{\{r > g\}} \end{math},
		we arrive at
		\begin{align*}
			\int K r \lvert \nabla_{S} F_{P} \rvert \eta_{P} \dd Y
			&\le C \lvert A \rvert \epsilon^{-1}
			\int_{\lvert t \rvert \le \epsilon, \ r \ge \lambda L}r^{2}K \dd Y
			\le C \lvert A \rvert \int_{\lambda L/2}^{\infty} r^{-p} \dd r,\\
			\int K r \lvert \nabla_{S} \eta_{P} \rvert F_{P} \dd Y
			&\le C L^{-p}(L A^\# + L^{-1}),\\
			\int K \eta_{P} F_{P} \, t^{2}/r^{2} \dd Y
			&\le g \D + C g^{-p}.
		\end{align*}
		In the last two~estimates we have already passed to the limit
		\begin{math} \epsilon \downarrow 0 \end{math}, using~\eqref{eqn:11-3} and
		\begin{math} \int_{r > g}K \dd Y = Cg^{-p} \end{math}. We now integrate
		\begin{math} \Div_{S}(v^{2} \eta_{P} F_{P} KZ^{T}) \end{math} and let
		\begin{math} \epsilon \to 0 \end{math}. In view of
		\begin{math} \lvert H \rvert \le \sqrt{m} \, \lvert A \rvert \end{math} and
		\begin{math} \int_{r \ge \lambda L}rK \dd Y = C L^{1 - p} \end{math}, this gives
		\begin{align*}
			q \iint v^{2} \eta_{P} F_{P} K \dd Y \dd S
			&\le C \int v^{2}(g \D + g^{-p} + A^\#L^{1 - p} + L^{-q}) \dd S\\
			& \quad +C \int v \lvert \nabla_{S}v \rvert L^{1 - p} \dd S .
		\end{align*}
		If the right-hand side of~\eqref{eqn:11-1} is finite, these bounds justify the use of
		Fubini's theorem. Since~\begin{math} L \le C_{1}kg \end{math},
		\begin{math} 2p - q = 2 \sigma \end{math} and~\begin{math} \sigma < 1 \end{math}, we have
		\begin{align*}
			v \lvert \nabla_{S}v \rvert L^{1 - p} &\le g \lvert \nabla_{S}v \rvert^{2} + v^{2}L^{2 - 2p}/g,\\
			L^{2 - 2p}/g + A^\#L^{1 - p} + L^{1 - 2p} + L^{-q}
			&\le C_{k} g \mathcal{R} .
		\end{align*}
		Combining these estimates with~\eqref{eqn:11-2} proves~\eqref{eqn:11-1}.
	\end{proof}
	
	\subsection{Two crossings in the fractional stability inequality}\label{subsec:11-2}
	Fix a~direction~\begin{math} e \end{math} and let \begin{math} 0 < \mu_{*} < 1 \end{math}.
	Consider portions of~\begin{math} Z \end{math} that are graphs
	over~\begin{math} e^{\perp} \end{math} and satisfy
	\begin{math} \lvert N_{P} \cdot e \rvert \ge \mu_{*} \end{math}
	and~\begin{math} L(P) \ge T \end{math} for a sufficiently large
	constant~\begin{math} T \end{math}. For two distinct points
	\begin{math} (P_{1}, P_{2}) \end{math} on the~same line~\begin{math} x + \R e \end{math},
	set \begin{math} d = \lvert P_{1} - P_{2} \rvert \end{math}. Consider a~family of such pairs
	in which both~points depend smoothly on~\begin{math} x \end{math} in each coordinate
	neighborhood. We require the maps \begin{math} (P_{1}, P_{2}) \mapsto P_{i} \end{math} to
	be injective for~\begin{math} i = 1, 2 \end{math}. Different pairs may correspond to
	the~same \begin{math} x \end{math}, and the integral~\begin{math} \int \dd x \end{math}
	counts each pair separately. A~test function on the open charts has compact~support if its
	support is compactly contained in the family. Each lift then extends by~zero to the regular
	surface.
	
	\begin{lemma} \label{lem:11-2}
		Assume that~\begin{math} N \ge 2 \end{math} and~\begin{math} L < \infty \end{math}.
		If~\begin{math} f \ge 0 \end{math} is a~compactly supported Lipschitz function on this
		family, then
		\begin{equation} \label{eqn:11-4}
			\int f^{2}(\D(P_{1}) + \D(P_{2}) + d^{-q}) \dd x
			\le C \int \left[\lvert \nabla_{x} f \rvert^{2} +
			f^{2}(\mathcal{R}(P_{1}) + \mathcal{R}(P_{2})) \right] \dd x .
		\end{equation}
		The constant is independent of the number of intervening crossings. For
		\begin{math} 0 < \delta < \kappa/4 \end{math} and
		\begin{math} 0 < \tau < \min \{1/2, p - 1\} \end{math}, let
		\begin{math} \mathcal{R}_{\tau} = L^{-q - \tau} + A^\# L^{-p} \end{math}.
		Take~\begin{math} T \end{math} sufficiently large depending also
		on~\begin{math} \delta, \tau \end{math}. Then~\eqref{eqn:11-9} below, with
		\begin{math} c_{1} = N + p \end{math}, \begin{math} b^{2} = \sum_{i} f_{i}^{2} \end{math}
		and~\begin{math} \mathcal{I} = 0 \end{math}, holds for~every finite~family of
		nonnegative Lipschitz functions~\begin{math} f_{i} \end{math} compactly supported
		in~\begin{math} S \end{math} and satisfying
		\begin{equation*}
			L(P) \ge T, \qquad \lvert N_{P} \cdot e_{i} \rvert \ge \mu_{*}
			\qquad \textnormal{for all }P \in \supp f_{i},
		\end{equation*}
		where the~\begin{math} e_{i} \end{math} are unit~vectors. Each support may meet several
		charts.
	\end{lemma}
	
	\begin{proof}
		\step{The local terms}
		We first prove~\eqref{eqn:11-9} for the surface tests with
		\begin{math} b = (\sum_{i} f_{i}^{2})^{1/2} \end{math}.
		By~\textbf{\cref{lem:2-4,lem:6-1,lem:7-1}}, if~\begin{math} P \in \supp f_{i} \end{math} and
		\begin{math} Q \in Z \cap B_{L(P)/2}(P) \end{math}, then
		\begin{equation*}
			L(Q) \ge L(P)/2 \ge T/2, \qquad \lvert Du(Q) \rvert
			\ge \layer'(0)/2 > 0
		\end{equation*}
		for~\begin{math} T \end{math} sufficiently large. Fix
		\begin{math} 0 < \theta < \min \{1/2, 2 - p, 1 - 2 \tau\} \end{math}.
		We choose~\begin{math} c > 0 \end{math} small~enough that~\textbf{\cref{lem:7-1,lem:7-2}}
		apply with radius factor~\begin{math} 3c \end{math} and error
		\begin{math} \delta/4 \end{math}. Next we fix
		\begin{math} \alpha \ll \min (c, \lambda, \mu_{*}) \end{math} and
		take~\begin{math} T \end{math} large~enough to ensure
		\begin{math} \sqrt{L} \le \alpha L/16 \end{math} for~\begin{math} L \ge T/2 \end{math}.
		The constants may depend on these choices, except for~\begin{math} T \end{math}. In the
		normal coordinates \begin{math} X = P + sN_{P} \end{math} we use a~smooth even
		cutoff~\begin{math} \chi \end{math} equal to~one on~\begin{math} [-1, 1] \end{math} and
		vanishing outside~\begin{math} (-2, 2) \end{math}. With this cutoff we put
		\begin{align*}
			\Psi(X) &= b(P) \chi_{X}, \qquad \chi_{X} = \chi(s/(cL(P))),\\
			M(X, Y) &= \chi \left(\frac{\lvert X - Y \rvert}{\alpha \min (L(X), L(Y))} \right),
			\qquad K_{o} = (1 - M)K(X - Y).
		\end{align*}
		We take \begin{math} 0 \le \chi \le 1 \end{math}. The normal coordinates are one-to-one on
		the tubes and have an inverse with bounded derivative by~\textbf{\cref{lem:7-1}}.
		Extending \begin{math} \Psi \end{math} by~zero therefore gives a~compactly supported
		Lipschitz function. The fact that~\begin{math} L \end{math}
		is~\begin{math} 1 \end{math}-Lipschitz ensures that~\begin{math} M = 1 \end{math} whenever
		\begin{math} \lvert X - Y \rvert \le \alpha L(X)/2 \end{math} and that
		\begin{math} \lvert D_{Y}M \rvert \le C_{\alpha}/L(X) \end{math} in the transition region.
		For the two nonlocal terms we write
		\begin{equation*}
			S_{o}(X) = \int K_{o}(X, Y)Du(Y) \dd Y, \qquad
			U[\Psi](X) = \int K_{o}(X, Y)h(Y)\Psi(Y) \dd Y .
		\end{equation*}
		Applying~\eqref{eqn:7-5} to the first integral gives
		\begin{math} \lvert S_{o}(X) \rvert \le C L(X)^{-q} \end{math}. We claim that after
		estimating the local terms in~\eqref{eqn:7-6} with~\begin{math} g = h \end{math} we obtain
		\begin{equation} \label{eqn:11-5}
			\begin{aligned}
				&(\kappa - \delta) \int_{S} \lvert A \rvert^{2} b^{2} \dd S
				+ \int h \Psi \, U[\Psi] - \int \Psi^{2} Du \cdot S_{o}\\
				& \qquad \le (\kappa + \delta) \int_{S} \lvert \nabla_{S} b \rvert^{2} \dd S
				+C_{\delta} \int_{S} b^{2} L^{-q - \tau} \dd S .
			\end{aligned}
		\end{equation}
		
		For the angular term it suffices to integrate over
		\begin{math} \lvert s \rvert \le M_{0} \end{math} and
		\begin{math} \lvert Y - P \rvert \le 3M_{0} \end{math}, where we
		take~\begin{math} M_{0} \end{math} from~\eqref{eqn:7-3}. On this part of the integral we
		have \begin{math} M = \chi_{X} = 1 \end{math} for footpoints
		in~\begin{math} \supp b \end{math} once \begin{math} T \end{math} is large. We therefore
		obtain the lower~bound
		\begin{equation*}
			(\kappa - \delta/4) \int_{S} \lvert A \rvert^{2} b^{2} \dd S
			-C_{\delta} \int_{S} b^{2} L^{-4 + 2 \theta} \dd S .
		\end{equation*}
		In the difference term with~\begin{math} M > 0 \end{math}, suppose that one of the test
		values is nonzero, say at \begin{math} X = P + s_{X}N_{P} \end{math}.
		Let~\begin{math} X' \in [X, Y] \end{math} have nearest zero~\begin{math} P' \end{math} and
		write~\begin{math} L = L(P) \end{math}. Then
		\begin{align*}
			\lvert X' - P \rvert &\le (2c + 2 \alpha(1 + 2c))L, \qquad
			L(P') \ge L - 2 \lvert X' - P \rvert > T/2,\\
			\lvert X' - P' \rvert &\le \lvert X' - P \rvert \le 3cL(P').
		\end{align*}
		It follows from~\textbf{\cref{lem:7-1}} that the nearest zero is unique. The projection
		onto the zero~set has differential \begin{math} (I + s'A(P'))^{-1}\Pi_{P'} \end{math} of
		norm at~most two, where~\begin{math} \Pi_{P'} \end{math} is orthogonal projection onto the
		tangent~space. If~\begin{math} Q \end{math} is the footpoint of~\begin{math} Y \end{math},
		we obtain
		\begin{align*}
			\lvert P - Q \rvert &\le 2 \lvert X - Y \rvert, \quad \lvert s_{X} - s_{Y} \rvert \le \lvert X - Y \rvert, \quad
			\lvert \chi_{X} - \chi_{Y} \rvert \le C_{c} \lvert X - Y \rvert/L,\\
			\lvert \Psi(X) - \Psi(Y) \rvert^{2}
			&\le (1 + \epsilon) \lvert b(P) - b(Q) \rvert^{2}
			+(1 + \epsilon^{-1})b(P)^{2} \lvert \chi_{X} - \chi_{Y} \rvert^{2}.
		\end{align*}
		For the reverse ordering we interchange \begin{math} P, Q \end{math}. The
		estimate~\eqref{eqn:7-2} with radius factor~\begin{math} 3c \end{math} and
		scale~\begin{math} T/2 \end{math} bounds the integral of the first~term by
		\begin{math} (1 + \epsilon)(\kappa + \delta/4) \int_{S} \lvert \nabla_{S} b \rvert^{2} \dd S \end{math}.
		We choose~\begin{math} \epsilon \end{math} so~that this coefficient does not exceed
		\begin{math} \kappa + \delta \end{math}. The second~term contributes only where
		\begin{math} \chi_{X} \ne \chi_{Y} \end{math}. There both heights have absolute value
		at~least~\begin{math} cL/4 \end{math}, since~\begin{math} \alpha \ll c \end{math}. We can
		therefore use~\eqref{eqn:4-3} to bound the contribution per unit
		\begin{math} \dd S(P) \end{math} by
		\begin{equation*}
			C b(P)^{2} L^{-2} \int_{cL/4}^{\infty}(1 + t)^{-q} \dd t \,
			L^{-q} \int_{0}^{C \alpha L} r^{1 - p} \dd r
			\le C b(P)^{2} L^{-q - 1}.
		\end{equation*}
		Finally, using \begin{math} (1 - 2c) \lvert P \rvert \le \lvert X \rvert + 2cL(0) \end{math}
		and the uniform bound on the integral of~\begin{math} h^{2} \end{math} along each normal,
		we obtain
		\begin{equation*}
			C_{u} \int k_{0} h^{2} \Psi^{2} \dd X
			\le C_{u} \int_{S} b^{2}(1 + \lvert P \rvert)^{-N - p} \dd S
			\le C_{u} \int_{S} b^{2} L^{-q - \tau} \dd S .
		\end{equation*}
		This proves~\eqref{eqn:11-5} because \begin{math} 4 - 2 \theta > 2p > q + \tau \end{math}.
		
		\step{The signed integral}
		For \begin{math} X = P + sN_{P} \end{math} with
		\begin{math} \lvert s \rvert \le \sqrt{L} \end{math}, write
		\begin{math} k_{X}(Y) = (1 - M(X, Y))K(P - Y) \end{math} and
		\begin{equation*}
			I_{P, s} = \int_{T_{P}S}(1 - M(X, P + v))K(v) \dd \HH^{m}(v) \le C L^{-q}.
		\end{equation*}
		Since \begin{math} \lvert s \rvert \le \alpha L/16 \end{math}, it follows
		from~\eqref{eqn:6-2} and the choice of~\begin{math} \alpha \end{math} that
		\begin{align*}
			r \le \alpha L/4 &\  \Longrightarrow \ \lvert X - Y \rvert \le \alpha L(X)/2,\\
			r \ge \lambda L &\  \Longrightarrow \ \lvert X - Y \rvert \ge 2 \alpha L(X).
		\end{align*}
		Hence, with~\begin{math} r = \lvert P - Y \rvert \end{math}, we have
		\begin{math} 0 \le 1 - M - \eta_{P} \le \mathbf{1}_{\{\alpha L/4 \le r \le 2 \lambda L\}} \end{math}.
		Using~\begin{math} \lvert u \rvert \le 1 \end{math} and integrating by parts
		in~\begin{math} Y \end{math}, we obtain
		\begin{align*}
			\left\lvert \int (K_{o} - k_{X})Du \dd Y \right\rvert
			&\le C \lvert s \rvert \int_{\alpha L/4}^{\infty}
			(r^{-p - 3} + L^{-1}r^{-p - 2}) \dd r \le C \lvert s \rvert L^{-q - 1},\\
			\int k_{X} \, \partial_{\nu}u \dd Y
			&= 2I_{P, s} + \int (\sgn (t) - u(Y)) \partial_{\nu} k_{X} \dd Y\\
			&= 2I_{P, s} - (N + p) \int k_{X} \frac{\lvert t \rvert}{r^{2}}F_{P} \dd Y\\
			& \quad - \int K(P - Y)(\sgn (t) - u(Y)) \partial_{\nu} M \dd Y .
		\end{align*}
		Here~\begin{math} r = \lvert Y - P \rvert \end{math}, \begin{math} \nu = N_{P} \end{math}
		and \begin{math} \partial_{\nu} \end{math} denotes differentiation
		in~\begin{math} Y \end{math}. We used the bounds
		\begin{math} \lvert D^{j} K \rvert \le C r^{-N - p - j} \end{math}
		for~\begin{math} j = 1, 2 \end{math} away from the diagonal and the identity
		\begin{math} \partial_{\nu} \sgn (t) = 2 \delta_{\{t = 0\}} \end{math}. On
		\begin{math} E = \{\alpha L/4 \le r \le 2 \lambda L\} \end{math}, we have
		\begin{math} \lvert D_{Y} M \rvert \le C/L \end{math} and
		\begin{math} \lvert \sgn (t) - u(Y) \rvert = F_{P} \end{math} almost~everywhere. Thus
		\eqref{eqn:11-3} gives
		\begin{align*}
			&\lvert N_{P} \cdot S_{o}(X) - 2I_{P, s} + (N + p)\D(P) \rvert \\
			& \qquad \le C \lvert s \rvert L^{-q - 1} + C L^{-N - p - 1} \int_{E} F_{P} \dd Y\\
			& \qquad \le C L^{-q}(L A^\# + L^{-1} + \lvert s \rvert/L).
		\end{align*}
		To integrate along the normal, write
		\begin{math} a_{P} = \partial_{\nu} u(X)J_{P}(s) \end{math} and
		\begin{math} m_{P} = h(X)J_{P}(s) \end{math}, where
		\begin{math} J_{P}(s) = \det(I + sA) = 1 + O(\lvert s \rvert/L) \end{math}. It follows
		from~\eqref{eqn:4-3} that on the interval
		\begin{math} \lvert s \rvert \le \sqrt{L} \end{math},
		\begin{equation*}
			\lvert a_{P} \rvert \le m_{P}, \quad \int (1 + \lvert s \rvert)m_{P} \dd s \le C, \quad
			\int a_{P} \dd s = [u(P + s \nu)]_{- \sqrt{L}}^{\sqrt{L}} + O(L^{-1})
			= 2 + O(L^{-p/2}).
		\end{equation*}
		To estimate the tangential component we use~\eqref{eqn:6-10} in the form
		\begin{math} B_{P}(X) = (I + sA(P))\Pi_{P} Du(X) \end{math}, where
		\begin{math} \lvert sA \rvert \le C/\sqrt{L} \end{math}. We apply~\textbf{\cref{lem:6-3}}
		with~\begin{math} k = m/\theta \end{math} on a~disk of radius
		\begin{math} r_{0} \asymp L \end{math} as~in~\textbf{\cref{lem:7-1}}. We
		take~\begin{math} r_{0}/L \end{math} small~enough to ensure the slope~bound and isolation
		with~\begin{math} I = r_{0}/4 \end{math}. At large scales
		\begin{math} \sqrt{L} \le I/64 \end{math}, so we can integrate the estimate along the
		normal. Using \begin{math} r_{0}^{2} I^{-q} \le C \end{math}, we find
		\begin{align*}
			\int_{\lvert s \rvert \le \sqrt{L}} \lvert \Pi_{P} Du(P + sN_{P}) \rvert J_{P}(s) \dd s
			&\le C L^{-2 + \theta} \int_{0}^{\sqrt{L}}(1 + s)^{2 - \theta} \dd s\\
			&\le C L^{-(1 - \theta)/2} \le C L^{-\tau},
			\qquad \theta < 1 - 2 \tau .
		\end{align*}
		The remaining heights contribute at~most
		\begin{math} CL^{-q} \int_{\sqrt{L}}^{\infty} (1 + s)^{-q} \dd s \le C L^{-q - p/2} \end{math}
		per unit \begin{math} b^{2} \end{math}. In the central part of the
		tube~\begin{math} \chi_{X} = 1 \end{math} for
		\begin{math} \lvert s \rvert \le \sqrt{L} \end{math}, and we can write
		\begin{align*}
			J_{P}(s)Du(X) \cdot S_{o}(X) &= a_{P} \, N_{P} \cdot S_{o}(X)
			+O \big(L^{-q}J_{P}(s) \lvert \Pi_{P} Du(X) \rvert \big).
		\end{align*}
		In the term involving the tangent~plane we use \begin{math} I_{P, s} \ge 0 \end{math} and
		\begin{math} a_{P} \le m_{P} \end{math}, whereas for the exterior term we use the
		lower~bound \begin{math} \int a_{P} \dd s \ge 1 \end{math}. We thus obtain,
		with~\begin{math} c_{1} = N + p \end{math},
		\begin{equation} \label{eqn:11-6}
			\int \Psi^{2} Du \cdot S_{o}
			\le \int_{S} b^{2} \left[2 \int_{\lvert s \rvert \le \sqrt{L}} m_{P}(s) I_{P, s} \dd s
			-c_{1} \D(P) + C \mathcal{R}_{\tau}(P) \right] \dd S .
		\end{equation}
		
		\step{The unsigned integral}
		Fix one of the functions~\begin{math} v = f_{i} \end{math} and the corresponding
		direction~\begin{math} e = e_{i} \end{math}. For \begin{math} z \in e^{\perp} \end{math}
		put~\begin{math} r = \lvert z \rvert \end{math}. Starting from~\begin{math} P \end{math}
		above~\begin{math} x \end{math}, lift the segment \begin{math} x + tz \end{math}
		for~\begin{math} 0 \le t \le 1 \end{math} while
		\begin{math} P_{t} \in \mathcal{O} = \{L > T/2, \ \lvert N_{P} \cdot e \rvert > \mu_{*}/2\} \cap S \end{math}.
		The speed is at~most~\begin{math} Cr \end{math}, so a~lift that stops short of the
		endpoint reaches the boundary, where~\begin{math} v = 0 \end{math}. We then continue the
		function by~zero. Write \begin{math} \mathbf{1}_{t} \end{math} for the indicator that the
		lift reaches time \begin{math} t \end{math}. At fixed~\begin{math} t \end{math} we can
		reverse the lift, so the map is injective. It preserves
		\begin{math} \dd x = \lvert N_{P} \cdot e \rvert \dd S(P) \end{math} because it acts by
		translation on the base. Fubini's theorem and the Cauchy--Schwarz inequality now give, for
		fixed~\begin{math} z \end{math} and almost~every~\begin{math} P \end{math},
		\begin{equation} \label{eqn:11-7}
			\sup_{0 \le t \le 1} \lvert v(P) - v(P_{t}) \rvert^{2}
			\le Cr^{2} E, \qquad
			E = \int_{0}^{1} \mathbf{1}_{t} \lvert \nabla_{S}v(P_{t}) \rvert^{2} \dd t .
		\end{equation}
		In the range \begin{math} r \ge c_{2}L(P) \end{math} the speed bound implies
		\begin{math} L(P_{t}) \le L(P) + Cr \le C_{c_{2}}r \end{math}. On the paths where the lift
		is still defined we can therefore change variables by
		\begin{math} P \mapsto P_{t} \end{math} and obtain, for~\begin{math} F \ge 0 \end{math}
		and~\begin{math} \gamma < q \end{math},
		\begin{align*}
			\int_{\mathcal{O}} \int_{r \ge c_{2}L(P)}
			r^{-m - q + \gamma} \mathbf{1}_{t} F(P_{t}) \dd z \dd S(P)
			&\le C \int_{S} F \int_{cL}^{\infty} r^{\gamma - q} \frac{\dd r}{r} \dd S\\
			&\le C_{\gamma} \int_{S} F L^{\gamma - q} \dd S .
		\end{align*}
		
		The inequality \begin{math} \sum_{i} f_{i}(P)f_{i}(Q) \le b(P)b(Q) \end{math} allows us to
		restrict the unsigned integral separately for~each~\begin{math} i \end{math}. We retain
		the lifts that reach the endpoint \begin{math} Q = P_{1}^{ \, z} \end{math} and take the
		normal heights in the ranges \begin{math} \lvert s \rvert \le \sqrt{L(P)} \end{math} and
		\begin{math} \lvert s' \rvert \le \sqrt{L(Q)} \end{math} where both cutoffs
		\begin{math} \chi_{X}, \chi_{Y} \end{math} equal one. The superscript
		\begin{math} z \end{math} distinguishes the endpoint from the first mark. Let
		\begin{math} J_{e}(P) = 1/\lvert N_{P} \cdot e \rvert \end{math} and
		\begin{math} T_{P}z = z - (N_{P} \cdot z)e/(N_{P} \cdot e) \end{math}. In view of
		\begin{math} \lvert T_{P}z \rvert \le Cr \end{math}, we may restrict the integration to
		\begin{math} r \ge c_{2}L(P) \end{math} in~the~plane
		integral~\begin{math} I_{P, s} \end{math} for sufficiently small
		fixed~\begin{math} c_{2} \end{math}. With the~same restriction on the lifts, we have
		\begin{math} \lvert s \rvert + \lvert s' \rvert \le C \sqrt{r} \end{math}. Relative to
		\begin{math} \dd S(P)m_{P}(s) \dd s \dd z \end{math}, the integrals over the lifts and the
		tangent~plane have respective densities
		\begin{align*}
			\mathcal{J} &= \mathbf{1}_{1} v(P)v(Q)J_{e}(Q)
			\int_{\lvert s' \rvert \le \sqrt{L(Q)}}m_{Q}(s')K_{o}(X, Q + s'N_{Q}) \dd s',\\
			\mathcal{J}_{0} &= 2v(P)^{2} W, \qquad
			W = (1 - M(X, P + T_{P}z))K(T_{P}z)J_{e}(P).
		\end{align*}
		The endpoints \begin{math} P, Q \end{math} determine \begin{math} z \end{math} uniquely,
		and \begin{math} J_{e}(P) \dd z \end{math} is the area element on the tangent~plane.
		
		For a~lift reaching the endpoint, write
		\begin{math} B = \min (1, r \int_{0}^{1} \lvert A(P_{t}) \rvert \dd t) \end{math}. We
		integrate the derivative of the normal along the lift and use transversality to obtain
		\begin{align*}
			\lvert J_{e}(Q) - J_{e}(P) \rvert + r^{-1} \lvert Q - P - T_{P}z \rvert &\le C B,\\
			\lvert K_{o}(X, Q + s'N_{Q})J_{e}(Q) - W \rvert
			&\le C r^{-m - q}(B + r^{-1/2}).
		\end{align*}
		Since \begin{math} \dot P_{t} = T_{P_{t}}z \end{math} and
		\begin{math} \lvert N_{P_{t}} - N_{P} \rvert \le CB \end{math}, the first~estimate follows
		on integrating \begin{math} \lvert \dot P_{t} - T_{P}z \rvert \le CrB \end{math}. For the
		second we move the argument of~\begin{math} K \end{math}
		from~\begin{math} T_{P}z \end{math} to \begin{math} Q - P + s'N_{Q} - sN_{P} \end{math}
		and the second argument of~\begin{math} M \end{math}
		from~\begin{math} P + T_{P}z \end{math} to~\begin{math} Q + s'N_{Q} \end{math}. The
		arguments move by at~most \begin{math} C(rB + \sqrt{r}) \end{math} and the horizontal
		separation remains at~least \begin{math} r - C \sqrt{r} \ge r/2 \end{math}. This gives
		\begin{math} \lvert DK \rvert \le Cr^{-m - q - 1} \end{math} and
		\begin{math} \lvert D_{Y}M \rvert \le C/r \end{math} wherever \begin{math} M \end{math}
		varies. The normal estimates above give
		\begin{math} 2 - CL(Q)^{-1/2} \le \int m_{Q} \dd s' \le C \end{math}. Thus on a~complete lift
		we have
		\begin{align*}
			J_{e}(Q) \int m_{Q}(s')K_{o}(X, Q + s'N_{Q}) \dd s'
			&\ge 2W - Cr^{-m - q} \big(B + r^{-1/2} + L(Q)^{-1/2} \big).
		\end{align*}
		Here and below we integrate over \begin{math} \lvert s' \rvert \le \sqrt{L(Q)} \end{math}.
		To estimate the error we use \begin{math} 2v(P)v(Q) \le v(P)^{2} + v(Q)^{2} \end{math}
		together with \begin{math} \lvert v(P) - v(Q) \rvert^{2} \le Cr^{2}E \end{math}.
		For~\begin{math} 0 < \tau < 1/2 \end{math} this gives
		\begin{align*}
			v(P)v(Q) &\ge (1 - r^{-\tau})v(P)^{2} - Cr^{\tau} \lvert v(P) - v(Q) \rvert^{2},\\
			\mathcal{J}_{0} - \mathcal{J}
			&\le C r^{-m - q} \big[r^{2 + \tau}E + r^{-\tau}v(P)^{2}\\
			&\hspace{25mm} + \mathbf{1}_{1} \big(Bv(P)^{2} + L(Q)^{-1/2}v(Q)^{2} \big) \big].
		\end{align*}
		In estimating the last~term we used
		\begin{math} v(P)^{2} \le 2v(Q)^{2} + Cr^{2}E \end{math}. If the lift stops short of the
		endpoint, \eqref{eqn:11-7} controls the entire loss. If the lift reaches the endpoint,
		either \begin{math} v(P_{t}) \ge v(P)/2 \end{math} throughout the segment or
		\begin{math} v(P)^{2} \le Cr^{2}E \end{math}. In~either case,
		\begin{equation*}
			Bv(P)^{2} \le Cr^{2} E + 4r \int_{0}^{1} \lvert A(P_{t}) \rvert v(P_{t})^{2} \dd t.
		\end{equation*}
		Using the translation estimate with \begin{math} \gamma = 2 + \tau, -\tau, 1, 0 \end{math}
		and the bound \begin{math} \int m_{P} \dd s \le C \end{math}, we find that the total loss
		is at~most
		\begin{equation*}
			C \int_{S} \big[L^{2 + \tau - q} \lvert \nabla_{S}v \rvert^{2} +
			(L^{-q - \tau} + \lvert A \rvert L^{1 - q} + L^{-q - 1/2})v^{2} \big] \dd S .
		\end{equation*}
		Since~\begin{math} 2 + \tau < q \end{math}, summing over~\begin{math} i \end{math} gives
		the lower~bound
		\begin{equation} \label{eqn:11-8}
			\begin{aligned}
				&2 \int_{S} b^{2} \int_{\lvert s \rvert \le \sqrt{L}}m_{P}(s)I_{P, s} \dd s \dd S\\
				& \qquad -C \int_{S} b^{2} \mathcal{R}_{\tau} \dd S
				-C T^{2 - q + \tau} \sum_{i} \int_{S} \lvert \nabla_{S} f_{i} \rvert^{2} \dd S .
			\end{aligned}
		\end{equation}
		Substituting \eqref{eqn:11-6} and~\eqref{eqn:11-8} into~\eqref{eqn:11-5}, we see that the
		two plane integrals cancel. We are left with
		\begin{equation} \label{eqn:11-9}
			\begin{aligned}
				&(\kappa - \delta) \int_{S} \lvert A \rvert^{2} b^{2} \dd S
				+c_{1} \int_{S} \D b^{2} \dd S + \mathcal{I}\\
				& \quad \le (\kappa + \delta) \int_{S} \lvert \nabla_{S} b \rvert^{2} \dd S
				+C \int_{S} b^{2} \mathcal{R}_{\tau} \dd S
				+C T^{2 - q + \tau} \sum_{i} \int_{S} \lvert \nabla_{S} f_{i} \rvert^{2} \dd S .
			\end{aligned}
		\end{equation}
		Here~\begin{math} c_{1} = N + p \end{math}. We may set~\begin{math} \mathcal{I} \end{math}
		equal to~zero, or retain the unsigned integral over any family of ordered pairs disjoint
		from the pairs already counted in~\eqref{eqn:11-8}.
		
		\step{The second intersection}
		Let~\begin{math} f_{1}, f_{2} \end{math} be the lifts of~\begin{math} f \end{math} to the
		two sheets, and take \begin{math} e_{1} = e_{2} = e \end{math},
		\begin{math} \tau = \sigma \end{math} and \begin{math} \delta = \kappa/8 \end{math}.
		For~\begin{math} P = P_{1} \end{math} we now lift from~\begin{math} P_{2} \end{math}
		to~\begin{math} Q \end{math} with \begin{math} d \le \lvert z \rvert \le 2d \end{math}. The
		pair~\begin{math} (P_{1}, Q) \end{math} cannot have contributed to~\eqref{eqn:11-8}, for
		otherwise the reverse lift of the segment from~\begin{math} Q \end{math} would end at both
		\begin{math} P_{1} \end{math} and~\begin{math} P_{2} \end{math}. Each pair is counted only
		once, since~\begin{math} P_{1} \end{math} determines \begin{math} P_{2} \end{math} and the
		endpoints \begin{math} P_{1}, Q \end{math} determine \begin{math} z \end{math}.
		From~\eqref{eqn:6-1} we obtain \begin{math} d \ge \mu_{*}D(P_{i}) \end{math} and
		\begin{math} L(P_{i}) \le 1 + d/\mu_{*} \end{math}. We restrict both normal heights
		to~\begin{math} [-1, 1] \end{math}. The horizontal separation and the speed bound then
		give \begin{math} \lvert X - Y \rvert \asymp d \end{math} and~\begin{math} M = 0 \end{math}
		for small~\begin{math} \alpha \end{math} and large~\begin{math} T \end{math}. Comparison
		with the layer bounds both normal integrals away from~zero. Using
		\begin{math} f_{1}(P_{1}) = f_{2}(P_{2}) = f \end{math}, we find
		\begin{align*}
			b(P_{1})b(Q) &\ge f f_{2}(Q)
			\ge \tfrac{1}{2} f^{2} - \tfrac{1}{2} \lvert f_{2}(P_{2}) - f_{2}(Q) \rvert^{2},\\
			\int_{d \le \lvert z \rvert \le 2d} \lvert z \rvert^{-m - q} \dd z
			&= \frac{m \omega_{m}}{q}(1 - 2^{-q})d^{-q}.
		\end{align*}
		For a~lift that stops early we put~\begin{math} f_{2}(Q) = 0 \end{math}, in which case the
		lower~bound vanishes. In the error~term we enlarge the annulus
		to~\begin{math} r \ge 1 \end{math}. We then apply~\eqref{eqn:11-7}
		at~\begin{math} P_{2} \end{math} and translate in the projected coordinates to obtain
		\begin{equation*}
			\mathcal{I} \ge c \int f^{2} d^{-q} \dd x
			-C \int_{1}^{\infty} r^{2 - q} \frac{\dd r}{r} \int_{S} \lvert \nabla_{S} f_{2} \rvert^{2} \dd S .
		\end{equation*}
		The radial integral in the error~term is finite, as
		\begin{math} \int_{1}^{\infty} r^{1 - q} \dd r = 1/(q - 2) \end{math}. Now
		\begin{math} b = \lvert (f_{1}, f_{2}) \rvert \end{math} implies
		\begin{math} \lvert \nabla_{S} b \rvert^{2} \le \sum_{i} \lvert \nabla_{S} f_{i} \rvert^{2} \end{math},
		while projection onto the base gives
		\begin{math} \lvert \nabla_{S} f_{i} \rvert \le \lvert \nabla_{x} f \rvert \end{math} and
		\begin{math} \dd x = \lvert N_{P_{i}} \cdot e \rvert \dd S_{i} \asymp \dd S_{i} \end{math}.
		We drop the curvature term from~\eqref{eqn:11-9} and use these bounds to
		obtain~\eqref{eqn:11-4}.
	\end{proof}
	
	\subsection{The gain from consecutive crossings}\label{subsec:11-3}
	For the rest of this section assume~\begin{math} m \ge 3 \end{math}
	and~\begin{math} L < \infty \end{math}. We follow the argument of Gui, Jin, Liu, Wang, Wei
	and Zhao~\cite[\S\S7--10]{G} with a~weight depending on the mean separation
	\begin{math} g \end{math}. By~\textbf{\cref{lem:2-4}} we may take
	\begin{math} 0 < b < \layer'(0)/4 \end{math} in the definition of~\begin{math} S_{b} \end{math}.
	Fix a~unit vector~\begin{math} e \end{math}, a~number~\begin{math} 0 < \mu_{*} < 1 \end{math} and
	an integer~\begin{math} k = \ell + 1 \ge 2 \end{math}. With~\begin{math} T \end{math}
	as~in~\textbf{\cref{lem:11-2}}, choose~\begin{math} T_{1} \end{math} so~that
	\begin{math} 10^{-1/q}T_{1} \ge T \end{math} and
	\begin{math} \mu_{*}(T_{1} - 1) > 1 \end{math}, and put
	\begin{math} D_{c} = (T_{1}/L)^{q} \end{math}.
	
	We call a~zero admissible if~\begin{math} D_{c} \le 1 \end{math} and
	\begin{math} \lvert N_{P} \cdot e \rvert \ge \mu_{*} \end{math}. We count only admissible
	zeros. Even the weaker condition \begin{math} D_{c} \le 10 \end{math}
	implies~\begin{math} L \ge T \end{math}. At a~zero~\begin{math} P \end{math} this
	gives~\begin{math} D(P) \ge T - 1 \end{math} and
	\begin{math} \lvert Du(P) \rvert \ge 2b \end{math} by~\textbf{\cref{lem:6-1}} for~all
	sufficiently large~\begin{math} T \end{math}. By~\eqref{eqn:6-1} any two admissible zeros
	on a~line parallel to~\begin{math} e \end{math} satisfy
	\begin{math} \lvert P - Q \rvert \ge \mu_{*}D(P) \ge \mu_{*}(T_{1} - 1) > 1 \end{math}.
	
	Order these simple crossings by increasing height, skipping the intervening inadmissible
	zeros. A~tuple of~\begin{math} k \end{math} consecutive crossings is determined by any one
	entry and its position.
	
	To see that the ordered heights are measurable, observe that the first
	\begin{math} j \end{math} successors are within distance~\begin{math} H \end{math}
	precisely when we can find~\begin{math} j \end{math} admissible heights
	in~\begin{math} [1, H] \end{math} relative to the given point and separated by gaps of
	at~least one. These are closed conditions on a~compact set of heights.
	
	We adopt the notation of~\cite[\S7]{G} and write
	\begin{align*}
		P_{i} = x + r_{i} e, \quad r_{1} < \cdots < r_{k}, \quad
		d_{i} = r_{i + 1} - r_{i}, \quad t = r_{k} - r_{1}, \quad g = t/\ell,\\
		p_{i} = \nabla_{x} r_{i}, \qquad B(p) = p/\sqrt{1 + \lvert p \rvert^{2}}.
	\end{align*}
	Since each~\begin{math} P_{i} \end{math} lies within distance~\begin{math} t \end{math} of
	another point of the tuple on the~same line, the definition of~\begin{math} L \end{math}
	and Jensen's inequality give
	\begin{equation*}
		L(P_{i}) \le 1 + t/\mu_{*} \le C \ell g, \qquad
		g^{-q} = \left(\ell^{-1} \sum_{i = 1}^{\ell} d_{i} \right)^{-q}
		\le \ell^{-1} \sum_{i = 1}^{\ell} d_{i}^{-q}
	\end{equation*}
	where we used the convexity of \begin{math} v \mapsto v^{-q} \end{math}
	for~\begin{math} v > 0 \end{math}.
	
	\begin{lemma} \label{lem:11-3}
		Consider the open charts on which the~\begin{math} k \end{math} intersections vary
		smoothly and remain consecutive. Let~\begin{math} v \ge 0 \end{math} be a~Lipschitz
		function compactly supported on these charts and put
		\begin{math} f = \sqrt{g} \, v \end{math}. Then
		\begin{align}
			\left\lvert \int \frac{B(p_{k}) - B(p_{1})}{\ell} \cdot \nabla_{x}(v^{2}) \dd x \right\rvert
			&\le \frac{C}{\ell} \int (g \lvert \nabla_{x}v \rvert^{2} + \lvert \nabla_{x} f \rvert^{2}) \dd x \notag\\
			& \quad +C_{k} \int f^{2} \sum_{i = 1}^{k} \mathcal{R}(P_{i}) \dd x .
			\label{eqn:11-10}
		\end{align}
		Here~\begin{math} C \end{math} is independent of the number~\begin{math} k \end{math} of
		intersections.
	\end{lemma}
	
	\begin{proof}
		Extend the upward normal
		\begin{math} \widehat{N}_{i} = (e - p_{i})/\sqrt{1 + \lvert p_{i} \rvert^{2}} \end{math} to
		be constant in the height variable. Its tangential divergence is given by
		\begin{math} \tr D_{S} \widehat{N}_{i} = -\Div_{x} B(p_{i}) \end{math}. If we extend the
		lift~\begin{math} v_{i} \end{math} by~zero, then
		\begin{math} \lvert \nabla_{S}v_{i} \rvert \le \lvert \nabla_{x}v \rvert \end{math} and
		\begin{math} \dd x = \lvert N_{P_{i}} \cdot e \rvert \dd S \asymp \dd S \end{math}. We may
		therefore integrate by parts on the charts and apply~\textbf{\cref{lem:11-1}} with
		\begin{math} L(P_{i}) \le C \ell g \end{math} to find
		\begin{align*}
			\left\lvert \int B(p_{i}) \cdot \nabla_{x}(v^{2}) \dd x \right\rvert
			&\le \int_{S} \lvert H \rvert v_{i}^{2} \dd S\\
			&\le C \int \big[g \lvert \nabla_{x}v \rvert^{2} + f^{2}(\D(P_{i}) + g^{-q}) \big] \dd x\\
			& \quad +C_{k} \int f^{2} \mathcal{R}(P_{i}) \dd x .
		\end{align*}
		The derivatives falling on the partition of unity cancel upon summation. Each mark
		determines the entire tuple, which allows us to use~\begin{math} f \end{math} as a~test
		function for~any pair of marks. We apply~\textbf{\cref{lem:11-2}} first to the endpoints
		and then to each of the~\begin{math} \ell \end{math} successive pairs. Averaging the
		latter estimates and using convexity, we obtain
		\begin{align*}
			&\int f^{2}(\D(P_{1}) + \D(P_{k}) + g^{-q}) \dd x\\
			& \quad \le \int f^{2} \left(\D(P_{1}) + \D(P_{k})
			+\ell^{-1} \sum_{i = 1}^{\ell}d_{i}^{-q} \right) \dd x\\
			& \quad \le C \int \left[\lvert \nabla_{x} f \rvert^{2} +
			f^{2} \sum_{i = 1}^{k} \mathcal{R}(P_{i}) \right] \dd x .
		\end{align*}
		Adding the two endpoint estimates and dividing by~\begin{math} \ell \end{math}
		proves~\eqref{eqn:11-10}.
	\end{proof}
	
	\subsection{The geometric cutoffs}\label{subsec:11-4}
	To apply~\textbf{\cref{lem:11-3}}, we define
	\begin{math} y = P_{1}, \ d_{y} = \lvert y \rvert, \ \rho = (R^{2} + d_{y}^{2})^{1/2} \end{math},
	where~\begin{math} R \ge 2 \end{math}. Fix~\begin{math} \mu_{*} = 1/2 \end{math} and choose
	\begin{math} r_{0}, \omega_{*} > 0 \end{math} so~that
	\begin{math} \arctan r_{0} + \omega_{*} < \arccos \mu_{*} \end{math} and
	\begin{math} r_{0}\tan \omega_{*} < 1/2 \end{math}. Set
	\begin{math} \mu_{c} = (1 + r_{0}^{2})^{-1/2} \end{math}. We adapt the lifts
	of~\cite[\S8]{G}. Projecting the coordinate vectors onto~\begin{math} e^{\perp} \end{math}
	for~every~\begin{math} e \end{math} allows us to use a~partition of unity only
	in~\begin{math} t \end{math}. As in~\textbf{\cref{prop:10-1}},
	\begin{math} \mu = \HH^{m}\lfloor S_{b} \end{math}.
	We write \begin{math} \mu(P, e) = \lvert N_{P} \cdot e \rvert \end{math} and
	\begin{equation*}
		\lvert D_{*} n \rvert = \lvert \nabla_{S}^{e} n \rvert + t^{-1} \lvert \nabla_{e} n \rvert,
		\qquad
		\mathcal{P} = \lvert A \rvert^{4} + \lvert \nabla_{S} A \rvert^{2} + L^{-2q}, \qquad
		M_{s} = \int_{\{s/2 < \lvert P \rvert < 3s\}} \mathcal{P} \dd \mu .
	\end{equation*}
	The first~derivative holds \begin{math} e \end{math} fixed, and the second holds
	\begin{math} y \end{math} fixed. On the cap defined below, we may equivalently
	use~\begin{math} \nabla_{\xi} \end{math} in place of~\begin{math} \nabla_{e} \end{math}. We
	construct a~cutoff \begin{math} 0 \le b_{f} \le 1 \end{math} such~that, for dyadic
	\begin{math} 1 \le D \le 4b_{0}s \end{math} and sufficiently
	small~\begin{math} b_{0} \end{math},
	\begin{equation} \label{eqn:11-11}
		\iint_{s, D} \big((1 - b_{f})^{2} + D^{2} \lvert D_{*} b_{f} \rvert^{2} \big) \le C_{k}D^{4} M_{s} .
	\end{equation}
	We integrate over consecutive tuples satisfying \begin{math} s \le d_{y} < 2s \end{math}
	and \begin{math} D/2 \le t \le 2D \end{math} with respect to
	\begin{math} \dd S(y) \dd \sigma(e) \end{math}, using normalized spherical area. The
	first~term includes boundary tuples, and we take derivatives on the open charts.
	
	\step{A cutoff at one intersection}
	Let~\begin{math} d \ge 1 \end{math} be dyadic. Fix~\begin{math} P \in S \end{math}
	satisfying \begin{math} D_{c} \le 2 \end{math} and
	\begin{math} \mu(P, e) \ge \mu_{*}/2 \end{math}. For~each
	\begin{math} v = \pm (I - e \otimes e)e_{j} \end{math},
	\begin{math} 1 \le j \le N \end{math}, lift the projected segment starting
	at~\begin{math} P \end{math}. Write
	\begin{equation*}
		P_{a} = P + av + \lambda_{a} e \in S, \quad \lambda_{0} = 0, \qquad
		Q = \lvert A \rvert + D_{c}, \qquad J_{a} = \int_{0}^{a} Q(P_{b}) \dd b .
	\end{equation*}
	We stop the lift at~\begin{math} a_{v} \end{math} when
	either~\begin{math} a = C_{*}d \end{math} or \begin{math} J_{a} = \epsilon \end{math} first
	holds. As long as \begin{math} \mu(P_{a}, e) \ge \mu_{*}/4 \end{math}, it follows
	from~\eqref{eqn:6-2} that
	\begin{align*}
		\lvert \dot P_{a} \rvert &\le 4/\mu_{*},
		\qquad \lvert (D_{c}(P_{a}))' \rvert \le qD_{c}(P_{a}) \lvert \dot P_{a} \rvert/L(P_{a})
		\quad \textnormal{a.e.},\\
		\lvert N_{P_{a}} - N_{P} \rvert + \lvert D_{c}(P_{a}) - D_{c}(P) \rvert
		&\le \int_{0}^{a} (\lvert A \rvert + qD_{c})(P_{b}) \lvert \dot P_{b} \rvert \dd b \le C J_{a} .
	\end{align*}
	For sufficiently small~\begin{math} \epsilon \end{math}, the lift remains in the region
	\begin{math} \mu > \mu_{*}/4 \end{math}, \begin{math} D_{c} < 3 \end{math}. Closed bounded
	subsets separated from the boundary of this region are compact regular patches, so the lift
	continues up~to~\begin{math} a_{v} \end{math}.
	
	We take \begin{math} \zeta = \zeta(D_{c}, \mu) \end{math} smooth, identically one near the
	closed~set defined by the admissibility conditions and supported in the region
	\begin{math} D_{c} < 2 \end{math}, \begin{math} \mu > \mu_{*}/2 \end{math}. We choose all
	cutoffs with values in~\begin{math} [0, 1] \end{math} and put
	\begin{equation*}
		B_{v} = (J_{a_{v}}/\epsilon)^{2}, \qquad
		B_{d} = \min \{1, \, 2D_{c} + 2\max_{v} B_{v}\}, \qquad
		H_{d}(P, e) = \zeta B_{d} ,
	\end{equation*}
	with the convention that we extend by~zero. To check local Lipschitz continuity on the
	respective domains, suppose first that~\begin{math} J_{a} \end{math} attains
	\begin{math} \epsilon \end{math} before \begin{math} C_{*}d \end{math}. It exceeds
	\begin{math} \epsilon \end{math} shortly afterwards since~\begin{math} Q > 0 \end{math}, so
	nearby lifts also reach the threshold. In the remaining case we can continue nearby lifts
	to~\begin{math} C_{*}d \end{math} and truncate \begin{math} J_{C_{*}d} \end{math}
	at~\begin{math} \epsilon \end{math}.
	
	By construction, \begin{math} H_{d} = 1 \end{math} in a neighborhood of any admissible
	point at which~\begin{math} D_{c} = 1 \end{math}. We next consider two admissible points on
	the line at distance at~most~\begin{math} 2d \end{math} from one another. If their normal
	lines make an angle of at~least~\begin{math} \omega_{*} \end{math}, we claim
	that~\begin{math} H_{d} = 1 \end{math} in a neighborhood of~one of the two~points. To prove
	the claim, denote the slopes at the lower and upper points
	by~\begin{math} p_{-}, p_{+} \end{math}, respectively. We have
	\begin{equation*}
		\max_{v} (p_{-} - p_{+}) \cdot v
		\ge \lvert p_{-} - p_{+} \rvert/\sqrt{N}
		\ge 2 \sin (\omega_{*}/2)/\sqrt{N} = :c_{\mathrm{ang}} ,
	\end{equation*}
	because the map \begin{math} p \mapsto (e - p)/\sqrt{1 + \lvert p \rvert^{2}} \end{math}
	is~\begin{math} 1 \end{math}-Lipschitz. Were both lifts in the chosen direction to reach
	\begin{math} C_{*}d \end{math} with \begin{math} J_{a} \le \epsilon \end{math}, each slope
	would vary by at~most \begin{math} C \epsilon < c_{\mathrm{ang}}/4 \end{math}. The difference
	between the upper and lower heights would then have derivative at~most
	\begin{math} -c_{\mathrm{ang}}/2 \end{math}. With \begin{math} C_{*} = 6/c_{\mathrm{ang}} \end{math}
	the lifts would intersect, contrary to uniqueness of the reverse lift.
	
	\step{The integral estimate}
	We denote by \begin{math} \lvert \mathcal{D}_{d} \cdot \rvert \end{math} the derivative
	norm defined above with~\begin{math} t \end{math} replaced by~\begin{math} d \end{math}.
	If~\begin{math} \Pi_{a} \end{math} projects along~\begin{math} e \end{math}
	onto~\begin{math} T_{P_{a}}S \end{math}, differentiation of the lift gives
	\begin{equation*}
		D_{P} P_{a}[X] = \Pi_{a} X, \qquad
		D_{e} P_{a}[\eta] = \Pi_{a}(aD_{e} v[\eta] + \lambda_{a} \eta), \qquad
		\lvert \Pi_{a} \rvert + \lvert \mathcal{D}_{d} P_{a} \rvert \le C .
	\end{equation*}
	Here we used \begin{math} \lvert \lambda_{a} \rvert \le Ca \end{math}. For
	fixed~\begin{math} e, a \end{math} the lift acts locally by translation
	in~\begin{math} e^{\perp} \end{math} coordinates. Fubini's theorem therefore gives the
	chain rule for the Lipschitz function~\begin{math} Q \end{math} almost~everywhere along
	almost~every lift. H\"older's inequality then yields
	\begin{align*}
		B_{v}^{2} &\le C d^{3} \int_{0}^{a_{v}} Q^{4}(P_{a}) \dd a,\\
		\lvert \mathcal{D}_{d} B_{v} \rvert^{2} &\le C \left(\int_{0}^{a_{v}} \lvert \nabla_{S} Q \rvert (P_{a}) \dd a \right)^{2}
		\le C d \int_{0}^{a_{v}} \lvert \nabla_{S} Q \rvert^{2}(P_{a}) \dd a.
	\end{align*}
	Indeed, \begin{math} a_{v} = C_{*}d \end{math} on~\begin{math} B_{v} < 1 \end{math}, and
	the derivative vanishes almost~everywhere on~\begin{math} B_{v} = 1 \end{math}.
	By~\eqref{eqn:6-2}, we have
	\begin{math} Q^{4} + \lvert \nabla_{S} Q \rvert^{2} \le C \mathcal{P} \end{math}
	almost~everywhere. To estimate the derivative of~\begin{math} \zeta \end{math}, we use
	\begin{equation*}
		d^{2}B_{d}^{2} \lvert \mathcal{D}_{d} \zeta \rvert^{2}
		\le C B_{d}^{2}(1 + d^{2} \lvert A \rvert^{2} + d^{2}D_{c}^{2})
		\le C B_{d}^{2} + C d^{4} \mathcal{P} .
	\end{equation*}
	We also use
	\begin{math} D_{c}^{2} + \lvert \nabla_{S} D_{c} \rvert^{2} \le C L^{-2q} \end{math}.
	Fix~\begin{math} e, v, a \end{math}. The map \begin{math} P \mapsto P_{a} \end{math} is
	injective by reversal of the lift and preserves \begin{math} \mu(P, e) \dd S(P) \end{math}
	by translation in~\begin{math} e^{\perp} \end{math}. For
	\begin{math} D/4 \le d \le 4D \end{math} and
	\begin{math} s - 3d \le \lvert P \rvert \le 2s + 3d \end{math} the whole path stays in
	\begin{math} s/2 < \lvert P_{a} \rvert < 3s \end{math} if~\begin{math} b_{0} \end{math} is
	sufficiently small. We may therefore integrate along the lifts and use the preceding change
	of variables to obtain
	\begin{equation*}
		\int_{s - 3d \le \lvert P \rvert \le 2s + 3d}
		(H_{d}^{2} + d^{2} \lvert \mathcal{D}_{d} H_{d} \rvert^{2}) \dd S(P)
		\le C(d^{4} + d^{3} C_{*}d)M_{s}.
	\end{equation*}
	
	We combine the cutoffs at different scales using a~smooth
	function~\begin{math} \chi \end{math} equal to~one on~\begin{math} [-2, 2] \end{math} and
	supported in~\begin{math} (-3, 3) \end{math}. We choose a~smooth partition of unity
	\begin{math} \lambda_{d}(t) \end{math} on~\begin{math} t \ge 1 \end{math} subordinate
	to~\begin{math} d/2 < t < 2d \end{math} and satisfying
	\begin{math} \lvert \lambda_{d}' \rvert \le C/d \end{math}, and put
	\begin{align*}
		V_{d}(y, e) &= \max \big(\{0\} \cup
		\{\chi(a/d)H_{d}(P, e): P = y + ae \in S\} \big), \qquad
		1 - b_{f} = \sum_{d} \lambda_{d}(t)V_{d}(y, e).
	\end{align*}
	By compactness and transversality on the support, only finitely many branches enter the
	maximum locally. On each such branch and also for~\begin{math} a = t \end{math}, we
	differentiate \begin{math} P = y + ae \end{math} and use
	\begin{math} N_{P} \cdot \dd P = 0 \end{math} to obtain
	\begin{equation*}
		\dd a = - \frac{N_{P} \cdot (\dd y + a \dd e)}{N_{P} \cdot e},
		\qquad \lvert D_{*}a \rvert \le C.
	\end{equation*}
	It follows that~\begin{math} V_{d} \end{math} is locally Lipschitz. Almost~everywhere its
	derivative can be computed on a~maximizing branch. Using also the bound
	\begin{math} \lvert D_{*} \lambda_{d} \rvert \le C/D \end{math} for the partition of unity,
	we can majorize the integrand in~\eqref{eqn:11-11} by
	\begin{align*}
		C \sum_{D/4 \le d \le 4D}\ \sum_{\substack{P = y + ae, \ \lvert a \rvert \le 3d\\ \zeta(D_{c}(P), \mu(P, e)) > 0}}
		(H_{d}^{2} + d^{2} \lvert \mathcal{D}_{d} H_{d} \rvert^{2})(P, e)
	\end{align*}
	on the contributing branches. For fixed~\begin{math} e \end{math} we change variables on
	each branch using \begin{math} \mu(y, e) \dd S(y) = \mu(P, e) \dd S(P) \end{math}. If
	a~point~\begin{math} P \end{math} occurs \begin{math} j \end{math} times, all the
	corresponding intervals lie within distance~\begin{math} 14D \end{math}
	of~\begin{math} P \end{math}. Each gap between successive admissible crossings belongs to
	at~most~\begin{math} \ell \end{math} intervals, so summing their lengths gives
	\begin{math} jD/2 \le 28D \ell \end{math}. With this multiplicity bound the preceding
	integral estimate yields~\eqref{eqn:11-11}.
	
	\step{Support in the open charts}
	The maximum remains continuous in~\begin{math} (y, e, t) \end{math} when an intersection
	becomes admissible. If \begin{math} \mu(y, e) \ge \mu_{c} \end{math} and
	\begin{math} \mu(P, e) = \mu_{*} \end{math} at an admissible point of the segment, its
	normal~line makes an angle of at~least
	\begin{math} \arccos \mu_{*} - \arctan r_{0} > \omega_{*} \end{math} with the first
	normal~line. As~\begin{math} t < 2d \end{math} at each contributing scale, we
	have~\begin{math} b_{f} = 0 \end{math}. The cutoff also vanishes
	if~\begin{math} D_{c} = 1 \end{math} at any admissible point of the segment. Consider now
	a~sequence of tuples with~\begin{math} b_{f} \ge 1/4 \end{math} converging in the closed
	cap. Both admissibility inequalities are strict at every admissible intersection of the
	limiting segment, and the~\begin{math} k \end{math} limiting points are distinct.
	Simplicity would force any additional admissible intersection of the limiting segment to
	persist along the sequence. Conversely, compactness of the segment, closedness of the
	admissibility conditions and local uniqueness at the~\begin{math} k \end{math} points rule
	out new admissible crossings nearby. The limit thus lies in an open chart.
	
	For~\begin{math} G \ge 2 \end{math} and \begin{math} B_{\mathrm{out}} \ge 2R \end{math} we use
	a~smooth cutoff~\begin{math} \beta_{c} \end{math} satisfying
	\begin{math} \beta_{c} = 1 \end{math} on~\begin{math} [0, c/2] \end{math},
	\begin{math} \beta_{c} = 0 \end{math} on~\begin{math} [c, \infty) \end{math} and
	\begin{math} \lvert \beta_{c}' \rvert \le C/c \end{math}. Following \cite[\S8]{G}, we define
	\begin{equation*}
		n = \Xi \left(b_{f} \, \beta_{b_{0}}((G + t)/d_{y})
		\, \beta_{2}(t \lvert A(y) \rvert) \, \beta_{2}(\rho/B_{\mathrm{out}}) \right),
	\end{equation*}
	where the spatial factor is taken to be zero at the~origin.
	Here~\begin{math} \Xi \end{math} is smooth and nondecreasing, equal to~zero below
	\begin{math} 1/4 \end{math} and to~one above~\begin{math} 3/4 \end{math}. On the support in
	the first cap we have
	\begin{math} t \lvert A \rvert \le 2, \ G + t \le b_{0}d_{y} \end{math}, and the angle
	between the endpoint normal lines is within the prescribed tolerance. On the~same
	set~\begin{math} b_{f} \ge 1/4 \end{math}, \begin{math} \rho \le 2B_{\mathrm{out}} \end{math}
	and \begin{math} t \le 2b_{0}B_{\mathrm{out}} \end{math}. The preceding argument therefore shows
	that multiplying by the cap function gives a~test function compactly supported in the open
	tuple charts.
	
	\subsection{Averaging over directions}\label{subsec:11-5}
	In averaging the inequality of~\textbf{\cref{lem:11-3}} over the
	direction~\begin{math} e \end{math}, we take~\begin{math} \beta = 1/4 \end{math},
	\begin{math} \delta = a \beta/4 \in (0, 1/8) \end{math} and
	\begin{math} d_{*} = m - 2 - \delta > 0 \end{math}. The weights we shall use are
	\begin{equation*}
		\Phi = R^{-\delta} \rho^{-d_{*}}, \qquad
		w(g) = \frac{g^{-1/2}}{1 + (g/G)^{8}}, \qquad
		F(g) = \int_{g}^{\infty} w(v) \dd v.
	\end{equation*}
	The two functions~\begin{math} F, w \end{math} depend only on the mean separation and
	satisfy
	\begin{equation} \label{eqn:11-12}
		\begin{gathered}
			\frac{1}{2} \le -gw'/w \le \frac{17}{2}, \qquad gw \le C F,\\
			F + gw \le C \sqrt{G} \min (1, (G/g)^{15/2}), \qquad
			F \ge c \sqrt{G} \quad \textnormal{if }g \le G/2.
		\end{gathered}
	\end{equation}
	Logarithmic differentiation gives
	\begin{math} -gw'/w = 1/2 + 8(g/G)^{8}/(1 + (g/G)^{8}) \end{math}. To obtain the two lower
	bounds, we integrate over~\begin{math} [g, 2g] \end{math}
	and~\begin{math} [G/2, G] \end{math}, respectively. For the upper~bound we integrate the
	inequality \begin{math} w(v) \le \min (v^{-1/2}, G^{8}v^{-17/2}) \end{math}.
	
	On each of the two caps \begin{math} \lvert N_{y} \cdot e \rvert \ge \mu_{c} \end{math} we
	orient the first normal~\begin{math} \nu \end{math} toward \begin{math} e \end{math}. We
	write \begin{math} \mu_{1} = \nu \cdot e, \ e = \mu_{1}(\nu + \xi) \end{math} with
	\begin{math} \xi \in T_{y}S \end{math} and put \begin{math} b = \chi(\mu_{1}) \end{math},
	where~\begin{math} \chi \end{math} is smooth, nonnegative and vanishes
	up~to~\begin{math} \mu_{c} \end{math}, with \begin{math} (\chi^{2})' > 0 \end{math}
	on~\begin{math} (\mu_{c}, 1] \end{math}. One possible choice is
	\begin{math} \chi(v) = \exp (-1/(v - \mu_{c})) \end{math}
	above~\begin{math} \mu_{c} \end{math}. In what follows~\begin{math} b \end{math} denotes
	only this cap function. We use the test~function
	\begin{math} v = \sqrt{\Phi w(g)} \, bn \end{math} and write
	\begin{math} \nabla_{S} = \nabla_{S}^{e} \end{math}. The double integrals below use
	\begin{math} \dd S(y) \dd \sigma(e) \end{math} over both disjoint caps.
	With~\begin{math} U \end{math} denoting the weighted count, we set
	\begin{align*}
		U &= \iint \rho^{-2} \Phi F b^{2}n^{2}, \qquad
		V = \iint \Phi(-w')b^{2}n^{2} \lvert \nabla_{S} g \rvert^{2},\\
		Z_{0} &= \iint \Phi(F + gw) \lvert D_{*} n \rvert^{2}, \qquad
		D_{b} = \iint \Phi gw n^{2} \lvert \nabla_{S} b \rvert^{2},\\
		E_{3} &= \ell^{2} \iint_{\supp (bn)}
		\Phi g^{3}w \bigl(\lvert \nabla_{S} A \rvert^{2} + \lvert A \rvert^{4} + \lvert A \rvert^{2}/\rho^{2}\bigr),\\
		E_{H} &= \iint_{\supp (bn)} \Phi F H^{2}, \qquad
		E_{\mathrm{frac}} = \iint_{\supp (bn)} \Phi gw
		\sum_{i = 1}^{k} \mathcal{R}(P_{i}).
	\end{align*}
	We integrate terms involving the cutoff or its derivatives only over the closed cap.
	In~\begin{math} D_{b} \end{math} the derivative of the cap function carries the
	weight~\begin{math} gw \end{math}.
	
	\step{The integral in projected coordinates}
	We write \begin{math} \langle \cdot \rangle \end{math} for angular averaging and define
	\begin{equation*}
		I = - \int \ell^{-1}(B(p_{k}) - B(p_{1})) \cdot \nabla_{x}(v^{2}) \dd x .
	\end{equation*}
	With~\begin{math} f=\sqrt g\,v \end{math}, let~\begin{math} \lambda=-gw'(g)/w(g) \end{math}. By~\eqref{eqn:11-12},
	\begin{equation*}
		g\frac{(w')^2}{w}+\frac{((gw)')^2}{gw}
		=\left(\lambda+\frac{(1-\lambda)^2}{\lambda}\right)(-w')
		\le C(-w').
	\end{equation*}
	Since~\begin{math} \lvert\nabla_S\log\Phi\rvert\le C/\rho \end{math} and~\begin{math} gw\le CF \end{math},
	differentiating~\begin{math} v=\sqrt{\Phi w}\,bn \end{math} and~\begin{math} f=\sqrt{\Phi gw}\,bn \end{math} yields
	\begin{align*}
		g\lvert\nabla_S v\rvert^2+\lvert\nabla_S f\rvert^2
		&\le C\Phi b^2n^2\left(\rho^{-2}F+(-w')\lvert\nabla_S g\rvert^2\right)\\
		&\quad+C\Phi gw\left(n^2\lvert\nabla_S b\rvert^2+b^2\lvert\nabla_S n\rvert^2\right).
	\end{align*}
	By the graph metric, \begin{math} \mu_1\lvert\nabla_x v\rvert\le\lvert\nabla_S v\rvert \end{math},
	and the same holds for~\begin{math} f \end{math}. Since~\begin{math} \dd x=\mu_1\dd S \end{math} and~\begin{math} \mu_1\ge\mu_c \end{math},
	averaging~\eqref{eqn:11-10} yields
	\begin{equation} \label{eqn:11-13}
		\lvert \langle I \rangle \rvert \le (C/\ell)(U + V + D_{b} + Z_{0}) + C_{k} E_{\mathrm{frac}}.
	\end{equation}
	
	\step{The radial terms}
	We use the fixed direction estimate in~\cite[\S9.3, (9.8)]{G}.
	With the weights in~\eqref{eqn:11-12} and~\begin{math} b_0 \end{math} sufficiently small, its
	angular average reads
	\begin{equation} \label{eqn:11-14}
		c(U + V) \le \langle I + X_{1} + X_{2} \rangle + C Z_{0} + C E_{H} ,
	\end{equation}
	where the terms \begin{math} X_{1}, X_{2} \end{math} arise from differentiation of the
	angular factors. At the last intersection we choose the
	normal~\begin{math} \widehat{\nu} \end{math} pointing toward \begin{math} e \end{math} and
	write \begin{math} \gamma = \widehat{\nu} \cdot e \end{math} and
	\begin{math} s_{0} = 1 - \nu \cdot \widehat{\nu} \end{math}. The vector field and the two
	angular terms are given by
	\begin{align*}
		T &= \mu_{1} \gamma \nabla_{S} g - \ell^{-1} \mu_{1}s_{0} \xi,\\
		X_{1} &= \int \Phi w n^{2} T \cdot \nabla_{S}(b^{2}) \dd S(y),\\
		X_{2} &= -d_{*} \int \Phi F n^{2} \nabla_{S} \log \rho \cdot
		\nabla_{S}(\mu_{1}^{2} b^{2}) \dd S(y).
	\end{align*}
	We check the changes of weights in this estimate. Since
	\begin{math} \arctan r_0+\omega_*<\arccos\mu_* \end{math}, the endpoint normals oriented
	toward~\begin{math} e \end{math} satisfy~\begin{math} \nu\cdot\widehat\nu\ge\cos\omega_* \end{math} and
	\begin{math} \mu_1,\gamma\ge\mu_* \end{math}. By the projection identities
	in~\cite[\S9.3, pp.~92--93]{G},
	\begin{align*}
		I&=-\int T\cdot\nabla_S(v^2)\dd S,\qquad
		T\cdot\nabla_S g=\frac{\gamma(\gamma+\mu_1)}{1+\nu\cdot\widehat\nu}
		\lvert\nabla_S g\rvert^2,\\
		\lvert T\rvert&\le C\lvert\nabla_S g\rvert,\qquad
		\lvert T-\mu_1^2\nabla_S g\rvert\le C\ell\lvert\nabla_S g\rvert^2 .
	\end{align*}
	The proof of~\cite[(9.8)]{G} uses~\begin{math} F'=-w \end{math} and the following two bounds
	on the weight. By~\eqref{eqn:11-12} we have
	\begin{equation*}
		\frac{w^2}{-w'}\le 2gw,\qquad
		\frac{\ell w}{\rho}\le\frac{2t}{\rho}(-w')\le 2b_0(-w').
	\end{equation*}
	For the radial factor we apply~\cite[(9.7)]{G} with center at the origin,
	\begin{math} \tau=\log\rho \end{math} and multiplier~\begin{math} \mu_1^2 b^2 n^2 \end{math}. With~\begin{math} H_\nu=\tr(D_S\nu) \end{math},
	\begin{align*}
		\frac{\rho^2}{\Phi}\Div_S(\Phi\nabla_S\tau)
		&=\delta+(m-\delta)\frac{R^2+(y\cdot\nu)^2}{\rho^2}-H_\nu\,y\cdot\nu\\
		&\ge\delta-\frac{\rho^2 H^2}{4(m-\delta)} .
	\end{align*}
	The derivative of~\begin{math} \mu_1^2 b^2 \end{math} contributes~\begin{math} -X_2 \end{math}. The terms with
	\begin{math} \nabla_S n \end{math} are bounded after averaging by
	\begin{math} C(\sqrt{U}+\sqrt{V})\sqrt{Z_0} \end{math}. Hence, for some~\begin{math} c_1,c_2>0 \end{math},
	\begin{equation*}
		\langle I+X_1+X_2\rangle
		\ge c_1U+(c_2-Cb_0)V-CE_H-C(\sqrt{U}+\sqrt{V})\sqrt{Z_0}.
	\end{equation*}
	Taking~\begin{math} Cb_0\le c_2/2 \end{math} and applying Young's inequality proves~\eqref{eqn:11-14}
	with constants independent of~\begin{math} \ell \end{math} and~\begin{math} G \end{math}.
	
	\step{Angular derivatives of the cap}
	With \begin{math} h_{0} = \mu_{1} t \end{math} and
	\begin{math} \mu_{c} = (1 + r_{0}^{2})^{-1/2} \end{math}, we define
	\begin{equation*}
		J_{\ell} = \ell^{-1} \int_{\mu_{c}}^{\mu_{1}}
		v^{m}(\chi^{2})'(v) w(h_{0}/(\ell v)) \dd v, \qquad
		\mathcal{C} = \iint \Phi n^{2} h_{0} \mu_{1}^{-m - 1}J_{\ell} \lvert A \rvert^{2} .
	\end{equation*}
	On the inner cap \begin{math} \lvert \xi \rvert \le r_{0}/2 \end{math} we have
	\begin{math} \mu_{1} \ge (1 + r_{0}^{2}/4)^{-1/2} = :\mu_{0} > \mu_{c} \end{math}. Using
	this fixed bound as the upper limit, we deduce from~\eqref{eqn:11-12} that
	\begin{equation*}
		h_{0}J_{\ell} \ge \mu_{1} g \int_{\mu_{c}}^{\mu_{0}}
		v^{m}(\chi^{2})'(v)(v/\mu_{1})^{17/2}w(g) \dd v
		\ge c \, g w(g).
	\end{equation*}
	
	For fixed~\begin{math} y \end{math} write~\begin{math} \xi=r\omega \end{math}, \begin{math} \lvert\omega\rvert=1 \end{math}.
	By the identities in the proof of~\cite[Lemma~9.2]{G},
	\begin{math} \nabla_\xi\log h_0=\mu_1\nabla_S t \end{math} and
	\begin{math} \gamma\nabla_S t=-\widehat\nu^{T} \end{math}. Since~\begin{math} g=h_0/(\ell\mu_1) \end{math}, we have
	\begin{align*}
		\nabla_\xi\log g&=\mu_1\nabla_S t+\mu_1^2\xi,\qquad
		\lvert\nabla_\xi\log g\rvert\le \mu_*^{-1}+r_0,\\
		\partial_r\log(gw)&=(1+gw'/w)\,\omega\cdot\nabla_\xi\log g,\\
		\nabla_\omega g&=r\mu_1 t\big(\nabla_S g-(\omega\cdot\nabla_S g)\omega\big).
	\end{align*}
	In particular, \begin{math} \lvert\partial_r\log(gw)\rvert\le C \end{math} on each component
	of~\begin{math} \{n>0\} \end{math} by~\eqref{eqn:11-12}. Fix
	\begin{math} s \in I_{-} = [r_{0}/4, r_{0}/2] \end{math} and
	\begin{math} r \in I_{+} = [r_{0}/2, r_{0}] \end{math}.
	If~\begin{math} n(r) > 0 \end{math}, let~\begin{math} a \end{math} be the larger
	of~\begin{math} s \end{math} and the left endpoint of the component
	containing~\begin{math} r \end{math}. Then~\begin{math} n(a) = 0 \end{math}
	if~\begin{math} a > s \end{math}, by compact~support of~\begin{math} bn \end{math} away
	from the interior boundaries of the charts. Integrating the logarithmic derivative gives
	\begin{math} (gw)(r) \le e^{Cr_{0}}(gw)(v) \end{math}
	whenever~\begin{math} a < v \le r \end{math}. It follows that
	\begin{align*}
		(gw n^{2})(r) &\le 2(gw)(r) \left(n(a)^{2} + (r - a) \int_{a}^{r} \lvert \partial_{v} n \rvert^{2} \dd v \right)\\
		&\le C(gw n^{2})(s) + C \int_{I_{-} \cup I_{+}}gw \lvert \partial_{v} n \rvert^{2} \dd v ,
	\end{align*}
	where we extend the products by~zero. In integrating with respect
	to~\begin{math} s, r \end{math} we use the fact that the spherical density
	\begin{math} c_{m} \mu_{1}^{m + 1}r^{m - 1} \end{math} is bounded above and away from~zero
	on both intervals. After multiplying by \begin{math} \Phi \lvert A(y) \rvert^{2} \end{math},
	we use \begin{math} \lvert \nabla_{S} b \rvert \le C \lvert A \rvert \end{math} for the cap
	derivative and combine the support bound~\begin{math} t \lvert A \rvert \le 2 \end{math} with
	\begin{math} \lvert \partial_{r} n \rvert \le Ct \lvert D_{*}n \rvert \end{math}. The
	lower~bound on the inner cap then yields
	\begin{equation} \label{eqn:11-15}
		D_{b} \le C \mathcal{C} + C Z_{0} .
	\end{equation}
	
	\step{The curvature contribution}
	We now use~\cite[Lemma 9.2, (9.4)]{G} with~\begin{math} \varpi = w \end{math},
	\begin{math} W(t) = w(t/\ell)/\ell \end{math} and
	\begin{math} \widehat{J} = \mu_{1}^{-m - 1}J_{\ell} \end{math}.
	Here~\begin{math} m \ge 3 \end{math} and~\begin{math} g \ge 1 \end{math}. The
	weight~\begin{math} w \end{math} is positive, nonincreasing and of class
	\begin{math} C^{1} \end{math} by~\eqref{eqn:11-12}. For the radial factor we have
	\begin{math} \lvert \nabla_{S} \log \Phi \rvert = d_{*} \lvert \nabla_{S} \log \rho \rvert \le C/\rho \end{math}.
	By~\textbf{\cref{subsec:11-4}}, the cap lies strictly inside the chart cone
	and~\begin{math} \chi n \end{math} is Lipschitz with compact support in the open charts.
	The normal bounds were checked above. The two endpoints determine~\begin{math} e \end{math} and
	the ordered tuple, so by~\cite[Lemma~9.2(1)]{G} each pair is counted once.
	With~\begin{math} \dd x=\mu_1\dd S(y) \end{math} the two terms on the left
	of~\cite[(9.4)]{G} are~\begin{math} \langle X_1\rangle \end{math} and~\begin{math} \mathcal C \end{math}. Writing
	\begin{math} D_{3} = \lvert \nabla_{S} A \rvert^{2} + \lvert A \rvert^{4} + \lvert A \rvert^{2}/\rho^{2} \end{math},
	we obtain
	\begin{align*}
		\langle X_{1} \rangle + \mathcal{C}
		&\le \epsilon \iint \Phi W b^{2} n^{2} \lvert \nabla_{S} t \rvert^{2}/t
		+C_{\epsilon} \iint \Phi W n^{2} t^{3}D_{3}\\
		& \quad +C_{\epsilon} \iint \Phi W b^{2} \lvert A \rvert^{2}
		(t \lvert \nabla_{\xi} n \rvert^{2} + t^{3} \lvert \nabla_{S} n \rvert^{2}).
	\end{align*}
	The constants do not depend on~\begin{math} \ell, G \end{math}. To estimate the three terms
	on the right, we use~\begin{math} t \lvert A \rvert \le 2 \end{math} and write
	\begin{equation*}
		W \lvert \nabla_{S} t \rvert^{2}/t = w \lvert \nabla_{S}g \rvert^{2}/g, \quad
		Wt^{3} = \ell^{2}g^{3}w, \quad
		Wt^{3} \lvert A \rvert^{2} \le 4gw .
	\end{equation*}
	In view of~\eqref{eqn:11-12} and the definition of~\begin{math} D_{*}n \end{math}, the
	preceding inequality becomes
	\begin{equation*}
		\langle X_{1} \rangle + \mathcal{C} \le \epsilon V + C_{\epsilon}(E_{3} + Z_{0})
	\end{equation*}
	upon adjusting \begin{math} \epsilon \end{math}.
	
	\step{Averaging on a latitude}
	As~in~\cite[\S9]{G}, we hold \begin{math} y, r \end{math} fixed and put
	\begin{math} Y_{1} = \nabla_{S} \log \rho \cdot \nabla_{S}(\mu_{1}^{2}b^{2}) \end{math}.
	With \begin{math} A_{\nu} = D_{S} \nu \end{math} we obtain
	\begin{math} \nabla_{S} \mu_{1} = \mu_{1} r A_{\nu} \omega \end{math},
	so~that~\begin{math} Y_{1} \end{math} depends linearly on~\begin{math} \omega \end{math}
	and satisfies
	\begin{math} \lvert \nabla_{\omega} Y_{1} \rvert \le Cb \lvert A \rvert/\rho \end{math}.
	In~particular, \begin{math} -\Delta_{\mathbb{S}^{m - 1}}Y_{1} = (m - 1)Y_{1} \end{math}. The
	spherical density \begin{math} c_{m} \mu_{1}^{m + 1}r^{m - 1} \end{math} is independent
	of~\begin{math} \omega \end{math}. We may extend~\begin{math} n^{2} F \end{math} by~zero
	across the chart boundaries when~\begin{math} r < r_{0} \end{math}
	because~\begin{math} bn \end{math} has compact~support. Integration by parts on the
	latitude now gives
	\begin{equation*}
		(m - 1) \int n^{2}F Y_{1} \dd \omega
		= \int \nabla_{\omega} Y_{1} \cdot
		(2nF \nabla_{\omega} n - n^{2}w \nabla_{\omega} g) \dd \omega .
	\end{equation*}
	By the formula for~\begin{math} \nabla_\omega g \end{math} above and~\begin{math} t\lvert A\rvert\le2 \end{math}, we have
	\begin{equation*}
		\lvert\nabla_\omega g\rvert\le r\mu_1 t\lvert\nabla_S g\rvert,\quad
		\lvert A\rvert\lvert\nabla_\omega n\rvert\le 2r\lvert D_*n\rvert,\quad
		\frac{t^2 w^2}{-w'}\le2\ell^2g^3w.
	\end{equation*}
	Applying the Cauchy--Schwarz inequality to the two integrals, we obtain
	\begin{equation*}
		\lvert \langle X_{2} \rangle \rvert \le C(U Z_{0})^{1/2} + C(V E_{3})^{1/2}
		\le \epsilon(U + V) + C_{\epsilon}(E_{3} + Z_{0}).
	\end{equation*}
	
	\step{Absorption}
	Combining the last two~estimates with~\eqref{eqn:11-13}, \eqref{eqn:11-14}
	and~\eqref{eqn:11-15} gives
	\begin{equation*}
		(c - 2 \epsilon - C/\ell)(U + V) + (1 - C'/\ell) \mathcal{C}
		\le C_{\epsilon}(E_{3} + Z_{0} + E_{H}) + C_{k} E_{\mathrm{frac}}.
	\end{equation*}
	The constants \begin{math} c, C, C' \end{math} are independent
	of~\begin{math} \ell \end{math} and~\begin{math} G \end{math}. Choosing
	\begin{math} \epsilon < c/8 \end{math}, \begin{math} C/\ell < c/4 \end{math}
	and~\begin{math} C'/\ell < 1/2 \end{math} suffices to absorb the corresponding terms. We
	conclude that
	\begin{equation} \label{eqn:11-16}
		U \le C_{k} \left(Z_{0} + E_{3} + E_{H} + E_{\mathrm{frac}} \right).
	\end{equation}
	We fix~\begin{math} \ell \end{math} and~\begin{math} k = \ell + 1 \end{math} satisfying
	these conditions before choosing~\begin{math} G/R \end{math}.
	
	\subsection{Summation on annuli}\label{subsec:11-6}
	\step{Choice of the radii}
	Set \begin{math} u_{0} = e_{0} + \delta < 1 \end{math}
	and~\begin{math} G = \gamma R \end{math} with \begin{math} 0 < \gamma < 1 \end{math} fixed.
	Assume~\eqref{eqn:8-2}. Then~\begin{math} L(0) < \infty \end{math}
	by~\textbf{\cref{subsec:8-3}}. For~\begin{math} M > 1 \end{math},
	choose~\begin{math} R \ge 1 \end{math} to maximize
	\begin{equation*}
		\frac{s^{-m}V_{0}(s)}{w_{M}(s)}, \qquad
		w_{M}(s) = \max \{1, (s/M)^{u_{0}}\}, \qquad s \ge 1 .
	\end{equation*}
	For~\begin{math} s\ge M \end{math}, by~\eqref{eqn:5-7} we have
	\begin{equation*}
		\frac{s^{-m}V_0(s)}{w_M(s)}
		\le C(N,p,I)(1+\sqrt{E_u})M^{u_0}s^{-\delta}\longrightarrow 0
		\quad\text{as }s\to\infty.
	\end{equation*}
	The quotient is continuous, so it attains its maximum. Then
	as~\begin{math} M \to \infty \end{math},
	\begin{align*}
		K_{*} := R^{-m}V_{0}(R) &\ge \max_{1 \le s \le M}s^{-m}V_{0}(s) \longrightarrow \infty,\\
		s^{-m}V_{0}(s) &\le K_{*} \, \frac{w_{M}(s)}{w_{M}(R)}
		\le K_{*} \max \{1, (s/R)^{u_{0}}\} = :K_{s} .
	\end{align*}
	In~particular, \begin{math} R \to \infty \end{math}. For
	\begin{math} \mathcal{U}_{s} = \{s/2 < \lvert P \rvert < 3s\} \end{math}, we deduce
	from~\textbf{\cref{prop:10-1}} and~\eqref{eqn:6-3} that
	\begin{equation} \label{eqn:11-17}
		\mu(B_{3s}) \le C K_{s} s^{m}, \qquad
		\int_{\mathcal{U}_{s}}(\mathcal{P} + (A^\#)^{4}) \dd \mu
		\le C K_{s} s^{m - 4}.
	\end{equation}
	The area estimate uses \begin{math} K_{6s} \le 6^{u_{0}}K_{s} \end{math}. In what follows
	we sum over the dyadic radii \begin{math} s = 2^{j}G \end{math},
	where~\begin{math} j \ge 0 \end{math} and~\begin{math} G \ge 2 \end{math}. In~particular,
	as~\begin{math} m \ge 3 \end{math}, we have
	\begin{equation*}
		\sum_{G \le s \le 2R}s^{m - 4}
		\le (2R)^{m - 3} \sum_{s \ge G}s^{-1} \le C R^{m - 3}/G .
	\end{equation*}
	
	\step{A lower bound for the number of crossings}
	Our starting point is~\eqref{eqn:6-3}, which gives
	\begin{math} \mu(B_{2R}) \ge cK_{*}R^{m} \end{math} for large~\begin{math} R \end{math}. We
	choose~\begin{math} \gamma \end{math} small compared with~\begin{math} b_{0} \end{math}.
	For~every~\begin{math} y \end{math} the set of directions satisfying
	\begin{math} b \ge c \end{math} has fixed positive measure. We use~\eqref{eqn:11-17} to
	estimate the area lost by requiring \begin{math} \lvert y \rvert \ge 3G/b_{0} \end{math} and
	\begin{math} D_{c}(y) \le 1 \end{math}. This loss is at~most
	\begin{equation*}
		C K_{*}G^{m} + C_{T_{1}} \sum_{G \le s \le 2R} \int_{\mathcal{U}_{s}}L^{-2q} \dd \mu
		\le C K_{*}(G^{m} + R^{m - 3}/G),
	\end{equation*}
	since~\begin{math} D_{c} > 1 \end{math} entails \begin{math} L < T_{1} \end{math}. To count
	successors we return to the full list of admissible intersections on each line. If the list
	contains \begin{math} n' > \ell \end{math} intersections in~\begin{math} B_{2R} \end{math},
	the sum of the spans satisfies
	\begin{equation*}
		\sum_{i = 1}^{n' - \ell}(r_{i + \ell} - r_{i})
		= \sum_{i = 1}^{\ell}(r_{n' - \ell + i} - r_{i}) \le 4 \ell R .
	\end{equation*}
	It follows that, with at~most \begin{math} \ell + 8 \ell R/G \end{math} exceptions, each
	starting point has \begin{math} \ell \end{math} successors in the ball within a~span
	of~\begin{math} G/2 \end{math}. Integrating
	\begin{math} \dd S \le \mu_{*}^{-1} \dd x \end{math} over the projection of the ball and
	then integrating in~\begin{math} e \end{math}, we see that the discarded starting points
	account for at~most \begin{math} C_{k}(1 + \gamma^{-1})R^{m} \end{math}.
	
	On the tuples still under consideration, \begin{math} (G + t)/d_{y} \le b_{0}/2 \end{math}
	and \begin{math} \rho \le \sqrt{5} R \end{math}. Once
	\begin{math} B_{\mathrm{out}} \ge 4R \end{math}, we can have~\begin{math} n < 1 \end{math} only
	if~\begin{math} \lvert A \rvert > 2/G \end{math} or \begin{math} 1 - b_{f} > 1/4 \end{math}.
	The estimates~\eqref{eqn:11-11} and~\eqref{eqn:11-17} bound the measure of this exceptional
	set by
	\begin{equation*}
		C_{k} \sum_{G \le s \le 2R} \Big(G^{4} + \sum_{1 \le D \le \min (G, 4b_{0}s)}D^{4} \Big)M_{s}
		\le C_{k} K_{*}G^{3} R^{m - 3}.
	\end{equation*}
	The sum over~\begin{math} D \end{math} runs through the dyadic scales. To combine the error
	bounds we use the fact that for~\begin{math} G \ge 2 \end{math}
	and~\begin{math} m \ge 3 \end{math},
	\begin{equation*}
		(G/R)^{m} + \frac{1}{GR^{3}} + (G/R)^{3} \le 3 \gamma^{3}.
	\end{equation*}
	Each remaining tuple satisfies \begin{math} F \ge c \sqrt{G} \end{math} and
	\begin{math} \rho^{-2} \Phi \ge c R^{-m} \end{math}. Counting just these tuples in the
	weighted integral, we obtain
	\begin{equation} \label{eqn:11-18}
		\frac{U}{K_{*} \sqrt{G}}
		\ge c - C_{k} \left(\gamma^{3} + \frac{1 + \gamma^{-1}}{K_{*}} \right).
	\end{equation}
	
	\step{The geometric errors}
	On the shell \begin{math} s \le d_{y} < 2s \end{math} we consider only tuples satisfying
	\begin{math} G + t \le b_{0}d_{y} \end{math}, so all marks lie in
	\begin{math} \mathcal{U}_{s} \end{math}. For a~fixed direction~\begin{math} e \end{math},
	each~point occurs at~most once in any given position in the tuple. We can therefore change
	variables by \begin{math} \mu_{1} \dd S(y) = \mu_{i} \dd S(P_{i}) \end{math}, using the
	comparison
	\begin{math} \Phi \asymp \Phi_{s} = R^{-\delta}(R + s)^{2 - m + \delta} \end{math} on the
	shell. At scale~\begin{math} t \asymp D \end{math} we have
	\begin{math} \lvert D_{*}t \rvert \le C \end{math}, and in the region
	\begin{math} 1 \le t \lvert A \rvert \le 2 \end{math} where the curvature cutoff varies we
	obtain
	\begin{equation*}
		\lvert D_{*}(t \lvert A \rvert) \rvert^{2} \le C(D^{2} \lvert \nabla_{S} A \rvert^{2} + \lvert A \rvert^{2})
		\le C D^{2} \mathcal{P}.
	\end{equation*}
	Together with~\eqref{eqn:11-11}, this shows that the integrals of the squared derivatives
	of~\begin{math} b_{f} \end{math} and of the curvature cutoff sum to at~most
	\begin{math} C_{k}D^{2}M_{s} \end{math}. To sum over the scales we use the following
	consequences of~\eqref{eqn:11-12} and~\eqref{eqn:11-17}.
	\begin{align*}
		\sup_{g} g^{3}w + \sum_{D} D^{2} \sup_{t \asymp D}(F + gw)
		&\le C_{k} \sqrt{G} \Big(G^{2} + \sum_{D > G}D^{2}(G/D)^{15/2} \Big)
		\le C_{k} G^{5/2},\\
		\int_{\mathcal{U}_{s}}(\lvert A \rvert^{2} + L^{-q}) \dd \mu
		&\le C \mu(\mathcal{U}_{s})^{1/2}M_{s}^{1/2} \le C K_{s} s^{m - 2}.
	\end{align*}
	The inequality~\begin{math} \rho \ge s \end{math} on the shell gives
	\begin{math} \int_{\mathcal{U}_{s} \cap \{\lvert P \rvert \ge s\}}D_{3} \dd \mu \le C K_{s} s^{m - 4} \end{math}.
	On the support of the derivative of the inner spatial cutoff,
	\begin{math} G + t \ge b_{0}s/2 \end{math} and
	\begin{math} \lvert D_{*}((G + t)/d_{y}) \rvert \le C/s \end{math}. If
	\begin{math} s \ge 4G/b_{0} \end{math}, then
	\begin{math} g = t/\ell \ge b_{0}s/(4 \ell) \end{math}. Thus~\eqref{eqn:11-12} gives
	\begin{equation*}
		F + gw \le C_{k} \sqrt{G}
		\begin{cases}
			1, &G \le s < 4G/b_{0},\\
			(G/s)^{15/2}, &s \ge 4G/b_{0}
		\end{cases}
		\le C'_{k} \sqrt{G}(G/s)^{2}.
	\end{equation*}
	Hence the contribution from this cutoff is at~most
	\begin{equation*}
		C_{k} \Phi_{s} \sqrt{G}(G/s)^{2} s^{-2}K_{s} s^{m}
		= C_{k} \sqrt{G} \, G^{2} \Phi_{s} K_{s} s^{m - 4}.
	\end{equation*}
	It remains to consider the outer transition region
	\begin{math} B \le \rho \le 2B \end{math}, where
	\begin{math} B = B_{\mathrm{out}} \ge 4R \end{math}. Here~\begin{math} s \asymp B \end{math},
	and the derivative of the cutoff is bounded by~\begin{math} C/B \end{math}. We use the
	estimate \begin{math} F + gw \le C_{k} \sqrt{G} \, G^{q} L(y)^{-q} \end{math}, which
	follows from~\eqref{eqn:11-12} in view of \begin{math} L(y) \le C_{k} g \end{math}
	and~\begin{math} q < 15/2 \end{math}. Summing the contributions gives
	\begin{align*}
		\frac{Z_{0} + E_{3}}{K_{*} \sqrt{G}}
		&\le C_{k}G^{2} \sum_{s \ge G} \Phi_{s}(K_{s}/K_{*})s^{m - 4}
		+C_{G, k} \Phi_{B}(K_{B}/K_{*})B^{m - 4}\\
		&\le C_{k} G^{2} \left(\frac{1}{RG}
		+R^{-2} \sum_{s > R}(s/R)^{-2 + \delta + u_{0}} \right)
		+O_{G, R, k}(B^{-2 + \delta + u_{0}})\\
		&\le C_{k} \gamma + o_{B \to \infty}(1),
	\end{align*}
	where we have used \begin{math} -2 + \delta + u_{0} < 0 \end{math} to sum the series and
	pass to the limit.
	
	\step{The fractional terms}
	For the fractional terms we combine \begin{math} L(P_{i}) \le C_{k} g \end{math}
	with~\eqref{eqn:11-12} to obtain the bound
	\begin{math} F + gw \le C_{k} G^{1/2 + \beta} L(P_{i})^{-\beta} \end{math}. Write
	\begin{math} J = (A^\#)^{4} + L^{-2q} \end{math} and
	\begin{math} \lambda_{*} = \frac{1}{4} + \frac{p + \beta}{2q} < 1 \end{math}. Since
	\begin{math} H^{2} \le C L^{-2p} \end{math} at every point under consideration, we obtain
	\begin{align*}
		L^{-\beta}(\mathcal{R} + H^{2})
		&\le C(A^\# + L^{-q/2})L^{-p - \beta} \le C J^{\lambda_{*}},\\
		\int_{\mathcal{U}_{s}}J^{\lambda_{*}} \dd \mu
		&\le \mu(\mathcal{U}_{s})^{1 - \lambda_{*}}
		\left(\int_{\mathcal{U}_{s}}J \dd \mu \right)^{\lambda_{*}}
		\le C K_{s} s^{m - 4 \lambda_{*}}
	\end{align*}
	by~\eqref{eqn:11-17}. Using \begin{math} 2p/q = 1 + e_{0} \end{math},
	\begin{math} 2/q = a \end{math} and~\begin{math} 1 - e_{0} = a \end{math} gives
	\begin{align*}
		\lambda := m - 4 \lambda_{*} &= m - 2 - e_{0} - a \beta \ge a(1 - \beta) > 0,\\
		\lambda + 2 - m + \delta + u_{0} &= 2 \delta - a \beta = -a \beta/2 .
	\end{align*}
	Splitting the dyadic~sum at~\begin{math} R \end{math} gives
	\begin{align*}
		\frac{E_{\mathrm{frac}} + E_{H}}{K_{*} \sqrt{G}}
		&\le C_{k} G^{\beta} \sum_{s \ge G} \Phi_{s}(K_{s}/K_{*})s^{\lambda}\\
		&\le C_{k} G^{\beta} R^{-e_{0} - a \beta}
		\left(\sum_{G \le s \le R}(s/R)^{\lambda} +
		\sum_{s > R}(s/R)^{-a \beta/2} \right)\\
		&\le C'_{k} \gamma^{\beta} R^{-e_{0}(1 - \beta)} \longrightarrow 0 .
	\end{align*}
	Combining~\eqref{eqn:11-16} and~\eqref{eqn:11-18}, we let
	\begin{math} B_{\mathrm{out}} \to \infty \end{math} and
	then~\begin{math} R \to \infty \end{math} with~\begin{math} \gamma \end{math} fixed. This
	yields
	\begin{equation*}
		0 < c \le C_{k}(\gamma + \gamma^{3}).
	\end{equation*}
	Letting \begin{math} \gamma \downarrow 0 \end{math} gives a contradiction. Thus
	\begin{math} V_{0}(R) \le C_{u} R^{N - 1} \end{math}
	for~every~\begin{math} R \ge 1 \end{math} when~\begin{math} N \ge 4 \end{math}.
	
	\section{The variation estimate in dimensions two and three}\label{sec:12}
	We begin with balls centered at the~origin in
	dimensions~\begin{math} N \in \{2, 3\} \end{math}. For the classical equation,
	one-dimensional symmetry of bounded stable solutions in~dimension three was proved
	in~\cite{ChanStable2026,LiuStable2026}. We retain the notation
	\begin{math} m = N - 1 \end{math}, \begin{math} h = \lvert Du \rvert \end{math} and
	\begin{math} N_{P} = \mathbf{n}(P) = Du(P)/h(P) \end{math} on~\begin{math} S \end{math}.
	
	\subsection{Stability outside a large ball}\label{subsec:12-1}
	\step{Stable solutions and limits of translates}
	For~\begin{math} N = 2 \end{math}, the classification follows from~\textbf{\cref{cor:3-1}}.
	Suppose that~\begin{math} N = 3 \end{math} and that~\begin{math} v \end{math} is stable.
	By~\eqref{eqn:2-4} and~\eqref{eqn:2-8}, the function
	\begin{math} v^{\sharp}(X, t) = v(X) \end{math} is a~stable solution
	in~\begin{math} \R^{4} \end{math}. The estimate in~\textbf{Section~\ref{sec:11}} gives
	\begin{equation*}
		2r V_{0}^{v}(r) = \int_{B_{r}^{3} \times (-r, r)} \lvert Dv^{\sharp} \rvert
		\le V_{0}^{v^{\sharp}}(2r) \le C_{v} r^{3} \qquad (r \ge 1).
	\end{equation*}
	Set \begin{math} U = \mathcal{P}v \end{math} and
	\begin{math} \dd \omega = d_{p} y^{1 - p} \dd X \dd y \end{math}.
	For~\begin{math} R = 2^{j} \end{math} with~\begin{math} j \ge 1 \end{math}, define the
	logarithmic cutoff
	\begin{equation} \label{eqn:12-1}
		\eta(X) = \min \left\{1, \frac{\log^{+} (R^{2}/\lvert X - z \rvert)}{\log R} \right\},
		\qquad \lvert D \eta \rvert = \frac{\mathbf{1}_{\{R < \lvert X - z \rvert < R^{2}\}}}{j(\log 2) \lvert X - z \rvert}
		\quad \textnormal{a.e.}
	\end{equation}
	For the stable solution~\begin{math} v \end{math} in~\begin{math} \R^{3} \end{math},
	where~\begin{math} 1 < p < 2 \end{math}, we combine~\textbf{\cref{lem:3-2}}
	with~\eqref{eqn:4-6} applied at~\begin{math} T = t \ge 1 \end{math} to obtain
	\begin{align*}
		\int_{B_{t} \times (0, \infty)} \lvert D_{X}U \rvert^{2} \dd \omega
		&\le 2 \int_{B_{t}}e
		\le C \int_{B_{t}}(L_{t}* \lvert Dv \rvert) + Ct^{3 - p}\\
		&\le C \lVert L_{t} \rVert_{1} V_{0}^{v}(2t) + Ct^{3 - p} \le C_{v} t^{2}.
	\end{align*}
	Taking~\begin{math} z = 0 \end{math} in the cutoff and applying~\eqref{eqn:5-4} to the
	stable solution~\begin{math} v \end{math}, we obtain
	\begin{equation*}
		\A_{v}(B_{R} \times B_{R})
		\le \frac{C_{v}}{j^{2}} \sum_{i = j}^{2j - 1}2^{-2i}2^{2(i + 1)}
		\le C'_{v}/j \longrightarrow 0 .
	\end{equation*}
	If~\begin{math} v \end{math} has a~zero, we translate it to the~origin. It then follows
	from~\textbf{\cref{lem:5-1}} that~\begin{math} v \end{math} is a~layer. If there are no
	zeros, \begin{math} v \equiv \pm1 \end{math} by~\eqref{eqn:4-3}.
	
	Suppose that our fixed solution~\begin{math} u \end{math} of finite Morse~index
	satisfies~\eqref{eqn:8-2} in~dimension two or three.
	Let~\begin{math} P_{j} \in Z \end{math} be a~sequence of zeros with
	\begin{math} \lvert P_{j} \rvert \to \infty \end{math}. By~\textbf{\cref{lem:2-3}} we may
	pass to a~subsequence such~that \begin{math} u(P_{j} + \cdot) \to v \end{math} smoothly on
	compact sets. The translation estimate following~\eqref{eqn:2-9} implies stability of the
	limit. Since~\begin{math} v(0) = 0 \end{math}, the classification above shows
	that~\begin{math} v \end{math} is a~layer.
	
	By~\textbf{\cref{lem:2-4}} we have
	\begin{math} \lvert Du(P_{j}) \rvert \to \layer'(0) > 0 \end{math}, so the
	points~\begin{math} P_{j} \end{math} are regular for~all large~\begin{math} j \end{math}. If
	\begin{math} D(P_{j}) \le C/2 \end{math} along a~subsequence,~\eqref{eqn:6-1} would allow us
	to choose \begin{math} Q_{j} \in Z \setminus \{P_{j}\} \end{math} such~that
	\begin{equation*}
		\lvert Q_{j} - P_{j} \rvert \le C, \qquad
		\frac{\lvert (Q_{j} - P_{j}) \cdot N_{P_{j}} \rvert}{\lvert Q_{j} - P_{j} \rvert^{2}}
		\ge C^{-1}.
	\end{equation*}
	By smooth convergence to the layer, the zeros in~\begin{math} B_{2C}(P_{j}) \end{math}
	lie on a~single graph~\begin{math} t = f_{j}(x) \end{math} over the tangent plane
	at~\begin{math} P_{j} \end{math}, with
	\begin{math} \lVert D^{2} f_{j} \rVert_{\infty} \to 0 \end{math}. In these coordinates
	\begin{math} f_{j}(0) = 0 \end{math} and~\begin{math} Df_{j}(0) = 0 \end{math}.
	Writing~\begin{math} Q_{j} = (x_{j}, f_{j}(x_{j})) \end{math}, by Taylor's formula we have
	\begin{equation*}
		\frac{\lvert (Q_{j} - P_{j}) \cdot N_{P_{j}} \rvert}{\lvert Q_{j} - P_{j} \rvert^{2}}
		= \frac{\lvert f_{j}(x_{j}) \rvert}{\lvert x_{j} \rvert^{2} + \lvert f_{j}(x_{j}) \rvert^{2}}
		\le \tfrac12 \lVert D^{2} f_{j} \rVert_{\infty} = o(1),
	\end{equation*}
	a~contradiction. Hence \begin{math} D(P) \to \infty \end{math} along
	zeros tending to~infinity. Given~\begin{math} M > 1 \end{math},
	choose~\begin{math} R_{M} \end{math} so~that~\begin{math} D(P) \ge M \end{math}
	for~\begin{math} \lvert P \rvert > R_{M} \end{math}. By~\eqref{eqn:6-2},
	\begin{equation*}
		L(X) \ge 1 + \min \{M, \lvert X \rvert - R_{M}\} \ge M
		\qquad \textnormal{if } \lvert X \rvert \ge R_{M} + M .
	\end{equation*}
	In~particular, \begin{math} L(X) \to \infty \end{math} as
	\begin{math} \lvert X \rvert \to \infty \end{math}.
	For~\begin{math} 0 < b < \layer'(0)/4 \end{math} as~in~\eqref{eqn:6-3}, all zeros sufficiently
	far from the~origin are regular and satisfy~\begin{math} h \ge 2b \end{math}.
	
	It follows from~\eqref{eqn:8-2} and~\textbf{\cref{subsec:8-3}} that
	\begin{math} 1 \le L < \infty \end{math}. By~\textbf{\cref{lem:7-1,lem:8-1}},
	for~each~\begin{math} \beta > 0 \end{math} and every zero~\begin{math} P \end{math}
	with~\begin{math} \lvert P \rvert \end{math} sufficiently large, we have
	\begin{equation*}
		D_{1}(P) \le C_{\beta} L(P)^{1 + \beta}, \qquad
		\lvert A(P) \rvert \le C L(P)^{-1}, \qquad \lvert H(P) \rvert \le C L(P)^{-p}.
	\end{equation*}
	Since~\begin{math} 1 < p < 2 \end{math}, we may choose
	\begin{equation} \label{eqn:12-2}
		\frac{p - 1}{p} < \sigma' < \min \{p - 1, 1/2\}, \qquad \gamma = q + \sigma' < 2p .
	\end{equation}
	Fix \begin{math} 0 < \theta < \min \{1/2, 2 - p, 1 - 2 \sigma'\} \end{math} and
	choose~\begin{math} c_{0} > 0 \end{math} sufficiently small for the tangent graph
	in~\textbf{\cref{lem:7-1}} to exist with \begin{math} r = c_{0} L(P) \end{math}. Choose
	\begin{math} c_{*} \ll c_{0} \end{math} in the definition
	\begin{math} A^\#(P) = \sup_{Z \cap B_{c_{*} L(P)}(P)} \lvert A \rvert \end{math} and then
	take \begin{math} 0 < 10 \lambda < c_{*} \end{math}. We use the quantity
	\begin{math} \D(P) \end{math} defined in~\textbf{\cref{subsec:11-1}} with this choice
	of~\begin{math} \lambda \end{math}.
	
	In the following argument, \begin{math} b \end{math} denotes a~test function on the
	surface. The fixed lower~bound for the gradient magnitude appears only in the notation
	\begin{math} S_{b} \end{math}.
	
	\Needspace{5\baselineskip}
	\begin{proposition} \label{prop:12-1}
		Let~\begin{math} N = 2 \end{math} or~\begin{math} 3 \end{math}, and suppose that the
		solution~\begin{math} u \end{math} has finite Morse~index and satisfies~\eqref{eqn:8-2}.
		Then there exist constants \begin{math} R_{*} > 0 \end{math}
		and~\begin{math} c > 0 \end{math} such~that every Lipschitz
		function~\begin{math} b \end{math} compactly supported in
		\begin{math} S \cap \{\lvert P \rvert > R_{*}\} \end{math} satisfies
		\begin{equation} \label{eqn:12-3}
			\int_{S} \left(\frac{1}{3} \lvert A \rvert^{2} + c L^{-\gamma} \right)b^{2} \dd S
			\le \int_{S} \lvert \nabla_{S} b \rvert^{2} \dd S .
		\end{equation}
	\end{proposition}
	
	\begin{proof}
		\step{A lower bound on both sides of a zero}
		We first show that there is a~constant~\begin{math} c > 0 \end{math}, independent
		of~\begin{math} z \in Z \end{math}, such~that for~all sufficiently
		large~\begin{math} r \end{math},
		\begin{equation} \label{eqn:12-4}
			\int_{B_{r}(z)}(1 - \tau u) \dd X \ge c r^{m + 1/p},
			\qquad \tau \in \{-1, 1\}.
		\end{equation}
		First suppose that~\begin{math} \lvert z \rvert \ge 4r \end{math}. Set
		\begin{math} F = \int_{B_{r}(z)}(1 - \tau u) \end{math} and
		\begin{math} k = 2p/(p - 1) \end{math}, and choose~\begin{math} \rho \end{math} to
		maximize \begin{math} (r - s)^{k} V_{z}(s) \end{math} on~\begin{math} [r/2, r] \end{math}.
		With~\begin{math} d = r - \rho \end{math} and \begin{math} M = V_{z}(\rho) \end{math}, we
		deduce from~\textbf{\cref{prop:4-1}} that
		\begin{equation*}
			c r^{m}(r/d)^{k} \le M \le Cr^{N}, \qquad
			V_{z}(\rho + d/2) \le 2^{k} M, \qquad
			d \ge c r^{1 - 1/k}.
		\end{equation*}
		Set \begin{math} \ell = \varepsilon r^{1/p} \end{math} with
		\begin{math} 0 < \varepsilon < 1 \end{math}. Since~\begin{math} 1 - 1/k > 1/p \end{math},
		we have~\begin{math} 2 \ell < d/4 \end{math} for~all sufficiently
		large~\begin{math} r \end{math}. In~\eqref{eqn:5-5}, take the inner radius to be
		\begin{math} \rho + d/4 \end{math} and the transition width to be
		\begin{math} d/8 \end{math}. Since~\begin{math} \lvert X \rvert \ge 3r \end{math} on
		\begin{math} B_{\rho + d/2}(z) \end{math} and~\begin{math} h^{2} \le Ch \end{math}, we
		combine~\eqref{eqn:2-9} with the estimate following \eqref{eqn:5-5} to obtain
		\begin{align*}
			\A(B_{\rho + 2 \ell}(z)^{2})
			&\le C_{u}(d^{-2} + r^{-N - p})V_{z}(\rho + d/2) + C d^{-2}r^{N} d^{-p}\\
			&\le C_{u} d^{-2}M, \qquad
			r^{N} d^{-p} = r^{N - p}(r/d)^{p} \le r^{m}(r/d)^{k} \le CM .
		\end{align*}
		Applying~\textbf{\cref{lem:5-2}} with~\begin{math} s = \rho \end{math}
		and~\begin{math} b = \ell \end{math} and using
		\begin{math} \lvert u - \tau \rvert = 1 - \tau u \end{math}, we obtain
		\begin{align*}
			M &\le C \ell^{-1}F + C_{u}(r^{N} \ell^{p} d^{-2}M)^{1/2},\\
			r^{N} \ell^{p} d^{-2} &= \varepsilon^{p} r^{m}(r/d)^{2} \le C \varepsilon^{p} M .
		\end{align*}
		Taking~\begin{math} \varepsilon \end{math} so small that
		\begin{math} C_{u} \varepsilon^{p/2} \le 1/2 \end{math}, we can absorb the last~term in
		the left hand side and conclude that
		\begin{math} F \ge c_{u} \ell M \ge c'_{u} r^{m + 1/p} \end{math}.
		
		It remains to remove the restriction on the center~\begin{math} z \end{math}.
		If~\begin{math} \lvert z \rvert \ge r/8 \end{math} we simply
		take~\begin{math} z' = z \end{math}. In the other case, by~\textbf{\cref{prop:4-1}} we can
		find a~zero~\begin{math} z' \end{math} such~that
		\begin{math} r/4 < \lvert z' - z \rvert < r/2 \end{math}. Either choice gives
		\begin{math} \lvert z' \rvert \ge 4(r/32) \end{math} and
		\begin{math} B_{r/32}(z') \subset B_{r}(z) \end{math}, so~that the estimate already
		proved, applied to the smaller ball, gives~\eqref{eqn:12-4}.
		
		\step{An estimate in terms of the nearest chord}
		We next show that for~some \begin{math} \xi > 0 \end{math} and
		for~all~\begin{math} P \in Z \end{math} sufficiently far from the~origin one has
		\begin{equation} \label{eqn:12-5}
			L^{-\gamma} \le C L^{-\xi} \big(\D + (A^\#)^{2} \big).
		\end{equation}
		As~before, write~\begin{math} L = L(P) \end{math} and~\begin{math} D = D(P) \end{math}. We
		have~\begin{math} L \le 1 + D \end{math}, and if~\begin{math} D = \infty \end{math} the
		solution would be a~layer by~\textbf{\cref{lem:6-1}}. Hence
		\begin{math} 0 < D < \infty \end{math}. Let~\begin{math} 0 < \beta < 1 \end{math} be
		fixed. We can take \begin{math} Q \in Z \setminus \{P\} \end{math} in such a~way that, on
		writing \begin{math} d = \lvert Q - P \rvert \end{math} and
		\begin{math} t_{0} = (Q - P) \cdot N_{P} \end{math}, we have
		\begin{math} d^{2} \le 2D \lvert t_{0} \rvert \end{math}, whence
		\begin{math} d \le 2D \le C_{\beta} L^{1 + \beta} \end{math}. Suppose first
		that~\begin{math} d < c_{*}L/2 \end{math}. Since the slope is small, the segment
		joining~\begin{math} 0 \end{math} to the projection of~\begin{math} Q - P \end{math} on
		the tangent~plane lifts to a~curve contained in~\begin{math} B_{c_{*}L}(P) \end{math}.
		Applying Taylor's formula on the segment we get
		\begin{equation*}
			d^{2}/(2D) \le \lvert t_{0} \rvert \le C A^\#(P)d^{2}, \qquad
			(A^\#)^{2} \ge cD^{-2} \ge c_{\beta} L^{-2 - 2 \beta}.
		\end{equation*}
		In the other case \begin{math} d \ge c_{*}L/2 \end{math}, so~that
		\begin{math} \lvert t_{0} \rvert \ge c L^{2}/D \ge c_{\beta} L^{1 - \beta} \end{math}. We
		then have in the whole ball \begin{math} B_{\lvert t_{0} \rvert/4}(Q) \end{math}
		\begin{equation*}
			2 \lambda L < 3d/4 \le r \le 5d/4, \qquad
			t \, \sgn (t_{0}) \ge 3 \lvert t_{0} \rvert/4 .
		\end{equation*}
		In~particular the cutoff equals one there. We may thus use~\eqref{eqn:12-4} with
		\begin{math} \tau = \sgn (t_{0}) \end{math} to infer that
		\begin{align*}
			\D(P) &\ge c \, d^{-N - p - 2} \lvert t_{0} \rvert^{N + 1/p}
			\ge c_{\beta} L^{-q - (p - 1)/p - \beta C_{*}}, \qquad C_{*} = 2N + p + 2 + 1/p .
		\end{align*}
		By~\eqref{eqn:12-2}, we can choose~\begin{math} \beta > 0 \end{math} sufficiently small
		that
		\begin{math} \xi = \gamma - \max \{2 + 2 \beta, q + (p - 1)/p + \beta C_{*}\} > 0 \end{math}.
		This proves~\eqref{eqn:12-5}.
		
		We suppress \begin{math} \dd S \end{math} in the surface integrals that follow.
		
		\step{The curvature on a tangent disk}
		We next show that if~\begin{math} b \end{math} is supported outside a sufficiently large
		ball, then
		\begin{equation} \label{eqn:12-6}
			\int b^{2}(A^\#)^{2}
			\le C \int \big(b^{2} \lvert A \rvert^{2} + b^{2} L^{-2p} + \lvert \nabla_{S} b \rvert^{2} \big).
		\end{equation}
		Let~\begin{math} \Gamma_{r} \end{math} denote the tangent graph of radius
		\begin{math} r = c_{0} L(P) \end{math} and isolation radius~\begin{math} r/4 \end{math}.
		Since \begin{math} c_{*} \ll c_{0} \end{math}, it follows from~\eqref{eqn:6-15} that
		\begin{equation*}
			\sup_{\Gamma_{r/8}}(A^\#)^{2}
			\le \sup_{\Gamma_{r/4}} \lvert A \rvert^{2}
			\le C r^{-m} \int_{\Gamma_{r}} \lvert A \rvert^{2} + C r^{-2p} \le C'r^{-2}.
		\end{equation*}
		Let~\begin{math} \bar{b} \end{math} denote the average of~\begin{math} b \end{math}
		over~\begin{math} \Gamma_{r} \end{math}. Combining
		\begin{math} \bar{b}^{2} \le 2b^{2} + 2 \lvert b - \bar{b} \rvert^{2} \end{math} with
		Poincar\'e's inequality gives
		\begin{align*}
			\int_{\Gamma_{r/8}} b^{2}(A^\#)^{2}
			&\le C \bar{b}^{2} \int_{\Gamma_{r}}(\lvert A \rvert^{2} + r^{-2p})
			+C r^{-2} \int_{\Gamma_{r}} \lvert b - \bar{b} \rvert^{2}\\
			&\le C \int_{\Gamma_{r}} \big(b^{2} \lvert A \rvert^{2} + b^{2} L^{-2p} + \lvert \nabla_{S} b \rvert^{2} \big).
		\end{align*}
		Take a~family of mutually disjoint balls \begin{math} B_{r_{i}/40}(P_{i}) \end{math}
		such~that the balls of five times the radius cover~\begin{math} \supp b \end{math}. In
		each of the latter balls the part of~\begin{math} S \end{math} under consideration lies on
		\begin{math} \Gamma_{r_{i}/8} \end{math}. As~\begin{math} L \end{math}
		is~\begin{math} 1 \end{math}-Lipschitz, two of the balls
		\begin{math} B_{2r_{i}}(P_{i}) \end{math} can intersect only if their radii are
		comparable. By packing, the number of these balls through any one point is bounded. We may
		now sum to obtain~\eqref{eqn:12-6}.
		
		\step{Conclusion}
		Let us assume~\begin{math} L > T \end{math} throughout~\begin{math} \supp b \end{math} and
		write
		\begin{equation*}
			B = \int \lvert A \rvert^{2}b^{2}, \qquad G = \int \lvert \nabla_{S} b \rvert^{2}, \qquad
			F = \int \D b^{2}, \qquad E = \int L^{-\gamma}b^{2} .
		\end{equation*}
		From~\eqref{eqn:12-5} and~\eqref{eqn:12-6} we have, by Cauchy--Schwarz,
		\begin{align*}
			E &\le C T^{-\xi}(F + B + G + E),\\
			\int b^{2} A^\# L^{-p}
			&\le C T^{\gamma/2 - p} \big(E(B + G + E) \big)^{1/2}.
		\end{align*}
		In view of~\begin{math} \xi > 0 \end{math} and~\begin{math} \gamma < 2p \end{math}, each
		of the two expressions on the left is at~most
		\begin{math} o_{T \to \infty}(1)(B + G + F) \end{math}.
		
		Let~\begin{math} e_{i} \end{math} be the coordinate vectors. Fixing
		\begin{math} 0 < \mu_{*} < 1/\sqrt{N} \end{math}, we put
		\begin{equation*}
			a_{i} = (\lvert N_{P} \cdot e_{i} \rvert - \mu_{*})_{+}, \qquad
			\varpi_{i} = a_{i}/\sqrt{\textstyle \sum_{j} a_{j}^{2}}, \qquad f_{i} = \lvert b \rvert \varpi_{i} .
		\end{equation*}
		For~each~\begin{math} i \end{math},
		\begin{math} \supp f_{i} \subset \supp b \cap \{\lvert N_{P} \cdot e_{i} \rvert \ge \mu_{*}\} \end{math}.
		Thus these are compactly supported functions on~\begin{math} S \end{math} satisfying the
		pointwise support conditions in~\textbf{\cref{lem:11-2}}. We have
		\begin{math} \max_{i} a_{i} \ge 1/\sqrt{N} - \mu_{*} \end{math} and
		\begin{math} \sum_{i}\varpi_{i} \nabla_{S}\varpi_{i} = 0 \end{math}, from which it follows
		that
		\begin{equation*}
			\sum_{i} f_{i}^{2} = b^{2}, \qquad
			\sum_{i} \int \lvert \nabla_{S} f_{i} \rvert^{2}
			= G + \int b^{2} \sum_{i} \lvert \nabla_{S}\varpi_{i} \rvert^{2} \le G + CB .
		\end{equation*}
		We now apply~\eqref{eqn:11-9} with \begin{math} \tau = \sigma' \end{math},
		\begin{math} \delta = \kappa/8 \end{math} and \begin{math} \mathcal{I} = 0 \end{math}.
		Since \begin{math} 2 - q + \sigma' < 0 \end{math}, the preceding estimates give
		\begin{align*}
			\tfrac{7}{8} \kappa B + (N + p)F + E
			&\le \tfrac{9}{8} \kappa G + o_{T \to \infty}(1)(B + G + F).
		\end{align*}
		Choose~\begin{math} T \end{math} so large that the error is at~most
		\begin{math} \kappa(B + G)/8 + (N + p)F/2 \end{math}. Then
		\begin{equation*}
			\frac{3 \kappa}{4}B + \frac{N + p}{2}F + E \le \frac{5 \kappa}{4}G,
			\qquad \frac{3}{5} B + \frac{4}{5 \kappa}E \le G .
		\end{equation*}
		Since~\begin{math} L > T \end{math} outside a sufficiently large~ball, this
		proves~\eqref{eqn:12-3}.
	\end{proof}
	
	\subsection{Area growth and the uniform variation estimate}\label{subsec:12-2}
	We continue to assume~\eqref{eqn:8-2} and take \begin{math} 0 < b < \layer'(0)/4 \end{math}
	as~in~\textbf{\cref{lem:2-4,subsec:8-1}}. By~\textbf{\cref{subsec:8-3,lem:2-3}}, the
	function~\begin{math} L \end{math} is finite and~\begin{math} u \end{math} is smooth. We
	use the completion and cutoff of~\cite[proof of Lemma~11.3, (11.3)]{G}. Choose
	\begin{math} 0 \le \chi \in C_{c}^{\infty}(\R^{N}) \end{math} equal to~one in a neighborhood of
	\begin{math} \overline{B}_{R_{*}} \end{math} and of all singular zeros. For~any regular
	value~\begin{math} t \end{math} of~\begin{math} u/\chi \end{math}
	on~\begin{math} \{\chi > 0\} \end{math}, the hypersurface
	\begin{math} M = \{u - t \chi = 0\} \end{math} is smooth, complete, properly embedded and
	oriented. Indeed, on~\begin{math} M \end{math} we have
	\begin{equation*}
		D(u - t \chi) =
		\begin{cases}
			\chi D(u/\chi) \ne 0 &\text{if } \chi > 0,\\
			Du \ne 0 &\text{if } \chi = 0 .
		\end{cases}
	\end{equation*}
	Such a~value~\begin{math} t \end{math} exists by Sard's theorem. Choose a~smooth
	function~\begin{math} \alpha \end{math} that vanishes near
	\begin{math} \supp \chi \cup \overline{B}_{R_{*}} \end{math} and
	equals~\begin{math} \pi/2 \end{math} outside a~larger ball. For~any Lipschitz
	function~\begin{math} F \end{math} with compact~support on a~component
	of~\begin{math} M \end{math}, use~\begin{math} F \sin \alpha \end{math}, extended by~zero, as
	a~test function in~\eqref{eqn:12-3} of~\textbf{\cref{prop:12-1}}. By the cutoff identity
	in~\cite[\S11.2]{G}, we have
	\begin{equation*}
		\lvert \nabla(F \sin \alpha) \rvert^{2} + \lvert \nabla(F \cos \alpha) \rvert^{2}
		= \lvert \nabla F \rvert^{2} + F^{2} \lvert \nabla \alpha \rvert^{2}.
	\end{equation*}
	Dropping the second term on the left and adding
	\begin{math} \tfrac13 \int \lvert A_{M} \rvert^{2} F^{2} \cos^{2} \alpha \end{math}
	to both sides of the resulting inequality for~\begin{math} F \sin \alpha \end{math},
	we obtain
	\begin{equation} \label{eqn:12-7}
		\begin{aligned}
			\int \left(\frac{1}{3} \lvert A_{M} \rvert^{2} + c L^{-\gamma} \sin^{2} \alpha \right)F^{2}
			&\le \int \lvert \nabla F \rvert^{2} + \int w F^{2},\\
			w &= \lvert \nabla \alpha \rvert^{2} + \frac{1}{3} \lvert A_{M} \rvert^{2} \cos^{2} \alpha .
		\end{aligned}
	\end{equation}
	Here~\begin{math} w \end{math} is nonnegative and has compact support on~\begin{math} M \end{math}.
	On a~noncompact surface component~\begin{math} M_i \end{math}, since
	\begin{math} 2K_M=H_M^2-\lvert A_M\rvert^2 \end{math}, by~\eqref{eqn:12-7} we have
	\begin{equation*}
		\int_{M_i}\left(\lvert\nabla F\rvert^2+\tfrac23 K_M F^2+wF^2\right)
		\ge \tfrac13\int_{M_i} H_M^2 F^2\ge 0 .
	\end{equation*}
	Since~\begin{math} M_i \end{math} is complete, \begin{math} 2/3>1/4 \end{math} and~\begin{math} w\in L^1 \end{math},
	by B\'erard and Castillon~\cite[Theorem~1.1(i), part~A]{BC} its intrinsic balls
	have area at most~\begin{math} C_i(1+r)^2 \end{math}. On a~complete noncompact curve their
	length is~\begin{math} 2r \end{math}. In either case the cutoff estimate
	in~\cite[proof of Lemma~11.3, after (11.3)]{G} yields compactly supported
	Lipschitz functions~\begin{math} 0\le F_j\le1 \end{math} with~\begin{math} F_j\to1 \end{math} pointwise and
	\begin{math} \int_{M_i}\lvert\nabla F_j\rvert^2\to0 \end{math}.
	On a~compact component take~\begin{math} F_j=1 \end{math}. Then by Fatou's lemma and~\eqref{eqn:12-7},
	\begin{equation*}
		\int_{M_i}\left(\tfrac13\lvert A_M\rvert^2+cL^{-\gamma}\sin^2\alpha\right)
		\le\liminf_{j\to\infty}\int_{M_i}\left(\lvert\nabla F_j\rvert^2+wF_j^2\right)
		=\int_{M_i}w .
	\end{equation*}
	Every component meets a~fixed closed~ball, since~\begin{math} w = 0 \end{math} and
	\begin{math} L^{-\gamma} \sin^{2} \alpha > 0 \end{math} outside that ball. The intersection of
	the ball with~\begin{math} M \end{math} is compact and can be covered by finitely many
	connected coordinate neighborhoods. Hence~\begin{math} M \end{math} has finitely many
	components and \begin{math} \int_{M} \lvert A_{M} \rvert^{2} < \infty \end{math}.
	
	\step{The case~\( N = 3 \)}
	Each noncompact component~\begin{math} M_{i} \end{math} is complete, properly embedded and
	oriented, with \begin{math} \int_{M_{i}} \lvert A_{M} \rvert^{2} < \infty \end{math}. By Chen and
	Yang~\cite[Theorem 1.1]{CY},
	\begin{equation*}
		\lim_{R \to \infty} \frac{\HH^{2}(M_{i} \cap B_{R})}{\pi R^{2}} < \infty.
	\end{equation*}
	Adding the contributions of all the components, compact as~well as noncompact, gives
	\begin{math} \HH^{2}(M \cap B_{R}) \le C_{u} R^{2} \end{math}
	for~\begin{math} R \ge 1 \end{math}.
	
	\step{The case~\( N = 2 \)}
	Consider one end of a~noncompact component and measure arclength along it
	with~\begin{math} t \to +\infty \end{math}. By properness the end eventually lies outside
	the region where we have changed the zero~set. For~\begin{math} T \end{math} large we take
	a~cutoff supported on~\begin{math} [T/2, 4T] \end{math}, equal to~one
	on~\begin{math} [T, 2T] \end{math}, with derivative bounded by~\begin{math} C/T \end{math}.
	Here~\begin{math} w = 0 \end{math} and \begin{math} \sin \alpha = 1 \end{math}. For a~curve
	the curvature is the absolute value of the trace of the second fundamental form and so is
	bounded by~\begin{math} CL^{-p} \end{math} in view of~\textbf{\cref{lem:7-1}}. We deduce
	from~\eqref{eqn:12-7} by H\"older's inequality that
	\begin{align*}
		\int_{T}^{2T}L^{-\gamma} \dd t &\le C/T,\\
		\int_{T}^{2T} \lvert A_{M} \rvert \dd t
		&= \int_{T}^{2T} \lvert H \rvert \dd t\\
		&\le C T^{1 - p/\gamma}
		\left(\int_{T}^{2T}L^{-\gamma} \dd t \right)^{p/\gamma}
		\le C T^{1 - 2p/\gamma}.
	\end{align*}
	Since~\begin{math} \gamma < 2p \end{math}, we have
	\begin{math} \sum_{j \ge 1}2^{j(1 - 2p/\gamma)} < \infty \end{math}. Thus for an arclength
	parametrization~\begin{math} X \end{math} we have
	\begin{math} \int^{\infty} \lvert X'' \rvert \dd t < \infty \end{math}. It follows
	that~\begin{math} X'(t) \to e \end{math} with~\begin{math} \lvert e \rvert = 1 \end{math}.
	For large~\begin{math} t \end{math} we consequently have
	\begin{math} (X \cdot e)' \ge 1/2 \end{math}. The length of this part of the end
	in~\begin{math} B_{R} \end{math} is at~most
	\begin{math} 2 \lvert [-R, R] \rvert = 4R \end{math}, and summing over the finitely many ends
	gives \begin{math} \HH^{1}(M \cap B_{R}) \le C_{u} R \end{math}
	for~\begin{math} R \ge 1 \end{math}. In~both dimensions~\begin{math} M \end{math} agrees
	with~\begin{math} S_{b} \end{math} off a~fixed ball. In this
	ball~\begin{math} S_{b} \end{math} has finite measure by the first assertion
	of~\eqref{eqn:6-3}. By the second assertion we now have
	\begin{math} V_{0}(R) \le C_{u} R^{m} \end{math}, contrary to~\eqref{eqn:8-2}. This proves
	the estimate for balls centered at the~origin in dimensions two and three.
	
	\step{Balls with arbitrary centers}
	For~\begin{math} N \ge 2 \end{math} we apply~\textbf{\cref{subsec:6-3}} with
	\begin{math} b = \layer'(0)/8 > 0 \end{math}, where positivity follows
	from~\textbf{\cref{lem:2-4}}. Given~\begin{math} r \ge 1 \end{math}, put
	\begin{math} R = 2(\lvert z \rvert + r) \end{math}. Then
	\begin{math} \lvert z \rvert \le R/2 \end{math} and \begin{math} 1 \le r \le R/2 \end{math}.
	We combine~\eqref{eqn:6-8} with the estimates for balls centered at the~origin, proved
	in~\textbf{\cref{sec:11}} for~\begin{math} N \ge 4 \end{math} and above
	for~\begin{math} N = 2, 3 \end{math}, to obtain
	\begin{equation*}
		r^{-m}V_{z}(r) \le \M_{z}(R/2) \le C(1 + R^{-m}V_{0}(R)) \le C_{u} .
	\end{equation*}
	Taking the supremum over~\begin{math} z \end{math} and using the bound
	after~\eqref{eqn:4-6}, we obtain
	\begin{equation*}
		V_{z}(r) + \int_{B_{r}(z)}(1 - \lvert u \rvert) \dd X
		+\E(u; B_{r}(z)) + \E_{\mathrm{ext}}(u; B_{r}(z))
		\le C \overline{V}(r) \le C_{u} r^{m} .
	\end{equation*}
	For~\begin{math} N = 1 \end{math} we use~\eqref{eqn:4-4} in the~same integral bound. The
	estimate \begin{math} \lvert u \rvert \le 1 \end{math} follows from~\textbf{\cref{lem:2-3}},
	and~\textbf{\cref{prop:4-1}} proves~\eqref{eqn:1-7} in every dimension. This completes the
	proof of~\textbf{\cref{thm:1-1}}.
	
	\section{Energy estimates for \texorpdfstring{\( s = 1/2 \)}{s=1/2}}\label{sec:13}
	We now prove~\textbf{\cref{thm:1-2}}. We take~\begin{math} p = 1 \end{math} and write
	\begin{math} A = (-\Delta)^{1/2} \end{math}, \begin{math} U = \mathcal{P}u \end{math} and
	\begin{math} h = \lvert Du \rvert \end{math}. We abbreviate
	\begin{math} B_{r} = B_{r}(z) \end{math} and
	\begin{math} B_{r}^{2} = B_{r} \times B_{r} \end{math}. Unless otherwise
	specified,~\begin{math} C \end{math} depends only on~\begin{math} N, I \end{math}.
	By~\textbf{\cref{lem:2-3}} we have~\begin{math} \lvert u \rvert \le 1 \end{math}, and all
	derivatives of~\begin{math} u \end{math} are bounded. With our
	normalization,~\begin{math} d_{1} = 1 \end{math} and
	\begin{math} \dd \omega = \dd X \dd y \end{math}.
	
	\subsection{Variation and energy on a ball}\label{subsec:13-1}
	Let~\begin{math} \Gamma \end{math} be as~in~\textbf{\cref{subsec:4-3}}, with
	\begin{math} K(H) = c_{N, 1} \lvert H \rvert^{-N - 1} \end{math}. For
	\begin{math} e \in \mathbb{S}^{N - 1} \end{math}, \begin{math} \rho > 0 \end{math}
	and~\begin{math} j = 2, 4 \end{math} we have, on integrating along segments,
	\begin{equation*}
		\int_{B_{r}} \lvert \delta_{\rho e}u \rvert^{j}
		\le \min (2, C \rho)^{j - 1} \int_{0}^{\rho} \int_{B_{r}} \lvert Du(X + te) \cdot e \rvert \dd X \dd t .
	\end{equation*}
	Let~\begin{math} r, d \ge 1 \end{math}. In the case~\begin{math} j = 2 \end{math},
	provided~\begin{math} \rho \le d \end{math}, we have
	\begin{math} B_{r} + te \subset B_{r + d} \end{math} whenever
	\begin{math} 0 \le t \le \rho \end{math}. By projection
	on~\begin{math} \nu^{\perp} \end{math}, or simply by summation
	over~\begin{math} \{-1, 1\} \end{math} if~\begin{math} N = 1 \end{math}, we have
	\begin{math} \int_{\mathbb{S}^{N - 1}} \lvert \nu \cdot e \rvert \dd e = 2 \omega_{m} \lvert \nu \rvert \end{math}
	for~every~\begin{math} \nu \ne 0 \end{math}. Using the identity
	\begin{math} c_{N, 1} \omega_{m} = 1/\pi \end{math} and the bound
	\begin{math} \lvert \delta_{H}u \rvert \le 2 \end{math}, we conclude that
	\begin{align}\label{eqn:13-1}
		\begin{split}
			\frac{1}{4} \int_{B_{r}} \Gamma
			&\le \frac{c_{N, 1} \omega_{m}}{2} V_{z}(r + d)
			\int_{0}^{d} \min (2, C \rho) \frac{\dd \rho}{\rho} + C r^{N}/d\\
			&\le (\pi^{-1} \log d + C)V_{z}(r + d) + C r^{N}/d .
		\end{split}
	\end{align}
	We estimate the potential energy both locally and uniformly in the center.
	Let~\begin{math} v=1-u^2 \end{math}, \begin{math} \theta=1/\sqrt{2} \end{math} and
	\begin{math} f=\mathbf{1}_{\{\lvert u\rvert\le\theta\}}+\Gamma \end{math}, as in~\eqref{eqn:4-5}.
	For~\begin{math} 1\le T\le\infty \end{math}, let
	\begin{equation*}
		M_T=\sup_{\lvert H\rvert<2T+r_\theta} V_{z+H}(R).
	\end{equation*}
	If~\begin{math} \lvert a-z\rvert<T \end{math}, then by~\eqref{eqn:4-2},
	\begin{equation*}
		c_\theta\int_{B_R(a)}\mathbf{1}_{\{\lvert u\rvert\le\theta\}}
		\le\int_{B_{r_\theta}(0)}V_{a+H}(R)\dd H\le C M_T .
	\end{equation*}
	For~\begin{math} 0<\rho<T \end{math} the segment estimate with~\begin{math} j=4 \end{math} yields
	\begin{equation*}
		\left(\int_{B_R(a)}\lvert\delta_{\rho e}u\rvert^4\right)^{1/2}
		\le C\min(1,\rho)^{3/2}(\rho M_T)^{1/2}.
	\end{equation*}
	By Minkowski's inequality and~\begin{math} \lvert\delta_Hu\rvert\le 2 \end{math},
	\begin{align*}
		\lVert\Gamma\rVert_{L^2(B_R(a))}
		&\le C M_T^{1/2}\int_0^T\min(1,\rho)^{3/2}\frac{\dd\rho}{\rho^{3/2}}
		+C R^{N/2}\int_T^\infty\frac{\dd\rho}{\rho^2}\\
		&\le C M_T^{1/2}+C R^{N/2}/T .
	\end{align*}
	Since~\begin{math} \lVert f\rVert_\infty\le C \end{math}, by~\eqref{eqn:2-6} and~\eqref{eqn:4-5} we have
	\begin{align*}
		2P_z(R)^{1/2}=\lVert v\rVert_{L^2(B_R)}
		&\le\int_{\lvert H\rvert<T}G_1(H)\lVert f\rVert_{L^2(B_R(z-H))}\dd H
		+C R^{N/2}/T\\
		&\le C M_T^{1/2}+C R^{N/2}/T .
	\end{align*}
	For~\begin{math} T=\infty \end{math} we have~\begin{math} M_\infty=\overline V(R) \end{math}.
	Also~\begin{math} \int_{B_R} v\le\sup_a\int_{B_R(a)} f \end{math}, since~\begin{math} \int G_1=1 \end{math}.
	By~\begin{math} 1-\lvert u\rvert\le v \end{math}, \eqref{eqn:3-1}, \eqref{eqn:13-1} with~\begin{math} d=r=R \end{math}
	and~\begin{math} \overline V(2R)\le C_N\overline V(R) \end{math}, we obtain
	\begin{align} \label{eqn:13-2}
		\begin{split}
			P_{z}(R) &\le C \overline{V}(R),\\
			D_{z}(R) + \E(u; B_{R}) + \E_{\mathrm{ext}}(u; B_{R})
			&\le C \sup_{a} \int_{B_{R}(a)}(v + \Gamma)
			\le C \big(\ell(R) \overline{V}(R) + R^{m} \big).
		\end{split}
	\end{align}
	
	\step{The coefficient of the logarithmic term}
	For related asymptotic formulas for phase transition energies,
	see~\cite{AlbertiBouchitteSeppecher1998,DPVV2024,Picerni2025}. To prove the lower~bound, it
	suffices to estimate the energy on a half-ball. Set
	\begin{equation*}
		J(R) = \frac{1}{2} \int_{B_{R}^{+}} \lvert DU \rvert^{2} \dd X \dd y + P_{z}(R), \qquad
		B_{R}^{+} = \{(X, y): \lvert X - z \rvert^{2} + y^{2} < R^{2}, \ y > 0\}.
	\end{equation*}
	We claim that if \begin{math} 0 < \varepsilon \le 1/4 \end{math} and
	\begin{math} \varepsilon R \ge 1 \end{math}, then
	\begin{equation} \label{eqn:13-3}
		J(R) \le \left(\frac{\log R}{\pi} + C \right)V_{z}((1 + 2 \varepsilon)R)
		+P_{z}(R) + C R^{m}/\varepsilon .
	\end{equation}
	Choose a~smooth cutoff~\begin{math} \eta \end{math} taking values between zero and one,
	equal to~one on~\begin{math} B_{R} \end{math}, supported in
	\begin{math} B_{(1 + \varepsilon)R} \end{math} and satisfying
	\begin{math} \lvert D^{j} \eta \rvert \le C(\varepsilon R)^{-j} \end{math}
	for~\begin{math} j = 1, 2 \end{math}. Set
	\begin{math} \chi(X, y) = \eta(X) \chi_{0}(y/R) \end{math}, where the smooth
	cutoff~\begin{math} \chi_{0} \end{math} equals one on~\begin{math} [0, 1] \end{math} and
	vanishes on~\begin{math} [2, \infty) \end{math}, with
	\begin{math} 0 \le \chi_{0} \le 1 \end{math}. Since
	\begin{math} \Delta U^{2} = 2 \lvert DU \rvert^{2} \end{math},
	\begin{math} -U_{y}(\cdot, 0) = Au \end{math} and
	\begin{math} \chi_{y}(\cdot, 0) = 0 \end{math}, Green's formula and the identity
	\begin{math} 2uAu = \Gamma + A(u^{2}) \end{math} give
	\begin{align*}
		J(R) - P_{z}(R) &\le \frac{1}{2} \int \chi \lvert DU \rvert^{2}
		= \frac{1}{4} \int \eta \Gamma + \frac{1}{4} \int u^{2} A \eta + \frac{1}{4} \int U^{2} \Delta \chi,\\
		\lVert A \eta \rVert_{1} + \lVert \Delta \chi \rVert_{1}
		&\le C \big(R \lVert D^{2} \eta \rVert_{1} + R^{-1} \lVert \eta \rVert_{1} \big) \le C R^{m}/\varepsilon .
	\end{align*}
	Indeed,
	\begin{math} \lVert D^{2} \eta \rVert_{1} \le C(\varepsilon R)^{-2} \varepsilon R^{N} \end{math},
	and~\eqref{eqn:2-1} gives
	\begin{equation*}
		\lVert A \eta \rVert_{1} \le C \int_{0}^{\infty}
		\min (\rho^{2} \lVert D^{2} \eta \rVert_{1}, 4 \lVert \eta \rVert_{1}) \frac{\dd \rho}{\rho^{2}}
		\le C(R \lVert D^{2} \eta \rVert_{1} + R^{-1} \lVert \eta \rVert_{1}).
	\end{equation*}
	Taking \begin{math} r = (1 + \varepsilon)R \end{math} and
	\begin{math} d = \varepsilon R \end{math} in~\eqref{eqn:13-1} proves~\eqref{eqn:13-3}.
	
	\subsection{Upper bounds for the total variation}\label{subsec:13-2}
	Suppose~\begin{math} N \ge 2 \end{math} and let~\begin{math} \A \end{math} be the measure
	defined in~\eqref{eqn:5-1} with~\begin{math} p = 1 \end{math}.
	For~\begin{math} t \ge 2 \end{math}, set
	\begin{math} \eta_{z}(X) = \min \{1, (2 - \lvert X - z \rvert/t)_{+}\} \end{math} and define
	\begin{equation*}
		\mathcal{B}_{t} = \{z:Q_{u}(h \eta_{z}) < -c_{N, 1}(I + 1)t^{-N - 1}V_{z}(2t)^{2}\}.
	\end{equation*}
	We claim that no~more than~\begin{math} I \end{math} points at pairwise distance
	at~least~\begin{math} 5t \end{math} can belong to \begin{math} \mathcal{B}_{t} \end{math}.
	Suppose on the contrary that there are~\begin{math} I + 1 \end{math} such
	points~\begin{math} z_{i} \end{math}. Put
	\begin{math} f_{i} = h \eta_{z_{i}}/V_{z_{i}}(2t) \end{math}, observing that each
	denominator is positive and that \begin{math} \lVert f_{i} \rVert_{1} \le 1 \end{math}. For
	the terms with~\begin{math} i \ne j \end{math} we have
	\begin{align*}
		\lvert Q_{u}(f_{i}, f_{j}) \rvert &= \iint f_{i}(X)f_{j}(Y)K(X - Y) \dd X \dd Y
		\le c_{N, 1}t^{-N - 1},\\
		Q_{u} \left(\sum_{i} a_{i} f_{i} \right)
		&\le c_{N, 1}t^{-N - 1} \left[-(I + 1) \sum_{i} a_{i}^{2} +
		\sum_{i < j}(a_{i}^{2} + a_{j}^{2}) \right]
		= -c_{N, 1}t^{-N - 1} \sum_{i} a_{i}^{2}.
	\end{align*}
	This contradicts~\eqref{eqn:2-9}, since~\begin{math} I+1>\mathrm{ind}(u) \end{math}.
	For
	\begin{math} z \notin \mathcal{B}_{t} \end{math}, it follows from~\eqref{eqn:5-5} that
	\begin{equation} \label{eqn:13-4}
		\A(B_{t}^{2}) \le C t^{-2} \int_{B_{2t}} \Gamma + C t^{-N - 1} V_{z}(2t)^{2} .
	\end{equation}
	
	We now show that
	\begin{equation} \label{eqn:13-5}
		\overline{V}(R) \le C R^{m} \sqrt{\ell(R)} \qquad \textnormal{for all } R \ge 1.
	\end{equation}
	When~\begin{math} N = 1 \end{math}, this follows from~\eqref{eqn:4-4}.
	Assume~\begin{math} N \ge 2 \end{math} and fix \begin{math} 0 < \epsilon < 1 \end{math}.
	For \begin{math} z \notin \mathcal{B}_{t} \end{math}, choose
	\begin{math} b = \epsilon^{2}t/\sqrt{\ell(t)} \end{math} in~\eqref{eqn:5-6}. We
	use~\eqref{eqn:13-4} and apply~\eqref{eqn:13-1} with~\begin{math} r = 2t \end{math}
	and~\begin{math} d = t \end{math}. Writing
	\begin{math} D = t^{m} \sqrt{\ell(t)} \end{math}, we obtain
	\begin{align*}
		V_{z}(t/\sqrt{N})^{2}
		&\le C \left[\frac{t^{2N}}{b^{2}} +
		t^{N - 2}b \big(\ell(t) \overline{V}(3t) + t^{m} \big) + \frac{b}{t} \overline{V}(3t)^{2} \right]\\
		&\le C \epsilon^{-4}D^{2} + C \epsilon^{2} \overline{V}(3t)^{2} .
	\end{align*}
	Cover~\begin{math} B_{kt} \end{math}, where~\begin{math} k > 6 \end{math},
	by~\begin{math} C_{N} k^{N} \end{math} balls of radius~\begin{math} t/\sqrt{N} \end{math}.
	The balls centered in \begin{math} \mathcal{B}_{t} \end{math} can be covered by
	at~most~\begin{math} I \end{math} balls of radius~\begin{math} 6t \end{math}, as~follows by
	choosing a~maximal separated subset of their centers. Thus
	\begin{align*}
		\overline{V}(kt) &\le (I + C k^{N} \epsilon) \overline{V}(6t) + C k^{N} \epsilon^{-2} D .
	\end{align*}
	Choose~\begin{math} k \end{math} sufficiently large and
	then~\begin{math} \epsilon \end{math} sufficiently small that
	\begin{math} (I + C k^{N} \epsilon)(6/k)^{m} \le 1/2 \end{math}. Setting
	\begin{math} H(r) = \overline{V}(r)/(r^{m} \sqrt{\ell(r)}) \end{math}, we obtain
	\begin{math} H(kt) \le H(6t)/2 + C \end{math}. Iterating down to the
	range~\begin{math} 1 \le r < 2k \end{math} proves~\eqref{eqn:13-5} because
	\begin{math} h \le C \end{math}.
	
	\step{The angular integral in dimension three}
	For~\begin{math} N = 3 \end{math} we prove
	\begin{equation}\label{eqn:13-6}
		\overline{V}(R) \le C_{u} R^{2} \quad (R \ge 1), \qquad
		\A(\R^{3} \times \R^{3}) < \infty .
	\end{equation}
	By~\eqref{eqn:2-9},
	\begin{math} Q_{u}(h \eta) \ge -C_{u} \lVert h \rVert_{\infty}^{2} \lVert k_{0} \rVert_{1} \end{math}
	for~every compactly supported Lipschitz function \begin{math} 0 \le \eta \le 1 \end{math}.
	For~\begin{math} j \ge 1 \end{math} let~\begin{math} R = 2^{j} \end{math} and~\begin{math} H_{i} = 2^{-2i}\overline{V}(2^{i}) \end{math}.
	Take the cutoff in~\eqref{eqn:12-1} centered at~\begin{math} z \end{math}. Combining~\eqref{eqn:5-4}
	and~\eqref{eqn:3-1} with~\eqref{eqn:13-1} applied at
	\begin{math} d = r = 2^{i + 1} \end{math} and using
	\begin{math} \overline{V}(2r) \le C \overline{V}(r) \end{math}, we obtain
	\begin{align*}
		\A(B_{R}^{2}) &\le C_{u} + \frac{C}{j^{2}} \sum_{i = j}^{2j - 1}
		2^{-2i} \int_{B_{2^{i + 1}} \times (0, \infty)} \lvert DU \rvert^{2}\\
		&\le C_{u} + \frac{C}{j^{2}} \sum_{i = j}^{2j - 1} \big(1 + (i + 1)H_{i + 1} \big)
		\le C_{u} + C\max_{j < i \le 2j}H_{i}.
	\end{align*}
	By~\eqref{eqn:5-6} with~\begin{math} b = t = R \end{math} and~\begin{math} R/2 < R/\sqrt{3} \end{math}, we have
	\begin{equation*}
		H_{j-1}^{2} \le C_{u} + C \max_{j < i \le 2j} H_{i} .
	\end{equation*}
	For~\begin{math} 0 < \epsilon \le 1 \end{math} let~\begin{math} B_{\epsilon} = \sup_{i \ge 0} H_{i}/(1 + \epsilon i) \end{math},
	which is finite by~\eqref{eqn:13-5}. Since~\begin{math} 1+2\epsilon j \le 3(1+\epsilon(j-1)) \end{math},
	\begin{equation*}
		B_{\epsilon}^{2}
		\le C_{u} + C B_{\epsilon}\sup_{j \ge 1}
		\frac{1+2\epsilon j}{(1+\epsilon(j-1))^{2}}
		\le C_{u} + 3C B_{\epsilon}.
	\end{equation*}
	Letting~\begin{math} \epsilon \downarrow 0 \end{math} we obtain~\begin{math} \sup_i H_i \le C'_{u} \end{math}.
	The first estimate in~\eqref{eqn:13-6} follows by monotonicity between dyadic radii.
	In the estimate for~\begin{math} \A(B_{2^j}^{2}) \end{math} above, we now have
	\begin{equation*}
		\sup_{j \ge 1} \A(B_{2^j}^{2}) \le C_{u} + C\sup_i H_i < \infty .
	\end{equation*}
	The second assertion follows by monotone convergence.
	
	By~\eqref{eqn:13-2} and~\eqref{eqn:13-5}, in all dimensions we have
	\begin{align*}
		V_{z}(R) + P_{z}(R) &\le C R^{m} \sqrt{\ell(R)},\\
		D_{z}(R) + \E(u; B_{R}) + \E_{\mathrm{ext}}(u; B_{R}) &\le C R^{m} \ell(R)^{3/2}.
	\end{align*}
	We first use these estimates to prove part~(ii) of~\textbf{\cref{thm:1-2}}.
	
	\subsection{Comparison of total variation and potential energy}\label{subsec:13-3}
	Assume~\begin{math} N \ge 2 \end{math}. We shall prove that for~some
	\begin{math} \delta > 0 \end{math} depending only on~\begin{math} N \end{math} one has
	\begin{equation}\label{eqn:13-7}
		V_{z}(R) \le \pi P_{z}(R + \sqrt{R}) + C R^{m - \delta}
		\qquad \textnormal{for all }R \ge 2.
	\end{equation}
	We need only consider large~\begin{math} R \end{math}. Put
	\begin{equation*}
		Z = \{u = 0\}, \quad \alpha = \frac{1}{100(N + 1)}, \quad
		L = R^{\alpha}, \quad b = 10(N + 1), \quad t = \sqrt{R} .
	\end{equation*}
	Let~\begin{math} \chi_{a} \end{math} be a~smooth partition of unity subordinate
	to~\begin{math} B_{L}(a) \end{math},
	\begin{math} a \in (L/\sqrt{N})\mathbb{Z}^{N} \end{math}, such~that
	\begin{math} \lvert D \chi_{a} \rvert \le C/L \end{math}. One obtains such a~partition by
	taking a~cutoff which is one on~\begin{math} B_{1/2} \end{math}, rescaling
	by~\begin{math} L \end{math} and normalizing the translates. We keep the terms for which
	\begin{math} a \in B_{R + L} \end{math}. Then
	\begin{equation}\label{eqn:13-8}
		\mathbf{1}_{B_{R}} \le \sum_{a} \chi_{a} \le \mathbf{1}_{B_{R + 2L}} .
	\end{equation}
	
	\step{The exceptional balls}
	Let~\begin{math} \mathcal{C} = \{\lvert u \rvert < \sqrt{2/3}\} \end{math}.
	By~\eqref{eqn:4-3}, \begin{math} \mathcal{C} \end{math} lies in a~fixed neighborhood of~\begin{math} Z \end{math}.
	We use the following consequence of~\eqref{eqn:2-7} several times.
	For a~measurable set~\begin{math} E \subset B_{r}(z) \end{math} and~\begin{math} b_{0} \ge 1 \end{math},
	let~\begin{math} E_{b_{0}} = \{X:\dist(X,E) < b_{0}\} \end{math}. By Tonelli's theorem,
	\begin{math} \int G_{1} = 1 \end{math} and~\eqref{eqn:2-6}, we have
	\begin{align*}
		\int_E h
		&\le 2\int_{\R^N} G_1(H)\int_{(E-H)\cap\mathcal C} h(X)\dd X\dd H\\
		&\le 2\int_{E_{b_{0}}\cap\mathcal C} h
		+ 2\overline V(r)\int_{\lvert H\rvert\ge b_{0}}G_1(H)\dd H
		\le 2\int_{E_{b_{0}}\cap\mathcal C} h + \frac{C}{b_{0}}\overline V(r).
	\end{align*}
	Take~\begin{math} E = B_{2R}\cap\{\dist(X,Z)>L\} \end{math} and~\begin{math} b_{0}=L/2 \end{math}.
	For large~\begin{math} R \end{math}, \begin{math} E_{b_{0}}\cap\mathcal C=\varnothing \end{math}. By~\eqref{eqn:13-8},
	\begin{equation*}
		\sum_{\dist(a,Z)>2L}\int \chi_a h
		\le \int_E h \le C\overline V(2R)/L.
	\end{equation*}
	We cover~\begin{math} B_{R + L} \end{math} with grid cubes of
	diameter~\begin{math} t/2 \end{math} and centers~\begin{math} x_{j} \end{math}.
	If~\begin{math} a \end{math} belongs to~one of these cubes,
	\begin{math} B_{20L}(a) \subset B_{t}(x_{j}) \end{math}. The cubes whose centers satisfy
	\begin{math} x_{j} \in \mathcal{B}_{t} \end{math} lie in at~most~\begin{math} I \end{math}
	balls of radius~\begin{math} 6t \end{math} and hence contribute at~most
	\begin{math} I \overline{V}(7t) \end{math}. For the other
	centers~\begin{math} a \end{math}, bounded overlap at the two scales and
	estimates~\eqref{eqn:13-4}, \eqref{eqn:13-1} and~\eqref{eqn:13-5} give
	\begin{align*}
		\sum_{a} \A(B_{20L}(a)^{2})
		&\le C \sum_{x_{j} \notin \mathcal{B}_{t}} \A(B_{t}(x_{j})^{2})\\
		&\le C t^{-2} \int_{B_{2R}} \Gamma
		+C t^{-N - 1} \overline{V}(2t)V_{z}(2R)
		\le C R^{m - 1} \ell(R)^{3/2}.
	\end{align*}
	Let~\begin{math} \mathcal{J} \end{math} consist of the remaining centers for which
	\begin{math} \A(B_{20L}(a)^{2}) > L^{-b} \end{math}. Since
	\begin{math} \alpha(N + b) < 1/2 \end{math}, we have
	\begin{equation*}
		\sum_{a \in \mathcal{J}} \int \chi_{a}h
		\le C L^{N}\# \mathcal{J}
		\le C L^{N + b}R^{m - 1} \ell(R)^{3/2}
		\le C R^{m - 1/2}.
	\end{equation*}
	We discard these centers as~well.
	
	\step{The direction of the gradient}
	Fix one of the remaining centers~\begin{math} a \end{math}, choose
	\begin{math} P \in Z \cap \overline{B}_{2L}(a) \end{math} and set
	\begin{math} B = B_{20L}(a) \end{math}. Write \begin{math} M = \int_{B} h \end{math} and
	\begin{math} W = \int_{B} Du \end{math}. By~\eqref{eqn:4-2} and~\eqref{eqn:5-1}, we have
	\begin{equation*}
		M \ge c, \qquad
		M^{2} - \lvert W \rvert^{2} = \iint_{B^{2}}K(X - Y)^{-1} \dd \A(X, Y) \le C L^{N + 1 - b}.
	\end{equation*}
	In~particular, \begin{math} W \ne 0 \end{math}.
	Set~\begin{math} e = W/\lvert W \rvert \end{math} and
	\begin{math} D = \sup_{B_{16L}(a)} \lvert Du - he \rvert \end{math}. The Lipschitz bound
	implies that \begin{math} \lvert Du - he \rvert \ge D/2 \end{math} on a~ball of
	radius~\begin{math} cD \end{math} contained in~\begin{math} B \end{math}. Since
	\begin{math} b - N - 1 > 4(N + 2) \end{math}, we obtain
	\begin{equation}\label{eqn:13-9}
		cD^{N + 2} \le \int_{B} \lvert Du - he \rvert^{2}
		\le 2 \lVert h \rVert_{\infty}(M - \lvert W \rvert) \le C L^{N + 1 - b}, \qquad D \le L^{-4}.
	\end{equation}
	Use the coordinates \begin{math} X = P + x + \tau e \end{math},
	where~\begin{math} x \perp e \end{math}. Let
	\begin{math} Q = P + x_{Q} + \tau_{Q} e \in Z \cap B_{10L}(a) \end{math}, and
	take~\begin{math} r = r_{1/2} \end{math} as~in~\eqref{eqn:4-2}. Suppose for a~moment that
	\begin{math} \lvert \tau_{Q} \rvert > 2r \end{math}.
	Write~\begin{math} P_{-}, P_{+} \end{math} for the two~points
	of~\begin{math} \{P, Q\} \end{math} in order of increasing height in the
	direction~\begin{math} e \end{math}. Given \begin{math} X \in B_{r}(Y) \end{math} with
	\begin{math} Y = P + \tfrac{1}{2} \tau_{Q} e \end{math}, write
	\begin{math} X = P_{\pm} + x_{\pm} + t_{\pm} e \end{math}, where
	\begin{math} x_{\pm} \perp e \end{math}. We have
	\begin{math} t_{-} \ge 0 \ge t_{+} \end{math}. The points
	\begin{math} P_{\pm} + x_{\pm} \end{math} are just \begin{math} P + x \end{math} and
	\begin{math} P + x + \tau_{Q} e \end{math}, both at distance from~\begin{math} a \end{math}
	at~most \begin{math} 2L + r + 12L < 16L \end{math}. Starting at each
	of~\begin{math} P_{\pm} \end{math} we integrate along the segment to
	\begin{math} P_{\pm} + x_{\pm} \end{math} and from there to~\begin{math} X \end{math}. Since
	\begin{math} \lvert D_{e^{\perp}}u \rvert \le D \end{math} and
	\begin{math} \partial_{e} u \ge -D \end{math}, it follows that
	\begin{equation*}
		-D(\lvert x_{-} \rvert + t_{-}) \le u(X) \le D(\lvert x_{+} \rvert - t_{+}), \qquad \lvert u(X) \rvert \le C LD .
	\end{equation*}
	But \begin{math} \lvert u(Y) \rvert \le CL^{-3} < 1/2 \end{math} and
	\begin{math} h \le \partial_{e} u + D \end{math}. Hence by the divergence theorem
	\begin{equation*}
		c_{1/2} \le V_{Y}(r)
		\le \int_{\partial B_{r}(Y)}u \, e \cdot \nu_{\partial B_{r}(Y)} \dd S + D \lvert B_{r} \rvert
		\le C L^{-3},
	\end{equation*}
	which is impossible. We have therefore proved that
	\begin{math} \lvert \tau_{Q} \rvert \le 2r \end{math}. In~particular,
	if~\begin{math} \lvert x \rvert \le 3L \end{math}
	and~\begin{math} \lvert \tau \rvert \le 4L \end{math}, the distance
	of~\begin{math} X \end{math} from~\begin{math} Z \end{math} is bounded below by
	\begin{math} \min (\lvert \tau \rvert - 2r, 3L) \end{math}. Writing
	\begin{math} v(\tau) = u(P + x + \tau e) \end{math}, we deduce from~\eqref{eqn:4-3} and the
	two inequalities \begin{math} \lvert v(0) \rvert \le 3LD \end{math}
	and~\begin{math} v' \ge -D \end{math} that
	\begin{equation}\label{eqn:13-10}
		\lvert v'(\tau) \rvert + W_{0}(v(\tau)) \le C(1 + \lvert \tau \rvert)^{-2}, \qquad
		v(\pm4L) = \pm1 + O(L^{-1}).
	\end{equation}
	
	\step{Integration along a line}
	Put \begin{math} I_{L} = [-4L, 4L] \end{math},
	\begin{math} \psi(\tau) = \chi_{a}(P + x + \tau e) \end{math} and
	\begin{math} f(\tau) = \tau \psi(\tau) \end{math}, so~that
	\begin{math} \supp \psi \subset [-3L, 3L] \end{math}. For
	\begin{math} \lvert \tau \rvert \le 3L \end{math} let
	\begin{math} w(Y) = u(Y) - v((Y - P) \cdot e) \end{math}. Then~\begin{math} w(X) = 0 \end{math}. For
	\begin{math} \lvert H \rvert \le L \end{math}, the segment
	from~\begin{math} X + (H \cdot e)e \end{math} to~\begin{math} X + H \end{math} lies
	in~\begin{math} B_{16L}(a) \end{math}. By~\eqref{eqn:13-9},
	\begin{align*}
		\lvert w(X + H) \rvert
		&\le D \lvert H - (H \cdot e)e \rvert,\\
		\lvert w(X + H) + w(X - H) \rvert
		&\le C \min \{\lvert H \rvert^{2}, L^{-4} \lvert H \rvert \}.
	\end{align*}
	The second~estimate also uses Taylor's formula and
	\begin{math} \lVert D^{2}w \rVert_{\infty} \le C \end{math}.
	For~\begin{math} \lvert H \rvert > L \end{math} we use
	\begin{math} \lvert w \rvert \le 2 \end{math}. Thus~\eqref{eqn:2-1} and~\eqref{eqn:2-4} give
	\begin{equation*}
		\left\lvert (-\partial_{\tau \tau})^{1/2}v(\tau) + W_{0}'(v(\tau)) \right\rvert
		\le C \left(\int_{0}^{L^{-2}} \dd r + L^{-4} \int_{L^{-2}}^{L} \frac{\dd r}{r}
		+\int_{L}^{\infty} \frac{\dd r}{r^{2}} \right) \le C/L .
	\end{equation*}
	With our choice \begin{math} c_{1, 1} = 1/\pi \end{math}, integration by parts gives
	\begin{align*}
		\frac{v(\tau) - v(s)}{(\tau - s)^{2}}
		&= \partial_{s} \frac{v(\tau) - v(s)}{\tau - s} + \frac{v'(s)}{\tau - s},\\
		-W_{0}'(v(\tau))
		&= \frac{1}{\pi} \PV \int_{I_{L}} \frac{v'(s)}{\tau - s} \dd s + O(L^{-1}).
	\end{align*}
	Indeed, the two boundary values at the inner endpoints have the~same
	limit~\begin{math} v'(\tau) \end{math}, and the contribution of the outer endpoints and of
	the tail is~\begin{math} O(1/L) \end{math}. We also have, by~\eqref{eqn:13-10},
	\begin{align*}
		\int_{I_{L}} \lvert \tau \rvert \big(\lvert v' \rvert + W_{0}(v) \big) \dd \tau &\le C \log L,\\
		\lvert f'(\tau) - \psi(\tau) \rvert +
		\left\lvert \frac{f(\tau) - f(s)}{\tau - s} - \psi(0) \right\rvert
		&\le C(\lvert \tau \rvert + \lvert s \rvert)/L
	\end{align*}
	by the mean~value theorem and \begin{math} \lvert \psi' \rvert \le C/L \end{math}.
	By~\eqref{eqn:13-10} we have \begin{math} \int_{I_{L}} \lvert v' \rvert \le C \end{math}. After
	multiplication by~\begin{math} fv' \end{math} the error is bounded by
	\begin{equation*}
		\frac{C}{L} \int_{I_{L}} \lvert f v' \rvert
		\le \frac{C}{L} \int_{I_{L}} \lvert \tau v' \rvert \le C E_{L},
		\qquad E_{L} = \frac{\log L}{L}.
	\end{equation*}
	We integrate by parts in~\begin{math} \tau \end{math} and
	interchange~\begin{math} s, \tau \end{math}
	on~\begin{math} \lvert s - \tau \rvert > \epsilon \end{math}. Taylor's formula gives uniform
	convergence of the principal values on~\begin{math} \supp \psi \end{math}. Since the
	symmetrized integrand is bounded by \begin{math} C \lvert v'(\tau)v'(s) \rvert \end{math},
	dominated convergence gives
	\begin{align*}
		\pi \int_{I_{L}} \psi W_{0}(v)
		&= \pi \int_{I_{L}}f'W_{0}(v) + O(E_{L})\\
		&= \frac{1}{2} \iint_{I_{L}^{2}} \frac{f(\tau) - f(s)}{\tau - s}
		v'(\tau)v'(s) \dd s \dd \tau + O(E_{L})\\
		&= \tfrac{1}{2} \psi(0)(v(4L) - v(-4L))^{2} + O(E_{L}) = 2 \psi(0) + O(E_{L}),\\
		\int_{I_{L}} \psi h(P + x + \tau e) \dd \tau
		&= \int_{I_{L}} \psi v' \dd \tau + O(LD) = 2 \psi(0) + O(E_{L}).
	\end{align*}
	We integrate over \begin{math} \lvert x \rvert \le 3L \end{math} and use the fact that
	\begin{math} V_{a}(8L) \ge \int_{\lvert x \rvert \le L}(v(4L) - v(-4L)) \dd x \ge cL^{m} \end{math}.
	This gives
	\begin{align*}
		\int \chi_{a} h &\le \pi \int \chi_{a} W_{0}(u) + C E_{L} V_{a}(8L),\\
		V_{z}(R) &\le \pi P_{z}(R + 2L)
		+C \big(E_{L} \overline{V}(2R) + I \overline{V}(7t) + R^{m - 1/2} \big)
	\end{align*}
	by~\eqref{eqn:13-8} and the bounded overlap of the balls \begin{math} B_{8L}(a) \end{math}.
	Indeed, by~\eqref{eqn:13-5} and~\begin{math} m \ge 1 \end{math},
	\begin{align*}
		E_{L} \overline{V}(2R) + I \overline{V}(7t)
		&\le C R^{m - \alpha} \ell(R)^{3/2}
		+C R^{m/2} \ell(R)^{1/2}
		\le C R^{m - \alpha/2}.
	\end{align*}
	Since~\begin{math} 2L \le \sqrt{R} \end{math} for large~\begin{math} R \end{math}, this
	proves~\eqref{eqn:13-7} with \begin{math} \delta = \alpha/2 \end{math}.
	
	\subsection{Sharp lower bounds at transition points}\label{subsec:13-4}
	Let \begin{math} \lvert u(z) \rvert \le \theta < 1 \end{math} and make the change of
	variables \begin{math} R = e^{x} \end{math}. With \begin{math} F(x) = R^{-m}J(R) \end{math}
	and \begin{math} M(x) = R^{-m}P_{z}(R) \end{math}, the monotonicity formula~\eqref{eqn:4-7}
	for~\begin{math} p = 1 \end{math}, which holds also in
	dimension~\begin{math} N = 1 \end{math}, takes the form
	\begin{equation}\label{eqn:13-11}
		F'(x) = M(x) + R^{1 - m} \int_{\partial B_{R}^{+} \cap \{y > 0\}} \lvert \partial_{r} U \rvert^{2}
		\ge M(x).
	\end{equation}
	The function~\begin{math} F \end{math} is locally absolutely continuous by integration in
	polar coordinates. Since \begin{math} \lvert Du \rvert \le C_{N} \end{math}
	with~\begin{math} C_{N} \ge 1 \end{math}, taking
	\begin{math} r = (1 - \theta)/(2C_{N}) \end{math} gives
	\begin{equation*}
		F(x) \ge F(0) \ge P_{z}(1) \ge \lvert B_{r} \rvert W_{0}((1 + \theta)/2) = :c_{\theta} > 0
		\qquad (x \ge 0).
	\end{equation*}
	If~\begin{math} N = 1 \end{math}, then \begin{math} F'(x) \ge P_{z}(1) \end{math}
	for~\begin{math} x \ge 0 \end{math}. Thus \begin{math} F(x) \ge c_{\theta} x \end{math},
	and~\eqref{eqn:1-11} follows from~\eqref{eqn:4-2} and the bound
	\begin{math} P_{z}(1) \ge c_{\theta} \end{math}.
	
	\step{A comparison for~\( N \ge 2 \)}
	Combining~\eqref{eqn:3-1} with~\eqref{eqn:13-1} applied at~\begin{math} d = bR \end{math},
	we obtain for~any~\begin{math} b \ge 2 \end{math}
	\begin{equation}\label{eqn:13-12}
		J(R) \le P_{z}(R) + C(1 + \log (bR))V_{z}((1 + b)R) + C R^{m}/b .
	\end{equation}
	Choose~\begin{math} b \end{math} so~that \begin{math} C/b \le c_{\theta}/4 \end{math} and
	let \begin{math} a = \log (2(1 + b)) \end{math}. Writing~\begin{math} r = (1 + b)R \end{math}, we
	have \begin{math} r + \sqrt{r} \le 2r = e^{x + a} \end{math}. By positivity
	of~\begin{math} W_{0} \end{math} and~\eqref{eqn:13-7},
	\begin{equation*}
		R^{-m} \big(P_{z}(R) + V_{z}(r) \big)
		\le (1 + \pi)e^{ma}M(x + a) + C_{b} e^{-\delta x}.
	\end{equation*}
	Dividing~\eqref{eqn:13-12} by~\begin{math} R^{m} \end{math}, we obtain
	\begin{equation*}
		c_{\theta} \le F(x)
		\le C_{b}(1 + x) \big(M(x + a) + e^{-\delta x} \big) + c_{\theta}/4.
	\end{equation*}
	Choose~\begin{math} x_{1} \end{math} so large that
	\begin{math} C_{b}(1 + x)e^{-\delta x} \le c_{\theta}/4 \end{math}
	for~\begin{math} x \ge x_{1} \end{math}. Then by~\eqref{eqn:13-11},
	\begin{align*}
		F'(x + a) &\ge M(x + a) \ge \frac{c_{\theta}}{2C_{b}(1 + x)}
		\qquad \textnormal{for a.e. } x \ge x_{1},\\
		F(x + a) &\ge F(x_{1} + a) + \frac{c_{\theta}}{2C_{b}}
		\log \frac{1 + x}{1 + x_{1}}.
	\end{align*}
	Hence \begin{math} F(x) \ge c \log x - C \end{math}, with constants depending only
	on~\begin{math} N, I, \theta \end{math}.
	
	For~\begin{math} x \end{math} large and
	\begin{math} x^{-1} \le \varepsilon \le 1/4 \end{math}, let
	\begin{math} r = R/(1 + 3 \varepsilon) \end{math}. Since
	\begin{math} \varepsilon r \ge 4R/(7x) \ge \sqrt{R} \end{math},
	\begin{math} (1 + 2 \varepsilon)r + \sqrt{(1 + 2 \varepsilon)r} \le R \end{math}.
	By~\eqref{eqn:13-3} and~\eqref{eqn:13-7}, we have
	\begin{align*}
		J(r) &\le (x/\pi + C) \big(\pi P_{z}(R) + C R^{m - \delta} \big)
		+P_{z}(R) + C R^{m}/\varepsilon\\
		&\le (x + C)P_{z}(R) + C R^{m}/\varepsilon .
	\end{align*}
	Since \begin{math} x - 1 \le \log r \end{math} and
	\begin{math} (R/r)^{m} \le 1 + C \varepsilon \end{math}, it follows from~\eqref{eqn:13-11}
	that for almost~every sufficiently large~\begin{math} x \end{math} and every such
	\begin{math} \varepsilon \end{math},
	\begin{align*}
		F(x - 1) &\le r^{-m}J(r)
		\le x(1 + C \varepsilon)M(x) + C/\varepsilon,\\
		xF'(x) &\ge xM(x)
		\ge (1 - C \varepsilon)F(x - 1) - C/\varepsilon .
	\end{align*}
	To eliminate the term~\begin{math} F(x - 1) \end{math}, set
	\begin{equation*}
		\overline{F}(x) = \int_{x - 1}^{x}F(t) \dd t, \qquad
		G(x) = F(x) + x^{-1} \overline{F}(x), \qquad
		\overline{F}'(x) = F(x) - F(x - 1).
	\end{equation*}
	For sufficiently large~\begin{math} x \end{math}, by~\eqref{eqn:13-2}, \eqref{eqn:13-5} and
	monotonicity we have
	\begin{equation*}
		c \log x - C \le F(x) \le G(x) \le (1 + x^{-1})F(x) \le C'x^{3/2}.
	\end{equation*}
	Thus \begin{math} \varepsilon = G(x)^{-1/2} \in [1/x, 1/4] \end{math}. Moreover,
	\begin{math} \overline{F}(x)/x \le G(x)/x \le \sqrt{G(x)} \end{math}. Consequently,
	almost~everywhere,
	\begin{align*}
		xG'(x) &= xF'(x) + F(x) - F(x - 1) - \overline{F}(x)/x\\
		&\ge G(x) - 2 \overline{F}(x)/x - C \varepsilon F(x - 1) - C/\varepsilon\\
		&\ge G(x) - C_{0} \sqrt{G(x)}.
	\end{align*}
	It follows that
	\begin{equation*}
		\left(\frac{\sqrt{G(x)} - C_{0}}{\sqrt{x}} \right)'
		= \frac{xG'(x) - G(x) + C_{0} \sqrt{G(x)}}{2x^{3/2} \sqrt{G(x)}} \ge 0 .
	\end{equation*}
	Choose \begin{math} x_{0} = x_{0}(N, I, \theta) \end{math} large~enough that
	\begin{math} \sqrt{G(x_{0})} \ge C_{0} + 1 \end{math}. Then
	\begin{math} 2F(x) \ge G(x) \ge x/x_{0} \end{math} for~\begin{math} x \ge x_{0} \end{math}.
	Together with the case~\begin{math} N = 1 \end{math}, this gives
	\begin{equation}\label{eqn:13-13}
		J(R) \ge cR^{m} \log R \qquad (R \ge R_{0}(N, I, \theta)).
	\end{equation}
	
	\step{Conclusion}
	For~\begin{math} N \ge 2 \end{math}, we combine~\eqref{eqn:13-13} and~\eqref{eqn:13-12}
	with~\begin{math} b = 2 \end{math} and use~\eqref{eqn:13-2} and~\eqref{eqn:13-5} to obtain
	\begin{equation*}
		c R^{m} \log R \le C R^{m} \sqrt{\ell(R)} + C \ell(R)V_{z}(3R).
	\end{equation*}
	Since \begin{math} \sqrt{\ell(R)} = o(\log R) \end{math}, we have
	\begin{math} V_{z}(3R) \ge c'R^{m} \end{math} for large~\begin{math} R \end{math}.
	By~\eqref{eqn:13-7} and \begin{math} 3R + \sqrt{3R} \le 4R \end{math},
	\begin{equation*}
		V_{z}(4R) \ge V_{z}(3R) \ge c'R^{m}, \qquad
		\pi P_{z}(4R) \ge V_{z}(3R) - C R^{m - \delta} \ge \tfrac{c'}{2} R^{m}.
	\end{equation*}
	Replacing~\begin{math} 4R \end{math} by~\begin{math} R \end{math} proves~\eqref{eqn:1-11}
	after increasing \begin{math} R_{0} \end{math}.
	
	For~every~\begin{math} N \ge 1 \end{math}, the inclusion
	\begin{math} B_{R}^{+} \subset B_{R} \times (0, \infty) \end{math} and the
	estimate~\eqref{eqn:3-1} yield
	\begin{equation*}
		J(R) \le \E_{\mathrm{ext}}(u; B_{R}), \qquad
		J(R) \le P_{z}(R) + C \int_{B_{R}} \Gamma \le C'\E(u; B_{R}).
	\end{equation*}
	Finally, set~\begin{math} v = 1 - u^{2} \end{math} and choose
	\begin{math} 0 \le \eta \le 1 \end{math} by rescaling a~fixed smooth~cutoff so~that it
	equals one on~\begin{math} B_{R/2} \end{math} and is supported
	in~\begin{math} B_{R} \end{math}. Since
	\begin{math} \lVert A \eta \rVert_{1} \le C R^{m} \end{math} and
	\begin{math} 4W_{0}(u) = v^{2} \le v \le 2(1 - \lvert u \rvert) \end{math}, we deduce
	from~\eqref{eqn:4-5} that
	\begin{align*}
		cR^{m} \log R &\le J(R/2) \le P_{z}(R) + C \int \eta \Gamma\\
		&= P_{z}(R) + C \int v A \eta + 2C \int \eta u^{2}v
		\le C'R^{m} + C'D_{z}(R).
	\end{align*}
	This proves~\eqref{eqn:1-12} and hence part~(ii) of~\textbf{\cref{thm:1-2}}.
	
	\subsection{Reduction to an estimate at infinity}\label{subsec:13-5}
	By~\eqref{eqn:13-2}, the estimates~\eqref{eqn:1-9} and~\eqref{eqn:1-10} follow once we show
	that \begin{math} \overline{V}(R) \le C R^{m} \end{math}. For~\begin{math} N = 1 \end{math} this
	follows from~\eqref{eqn:4-4}, since \begin{math} \int_{\R} \lvert u' \rvert \le 2(2I + 1) \end{math}.
	Assume henceforth that~\begin{math} N \ge 2 \end{math}.
	Write~\begin{math} d = m = N - 1 \end{math}, \begin{math} Z = \{u = 0\} \end{math}
	and~\begin{math} J_{z}(R) = J(R) \end{math}, making the center of the half-ball explicit.
	If~\begin{math} Z \end{math} is empty, then~\begin{math} \lvert u \rvert \equiv 1 \end{math}
	by~\eqref{eqn:4-3}. We may thus assume \begin{math} Z \ne \varnothing \end{math}.
	Write~\begin{math} \dd \mu = h \dd X \end{math}. By~\eqref{eqn:5-1},
	\begin{equation*}
		d \A(X, Y) = K(X - Y)(1 - \nu(X) \cdot \nu(Y)) \dd \mu(X)d \mu(Y).
	\end{equation*}
	Here~\begin{math} \nu = Du/h \end{math} where~\begin{math} h > 0 \end{math}, and we
	take~\begin{math} \nu \end{math} to be an arbitrary unit~vector elsewhere. Recall
	from~\eqref{eqn:13-2} and~\eqref{eqn:13-5} that
	\begin{equation}\label{eqn:13-14}
		\sup_{z} \big(V_{z}(R) + P_{z}(R) \big) \le C R^{d} \sqrt{\ell(R)} \qquad (R \ge 1).
	\end{equation}
	We shall also use the local bounds
	\begin{equation}\label{eqn:13-15}
		P_{z}(R) \le C(V_{z}(2R) + R^{d}), \quad
		(1 - \lvert u \rvert)^{2} + h \le C(1 + \dist (X, \{u = 0\}))^{-2}.
	\end{equation}
	Indeed, for~\begin{math} R\ge\max\{4,2r_\theta\} \end{math} take~\begin{math} T=R/4 \end{math} in the proof
	of~\eqref{eqn:13-2}. Since~\begin{math} 2T+r_\theta\le R \end{math}, we have
	\begin{equation*}
		P_z(R)\le C M_{R/4}+CR^{N-2}\le C V_z(2R)+CR^{d-1}.
	\end{equation*}
	For bounded~\begin{math} R \end{math} we use~\begin{math} W_0(u)\le 1/4 \end{math}. The second bound follows
	from~\eqref{eqn:4-3}.
	
	\step{The limit at a zero}
	For~\begin{math} z \in Z \end{math}, take~\begin{math} \theta = 1/2 \end{math} in the proof
	of~\eqref{eqn:13-13}. With~\begin{math} F, G \end{math} and~\begin{math} C_{0} \end{math}
	as~in that proof, write
	\begin{equation*}
		F(x) = e^{-dx}J_{z}(e^{x}), \qquad
		G(x) = F(x) + \frac{1}{x} \int_{x - 1}^{x} F(t) \dd t, \qquad
		P(x) = \frac{(\sqrt{G(x)} - C_{0})^{2}}{x}.
	\end{equation*}
	We distinguish \begin{math} P(x) \end{math} from the potential
	energy~\begin{math} P_{z}(R) \end{math}. The preceding argument shows that for
	\begin{math} x \ge x_{0}(N, I) \end{math} the function~\begin{math} P \end{math} is
	nondecreasing and
	\begin{equation*}
		cx \le F(x) \le G(x) \le (1 + 1/x)F(x) \le Cx^{3/2}, \qquad
		\sqrt{G(x)} > C_{0}.
	\end{equation*}
	Since~\begin{math} F(x) \to \infty \end{math} and
	\begin{math} P(x)/(F(x)/x) = (1 - C_{0}/\sqrt{G(x)})^{2}G(x)/F(x) \to 1 \end{math}, it follows that
	\begin{equation}\label{eqn:13-16}
		L_{\infty} = \lim_{x \to \infty}F(x)/x = \lim_{x \to \infty}P(x) \in (0, \infty].
	\end{equation}
	The inclusions of balls of radii \begin{math} R \pm \lvert z - z' \rvert \end{math} show
	that~\begin{math} L_{\infty} \end{math} is independent of the fixed center. If
	\begin{math} L_{\infty} \le C(N, I) \end{math}, then at \emph{every} zero and
	for~\begin{math} x \ge x_{0} \end{math},
	\begin{equation*}
		\frac{F(x)}{x} \le \frac{G(x)}{x}
		\le \left(\sqrt{L_{\infty}} + \frac{C_{0}}{\sqrt{x}} \right)^{2}.
	\end{equation*}
	The choice of~\begin{math} x_{0} \end{math} is uniform in~\begin{math} u \end{math}
	and~\begin{math} z \end{math}.
	
	\step{A formula for the horizontal derivatives}
	Let~\begin{math} P_y \end{math} be the Poisson kernel and~\begin{math} V=D_XU=P_y*Du \end{math}.
	For a~Lipschitz function~\begin{math} \psi \end{math} supported in~\begin{math} B_r(z) \end{math} with
	\begin{math} \lvert\psi\rvert\le 1 \end{math}, let~\begin{math} L_\psi=\operatorname{Lip}\psi \end{math}.
	Since~\begin{math} P_y*P_y=P_{2y} \end{math}, we have
	\begin{align*}
		y\int\psi V\otimes V\dd X
		&=\int\psi(X)\nu(X)\otimes (yP_{2y}*Du)(X)\dd\mu(X)+\mathcal R_y,\\
		\mathcal R_y
		&=\iint P_y(H)\big(\psi(X+H)-\psi(X)\big)
		\nu(X)\otimes yV(X+H,y)\dd\mu(X)\dd H .
	\end{align*}
	Indeed, expand the first factor~\begin{math} V \end{math} and translate by~\begin{math} H \end{math}.
	For fixed~\begin{math} H \end{math} the difference of the cutoffs is supported in
	\begin{math} B_r(z)\cup B_r(z-H) \end{math}. Since~\begin{math} y\lVert V\rVert_\infty
		\le y\lVert D_XP_y\rVert_1\le C \end{math}, both integrals converge absolutely and
	\begin{equation*}
		\lvert\mathcal R_y\rvert
		\le C\overline V(r)\int P_y(H)\min\{2,L_\psi\lvert H\rvert\}\dd H
		\le C\overline V(r)(L_\psi y)^{1/2}.
	\end{equation*}
	In the last step we used~\begin{math} \int \lvert H\rvert^{1/2}P_1(H)\dd H<\infty \end{math}.
	
	\begin{lemma}\label{lem:13-1}
		If \begin{math} L_{\infty} \le C(N, I) \end{math}, then
		\begin{math} \overline{V}(R) \le C'(N, I) R^{d} \end{math}
		for~all~\begin{math} R \ge 1 \end{math}.
	\end{lemma}
	\begin{proof}
		Fix a~zero~\begin{math} z \end{math}. Choose~\begin{math} 0\le\chi\le1 \end{math} supported in~\begin{math} B_{3R}(z) \end{math}, equal to one
		on~\begin{math} B_{2R}(z) \end{math} and satisfying~\begin{math} \lvert D\chi\rvert\le C/R \end{math}.
		Taking the trace in the preceding formula with~\begin{math} \psi=\chi \end{math}, we have
		\begin{equation*}
			y\int\chi\lvert D_XU\rvert^2\dd X
			=\int\chi(X)\nu(X)\cdot(yP_{2y}*Du)(X)\dd\mu(X)+o(R^d).
		\end{equation*}
		Indeed, for~\begin{math} R^{1/8}\le y\le R^{1/4} \end{math}, by~\eqref{eqn:13-14} the error
		is at most~\begin{math} C R^{d-3/8}\sqrt{\ell(R)} \end{math}. All errors below are uniform in~\begin{math} u,z,y \end{math}.
		
		We first~estimate the contribution of the exceptional balls in~\eqref{eqn:13-4}.
		Let~\begin{math} t = R^{2/3} \end{math} and partition~\begin{math} B_{3R}(z) \end{math} by
		intersecting it with a~grid of cubes of diameter~\begin{math} t/4 \end{math}. The centers
		at which \eqref{eqn:13-4} may fail lie in at~most~\begin{math} I \end{math} balls of
		radius~\begin{math} 5t \end{math}. The union of the corresponding cubes has
		\begin{math} \mu \end{math}-measure at~most
		\begin{math} CI t^{d} \sqrt{\ell(R)} = o(R^{d}) \end{math} by \eqref{eqn:13-14}. On this union
		the vector convolution multiplied by~\begin{math} y \end{math} is bounded. On each
		remaining cube with center~\begin{math} a \end{math} we have
		\begin{equation*}
			\A(B_{t}(a)^{2}) \le C t^{d - 2} \ell(R)^{3/2}
		\end{equation*}
		by~\eqref{eqn:13-1}, \eqref{eqn:13-4} and~\eqref{eqn:13-14}. On these cubes we replace
		\begin{math} \nu(X)\cdot(y P_{2y}*Du)(X) \end{math} by~\begin{math} y(P_{2y}*h)(X) \end{math}.
		For~\begin{math} \lvert X-X'\rvert\le t/2 \end{math}, both points belong to~\begin{math} B_t(a) \end{math}
		when~\begin{math} X \end{math} belongs to the cube. Since
		\begin{math} y P_{2y}(H)\le C y^2 K(H) \end{math}, the sum of the errors in this range is at most
		\begin{equation*}
			C y^2 (R/t)^{d+1} t^{d-2}\ell(R)^{3/2}
			\le C R^{d-1/2}\ell(R)^{3/2}=o(R^d).
		\end{equation*}
		For~\begin{math} \lvert X-X'\rvert>t/2 \end{math}, we only need~\begin{math} h\le C \end{math}.
		The corresponding error is at most
		\begin{equation*}
			C\overline V(3R)y^2\int_{t/2}^\infty \frac{\dd r}{r^2}
			\le C R^{d-1/6}\sqrt{\ell(R)}=o(R^d).
		\end{equation*}
		For~\begin{math} \lvert u(X) \rvert \le \sqrt{2/3} \end{math}, by~\eqref{eqn:1-11} we have
		\begin{math} y(P_{2y}*h)(X) \ge c y^{-d}V_{X}(y) \ge c' \end{math}.
		We integrate this lower bound on the remaining cubes. Since
		\begin{equation*}
			\int_{R^{1/8}}^{R^{1/4}} \frac{\dd y}{y} = \tfrac18 \log R, \qquad
			I t^{d} \sqrt{\ell(R)} \log R = o(R^{d}\log R),
		\end{equation*}
		the discarded cubes contribute at most~\begin{math} o(R^{d}\log R) \end{math}
		to the integral of~\begin{math} c' \end{math} with respect to
		\begin{math} \dd\mu\,\dd y/y \end{math}. The cylinder of integration lies in
		\begin{math} B_{4R}^{+}((z, 0)) \end{math}. Hence
		\begin{equation*}
			c \log R \int_{B_{2R}(z) \cap \{\lvert u \rvert \le \sqrt{2/3}\}}h
			\le C J_{z}(4R) + o(R^{d} \log R) \le C'R^{d} \log R .
		\end{equation*}
		Apply the integral estimate in~\textbf{\cref{subsec:13-3}} with~\begin{math} E=B_R(z) \end{math}
		and~\begin{math} b_{0}=R \end{math}. By~\eqref{eqn:13-14},
		\begin{equation*}
			V_z(R) \le 2\int_{B_{2R}(z)\cap\mathcal C}h + C R^{-1}\overline V(R)
			\le C R^d + C R^{d-1}\sqrt{\ell(R)} \le C'R^d .
		\end{equation*}
		By smoothness, we may increase~\begin{math} C' \end{math} to cover bounded radii. For an
		arbitrary center~\begin{math} z' \end{math}, either~\begin{math} B_{2R}(z') \end{math}
		contains a~zero, in which case we apply the estimate at that zero with
		radius~\begin{math} 3R \end{math}, or we can apply \eqref{eqn:4-3}
		on~\begin{math} B_{R}(z') \end{math}.
	\end{proof}
	
	\step{The estimate in dimension three}
	Let~\begin{math} N = 3 \end{math}. By~\eqref{eqn:5-1} and the divergence theorem, for every~\begin{math} z \end{math} we have
	\begin{align*}
		\frac{V_z(R)^2}{R^4}
		&= \frac{1}{R^4}\left\lvert\int_{\partial B_R(z)} u\,\nu_{\partial B_R(z)}\dd S\right\rvert^2
		+ \frac{1}{c_{3,1}}\iint_{B_R(z)^2}
		\frac{\lvert X-X'\rvert^4}{R^4}\dd\A(X,X')\\
		&\le (4\pi)^2 + \frac{1}{c_{3,1}}\iint_{\R^3\times\R^3}
		\min\left\{16,\frac{\lvert X-X'\rvert^4}{R^4}\right\}\dd\A(X,X').
	\end{align*}
	The last integral tends to zero by~\eqref{eqn:13-6} and dominated convergence.
	Hence~\begin{math} \limsup_{R\to\infty} R^{-2}\overline V(R)\le 4\pi \end{math}.
	At any zero~\begin{math} z \end{math}, by~\eqref{eqn:13-2} and~\eqref{eqn:13-12} with~\begin{math} b=2 \end{math},
	\begin{equation*}
		L_{\infty} = \lim_{R\to\infty}\frac{J_z(R)}{R^2\log R}
		\le C\limsup_{R\to\infty}\frac{\overline V(3R)}{R^2} \le 36\pi C.
	\end{equation*}
	By~\textbf{\cref{lem:13-1}} and~\eqref{eqn:13-2}, part~(i) follows for~\begin{math} N=3 \end{math}.
	
	\subsection{Comparison with the harmonic extension of a step}\label{subsec:13-6}
	For both \begin{math} N \ge 4 \end{math} and~\begin{math} N = 2 \end{math} we shall compare
	the harmonic extension with that of a~step. In the original variables we have
	\begin{math} U(X, y) = P_{y}*u(X) \end{math}, where
	\begin{equation*}
		P_{y}(H) = \frac{\Gamma((N + 1)/2)}{\pi^{(N + 1)/2}}
		\frac{y}{(\lvert H \rvert^{2} + y^{2})^{(N + 1)/2}} .
	\end{equation*}
	We write~\begin{math} D_{X} \end{math} for the horizontal gradient
	and~\begin{math} D \end{math} for the full~gradient of the extension. For
	\begin{math} e \in \mathbb{S}^{N - 1} \end{math} set
	\begin{equation*}
		s_{e}(Z) = \sgn (e \cdot Z), \qquad
		A_{e}(Z, t) = \frac{2}{\pi} \arctan \frac{e \cdot Z}{t} \quad (t > 0).
	\end{equation*}
	Integration over~\begin{math} e^{\perp} \end{math} reduces \begin{math} P_{t} \end{math} to the
	one-dimensional Poisson kernel \begin{math} t/(\pi(r^{2} + t^{2})) \end{math} in the
	variable~\begin{math} r = e \cdot Z \end{math}. Convolution with the sign function then
	gives~\begin{math} A_{e} = P_{t}*s_{e} \end{math}.
	
	Fix~\begin{math} a > 0 \end{math} and~\begin{math} \varrho > 0 \end{math}. After translation we
	may take the~origin as the center of the balls. Write~\begin{math} \ell = \log R \end{math}
	and \begin{math} \Lambda = \sqrt{\ell} \end{math} for large~\begin{math} R \end{math}.
	By~\eqref{eqn:13-14}, for~each fixed~\begin{math} A \ge 1 \end{math} we have
	\begin{equation*}
		\sup_{z} \big(\mu(B_{r}(z)) + P_{z}(r) \big) \le C_{A}\Lambda r^{d}
		\qquad (1 \le r \le A R).
	\end{equation*}
	Throughout this subsection we assume
	\begin{equation}\label{eqn:13-17}
		\A(B_{(a + 4 \varrho)R}^{2}) \le C_{a, \varrho}\Lambda R^{d - 2} \ell .
	\end{equation}
	We verify~\eqref{eqn:13-17} separately in the two~cases below. The constants in the next
	four lemmas may also depend on~\begin{math} a, \varrho \end{math} and on the fixed
	parameters in the statements.
	
	\begin{lemma}\label{lem:13-2}
		Fix~\begin{math} M \ge 1 \end{math} and~\begin{math} k \ge 0 \end{math}.
		Let~\begin{math} m_{*} = 4(M + k + 1) \end{math} and \begin{math} B_{*} \ge 100N^{2}m_{*} \end{math}.
		For~every~\begin{math} T \ge \ell \end{math} with \begin{math} T^{2B_{*}} \le R \end{math},
		there is a~measurable set \begin{math} G_{R} \subset B_{(a + 2 \varrho)R} \cap \{h > 0\} \end{math},
		independent of~\begin{math} y \end{math}, such~that
		\begin{equation*}
			\mu(B_{(a + 2 \varrho)R} \setminus G_{R}) \le C R^{d} T^{-M}.
		\end{equation*}
		For~each~\begin{math} X \in G_{R} \end{math}, set~\begin{math} e = \nu(X) \end{math}. Then for
		\begin{math} T^{B_{*}} \le y \le R/T^{B_{*}} \end{math} we have
		\begin{align*}
			&\int_{B_{T^{m_{*}}}} \lvert u(X + yZ) - s_{e}(Z) \rvert \dd Z \le C T^{-N m_{*}},\\
			&\lVert U(X + yZ, yt) - A_{e}(Z, t) \rVert_{C^{2}_{Z, t}(B_{T^{m_{*}}/2} \times [b, b^{-1}])}
			\le C_{b} T^{-m_{*}} \qquad (0 < b < 1),\\
			&\left\lvert y(P_{2y}*Du)(X) - \frac{\nu(X)}{\pi} \right\rvert \le C T^{-m_{*}}.
		\end{align*}
		In~particular, taking~\begin{math} T = \ell \end{math} gives estimates on
		\begin{math} [\ell^{B_{*}}, R/\ell^{B_{*}}] \end{math}. For
		\begin{math} 0 < \alpha < \beta < 1 \end{math} we may take~\begin{math} T = R^{\gamma} \end{math}
		with \begin{math} 0 < \gamma < \min (\alpha, 1 - \beta)/B_{*} \end{math}. The errors then decay as
		a~power of~\begin{math} R \end{math}, uniformly for
		\begin{math} R^{\alpha} \le y \le R^{\beta} \end{math}.
	\end{lemma}
	
	\begin{proof}
		Let~\begin{math} \mathcal{Z}=\{u=0\} \end{math} and~\begin{math} L_0=T^{2m_*} \end{math}. As in~\textbf{\cref{subsec:13-3}},
		take~\begin{math} b_0=L_0/2 \end{math} and~\begin{math} E=B_{(a+2\varrho)R}\cap\{\dist(X,\mathcal{Z})>L_0\} \end{math}.
		Since~\begin{math} E_{b_0}\cap\mathcal C=\varnothing \end{math} for large~\begin{math} R \end{math}, we have
		\begin{equation*}
			\mu(E)\le C L_0^{-1}\overline V((a+2\varrho)R)
			\le C\Lambda R^d T^{-2m_*}\le CR^d T^{-M}.
		\end{equation*}
		We discard~\begin{math} E \end{math}.
		
		For~\begin{math} L \ge 1 \end{math} define
		\begin{equation*}
			D_{L}(X) = L^{-d} \int_{B_{2L}(X)}
			(1 - \nu(X) \cdot \nu(Y)) \dd \mu(Y), \qquad
			\varepsilon = T^{-10N^{2}m_{*}}.
		\end{equation*}
		Consider a~dyadic radius~\begin{math} L \end{math} satisfying
		\begin{math} T^{B_{*} + m_{*}} \le L \le 2RT^{m_{*} - B_{*}} \end{math}. We may
		apply~\eqref{eqn:13-17}, using~\begin{math} N + 1 - d = 2 \end{math}, since
		\begin{math} 2L \le 4RT^{m_{*} - B_{*}} < \varrho R \end{math} for large~\begin{math} R \end{math}.
		This gives
		\begin{equation*}
			\int_{B_{(a + 2 \varrho)R}}D_{L} \dd \mu
			\le C\Lambda L^{2} R^{d - 2} \ell .
		\end{equation*}
		There are at~most~\begin{math} C \ell \end{math} such radii. The union of the sets
		\begin{math} \{D_{L} > \varepsilon\} \end{math} in this ball has
		\begin{math} \mu \end{math}-measure at~most
		\begin{equation*}
			C R^{d} \ell^{5/2} T^{2m_{*} - 2B_{*} + 10N^{2}m_{*}} \le C R^{d} T^{-M}.
		\end{equation*}
		Removing these sets and~\begin{math} \{h = 0\} \end{math} leaves
		\begin{math} G_{R} \end{math}.
		
		Fix~\begin{math} X \in G_{R} \end{math} and choose a~dyadic \begin{math} L \end{math}
		such~that \begin{math} T^{m_{*}} y \le L < 2T^{m_{*}} y \end{math}. In the coordinates
		\begin{math} Y = X + x + re \end{math}, with~\begin{math} x \in e^{\perp} \end{math}, put
		\begin{math} Q = \{\lvert x \rvert < L, \ \lvert r \rvert < L\} \end{math}. The Cauchy--Schwarz inequality and the bound
		on~\begin{math} \mu \end{math} give
		\begin{equation*}
			\int_{Q} \lvert D_{e^{\perp}}u \rvert
			\le \left(2 \int_{Q} h \right)^{1/2}
			\left(\int_{Q}(h - \partial_{e}u) \right)^{1/2}
			\le C \sqrt{\Lambda \varepsilon} L^{d}, \qquad
			\int_{Q} (\partial_{e}u)_{-} \le \varepsilon L^{d} .
		\end{equation*}
		Here \begin{math} v_{-} = \max (-v, 0) \end{math}. Denote by~\begin{math} w(r) \end{math} the
		average of~\begin{math} u(X + x + re) \end{math} over~\begin{math} \lvert x \rvert < L \end{math} and set
		\begin{math} v(r) = \max_{-L \le t \le r}w(t) \end{math}. Then
		\begin{equation*}
			0 \le v(r) - w(r) \le \int_{-L}^{L} (w')_{-} \dd t \le C \varepsilon .
		\end{equation*}
		The Poincar\'e inequality on the base balls yields
		\begin{equation*}
			\frac{1}{\lvert Q \rvert} \int_{Q} \lvert u - v(r) \rvert
			\le \frac{CL}{\lvert Q \rvert} \int_{Q} \lvert D_{e^{\perp}}u \rvert + C \varepsilon
			\le C \sqrt{\Lambda \varepsilon} .
		\end{equation*}
		By the assumed potential bound, \begin{math} \int_{Q} W_{0}(u) \le C\Lambda L^{d} \end{math}.
		Since \begin{math} 1 - \lvert u \rvert \le 2 \sqrt{W_{0}(u)} \end{math},
		\begin{equation*}
			\frac{1}{\lvert Q \rvert} \int_{Q} (1 - \lvert u \rvert) \le C\Lambda^{1/2} L^{-1/2}.
		\end{equation*}
		Choose~\begin{math} r_{0} \in [-L, L] \end{math} so~that~\begin{math} \sgn (r - r_{0}) \end{math}
		agrees with the sign of the nondecreasing function~\begin{math} v \end{math} wherever
		\begin{math} v \ne 0 \end{math}, except possibly at one point.
		Since~\begin{math} \lvert v \rvert \le 1 \end{math},
		\begin{equation*}
			\frac{1}{\lvert Q \rvert} \int_{Q} \lvert u - \sgn (r - r_{0}) \rvert
			\le C\Lambda^{1/2}(\sqrt{\varepsilon} + L^{-1/2}) \le C T^{-4N^{2}m_{*}}.
		\end{equation*}
		
		To locate \begin{math} r_{0} \end{math}, set \begin{math} \sigma = T^{-2N m_{*}} \end{math}.
		Since \begin{math} \sigma L \ge 4L_{0} \end{math}, there is a~zero in
		\begin{math} B_{\sigma L/4}(X) \end{math}. Choose a~cutoff
		\begin{math} 0 \le \zeta \le 1 \end{math} supported in
		\begin{math} B_{\sigma L}(X) \end{math}, equal to~one in
		\begin{math} B_{\sigma L/2}(X) \end{math} and satisfying
		\begin{math} \lvert D \zeta \rvert \le C/(\sigma L) \end{math}. At this zero, the lower~bound on the
		variation in~\eqref{eqn:1-11} gives \begin{math} \int \zeta h \ge c(\sigma L)^{d} \end{math}.
		If \begin{math} \lvert r_{0} \rvert \ge \sigma L \end{math}, the step is a~constant
		\begin{math} c_{*} \in \{-1, 1\} \end{math} on the support of~\begin{math} \zeta \end{math}.
		Integration by parts yields
		\begin{equation*}
			c(\sigma L)^{d} \le \int \zeta h
			\le \varepsilon L^{d} - \int (u - c_{*}) \partial_{e} \zeta
			\le C L^{d}(\varepsilon + \sigma^{-1}T^{-4N^{2}m_{*}}).
		\end{equation*}
		For large~\begin{math} T \end{math} this is impossible, since
		\begin{math} \sigma^{-d} \varepsilon + \sigma^{-N}T^{-4N^{2}m_{*}} \to 0 \end{math}. Thus
		\begin{math} \lvert r_{0} \rvert < \sigma L \end{math}. Moving the step to the~origin changes the integral
		by at~most~\begin{math} C \sigma L^{N} \end{math}, so
		\begin{equation*}
			\int_{B_{T^{m_{*}}}} \lvert u(X + yZ) - s_{e}(Z) \rvert \dd Z
			\le C(L/y)^{N}(T^{-4N^{2}m_{*}} + \sigma) \le C T^{-N m_{*}}.
		\end{equation*}
		
		For \begin{math} t \in [b, b^{-1}] \end{math}, all derivatives of~\begin{math} P_{t} \end{math}
		of~order at~most two in~\begin{math} (Z, t) \end{math} are bounded by
		\begin{math} C_{b}(1 + \lvert Z \rvert)^{-N - 1} \end{math}. We use the preceding estimate to bound the
		convolution of the trace difference over~\begin{math} B_{T^{m_{*}}} \end{math}. For
		\begin{math} \lvert Z \rvert \le T^{m_{*}}/2 \end{math} the integral over the complement is bounded by
		\begin{math} C_{b} \int_{T^{m_{*}}/2}^{\infty} r^{-2} \dd r \le C_{b}' T^{-m_{*}} \end{math}. This
		proves the~\begin{math} C^{2} \end{math} estimate. Evaluating
		at~\begin{math} (Z, t) = (0, 2) \end{math}, where \begin{math} D_{Z} A_{e}(0, 2) = e/\pi \end{math},
		gives the last assertion.
	\end{proof}
	
	\begin{lemma}\label{lem:13-3}
		Let the parameters be as~in~\textbf{\cref{lem:13-2}}. Suppose
		that~\begin{math} \psi \end{math} is supported in~\begin{math} B_{aR} \end{math} and
		satisfies~\begin{math} \lvert \psi \rvert \le 1 \end{math} and
		\begin{math} \operatorname{Lip} \psi \le \ell^{k}/R \end{math}. Then for~each
		\begin{math} T^{B_{*}} \le y \le R/T^{B_{*}} \end{math} we have
		\begin{align*}
			\left\lvert y \int \psi D_{X}U \otimes D_{X}U \dd X
			- \frac{1}{\pi} \int \psi \nu \otimes \nu \dd \mu \right\rvert
			&\le C R^{d} T^{-M},\\
			\left\lvert y \int \psi U_{y}^{2} \dd X - \frac{1}{\pi} \int \psi \dd \mu \right\rvert
			&\le C R^{d} T^{-M}.
		\end{align*}
		On the full cylinder,
		\begin{align*}
			\int_{0}^{\infty} \int \psi D_{X}U \otimes D_{X}U \dd X \dd y
			&= \frac{\ell}{\pi} \int \psi \nu \otimes \nu \dd \mu
			+O(\Lambda R^{d} \log \ell),\\
			\int_{0}^{\infty} \int \psi U_{y}^{2} \dd X \dd y
			&= \frac{\ell}{\pi} \int \psi \dd \mu + O(\Lambda R^{d} \log \ell).
		\end{align*}
	\end{lemma}
	
	\begin{proof}
		Write~\begin{math} V = D_{X}U = P_{y}*Du \end{math}. Since~\begin{math} \int P_{y} = 1 \end{math}, we
		have
		\begin{equation*}
			\int_{B_{aR}} \lvert V \rvert \dd X \le \int P_{y}(H) \mu(B_{aR}(-H)) \dd H
			\le C \Lambda R^{d}, \qquad
			\lVert DU(\cdot, y) \rVert_{\infty} \le C/(1 + y).
		\end{equation*}
		For~\begin{math} y \ge 1 \end{math} the second~estimate follows directly from the kernel.
		For~\begin{math} 0 < y \le 1 \end{math} we use the uniform bound
		on~\begin{math} Du \end{math} together with
		\begin{math} U_y=-P_y*((-\Delta)^{1/2}u) \end{math}.
		Apply the formula in~\textbf{\cref{subsec:13-5}} for~\begin{math} y\int\psi V\otimes V \end{math}.
		The error due to~\begin{math} \psi \end{math} is at most
		\begin{math} C\Lambda R^d(\ell^k y/R)^{1/2} \end{math}.
		On~\begin{math} G_R \end{math} we use~\textbf{\cref{lem:13-2}}, and on its complement
		\begin{math} y\lVert P_{2y}*Du\rVert_\infty\le C \end{math}. Then
		\begin{align*}
			&\left\lvert y\int\psi V\otimes V\dd X
			-\frac1\pi\int\psi\nu\otimes\nu\dd\mu\right\rvert\\
			&\quad\le C R^d\left(\Lambda T^{(k-B_*)/2}
			+\Lambda T^{-m_*}+T^{-M}\right)
			\le C R^d T^{-M},
		\end{align*}
		since~\begin{math} \Lambda\le T^{1/2} \end{math} and~\begin{math} y\le R/T^{B_*} \end{math}.
		
		For the vertical estimate, set
		\begin{math} J_\psi(y) = \int \psi(U_{y}^{2} - \lvert D_{X}U \rvert^{2}) \dd X \end{math}. Since
		\begin{math} U_{yy} = -\Delta_{X} U \end{math}, integration by parts gives
		\begin{equation*}
			J_\psi'(y) = 2 \int U_{y} D_{X}U \cdot D \psi \dd X, \qquad
			\lvert J_\psi(R) \rvert \le C R^{N - 2}.
		\end{equation*}
		Integrating back from the upper endpoint gives, for~\begin{math} 0 < y \le R \end{math},
		\begin{equation*}
			\lvert J_\psi(y) \rvert \le C \Lambda R^{d - 1} \left(1 + \ell^{k}
			\log \frac{1 + R}{1 + y} \right).
		\end{equation*}
		In the stated range of heights, \begin{math} y \lvert J_\psi(y) \rvert \le C R^{d} T^{-M} \end{math}.
		Taking the trace of the horizontal estimate now gives the vertical estimate.
		
		For the estimates on the full cylinder, take~\begin{math} T = \ell \end{math}.
		For~\begin{math} 0 < y < R \end{math} we have
		\begin{math} \int_{B_{aR}} \lvert D_{X}U \rvert^{2} \dd X \le C \Lambda R^{d}/(1 + y) \end{math}. For the
		vertical term we need a~bound independent of~\begin{math} D \psi \end{math}. Apply the
		estimate for~\begin{math} J_\psi \end{math} to a~nonnegative cutoff equal to~one
		on~\begin{math} B_{aR} \end{math}, supported in~\begin{math} B_{(a + 2)R} \end{math} and
		with gradient bounded by~\begin{math} 1/R \end{math}. Since
		\begin{math} s \log (1/s) \le 1 \end{math} on~\begin{math} (0, 1] \end{math}, we obtain
		\begin{equation*}
			\int_{B_{aR}} U_{y}^{2} \dd X
			\le \frac{C \Lambda R^{d}}{1 + y} + C \Lambda R^{d - 1} \left(1 + \log \frac{1 + R}{1 + y} \right)
			\le \frac{C'\Lambda R^{d}}{1 + y}.
		\end{equation*}
		Thus the intervals \begin{math} (0, \ell^{B_{*}}) \end{math} and
		\begin{math} (R/\ell^{B_{*}}, R) \end{math} omitted above contribute
		\begin{math} O(\Lambda R^{d} \log \ell) \end{math} for fixed~\begin{math} B_{*} \end{math}.
		Above height~\begin{math} R \end{math} we have
		\begin{math} \int_{R}^{\infty} \int_{B_{aR}} \lvert DU \rvert^{2} \le C R^{N} \int_{R}^{\infty} y^{-2}dy
			= C R^{d} \end{math}. This proves both formulas.
	\end{proof}
	Let~\begin{math} R \to \infty \end{math}. Both the centers and the orthonormal coordinates
	may vary with~\begin{math} R \end{math}. We take the~origin in the new coordinates as
	center. For~\begin{math} Y = R^{\tau} \end{math} set
	\begin{equation*}
		\Sigma_{Y, c} = \{X:U(X, Y) = c\}, \qquad g = \lvert D_{X}U(\cdot, Y) \rvert, \quad
		\mathbf{n} = D_{X}U/g, \quad b(c) = \frac{2}{\pi} \cos^{2} (\pi c/2).
	\end{equation*}
	We consider only regular values of~\begin{math} U(\cdot, Y) \end{math} and denote surface
	measure by~\begin{math} dS \end{math}. Fix compact intervals
	\begin{math} \mathcal{I}\Subset(0, 1) \end{math} and \begin{math} J\Subset(-1, 1) \end{math}
	of positive length.
	
	\begin{lemma}\label{lem:13-4}
		For~all parameters \begin{math} (\tau, c) \in \mathcal{I} \times J \end{math} outside a~set of
		measure \begin{math} O(R^{-\delta}) \end{math}, parts of~\begin{math} d \mu/2 \end{math}
		and~\begin{math} dS \end{math} can be paired by a~positive measure
		on~\begin{math} (Z, X) \end{math} such~that
		\begin{equation*}
			\lvert X - Z \rvert \le Y R^{4 \delta}, \qquad
			\lvert \nu(Z) - \mathbf{n}(X) \rvert+ \lvert Yg(X) - b(c) \rvert \le R^{-\delta}.
		\end{equation*}
		Each projection is bounded by the corresponding measure. Each unpaired part assigns
		at~most~\begin{math} C_{a} R^{d-\delta} \end{math} to~\begin{math} B_{aR} \end{math}.
		We may choose~\begin{math} \delta > 0 \end{math} arbitrarily small.
	\end{lemma}
	\begin{proof}
		By Sard's theorem and Fubini's theorem we may omit the parameters for which
		\begin{math} c \end{math} is a~critical value of~\begin{math} U(\cdot,Y) \end{math}.
		Apply~\textbf{\cref{lem:13-2}} with~\begin{math} T = R^{\gamma} \end{math},
		\begin{math} M = 10 \end{math}, \begin{math} k = 0 \end{math}
		and~\begin{math} \gamma > 0 \end{math} sufficiently small.
		For~\begin{math} Z \in G_{R} \end{math} write~\begin{math} H = v + t \nu(Z) \end{math},
		where~\begin{math} v \perp \nu(Z) \end{math}, and
		take~\begin{math} \lvert v \rvert \le T^{4}/2 \end{math}. The
		equation~\begin{math} U(Z + YH, Y) = c \end{math} has a~unique solution in
		\begin{math} \lvert t - \tan (\pi c/2) \rvert < 1 \end{math}, since the derivative of the step extension
		has a~positive lower~bound there. The solution differs
		from~\begin{math} \tan (\pi c/2) \end{math} by~\begin{math} O_{J}(T^{-m_{*}}) \end{math}, and
		at the corresponding point \begin{math} Y D_{X} U = b(c) \nu(Z) + O_{J}(T^{-m_{*}}) \end{math}.
		For~each such \begin{math} Z \end{math} consider the measure
		\begin{equation*}
			d \mu(Z) \frac{P_{1}(H) \dd v}{Y \partial_{\nu(Z)} U(Z + YH, Y)}
			\qquad (X = Z + YH).
		\end{equation*}
		The integral in~\begin{math} v \end{math} equals \begin{math} 1/2 + O_{J}(T^{-4}) \end{math}
		because the integral of~\begin{math} P_{1} \end{math} over the entire model plane
		is~\begin{math} b(c)/2 \end{math}. By the area~formula, in the other variable this measure
		is a~restriction of \begin{math} P_{Y}(X - Z)d \mu(Z)dS(X)/g(X) \end{math}. On
		\begin{math} B_{(a + \varrho)R} \end{math}, the omitted part of this latter measure,
		integrated with respect to~\begin{math} dc \end{math}, is
		\begin{math} O(\Lambda R^{d}T^{-4}) \end{math}. Indeed, by the coarea~formula we may
		integrate \begin{math} P_{1}(H)dH \dd \mu(Z) \end{math} instead.
		For~\begin{math} \lvert H \rvert \le T^{4}/2 \end{math}, the uniform comparison with the step shows that
		all points with~\begin{math} Z \in G_{R} \end{math} and value in~\begin{math} J \end{math}
		belong to the selected graph. We use the translated area~bound for the tail
		and~\textbf{\cref{lem:13-2}} for the discarded centers. More~precisely,
		for~\begin{math} \lvert H \rvert > T^{4}/2 \end{math} we have
		\begin{equation*}
			\int_{\lvert H \rvert > T^{4}/2}P_{1}(H) \mu(B_{(a + \varrho)R}(-YH)) \dd H
			\le C\Lambda R^{d}T^{-4}.
		\end{equation*}
		For the remaining \begin{math} H \end{math}, all relevant centers lie in
		\begin{math} B_{(a + 2 \varrho)R} \end{math} since~\begin{math} YT^{4} = o(R) \end{math}.
		Take~\begin{math} \mathbf{n} \end{math} to be an arbitrary unit~vector
		where~\begin{math} g = 0 \end{math}. The coarea~formula on~\begin{math} \{g > 0\} \end{math}
		and nonnegativity give
		\begin{equation*}
			\int_{J} \int_{\Sigma_{Y, c} \cap B_{(a + \varrho)R}}
			\frac{P_{Y}*h - g}{g} \dd S \dd c
			\le \int_{\substack{X \in B_{(a + \varrho)R}\\ U(X, Y) \in J}}
			\int P_{Y}(X - Z)(1 - \mathbf{n}(X) \cdot \nu(Z)) \dd \mu(Z) \dd X
			\le C \Lambda R^{d}T^{-4}.
		\end{equation*}
		Indeed, on the selected pairs,
		\begin{equation*}
			1 - \mathbf{n}(X) \cdot \nu(Z) = \tfrac{1}{2} \lvert \mathbf{n}(X) - \nu(Z) \rvert^{2} \le C_{J} T^{-2m_{*}}.
		\end{equation*}
		For~all other pairs we use the preceding bound for~\begin{math} \lvert H \rvert > T^{4}/2 \end{math} and
		the estimate for the discarded centers.
		
		Restrict the selected pairs to~\begin{math} X \in B_{(a + \varrho)R} \end{math}
		and multiply the measure by~\begin{math} 1 - C_{J} T^{-4} \end{math}.
		By the estimate for the integral in~\begin{math} v \end{math}, we can choose
		\begin{math} C_{J} \end{math} so that the first projection is bounded by
		\begin{math} \mu/2 \end{math}. If~\begin{math} Z \in G_{R} \cap B_{aR} \end{math},
		then all selected pairs satisfy the restriction since
		\begin{math} \lvert X - Z \rvert \le YT^{4} = o(R) \end{math}. Hence the difference
		on~\begin{math} B_{aR} \end{math} is at~most
		\begin{equation*}
			C_{J} T^{-4} \mu(B_{aR}) + \tfrac{1}{2} \mu(B_{aR} \setminus G_{R})
			\le C \Lambda R^{d} T^{-4}.
		\end{equation*}
		On~\begin{math} \Sigma_{Y,c} \cap B_{(a + \varrho)R} \end{math} let
		\begin{math} f \end{math} be the density of the second projection with respect
		to~\begin{math} dS \end{math} and let~\begin{math} f_{*} = (P_{Y}*h)/g \end{math}.
		Then~\begin{math} f_{*} \ge \max(1,f) \end{math}. By the bound for the omitted
		pairs and the factor~\begin{math} 1 - C_{J} T^{-4} \end{math}, we have
		\begin{equation*}
			\int_{J} \int_{\Sigma_{Y,c} \cap B_{(a + \varrho)R}} (f_{*} - f) \dd S \dd c
			\le C \Lambda R^{d}T^{-4}.
		\end{equation*}
		Multiply the measure by~\begin{math} 1/\max(1,f(X)) \end{math}. The second
		projection now has density~\begin{math} \min(1,f) \end{math}. The unpaired
		part of~\begin{math} dS \end{math} and the additional loss in the first
		projection are controlled, respectively, by
		\begin{equation*}
			(1 - f)_{+} \le f_{*} - f, \qquad (f - 1)_{+} \le f_{*} - 1 .
		\end{equation*}
		By the two integral bounds, the sum of the losses in~\begin{math} B_{aR} \end{math}
		integrated in~\begin{math} (\tau,c) \end{math} is at~most
		\begin{math} C \Lambda R^{d}T^{-4} \end{math}. Since
		\begin{math} \Lambda \le T^{1/2} \end{math}, Chebyshev's inequality bounds this sum
		by~\begin{math} CR^{d}T^{-2} \end{math} outside a~set of parameters of measure
		\begin{math} O(T^{-3/2}) \end{math}. We take~\begin{math} \delta = \gamma \end{math}.
	\end{proof}
	
	\step{Change of scale}
	Denote the original solution and its extension by~\begin{math} u_{0}, U_{0} \end{math}. In the
	next lemma we use the rescaling
	\begin{gather*}
		u(X) = u_{0}(RX), \quad U(X, y) = U_{0}(RX, Ry),\\
		h = \lvert Du \rvert, \qquad d \mu = h \dd X, \qquad \nu = Du/h \quad (h > 0).
	\end{gather*}
	Choose~\begin{math} \nu \end{math} arbitrarily on~\begin{math} \{h = 0\} \end{math}. We
	write~\begin{math} P_{y} \end{math} for the Poisson kernel and set
	\begin{math} K(Z) = c_{N, 1} \lvert Z \rvert^{-N - 1} \end{math}. In the rescaled variables,
	\begin{math} R^{-d}J_{0}(Rr) = \frac{1}{2} \int_{B_{r}^{+}} \lvert DU \rvert^{2} + R \int_{B_{r}}W_{0}(u) \end{math}.
	
	\begin{lemma}\label{lem:13-5}
		For~each fixed~\begin{math} k, p_{*} \ge 1 \end{math} there is
		a~constant~\begin{math} B_{*} \end{math} such~that if~\begin{math} \psi \end{math} is
		supported in~\begin{math} B_{a} \end{math} and
		\begin{math} \lVert \psi \rVert_{\infty} + \operatorname{Lip} \psi \le \ell^{k} \end{math}, then
		\begin{align*}
			y \int \psi D_{X}U \otimes D_{X}U \dd X
			&= \frac{1}{\pi} \int \psi \nu \otimes \nu \dd \mu + O(\ell^{-p_{*}}),\\
			y \int \psi U_{y}^{2} \dd X &= \frac{1}{\pi} \int \psi \dd \mu + O(\ell^{-p_{*}})
			\qquad (\ell^{B_{*}}/R \le y \le \ell^{-B_{*}}).
		\end{align*}
		On the interval \begin{math} R^{\alpha - 1} \le y \le R^{\beta - 1} \end{math}, with
		\begin{math} 0 < \alpha < \beta < 1 \end{math} fixed, the errors are
		\begin{math} O(R^{-\gamma}) \end{math} for~some \begin{math} \gamma > 0 \end{math}.
		If~\begin{math} \lvert \psi \rvert \le 1 \end{math} and the~same Lipschitz bound holds, then
		\begin{equation*}
			\int \psi \left(RW_{0}(u) + \frac{1}{2} \int_{0}^{\infty} \lvert DU \rvert^{2} \dd y \right)dX
			= \frac{\ell}{\pi} \int \psi \dd \mu + O(\sqrt{\ell} \log \ell).
		\end{equation*}
	\end{lemma}
	
	\begin{proof}
		Apply~\textbf{\cref{lem:13-3}} with \begin{math} \Lambda = \sqrt{\ell} \end{math},
		\begin{math} M = p_{*} + k + 2 \end{math} and the test~function
		\begin{math} \psi(\cdot /R)/\ell^{k} \end{math} in the original variables. For~instance,
		setting \begin{math} Z = RX \end{math} and~\begin{math} t = Ry \end{math} gives
		\begin{equation*}
			y \int \psi D_{X}U \otimes D_{X}U \dd X
			= R^{-d}t \int \psi(Z/R)D_{Z}U_{0}(Z, t) \otimes D_{Z}U_{0}(Z, t) \dd Z .
		\end{equation*}
		Similarly, \begin{math} d \mu(X) = R^{-d} \lvert Du_{0}(Z) \rvert \dd Z \end{math} and
		\begin{math} y \lvert \partial_{y} U \rvert^{2} \dd X = R^{-d}t \lvert \partial_{t} U_{0} \rvert^{2} \dd Z \end{math}. The error
		is bounded by \begin{math} C \ell^{k} T^{-M} \end{math}. We
		choose~\begin{math} T = \ell \end{math} on the first interval and
		\begin{math} T = R^{\epsilon} \end{math} with
		\begin{math} 0 < \epsilon B_{*} < \min (\alpha, 1 - \beta) \end{math} on the second.
		
		When~\begin{math} \lvert \psi \rvert \le 1 \end{math}, we apply the estimates on the full cylinder with
		the unnormalized test function~\begin{math} \psi(\cdot /R) \end{math}. We take the trace of
		the horizontal matrix and add the vertical term. The potential~term satisfies
		\begin{math} R \int_{B_{a}}W_{0}(u) = R^{-d}P_{0}(aR) \le C_{a} \sqrt{\ell} \end{math}
		by~\eqref{eqn:13-14}, where~\begin{math} P_{0} \end{math} is computed
		for~\begin{math} u_{0} \end{math}.
	\end{proof}
	
	\subsection{Choice of the annulus in dimensions at least four}\label{subsec:13-7}
	Let~\begin{math} N \ge 4 \end{math}. We shall bound~\begin{math} L_{\infty} \end{math}
	in~\eqref{eqn:13-16} by a~constant depending only on~\begin{math} N \end{math}
	and~\begin{math} I \end{math}. By~\eqref{eqn:2-9} and the fact that
	\begin{math} k_{0} \in L^{1}(\R^{N}) \end{math}, every compactly supported Lipschitz
	function~\begin{math} f \end{math} satisfies
	\begin{equation}\label{eqn:13-18}
		Q_{u}(f) \ge -C_{u} \lVert f \rVert_{\infty}^{2}.
	\end{equation}
	The constant in this inequality may depend on the solution. Suppose the asserted bound
	fails for fixed~\begin{math} N, I \end{math}. Choose solutions \begin{math} u_{j} \end{math}
	vanishing at the~origin such~that \begin{math} \lim_{x \to \infty}F_{j}(x)/x > 2j \end{math}.
	Since \begin{math} P_{j}(x) = (\sqrt{G_{j}(x)} - C_{0})^{2}/x \end{math} has the~same limit and is
	eventually nondecreasing, we can choose~\begin{math} x_{j} \ge j \end{math} so large that
	\begin{equation*}
		P_{j}(x) \ge j, \qquad C_{u_{j}}e^{-(d - 2)x} \le j^{-1}
		\qquad (x \ge x_{j}).
	\end{equation*}
	Here~\begin{math} P_{j} \end{math} denotes~\begin{math} P \end{math} for the
	solution~\begin{math} u_{j} \end{math}. For~\begin{math} x \ge x_{j} \end{math} we have
	\begin{math} P_{j}(x) \le C \sqrt{x} \end{math}. Iteration thus gives arbitrarily
	large~\begin{math} T \ge x_{j} \end{math} such~that
	\begin{math} P_{j}(2T) \le 2P_{j}(T) \end{math}. Fix~\begin{math} H = 12 \end{math}. Since
	\begin{equation*}
		\int_{T + H}^{2T - H} \log \frac{P_{j}(x + H)}{P_{j}(x - H)} \dd x \le 2H \log2 ,
	\end{equation*}
	we can choose~\begin{math} \ell \end{math} in this interval at which the integrand is
	at~most~\begin{math} C_{H}/\ell \end{math}. Put~\begin{math} R = e^{\ell} \end{math},
	\begin{math} \delta = \ell^{-1/2} \end{math} and~\begin{math} M = P_{j}(\ell) \end{math}. Then
	\begin{math} j \le M \le C \sqrt{\ell} \end{math}. For~\begin{math} \lvert t \rvert \le H \end{math} we
	have
	\begin{align*}
		P_{j}(\ell + t) &= M(1 + O_{H}(\ell^{-1})),\\
		G_{j}(\ell + t) &= \big(C_{0} + \sqrt{(\ell + t)P_{j}(\ell + t)} \big)^{2}
		= G_{j}(\ell) + O_{H}(M),\\
		F_{j}(\ell + t) &= F_{j}(\ell) + O_{H}(M), \qquad F_{j}(\ell) = (1 + o(1))M \ell .
	\end{align*}
	The last line follows from \begin{math} F_{j}(x) \le G_{j}(x) \le (1 + x^{-1})F_{j}(x) \end{math}.
	All subsequent limits are taken along these choices as~\begin{math} j \to \infty \end{math}.
	
	\step{The angular estimate}
	Write~\begin{math} u_{0} = u_{j} \end{math} and \begin{math} U_{0} = \mathcal{P} u_{j} \end{math}.
	As~in~\textbf{\cref{lem:13-5}}, set~\begin{math} u(X) = u_{j}(RX) \end{math},
	\begin{math} U(X, y) = U_{0}(RX, Ry) \end{math}, \begin{math} h = \lvert Du \rvert \end{math},
	\begin{math} d \mu = h \dd X \end{math} and~\begin{math} \nu = Du/h \end{math}
	on~\begin{math} \{h > 0\} \end{math}. Write~\begin{math} \A_{u} \end{math} for the measure
	associated with~\begin{math} u \end{math}. Scaling \eqref{eqn:13-18}, \eqref{eqn:5-5}
	and~\eqref{eqn:13-1} and using the uniform gradient~bound, we obtain for~each
	fixed~\begin{math} a \ge 1 \end{math}
	\begin{align}
		\A_{u}(B_{a} \times B_{a})
		&= R^{2 - d}\A_{u_{j}}(B_{aR} \times B_{aR})\nonumber\\
		&\le C_{a} \big(1 + \ell \mu(B_{3a}) \big) + C C_{u_{j}}R^{2 - d}.
		\label{eqn:13-19}
	\end{align}
	In the original variables we use the trace test \begin{math} \lvert Du_{j} \rvert \eta \end{math}, where
	the cutoff \begin{math} 0 \le \eta \le 1 \end{math} equals one
	on~\begin{math} B_{aR} \end{math}, vanishes outside~\begin{math} B_{2aR} \end{math} and
	satisfies \begin{math} \lvert D \eta \rvert \le C/(aR) \end{math}. In \eqref{eqn:13-1} we take
	radius~\begin{math} 2aR \end{math} and segment length \begin{math} aR \end{math}. The
	last~term in~\eqref{eqn:13-19} is~\begin{math} O(j^{-1}) \end{math}.
	
	By~\eqref{eqn:13-14}, \begin{math} \sup_{z} \mu(B_{3a}(z)) \le C_{a} \sqrt{\ell} \end{math}.
	Thus~\eqref{eqn:13-17} holds in the original variables for~every
	fixed~\begin{math} a, \varrho \end{math}.
	
	\step{The quadratic form in the extension}
	By~\textbf{\cref{prop:3-1}} and~\eqref{eqn:13-18}, every compactly supported Lipschitz
	function~\begin{math} \varphi \end{math} on the closed half-space satisfies
	\begin{align*}
		\mathcal{Q}_{R}(\varphi)
		&:= \int \lvert D \varphi \rvert^{2} + R \int_{y = 0} W_{0}''(u) \varphi^{2}\\
		&\ge R^{-d}Q_{u_{j}} \big(\varphi(\cdot /R, 0) \big)
		\ge -C_{u_{j}}R^{-d} \lVert \varphi(\cdot, 0) \rVert_{\infty}^{2} .
	\end{align*}
	Set~\begin{math} Z = B(X)D_{X}U \end{math}, where
	\begin{math} \lVert B(X) \rVert_{\mathrm{op}} \le 1 \end{math} and~\begin{math} B \end{math} is
	smooth. For~each compactly supported Lipschitz function
	\begin{math} 0 \le \psi \le 1 \end{math} we have
	\begin{math} \lVert (\psi \lvert Z \rvert)(\cdot, 0) \rVert_{\infty} \le CR \end{math}. Since
	\begin{math} C_{u_{j}}R^{2 - d} \le 1/j \end{math}, expanding the quadratic forms gives
	\begin{align}
		\int \psi^{2} \mathcal{C}_{Z}
		&= \sum_{i} \mathcal{Q}_{R}(\psi Z_{i}) - \mathcal{Q}_{R}(\psi \lvert Z \rvert)
		\le \sum_{i} \mathcal{Q}_{R}(\psi Z_{i}) + C/j, \label{eqn:13-20}\\
		\mathcal{C}_{Z} &= \lvert DZ \rvert^{2} - \lvert D \lvert Z \rvert \rvert^{2} = \lvert Z \rvert^{2} \lvert D(Z/\lvert Z \rvert) \rvert^{2} \quad (Z \ne 0).\nonumber
	\end{align}
	If~\begin{math} B \end{math} is constant, then~\begin{math} \Delta Z_{i} = 0 \end{math} and
	\begin{math} \partial_{y} Z_{i} = RW_{0}''(u)Z_{i} \end{math} on~\begin{math} y = 0 \end{math}. Testing
	with~\begin{math} \psi^{2} Z_{i} \end{math} yields
	\begin{equation*}
		\sum_{i} \mathcal{Q}_{R}(\psi Z_{i}) = \int \lvert Z \rvert^{2} \lvert D \psi \rvert^{2}.
	\end{equation*}
	If~\begin{math} \psi = \psi(X) \end{math} has compact~support
	in~\begin{math} \R^{N} \end{math}, we first multiply it by a~cutoff equal to~one
	for~\begin{math} y < T \end{math} and zero for~\begin{math} y > 2T \end{math}.
	Since~\begin{math} \lvert Z \rvert \le C/y \end{math} and the two cutoff gradients are orthogonal, the
	extra term is bounded by \begin{math} C_\psi T^{-2} \int_{T}^{2T}y^{-2} \dd y \end{math} and
	hence tends to~zero.
	
	\begin{lemma}\label{lem:13-6}
		Along the sequence chosen above we have
		\begin{align*}
			\mu(B_{40}) &\le CM, \qquad \mu(B_{9/5} \setminus B_{6/5}) \ge cM,\\
			\iint_{B_{12}^{2}}K(X - X')(1 - \nu(X) \cdot \nu(X')) \dd \mu(X)d \mu(X')
			&\le CM/\delta^{2},\\
			\int_{B_{5} \setminus B_{2/5}} \lvert \nu \cdot X \rvert^{2} \dd \mu
			&\le CM \delta^{2} .
		\end{align*}
	\end{lemma}
	\begin{proof}
		By~\textbf{\cref{lem:13-5}}, for~any fixed smooth~cutoff
		\begin{math} 0 \le \psi \le 1 \end{math} we have
		\begin{equation*}
			\int \psi \left(R W_{0}(u) + \frac{1}{2} \int_{0}^{\infty} \lvert DU \rvert^{2} \dd y \right)dX
			= \frac{\ell}{\pi} \int \psi \dd \mu + O(\sqrt{\ell} \log \ell).
		\end{equation*}
		First choose a~cutoff equal to~one on~\begin{math} B_{40} \end{math} and supported
		in~\begin{math} B_{64} \end{math}. The left side is at~most
		\begin{math} R^{-d}J_{0}(128R) + C \end{math} since~\begin{math} \lvert DU \rvert \le C/y \end{math}
		for~\begin{math} y \ge 64 \end{math}. Next choose a~cutoff supported
		in~\begin{math} 6/5 < \lvert X \rvert < 9/5 \end{math} and equal to~one on
		\begin{math} 13/10 \le \lvert X \rvert \le 17/10 \end{math}. The left side is now at~least
		\begin{math} R^{-d}(J_{0}(5R/3) - J_{0}(4R/3)) - C \end{math}, as we see by restricting
		to~\begin{math} y < 1/4 \end{math}. Here~\begin{math} J_{0} \end{math} is computed
		for~\begin{math} u_{j} \end{math}. Indeed, for~any fixed
		\begin{math} e^{-12} \le b < a \le e^{12} \end{math},
		\begin{equation*}
			\frac{J_{0}(aR) - J_{0}(bR)}{R^{d}}
			= a^{d} F_{j}(\ell + \log a) - b^{d} F_{j}(\ell + \log b)
			= (a^{d} - b^{d} + o(1))M \ell.
		\end{equation*}
		Since \begin{math} \sqrt{\ell} \log \ell = o(M \ell) \end{math}, we obtain
		\begin{equation*}
			\mu(B_{40}) \le CM, \quad \mu(B_{9/5} \setminus B_{6/5}) \ge cM, \quad
			\A_{u}(B_{12} \times B_{12}) \le CM \ell ,
		\end{equation*}
		where we used \eqref{eqn:13-19} again for the last estimate.
		For~\begin{math} r = \lvert (X, y) \rvert \end{math}, integrating~\eqref{eqn:13-11} yields
		\begin{equation*}
			\int_{\{1/4 < r < 8, \, y > 0\}}r^{-d} \lvert \partial_{r}U \rvert^{2} \dd X \dd y
			\le F_{j}(\ell + \log8) - F_{j}(\ell - \log4) \le CM .
		\end{equation*}
		Since \begin{math} X \cdot D_{X}U = r \partial_{r}U - yU_{y} \end{math}
		and~\begin{math} \lvert yU_{y} \rvert \le C \end{math}, we have
		\begin{equation*}
			\int_{R^{-3/4}}^{R^{-2/3}} \int_{1/4 < \lvert X \rvert < 6}
			\lvert X \cdot D_{X}U \rvert^{2} \dd X \dd y \le CM.
		\end{equation*}
		Apply the comparison in~\textbf{\cref{lem:13-5}} to~\begin{math} \chi(X)X_{i}X_{k} \end{math},
		with~\begin{math} \chi \end{math} equal to~one on the annulus
		\begin{math} 2/5 < \lvert X \rvert < 5 \end{math} and supported in~\begin{math} 1/4 < \lvert X \rvert < 6 \end{math}.
		Since \begin{math} \int_{R^{-3/4}}^{R^{-2/3}}dy/y = \ell/12 \end{math}, this gives
		\begin{equation*}
			\frac{\ell}{12 \pi} \int_{B_{5} \setminus B_{2/5}} \lvert X \cdot \nu \rvert^{2} \dd \mu
			\le CM .
		\end{equation*}
	\end{proof}
	
	\subsection{A regular level on the annulus}\label{subsec:13-8}
	Put \begin{math} {\mathcal{I}} = [1/4, 1/3] \end{math}, \begin{math} J_{*} = [-1/3, 1/3] \end{math}
	and~\begin{math} Y = R^{\tau - 1} \end{math} for \begin{math} \tau \in {\mathcal{I}} \end{math}.
	For~each regular value~\begin{math} c \in J_{*} \end{math}, set
	\begin{equation*}
		\widetilde{\Sigma} = \{U(\cdot, Y) = c\}, \quad
		g = \lvert D_{X}U(\cdot, Y) \rvert, \qquad \mathbf{n} = D_{X}U(\cdot, Y)/g, \qquad
		b(c) = \frac{2}{\pi} \cos^{2} (\pi c/2).
	\end{equation*}
	We denote surface~measure on these levels by~\begin{math} dS \end{math}.
	
	\begin{lemma}\label{lem:13-7}
		Along the sequence of~\textbf{\cref{lem:13-6}}, we can
		choose~\begin{math} (\tau, c) \end{math} outside any prescribed measurable exceptional
		subset of \begin{math} {\mathcal{I}} \times J_{*} \end{math} of measure at~most
		\begin{math} \lvert {\mathcal{I}} \rvert \lvert J_{*} \rvert/2 \end{math} so~that the level is regular and the
		following properties hold. There is a~finite union~\begin{math} O \end{math} of open balls
		of radii between~\begin{math} 2Y \end{math} and~\begin{math} 3Y \end{math} such that
		\begin{math} \Sigma=\widetilde{\Sigma}\setminus O \end{math} has piecewise smooth boundary.
		There are constants~\begin{math} \gamma, C, c_{*}, c' > 0 \end{math},
		independent of~\begin{math} R \end{math} and of the prescribed exceptional subset,
		such~that
		\begin{align*}
			&\HH^{d}((\widetilde{\Sigma} \setminus \Sigma) \cap B_{8})
			+\HH^{d - 1}(\partial \Sigma \cap B_{8}) \le CMR^{-\gamma},\\
			&\inf_{\Sigma \cap B_{8}}Yg \ge c_{*} > 0, \qquad
			\int_{\Sigma \cap B_{8}}(1 + \lvert A \rvert^{2}) \dd S \le CM .
		\end{align*}
		Here~\begin{math} A \end{math} denotes the second fundamental form. There is a~smooth
		cutoff \begin{math} 0 \le \rho \le 1 \end{math} in the ambient space with smooth square
		root. We have~\begin{math} \rho=0 \end{math} in a~neighborhood of~\begin{math} \overline O \end{math}, hence
		also near~\begin{math} \partial\Sigma \end{math} in~\begin{math} \widetilde{\Sigma} \end{math}, and
		\begin{equation*}
			\HH^{d}(\widetilde{\Sigma} \cap B_{8} \cap \{\rho < 1\}) \le CM Y^{2},
			\qquad
			\int_{\widetilde{\Sigma} \cap B_{8}} \lvert D \sqrt{\rho} \rvert^{2} \dd S \le CM .
		\end{equation*}
		There is a~positive measure on pairs \begin{math} (Z, X) \end{math} whose projections are
		bounded by~\begin{math} \mu/2 \end{math} and~\begin{math} dS|_{\Sigma} \end{math},
		respectively. Each unpaired part assigns at~most
		\begin{math} CMR^{-\gamma} \end{math} to~\begin{math} B_{8} \end{math}, and the pairs satisfy
		\begin{equation*}
			\lvert X - Z \rvert+ \lvert \nu(Z) - \mathbf{n}(X) \rvert+ \lvert Yg(X) - b(c) \rvert \le CR^{-\gamma}.
		\end{equation*}
		In~particular,
		\begin{equation*}
			\HH^{d}(\Sigma \cap (B_{2} \setminus B_{1})) \ge c' M, \qquad
			\int_{\Sigma \cap (B_{4} \setminus B_{1/2})} \lvert X \cdot \mathbf{n} \rvert^{2} \dd S
			\le CM \delta^{2} .
		\end{equation*}
	\end{lemma}
	
	\begin{proof}
		Apply~\textbf{\cref{lem:13-4}} to~\begin{math} u_{0} \end{math} with
		\begin{math} \Lambda = \sqrt{\ell} \end{math}, \begin{math} a = 10 \end{math},
		\begin{math} \varrho = 1 \end{math} and exponent~\begin{math} \gamma_{0} < 1/12 \end{math}. To
		return to the rescaled variables, divide the coordinates by~\begin{math} R \end{math} and
		the measures by~\begin{math} R^{d} \end{math}. Since
		\begin{math} Y R^{4 \gamma_{0}} \le R^{-1/3} \end{math}, the resulting pairing on the full
		level satisfies the required bounds except on a~set of parameters of measure
		\begin{math} O(R^{-\gamma_{0}}) \end{math}.
		
		We remove the part of the level where the gradient estimate fails. Fix a~tolerance
		\begin{math} \epsilon_{0} < \frac{1}{2}\min_{J_{*}} b \end{math}.
		Cover~\begin{math} B_{10} \end{math} by balls of radius~\begin{math} Y \end{math} centered
		on a~lattice of mesh \begin{math} Y/\sqrt{N} \end{math}. Mark a~ball if it contains a~point
		where \begin{math} U(\cdot, Y) \in J_{*} \end{math} and
		\begin{math} \lvert Yg - b(U) \rvert > \epsilon_{0} \end{math}. We claim that for~some
		fixed~\begin{math} C_{1} > 1, c_{1} > 0 \end{math}, each marked ball satisfies
		\begin{equation*}
			\iint_{\substack{X, X' \in B_{C_{1}Y}\\Y/C_{1} < \lvert X - X' \rvert < C_{1}Y}}
			K(X - X')(1 - \nu(X) \cdot \nu(X')) \dd \mu(X)d \mu(X')
			\ge c_{1} Y^{d - 2}
		\end{equation*}
		with the~same center. The restriction on the distance is essential here. We prove the
		claim without assuming uniform area growth.
		
		Translate the center to the~origin and divide all lengths by~\begin{math} Y \end{math}.
		Denote the rescaled trace by~\begin{math} v \end{math} and put
		\begin{math} d \lambda = \lvert Dv \rvert \dd Z \end{math} and~\begin{math} n_{v} = Dv/\lvert Dv \rvert \end{math}
		where~\begin{math} Dv \ne 0 \end{math}. There exist fixed~\begin{math} a_{0} > 1 \end{math}
		and~\begin{math} s_{0} > 0 \end{math} such~that~\begin{math} v \end{math} has two zeros
		in~\begin{math} B_{a_{0}} \end{math} at distance at~least~\begin{math} 10s_{0} \end{math}
		apart. Otherwise, along a~sequence, either all the zeros in~\begin{math} B_{j} \end{math}
		lie in a~ball of radius~\begin{math} 1/j \end{math} or there are no zeros there. Passing
		to a~subsequence, we may suppose that the centers of the small balls converge or escape to
		infinity. By~\eqref{eqn:4-3} and the fact that~\begin{math} RY \to \infty \end{math}, the
		trace converges locally uniformly to a~single well away from at~most one point. Indeed,
		the complement of a~point is connected. Joining each fixed compact connected subset to
		a~fixed reference point by a~path shows that the sign on that subset eventually agrees
		with the sign at the reference point. The Poisson integrals at height one then converge
		uniformly on~\begin{math} B_{1} \end{math} to the~same well, contradicting the value
		of~\begin{math} U \end{math} at the marked point.
		
		Suppose the angular lower~bound fails. Choose a~sequence along
		which~\begin{math} C_{1} \to \infty \end{math} and the normalized integral tends to~zero. On
		the product of any two bounded regions separated by a~fixed positive distance we then have
		\begin{equation*}
			\iint (1 - n_{v}(Z) \cdot n_{v}(Z')) \dd \lambda(Z)d \lambda(Z') = o(1),
		\end{equation*}
		uniformly over all such pairs in a~fixed ball, since the kernel has a~positive lower~bound
		there.
		
		Let~\begin{math} D_{1}, D_{2} \end{math} be the balls of radius~\begin{math} s_{0} \end{math}
		centered at the two zeros. By \eqref{eqn:1-11},
		\begin{math} \lambda(D_{i}) \ge c s_{0}^{d} \end{math}. Set
		\begin{math} v_{i} = \lambda(D_{i})^{-1} \int_{D_{i}}n_{v} \dd \lambda \end{math}. Applying the
		preceding estimate on~\begin{math} D_{1} \times D_{2} \end{math} gives
		\begin{math} 1 - v_{1} \cdot v_{2} = o(1) \end{math}. Hence \begin{math} \lvert v_{i} \rvert \to 1 \end{math}, and
		the vectors \begin{math} e_{i} = v_{i}/\lvert v_{i} \rvert \end{math} converge along a~subsequence to a~common
		unit~vector~\begin{math} e \end{math}.
		
		For~every ball~\begin{math} B \end{math} of radius~\begin{math} s_{0} \end{math}, the
		distance to~one of the two~balls is at~least~\begin{math} s_{0} \end{math}.
		Choose~\begin{math} D_{i} \end{math} accordingly. Applying the~same estimate to this pair
		gives, uniformly for balls in a~fixed bounded region,
		\begin{equation*}
			\lvert v_{i} \rvert \int_{B}(1 - n_{v} \cdot e_{i}) \dd \lambda
			\le \int_{B}(1 - n_{v} \cdot v_{i}) \dd \lambda = o(1).
		\end{equation*}
		Since
		\begin{math} \int_{B} n_{v} \dd \lambda = \int_{\partial B}v \, n_{\partial B} \dd S \end{math}, it
		follows that \begin{math} \lambda(B) \le \HH^{d}(\partial B) + o(1) \end{math}. Covering any
		fixed~ball by finitely many of these smaller balls gives a~uniform bound on the variation
		and \begin{math} \int (1 - n_{v} \cdot e) \dd \lambda = o(1) \end{math} on that ball. We also have
		\begin{math} \int_{B_{a}} W_{0}(v) \le C_{a} \sqrt{\ell}/(RY) \to 0 \end{math}. Local
		\begin{math} BV \end{math} compactness therefore gives a~limit with values
		in~\begin{math} \{-1, 1\} \end{math} whose gradient is a~nonnegative measure times
		\begin{math} e \end{math}. Its derivatives in~\begin{math} e^{\perp} \end{math} vanish and
		its derivative along~\begin{math} e \end{math} is nonnegative. Hence the limit is either
		a~step or a~constant well. The harmonic extensions and their derivatives converge at
		height one. Since the step satisfies
		\begin{math} \lvert \nabla_{Z} U_{\mathrm{step}} \rvert = b(U_{\mathrm{step}}) \end{math} at that height, both
		alternatives contradict the marking condition.
		
		Denote by~\begin{math} D(\tau) \end{math} the angular integral in~\textbf{\cref{lem:13-6}}
		restricted to \begin{math} Y/C_{1} < \lvert X - X' \rvert < C_{1}Y \end{math}. For~each fixed pair, the
		admissible interval in~\begin{math} \tau \end{math} has length at~most
		\begin{math} 2 \log C_{1}/\ell \end{math}. Fubini's theorem and the identity
		\begin{math} \delta^{-2} = \ell \end{math} give
		\begin{equation*}
			\int_{\mathcal{I}} D(\tau) \dd \tau \le CM .
		\end{equation*}
		Increasing the fixed constant, we have \begin{math} D(\tau) \le CM \end{math} outside
		a~subset of~\begin{math} {\mathcal{I}} \end{math} of measure at~most
		\begin{math} \lvert {\mathcal{I}} \rvert/16 \end{math}. The enlarged marked balls lie
		in~\begin{math} B_{12} \end{math} for large~\begin{math} R \end{math} and have bounded
		overlap. Thus for~all remaining parameters there are
		at~most~\begin{math} CM Y^{2 - d} \end{math} marked balls. Remove the concentric balls with
		radii between \begin{math} 2Y \end{math} and~\begin{math} 3Y \end{math}. The integrals
		with respect to~\begin{math} c \end{math} of the area removed and of the area of the new
		boundary are bounded by
		\begin{equation*}
			CM Y^{2 - d}Y^{d} = CM Y^{2}, \qquad
			CM Y^{2 - d}Y^{d - 1} = CM Y,
		\end{equation*}
		respectively, by the coarea~formula on balls and spheres and the
		bound~\begin{math} g \le C/Y \end{math}. The~same area~bound holds for the union of the
		balls of radius~\begin{math} 6Y \end{math}. Almost~every~\begin{math} c \end{math} is
		a~regular value. For~each such \begin{math} c \end{math}, Sard's theorem applied to the
		distance functions on the level and on successive intersections gives transverse cuts for
		almost~all radii. Equivalently, we can average over the independent radii
		in~\begin{math} (2Y, 3Y) \end{math} and include them in the choice of parameters. By
		Chebyshev's inequality, after excluding a~further proportion of
		at~most~\begin{math} 1/16 \end{math}, the area inside the balls of
		radius~\begin{math} 6Y \end{math} is at~most~\begin{math} CMY^{2} \end{math} and the area of
		the new boundary at~most~\begin{math} CMY \end{math}.
		
		At each marked center choose a~smooth function between zero and one, equal to~zero in the
		ball of radius~\begin{math} 4Y \end{math} and to~one outside the ball of
		radius~\begin{math} 6Y \end{math}, with derivative bounded by~\begin{math} C/Y \end{math}.
		Let~\begin{math} \rho \end{math} be the square of the product of these functions. Bounded
		overlap gives \begin{math} \lvert D \sqrt{\rho} \rvert \le C/Y \end{math} and
		\begin{equation*}
			\int_{\widetilde{\Sigma} \cap B_{8}} \lvert D \sqrt{\rho} \rvert^{2} \dd S
			\le C Y^{-2} M Y^{2} = CM .
		\end{equation*}
		Let~\begin{math} \Sigma \end{math} be the part of~\begin{math} \widetilde{\Sigma} \end{math}
		left after removing the open balls. Every point of~\begin{math} \Sigma \cap B_{8} \end{math}
		lies in an unmarked ball. Then
		\begin{equation*}
			Yg \ge \min_{J_{*}} b - \epsilon_{0} \ge c_{*} > 0
			\qquad \text{on } \Sigma \cap B_{8}.
		\end{equation*}
		Restricting the pairing to~\begin{math} X \in \Sigma \end{math} costs at~most
		\begin{math} CMY^{2} \end{math} in the first projection, since the second projection
		is bounded by~\begin{math} dS \end{math}. We decrease~\begin{math} \gamma \end{math}
		if~necessary. The pairing on the larger ball then yields
		\begin{math} \HH^{d}(\Sigma \cap B_{8}) \le \mu(B_{9})/2 + CMR^{-\gamma} \le CM \end{math}.
		
		To estimate the curvature, set~\begin{math} Z = D_{X}U \end{math} and
		\begin{math} \mathcal{C}_{Z} = \lvert DZ \rvert^{2} - \lvert D \lvert Z \rvert \rvert^{2} \end{math}. Applying~\eqref{eqn:13-20} with the
		identity matrix and a~fixed spatial cutoff supported in~\begin{math} B_{16} \end{math} and
		equal to~one on~\begin{math} B_{10} \end{math} gives
		\begin{equation*}
			\int_{B_{10} \times (0, \infty)} \mathcal{C}_{Z}
			\le C \int_{B_{16} \times (0, \infty)} \lvert Z \rvert^{2} + C/j \le CM \ell .
		\end{equation*}
		The last estimate follows from the half-ball estimate and the
		bound~\begin{math} \lvert DU \rvert \le C/y \end{math} at large heights. Since
		\begin{math} g^{2} \lvert A \rvert^{2} \le \mathcal{C}_{Z} \end{math}, the coarea~formula and the identity
		\begin{math} dY = \ell Y \dd \tau \end{math} give
		\begin{equation*}
			\int_{\mathcal{I} \times J_{*}} \int_{\widetilde{\Sigma} \cap B_{8}}
			Yg \, \lvert A \rvert^{2} \dd S \dd c \dd \tau \le CM .
		\end{equation*}
		For a sufficiently large fixed constant, the curvature estimate excludes less~than one
		quarter of the parameter rectangle. By Sard's theorem and Fubini's theorem, regularity
		excludes only a~null set. We may therefore also exclude the prescribed exceptional subset.
		
		Finally, we use the pairing to transfer the lower~bound on
		\begin{math} B_{9/5} \setminus B_{6/5} \end{math} and the radial estimate on
		\begin{math} B_{5} \setminus B_{2/5} \end{math} from \textbf{\cref{lem:13-6}}. The errors are
		\begin{math} O(MR^{-\gamma}) = o(M \delta^{2}) \end{math}.
	\end{proof}
	
	\subsection{Approximation of the normal projections}\label{subsec:13-9}
	Let~\begin{math} \Omega = B_{6} \end{math}, \begin{math} \Omega' = B_{13/2} \end{math},
	\begin{math} \Omega_{1} = B_{7} \end{math} and \begin{math} \Omega_{2} = B_{15/2} \end{math}. On an
	auxiliary level from~\textbf{\cref{lem:13-7}}, we use smooth matrix fields to compare the
	normal projections \begin{math} \nu \otimes \nu \end{math} and
	\begin{math} P = \mathbf{n} \otimes \mathbf{n} \end{math}. We equip the space of matrices with
	the Hilbert--Schmidt norm. Fix~\begin{math} 0 < c < \gamma \end{math},
	where~\begin{math} \gamma \end{math} is the exponent in that lemma.
	
	\begin{lemma}\label{lem:13-8}
		There are smooth symmetric matrix fields \begin{math} B_{k} \end{math}
		with~\begin{math} \tr B_{k} \le 1 \end{math} and
		\begin{equation*}
			0 \le B_{k} \le \operatorname{Id}, \qquad \lVert D^{j} B_{k} \rVert_{\infty} \le C_{j} 2^{jk}
			\quad (j \ge 1).
		\end{equation*}
		For~every~\begin{math} 0 < \eta < 1 \end{math} there exists
		\begin{math} k_{0} = k_{0}(\eta) \end{math} such~that,
		whenever~\begin{math} K \ge k_{0} \end{math} and \begin{math} 2^{K} \le R^{c/2} \end{math}, we
		have for~all sufficiently large~\begin{math} R \end{math}
		\begin{equation}\label{eqn:13-21}
			\sum_{k = k_{0}}^{K} 2^{2k}
			\mu \big(\{Z \in \Omega: \lvert \nu(Z) \otimes \nu(Z) - B_{k}(Z) \rvert > \eta \} \big)
			\le C_{\eta} M(1 + 2^{2K}R^{-c}).
		\end{equation}
		In~particular, if~\begin{math} M \to \infty \end{math} and
		\begin{math} H = H(R) \to \infty \end{math} is any prescribed upper~bound, there
		are~\begin{math} L \to \infty \end{math}, \begin{math} L \le H \end{math},
		\begin{math} \eta_{R} \downarrow 0 \end{math} and~\begin{math} B = B_{k} \end{math} with
		\begin{math} \lVert DB \rVert_{\infty} \le L \end{math} and
		\begin{equation}\label{eqn:13-22}
			\mu \big(\{Z \in \Omega: \lvert \nu(Z) \otimes \nu(Z) - B(Z) \rvert > \eta_{R}\} \big)
			= o(M/L^{2}).
		\end{equation}
	\end{lemma}
	
	\begin{proof}
		We first establish the estimate for~\begin{math} dS \end{math}
		on~\begin{math} \Omega' \end{math}. Since~\begin{math} \Omega' \end{math} lies at positive
		distance from \begin{math} \partial \Omega_{1} \end{math}, we can
		take~\begin{math} k_{0} \end{math} so large that all cubes meeting
		\begin{math} \Omega' \end{math} and all lifts of length
		at~most~\begin{math} C_{b}D2^{-k_{0}} \end{math} starting there remain
		in~\begin{math} \Omega_{1} \end{math}. We also require
		\begin{math} C_{b}D2^{-k_{0}} < \dist (\Omega_{1}, \partial \Omega_{2}) \end{math}. The constants
		\begin{math} b \end{math} and~\begin{math} D \end{math} will be fixed below.
		
		\step{Graphs along straight lines}
		Choose~\begin{math} b > 0 \end{math} and a~finite family~\begin{math} \mathcal{D} \end{math}
		of unit~vectors such~that, for~any two unit~vectors
		\begin{math} \mathbf{n}_{1}, \mathbf{n}_{2} \end{math}, some
		\begin{math} e \in \mathcal{D} \end{math} satisfies
		\begin{equation*}
			\lvert \mathbf{n}_{1} \cdot e \rvert \ge 4b, \qquad \lvert \mathbf{n}_{2} \cdot e \rvert \ge 4b .
		\end{equation*}
		Reversing one normal if~necessary, we may assume
		\begin{math} \mathbf{n}_{1} \cdot \mathbf{n}_{2} \ge 0 \end{math}. Now approximate
		\begin{math} (\mathbf{n}_{1} + \mathbf{n}_{2})/\lvert \mathbf{n}_{1} + \mathbf{n}_{2} \rvert \end{math} by a~point of
		a~fixed finite net. Taking each such direction~\begin{math} e \end{math} in~turn as the
		vertical, write~\begin{math} X = z + te \end{math} with~\begin{math} z \in e^{\perp} \end{math}
		and put \begin{math} a(X) = \lvert \mathbf{n}(X) \cdot e \rvert \end{math}.
		Where~\begin{math} a > b \end{math}, the surface is locally a~graph with slope
		\begin{equation*}
			p = - \frac{\mathbf{n} - (\mathbf{n} \cdot e)e}{\mathbf{n} \cdot e}, \qquad \lvert p \rvert \le b^{-1}.
		\end{equation*}
		Here~\begin{math} p \end{math} is a~Lipschitz function of~\begin{math} P \end{math} by the
		identity \begin{math} p = e - Pe/(e \cdot Pe) \end{math}. Conversely,
		\begin{math} P = (e - p) \otimes (e - p)/(1 + \lvert p \rvert^{2}) \end{math} is Lipschitz
		in~\begin{math} p \end{math}. Both constants depend only on~\begin{math} b \end{math}.
		
		In the arguments with lifts we omit~\begin{math} \partial \Sigma \end{math} from
		the starting points, since~\begin{math} \HH^{d}(\partial \Sigma \cap B_{8}) = 0 \end{math}.
		Fix a~unit vector \begin{math} \theta \in e^{\perp} \end{math}. Lift the base
		line~\begin{math} z + s \theta \end{math} to the interior of
		\begin{math} \Sigma \cap \Omega_{2} \end{math} starting at each~point
		where~\begin{math} a > b \end{math}. Continue in~both directions until
		either~\begin{math} a \le b \end{math} or the lift reaches a~cut or
		\begin{math} \partial \Omega_{2} \end{math}. Along the lifted path
		\begin{math} X(s) \end{math},
		\begin{equation*}
			X' = \theta + (p \cdot \theta)e, \qquad
			\lvert X' \rvert \le b^{-1}, \qquad
			\lvert (P \circ X)' \rvert+ \lvert (p \circ X)' \rvert+ \lvert (a \circ X)' \rvert \le C_{b} \lvert A(X(s)) \rvert.
		\end{equation*}
		Let \begin{math} H_{e, \theta}(X) \end{math} be the uncentered maximal function
		of~\begin{math} \lvert A(X(s)) \rvert \end{math} on the maximal open~interval of this lift, evaluated
		at the initial~point. Extend it by~zero where~\begin{math} a \le b \end{math}. We have
		\begin{equation}\label{eqn:13-23}
			\int_{\Sigma \cap \Omega_{2}} H_{e, \theta}^{2} \dd S
			\le C_{b} \int_{\Sigma \cap \Omega_{2}} \lvert A \rvert^{2} \dd S .
		\end{equation}
		Project onto \begin{math} (e, \theta)^{\perp} \end{math}, the orthogonal complement of the
		span of~\begin{math} e, \theta \end{math}. Almost~every slice
		of~\begin{math} \{a > b\} \end{math} is a~disjoint union of open graph arcs. Along each arc
		\begin{math} s \end{math} varies strictly monotonically, with arclength derivative of
		absolute value at~least~\begin{math} b \end{math}. The area~formula for projection onto
		the base gives \begin{math} a \dd S = ds \dd z_{\perp} \end{math}, with a~sum over the arcs. On
		each parameter interval extend the function being averaged by~zero and apply the
		one-dimensional \begin{math} L^{2} \end{math} maximal theorem. The estimate follows
		since~\begin{math} b < a \le 1 \end{math}.
		
		Set \begin{math} \epsilon = 2^{-k} \end{math}. The constants \begin{math} D > 1 \end{math}
		and~\begin{math} \kappa > 0 \end{math} will be chosen below in terms of the tolerance. Let
		\begin{math} E_{e, \theta, k} \end{math} consist of those points of
		\begin{math} \Sigma \cap \Omega_{1} \end{math} with~\begin{math} a \ge 2b \end{math} for which
		either \begin{math} H_{e, \theta} > \kappa/\epsilon \end{math} or one endpoint of the graph
		interval lies on the cut boundary at base distance
		at~most~\begin{math} D \epsilon \end{math}. Then
		\begin{equation}\label{eqn:13-24}
			\sum_{k = k_{0}}^{K} 2^{2k} S(E_{e, \theta, k})
			\le C_{b} \kappa^{-2} \int_{\Sigma \cap \Omega_{2}} \lvert A \rvert^{2} \dd S +
			C_{b} D \, 2^{K} \HH^{d - 1}(\partial \Sigma \cap \Omega_{2}).
		\end{equation}
		Here~\begin{math} S(E) = \int_{E}dS \end{math}. The first~term follows from
		\begin{math} \sum_{2^{k} < H/\kappa}2^{2k} \le C H^{2}/\kappa^{2} \end{math}
		and~\eqref{eqn:13-23}. For the second, each cut point on a~slice accounts for
		at~most~\begin{math} 2D \epsilon \end{math} of base length, including both~sides. By the
		area~formula for the~same projection, the integral over~\begin{math} z_{\perp} \end{math} of
		the number of cut points is bounded by the area of the cuts. The projections of the
		corners have measure zero.
		
		If \begin{math} X \in \Sigma \cap \Omega_{1} \end{math}, \begin{math} a(X) \ge 2b \end{math} and
		\begin{math} X \notin E_{e, \theta, k} \end{math}, then the lift exists on
		\begin{math} [-D \epsilon, D \epsilon] \end{math} and
		\begin{equation}\label{eqn:13-25}
			\lvert P(X(s)) - P(X) \rvert+ \lvert p(X(s)) - p(X) \rvert+ \lvert a(X(s)) - a(X) \rvert
			\le C_{b} D \kappa .
		\end{equation}
		Indeed, integrate the derivative bounds up~to the first endpoint. The condition
		\begin{math} a > b \end{math} cannot fail if \begin{math} C_{b}D \kappa < b/2 \end{math}. By the
		length~bound, the lift cannot reach the outer boundary of~\begin{math} \Omega_{2} \end{math}
		from~\begin{math} \Omega_{1} \end{math}. The only points added on taking the closure lie on
		the cuts, and a~cut endpoint has already been excluded.
		
		\step{Two points with a fixed difference of projections}
		Let~\begin{math} Q \end{math} be a~cube of side \begin{math} 4 \epsilon \end{math} meeting
		\begin{math} \Omega' \end{math}. Suppose \begin{math} X_{1}, X_{2} \in \Sigma \cap Q \end{math}
		and \begin{math} \lvert P(X_{1}) - P(X_{2}) \rvert > \eta \end{math}, and choose
		\begin{math} e \in \mathcal{D} \end{math} as~above. Denote the projections of the two~points
		by~\begin{math} z_{i} \end{math}. Choose a~common base point~\begin{math} z' \end{math}
		uniformly in the~\begin{math} d \end{math}-ball of radius~\begin{math} \epsilon \end{math}
		centered at~\begin{math} z_{1} \end{math}. Each displacement
		\begin{math} v_{i} = z' - z_{i} \end{math} has length at~most~\begin{math} C_{N} \epsilon \end{math}.
		Put \begin{math} \theta_{i} = v_{i}/\lvert v_{i} \rvert \end{math}, omitting the null
		case~\begin{math} v_{i} = 0 \end{math}. If \begin{math} X_{i} \notin E_{e, \theta_{i}, k} \end{math}
		for both \begin{math} i \end{math}, the two segments lift to
		points~\begin{math} X_{i}' \end{math} over~\begin{math} z' \end{math}. By~\eqref{eqn:13-25},
		provided~\begin{math} D > C_{N} \end{math} and
		\begin{math} C_{b}D \kappa < \min (b/2, \eta/4) \end{math},
		\begin{equation*}
			a(X_{i}') \ge 3b, \qquad
			\lvert P(X_{1}') - P(X_{2}') \rvert > \eta/2, \qquad
			\lvert X_{1}' - X_{2}' \rvert \le C_{N, b} \epsilon .
		\end{equation*}
		In~particular the two~points are distinct, and their slopes differ by
		at~least~\begin{math} c_{b} \eta \end{math}. For a~proportion
		at~least~\begin{math} c_{d} > 0 \end{math} of the unit directions
		\begin{math} \theta \in e^{\perp} \end{math},
		\begin{equation*}
			\lvert (p(X_{1}') - p(X_{2}')) \cdot \theta \rvert \ge c_{b} \eta/2 .
		\end{equation*}
		For~each such direction, at~least one \begin{math} X_{i}' \end{math} lies in
		\begin{math} E_{e, \theta, k} \end{math}. Otherwise both lifts would exist in~either
		direction for a~base length of~\begin{math} D \epsilon \end{math}. By~\eqref{eqn:13-25} the
		derivative of their height difference would have constant sign and absolute value
		at~least~\begin{math} c_{b} \eta/4 \end{math}. Choose
		\begin{math} D > C_{N} + 8C_{N, b}/(c_{b} \eta) \end{math}, then decrease
		\begin{math} \kappa \end{math} until \begin{math} 2C_{b}D \kappa < c_{b} \eta/4 \end{math} and all
		the preceding restrictions hold. In the direction in which the absolute height difference
		decreases, the two arcs must meet with distinct slopes, contradicting embeddedness.
		
		Let~\begin{math} E_{e, k}(X) \end{math} be the average of
		\begin{math} \mathbf{1}_{E_{e, \theta, k}}(X) \end{math} over unit~vectors
		\begin{math} \theta \in e^{\perp} \end{math}. Denote by~\begin{math} T_{v}X \end{math} the
		endpoint of the lift of~\begin{math} v \end{math} starting at~\begin{math} X \end{math},
		with~\begin{math} e \end{math} as the vertical direction. If the lift does not exist
		in~\begin{math} \{a > b\} \end{math}, we set its contribution to~zero. We claim that
		\begin{align}
			\mathbf{1}_{\{\lvert P(X_{1}) - P(X_{2}) \rvert > \eta \}}
			&\le C \sum_{e \in \mathcal{D}} \sum_{i = 1}^{2}
			\left(E_{e, k}(X_{i}) + \epsilon^{-d}
			\int_{\substack{v \in e^{\perp}\\ \lvert v \rvert \le C_{N} \epsilon}}
			E_{e, k}(T_{v}X_{i}) \dd v \right).
			\label{eqn:13-26}
		\end{align}
		For~each~\begin{math} i \end{math} the displacement \begin{math} v_{i} \end{math} has
		density at~most \begin{math} C \epsilon^{-d} \end{math} on the ball of integration. In
		polar coordinates this gives a~uniform bound for the density of its direction. The
		first~term thus controls the probability that an initial lift fails. When both lifts
		succeed, the directional averages at their endpoints sum to
		at~least~\begin{math} c_{d} \end{math}. Averaging over~\begin{math} z' \end{math} gives the
		second~term. All lifts follow straight segments in the base. Continuation in graph charts
		shows that the domains of the lifts are open and the endpoint maps locally smooth. In the
		maximal functions we may restrict to intervals with rational endpoints in the line
		parameter, which gives measurability of the integrals.
		
		For~each fixed~\begin{math} v \end{math}, the map \begin{math} T_{v} \end{math} is injective
		wherever the lift exists, since we can lift~\begin{math} -v \end{math} to reverse it. It
		preserves \begin{math} a \dd S \end{math} because it acts by translation in the base. Thus
		\begin{equation}\label{eqn:13-27}
			\int_{\Sigma \cap \Omega_{1}} E_{e, k}(T_{v}X) \dd S(X)
			\le b^{-1} \int_{\Sigma \cap \Omega_{1}} E_{e, k}(X) \dd S(X),
		\end{equation}
		where we extend~\begin{math} E_{e, k} \end{math} by~zero
		outside~\begin{math} \Omega_{1} \end{math}. Choosing a~common base point allows us to
		dispense with a~bound on the number of sheets over any given point.
		
		\step{Construction of the matrices}
		Take the cubes of side \begin{math} 4 \epsilon \end{math} centered at points of
		\begin{math} \epsilon \mathbb{Z}^{N} \end{math} and a~smooth nonnegative partition of unity
		\begin{math} \{\psi_{Q}\} \end{math} subordinate to them. By scaling, the derivatives
		of~order~\begin{math} j \end{math} are bounded by
		\begin{math} C_{j} \epsilon^{-j} \end{math}. The overlap depends only
		on~\begin{math} N \end{math}. Define~\begin{math} P_{Q} \end{math} as the average
		of~\begin{math} P \end{math} over~\begin{math} \Sigma \cap Q \end{math} when the cube meets
		\begin{math} \Omega' \end{math} and~\begin{math} S(Q) > 0 \end{math}. In all other cases
		take the zero matrix. Put
		\begin{equation*}
			B_{k} = \sum_{Q} \psi_{Q} P_{Q}.
		\end{equation*}
		The bounds on the matrix and its derivatives follow by construction. Suppose
		\begin{math} X \in \Sigma \cap \Omega' \end{math} and
		\begin{math} \lvert P(X) - B_{k}(X) \rvert > \eta \end{math}. Since the approximating matrix is a~convex
		combination, some cube \begin{math} Q \end{math} containing~\begin{math} X \end{math}
		satisfies \begin{math} \lvert P(X) - P_{Q} \rvert > \eta \end{math}. Using
		\begin{math} \lvert P(X) - P(Y) \rvert \le 2 \end{math} and the triangle inequality, we find
		\begin{equation*}
			\frac{1}{S(Q)} \int_{\Sigma \cap Q}
			\mathbf{1}_{\{\lvert P(X) - P(Y) \rvert > \eta/2\}} \dd S(Y) > \eta/4 .
		\end{equation*}
		We can discard cubes of zero area. In each remaining cube apply~\eqref{eqn:13-26} with
		tolerance \begin{math} \eta/2 \end{math}, integrate in~both endpoints and divide
		by~\begin{math} S(Q) \end{math}. Each~term on the right depends on just one endpoint, so
		integration in the other cancels the denominator. Summing over~\begin{math} Q \end{math}
		and using bounded overlap together with \eqref{eqn:13-27} gives
		\begin{equation*}
			S(\{X \in \Sigma \cap \Omega': \lvert P(X) - B_{k}(X) \rvert > \eta \})
			\le C_{\eta} \sum_{e \in \mathcal{D}} \int E_{e, k} \dd S .
		\end{equation*}
		After multiplication by~\begin{math} 2^{2k} \end{math} and summation over the scales,
		\eqref{eqn:13-24} bounds the resulting sum by
		\begin{math} C_{\eta} M(1 + 2^{K} R^{-c}) \end{math}.
		
		For~\begin{math} Z \in \Omega \end{math}, any paired point~\begin{math} X \end{math} lies
		in~\begin{math} \Omega' \end{math} for~all sufficiently large~\begin{math} R \end{math},
		and
		\begin{equation*}
			\lvert \nu(Z) \otimes \nu(Z) - B_{k}(Z) \rvert
			\le \lvert P(X) - B_{k}(X) \rvert + C(1 + 2^{K})R^{-c}.
		\end{equation*}
		Since the second projection is bounded by~\begin{math} dS \end{math}, the surface estimate
		with tolerance \begin{math} \eta/2 \end{math} and the bound on the unpaired measure give
		\eqref{eqn:13-21}.
		
		Finally, choose an integer \begin{math} K = K(R) \to \infty \end{math} such~that
		\begin{math} 2^{K} \le \min (R^{c/2}, H/\max (1, C_{1})) \end{math}. For
		fixed~\begin{math} \eta \end{math}, the smallest summand in~\eqref{eqn:13-21} over
		\begin{math} K/2 \le k \le K \end{math} is at~most~\begin{math} C'_{\eta} M/K \end{math}
		for~all sufficiently large~\begin{math} R \end{math}. Let~\begin{math} \eta_{R} \end{math}
		tend to~zero through the values~\begin{math} 1/j \end{math} slowly enough that
		\begin{math} k_{0}(\eta_{R}) \le K/2 \end{math}, all the conditions on large radii hold, and
		\begin{math} C'_{\eta_{R}}/K \to 0 \end{math}. For a~minimizing
		index~\begin{math} k \end{math} take \begin{math} L = \max (1, C_{1})2^{k} \end{math}. This proves
		\eqref{eqn:13-22}.
	\end{proof}
	
	\subsection{A weak estimate for the mean curvature}\label{subsec:13-10}
	We retain the notation \begin{math} u(X) = u_{0}(RX) \end{math},
	\begin{math} U(X, y) = U_{0}(RX, Ry) \end{math} and \begin{math} \delta = \ell^{-1/2} \end{math}.
	Put~\begin{math} b = \delta^{4} \end{math} and \begin{math} \mathcal{Z} = \{u = 0\} \end{math}. In
	this subsection let~\begin{math} \Omega = B_{4} \end{math}
	and~\begin{math} \Omega' = B_{7} \end{math}. We use the estimates
	of~\textbf{\cref{lem:13-6,lem:13-7}} on~\begin{math} B_{8} \end{math},
	choosing~\begin{math} \kappa > 0 \end{math} smaller~than the exponent in the pairing. Let
	\begin{math} A = D_{\Sigma} \mathbf{n} \end{math} and
	\begin{math} H = \Div_{\Sigma} \mathbf{n} \end{math}. By~\textbf{\cref{lem:13-5}}
	with~\begin{math} k = 6 \end{math} and~\begin{math} p_{*} = 12 \end{math}, for
	\begin{math} I_{R} = [\ell^{B_{*}}/R, \ell^{-B_{*}}] \end{math} and any~\begin{math} \psi \end{math}
	supported in~\begin{math} B_{7} \end{math} with
	\begin{math} \lVert \psi \rVert_{\infty} + \operatorname{Lip} \psi \le \ell^{6} \end{math}, we have
	\begin{align*}
		\int_{I_{R}}\!\! \int \psi D_{X}U \otimes D_{X}U
		&= \frac{\lvert I_{R} \rvert_{\log}}{\pi} \int \psi \nu \otimes \nu \dd \mu
		+O(M \ell^{-10}),\\
		\int_{I_{R}}\!\! \int \psi \lvert \partial_{y} U \rvert^{2}
		&= \frac{\lvert I_{R} \rvert_{\log}}{\pi} \int \psi \dd \mu + O(M \ell^{-10}),
		\qquad \lvert I_{R} \rvert_{\log} = \ell - 2B_{*} \log \ell .
	\end{align*}
	On the left we integrate in space with respect to~\begin{math} dX \end{math} and in height
	with respect to~\begin{math} dy \end{math}. All enlarged balls below lie
	in~\begin{math} \Omega' \end{math}. In the rescaled variables the lower~bound in
	\eqref{eqn:1-11} and the decay estimate in~\eqref{eqn:4-3} read
	\begin{equation}\label{eqn:13-28}
		\mu(B_{s}(P)) \ge c s^{d} \quad (P \in \mathcal{Z}, \ s \ge C/R), \qquad
		1 - \lvert u \rvert + R^{-1} \lvert D u \rvert^{\vphantom1}
		\le \frac{C}{1 + R \dist (X, \mathcal{Z})} .
	\end{equation}
	In~particular, \begin{math} \widetilde{\Sigma} \end{math} lies within
	\begin{math} C(Y + R^{-1}) \end{math} of~\begin{math} \mathcal{Z} \end{math}. Indeed, on
	a~ball of radius~\begin{math} s \end{math} containing no zeros, \begin{math} u \end{math}
	has constant sign. Its distance from the corresponding well
	is~\begin{math} O((Rs)^{-1}) \end{math} on the concentric ball of half the radius. At the
	center, the contribution to the Poisson integral from the complement of this smaller ball
	is at~most~\begin{math} CY/s \end{math}.
	
	\begin{lemma}\label{lem:13-9}
		Let~\begin{math} W \end{math} be a~smooth function on~\begin{math} \Sigma \end{math}
		supported in~\begin{math} \Omega \end{math}, vanishing in a neighborhood of the cuts.
		Write
		\begin{equation*}
			B_{0} = \lVert W \rVert_{\infty}, \qquad T_{0} = \int_{\Sigma} \lvert D_{\Sigma} W \rvert \dd S .
		\end{equation*}
		Then
		\begin{equation}\label{eqn:13-29}
			\left\lvert \int_{\Sigma} HW \dd S \right\rvert
			\le CM \delta B_{0} +
			C \delta^{2}(1 + \lvert \log \delta \rvert)T_{0}.
		\end{equation}
	\end{lemma}
	
	\begin{proof}
		Set~\begin{math} F = W \mathbf{n} \end{math} on~\begin{math} \Sigma \end{math} and extend it
		by~zero to the rest of \begin{math} \widetilde{\Sigma} \end{math}. The
		case~\begin{math} B_{0} = 0 \end{math} is immediate. The product rule and the Cauchy--Schwarz
		inequality give
		\begin{equation}\label{eqn:13-30}
			T := \int_{\widetilde{\Sigma}} \lvert D_{\widetilde{\Sigma}}F \rvert \dd S
			\le T_{0} + B_{0} \int_{\Sigma \cap \Omega} \lvert A \rvert \dd S \le T_{0} + CM B_{0},
			\qquad \lvert F \rvert \le B_{0} .
		\end{equation}
		We write~\begin{math} \lvert DF \rvert \end{math} for the variation measure on the full level.
		
		\step{Oscillation on a ball}
		Let \begin{math} P \in \mathcal{Z} \end{math}, \begin{math} b \le s \le \delta \end{math}
		and~\begin{math} D = B_{K s}(P) \end{math}, where~\begin{math} K \end{math} is a
		sufficiently large fixed constant. Denote the full area measure
		by~\begin{math} d \widetilde{S} \end{math} and set
		\begin{equation*}
			E(P, s) = \min_{\lvert e \rvert = 1} \left[
			\int_{D}(1 - \nu \cdot e) \dd \mu + \int_{D}(1 - \mathbf{n} \cdot e) \dd \widetilde{S} \right].
		\end{equation*}
		For~any family in which the enlarged balls have bounded overlap and all radii
		\begin{math} s \end{math} are comparable to a~common scale~\begin{math} s_{0} \end{math}, we
		have
		\begin{equation}\label{eqn:13-31}
			\sum E(P, s) \le C M s_{0}^{2}/\delta^{2} .
		\end{equation}
		Indeed, average the normals over the two copies of~\begin{math} D \end{math} with their
		respective measures. The minimum is the total measure minus the norm of the integral of
		the normals. Multiplying the minimum by the total measure, which is
		at~least~\begin{math} cs^{d} \end{math}, gives a~quantity bounded by the double integral of
		\begin{math} 1 - n_{1} \cdot n_{2} \end{math} over the two copies. Pairing both area factors with
		the trace, we bound the sum of the double integrals by
		\begin{equation*}
			C \iint_{\substack{X, X' \in B_{8}\\ \lvert X - X' \rvert \le C s_{0}}}(1 - \nu(X) \cdot \nu(X')) \dd \mu(X)d \mu(X')
			+ C M^{2} R^{-\kappa}
			\le C M s_{0}^{d + 2}/\delta^{2} .
		\end{equation*}
		The paired copies also have bounded overlap, and we have decreased
		\begin{math} \kappa \end{math} if~needed. These estimates remain valid in a~slightly
		larger fixed open~set. We shall also use the local bound
		\begin{equation}\label{eqn:13-32}
			\mu(B_{40s}(P)) + \widetilde{S}(B_{40s}(P))
			\le C(s^{d} + E(P, s)).
		\end{equation}
		To estimate the trace measure, integrate
		\begin{math} \nu \cdot e \dd \mu = \partial_{e}u \dd X \end{math} over the ball of
		radius~\begin{math} 41s \end{math}, using~\begin{math} \lvert u \rvert \le 1 \end{math} on its
		boundary. The area estimate follows by pairing.
		
		We next approximate the field by a~constant vector~\begin{math} F_{P, s} \end{math}, with
		\begin{math} \lvert F_{P, s} \rvert \le B_{0} \end{math}, such~that
		\begin{equation}\label{eqn:13-33}
			\int_{\widetilde{\Sigma} \cap B_{20s}(P)}
			\lvert F - F_{P, s} \rvert \dd \widetilde{S}
			\le C \left(s \int_{D} \lvert DF \rvert + B_{0} E(P, s) \right).
		\end{equation}
		If \begin{math} E(P, s) \ge c_{0}s^{d} \end{math}, take the zero vector and
		apply~\eqref{eqn:13-32}. In the remaining case, take~\begin{math} c_{0} > 0 \end{math} small
		and choose the minimizing \begin{math} e \end{math} as the vertical direction, with origin
		at~\begin{math} P \end{math}. In the cylinder
		\begin{math} B^{d}_{25s} \times [-30s, 30s] \end{math}, the level has no points
		with~\begin{math} \lvert t \rvert \ge 24s \end{math}, and~\begin{math} U - c \end{math} has signs
		\begin{math} - \end{math} and~\begin{math} + \end{math} on the lower and upper caps,
		respectively. Here we may take~\begin{math} K \end{math} equal
		to~\begin{math} 200 \end{math}.
		
		Suppose this assertion fails along a~sequence with \begin{math} c_{0} \downarrow 0 \end{math}
		and~\begin{math} R \to \infty \end{math}. Divide the coordinates
		by~\begin{math} s \end{math}. The area~bound for the trace on each smaller ball
		in~\begin{math} B_{K} \end{math} follows as~in \eqref{eqn:13-32}. Thus, after passing to
		a~subsequence, \begin{math} u(P + s \, \cdot) \end{math} converges locally
		in~\begin{math} L^{1} \end{math} in that ball. The horizontal variation tends to~zero by
		\begin{math} \lvert \nu_{e^{\perp}} \rvert^{2} \le 2(1 - \nu \cdot e) \end{math}, and the negative vertical
		variation also tends to~zero. To see that the limit takes values
		in~\begin{math} \{-1, 1\} \end{math}, rescale \eqref{eqn:13-15} to obtain
		\begin{equation*}
			R \int_{B_{l}}W_{0}(u) \dd X \le C \big(\mu(B_{2l}) + l^{d} \big)
			\qquad (Rl \ge 1).
		\end{equation*}
		For~instance, taking~\begin{math} l = 60s \end{math} gives
		\begin{math} s^{-N} \int_{B_{60s}(P)}W_{0}(u) \le
			C/(Rs) \to 0 \end{math}. A~finite covering gives the~same conclusion on compact subballs.
		Thus the limit is either a nondecreasing step function or a~constant. The rescaled
		variation converges locally as a~measure to the vertical derivative of the limit, since
		the difference is nonnegative and its integral tends to~zero. The lower~bound at
		the~origin in~\eqref{eqn:13-28} forces the jump to occur on the~plane through the~origin.
		The~same lower~bound rules out zeros on compact sets off this plane.
		Since~\begin{math} Y/s \to 0 \end{math}, the decay estimate and the Poisson formula give the
		required signs on the caps and confine the level as~claimed. This proves the assertion
		for~some fixed~\begin{math} c_{0} \end{math}.
		
		For almost~every base point~\begin{math} x \end{math} define the signed sum
		\begin{equation*}
			f(x) = \sum_{(x, t) \in \widetilde{\Sigma}, \ \lvert t \rvert < 30s}
			\sgn (\mathbf{n} \cdot e)F(x, t).
		\end{equation*}
		The total variation of this sum on~\begin{math} B^{d}_{25s} \end{math} is
		at~most~\begin{math} C \int_{D} \lvert DF \rvert \end{math}. To see this, fix
		a~component~\begin{math} F_{\alpha} \end{math} and take a~smooth vector
		field~\begin{math} V \end{math} compactly supported in the base.
		Write~\begin{math} \omega \end{math} for the pullback of
		\begin{math} \iota_{V}(dx_{1} \wedge \cdots \wedge dx_{d}) \end{math} under the projection.
		Choosing the orientation to give the indicated sign, we obtain from the area~formula
		\begin{equation*}
			\int f_{\alpha} \Div V \dd x
			= \int_{\widetilde{\Sigma} \cap \mathrm{cylinder}}F_{\alpha} \dd \omega ,
			\qquad
			\left\lvert \int F_{\alpha} \dd \omega \right\rvert
			\le \lVert V \rVert_{\infty} \int_{D} \lvert DF_{\alpha} \rvert .
		\end{equation*}
		For the inequality, Stokes' theorem gives
		\begin{math} - \int dF_{\alpha} \wedge \omega \end{math} for the second integral. The level
		misses both caps, and the test field vanishes near the lateral boundary.
		
		The signs on the caps give a~signed count of~one on almost~every line. A~line
		with~\begin{math} k \end{math} negative crossings has \begin{math} 1 + 2k \end{math}
		crossings in all, and by projection the integral of~\begin{math} k \end{math} is
		at~most~\begin{math} E(P, s) \end{math}. The area where
		\begin{math} \mathbf{n} \cdot e < 1/2 \end{math} is at~most~\begin{math} 2E(P, s) \end{math}.
		Hence the portion of the level outside the lines with a~single crossing satisfying
		\begin{math} \mathbf{n} \cdot e \ge 1/2 \end{math} has area
		at~most~\begin{math} C E(P, s) \end{math}. Indeed, on lines
		with~\begin{math} k \ge 1 \end{math} we use~\begin{math} 1 + 2k \le 3k \end{math}, and where
		\begin{math} \mathbf{n} \cdot e \ge 1/2 \end{math} the projection Jacobian is
		at~least~\begin{math} 1/2 \end{math}. Critical values form a~null set in the base.
		For~\begin{math} F_{P, s} \end{math} take the average of~\begin{math} f \end{math} over the
		base and project it onto the closed~ball of radius~\begin{math} B_{0} \end{math}. At
		a~single good crossing the projection cannot increase the distance
		to~\begin{math} F \end{math}. Applying the~\begin{math} L^{1} \end{math} Poincar\'e
		inequality to~\begin{math} f \end{math} and bounding the error elsewhere
		by~\begin{math} 2B_{0} \end{math} gives \eqref{eqn:13-33}.
		
		\step{An extension to the ambient space}
		Let~\begin{math} s(X)=\max\{b,\min\{\delta,\dist(X,\mathcal Z)\}\} \end{math}.
		We give the construction for any~\begin{math} 1 \end{math}-Lipschitz function~\begin{math} s \end{math} with
		\begin{math} 0<\inf s\le\sup s<\infty \end{math}. Choose a~maximal disjoint family
		\begin{math} B_{s_i/100}(X_i) \end{math}, where~\begin{math} s_i=s(X_i) \end{math}, and write~\begin{math} D_i=B_{s_i/10}(X_i) \end{math}.
		For each~\begin{math} X \end{math} there is an~\begin{math} i \end{math} such that
		\begin{equation*}
			100\lvert X-X_i\rvert\le s(X)+s_i\le 2s_i+\lvert X-X_i\rvert .
		\end{equation*}
		Hence the balls~\begin{math} B_{s_i/40}(X_i) \end{math} cover the space. If~\begin{math} D_i\cap D_j\ne\varnothing \end{math},
		then~\begin{math} 10\lvert s_i-s_j\rvert\le s_i+s_j \end{math}, so~\begin{math} 9/11\le s_i/s_j\le11/9 \end{math}.
		By disjointness of the smaller balls, each~\begin{math} D_i \end{math} meets at most~\begin{math} C_N \end{math} others.
		At each dyadic scale any fixed enlargements have bounded overlap.
		
		Choose~\begin{math} 0\le\chi\le1 \end{math} smooth, supported in~\begin{math} B_{1/10} \end{math} and equal to one
		on~\begin{math} B_{1/40} \end{math}. Let~\begin{math} \chi_i(X)=\chi((X-X_i)/s_i) \end{math} and~\begin{math} S_0=\sum_j\chi_j \end{math}.
		On~\begin{math} D_i \end{math} we have
		\begin{equation*}
			1\le S_0\le C,\qquad
			\lvert D^k S_0\rvert+\lvert D^k\varphi_i\rvert\le C s_i^{-k}
			\quad(k=1,2),\qquad \varphi_i=\chi_i/S_0 ,
		\end{equation*}
		by the product rule and the comparison of radii.
		
		If \begin{math} \dist (X_{i}, \mathcal{Z}) \le 2 \delta \end{math}, choose a~nearest
		zero~\begin{math} P_{i} \end{math} and set \begin{math} F_{i} = F_{P_{i}, s_{i}} \end{math}.
		Otherwise set~\begin{math} F_{i} = 0 \end{math}. We need consider only indices
		near~\begin{math} \Omega \end{math}, since the constants vanish
		whenever~\begin{math} F \end{math} vanishes on the corresponding cylinders. The smooth
		field
		\begin{equation*}
			\mathcal{Y} = \sum_{i} \varphi_{i} F_{i}
		\end{equation*}
		has support in a~fixed compact subset of~\begin{math} \Omega' \end{math} for
		large~\begin{math} R \end{math} and satisfies \begin{math} \lvert \mathcal{Y} \rvert \le B_{0} \end{math}
		and \begin{math} \lvert D^{j} \mathcal{Y} \rvert \le C_{j} b^{-j}B_{0} \end{math}
		for~\begin{math} j = 1, 2 \end{math}. Only cells of size \begin{math} b \end{math} meet the
		full level, by \eqref{eqn:13-28}. Summing \eqref{eqn:13-33} at this scale and
		using~\eqref{eqn:13-31}, we obtain
		\begin{equation}\label{eqn:13-34}
			\int_{\Sigma} \lvert F - \mathcal{Y} \rvert \dd S
			\le C \big(b T + B_{0} M b^{2}/\delta^{2} \big).
		\end{equation}
		
		Write \begin{math} L_{i} = \sup_{D_{i}} \lvert D \mathcal{Y} \rvert \end{math}, so~that
		\begin{math} L_{i} \le C B_{0}/s_{i} \end{math}. Suppose two cells overlap and both have chosen
		zeros. Then~\begin{math} B_{s_{i}}(P_{i}) \end{math} is contained in~both balls on the left
		of~\eqref{eqn:13-33}. The portion of the level in this smaller ball has area
		at~least~\begin{math} c s_{i}^{d} \end{math}, by~\eqref{eqn:13-28} on the concentric ball of
		half the radius and the pairing. Averaging
		\begin{math} \lvert F_{i} - F_{j} \rvert \le \lvert F_{i} - F \rvert+ \lvert F - F_{j} \rvert \end{math} over this portion and using
		\begin{math} \sum_{j}D \varphi_{j} = 0 \end{math} gives
		\begin{equation*}
			s_{i}^{d} L_{i} \le C \sum_{j \sim i}
			\left(\int_{B_{K s_{j}}(P_{j})} \lvert DF \rvert+
			B_{0} E(P_{j}, s_{j})/s_{j} \right),
		\end{equation*}
		where the sum over~\begin{math} j \sim i \end{math} includes \begin{math} i \end{math}
		itself and every cell meeting it. Where the constants change to~zero at the outer edge, we
		use the bound~\begin{math} C B_{0}/\delta \end{math} for~\begin{math} L_{i} \end{math}. Such
		cells have~\begin{math} s_{i} = \delta \end{math} and centers within
		\begin{math} 3 \delta \end{math} of the zero~set. Their number is
		at~most~\begin{math} C M/\delta^{d} \end{math} by~\eqref{eqn:13-28} and packing. Summing
		over cells at each~scale and then over scales gives
		\begin{align}
			\sum_{i} s_{i}^{d} L_{i}
			&\le C(1 + \lvert \log \delta \rvert)T + CM B_{0}/\delta ,
			\label{eqn:13-35}\\
			\sum_{s_{i} = b} L_{i} \big(b^{d} + \mu(B_{2b}(X_{i})) \big)
			&\le C T + CM B_{0} b/\delta^{2} .\label{eqn:13-36}
		\end{align}
		For the first bound we used \begin{math} \sum_{s_{0}} s_{0}/\delta^{2} \le C/\delta \end{math},
		with the sum over dyadic scales between \begin{math} b \end{math}
		and~\begin{math} \delta \end{math}. For \eqref{eqn:13-36} use \eqref{eqn:13-32} and the
		bound \begin{math} L_{i} \le CB_{0}/b \end{math} in the term involving
		\begin{math} E \end{math}. We need only sum over cells near the support
		of~\begin{math} F \end{math}.
		
		\step{The omitted heights}
		The next two~estimates hold for~every~\begin{math} d \ge 1 \end{math} and
		\begin{math} \ell^{-6} \le b \le \ell^{-2} \end{math}. For~\begin{math} s_{i} > b \end{math} we
		need only that the distance to the trace zeros be at~least~\begin{math} s_{i}/2 \end{math}
		throughout~\begin{math} D_i \end{math}. For the partition above, if~\begin{math} s_i>b \end{math} and~\begin{math} X\in D_i \end{math}, then
		\begin{equation*}
			\dist(X,\mathcal Z)\ge\dist(X_i,\mathcal Z)-s_i/10\ge 9s_i/10 .
		\end{equation*}
		On any ball satisfying the weaker distance bound we have
		\begin{equation}\label{eqn:13-37}
			R(1 - u^{2})^{2} + \int_{0}^{\infty} \lvert DU \rvert^{2} \dd y \le C/s_{i} .
		\end{equation}
		For~\begin{math} y \ge s_{i}/8 \end{math} we use~\begin{math} \lvert DU \rvert \le C/y \end{math}. For
		\begin{math} R^{-1} \le y < s_{i}/8 \end{math} the Poisson kernel bounds the distance
		of~\begin{math} U \end{math} from the~same well on the ball of
		radius~\begin{math} y/2 \end{math} centered at~\begin{math} (X, y) \end{math} by
		\begin{math} C(R^{-1} + y)/s_{i} \end{math}. Hence the interior gradient estimate gives
		\begin{math} \lvert DU \rvert \le C/s_{i} \end{math}. For~\begin{math} 0 < y < R^{-1} \end{math} we use the
		Poisson extensions of~\begin{math} D u \end{math} and~\begin{math} R(u^{3} - u) \end{math}. On
		a~horizontal ball of radius~\begin{math} s_{i}/4 \end{math} both boundary data are bounded
		by~\begin{math} C/s_{i} \end{math} in view of~\eqref{eqn:13-28}. The complement contributes
		at~most~\begin{math} CR y/s_{i} \end{math}. This proves \eqref{eqn:13-37}.
		
		For~\begin{math} s_{i} = b \end{math} write \begin{math} D_{i} = B_{b/10}(X_{i}) \end{math},
		\begin{math} L_{i}' = b^{d} + \mu(B_{2b}(X_{i})) \end{math}. We claim
		\begin{equation}\label{eqn:13-38}
			\int_{D_{i}} \left(R(1 - u^{2})^{2} +
			\int_{(0, \infty) \setminus I_{R}} \lvert DU \rvert^{2} \dd y \right)dX
			\le C(1 + \log \ell)L_{i}'.
		\end{equation}
		Use the local potential bound above, and for~\begin{math} y > b \end{math}
		use~\begin{math} \lvert DU \rvert \le C/y \end{math}. For~\begin{math} 0 < y \le b \end{math},
		\begin{equation*}
			\int_{B_{b/2}(X_{i})} \lvert D_{X}U \rvert \dd X \le C L_{i}',
			\qquad \lVert DU(\cdot, y) \rVert_{\infty} \le C/(R^{-1} + y).
		\end{equation*}
		For the first~inequality write~\begin{math} D_{X}U = P_{y}*D u \end{math} and localize the
		boundary data with a~smooth cutoff equal to~one on~\begin{math} B_{b}(X_{i}) \end{math} and
		supported in~\begin{math} B_{2b}(X_{i}) \end{math}. In the complementary integral,
		integration by parts and~\begin{math} \lvert u \rvert \le 1 \end{math} give the pointwise
		bound~\begin{math} Cy/b^{2} \end{math}, even for the term where the derivative falls on the
		cutoff. The kernel estimate and the bounds on the boundary derivatives give the second
		inequality. Choose a~smooth cutoff~\begin{math} \zeta \end{math} equal to~one
		on~\begin{math} D_{i} \end{math}, supported in~\begin{math} B_{b/2}(X_{i}) \end{math}, with
		\begin{math} \lvert D \zeta \rvert \le C/b \end{math}. Set
		\begin{equation*}
			J_{i}(y) = \int \zeta \big((\partial_{y} U)^{2} - \lvert D_{X} U \rvert^{2} \big) \dd X .
		\end{equation*}
		Harmonicity and integration by parts yield
		\begin{equation*}
			\lvert J_{i}(b) \rvert \le C b^{d - 1}, \qquad
			\lvert J_{i}'(y) \rvert = \left\lvert 2 \int \partial_{y} U D_{X}U \cdot D \zeta \dd X \right\rvert
			\le \frac{C L_{i}'}{b(R^{-1} + y)} .
		\end{equation*}
		Integrate the derivative estimate from~\begin{math} y \end{math}
		to~\begin{math} b \end{math}. Using \begin{math} v \log (1/v) \le 1 \end{math}
		for~\begin{math} 0 < v \le 1 \end{math} gives
		\begin{math} \int_{D_{i}} \lvert DU \rvert^{2} \dd X \le C L_{i}'/(R^{-1} + y) \end{math}. Over each of the
		intervals \begin{math} (0, \ell^{B_{*}}/R) \end{math} and
		\begin{math} (\ell^{-B_{*}}, b) \end{math} the weight on the right has
		integral~\begin{math} O(1 + \log \ell) \end{math}. This proves \eqref{eqn:13-38}.
		
		\step{First variation}
		By~\textbf{\cref{lem:3-2}} the stress identity in the rescaled variables reads
		\begin{equation*}
			\int R \frac{(1 - u^{2})^{2}}{4} \Div \mathcal{Y} \dd X +
			\int_{0}^{\infty}\!\! \int
			\left(\tfrac{1}{2} \lvert DU \rvert^{2} \operatorname{Id} - D_{X}U \otimes D_{X}U \right)
			:D \mathcal{Y} \dd X \dd y = 0 .
		\end{equation*}
		Since~\begin{math} b = \ell^{-2} \end{math}, we have
		\begin{equation*}
			\lVert D \mathcal{Y} \rVert_{\infty} + \lVert D^{2} \mathcal{Y} \rVert_{\infty}
			\le C b^{-2} B_{0} \le \ell^{6} B_{0}.
		\end{equation*}
		Apply the tensor comparison to each entry of~\begin{math} D \mathcal{Y}/B_{0} \end{math}.
		Taking the trace for the horizontal part of~\begin{math} \lvert DU \rvert^{2} \end{math}
		and adding the vertical part, we obtain
		\begin{align*}
			&\int_{I_{R}}\!\! \int
			\left(\tfrac{1}{2} \lvert DU \rvert^{2} \operatorname{Id}
			- D_{X}U \otimes D_{X}U \right) : D \mathcal{Y} \dd X \dd y\\
			&\qquad = \frac{\lvert I_{R} \rvert_{\log}}{\pi}
			\int (\operatorname{Id} - \nu \otimes \nu) : D \mathcal{Y} \dd \mu
			+ O(M B_{0} \ell^{-10}).
		\end{align*}
		The pairing of~\begin{math} \mu/2 \end{math} and~\begin{math} dS \end{math} yields
		\begin{equation*}
			\int (\operatorname{Id} - \nu \otimes \nu) : D \mathcal{Y} \dd \mu
			= 2 \int_{\Sigma} \Div_{\Sigma} \mathcal{Y} \dd S
			+ O(MR^{-\kappa} B_{0} b^{-2}).
		\end{equation*}
		Indeed, the change in the integrand on paired points is at~most
		\begin{math} CR^{-\kappa} B_{0} b^{-2} \end{math}, and each unpaired part
		in~\begin{math} B_{8} \end{math} is bounded by~\begin{math} CMR^{-\kappa} \end{math}.
		Since~\begin{math} \lvert I_{R} \rvert_{\log} \ge \ell/2 \end{math}, by
		\eqref{eqn:13-37} and~\eqref{eqn:13-38} we have
		\begin{align*}
			\left\lvert \int_{\Sigma}\Div_{\Sigma} \mathcal{Y} \dd S \right\rvert
			&\le C \delta^{2} \left[
			\sum_{s_{i} > b} s_{i}^{d} L_{i} + (1 + \log \ell) \sum_{s_{i} = b} L_{i} L_{i}' \right]
			+ CM B_{0} \ell^{-5}\\
			&\le C \delta^{2}(1 + \lvert \log \delta \rvert)T + CM \delta B_{0} .
		\end{align*}
		The second line follows from \eqref{eqn:13-35}, \eqref{eqn:13-36}
		and~\begin{math} b = \delta^{4} \end{math}.
		
		By the surface divergence formula, the integral in the preceding display equals
		\begin{math} \int_{\Sigma} H \mathbf{n} \cdot \mathcal{Y} \dd S \end{math} up~to a~boundary error
		of at~most \begin{math} C M R^{-\kappa} B_{0} \end{math}. Finally, \eqref{eqn:13-34} and
		\begin{math} \lvert F - \mathcal{Y} \rvert \le 2B_{0} \end{math} give
		\begin{align*}
			\left\lvert \int_{\Sigma} H \mathbf{n} \cdot (F - \mathcal{Y}) \dd S \right\rvert
			&\le C \sqrt{M B_{0}(b T + B_{0}M b^{2}/\delta^{2})}\\
			&\le CM \delta B_{0} + C(b/\delta)T .
		\end{align*}
		Since \begin{math} \mathbf{n} \cdot F = W \end{math} on~\begin{math} \Sigma \end{math},
		\eqref{eqn:13-30} proves \eqref{eqn:13-29}.
	\end{proof}
	
	\subsection{Curvature where the normals differ}\label{subsec:13-11}
	We choose two regular levels as~in~\textbf{\cref{lem:13-7}}. For the first we
	apply~\textbf{\cref{lem:13-8}} on nested balls, taking the estimate
	on~\begin{math} B_{6} \end{math} and the largest ball inside \begin{math} B_{8} \end{math}.
	Choose~\begin{math} L \le M^{1/8} \end{math} and denote the resulting smooth field
	by~\begin{math} B \end{math}. By construction, \begin{math} B \ge 0 \end{math}
	and~\begin{math} \tr B \le 1 \end{math}. Set
	\begin{equation*}
		C_{0}(X) = \operatorname{Id} - B(X), \qquad \lvert DC_{0} \rvert \le L, \qquad
		q(X, \mathbf{n}) = \lvert C_{0}(X) \mathbf{n} \rvert.
	\end{equation*}
	Here~\begin{math} C_{0} \end{math} is a~matrix field. Using this same field, we choose
	a~second level \begin{math} \Sigma \end{math}. All subsequent estimates concern this second
	level. We regard \begin{math} A = D_{\Sigma} \mathbf{n} \end{math} as a~symmetric
	\begin{math} N \times N \end{math} matrix that vanishes in the normal direction.
	Write~\begin{math} H = \tr A \end{math}.
	
	\begin{lemma}\label{lem:13-10}
		For~every fixed~\begin{math} \eta > 0 \end{math} the second choice can be made so~that
		\begin{align}
			S(\Sigma \cap B_{5} \cap \{q > \eta \}) &= o(M/L^{2}), \label{eqn:13-39}\\
			\int_{\Sigma \cap B_{5} \cap \{q > \eta \}}
			\lvert \Pi_{C_{0} \mathbf{n}}C_{0} A \rvert^{2} \dd S &= o(M), \label{eqn:13-40}
		\end{align}
		where~\begin{math} S \end{math} denotes area and
		\begin{math} \Pi_{v} = \operatorname{Id} - v \otimes v/\lvert v \rvert^{2} \end{math}
		for~\begin{math} v \ne 0 \end{math}. Moreover on~\begin{math} q > \eta \end{math} there is
		a~smooth matrix function \begin{math} D_{0} = D_{0}(B, \mathbf{n}) \end{math}, with norm and first
		derivatives bounded by~\begin{math} C_{\eta} \end{math}, such~that
		\begin{equation}\label{eqn:13-41}
			\lvert A - HD_{0} \rvert \le C \lvert \Pi_{C_{0} \mathbf{n}}C_{0} A \rvert.
		\end{equation}
	\end{lemma}
	
	\begin{proof}
		For a~pair~\begin{math} (Z, X) \end{math} in~\textbf{\cref{lem:13-7}},
		if~\begin{math} X \in B_{5} \end{math} then~\begin{math} Z \in B_{6} \end{math} and
		\begin{equation*}
			q(X, \mathbf{n}(X)) \le \lvert (\operatorname{Id} - B(Z)) \nu(Z) \rvert + C(1 + L)R^{-\gamma}
			\le \lvert \nu(Z) \otimes \nu(Z) - B(Z) \rvert + o(1).
		\end{equation*}
		Since \begin{math} MR^{-\gamma} = o(M/L^{2}) \end{math}, the first assertion follows
		from~\eqref{eqn:13-22}. We prove the second.
		
		\step{Concentration of horizontal derivatives}
		Write~\begin{math} v = D_{X}U \end{math}, \begin{math} g = \lvert v \rvert \end{math},
		\begin{math} \mathbf{n} = v/g \end{math} for~\begin{math} g > 0 \end{math} in the extension.
		For~each fixed~\begin{math} s > 0 \end{math},
		\begin{equation}\label{eqn:13-42}
			\int_{B_{11/2} \times (0, \infty)}g^{2} \mathbf{1}_{\{q > s\}}
			= o(M \ell/L^{2}).
		\end{equation}
		Here and below we may choose~\begin{math} \mathbf{n} \end{math} arbitrarily
		where~\begin{math} g = 0 \end{math}. Take a~smooth cutoff
		\begin{math} 0 \le \chi \le 1 \end{math} supported in~\begin{math} B_{6} \end{math}
		and equal to one on~\begin{math} B_{11/2} \end{math}.
		For~\begin{math} I_{R} = [\ell^{B_{*}}/R,\ell^{-B_{*}}] \end{math} as above,
		subtract the integral over~\begin{math} I_{R} \end{math} from the full energy
		in~\textbf{\cref{lem:13-5}} with~\begin{math} \psi = \chi \end{math}. Since
		\begin{math} W_{0} \ge 0 \end{math}, by~\textbf{\cref{lem:13-6}} we have
		\begin{align*}
			\frac12 \int_{(0,\infty)\setminus I_{R}}\!\!\int \chi g^{2}
			&\le \frac{2B_{*}\log\ell}{\pi}\int\chi\,\dd\mu + O(\sqrt{\ell}\log\ell)\\
			&\le C\sqrt{\ell}\log\ell = o(M\ell/L^{2}),
		\end{align*}
		since~\begin{math} L \le M^{1/8} \end{math} and~\begin{math} M \le C\sqrt{\ell} \end{math}.
		On the middle interval we use~\begin{math} yg \le C \end{math}
		and~\begin{math} g \le P_{y}*\mu \end{math} to bound the integral of
		\begin{math} yg^{2} \mathbf{1}_{\{q > s\}} \end{math} over~\begin{math} B_{11/2} \end{math} by
		\begin{equation*}
			C \int P_{1}(Z) \int_{X + yZ \in B_{11/2}}
			\mathbf{1}_{\{q(X + yZ, \mathbf{n}(X + yZ, y)) > s\}} \dd \mu(X) \dd Z .
		\end{equation*}
		The contribution from~\begin{math} \lvert Z \rvert > \ell^{4} \end{math} is
		\begin{math} O(\ell^{-7/2}) \end{math} by the translated variation bound. On the remaining
		region \begin{math} X \in B_{6} \end{math}. We apply \textbf{\cref{lem:13-2}} in physical
		coordinates with~\begin{math} T = \ell \end{math}, taking the
		parameter~\begin{math} M \end{math} in that lemma equal to~\begin{math} 30 \end{math},
		\begin{math} k = 0 \end{math} and \begin{math} \Lambda = \sqrt{\ell} \end{math}. We choose the
		exponent~\begin{math} B_{*} \end{math} in the omitted intervals large~enough to cover this
		choice as~well. With~\begin{math} m_{*} = 4(30 + 1) \end{math}, we obtain
		\begin{equation*}
			yv(X + yZ, y) = \frac{2 \nu(X)}{\pi(1 + \lvert \nu(X) \cdot Z \rvert^{2})} + O(\ell^{-m_{*}})
		\end{equation*}
		outside a~set of~\begin{math} \mu \end{math}
		measure~\begin{math} O(\ell^{-30}) \end{math}. Hence
		\begin{math} \lvert \mathbf{n}(X + yZ, y) - \nu(X) \rvert \le C \ell^{8 - m_{*}} \end{math}, while
		\begin{math} L y \ell^{4} = o(1) \end{math}. Applying~\eqref{eqn:13-22} and integrating
		against~\begin{math} dy/y \end{math} gives \eqref{eqn:13-42}. We can choose
		\begin{math} s_{R} \downarrow 0 \end{math} sufficiently slowly that this estimate still holds
		for~\begin{math} s = s_{R} \end{math}.
		
		\step{The stability test}
		Put~\begin{math} Z = C_{0}v \end{math}. Since
		\begin{math} \lVert C_{0} \rVert_{\mathrm{op}} \le 1 \end{math}, for~every compactly supported
		Lipschitz cutoff \begin{math} 0 \le \psi \le 1 \end{math} we have by~\eqref{eqn:13-20}
		\begin{align*}
			\int \psi^{2} \mathcal{C}_{Z} - C/j
			&\le \sum_{i} \mathcal{Q}_{R}(\psi Z_{i})
			= \int \sum_{\alpha} \lvert \partial_{\alpha}(\psi C_{0})v \rvert^{2}\\
			& \quad + \int \psi^{2} \sum_{\alpha} \left[
			\langle C_{0} \partial_{\alpha} v, (\partial_{\alpha} C_{0})v \rangle
			- \langle C_{0} v, (\partial_{\alpha} C_{0}) \partial_{\alpha} v \rangle \right],
			\qquad \mathcal{C}_{Z} = \lvert DZ \rvert^{2} - \lvert D \lvert Z \rvert \rvert^{2} .
		\end{align*}
		For the identity, test the linearized equations for~\begin{math} v \end{math} with
		\begin{math} \psi^{2} C_{0}^{T} C_{0} v \end{math} and expand both products. The two~terms in
		brackets cancel on the component of \begin{math} \partial_{\alpha} v \end{math} parallel
		to~\begin{math} v \end{math}. Their sum is bounded in absolute value by
		\begin{math} C L g \sqrt{\mathcal{C}_{v}} \end{math}.
		
		Take \begin{math} \psi = \chi(X) \lambda(q) \end{math}, where~\begin{math} \chi \end{math}
		equals one on~\begin{math} B_{5} \end{math} and has support
		in~\begin{math} B_{11/2} \end{math}. Let~\begin{math} \lambda \end{math} increase
		from~zero to~one linearly in~\begin{math} \log q \end{math}
		on~\begin{math} [s_{R}, \eta] \end{math} and be constant elsewhere. We may
		assume~\begin{math} 0 < \eta < 1 \end{math}. Then
		\begin{equation*}
			g^{2} q^{2} \lvert D \lambda \rvert^{2}
			\le \frac{C}{\log^{2} (\eta/s_{R})}
			\big(\mathcal{C}_{v} + L^{2}g^{2} \mathbf{1}_{\{q > s_{R}\}} \big).
		\end{equation*}
		To justify these tests, first cut off \begin{math} g \end{math} below
		\begin{math} \epsilon \end{math} and~\begin{math} y \end{math} above a~large height. On
		compact boxes the additional term from \begin{math} \epsilon < g < 2 \epsilon \end{math} is
		bounded by \begin{math} C \int_{\{\epsilon < g < 2 \epsilon \}} \lvert Dv \rvert^{2} \to 0 \end{math}. The
		contribution from large~\begin{math} y \end{math} tends to~zero
		since~\begin{math} g \le C/y \end{math}. On the cylinder
		\begin{math} \mathcal{D} = B_{11/2} \times (0,\infty) \end{math} let
		\begin{equation*}
			E_{R} = \int_{\mathcal{D} \cap \{q > s_{R}\}} g^{2}, \qquad
			A_{R} = \int_{\mathcal{D}} \mathcal{C}_{v}.
		\end{equation*}
		By~\eqref{eqn:13-42}, \begin{math} L \ge 1 \end{math} and the proof
		of~\textbf{\cref{lem:13-7}}, we have
		\begin{math} (1 + L^{2})E_{R} = o(M\ell) \end{math} and
		\begin{math} A_{R} \le CM\ell \end{math}. Since
		\begin{math} \lvert C_{0}v \rvert = gq \end{math} and
		\begin{math} \lambda = 0 \end{math} on~\begin{math} \{q \le s_{R}\} \end{math},
		the product rule yields
		\begin{align*}
			\int \sum_{\beta} \lvert \partial_{\beta}(\psi C_{0})v \rvert^{2}
			&\le C(1 + L^{2})E_{R}
			+ C \int_{\mathcal{D}} g^{2}q^{2} \lvert D\lambda \rvert^{2}\\
			&\le C(1 + L^{2})E_{R}
			+ \frac{C(A_{R} + L^{2}E_{R})}{\log^{2}(\eta/s_{R})}
			= o(M\ell).
		\end{align*}
		By the Cauchy--Schwarz inequality applied to the terms in brackets,
		\begin{equation*}
			\int \psi^{2} \mathcal{C}_{Z}
			\le C/j + o(M\ell) + CL \sqrt{E_{R} A_{R}} = o(M\ell).
		\end{equation*}
		Since
		\begin{math} DZ = C_{0}Dv + (DC_{0})v \end{math} and \begin{math} \Pi_{Z} C_{0} \mathbf{n} = 0 \end{math},
		on~\begin{math} q > \eta \end{math} we have
		\begin{equation*}
			g^{2} \lvert \Pi_{Z} C_{0} D \mathbf{n} \rvert^{2} \le 2 \mathcal{C}_{Z} + C L^{2} g^{2} .
		\end{equation*}
		Coarea and \begin{math} dY = Y \ell \dd \tau \end{math} imply
		\begin{equation*}
			\int_{\mathcal{I} \times J_{*}} \int_{\widetilde{\Sigma} \cap B_{5} \cap \{q > \eta \}}
			Yg \, \lvert \Pi_{Z} C_{0} A \rvert^{2} \dd S \dd c \dd \tau = o(M).
		\end{equation*}
		The lower~bound on~\begin{math} Yg \end{math} after the cuts and the freedom to choose the
		level in~\textbf{\cref{lem:13-7}} yield \eqref{eqn:13-40}.
		
		\step{The missing component}
		Define
		\begin{math} D_{*} = (\Pi_{C_{0} \mathbf{n}}C_{0})^{T}(\Pi_{C_{0} \mathbf{n}}C_{0}) + \mathbf{n} \otimes \mathbf{n} \end{math}.
		On the span of the eigenvectors of~\begin{math} C_{0} \end{math} with eigenvalues
		at~least~\begin{math} 1/2 \end{math} we have \begin{math} \lvert C_{0} v \rvert \ge \lvert v \rvert/2 \end{math}.
		This subspace has dimension at~least~\begin{math} N - 1 \end{math}
		since~\begin{math} B \ge 0 \end{math} and~\begin{math} \tr B \le 1 \end{math}. For the
		estimate on \begin{math} \mathbf{n}^{\perp} \end{math}, take
		\begin{math} v \perp \mathbf{n} \end{math} orthogonal also to a~unit eigenvector
		corresponding to the smallest eigenvalue of~\begin{math} C_{0} \end{math}.
		For~every~\begin{math} s \in \R \end{math},
		\begin{equation*}
			\lvert C_{0}(v - s \mathbf{n}) \rvert \ge \tfrac{1}{2} \lvert \operatorname{proj}_{e_{1}^{\perp}}(v - s \mathbf{n}) \rvert
			\ge \tfrac{1}{2} \lvert v \rvert,
		\end{equation*}
		where~\begin{math} e_{1} \end{math} denotes that eigenvector. Minimize
		over~\begin{math} s \end{math}. Since \begin{math} D_{*} \mathbf{n} = \mathbf{n} \end{math},
		at~most one eigenvalue of~\begin{math} D_{*} \end{math} can be
		smaller~than~\begin{math} 1/4 \end{math}. Set
		\begin{equation*}
			D_{0} = \frac{\operatorname{adj}(D_{*})}
			{\tr \operatorname{adj}(D_{*})}.
		\end{equation*}
		The denominator is bounded below by~\begin{math} 4^{1 - N} \end{math}. In an eigenbasis
		ordered so~that \begin{math} \lambda_{1} \le \cdots \le \lambda_{N} \end{math}, this matrix
		differs from the projection onto the first coordinate by
		at~most~\begin{math} C \lambda_{1} \end{math}. Moreover,
		\begin{equation*}
			\lvert \Pi_{C_{0} \mathbf{n}}C_{0} A \rvert^{2} = \sum_{\alpha, \beta} \lambda_{\alpha} A_{\alpha \beta}^{2}
			\ge \lambda_{1} A_{11}^{2} + \tfrac{1}{4} \sum_{\alpha > 1, \beta}A_{\alpha \beta}^{2} .
		\end{equation*}
		By symmetry of~\begin{math} A \end{math}, if~\begin{math} P_{1} \end{math} is the projection
		onto the first coordinate in this basis, then
		\begin{equation*}
			\lvert A - HP_{1} \rvert \le C \Big(\sum_{\alpha > 1, \beta} A_{\alpha \beta}^{2} \Big)^{1/2},
			\qquad \lvert H \rvert \, \lvert P_{1} - D_{0} \rvert \le C \lambda_{1} \lvert A \rvert.
		\end{equation*}
		Since \begin{math} 0 \le \lambda_{1} \le 1 \end{math}, the last two displays
		imply~\eqref{eqn:13-41}.
	\end{proof}
	
	\subsection{Pairs on a line}\label{subsec:13-12}
	We now derive a contradiction from~\begin{math} M \to \infty \end{math}. Gui, Jin, Liu, Wang,
	Wei and Zhao~\cite{G} introduced the use of many successive intersections for the classical
	Allen--Cahn equation. Following the counting argument of \textbf{Section~\ref{sec:11}}, we
	use a~smooth count between two~points to avoid relabeling when a~line touches the level. We
	fix the parameters in order, first a~small angle
	parameter~\begin{math} \epsilon \end{math}, then a~large number~\begin{math} D \end{math}
	and finally a~large integer~\begin{math} k \end{math}. All estimates of the form
	\begin{math} o(M) \end{math} refer to the limit~\begin{math} R \to \infty \end{math} with
	these parameters fixed. A~subscript on~\begin{math} C \end{math} indicates dependence on
	a~parameter.
	
	\step{Weights and the number of terms}
	Take \begin{math} 0 < \epsilon < 1/20 \end{math}, \begin{math} \alpha = \epsilon^{2}/100 \end{math}
	and apply \textbf{\cref{lem:13-10}} with~\begin{math} \eta = \alpha/2 \end{math}. Write
	\begin{equation*}
		h_{0} = M^{-1/2}, \qquad t_{0} = D \delta, \qquad D \ge 1 .
	\end{equation*}
	Then~\begin{math} Lh_{0} = o(1) \end{math} and~\begin{math} t_{0}/h_{0} = o(1) \end{math}.
	Let~\begin{math} \phi \end{math} be the square of a~smooth function supported
	in~\begin{math} (3/4, 3) \end{math}, with~\begin{math} \phi \ge 0 \end{math} and positive
	on~\begin{math} [1, 2] \end{math}. Take~\begin{math} \xi \end{math} to be the square of
	a~smooth nonincreasing cutoff on~\begin{math} [0, \infty) \end{math} equal to~one
	up~to~\begin{math} 1/2 \end{math} and zero from~\begin{math} 1 \end{math} onwards.
	In~particular, \begin{math} \lvert \phi' \rvert \le C \sqrt{\phi} \end{math} and
	\begin{math} \lvert \xi' \rvert \le C \sqrt{\xi} \end{math}. Let~\begin{math} \zeta \end{math} be the
	square of a~smooth function supported in~\begin{math} (1, 2) \end{math}, normalized
	by~\begin{math} \int \zeta = 1 \end{math}. We keep these three functions fixed.
	
	Multiply the function~\begin{math} \rho \end{math} of~\textbf{\cref{lem:13-7}} by the
	square of a~smooth spatial cutoff supported in~\begin{math} B_{5} \end{math} and equal to~one
	on~\begin{math} B_{4} \end{math}. Then~\begin{math} \sqrt{\rho} \end{math} is smooth with
	support away from the cuts. We have
	\begin{math} \int_{\Sigma} \lvert D_{\Sigma} \sqrt{\rho} \rvert^{2} \le CM \end{math}, and Cauchy--Schwarz
	gives
	\begin{equation}\label{eqn:13-43}
		S(\Sigma \cap B_{4} \cap \{\rho \ne 1\}) + \int_{\Sigma \cap B_{4}} \lvert D_{\Sigma} \rho \rvert \dd S
		\le C M R^{-\gamma'}
	\end{equation}
	for~some \begin{math} \gamma' > 0 \end{math}. In the sums over pairs below, derivatives of
	the weight contribute only at points in~\begin{math} B_{4} \end{math}. Indeed, the first
	point has radius at~most~\begin{math} 3 \end{math} and the span is
	at~most~\begin{math} h_{0} \end{math}.
	
	Fix \begin{math} e \in \mathbb{S}^{N - 1} \end{math} and project
	onto~\begin{math} e^{\perp} \end{math}. At a~point~\begin{math} X \end{math} define
	\begin{equation*}
		a = \lvert \mathbf{n} \cdot e \rvert, \quad
		\lambda(X, e) = \rho(X) \, b(a) \, c(q(X, \mathbf{n})).
	\end{equation*}
	Choose smooth cutoffs \begin{math} b, c \end{math} with values between zero and one
	such~that~\begin{math} b = 0 \end{math} on~\begin{math} [0, \epsilon] \end{math},
	\begin{math} b = 1 \end{math} on \begin{math} [2 \epsilon, \infty) \end{math},
	\begin{math} c = 1 \end{math} on~\begin{math} [0, \alpha] \end{math},
	\begin{math} c = 0 \end{math} on \begin{math} [2 \alpha, \infty) \end{math} and
	\begin{equation*}
		\lvert b' \rvert \le C \sqrt{b}/\epsilon, \qquad \lvert c' \rvert \le C \sqrt{c}/\alpha .
	\end{equation*}
	To obtain these bounds, dilate fixed smooth cutoffs and square them. In~particular,
	\begin{math} c(q) \end{math} is smooth even at~\begin{math} q = 0 \end{math}.
	
	On each line~\begin{math} z + \R e \end{math} list the intersections
	\begin{math} X_{i} = z + s_{i} e \end{math} with the level at which the weights may be nonzero, in
	order of increasing \begin{math} s_{i} \end{math}. Put
	\begin{math} \lambda_{i} = \lambda(X_{i}, e) \end{math}. Points of zero weight may be kept or
	omitted. Near any given line only finitely many charts are needed. Indeed, the part of the
	closed support of~\begin{math} \rho \end{math} where~\begin{math} a \ge \epsilon \end{math}
	is compact, and the projection is locally invertible there. In a sufficiently small base
	neighborhood all contributions come from the finitely many graphs passing through this
	compact~set over the central base point. Embeddedness preserves their order. Extending the
	weights by~zero thus gives smooth sums even as intersections of zero weight appear or
	disappear. We denote differentiation on these graphs by~\begin{math} D_{z} \end{math}.
	
	For~\begin{math} i < j \end{math} define
	\begin{equation*}
		t = t_{ij} = s_{j} - s_{i}, \quad T = t + t_{0}, \quad
		m_{ij} = \sum_{i < l < j} \lambda_{l}, \qquad
		w_{ij} = \frac{\lambda_{i} \lambda_{j}}{k} \zeta(m_{ij}/k).
	\end{equation*}
	We use only \begin{math} t < h_{0} \end{math}. We write~\begin{math} i \sim j \end{math}
	when~\begin{math} i < j \end{math}, \begin{math} t_{ij} \le h_{0} \end{math}
	and~\begin{math} m_{ij} \le 2k \end{math}. At a~fixed~\begin{math} z \end{math},
	\begin{equation}\label{eqn:13-44}
		\sum_{j:i \sim j} \lambda_{j} \le 2k + 1, \qquad
		\sum_{i:i \sim j} \lambda_{i} \le 2k + 1, \qquad
		\sum_{i < l < j, \ i \sim j} \lambda_{i} \lambda_{j} \le (2k + 1)^{2} .
	\end{equation}
	In the third sum we fix~\begin{math} l \end{math}. Starting from~\begin{math} l \end{math}
	and moving in~either direction, the intervening weights sum to
	at~most~\begin{math} 2k \end{math} up~to the last included point, whose weight is at~most
	one. The first two bounds therefore give the third. In~particular,
	\begin{math} \sum_{j > i}w_{ij} \le C \lambda_{i} \end{math}, with the analogous bound at the
	second endpoint, even without the distance restriction. When integrating
	in~\begin{math} dz \end{math} and summing over points we
	use~\begin{math} dz = a_{i} \dd S_{i} \end{math}.
	
	\step{Geometry of the graphs}
	Let \begin{math} p_{i} = \sgn (\mathbf{n}_{i} \cdot e) \mathbf{n}_{i} \end{math},
	\begin{math} a_{i} = p_{i} \cdot e \end{math}, and
	\begin{math} P_{e} = \operatorname{Id} - e \otimes e \end{math}. Define
	\begin{math} Q = P_{e}(p_{i} - p_{j}) \end{math} and \begin{math} K_{ij} = 1 - p_{i} \cdot p_{j} \end{math}.
	Then
	\begin{align}
		D_{z}s_{i} &= -P_{e} p_{i}/a_{i}, \quad D_{z} t = p_{i}/a_{i} - p_{j}/a_{j}, \nonumber\\
		Q \cdot D_{z} t &= K_{ij}(1/a_{i} + 1/a_{j}), \qquad
		\lvert Q \rvert^{2} \le 2K_{ij}, \qquad
		\Div_{z} Q = \sigma_{i} H_{i} - \sigma_{j} H_{j},
		\label{eqn:13-45}
	\end{align}
	where \begin{math} \sigma_{i} = \sgn (\mathbf{n}_{i} \cdot e) \end{math}. To see the last identity,
	extend the unit~normal on each~graph independently of the vertical variable. Its length is
	constant, so its divergence equals its tangential divergence.
	
	All points of positive weight on the segment, including its endpoints, have nearly equal
	upward normals. Indeed, for~\begin{math} \lvert \mathbf{n} \rvert = 1 \end{math}
	and~\begin{math} q \le 2 \alpha \end{math} write~\begin{math} B \end{math} in a~basis whose
	first vector is~\begin{math} \mathbf{n} \end{math}. The first column differs from the first
	coordinate vector by at~most~\begin{math} 2 \alpha \end{math}. The remaining principal block
	is nonnegative with trace at~most~\begin{math} 2 \alpha \end{math}. It follows that
	\begin{math} \lvert B - \mathbf{n} \otimes \mathbf{n} \rvert \le 4 \alpha \end{math}.
	Since~\begin{math} Lh_{0} = o(1) \end{math}, the normal projections at any two contributing
	points differ by at~most~\begin{math} 8 \alpha + o(1) \end{math}. After aligning the normals,
	the signs that give positive vertical components must agree since
	\begin{math} a_{l} \ge \epsilon \end{math}. In~particular,
	\begin{equation}\label{eqn:13-46}
		\lvert p_{i} - p_{l} \rvert \le C \alpha, \qquad \tfrac{1}{2}a_{i} \le a_{l} \le 2a_{i} .
	\end{equation}
	For a~horizontal vector~\begin{math} v \end{math} write
	\begin{math} T_{l} v = v - (p_{l} \cdot v)e/a_{l} \end{math} for its lift. Then
	\begin{equation*}
		\lvert T_{l} Q \rvert \le C \sqrt{K_{ij}} .
	\end{equation*}
	Indeed \begin{math} \lvert p_{l} \cdot Q \rvert \le C \alpha \lvert p_{i} - p_{j} \rvert + a_{l} \lvert a_{i} - a_{j} \rvert \end{math}, by writing
	\begin{math} p_{l} \cdot (p_{i} - p_{j}) =
		(p_{l} - (p_{i} + p_{j})/2) \cdot (p_{i} - p_{j}) \end{math}. By continuity these bounds hold also on the
	supports of the derivatives. We evaluate factors involving a differentiated weight only on
	its closed support.
	
	\step{An integral identity}
	Write~\begin{math} r_{i} = \lvert X_{i} \rvert \end{math}, \begin{math} \phi_{i} = \phi(r_{i}) \end{math} and
	\begin{math} \xi_{ij} = \xi(t/h_{0}) \end{math}. We integrate in~\begin{math} z \end{math} and
	average over the unit~sphere with respect to the probability
	measure~\begin{math} de \end{math}. We use~\begin{math} \int \sum \end{math} for the
	indicated sum followed by these two integrations. Set
	\begin{equation*}
		V = \int \sum_{i < j} \phi_{i} \xi_{ij}w_{ij}
		\frac{K_{ij}(1/a_{i} + 1/a_{j})}{T^{2}}.
	\end{equation*}
	Integrate the divergence of \begin{math} Q \phi_{i} \xi_{ij}w_{ij}/T \end{math} over the base.
	Applying~\eqref{eqn:13-45} gives
	\begin{align}
		V &\le I_{H} + I_{\lambda} + I_{r}, \label{eqn:13-47}\\
		I_{H} &= \int \sum_{i < j} \frac{\phi_{i} \xi_{ij}w_{ij}}{T}
		(\sigma_{i} H_{i} - \sigma_{j} H_{j}), \nonumber\\
		I_{\lambda} &= \int \sum_{i < j} \frac{\phi_{i} \xi_{ij}}{T}
		Q \cdot D_{z} w_{ij}, \qquad
		I_{r} = \int \sum_{i < j} \frac{\phi'_{i} \xi_{ij}w_{ij}}{T}
		Q \cdot D_{z} r_{i} .\nonumber
	\end{align}
	We have dropped the term containing~\begin{math} \xi' \end{math}, which is nonpositive
	by~\eqref{eqn:13-45}. The sums are smooth and compactly supported in the base, as shown
	above, so the integration requires no uniform bound on the number of terms.
	
	\subsection{Derivatives of the weights}\label{subsec:13-13}
	In this subsection we prove
	\begin{equation}\label{eqn:13-48}
		\lvert I_{H} \rvert+ \lvert I_{\lambda} \rvert \le C \sqrt{\epsilon M V} +
		\frac{C_{\epsilon} M}{D} + o(1)(M + V).
	\end{equation}
	The constants \begin{math} C \end{math} and~\begin{math} C_{\epsilon} \end{math} are
	independent of~\begin{math} D, k \end{math}, which will allow us to use many intersections.
	
	\step{Estimates for the coefficients}
	Write \begin{math} F_{ij} = \phi_{i} \xi_{ij} Q/T \end{math} and
	\begin{math} w_{ij, l} = \partial w_{ij}/\partial \lambda_{l} \end{math}, with positions fixed.
	On a~graph define the horizontal vector and the scalar
	\begin{equation*}
		U_{l} = \sum_{i \le l \le j, \ i < j}w_{ij, l}F_{ij}, \qquad
		J_{l} = \sigma_{l} a_{l}
		\left(\sum_{j > l} \frac{\phi_{l} \xi_{lj}w_{lj}}{T_{lj}}
		-\sum_{i < l} \frac{\phi_{i} \xi_{il}w_{il}}{T_{il}} \right),
		\qquad T_{ij} = t_{ij} + t_{0}.
	\end{equation*}
	We need \begin{math} U_{l} \end{math} only on the closed support of the weight
	of~\begin{math} l \end{math}. By projection and the chain rule
	\begin{equation*}
		I_{H} = \int_{\mathbb{S}^{N - 1}} \int_{\Sigma} H J_{l} \dd S_{l} \dd e, \qquad
		I_{\lambda} = \int \sum_{l} U_{l} \cdot D_{z} \lambda_{l} .
	\end{equation*}
	In surface integrals \begin{math} l \end{math} is the index of the point of integration on
	its line. The terms of~\begin{math} U_{l} \end{math} involve the following derivatives
	of~\begin{math} w_{ij} \end{math}
	\begin{equation*}
		w_{ij, i} = \lambda_{j} \zeta/k, \qquad w_{ij, j} = \lambda_{i} \zeta/k, \qquad
		w_{ij, l} = \lambda_{i} \lambda_{j} \zeta'/k^{2} \quad (i < l < j),
	\end{equation*}
	where the cutoff and its derivative are evaluated at~\begin{math} m_{ij}/k \end{math}.
	Hence \eqref{eqn:13-44} gives
	\begin{equation}\label{eqn:13-49}
		\lvert J_{l} \rvert+ \lvert U_{l} \rvert \le C/t_{0} .
	\end{equation}
	At each~point of the base we also have
	\begin{equation}\label{eqn:13-50}
		\sum_{l} \lambda_{l} \lvert U_{l} \rvert^{2} \le C \sum_{i < j}
		\phi_{i} \xi_{ij}w_{ij} \frac{\lvert Q \rvert^{2}}{T^{2}}.
	\end{equation}
	For~\begin{math} i = l \end{math} use Cauchy--Schwarz with weights
	\begin{math} \lambda_{j}/k \end{math} and the bound
	\begin{math} \zeta^{2} \le C \zeta \end{math}. The weights have bounded sum. The~same argument
	applies when~\begin{math} j = l \end{math}. For an interior mark use instead the weights
	\begin{math} \lambda_{i} \lambda_{j}/k^{2} \end{math}, whose sum is again bounded, and the
	estimate \begin{math} \lvert \zeta' \rvert^{2} \le C \zeta \end{math}. Summing with
	weight~\begin{math} \lambda_{l} \end{math} and using
	\begin{math} \sum_{i < l < j} \lambda_{l} \le 2k \end{math} on the support gives \eqref{eqn:13-50}.
	We may insert \begin{math} 1/a_{l} \end{math} on the left at the cost of a~factor
	\begin{math} C(1/a_{i} + 1/a_{j}) \end{math} on the right, by~\eqref{eqn:13-46}. In~particular,
	\begin{equation}\label{eqn:13-51}
		\int \sum_{l} \frac{\lambda_{l}}{a_{l}} \lvert U_{l} \rvert^{2} \le C V .
	\end{equation}
	The estimate remains valid if in each summand of~\begin{math} U_{l} \end{math} we replace
	\begin{math} Q \end{math} by~\begin{math} T_{l} Q \end{math} or by its norm and take absolute
	values of the weight derivatives. Indeed, use
	\begin{math} \lvert T_{l} Q \rvert \le C \sqrt{K_{ij}} \end{math} in the proof,
	with~\begin{math} K_{ij} \end{math} in place of~\begin{math} \lvert Q \rvert^{2} \end{math} on the right.
	
	\step{Variation of the coefficient functions}
	Define on the participating part of each~graph
	\begin{equation*}
		G_{l} = 1 + \lvert A_{l} \rvert+ \lvert D_{\Sigma} \sqrt{\rho_{l}} \rvert+
		L \mathbf{1}_{\{q_{l} \ge \alpha \}} .
	\end{equation*}
	We may choose the square root of the cutoff to be smooth. By \eqref{eqn:13-39} and the
	choice of level,
	\begin{equation}\label{eqn:13-52}
		\int \sum_{l} G_{l}^{2} \le C M, \qquad
		\lvert D_{z} \lambda_{l} \rvert \le C_{\epsilon} \sqrt{\lambda_{l}} \, G_{l} .
	\end{equation}
	Indeed, \begin{math} \lvert D_{z} X_{l} \rvert \le C/\epsilon \end{math}, and on the support
	of~\begin{math} c' \end{math} we have \begin{math} \lvert D_{\Sigma} q_{l} \rvert \le L + \lvert A_{l} \rvert \end{math}.
	Throughout this subsection we omit points outside the closed support when summing
	unweighted quantities. We shall need the estimate
	\begin{equation}\label{eqn:13-53}
		\int \sum_{l} \left(\lvert D_{z} J_{l} \rvert^{2} + \lambda_{l} \lvert D_{z} U_{l} \rvert^{2} \right)
		\le \frac{C_{\epsilon, k}}{\delta^{2}}(M + V).
	\end{equation}
	
	To account for the possibly large number of roots, for~each~\begin{math} l \end{math}
	let~\begin{math} \mathcal{N}_{l} \end{math} consist of~\begin{math} l \end{math} and the
	indices on either~side at distance at~most~\begin{math} 2h_{0} \end{math} for which the
	intervening weight is at~most~\begin{math} 2k + 2 \end{math}. This relation is symmetric and
	\begin{math} \sum_{p \in \mathcal{N}_{l}} \lambda_{p} \le Ck \end{math}. All marked indices in
	a~term differentiated at~\begin{math} l \end{math} belong
	to~\begin{math} \mathcal{N}_{l} \end{math}. Thus
	\begin{equation*}
		\left(\sum_{p \in \mathcal{N}_{l}} \sqrt{\lambda_{p}}G_{p} \right)^{2}
		\le Ck \sum_{p \in \mathcal{N}_{l}} G_{p}^{2}, \qquad
		\sum_{l} \lambda_{l} \sum_{p \in \mathcal{N}_{l}}G_{p}^{2} \le Ck \sum_{p} G_{p}^{2} .
	\end{equation*}
	Differentiating \begin{math} Q, \phi_{i} \end{math}, the weights or their first derivatives
	with respect to the~\begin{math} \lambda \end{math} variables
	in~\begin{math} U_{l} \end{math} contributes at~most
	\begin{equation*}
		\frac{C_{\epsilon, k}}{t_{0}}
		\left(1 + G_{l} + \sum_{p \in \mathcal{N}_{l}} \sqrt{\lambda_{p}}G_{p} \right).
	\end{equation*}
	For~instance, differentiating an endpoint weight~\begin{math} \lambda_{i} \end{math} gives
	a~term bounded by \begin{math} C_{\epsilon} \sqrt{\lambda_{i}}G_{i} \end{math}, and the weights at
	the opposite endpoints sum to at~most~\begin{math} Ck \end{math}. The derivative
	of~\begin{math} \zeta' \end{math} contributes at~most
	\begin{math} C_{\epsilon} k^{-1} \sum_{i < p < j} \sqrt{\lambda_{p}}G_{p} \end{math}. Derivatives
	of~\begin{math} Q \end{math} are bounded by \begin{math} C_{\epsilon}(\lvert A_{i} \rvert+ \lvert A_{j} \rvert) \end{math}
	and carry the endpoint weights except at~\begin{math} l \end{math} itself. The analogous
	estimates for~\begin{math} J_{l} \end{math} contain an additional factor
	\begin{math} \sqrt{\lambda_{l}} \end{math} because \begin{math} J_{l} \end{math} contains
	\begin{math} \lambda_{l} \end{math}. Differentiating \begin{math} 1/T \end{math}
	or~\begin{math} \xi_{ij} \end{math} in~\begin{math} J_{l} \end{math} gives a contribution
	bounded by \begin{math} C_{\epsilon} \sqrt{\lambda_{l}}/t_{0} \end{math} times
	\begin{equation*}
		\sum_{p: \, l \sim p\ {\mathrm{or}}\ p \sim l}
		\frac{\lambda_{p}}{k} \sqrt{\zeta(m/k) \phi_{i} \xi_{ij}} \,
		\frac{\sqrt{K_{ij}}}{T},
	\end{equation*}
	where~\begin{math} i, j \end{math} are~\begin{math} l, p \end{math} in increasing order
	and~\begin{math} m = m_{ij} \end{math}. This follows from
	\begin{math} \lvert D_{z} t \rvert \le C_{\epsilon} \sqrt{K_{ij}} \end{math},
	\begin{math} \lvert \xi' \rvert \le C \sqrt{\xi} \end{math} and \begin{math} 1/h_{0} \le 1/t_{0} \end{math}
	for large~\begin{math} R \end{math}. The integral of the square of this sum alone with
	weight~\begin{math} \lambda_{l} \end{math} is at~most~\begin{math} C_{\epsilon} V \end{math}
	by~\eqref{eqn:13-44} and Cauchy--Schwarz. Finally, differentiating these two factors
	in~\begin{math} U_{l} \end{math} contributes at~most \begin{math} C_{\epsilon}/t_{0} \end{math}
	times
	\begin{equation*}
		\sum_{i \le l \le j, \ i < j}
		\lvert w_{ij, l} \rvert \sqrt{\phi_{i} \xi_{ij}} \, \frac{\sqrt{K_{ij}}}{T}.
	\end{equation*}
	Applying the argument of~\eqref{eqn:13-50} with these square roots bounds the integral of
	the square with weight~\begin{math} \lambda_{l} \end{math} by~\begin{math} CV \end{math}.
	This proves \eqref{eqn:13-53}. All estimates may first be made on local graphs. A~factor
	involving \begin{math} l \end{math} defined only on these graphs is extended by~zero after
	multiplication by a~smooth weight supported in the charts.
	
	On a~graph the surface derivative is bounded by the derivative in the base variables. Since
	\begin{math} a_{l} \ge \epsilon \end{math}, it follows from \eqref{eqn:13-53} that
	\begin{equation*}
		\int_{\mathbb{S}^{N - 1}} \int_{\Sigma} \lvert D_{\Sigma} J_{l} \rvert \dd S_{l} \dd e
		\le C_{\epsilon, k} \delta^{-1} \sqrt{M(M + V)} .
	\end{equation*}
	We apply~\textbf{\cref{lem:13-9}} to~\begin{math} J_{l} \end{math} separately in each
	direction and integrate in~\begin{math} e \end{math}. By~\eqref{eqn:13-49} and
	\begin{math} t_{0} = D \delta \end{math}, we have
	\begin{equation}\label{eqn:13-54}
		\begin{aligned}
			\lvert I_{H} \rvert
			&\le CM \delta/t_{0}
			+ C_{\epsilon,k} \delta (1 + \lvert \log \delta \rvert) \sqrt{M(M + V)}\\
			&\le CM/D + o(1)(M + V).
		\end{aligned}
	\end{equation}
	
	\step{The three derivatives in the count}
	In expanding \begin{math} D_{z} \lambda_{l} \end{math} we differentiate each of the three
	factors \begin{math} \rho_{l}, b(a_{l}), c(q_{l}) \end{math} in~turn. The term
	containing~\begin{math} D \rho_{l} \end{math} contributes at~most
	\begin{math} C_{\epsilon} t_{0}^{-1} M R^{-\gamma'} = o(M) \end{math} by \eqref{eqn:13-49}
	and~\eqref{eqn:13-43}.
	
	For the term involving \begin{math} b' \end{math} we use the estimate
	for~\begin{math} T_{l} Q \end{math}. The derivative of~\begin{math} a_{l} \end{math} along the
	lift~\begin{math} T_{l} Q \end{math} has absolute value at~most
	\begin{math} \lvert A_{l} \rvert \, \lvert T_{l} Q \rvert \end{math}. By~\eqref{eqn:13-51} and Cauchy--Schwarz, the
	contribution is bounded in absolute value by
	\begin{equation*}
		C \sqrt{V}
		\left(\int \sum_{l} \mathbf{1}_{\{\epsilon \le a_{l} \le 2 \epsilon \}}
		\frac{a_{l}}{\epsilon^{2}} \lvert A_{l} \rvert^{2} \right)^{1/2}
		\le C \sqrt{\epsilon M V}.
	\end{equation*}
	Indeed, \begin{math} dz = a_{l} \dd S_{l} \end{math} supplies a~second
	factor~\begin{math} a_{l} \end{math}. For fixed~\begin{math} \mathbf{n}_{l} \end{math} the band
	of directions in the integral has probability at~most~\begin{math} C \epsilon \end{math}.
	Thus the constant is independent of the number of terms in the count.
	
	For the derivative of~\begin{math} c \end{math}, write
	\begin{math} u_{l} = C_{0} \mathbf{n}_{l}/q_{l} \end{math} on
	\begin{math} \alpha \le q_{l} \le 2 \alpha \end{math}. For~\begin{math} v \end{math} tangent to
	the surface,
	\begin{equation*}
		D_{v} q_{l} = u_{l} \cdot (D_{v} C_{0}) \mathbf{n}_{l} + u_{l} \cdot C_{0} A_{l} v .
	\end{equation*}
	In the second~term write \begin{math} A_{l} = H_{l} D_{0, l} + E_{l} \end{math} as~in
	\eqref{eqn:13-41}. The first~term and the term involving \begin{math} E_{l} \end{math}
	together contribute at~most
	\begin{equation*}
		C_{\epsilon} \sqrt{V}
		\left(\int_{\Sigma \cap B_{5} \cap \{q > \alpha/2\}}
		(L^{2} + \lvert E \rvert^{2}) \dd S \right)^{1/2}
		= o(1) \sqrt{M V}
	\end{equation*}
	by~\eqref{eqn:13-51}, \eqref{eqn:13-39} and~\eqref{eqn:13-40}. The remaining integral is
	\begin{math} \int de \int_{\Sigma} H_{l} W_{l} \dd S_{l} \end{math}, where
	\begin{equation*}
		W_{l} = a_{l} \rho_{l} b(a_{l})c'(q_{l}) \, u_{l} \cdot C_{0} D_{0, l} T_{l} U_{l} .
	\end{equation*}
	The coefficient of~\begin{math} U_{l} \end{math} in this linear expression has norm at~most
	\begin{math} C_{\epsilon} \sqrt{\lambda_{l}} \end{math} and derivative
	in~\begin{math} z \end{math} bounded by \begin{math} C_{\epsilon} G_{l} \end{math}. Indeed, all
	matrix functions have bounded first derivatives on the support
	of~\begin{math} c' \end{math}, and the derivatives involving \begin{math} B \end{math} are
	bounded there by~\begin{math} L \end{math}. It follows that
	\begin{equation*}
		\lVert W_{l} \rVert_{\infty} \le C_{\epsilon}/t_{0}, \qquad
		\int \sum_{l} \lvert D_{z} W_{l} \rvert^{2}
		\le C_{\epsilon} \int \sum_{l}(G_{l}^{2}/t_{0}^{2} + \lambda_{l} \lvert D_{z} U_{l} \rvert^{2})
		\le C_{\epsilon, k} \delta^{-2}(M + V).
	\end{equation*}
	Applying~\textbf{\cref{lem:13-9}} as for~\begin{math} J_{l} \end{math} gives a~bound of
	\begin{math} C_{\epsilon} M/D + o(1)(M + V) \end{math}. Combining the three estimates with
	\eqref{eqn:13-54} proves \eqref{eqn:13-48}.
	
	\subsection{The radial term and the growth estimate}\label{subsec:13-14}
	\step{Short and long segments}
	Fix~\begin{math} A_{0} \ge 1 \end{math} and set~\begin{math} s = A_{0} \delta \end{math}. We claim
	that
	\begin{equation}\label{eqn:13-55}
		\int \sum_{\substack{i < j, \ t_{ij} < s\\ 3/4 < r_{i} < 3}}w_{ij}
		\le C_{\epsilon} M \left(\frac{1 + A_{0}^{2}}{k}\right)^{1/(d+1)}
	\end{equation}
	for~all sufficiently large~\begin{math} R \end{math}. We argue one direction at a~time.
	Tile the space by cubes of side \begin{math} s \end{math} with one axis parallel
	to~\begin{math} e \end{math}, keeping only those that meet
	\begin{math} 3/4 < \lvert X \rvert < 3 \end{math}. For~each such cube \begin{math} Q' \end{math}, denote
	its concentric \begin{math} j \end{math}-fold enlargement by~\begin{math} jQ' \end{math}
	and put \begin{math} m_{Q'} = S(\Sigma \cap 6Q') \end{math}. The overlap bounds depend only on
	the dimension. We claim that
	\begin{equation*}
		\sum_{Q'}m_{Q'} \le CM, \qquad
		\sum_{Q'}m_{Q'}^{2} \le CM s^{d}(1 + A_{0}^{2}).
	\end{equation*}
	The pairing bounds~\begin{math} m_{Q'} \end{math} by~\begin{math} \mu(7Q')/2 \end{math}
	plus the unpaired area in the cube. For \begin{math} v = \int_{7Q'}Du \dd X \end{math},
	integration over the faces gives~\begin{math} \lvert v \rvert \le Cs^{d} \end{math}. Hence
	\begin{equation*}
		\mu(7Q')^{2} \le Cs^{d} \mu(7Q') +
		C s^{d + 2} \iint_{(7Q')^{2}}
		K(X - X')(1 - \nu(X) \cdot \nu(X')) \dd \mu(X)d \mu(X').
	\end{equation*}
	To see this, subtract \begin{math} \lvert v \rvert^{2} \end{math} and use
	\begin{math} \lvert v \rvert \le \mu(7Q') \end{math}. Summing over the cubes and
	applying~\textbf{\cref{lem:13-6}} gives the desired bounds, since the squares of the
	unpaired areas sum to \begin{math} O(M^{2} R^{-2 \gamma}) = o(Ms^{d}) \end{math}.
	
	Choose a~smooth cutoff \begin{math} 0 \le \chi_{Q'} \le 1 \end{math} equal to~one
	on~\begin{math} 3Q' \end{math} and supported in~\begin{math} 5Q' \end{math}, with
	derivative bounded by~\begin{math} C/s \end{math}. Set
	\begin{math} f_{Q'}(z) = \sum_{l} \lambda_{l} \chi_{Q'}(X_{l}) \end{math}.
	If~\begin{math} X_{i} \in Q' \end{math}, \begin{math} t_{ij} < s \end{math}
	and~\begin{math} w_{ij} > 0 \end{math}, then \begin{math} f_{Q'}(z) \ge k \end{math}.
	By~\eqref{eqn:13-44} the contribution from the cube is at~most
	\begin{math} C \int_{\{f_{Q'} \ge k\}} f_{Q'} \dd z \end{math}. We have
	\begin{equation*}
		\int f_{Q'} \le m_{Q'}, \qquad
		\sum_{Q'} \int \lvert D_{z} f_{Q'} \rvert \le C_{\epsilon} M/s .
	\end{equation*}
	Indeed, write~\begin{math} T_{Q'} = \int\lvert D_z f_{Q'}\rvert\dd z \end{math}.
	For each fixed direction, by~\eqref{eqn:13-39} and~\eqref{eqn:13-52},
	\begin{align*}
		\int \sum_l G_l^2\dd z
		&\le C \int_{\Sigma\cap B_5}
		\big(1+\lvert A\rvert^2+\lvert D_\Sigma\sqrt{\rho}\rvert^2+
		L^2\mathbf 1_{\{q>\alpha/2\}}\big)\dd S \le CM,\\
		\sum_{Q'}T_{Q'} &\le C_\epsilon\int\sum_l
		\big(\sqrt{\lambda_l}G_l+s^{-1}\lambda_l\big)\dd z
		\le C_\epsilon M/s .
	\end{align*}
	Here we used bounded overlap, \begin{math} \lvert D_z X_l\rvert \le C/\epsilon \end{math} and
	the Cauchy--Schwarz inequality. By H\"older's inequality and the Sobolev
	inequality on~\begin{math} e^\perp \end{math}, we have
	\begin{equation*}
		\int_{\{f_{Q'}\ge k\}} f_{Q'}
		\le (m_{Q'}/k)^{1/d}\lVert f_{Q'}\rVert_{d/(d-1)}
		\le C(m_{Q'}/k)^{1/d}T_{Q'} .
	\end{equation*}
	The same integral is at most~\begin{math} m_{Q'} \end{math}. Raising the two bounds to
	the powers~\begin{math} d/(d+1) \end{math} and~\begin{math} 1/(d+1) \end{math}, respectively, we obtain
	\begin{align*}
		\sum_{Q'}\int_{\{f_{Q'}\ge k\}} f_{Q'}
		&\le C k^{-1/(d+1)}
		\sum_{Q'} (m_{Q'}^2)^{1/(d+1)} T_{Q'}^{d/(d+1)}\\
		&\le C k^{-1/(d+1)}
		\left(\sum_{Q'} m_{Q'}^2\right)^{1/(d+1)}
		\left(\sum_{Q'}T_{Q'}\right)^{d/(d+1)}\\
		&\le C_\epsilon M \left(\frac{1+A_0^2}{k}\right)^{1/(d+1)} .
	\end{align*}
	Integration in~\begin{math} e \end{math} proves~\eqref{eqn:13-55}.
	
	We now count segments of all lengths. For~each initial~point, the numbers
	\begin{math} m_{ij}/k \end{math} are the successive left endpoints of intervals of
	lengths~\begin{math} \lambda_{j}/k \end{math}. It follows that
	\begin{equation*}
		\left\lvert \sum_{j > i} w_{ij} \xi_{ij} - \lambda_{i} \right\rvert
		\le C \lambda_{i}/k
	\end{equation*}
	provided the subsequent points at distance less~than~\begin{math} h_{0}/2 \end{math} have
	total weight at~least~\begin{math} 2k + 1 \end{math}. Indeed, the Riemann sum for
	\begin{math} \int_{1}^{2} \zeta = 1 \end{math} has mesh at~most~\begin{math} 1/k \end{math}, and
	terms outside the support of~\begin{math} \zeta \end{math} vanish. At each remaining
	initial~point the error is at~most~\begin{math} C \lambda_{i} \end{math}. Partition the
	vertical interval~\begin{math} [-3, 3] \end{math} into at~most~\begin{math} C/h_{0} \end{math}
	intervals of length at~most~\begin{math} h_{0}/3 \end{math}. In each interval the remaining
	initial points have total weight at~most~\begin{math} 2k + 2 \end{math}, since all subsequent
	points in that interval lie within distance~\begin{math} h_{0}/2 \end{math}. Integrating
	over~\begin{math} \lvert z \rvert \le 3 \end{math} gives
	\begin{equation}\label{eqn:13-56}
		\int \sum_{3/4 < r_{i} < 3}
		\left\lvert \sum_{j > i}w_{ij} \xi_{ij} - \lambda_{i} \right\rvert
		\le CM/k + C k/h_{0} = CM/k + o(M).
	\end{equation}
	
	\step{Sign of the radial term}
	At~\begin{math} X_{j} = X_{i} + te \end{math} the identity
	\begin{math} T_{i} Q = p_{i} - p_{j} - (K_{ij}/a_{i})e \end{math} gives
	\begin{equation*}
		Q \cdot D_{z} r_{i} = \frac{1}{r_{i}}
		\left[p_{i} \cdot X_{i} - p_{j} \cdot X_{j} + a_{j} t
		- \frac{K_{ij}}{a_{i}} e \cdot X_{i} \right].
	\end{equation*}
	The two~terms \begin{math} p_{i} \cdot X_{i}, p_{j} \cdot X_{j} \end{math} contribute at~most
	\begin{math} CM \delta/t_{0} = CM/D \end{math} in absolute value, by~\eqref{eqn:13-44}, the
	Cauchy--Schwarz inequality and the radial estimate in~\textbf{\cref{lem:13-7}}. The
	last~term contributes at~most
	\begin{equation*}
		C \sqrt{V} \left(\int \sum_{i < j}w_{ij} \xi_{ij} K_{ij}/a_{i} \right)^{1/2}
		\le C \alpha \sqrt{MV}
	\end{equation*}
	by \begin{math} \lvert \phi' \rvert \le C \sqrt{\phi} \end{math}, \eqref{eqn:13-46}
	and~\begin{math} dz = a_{i} \dd S_{i} \end{math}. Thus, with
	\begin{math} F(r) = \phi'(r)/r \end{math}, we obtain
	\begin{equation*}
		I_{r} \le CM/D + C \alpha \sqrt{MV}
		+ \int \sum_{i < j} F(r_{i})a_{j} \xi_{ij}w_{ij} \frac{t}{T}.
	\end{equation*}
	Here we extend~\begin{math} F \end{math} by~zero at~\begin{math} r = 0 \end{math}.
	Replacing~\begin{math} a_{j} \end{math} by~\begin{math} a_{i} \end{math} introduces an error of
	at~most~\begin{math} C \alpha M \end{math}. When \begin{math} t \ge D^{2} \delta \end{math} we
	have~\begin{math} 1 - t/T \le 1/D \end{math}. When~\begin{math} t < D^{2} \delta \end{math} we
	apply~\eqref{eqn:13-55} with~\begin{math} A_{0} = D^{2} \end{math}. By~\eqref{eqn:13-56}, up~to
	these errors and an additional error of~\begin{math} CM/k + o(M) \end{math}, the last
	integral equals
	\begin{equation*}
		\int_{\mathbb{S}^{N - 1}} \int_{\Sigma} F(\lvert X \rvert) \, a^{2} \lambda(X, e) \dd S \dd e .
	\end{equation*}
	Since \begin{math} \int_{\mathbb{S}^{N - 1}} \lvert \mathbf{n} \cdot e \rvert^{2} \dd e = 1/N \end{math} for the
	uniform probability measure, this expression equals
	\begin{equation*}
		\frac{1}{N} \int_{\Sigma} F(\lvert X \rvert) \dd S + O(\epsilon^{3} M) + o(M).
	\end{equation*}
	Indeed, the excluded angular band has probability \begin{math} O(\epsilon) \end{math}, and
	\begin{math} a^{2} \le 4 \epsilon^{2} \end{math} on this band. For the factors
	\begin{math} \rho \end{math} and~\begin{math} c \end{math} we use \eqref{eqn:13-43}
	and~\eqref{eqn:13-39}.
	
	We apply the tangential divergence formula to~\begin{math} Y(X) = f(r)X \end{math},
	where~\begin{math} r = \lvert X \rvert \end{math} and \begin{math} f(r) = \phi(r)/r^{2} \end{math}. The
	radial estimate, the bound on the area of the cuts and
	\begin{math} \int_{\Sigma \cap B_{4}}H^{2} \dd S \le CM \end{math} give
	\begin{align*}
		\int_{\Sigma} \left(\frac{\phi'(r)}{r} + (d - 2) \frac{\phi(r)}{r^{2}} \right)dS
		&= \int_{\Sigma}(d f(r) + r f'(r)) \dd S\\
		&= \int_{\Sigma} \left(H f(r)X \cdot \mathbf{n} +
		\frac{f'(r)}{r}(X \cdot \mathbf{n})^{2} \right)dS + O(MR^{-\gamma})\\
		&= O(M \delta).
	\end{align*}
	Since~\begin{math} d = N - 1 > 2 \end{math}, \begin{math} \min_{[1, 2]} \phi > 0 \end{math} and the
	area on this annulus is at~least~\begin{math} cM \end{math}, we obtain
	\begin{equation*}
		\frac{1}{N} \int_{\Sigma} F(r) \dd S \le -c_{0} M
	\end{equation*}
	with~\begin{math} c_{0} > 0 \end{math} independent of~\begin{math} \epsilon, D, k \end{math}
	for~all sufficiently large~\begin{math} R \end{math}. The selection fixes the constants in
	this negative term before we choose the three parameters. In~particular, discarding half
	the parameter rectangle in~\textbf{\cref{lem:13-7}} leaves these constants unchanged.
	
	\step{Conclusion}
	By~\eqref{eqn:13-47}, \eqref{eqn:13-48} and the estimates just obtained,
	\begin{equation*}
		V + c_{0}M \le C \sqrt{\epsilon MV}
		+C \epsilon^{2} M + \frac{C_{\epsilon} M}{D}
		+C_{\epsilon, D} k^{-1/(d+1)} M + o(1)(M + V).
	\end{equation*}
	We use \begin{math} C \sqrt{\epsilon M V} \le V/4 + C^{2} \epsilon M \end{math} and choose first
	\begin{math} \epsilon \end{math} small, then~\begin{math} D \end{math} large and finally
	\begin{math} k \end{math} large~enough that
	\begin{equation*}
		(C^{2} \epsilon + C \epsilon^{2}) + C_{\epsilon}/D + C_{\epsilon, D}k^{-1/(d+1)}
		< c_{0}/2 .
	\end{equation*}
	Now take~\begin{math} R \end{math} so large that
	\begin{math} o(1)(M + V) \le c_{0} M/4 + V/4 \end{math}. This contradicts
	\begin{math} V \ge 0 \end{math} and~\begin{math} M \ge j \end{math}. Hence
	\begin{math} L_{\infty} \le C(N, I) \end{math} in~\eqref{eqn:13-16}
	for~\begin{math} N \ge 4 \end{math}. Combining~\textbf{\cref{lem:13-1}}
	with~\eqref{eqn:13-2} yields \eqref{eqn:1-9} and~\eqref{eqn:1-10} in these dimensions.
	
	\subsection{The change of tangent on planar zero curves}\label{subsec:13-15}
	We return to the original solution~\begin{math} u \end{math}
	with~\begin{math} N = 2 \end{math}, \begin{math} d = 1 \end{math} and
	\begin{math} \dd \mu = \lvert Du \rvert \dd X \end{math}. Here \begin{math} M = \sqrt{\log R} \end{math}
	plays the role of~\begin{math} \Lambda \end{math} in~\textbf{\cref{subsec:13-6}}. From now
	on, \begin{math} \Lambda \end{math} denotes a~finite set of zeros. We first show that the
	trace is regular and nearly straight away from a~bounded number of points. By controlling
	the variation of the tangent along a~long arc, we can use a~single direction in the
	linearized equation.
	
	\begin{lemma}\label{lem:13-11}
		Suppose that~\begin{math} u \end{math} is a~nonconstant solution
		in~\begin{math} \R^{2} \end{math} with \begin{math} \mathrm{ind}(u) \le I \end{math}.
		Set~\begin{math} Z = \{u = 0\} \end{math}, \begin{math} h = \lvert Du \rvert \end{math}
		and~\begin{math} \nu = Du/h \end{math} on~\begin{math} \{h > 0\} \end{math}, choosing an
		arbitrary unit~vector elsewhere. There exists a~nonempty finite set
		\begin{math} \Lambda \subset Z \end{math} with
		\begin{math} \#\Lambda \le \max (1, I) \end{math} and the following properties. Let
		\begin{math} \rho(X) = \dist (X, \Lambda) \end{math}. At each~\begin{math} P \in Z \end{math}
		with~\begin{math} \rho(P) \end{math} sufficiently large we
		have~\begin{math} h(P) \ge c > 0 \end{math}. In coordinates centered
		at~\begin{math} P \end{math} with last axis \begin{math} \nu(P) = Du(P)/h(P) \end{math}, the
		zeros in~\begin{math} (-a, a)^{2} \end{math} form a~single graph of slope at~most
		\begin{math} C(\log \rho(P))^{-1} \end{math}, where
		\begin{math} a = \rho(P)/(\log \rho(P))^{5} \end{math}.
		
		Along any zero arc starting at~\begin{math} P \end{math} of length
		at~most~\begin{math} c_{0} \rho(P) \end{math}, the unit~tangent varies by at~most
		\begin{math} C(\log \rho(P))^{-1/4} \end{math} for~some
		fixed~\begin{math} c_{0} > 0 \end{math}. More generally, let~\begin{math} \gamma \end{math} be
		a unit-speed zero arc of length at~most \begin{math} 1000r(\log r)^{100} \end{math}
		satisfying \begin{math} \rho \ge r/(\log r)^{300} \end{math} throughout the arc. For~all
		sufficiently large~\begin{math} r \end{math},
		\begin{equation*}
			\sup_{s, t} \lvert \gamma'(s) - \gamma'(t) \rvert
			\le C(\log r)^{-1/4}(1 + \log \log r).
		\end{equation*}
		All constants and lower~bounds on the radii depend only on~\begin{math} I \end{math}.
	\end{lemma}
	
	\begin{proof}
		
		\step{Choice of the points}
		Let~\begin{math} U \end{math} be the harmonic extension of~\begin{math} u \end{math}. For~\begin{math} p=1 \end{math} we have
		\begin{equation*}
			\mathcal Q(\Psi)=Q_E(\Psi)=\int_{\R^3_+}\lvert D\Psi\rvert^2\dd X\dd y
			-\int_{\R^2}(1-3u^2)\Psi(X,0)^2\dd X.
		\end{equation*}
		A ball is unstable if~\begin{math} \mathcal Q \end{math} is negative on some Lipschitz test function
		compactly supported in the cylinder over the ball, up to~\begin{math} y=0 \end{math}.
		By~\textbf{\cref{subsec:4-1}}, at most~\begin{math} I \end{math} pairwise disjoint balls are unstable.
		Indeed, for negative tests on~\begin{math} I+1 \end{math} disjoint cylinders, by~\eqref{eqn:2-9}
		and~\eqref{eqn:3-2} some~\begin{math} a\ne 0 \end{math} satisfies
		\begin{equation*}
			0\le Q_u\left(\sum_i a_i\Psi_i(\cdot,0)\right)
			\le\mathcal Q\left(\sum_i a_i\Psi_i\right)
			=\sum_i a_i^2\mathcal Q(\Psi_i)<0.
		\end{equation*}
		
		Consider the unstable balls of radius at~least one. If there are any, choose one whose
		radius is less~than twice the infimum of their radii. Discard all balls meeting it and
		repeat until none remain. Each selected ball contains a~point
		where~\begin{math} \lvert u \rvert < 1/\sqrt{3} \end{math}. The distance from its center to a~zero is
		therefore at~most its radius plus \begin{math} C \end{math} by~\eqref{eqn:4-3}.
		Let~\begin{math} \Lambda \end{math} consist of~one such zero for~each selected ball. If no
		ball was selected, take a~single zero, which exists by the~same decay estimate. Each
		discarded ball~\begin{math} B_{t}(X) \end{math} meets a~selected ball of radius
		at~most~\begin{math} 2t \end{math}, whence \begin{math} \rho(X) \le 5t + C \end{math}.
		The~same bound holds for the selected balls.
		
		Fix~\begin{math} P \in Z \end{math} with~\begin{math} R = \rho(P) \end{math} large.
		Write~\begin{math} \ell = \log R \end{math} and~\begin{math} M = \sqrt{\ell} \end{math}. Fix
		a~numerical constant~\begin{math} 0 < c_{0} < 10^{-3} \end{math} so~that
		\begin{math} B_{100c_{0}R}(P) \end{math} is stable for the extension. We shall work only in
		smaller concentric balls. Choose a~spatial cutoff~\begin{math} \eta \end{math} equal
		to~one on~\begin{math} B_{40c_{0}R}(P) \end{math} and supported
		in~\begin{math} B_{50c_{0}R}(P) \end{math}, with \begin{math} \lvert D \eta \rvert \le C/R \end{math}.
		Choose a~second spatial cutoff~\begin{math} \chi \end{math} equal to~one
		on~\begin{math} B_{60c_{0}R}(P) \end{math} and supported
		in~\begin{math} B_{80c_{0}R}(P) \end{math} with the~same derivative bound.
		For~\begin{math} f \in C_{c}^{\infty}(B_{55c_{0}R}(P)) \end{math} let
		\begin{math} v = P_{y} * f \end{math}. Since
		\begin{math} \chi f = f \end{math} and~\begin{math} -\partial_{y}v(\cdot, 0) = Af \end{math},
		by integration by parts we have
		\begin{align*}
			\int \lvert D(\chi v) \rvert^{2}
			&= \int Dv \cdot D(\chi^{2} v) + \int v^{2} \lvert D \chi \rvert^{2}\\
			&= \int f Af + \int v^{2} \lvert D \chi \rvert^{2}.
		\end{align*}
		We first use a~cutoff in~\begin{math} y \end{math} and let its height tend to infinity.
		Indeed, by the Poisson formula,
		\begin{equation*}
			\lvert v \rvert + y \lvert Dv \rvert \le C y^{-2} \lVert f \rVert_{1},
			\qquad \lvert v \rvert \le \frac{C y \lVert f \rVert_{1}}{(R + y)^{3}}
			\quad\text{on }\supp D\chi .
		\end{equation*}
		Since~\begin{math} \int_{\R^{2}} \lvert D \chi \rvert^{2} \le C \end{math},
		by stability in the cylinder we have
		\begin{equation*}
			0 \le \mathcal{Q}(\chi v)
			\le Q_{u}(f) + C\lVert f \rVert_{1}^{2} \int_{0}^{\infty} \frac{y^{2}}{(R + y)^{6}} \dd y
			= Q_{u}(f) + C'R^{-3} \lVert f \rVert_{1}^{2}.
		\end{equation*}
		Approximate~\begin{math} h \eta \end{math} by such functions in~\begin{math} H^{1}(\R^{2}) \end{math},
		hence also in~\begin{math} L^{1}(\R^{2}) \end{math} by the common support bound.
		By continuity of~\begin{math} Q_{u} \end{math} on~\begin{math} H^{1}(\R^{2}) \end{math}, we obtain
		\begin{equation*}
			-Q_{u}(h \eta) \le C R^{-3} V_{P}(R)^{2} \le CM^{2}/R.
		\end{equation*}
		By~\eqref{eqn:5-4}, \eqref{eqn:3-1}, \eqref{eqn:13-1} and~\eqref{eqn:13-14} we obtain
		\begin{equation}\label{eqn:13-57}
			\A(B_{40c_{0}R}(P)^{2})
			\le C R^{-2} \int_{B_{R}(P) \times (0, \infty)} \lvert DU \rvert^{2} + CM^{2}/R
			\le C M \ell/R.
		\end{equation}
		
		\step{Normals down to the trace}
		All the following estimates hold uniformly in~\begin{math} B_{20c_{0}R}(P) \end{math}. At
		each zero~\begin{math} Q \end{math} we have~\begin{math} h(Q) \ge c \end{math} for~all
		large~\begin{math} R \end{math}. Otherwise there are solutions~\begin{math} u_{j} \end{math}
		and zeros~\begin{math} Q_{j} \in B_{20c_{0}R_{j}}(P_{j}) \end{math} with
		\begin{math} R_{j} \to \infty \end{math} and
		\begin{math} \lvert Du_{j}(Q_{j}) \rvert \to 0 \end{math}.
		By~\textbf{\cref{lem:2-3}} a subsequence of~\begin{math} u_{j}(Q_{j} + \cdot) \end{math}
		converges locally smoothly to~\begin{math} u_{*} \end{math}.
		For~each~\begin{math} f \in C_{c}^{\infty}(\R^{2}) \end{math} the preceding estimate applies
		to~\begin{math} f(\cdot - Q_{j}) \end{math} for large~\begin{math} j \end{math}. Then
		\begin{equation*}
			Q_{u_{*}}(f) = \lim_{j \to \infty} Q_{u_{j}}(f(\cdot - Q_{j}))
			\ge \lim_{j \to \infty} (-C R_{j}^{-3} \lVert f \rVert_{1}^{2}) = 0 .
		\end{equation*}
		Since~\begin{math} u_{*}(0) = 0 \end{math}, by~\textbf{\cref{cor:3-1}}
		the limit is a~layer. This contradicts~\begin{math} Du_{*}(0) = 0 \end{math}.
		
		Write~\begin{math} A_{0} = C M \ell/R \end{math} for the bound in~\eqref{eqn:13-57}
		and~\begin{math} v_{t}(Q) \end{math} for the~\begin{math} \mu \end{math}-average
		of~\begin{math} \nu \end{math} on~\begin{math} B_{t}(Q) \end{math}. By~\eqref{eqn:1-11} and
		the gradient~bound just proved, \begin{math} \mu(B_{t}(Q)) \ge ct \end{math}
		for~\begin{math} t \ge 1 \end{math}. For \begin{math} 1 \le t \le c_{0}R \end{math}, take two
		balls \begin{math} B, B' \end{math} with radii between \begin{math} t \end{math}
		and~\begin{math} 2t \end{math} whose centers are zeros at~most~\begin{math} 2t \end{math}
		apart. Averaging gives
		\begin{equation*}
			\frac{\iint_{B \times B'} \lvert \nu(X) - \nu(X') \rvert^{2} \dd \mu(X)d \mu(X')}
			{\mu(B) \mu(B')} \le Ct A_{0}.
		\end{equation*}
		Here we used \begin{math} K \ge ct^{-3} \end{math} on the product of the balls. The
		left-hand side bounds the squared difference of the two means. At radius one the variance
		is at~most~\begin{math} CA_{0} \end{math}. In a~fixed small~ball
		about~\begin{math} Q \end{math} we have~\begin{math} h \ge c \end{math}
		and~\begin{math} \nu \end{math} is uniformly Lipschitz. If
		\begin{math} \lvert \nu(Q) - v_{1}(Q) \rvert = \beta \end{math}, integrating over
		\begin{math} B_{c'\beta}(Q) \end{math} gives \begin{math} c \beta^{4} \le CA_{0} \end{math}.
		Summing the differences of the means over dyadic scales now yields
		\begin{equation*}
			\lvert \nu(Q) - v_{t}(Q) \rvert \le C(A_{0}^{1/4} + \sqrt{t A_{0}}).
		\end{equation*}
		For~any two zeros at~most~\begin{math} 20a \end{math} apart, the normals thus differ by
		at~most \begin{math} C(A_{0}^{1/4} + \sqrt{a A_{0}}) \le C \ell^{-1} \end{math}. The slope~bound
		lets us continue the graph through the center over the entire base. Each vertical line
		meets the zero~set in the square at~most once, since the vertical derivative is positive
		at every~zero there. This proves the graph assertion. The argument applies equally to
		squares of side \begin{math} 8a \end{math} centered at the other zeros under
		consideration.
		
		\step{Passage to a smooth level}
		For \begin{math} 0 \le y \le R^{1/3} \end{math}, the bound
		\begin{math} \lvert U(X, y) \rvert \le 1/3 \end{math} implies
		\begin{math} \dist (X, Z) \le C(1 + y) \end{math}. Indeed, if the ball of
		radius~\begin{math} s = C(1 + y) \end{math} contains no zero, the trace differs from one well
		by at~most~\begin{math} C'/s \end{math} on the concentric ball of half the radius,
		by~\eqref{eqn:4-3}. The rest of the Poisson integral contributes
		at~most~\begin{math} C'y/s \end{math}. At these level points
		in~\begin{math} B_{15c_{0}R}(P) \end{math} we have
		\begin{equation}\label{eqn:13-58}
			c/(1 + y) \le g(X, y) := \lvert D_{X}U(X, y) \rvert \le \lvert DU(X, y) \rvert \le C/(1 + y).
		\end{equation}
		For~\begin{math} 0 \le y \le 1 \end{math} the lower~bound follows by the~same translation
		argument as~above. The harmonic extensions converge locally with their first derivatives
		up~to the boundary by the Poisson formula applied to~\begin{math} u, Du, u^{3} - u \end{math}.
		The horizontal derivative of a~layer extension in its increasing direction is strictly
		positive. For \begin{math} 1 \le y \le R^{1/3} \end{math} take a~nearest
		zero~\begin{math} Q \end{math}. Write~\begin{math} P_{y} \end{math} for the Poisson kernel.
		By the lower~bound for~\begin{math} \mu(B_{y}(Q)) \end{math},
		\begin{math} y(P_{y}*h)(X) \ge c \end{math}. For
		\begin{math} 1 \le t \le 2R^{1/2} \end{math} the preceding mean estimates imply
		\begin{equation*}
			\int_{B_{t}(Q)} \lvert \nu - \nu(Q) \rvert^{2}d \mu
			\le C(A_{0}^{1/2} + t A_{0}) \, \mu(B_{t}(Q)), \qquad
			\mu(B_{t}(Q)) \le Ct.
		\end{equation*}
		The second estimate follows from
		\begin{math} \left\lvert \int_{B_{t}(Q)} Du \right\rvert \le 2 \pi t \end{math} and \begin{math} \lvert v_{t}(Q) \rvert \ge 1/2 \end{math}.
		Fix~\begin{math} C_{1} \end{math} so large that
		\begin{math} C_{1} y \ge 2 \lvert X - Q \rvert + y \end{math}.
		Let~\begin{math} t_{j} = 2^{j} C_{1} y \end{math} and choose the least~\begin{math} k \end{math}
		with~\begin{math} t_{k} \ge R^{1/2} \end{math}. The kernel
		\begin{math} yP_{y}(X - \cdot) \end{math} is bounded by
		\begin{math} Cy^{2}/t_{j}^{3} \end{math} on
		\begin{math} B_{t_{j}}(Q) \setminus B_{t_{j-1}}(Q) \end{math}
		and by~\begin{math} C/y \end{math} on~\begin{math} B_{t_{0}}(Q) \end{math}.
		By Cauchy--Schwarz for~\begin{math} j \le k \end{math} and~\eqref{eqn:13-14}
		for~\begin{math} j > k \end{math}, we have
		\begin{align*}
			&y \lvert D_{X}U(X, y) - \nu(Q)(P_{y}*h)(X) \rvert\\
			&\quad \le C \sum_{j=0}^{k} \frac{y^{2}}{t_{j}^{2}}
			\big(A_{0}^{1/4} + \sqrt{t_{j} A_{0}}\big)
			+ C \sum_{j>k} \frac{y^{2}}{t_{j}^{2}} \sqrt{\log(2t_{j})}\\
			&\quad \le C \big(A_{0}^{1/4} + R^{1/4} \sqrt{A_{0}} + M y^{2}/R\big)
			\le C \ell^{-1}.
		\end{align*}
		Let~\begin{math} \mathbf{n}(X, y) = D_{X}U(X, y)/g(X, y) \end{math}
		wherever~\begin{math} g > 0 \end{math}.
		This proves \eqref{eqn:13-58} and
		\begin{math} \lvert \mathbf{n}(X, y) - \nu(Q) \rvert \le C \ell^{-1} \end{math}
		for~\begin{math} y \ge 1 \end{math}. The upper derivative bounds follow from the kernel and
		the bounded boundary derivatives.
		
		For~\begin{math} Y = R^{\tau} \end{math} with \begin{math} 1/4 \le \tau \le 1/3 \end{math} and
		for~\begin{math} \lvert c \rvert \le 1/3 \end{math}, set
		\begin{math} \Sigma_{Y, c} = \{U(\cdot, Y) = c\} \end{math}. From a~point
		on~\begin{math} Z \end{math}, follow the flows
		\begin{equation*}
			\frac{dX}{dy} = - \frac{U_{y} D_{X}U}{g^{2}} \quad (0 \le y \le Y),
			\qquad
			\frac{dX}{dt} = \frac{D_{X}U}{g^{2}} \quad (t\text{ from }0\text{ to }c, \ y = Y)
		\end{equation*}
		in this order. Along the first path \begin{math} U \end{math} vanishes, and along the
		second it equals~\begin{math} t \end{math}. The total displacement is
		at~most~\begin{math} C Y \end{math}. Both flows and their inverses exist
		over~\begin{math} B_{10c_{0}R}(P) \end{math} for large~\begin{math} R \end{math}, by the
		estimate on the larger ball in~\eqref{eqn:13-58}. They identify the trace arcs with the
		level arcs there up~to this displacement. The corresponding normals differ by
		at~most~\begin{math} C \ell^{-1} \end{math}, by the estimate at~\begin{math} Y \end{math}
		and the bound on the trace normals. Thus no part of these levels needs to be removed.
		
		Consider a~trace subarc of length at~most~\begin{math} a/4 \end{math}. Up~to orientation,
		the tangents to its image lie in a~fixed narrow cone. By continuity and regularity, the
		projection onto the initial tangent~line is strictly monotone. The endpoint displacement
		therefore bounds the length of the image by twice the length of the trace subarc plus
		\begin{math} C Y \end{math}. Dividing any arc of length
		at~most~\begin{math} c_{0}R \end{math} into at~most~\begin{math} 1 + 4c_{0}R/a \end{math} such
		pieces, we bound the length of its image by~\begin{math} C R \end{math}.
		
		\step{A choice of parameters}
		We now use coordinates \begin{math} (X, y) \end{math} obtained by translating
		by~\begin{math} P \end{math} and dividing lengths by~\begin{math} R \end{math}. Write
		\begin{math} u_{R}(X) = u(P + RX) \end{math}, \begin{math} U_{R}(X, y) = U(P + RX, Ry) \end{math} and
		\begin{math} \mu_{R} = \lvert Du_{R} \rvert \dd X \end{math}. We use \begin{math} \nu \end{math} for the
		rescaled normal. Let \begin{math} \Sigma = (\Sigma_{Y, c} - P)/R \end{math} and denote
		arclength by~\begin{math} dS \end{math}, the normal by~\begin{math} \mathbf{n} \end{math}
		and the signed curvature by~\begin{math} H \end{math}. We can
		choose~\begin{math} (\tau, c) \end{math} so~that on~\begin{math} B_{8c_{0}} \end{math} we
		have
		\begin{equation}\label{eqn:13-59}
			\mu_{R}(B_{8c_{0}}) + \int_{\Sigma \cap B_{8c_{0}}}(1 + H^{2}) \dd S \le CM,
			\qquad
			\iint_{B_{8c_{0}}^{2}} \frac{1 - \nu \cdot \nu'}{\lvert X - X' \rvert^{3}} \dd \mu_{R} d \mu_{R}'
			\le CM \ell .
		\end{equation}
		There is a~positive measure on pairs in \begin{math} B_{10c_{0}} \times B_{10c_{0}} \end{math}
		whose projections are bounded by~\begin{math} \dd S \end{math} and~\begin{math} \mu_{R}/2 \end{math},
		respectively. The errors in position and normal on the paired points and the two unpaired
		measures of~\begin{math} B_{8c_{0}} \end{math} are
		at~most~\begin{math} C R^{-\kappa} \end{math} for~some
		fixed~\begin{math} \kappa > 0 \end{math}. We also use the following tensor comparison on
		\begin{math} I_{R} = [\ell^{B_{*}}/R, \ell^{-B_{*}}] \end{math}. For~\begin{math} \psi \end{math}
		supported in~\begin{math} B_{6c_{0}} \end{math} with
		\begin{math} \lVert \psi \rVert_{\infty} + \operatorname{Lip} \psi \le \ell^{14} \end{math}, we have
		\begin{align*}
			\int_{I_{R}}\!\! \int \psi D_{X}U_{R} \otimes D_{X}U_{R} \dd X \dd y
			&= \frac{\ell - 2B_{*} \log \ell}{\pi} \int \psi \nu \otimes \nu \dd \mu_{R}
			+O(\ell^{-10}),\\
			\int_{I_{R}}\!\! \int \psi(\partial_{y} U_{R})^{2} \dd X \dd y
			&= \frac{\ell - 2B_{*} \log \ell}{\pi} \int \psi \dd \mu_{R} + O(\ell^{-10}).
		\end{align*}
		Here~\begin{math} B_{*} \end{math} is a sufficiently large fixed~number.
		
		To see this, set~\begin{math} a = 8c_{0} \end{math} and~\begin{math} \varrho = c_{0} \end{math}.
		By~\eqref{eqn:13-57} the hypothesis~\eqref{eqn:13-17} holds. Apply
		\textbf{\cref{lem:13-4}} with \begin{math} \tau \in [1/4, 1/3] \end{math} and
		\begin{math} c \in [-1/3, 1/3] \end{math}, and divide the distances
		by~\begin{math} R \end{math} and the measures by~\begin{math} R \end{math}. Since
		\begin{math} Y R^{4 \delta - 1} \le R^{-1/3} \end{math} for
		small~\begin{math} \delta \end{math}, the pairing holds outside a~set of parameters of
		measure~\begin{math} o(1) \end{math}. For the two integral estimates,
		apply~\textbf{\cref{lem:13-5}} with~\begin{math} k = 14 \end{math}
		and~\begin{math} p_{*} = 12 \end{math} and integrate against~\begin{math} \dd y/y \end{math}.
		
		Let~\begin{math} \eta \end{math} be a~spatial cutoff equal to~one
		on~\begin{math} B_{10c_{0}R}(P) \end{math}, supported
		in~\begin{math} B_{12c_{0}R}(P) \end{math}, with~\begin{math} \lvert D\eta\rvert\le C/R \end{math}.
		Let~\begin{math} \zeta_T=\eta(X)\chi(y/T) \end{math}, where~\begin{math} \chi=1 \end{math} on~\begin{math} [0,1] \end{math} and~\begin{math} \chi=0 \end{math}
		on~\begin{math} [2,\infty) \end{math}. By stability and~\eqref{eqn:4-1}, in the original variables
		\begin{align*}
			\int \zeta_T^2 g^2 \lvert D\mathbf n\rvert^2
			&=\sum_{i=1}^2\mathcal Q(\zeta_T U_{X_i})-\mathcal Q(\zeta_T g)
			\le \int g^2 \lvert D\zeta_T\rvert^2\\
			&\le \frac{C}{R^2}\int_{B_R(P)\times(0,\infty)}\lvert DU\rvert^2
			+\frac{CR^2}{T^2}\int_T^{2T} y^{-2}\dd y .
		\end{align*}
		Here~\begin{math} g=\lvert D_XU\rvert \end{math} is locally Lipschitz, and we take
		\begin{math} g^2\lvert D\mathbf n\rvert^2=0 \end{math} on~\begin{math} \{g=0\} \end{math}.
		The last term is~\begin{math} O(R^2/T^3) \end{math}. Letting~\begin{math} T\to\infty \end{math} and using
		the energy bound in~\eqref{eqn:13-57}, we have
		\begin{equation*}
			\int_{B_{10c_0R}(P)\times(0,\infty)}g^2\lvert D\mathbf n\rvert^2
			\le CM\ell/R .
		\end{equation*}
		Let~\begin{math} H_{0} \end{math} and~\begin{math} \dd S_{0} \end{math} denote the signed
		curvature and arclength on~\begin{math} \Sigma_{Y,c} \end{math} before rescaling. Then
		\begin{math} H = R H_{0} \end{math} and
		\begin{math} \dd S = R^{-1} \dd S_{0} \end{math}. Since
		\begin{math} \dd Y = Y \ell \dd \tau \end{math} and
		\begin{math} \lvert H_{0} \rvert \le \lvert D \mathbf{n} \rvert \end{math},
		by the coarea~formula we have
		\begin{align*}
			&\int_{1/4}^{1/3} \int_{-1/3}^{1/3}
			\int_{\Sigma \cap B_{8c_{0}}} (Yg) H^{2} \dd S \dd c \dd \tau\\
			&\quad = \frac{R}{\ell} \int_{R^{1/4}}^{R^{1/3}}
			\int_{B_{8c_{0}R}(P) \cap \{\lvert U(\cdot,Y) \rvert \le 1/3\}}
			g^{2} H_{0}^{2} \dd X \dd Y\\
			&\quad \le \frac{R}{\ell} \int_{B_{10c_{0}R}(P) \times (0, \infty)}
			g^{2} \lvert D \mathbf{n} \rvert^{2} \dd X \dd y \le CM .
		\end{align*}
		Here~\begin{math} g \end{math} in the first line is evaluated at the corresponding
		point before rescaling. By~\eqref{eqn:13-58} we can choose a~level satisfying both the curvature
		bound and the pairing condition. The angular estimate acquires a~factor
		of~\begin{math} R \end{math} under rescaling. This proves \eqref{eqn:13-59}.
		
		\step{The first variation on one arc}
		Let \begin{math} J \subset \Sigma \cap B_{2c_{0}} \end{math} be any simple compact subarc of
		length bounded by a~fixed constant. Write~\begin{math} \mathbf{t} \end{math} for its
		continuous unit~tangent. We prove
		\begin{equation}\label{eqn:13-60}
			\lvert \mathbf{t}(\mathrm{end}) - \mathbf{t}(\mathrm{start}) \rvert
			\le C \ell^{-1/4}.
		\end{equation}
		Fix a~constant unit~vector~\begin{math} e \end{math}. To approximate
		\begin{math} e \mathbf{1}_{J} \end{math} on~\begin{math} \Sigma \end{math}, set
		\begin{equation*}
			b = \ell^{-6}, \qquad a_{*} = \ell^{-3/4}, \qquad
			s(X) = \max \{b, \min \{a_{*}, \dist (X, \Sigma)\}\}.
		\end{equation*}
		Since~\begin{math} s \end{math} is~\begin{math} 1 \end{math}-Lipschitz, we use the partition~\begin{math} \varphi_i \end{math} constructed
		in~\textbf{\cref{subsec:13-10}}. In particular, with~\begin{math} s_i=s(X_i) \end{math},
		\begin{equation*}
			D_i=B_{s_i/10}(X_i),\qquad
			\supp\varphi_i\subset D_i,\qquad
			\lvert D^j\varphi_i\rvert\le C s_i^{-j}\quad(j=1,2).
		\end{equation*}
		If~\begin{math} \dist(X_i,\Sigma)\le2a_* \end{math}, choose
		a~nearest point~\begin{math} p_{i} \end{math} and set
		\begin{math} F_{i} = e \mathbf{1}_{J}(p_{i}) \end{math}. Otherwise set~\begin{math} F_{i} = 0 \end{math}.
		Define \begin{math} \mathcal{Y} = \sum_{i} \varphi_{i} F_{i} \end{math}. This field is supported
		in~\begin{math} B_{3c_{0}} \end{math} and satisfies
		\begin{math} \lVert D^{j} \mathcal{Y} \rVert_{\infty} \le C b^{-j} \end{math}
		for~\begin{math} j = 1, 2 \end{math}.
		
		We count the cells for which \begin{math} L_{i} := \sup_{D_{i}} \lvert D \mathcal{Y} \rvert > 0 \end{math}. Each
		has two neighbors with distinct values of~\begin{math} F \end{math} and therefore lies
		within \begin{math} C s_{i} \end{math} of~\begin{math} J \end{math}. At the largest scale,
		\begin{math} s_{i} \ge a_{*}/4 \end{math}, there are at~most~\begin{math} C/a_{*} \end{math}
		such cells. Indeed, parametrizing \begin{math} J \end{math} by arclength, we can cover it
		by at~most~\begin{math} 1 + C/a_{*} \end{math} balls of radius~\begin{math} a_{*} \end{math} and
		use the disjointness of the small balls. At each smaller
		scale~\begin{math} s \le s_{i} < 2s \end{math} we claim that there are at~most
		\begin{equation}\label{eqn:13-61}
			C + C M \ell s
		\end{equation}
		such cells. Only a~bounded number lie within a~fixed multiple of~\begin{math} s \end{math}
		of either endpoint. For~every other cell, the nearest points associated with the two
		neighbors lie on~\begin{math} \Sigma \end{math} within \begin{math} 20s \end{math}
		of~\begin{math} X_{i} \end{math}. One lies in~\begin{math} J \end{math} and the other
		outside it. No arc on~\begin{math} \Sigma \end{math} of length
		\begin{math} \le 200s \end{math} can join them, since an endpoint would then lie within
		\begin{math} 220s \end{math} of the center.
		
		We show that each such pair contributes at~least~\begin{math} c/s \end{math} to the
		angular integral on \begin{math} B_{2000s}(X_{i}) \end{math}. Suppose instead that the
		integral is less~than~\begin{math} \epsilon/s \end{math}
		for~\begin{math} \epsilon \end{math} sufficiently small. On the level in
		\begin{math} B_{1000s}(X_{i}) \end{math} the pairing gives
		\begin{equation*}
			\iint (1 - \mathbf{n}(X) \cdot \mathbf{n}(X')) \dd S(X)dS(X')
			\le C \epsilon s^{2} + CM^{2}R^{-\kappa}.
		\end{equation*}
		The paired trace points lie in the larger ball, where the kernel is
		at~least~\begin{math} c s^{-3} \end{math}. Through each of the two~points we can follow
		a~simple arc for a~length \begin{math} 100s \end{math} in each~direction. Indeed, on any
		arc of length \begin{math} 200s \end{math} the tangent varies by at~most
		\begin{math} C \sqrt{sM} = o(1) \end{math} by~\eqref{eqn:13-59}. This precludes a~return, and
		there is no cut boundary. Hence the area in the preceding integral is
		at~least~\begin{math} cs \end{math}. Dividing by this area and choosing the
		unit~vector~\begin{math} v \end{math} in the direction of the mean normal, we obtain
		\begin{equation*}
			\int_{\Sigma \cap B_{1000s}(X_{i})}(1 - \mathbf{n} \cdot v) \dd S
			\le C \epsilon s + o(s).
		\end{equation*}
		Every normal in~\begin{math} B_{400s}(X_{i}) \end{math} must lie within
		\begin{math} 1/10 \end{math} of~\begin{math} v \end{math}. Otherwise, by the bound on the
		oscillation of the tangent, an entire arc of length \begin{math} s \end{math} would
		contradict the integral estimate. Both arcs therefore project onto intervals containing
		the projection of~\begin{math} X_{i} \end{math} onto~\begin{math} v^{\perp} \end{math}. Their
		heights above this point agree, since at every crossing of the intervening vertical
		segment the derivative in the direction~\begin{math} v \end{math} is positive. This joins
		the points by an arc of length at~most~\begin{math} 200s \end{math}, a~contradiction.
		By this lower bound and bounded overlap we obtain~\eqref{eqn:13-61}.
		It suffices to consider cells~\begin{math} D_{i} \end{math} meeting
		\begin{math} B_{3c_{0}} \end{math}, since~\begin{math} \mathcal{Y} \end{math}
		and~\begin{math} e \mathbf{1}_{J} \end{math} vanish outside this ball.
		For these cells~\begin{math} B_{2000b}(X_{i}) \subset B_{8c_{0}} \end{math}
		for large~\begin{math} R \end{math}. At scale~\begin{math} b \end{math} the lower bound
		rules out such a~pair since~\begin{math} M \ell b = o(1) \end{math}.
		If~\begin{math} X \in D_{i} \cap \Sigma \end{math},
		then~\begin{math} s_{i} = b \end{math} and \begin{math} \lvert X - p_{i} \rvert \le b/5 \end{math}. Indeed,
		\begin{math} s_{i} > b \end{math} would imply
		\begin{math} \dist (X_{i}, \Sigma) \ge s_{i} \end{math}. The~same argument at
		scale~\begin{math} b \end{math} joins \begin{math} X \end{math}
		to~\begin{math} p_{i} \end{math} by an arc of length at~most~\begin{math} 200b \end{math} on
		the level. If the labels differ, this arc contains an endpoint
		of~\begin{math} J \end{math}. Thus \begin{math} \mathcal{Y} \end{math} differs
		from~\begin{math} e \mathbf{1}_{J} \end{math} on~\begin{math} \Sigma \end{math} only on pieces
		of total length \begin{math} O(b) \end{math} adjacent to the two endpoints.
		
		Since~\begin{math} L_{i} \le C/s_{i} \end{math}, summing \eqref{eqn:13-61} yields
		\begin{align*}
			\sum_{s_{i} > b}s_{i} L_{i}
			&\le C \big(a_{*}^{-1} + \log \ell + M \ell a_{*} \big),\\
			\sum_{s_{i} = b}L_{i} \big(b + \mu_{R}(B_{2b}(X_{i})) \big) &\le C .
		\end{align*}
		Only the bounded number of endpoint cells contribute to the second sum. To bound the trace
		measure of these cells, put~\begin{math} D = B_{2b}(X_{i}) \end{math} and use
		\begin{equation*}
			\mu_{R}(D)^{2}
			\le \left\lvert \int_{D} Du_{R} \right\rvert^{2} + C b^{3} M \ell
			\le Cb^{2} + C b^{3} M \ell \le C'b^{2} .
		\end{equation*}
		
		By~\eqref{eqn:3-3} and scaling we have
		\begin{equation*}
			\int R W_{0}(u_{R}) \Div \mathcal{Y} +
			\int_{0}^{\infty}\!\! \int
			\big(\tfrac{1}{2} \lvert DU_{R} \rvert^{2}\operatorname{Id}
			-D_{X}U_{R} \otimes D_{X}U_{R} \big):D \mathcal{Y} = 0 .
		\end{equation*}
		Applying the tensor formulas with~\begin{math} \psi \end{math} equal to an entry
		of~\begin{math} D \mathcal{Y} \end{math} and using the pairing, we find that the
		contribution from~\begin{math} I_{R} \end{math} is
		\begin{equation*}
			\frac{2(\ell - 2B_{*} \log \ell)}{\pi}
			\int_{\Sigma}\Div_{\Sigma} \mathcal{Y} \dd S
			+O(\ell^{-9}).
		\end{equation*}
		The error from the pairing is at~most \begin{math} CM \ell b^{-2} R^{-\kappa} \end{math}.
		At the remaining heights we apply \eqref{eqn:13-37} and~\eqref{eqn:13-38}
		with~\begin{math} d = 1 \end{math} and~\begin{math} b = \ell^{-6} \end{math}. Indeed, the flow
		places every trace zero in~\begin{math} B_{4c_{0}} \end{math} within
		\begin{math} CY/R = o(b) \end{math} of~\begin{math} \Sigma \end{math}. Hence,
		if~\begin{math} s_{i} > b \end{math}, every point of~\begin{math} D_{i} \end{math} is at
		distance at~least~\begin{math} s_{i}/2 \end{math} from the trace zeros. In~this~case
		\begin{math} RW_{0}(u_{R}) + \int_{0}^{\infty} \lvert DU_{R} \rvert^{2} \dd y \le C/s_{i} \end{math} there.
		For~\begin{math} s_{i} = b \end{math} one has
		\begin{equation*}
			\int_{D_{i}} \left(RW_{0}(u_{R}) +
			\int_{(0, \infty) \setminus I_{R}} \lvert DU_{R} \rvert^{2} \dd y \right)
			\le C(1 + \log \ell) \big(b + \mu_{R}(B_{2b}(X_{i})) \big).
		\end{equation*}
		Here the local potential bound used in~\eqref{eqn:13-38} follows from~\eqref{eqn:13-15} by
		rescaling. Consequently
		\begin{equation*}
			\left\lvert \int_{\Sigma}\Div_{\Sigma} \mathcal{Y} \dd S \right\rvert
			\le C \ell^{-1}
			\big(a_{*}^{-1} + \log \ell + M \ell a_{*} \big) \le C \ell^{-1/4}.
		\end{equation*}
		Integrating by parts along~\begin{math} \Sigma \end{math}, we can write the integral as
		\begin{math} -\int_{\Sigma} \mathcal{Y} \cdot \partial_{s} \mathbf{t} \dd S \end{math},
		where~\begin{math} s \end{math} denotes arclength. By Cauchy--Schwarz,
		replacing~\begin{math} \mathcal{Y} \end{math} by~\begin{math} e \mathbf{1}_{J} \end{math}
		introduces an error of at~most~\begin{math} C \sqrt{bM} \end{math}.
		Since~\begin{math} e \end{math} was arbitrary, this proves \eqref{eqn:13-60}.
		
		\step{Longer arcs}
		The flow and the estimates for the normals carry \eqref{eqn:13-60} over to every trace arc
		starting at~\begin{math} P \end{math} of length at~most~\begin{math} c_{0} R \end{math}. To
		ensure simplicity, first stop the arc when its tangent has changed
		by~\begin{math} 1/2 \end{math}. The estimate precludes such a~change.
		
		Finally, let~\begin{math} L \end{math} denote the length in the statement of the lemma and
		set \begin{math} m_{0} = r/(\log r)^{300} \end{math}. Follow the unit-speed arc until its
		tangent first differs from its initial tangent by~\begin{math} 1/2 \end{math} or until the
		arc ends. Starting at each successive parameter value, take a~piece of length
		\begin{math} c_{0} \rho(\gamma(s)) \end{math} beginning at~\begin{math} s \end{math},
		shortening the last piece if~necessary. The number of pieces is at~most
		\begin{equation*}
			1 + C \int \frac{ds}{\rho(\gamma(s))}
			\le 1 + C\#\Lambda \log (2 + L/m_{0}).
		\end{equation*}
		The first~inequality follows from the Lipschitz bound on~\begin{math} \rho \end{math}. For
		the second, project onto the initial tangent and denote the coordinate of the arc
		by~\begin{math} x(s) \end{math} and by~\begin{math} x_{j} \end{math} those of the points
		of~\begin{math} \Lambda \end{math}. Then~\begin{math} x' \ge 1/2 \end{math} and
		\begin{math} 1/\rho \le \sum_{j}1/\max \{m_{0}, \lvert x(s) - x_{j} \rvert \} \end{math}. Integration
		in~\begin{math} x \end{math} gives the bound. On each piece the tangent varies by at~most
		\begin{math} C(\log m_{0})^{-1/4} \end{math}. Summing these bounds gives
		\begin{math} O((\log r)^{-1/4}(1 + \log \log r)) = o(1) \end{math}. Thus the arc cannot stop
		before its endpoint, which proves the lemma.
	\end{proof}
	
	\subsection{Tests along planar graphs}\label{subsec:13-16}
	Use orthonormal coordinates \begin{math} X = (x, t) \end{math}. Take~\begin{math} r \end{math}
	large and let~\begin{math} \ell = \log r \end{math}
	and~\begin{math} L = r \ell^{100} \end{math}, with
	\begin{math} r \ell^{-500} \le w \le r \ell^{-5} \end{math}. In what
	follows~\begin{math} L \end{math} denotes a~length. Choose smooth cutoffs
	\begin{math} 0 \le \eta, \beta \le 1 \end{math}, with~\begin{math} \beta \end{math}
	fixed and even, such~that
	\begin{align*}
		&\eta = 1\ \text{on }[-L/2, L/2], \qquad
		\supp \eta \subset (-L, L), \qquad \lvert \eta' \rvert \le C/L,\\
		&\beta = 1\ \text{on }[-1/2, 1/2], \qquad
		\supp \beta \subset (-1, 1), \qquad \lvert \beta' \rvert \le C.
	\end{align*}
	Consider a~graph~\begin{math} t = a(x) \end{math} of regular zeros
	on~\begin{math} [-2L, 2L] \end{math}. Assume that its slope is~\begin{math} o(1) \end{math}
	and that for~some constant~\begin{math} c > 0 \end{math} we have
	\begin{equation}\label{eqn:13-62}
		\dist ((x, a(x) + s), Z) \ge c \lvert s \rvert
		\qquad (\lvert x \rvert \le 2L, \ \lvert s \rvert \le 2w).
	\end{equation}
	In the applications, the zero~set near each~point of the arc is a~single graph in a~ball of
	radius at~least~\begin{math} 100w \end{math}. This gives \eqref{eqn:13-62}, since the slope
	in these coordinates is at~most~\begin{math} 1/2 \end{math} and all other zeros lie outside
	the ball. Choose~\begin{math} \sigma = \pm1 \end{math}
	so~that~\begin{math} \sigma u_{t} > 0 \end{math} on the graph. Set
	\begin{equation*}
		v = \sigma u_{t}, \qquad
		\Phi(x, t) = \eta(x) \beta((t - a(x))/w), \qquad f = \Phi v ,
	\end{equation*}
	extending the last two functions by~zero. By~\eqref{eqn:4-3} and \eqref{eqn:13-62},
	for~\begin{math} 0 < \lvert s \rvert \le 2w \end{math},
	\begin{equation}\label{eqn:13-63}
		\lvert v(x, a(x) + s) \rvert \le \frac{C}{(1 + \lvert s \rvert)^{2}}, \qquad
		0 \le 1 - \sgn (s) \sigma u(x, a(x) + s) \le \frac{C}{1 + \lvert s \rvert}.
	\end{equation}
	In~particular \begin{math} \lVert f \rVert_{1} \le CL \end{math}.
	
	\step{The sign of the interaction}
	
	\begin{lemma}\label{lem:13-12}
		Let \begin{math} b_{\pm}(x, s) = 1 \mp \sigma u(x, a(x) \pm s) \end{math}
		for~\begin{math} s > 0 \end{math}. There are uniform positive constants
		\begin{math} c, C \end{math} such~that
		\begin{equation}\label{eqn:13-64}
			Q_{u}(f) \le C \left(\frac{\log L}{L} + \frac{L \log w}{w^{3}} \right)
			-c \int \eta(x)^{2} \int_{2w}^{\infty}
			\frac{b_{+}(x, s) + b_{-}(x, s)}{s^{3}} \dd s \dd x .
		\end{equation}
		For two such graphs \begin{math} a_{i} < a_{j} \end{math} with the~same
		\begin{math} \eta, w \end{math} and a~gap of at~least~\begin{math} 20w \end{math}, we have
		\begin{equation}\label{eqn:13-65}
			\lvert Q_{u}(f_{i}, f_{j}) \rvert \le C \int \frac{\eta(x)^{2}}{\lvert a_{j}(x) - a_{i}(x) \rvert^{2}} \dd x .
		\end{equation}
	\end{lemma}
	
	\begin{proof}
		As in the proof of~\eqref{eqn:4-1}, by~\textbf{\cref{lem:2-3}} we have
		\begin{math} \lvert 2v(X)-v(X+H)-v(X-H)\rvert\le C\min(1,\lvert H\rvert^2) \end{math}.
		We may then differentiate~\eqref{eqn:2-1} to obtain
		\begin{math} Av=\sigma\partial_t(u-u^3)=(1-3u^2)v \end{math}.
		Testing with~\begin{math} \Phi^2v \end{math} in~\eqref{eqn:2-2} and using
		\begin{align*}
			(f(X)-f(Y))^2
			&-(v(X)-v(Y))\big((\Phi^2v)(X)-(\Phi^2v)(Y)\big)\\
			&=v(X)v(Y)(\Phi(X)-\Phi(Y))^2,
		\end{align*}
		we have
		\begin{equation*}
			Q_{u}(f) = \frac{1}{2} \iint v(X)v(Y)(\Phi(X) - \Phi(Y))^{2} K(X - Y) \dd X \dd Y .
		\end{equation*}
		With \begin{math} T = \{(x, t): \lvert x \rvert < 2L, \ \lvert t - a(x) \rvert < 2w\} \end{math}, we split the right-hand
		side into the integral over~\begin{math} T^{2} \end{math} with
		factor~\begin{math} 1/2 \end{math} and the integral
		\begin{equation}\label{eqn:13-66}
			\int_{T} \Phi(X)^{2} v(X) \int_{T^{c}} v(Y)K(X - Y) \dd Y \dd X .
		\end{equation}
		
		\step{The integral on $T^2$}
		The contribution of the term containing \begin{math} \lvert \eta(x) - \eta(x') \rvert^{2} \end{math} is
		bounded by~\begin{math} C \log L/L \end{math}. Indeed, for fixed~\begin{math} X \end{math}
		the part with~\begin{math} \lvert X - Y \rvert < 1 \end{math} contributes at~most
		\begin{math} C L^{-2} \int_{\lvert H \rvert < 1} \lvert H \rvert^{2}K(H) \dd H \end{math}. In the region
		\begin{math} \lvert x - x' \rvert < 1 \le \lvert X - Y \rvert \end{math} we use
		\begin{math} \int_{T_{x'}} \lvert v(x', t') \rvert dt' \le C \end{math},
		where~\begin{math} T_{x'} \end{math} denotes the vertical section
		of~\begin{math} T \end{math}. For \begin{math} 1 \le \lvert x - x' \rvert \le 4L \end{math} the
		contribution at~\begin{math} X \end{math} is at~most
		\begin{math} C L^{-2} \int_{1}^{4L} h^{-1} \, dh \end{math}. We then integrate
		against~\begin{math} \lvert v(X) \rvert \end{math} and use~\eqref{eqn:13-63}. When the two
		\begin{math} \beta \end{math} factors differ, at~least one of the two~points has vertical
		distance at~least~\begin{math} w/2 \end{math} from the graph.
		If~\begin{math} \lvert X - Y \rvert < w/8 \end{math}, both distances are
		at~least~\begin{math} w/4 \end{math}. This part contributes at~most
		\begin{equation*}
			C Lw \, w^{-4} \int_{\lvert H \rvert < w/8}(\lvert H \rvert/w)^{2} K(H) \dd H \le C L w^{-4}.
		\end{equation*}
		For~\begin{math} \lvert X - Y \rvert \ge w/8 \end{math}, one of the factors \begin{math} \lvert v \rvert \end{math}
		is bounded by~\begin{math} C/w^{2} \end{math}, so the contribution is at~most
		\begin{equation*}
			CL w^{-2} \int_{\lvert H \rvert \ge w/8} K(H) \dd H \le CL w^{-3}.
		\end{equation*}
		
		\step{Integration in the vertical variable}
		Write~\begin{math} Y = (x', t') \end{math}. For~\begin{math} \lvert x' \rvert \ge 2L \end{math}, integrate
		\begin{math} v(Y) = \sigma \partial_{t'}u(Y) \end{math} by parts. On the support of the
		cutoff, this portion of the inner integral in~\eqref{eqn:13-66} is bounded in absolute
		value by \begin{math} C \int_{\lvert x' \rvert \ge 2L} \lvert x - x' \rvert^{-3} \dd x' \le C/L^{2} \end{math}.
		Integration against the outer factor with cutoff~\begin{math} \eta \end{math} then gives
		a~bound of~\begin{math} C/L \end{math}. For~\begin{math} \lvert x' \rvert < 2L \end{math}, write
		\begin{math} Y = (x', a(x') \pm s) \end{math} with~\begin{math} s \ge 2w \end{math}. Both signs
		give \begin{math} v(Y) = -\partial_{s} b_{\pm}(x', s) \end{math}.
		For~\begin{math} \xi = x - x' \end{math} and \begin{math} \lvert t - a(x) \rvert \le w \end{math} we have
		\begin{equation*}
			\lvert X - Y \rvert \ge c(\lvert \xi \rvert + s), \qquad
			\lvert \partial_{s} K(X - Y) \rvert \le C(\lvert \xi \rvert + s)^{-4}, \quad
			\lvert \partial_{t} \partial_{s} K(X - Y) \rvert \le C(\lvert \xi \rvert + s)^{-5}.
		\end{equation*}
		Integration by parts in~\begin{math} s \end{math} gives a~boundary term of size
		at~most~\begin{math} CL/w^{3} \end{math} at~\begin{math} s = 2w \end{math}, since
		\begin{math} b_{\pm}(x', 2w) \le C/w \end{math} and
		\begin{math} \int_{\R} (\lvert \xi \rvert + 2w)^{-3} \, d \xi \le C/w^{2} \end{math}. The remaining integrand
		is \begin{math} b_{\pm} \partial_{s} K \end{math}.
		
		For~each~\begin{math} x \end{math} in the support of~\begin{math} \eta \end{math},
		\eqref{eqn:13-63} implies
		\begin{equation*}
			\int \beta((t - a(x))/w)^{2} v(x, t) \dd t = 2 + O(w^{-1}), \quad
			\int_{T_{x}} \lvert t - a(x) \rvert \, \lvert v(x, t) \rvert \dd t \le C \log w .
		\end{equation*}
		To obtain the first identity, integrate \begin{math} v \end{math}
		from~\begin{math} a(x) - w \end{math} to~\begin{math} a(x) + w \end{math} and use the tail
		bound for \begin{math} \lvert t - a(x) \rvert \ge w/2 \end{math}. By the mean value theorem,
		replacing~\begin{math} \beta^{2}v \dd t \end{math}
		by~\begin{math} 2\delta_{a(x)} \end{math} in the integral against
		\begin{math} \partial_{s}K \end{math} introduces an error of at~most
		\begin{equation*}
			CL \int_{2w}^{\infty}\!\!\int_{\R}
			\left(\frac{1/w}{(\lvert \xi \rvert + s)^{4}} +
			\frac{\log w}{(\lvert \xi \rvert + s)^{5}} \right)d \xi \dd s
			\le C L \log w/w^{3} .
		\end{equation*}
		
		\step{Integration along the graph}
		Extend~\begin{math} a \end{math} by its endpoint values. For
		fixed~\begin{math} (x', s) \end{math} and either choice of sign, it remains to estimate
		\begin{equation*}
			\int_{\R} \eta(x)^{2} B_{\pm}(x, x', s) \dd x, \quad
			B_{\pm} = \partial_{s} \frac{c_{2, 1}}
			{[(x - x')^{2} + (a(x) - a(x') \mp s)^{2}]^{3/2}}.
		\end{equation*}
		For a~constant graph, the integral of~\begin{math} B_{\pm} \end{math} without the
		factor~\begin{math} \eta^{2} \end{math} is
		\begin{math} \partial_{s}(2c_{2, 1}/s^{2}) = -4c_{2, 1}/s^{3} \end{math}. When
		\begin{math} \lVert a' \rVert_{\infty} = \tau = o(1) \end{math}, this integral changes by at~most
		\begin{equation*}
			C \tau \int_{\R} \frac{\lvert \xi \rvert}{(\lvert \xi \rvert + s)^{5}} \, d \xi \le C \tau/s^{3}.
		\end{equation*}
		We perform this integration before discarding any contribution of either sign. For
		fixed~\begin{math} \epsilon > 0 \end{math} sufficiently small we use
		\begin{equation*}
			\lvert \eta(x)^{2} - \eta(x')^{2} \rvert \le \epsilon \eta(x')^{2} +
			C_{\epsilon} \min \{1, \lvert \xi \rvert^{2}/L^{2}\}.
		\end{equation*}
		Since \begin{math} \int \lvert B_{\pm} \rvert \dd x \le C/s^{3} \end{math}, we conclude that
		\begin{equation*}
			\int_{\R} \eta^{2} B_{\pm} \dd x
			\le - \frac{c \eta(x')^{2}}{s^{3}}
			+ C \int_{\R} \frac{\min \{1, \lvert \xi \rvert^{2}/L^{2}\}}{(\lvert \xi \rvert + s)^{4}} \, d \xi .
		\end{equation*}
		Integrating the second~term over~\begin{math} \lvert x' \rvert < 2L \end{math}
		and~\begin{math} s \ge 2w \end{math} gives a~bound of
		\begin{equation*}
			CL \left(\int_{2w}^{L} \frac{ds}{sL^{2}}
			+\int_{L}^{\infty} \frac{ds}{s^{3}} \right)
			\le C \log L/L.
		\end{equation*}
		Using \begin{math} 0 \le b_{\pm} \le 2 \end{math} proves \eqref{eqn:13-64}.
		
		Finally, the two supports in~\eqref{eqn:13-65} are disjoint, so
		\begin{math} Q_{u}(f_{i}, f_{j}) = - \iint f_{i}(X)f_{j}(Y)K(X - Y) \dd X \dd Y \end{math}. On these
		supports \begin{math} \lvert X - Y \rvert \ge c(\lvert x - x' \rvert + a_{j}(x) - a_{i}(x)) \end{math}, with the~same bound
		at~\begin{math} x' \end{math}. The result follows by applying
		\begin{math} 2 \eta(x) \eta(x') \le \eta(x)^{2} + \eta(x')^{2} \end{math} and~\eqref{eqn:13-63} and
		using \begin{math} \int_{\R}(\lvert \xi \rvert + D)^{-3} \, d \xi = D^{-2} \end{math}.
	\end{proof}
	
	\step{Consecutive graphs}
	Let \begin{math} a_{1} < \cdots < a_{m_{*}} \end{math} be consecutive graphs of regular zeros,
	meaning that no~other zero lies between them for~\begin{math} \lvert x \rvert \le 2L \end{math}. Assume
	that \eqref{eqn:13-62} holds for~each graph and that the gaps are
	at~least~\begin{math} 20w \end{math}. Write \begin{math} d_{ij} = \lvert a_{j} - a_{i} \rvert \end{math} and
	define
	\begin{equation*}
		P_{i} = \int \eta(x)^{2}
		\sum_{\substack{j = i \pm 1\\ 2j - i \in \{1, \ldots, m_{*}\}}}
		\frac{1}{d_{ij}^{2}} \min \left(1, \frac{d_{j, 2j - i}}{d_{ij}} \right) \dd x .
	\end{equation*}
	The sum includes an adjacent graph only if the next graph in the~same direction also
	belongs to the list. For~\begin{math} s \end{math} between \begin{math} d_{ij} \end{math}
	and \begin{math} d_{ij} + \min (d_{ij}, d_{j, 2j - i}) \end{math}, the sign beyond the adjacent
	graph is opposite to that in the intervening interval. Hence the corresponding
	\begin{math} b_{\pm} \end{math} is at~least one. Since~\begin{math} s \le 2d_{ij} \end{math},
	\textbf{\cref{lem:13-12}} gives
	\begin{equation}\label{eqn:13-67}
		Q_{u}(f_{i}) \le C E - cP_{i}, \qquad
		E = \frac{\log L}{L} + \frac{L \log w}{w^{3}}.
	\end{equation}
	
	\begin{lemma}\label{lem:13-13}
		Let \begin{math} L = r(\log r)^{100} \end{math} and
		\begin{math} w = r/(\log r)^{500} \end{math}. Suppose that
		\begin{math} a_{1} < \cdots < a_{m_{*}} \end{math} are consecutive graphs
		over~\begin{math} \lvert x \rvert \le 2L \end{math} with \begin{math} \lvert a_{i}(0) \rvert \le 2r \end{math},
		slopes \begin{math} o(1) \end{math} and gaps at~least~\begin{math} 20w \end{math}. Suppose
		the preceding test estimates hold with uniform constants. If
		\begin{math} \mathrm{ind}(u) \le I \end{math}, then~\begin{math} m_{*} \le C(I) \end{math}
		for large~\begin{math} r \end{math}.
	\end{lemma}
	
	\begin{proof}
		Write \begin{math} d_{i} = a_{i + 1} - a_{i} \end{math}, and define
		\begin{equation*}
			W_{i} = \int \eta^{2} d_{i}^{-2} \dd x, \qquad
			K_{ij} = \int \frac{\eta^{2}}{(a_{j} - a_{i})^{2}} \dd x \quad (i < j).
		\end{equation*}
		In~particular \begin{math} W_{i} = K_{i, i + 1} \end{math}. On~\begin{math} \lvert x \rvert \le r \end{math}
		we have~\begin{math} d_{i} \le 6r \end{math} and~\begin{math} \eta = 1 \end{math}. Hence
		\begin{equation*}
			W_{i} \ge c_{0}/r, \qquad
			rE \le C(\log r)^{-99} + C r^{-1}(\log r)^{1601} = o(1).
		\end{equation*}
		We use the estimates \begin{math} Q_{u}(f_{i}) \le CE - cP_{i} \end{math} and
		\begin{math} \lvert Q_{u}(f_{i}, f_{j}) \rvert \le C K_{ij} \end{math} from~\eqref{eqn:13-67}
		and~\eqref{eqn:13-65}.
		
		We claim that
		\begin{align*}
			P_{i} &\ge c_{1}W_{i} \min \{1, (W_{i}/W_{i + 1})^{1/2}\}
			& &(i + 2 \le m_{*}),\\
			P_{i + 1} &\ge c_{1}W_{i} \min \{1, (W_{i}/W_{i - 1})^{1/2}\}
			& &(i \ge 2).
		\end{align*}
		For the first~inequality, take
		\begin{math} \tau = \min \{1, (W_{i}/(2W_{i + 1}))^{1/2}\} \end{math}. Then
		\begin{equation*}
			\int_{\{d_{i + 1} < \tau d_{i}\}} \eta^{2}d_{i}^{-2} \dd x
			\le \tau^{2} W_{i + 1} \le W_{i}/2, \qquad
			P_{i} \ge \tau W_{i}/2.
		\end{equation*}
		Reversing the order gives the second~inequality. For~every nonempty subset
		\begin{math} A \subset \{i, \ldots, j - 1\} \end{math} we also have
		\begin{equation*}
			K_{ij} \le \min_{k \in A} W_{k}, \qquad
			K_{ij} \le \lvert A \rvert^{-3} \sum_{k \in A}W_{k}.
		\end{equation*}
		Indeed, \begin{math} a_{j} - a_{i} \ge \sum_{k \in A}d_{k} \end{math}, and the second bound follows
		from the convexity of~\begin{math} t^{-2} \end{math} for~\begin{math} t > 0 \end{math}.
		
		Fix~\begin{math} \epsilon > 0 \end{math}. We claim that whenever~\begin{math} m_{*} \end{math}
		is sufficiently large in terms of~\begin{math} I, \epsilon \end{math}, we can
		choose~\begin{math} I + 1 \end{math} indices such~that
		\begin{equation*}
			P_{i} \ge c_{2}/r, \qquad K_{ij} \le \epsilon \sqrt{P_{i}P_{j}}
			\quad \text{for any two chosen indices }i < j .
		\end{equation*}
		First consider the indices \begin{math} 2 \le i \le m_{*} - 2 \end{math} satisfying
		\begin{math} \max (W_{i - 1}, W_{i + 1}) \le 2W_{i} \end{math}. For~each such index both
		\begin{math} P_{i} \end{math} and~\begin{math} P_{i + 1} \end{math} are
		at~least~\begin{math} c_{3}W_{i} \end{math}. If there are
		at~least~\begin{math} (q - 1)^{2} + 1 \end{math} such indices, the corresponding weights contain
		a~monotone subsequence of length \begin{math} q \end{math} by the Erd\H{o}s--Szekeres
		theorem. If~necessary, reverse the order, replace \begin{math} t \end{math}
		by~\begin{math} -t \end{math} and change each~\begin{math} \sigma \end{math}
		to~\begin{math} -\sigma \end{math}. For~\begin{math} \widetilde{u}(x,t) = u(x,-t) \end{math} we have
		\begin{math} (-\sigma)\widetilde{u}_{t}(x,t) = \sigma u_{t}(x,-t) \end{math}.
		Since~\begin{math} \beta \end{math} is even, this change of coordinates preserves the tests.
		We may then write \begin{math} i_{1} < \cdots < i_{q} \end{math} with
		\begin{math} W_{i_{1}} \le \cdots \le W_{i_{q}} \end{math}. For~\begin{math} a < b \end{math},
		taking \begin{math} A = \{i_{k}:a \le k < b\} \end{math} gives
		\begin{equation*}
			K_{i_{a} i_{b}} \le
			\min \{W_{i_{a}}, (b - a)^{-2}W_{i_{b}}\}
			\le \frac{\sqrt{P_{i_{a}}P_{i_{b}}}}{c_{3}(b - a)} .
		\end{equation*}
		Take every~\begin{math} h \end{math}th term starting with the first, where
		\begin{math} h \ge 1/(c_{3} \epsilon) \end{math} is an integer
		and~\begin{math} q = 1 + Ih \end{math}.
		
		Otherwise the number of such indices is bounded in terms
		of~\begin{math} I, \epsilon \end{math}. As~\begin{math} m_{*} \end{math} grows, we can find
		an arbitrarily long interval of consecutive interior indices each of which has a~neighbor
		with more~than twice its weight. Starting in the middle, move to such a~neighbor. Each
		subsequent move must be in the~same direction, since the preceding weight is smaller.
		Reversing the order if~necessary, we obtain a~sequence of consecutive indices of any
		prescribed length with~\begin{math} W_{i + 1} > 2W_{i} \end{math}. Discard the first two and
		last two indices. For the remaining indices \begin{math} i < j \end{math},
		\begin{equation*}
			P_{i} \ge c_{1} W_{i - 1}, \qquad
			P_{i} \ge c_{1} W_{i}^{3/2}W_{i + 1}^{-1/2}, \qquad
			K_{ij} \le W_{i} .
		\end{equation*}
		For~\begin{math} j - i \ge 2 \end{math} this implies
		\begin{equation*}
			\frac{K_{ij}^{2}}{P_{i}P_{j}}
			\le C \frac{(W_{i}W_{i + 1})^{1/2}}{W_{j - 1}}
			\le C \, 2^{-(j - i - 2)} .
		\end{equation*}
		It suffices, then, to select every~\begin{math} h' \end{math}th index
		with~\begin{math} h' \end{math} sufficiently large.
		
		Normalize the selected tests by setting \begin{math} g_{i} = f_{i}/\sqrt{P_{i}} \end{math}. The
		estimates for the tests, together with~\begin{math} rE = o(1) \end{math}, give
		\begin{equation*}
			Q_{u}(g_{i}) \le -c + o(1), \qquad \lvert Q_{u}(g_{i}, g_{j}) \rvert \le C \epsilon + o(1).
		\end{equation*}
		First choose~\begin{math} \epsilon \end{math} so~that
		\begin{math} CI \epsilon < c/4 \end{math} and then take~\begin{math} r \end{math}
		sufficiently large. For~any real coefficients we obtain
		\begin{equation*}
			Q_{u} \left(\sum_{i} b_{i} g_{i} \right)
			\le \big(-c + CI \epsilon + o(1) \big) \sum_{i} b_{i}^{2}
			\le - \frac{c}{2} \sum_{i} b_{i}^{2},
		\end{equation*}
		since~\begin{math} 2\lvert b_i b_j\rvert\le b_i^2+b_j^2 \end{math}. This contradicts
		\eqref{eqn:2-9} for the~\begin{math} I+1 \end{math} Lipschitz tests~\begin{math} g_i \end{math}.
	\end{proof}
	
	\begin{lemma}\label{lem:13-14}
		Let~\begin{math} \Lambda \end{math} be as~in~\textbf{\cref{lem:13-11}}. Set
		\begin{math} r_{*} = r/(\log r)^{300} \end{math} and take~\begin{math} L, w \end{math}
		as~in~\textbf{\cref{lem:13-13}}. Consider disjoint complete regular zero~curves whose
		minimum distances to~\begin{math} \Lambda \end{math} are attained at a~common center and
		lie in~\begin{math} [r_{*}, r] \end{math}. Under the preceding bounds on tangents and local
		graphs, there are at~most~\begin{math} C(I) \end{math} such curves for~all sufficiently
		large~\begin{math} r \end{math}.
	\end{lemma}
	
	\begin{proof}
		Take any finite subfamily and place its common center at the~origin. On each~curve choose
		a~minimizing point~\begin{math} P \end{math} with~\begin{math} \lvert P \rvert \le r \end{math}.
		Starting there, follow the curve for a~distance~\begin{math} 100L \end{math} in
		each~direction. Both arcs remain at distance at~least~\begin{math} r_{*} \end{math}
		from~\begin{math} \Lambda \end{math}. The unit~tangent varies
		by~\begin{math} o(1) \end{math} along these arcs, so the projection on the initial
		tangent~line is strictly increasing. In~particular, a~closed~curve cannot complete
		a~circuit in this interval.
		
		Choose the horizontal direction along the initial tangent to~one of the curves.
		Over~\begin{math} \lvert x \rvert \le 50L \end{math} the corresponding arc is a~graph of
		slope~\begin{math} o(1) \end{math} and height at~most~\begin{math} r + o(L) \end{math}.
		Write~\begin{math} v \end{math} for the initial unit~tangent to any other curve. The
		points at signed arclengths~\begin{math} \pm20L \end{math} on this curve are
		\begin{equation*}
			P \pm 20Lv + o(L).
		\end{equation*}
		The intervening arc lies in~\begin{math} \lvert x \rvert < 50L \end{math} and misses the first~graph.
		Its endpoints are therefore on the~same side of that graph. This
		gives~\begin{math} 20L \lvert v_{2} \rvert \le 2r + o(L) \end{math},
		whence~\begin{math} \lvert v_{2} \rvert = o(1) \end{math} uniformly. Thus every selected arc is a~graph
		over~\begin{math} \lvert x \rvert \le 10L \end{math} with slope~\begin{math} o(1) \end{math} and
		height~\begin{math} o(L) \end{math}. At~\begin{math} x = 0 \end{math} the heights are
		bounded by~\begin{math} 2r \end{math}.
		
		Order the graphs from bottom to top and split the list at each gap containing a~point
		of~\begin{math} \Lambda \end{math} in~\begin{math} \lvert x \rvert \le 9L \end{math}. This gives
		at~most~\begin{math} I + 2 \end{math} blocks. In a~block containing at~least two~graphs,
		denote the lowest and highest graphs by~\begin{math} a_{-} \end{math}
		and~\begin{math} a_{+} \end{math}. The region
		\begin{equation*}
			\{(x, t): \lvert x \rvert \le 9L, \ a_{-}(x) \le t \le a_{+}(x)\}
		\end{equation*}
		contains no center. In the portion where~\begin{math} \lvert x \rvert \le 8L \end{math}, every point
		has distance at~least~\begin{math} r_{*} \end{math} from~\begin{math} \Lambda \end{math}. To
		see this, join the point to any center by a~segment. The segment first meets either an
		extreme graph, at~least~\begin{math} r_{*} \end{math} from the center, or a~vertical side,
		at~least~\begin{math} L \end{math} from the point.
		
		We must also account for the other zeros between these graphs. From any interior zero
		with~\begin{math} \lvert x \rvert \le 4L \end{math}, follow the regular zero~curve for a~length
		\begin{math} 3L \end{math} in each~direction. By local uniqueness it cannot cross either
		extreme graph, and~\begin{math} \lvert x \rvert \le 7L \end{math} throughout. Continuation is possible
		since every accumulation point in this compact region is a~regular graph point.
		If~\begin{math} v \end{math} is the initial unit~tangent, the vertical displacement over
		a~length \begin{math} 3L \end{math} is~\begin{math} 3Lv_{2} + o(L) \end{math}. All heights in
		this region are~\begin{math} o(L) \end{math}, so \begin{math} \lvert v_{2} \rvert = o(1) \end{math} at
		every such zero. Thus every~zero between the extreme graphs
		with~\begin{math} \lvert x \rvert \le 2L \end{math} lies on a~graph
		over~\begin{math} [-2L, 2L] \end{math} passing through~\begin{math} x = 0 \end{math}. Indeed,
		we can continue the graph in~\begin{math} x \end{math}, since the horizontal component of
		the tangent has absolute value at~least~\begin{math} 1/2 \end{math}
		for~\begin{math} \lvert x \rvert \le 4L \end{math}.
		
		Since~\begin{math} t/(\log t)^{5} \end{math} is increasing for large~\begin{math} t \end{math},
		the local graph radius at each of these zeros satisfies
		\begin{equation*}
			\frac{\rho}{(\log \rho)^{5}}
			\ge \frac{r_{*}}{(\log r_{*})^{5}}
			\ge \frac{r}{(\log r)^{305}} > 1000w .
		\end{equation*}
		On any vertical line the separation of~two distinct graphs is
		at~least~\begin{math} 20w \end{math}. Otherwise both~points would lie on the single local
		graph of radius~\begin{math} 1000w \end{math} about the first. Its slope over the tangent
		line is~\begin{math} o(1) \end{math}, so its horizontal projection is injective.
		Separation at~\begin{math} x = 0 \end{math} makes the full list finite. It consists of
		consecutive graphs satisfying \begin{math} \lvert a_{i}(0) \rvert \le 2r \end{math}. The local~graph
		property in the full plane gives \eqref{eqn:13-62} even at the two vertical sides. By
		\textbf{\cref{lem:13-13}} the number of graphs is at~most~\begin{math} C(I) \end{math}.
		Summing over the blocks proves the assertion.
	\end{proof}
	
	\step{Curves with widely separated minimum distances}
	For~\begin{math} X \in \R^{2} \end{math} let \begin{math} \rho(X) = \dist (X, \Lambda) \end{math}.
	Recall that the points of~\begin{math} \Lambda \end{math} are zeros. Consider first
	a~complete regular zero~curve \begin{math} \Gamma \end{math} with
	\begin{math} \min_{\Gamma} \rho = r \end{math} large. Choose a~minimizing
	point~\begin{math} P \end{math} and a~nearest center~\begin{math} z \in \Lambda \end{math}.
	After a~rigid motion we have~\begin{math} z = 0 \end{math}
	and~\begin{math} P = (0, r) \end{math}, and the tangent at~\begin{math} P \end{math} is
	horizontal, since~\begin{math} \lvert X - z \rvert \ge r \end{math} along the curve with equality
	at~\begin{math} P \end{math}. Use \begin{math} L = r(\log r)^{100} \end{math} and now
	\begin{math} w = r/(\log r)^{10} \end{math}. The estimate for the change of the tangent
	in~\textbf{\cref{lem:13-11}} yields a~graph~\begin{math} t = a(x) \end{math}
	on~\begin{math} \lvert x \rvert \le 3L \end{math} with~\begin{math} a(0) = r \end{math},
	\begin{math} \lvert a' \rvert = o(1) \end{math}. A~closed curve cannot return
	to~\begin{math} P \end{math} during this construction, since its horizontal coordinate is
	strictly monotone on the arc. The local~graph radius is
	at~least~\begin{math} 100w \end{math} at each of these points, so \eqref{eqn:13-62} holds.
	
	We claim that the function in~\textbf{\cref{lem:13-12}} satisfies
	\begin{equation}\label{eqn:13-68}
		Q_{u}(f) \le - \frac{c}{r(\log r)^{14}}, \qquad
		\lVert f \rVert_{1} \le CL, \qquad
		\supp f \subset B_{4L}(z) \setminus B_{r/2}(z).
	\end{equation}
	The support assertion follows from the minimum distance and the graph description. To prove
	the first~inequality, write~\begin{math} \ell = \log r \end{math}
	and~\begin{math} t_{*} = r/\ell^{2} \end{math}. By~\eqref{eqn:1-11} and~\eqref{eqn:13-14},
	\begin{equation*}
		\mu(B_{r/8}(z)) \ge cr, \qquad
		\sum_{p \in \Lambda} \mu(B_{2t_{*}}(p))
		\le C(I + 1)t_{*} \sqrt{\ell} = o(r).
	\end{equation*}
	On the set of points at distance greater than~\begin{math} t_{*} \end{math}
	from~\begin{math} Z \end{math}, the integral of~\begin{math} h \end{math}
	over~\begin{math} B_{r/8}(z) \end{math} is at~most \begin{math} Cr^{2}/t_{*}^{2} = o(r) \end{math}
	by~\eqref{eqn:4-3}. Thus there is a~zero~\begin{math} P_{*} \end{math}
	in~\begin{math} B_{r/4}(z) \end{math} with \begin{math} \rho(P_{*}) \ge t_{*} \end{math}.
	By~\textbf{\cref{lem:13-11}}, the zeros near~\begin{math} P_{*} \end{math} form a~single
	graph of radius~\begin{math} c r/\ell^{7} \end{math}. On opposite sides of the graph there
	are disks of radius~\begin{math} c' r/\ell^{7} \end{math} on which~\begin{math} u \end{math}
	has opposite signs. Indeed, to locate their centers, move a~quarter of the radius
	from~\begin{math} P_{*} \end{math} in the two normal directions and use the slope~bound.
	Regularity of the zero gives the change of sign. Both disks lie
	in~\begin{math} B_{r/3}(z) \end{math}. Choose the disk on
	which~\begin{math} \sigma u > 0 \end{math}.
	
	Throughout this disk~\begin{math} \eta(x) = 1 \end{math} and
	\begin{math} r/2 \le a(x) - t \le 2r \end{math} for large~\begin{math} r \end{math}. Thus
	\begin{math} b_{-}(x, a(x) - t) \ge 1 \end{math}. Since the change of variables
	\begin{math} (x, t) \mapsto
		(x, a(x) - t) \end{math} preserves area, the contribution of this disk to the integral
	subtracted in~\eqref{eqn:13-64} is at~least
	\begin{equation*}
		c \, r^{-3}(r/\ell^{7})^{2} = \frac{c}{r \ell^{14}} .
	\end{equation*}
	The error in that estimate is
	\begin{math} O(1/(r \ell^{99}) + \ell^{131}/r^{2}) = o(1/(r \ell^{14})) \end{math}. This
	proves~\eqref{eqn:13-68}.
	
	Fix a~center~\begin{math} z \end{math}. Suppose that~\begin{math} I + 1 \end{math} curves
	have this nearest center and that their ordered minima
	\begin{math} r_{1} < \cdots < r_{I + 1} \end{math} satisfy
	\begin{math} r_{i} < r_{j}/(\log r_{j})^{300} \end{math} whenever~\begin{math} i < j \end{math}. For
	\begin{math} \ell_{i} = \log r_{i} \end{math}, denote the tests constructed above
	by~\begin{math} f_{i} \end{math} and put
	\begin{math} g_{i} = (r_{i}\ell_{i}^{14})^{1/2}f_{i} \end{math}. When~\begin{math} r_{1} \end{math} is
	large, the supports of~\begin{math} f_{i}, f_{j} \end{math} are separated by
	at~least~\begin{math} r_{j}/4 \end{math} for~\begin{math} i < j \end{math}.
	By polarization of~\eqref{eqn:2-3} and disjointness of the supports, we have
	\begin{equation*}
		\lvert Q_{u}(f_{i},f_{j}) \rvert
		= \left\lvert \iint f_{i}(X) f_{j}(Y) K(X-Y) \dd X \dd Y \right\rvert
		\le C r_{j}^{-3} \lVert f_{i} \rVert_{1} \lVert f_{j} \rVert_{1}.
	\end{equation*}
	Then by~\eqref{eqn:13-68},
	\begin{equation*}
		Q_{u}(g_{i}) \le -c, \qquad
		\lvert Q_{u}(g_{i}, g_{j}) \rvert \le
		C(r_{i}\ell_{i}^{14}r_{j}\ell_{j}^{14})^{1/2}r_{j}^{-3}
		(r_{i}\ell_{i}^{100})(r_{j}\ell_{j}^{100})
		\le C\ell_{j}^{214}(r_{i}/r_{j})^{3/2} \le C\ell_j^{-236}=o(1).
	\end{equation*}
	As~in~\textbf{\cref{lem:13-13}} these functions span a~negative definite subspace of
	dimension~\begin{math} I + 1 \end{math}, which is impossible.
	
	Consider any finite~family of complete regular zero~curves with a~common nearest center and
	with minimum distances exceeding a sufficiently large fixed~\begin{math} r_{0}(I) \end{math}.
	Choose the largest minimum \begin{math} r \end{math}, remove all curves with minima in
	\begin{math} [r/(\log r)^{300}, r] \end{math} and repeat. The preceding estimate allows
	at~most~\begin{math} I \end{math} steps, each of which removes
	at~most~\begin{math} C(I) \end{math} curves by~\textbf{\cref{lem:13-14}}. Since there are
	at~most~\begin{math} I + 1 \end{math} centers, the total number of disjoint curves of this
	kind is bounded by~\begin{math} C(I) \end{math}.
	
	\subsection{The estimate at infinity in the plane}\label{subsec:13-17}
	\begin{lemma}\label{lem:13-15}
		In~dimension two, for~each fixed solution and fixed center,
		\begin{equation*}
			\limsup_{R \to \infty}R^{-1}V_{z}(R) \le C(I).
		\end{equation*}
	\end{lemma}
	\begin{proof}
		For a~constant solution~\begin{math} V_{z}(R) = 0 \end{math}.
		Assume that~\begin{math} u \end{math} is nonconstant.
		\step{The ends}
		Increase~\begin{math} r_{0}(I) \end{math} so~that \begin{math} \lvert Du \rvert \ge c(I) > 0 \end{math} on
		\begin{math} Z \cap \{\rho \ge r_{0}\} \end{math} by~\textbf{\cref{lem:13-11}}. The length of
		\begin{math} Z \cap \{r_{0} \le \rho \le 2r_{0}\} \end{math} is
		at~most~\begin{math} C(I) \end{math}. Indeed, at~most~\begin{math} I + 1 \end{math} balls of
		radius~\begin{math} 2r_{0} \end{math} cover this region. By the uniform Hessian~bound and
		the lower~bound on the gradient, the zeros within distance~\begin{math} c'(I) \end{math}
		of any zero in the region lie on a~single graph of slope at~most one. Cover the zeros by
		balls of half this radius. An area comparison for disjoint smaller balls bounds the number
		required.
		
		By the coarea~formula and~\begin{math} \lvert \nabla_{Z} \rho \rvert \le 1 \end{math}
		almost everywhere, we have
		\begin{equation*}
			\int_{r_{0}}^{2r_{0}} \#(Z \cap \{\rho = b\}) \dd b
			\le \HH^{1}(Z \cap \{r_{0} \le \rho \le 2r_{0}\}) \le C(I).
		\end{equation*}
		Hence we can choose~\begin{math} b \in (r_{0}, 2r_{0}) \end{math} with
		\begin{math} \#(Z \cap \{\rho = b\}) \le C(I) \end{math}.
		By Sard's theorem we may also take~\begin{math} b \end{math} to be a~regular value
		of each distance~function to a~center, restricted to the smooth curves in this region.
		Even at an intersection with more~than one nearest center, transversality determines which
		inequalities~\begin{math} \lvert X - p \rvert > b \end{math} hold locally on either~side. At~most two arcs
		can therefore meet at each intersection.
		
		The part of~\begin{math} Z \end{math} outside~\begin{math} \{\rho \le b\} \end{math} is
		a~regular embedded one-dimensional manifold, relatively closed in this open region. The
		arcs can have finite endpoints only at the intersections just listed. At any other finite
		accumulation point the zeros lie on a~single smooth~graph and the arc continues along that
		graph.
		
		On any compact subset of~\begin{math} \{\rho \ge b\} \end{math}, finitely many regular
		graph charts cover the zeros, so the zero~set there has finite~length. An injective
		unit-speed arc can spend only finite arclength in such a~set. In~particular, an infinite
		end cannot return infinitely often to a~fixed~ball. Each excursion beyond the concentric
		ball of twice~the~radius and back would require a~fixed positive length inside the larger
		ball.
		
		Consequently, components whose closures miss the boundary are complete and proper
		in~the~plane and attain their minimum distance to~\begin{math} \Lambda \end{math}.
		By the count following~\eqref{eqn:13-68}, their number is at~most~\begin{math} C(I) \end{math}.
		Every noncompact component has at~most two ends by arclength parametrization.
		Hence at~most~\begin{math} C(I) \end{math} ends tend to~infinity.
		
		\step{Length on an end}
		Fix a~solution. The finite set~\begin{math} \Lambda \end{math} is bounded. Translate the
		center of observation to the~origin and parametrize a~proper end
		\begin{math} \gamma(s) \end{math} by arclength. Then
		\begin{math} \rho(\gamma(s))/\lvert \gamma(s) \rvert \to 1 \end{math}. Fix any
		small~\begin{math} \epsilon > 0 \end{math}. Sufficiently far along the end, the tangent
		varies by at~most~\begin{math} \epsilon \end{math} on every forward interval of length
		\begin{math} c \lvert \gamma(s) \rvert \end{math} by~\textbf{\cref{lem:13-11}}, where
		\begin{math} 0 < c < \min (1/10, c_{0}/2) \end{math} is fixed. To avoid summing errors over
		successive intervals, we estimate the radial component of the tangent.
		
		Write~\begin{math} r = \lvert \gamma(s) \rvert \end{math},
		\begin{math} p(s) = \gamma(s) \cdot \gamma'(s)/r \end{math}.
		If~\begin{math} p(s) \ge 0 \end{math}, then for~\begin{math} 0 \le t \le c \end{math} the
		bounds \begin{math} \lvert \gamma(s + tr) - \gamma(s) - tr \gamma'(s) \rvert \le \epsilon tr \end{math} and
		\begin{math} \lvert \gamma'(s + tr) - \gamma'(s) \rvert \le \epsilon \end{math} imply
		\begin{equation*}
			p(s + tr) \ge \frac{p(s) + t}{\sqrt{1 + 2tp(s) + t^{2}}} - C \epsilon .
		\end{equation*}
		For~\begin{math} F(t,p) = (p + t)/\sqrt{1 + 2tp + t^{2}} \end{math} we have
		\begin{equation*}
			\partial_{t} F = \frac{1 - p^{2}}{(1 + 2tp + t^{2})^{3/2}}, \qquad
			\partial_{p} F = \frac{1 + tp}{(1 + 2tp + t^{2})^{3/2}} > 0
			\quad (0 \le p \le 1, \ 0 \le t \le c).
		\end{equation*}
		Hence~\begin{math} F(c,p) - p \ge 7c/(16(1 + c)^{3}) =: c_{1} > 0 \end{math}
		for~\begin{math} 0 \le p \le 3/4 \end{math}. Choose
		\begin{math} C \epsilon < \min (c_{1}/2, 1/4) \end{math}. We can find arbitrarily large parameter
		values with~\begin{math} p(s) \ge 0 \end{math},
		since~\begin{math} \lvert \gamma(s) \rvert \to \infty \end{math}. Starting at such a~value, iterate with
		increments~\begin{math} c \lvert \gamma(s) \rvert \end{math}. After finitely many steps the values
		at~all subsequent endpoints are at~least~\begin{math} 3/4 \end{math}.
		Hence~\begin{math} p \ge 1/2 \end{math} on each intervening interval.
		Since~\begin{math} d \lvert \gamma \rvert/ds = p \end{math}, each such tail has length
		at~most~\begin{math} 2R \end{math} in~\begin{math} B_{R} \end{math}.
		
		For the fixed solution the initial compact arcs and the compact components have finite
		total length. Putting~\begin{math} Z_{b} = Z \cap \{\rho > b\} \end{math}, we obtain
		\begin{equation}\label{eqn:13-69}
			\HH^{1}(Z_{b} \cap B_{R}) \le C(I)R + C_{u}
			\qquad (R \ge 1).
		\end{equation}
		
		\step{From length to variation}
		By~\eqref{eqn:4-3} the region~\begin{math} \mathcal C=\{\lvert u\rvert<\sqrt{2/3}\} \end{math} lies
		within distance~\begin{math} C(I) \end{math} of~\begin{math} Z \end{math}. Outside a~fixed bounded region depending on the solution, take
		disjoint balls of a~fixed small radius centered at zeros. By the local~graph property,
		each~ball contains at~least a~fixed positive length of~\begin{math} Z_{b} \end{math}. Choose
		a~maximal such family with centers in~\begin{math} B_{3R} \end{math}. By~\eqref{eqn:13-69}
		the number of balls is at~most~\begin{math} C(I) R + C_{u} \end{math}. Fixed enlargements
		cover the transition region in~\begin{math} B_{2R} \end{math} outside the bounded region.
		Applying the integral estimate in~\textbf{\cref{subsec:13-3}} with~\begin{math} E=B_R \end{math}
		and~\begin{math} b_0=R \end{math}, by~\eqref{eqn:13-14} and~\begin{math} h\le C \end{math} we have
		\begin{equation*}
			V_0(R)\le 2\int_{B_{2R}\cap\mathcal C}h + C R^{-1}\overline V(R)
			\le C(I)R + C_u + C(I)\sqrt{\ell(R)}.
		\end{equation*}
		Dividing by~\begin{math} R \end{math} and taking the upper limit proves the lemma.
	\end{proof}
	
	\begin{proof}[Completion of the proof of~\textbf{\cref{thm:1-2}}]
		It remains to prove part~(i) when~\begin{math} N = 2 \end{math}. By~\eqref{eqn:13-12}
		with~\begin{math} b = 2 \end{math}, \eqref{eqn:13-14} and \textbf{\cref{lem:13-15}}, at
		a~fixed zero~\begin{math} z \end{math} we have
		\begin{equation*}
			L_{\infty} = \lim_{R \to \infty} \frac{J_{z}(R)}{R \log R}
			\le C\limsup_{R \to \infty} \frac{V_{z}(3R)}{R} \le C(I).
		\end{equation*}
		By~\textbf{\cref{lem:13-1}}, \begin{math} \overline{V}(R) \le C(I)R \end{math}
		for~every~\begin{math} R \ge 1 \end{math}. Then~\eqref{eqn:1-9} and~\eqref{eqn:1-10} follow
		from~\eqref{eqn:13-2}.
	\end{proof}

	\section*{Acknowledgments} 
	C. Gui, W. Yang and M. Zhao were supported by the National Natural Science Foundation of China (Grant No. 12531010). C. Gui was also supported by University of Macau research grants CPG2024-00016-FST, CPG202500032-FST, CPSRG20263-0002711-FST, MYRG-GRG2023- 00139-FST-UMDF, UMDF Professorial Fellowship of Mathematics, Macao SAR FDCT0003/2023/RIA1 and Macao SAR FDCT0024/2023/RIB1.  The research of Q. Li is supported by the National Natural Science Foundation of China (Grant Nos. 12522109 and 12471105) and the National Key R\&D Program of China
	(Grant No. 2022YFA1006900). The research of W. Yang is partially supported
	by National Key R\&D Program of China 2022YFA1006800, FDCT No. 0070/2024/RIA1, Multi-Year
	Research Grant No. MYRG-GRG2026-00034-FSC, MYRG-GRG202500051-FST and UMDF-TISF/2025/006/FST. M. Zhao was also supported by the Sichuan Province Science and Technology Program (Grant No. 2025ZYD0157).
	
	\begin{samepage}
		\noindent\textbf{Declaration of AI usage}
		The authors used ChatGPT 6.3 Astra to help explore the proof. The authors independently verified theorem statements and proofs and take full responsibility
		for the contents of the paper.
		
	\end{samepage}
	
	\begingroup
	\linespread{1.145}\selectfont
	
	\endgroup

\begin{thebibliography}{99}
		\bibitem{AlbertiBouchitteSeppecher1998}
		G.~Alberti, G.~Bouchitt\'e, and P.~Seppecher,
		\emph{Phase transition with the line-tension effect},
		Arch. Ration. Mech. Anal. \textbf{144} (1998), no.~1, 1--46.
		\href{https://doi.org/10.1007/s002050050111}{doi:10.1007/s002050050111}.
		
		\bibitem{AllenCahn1979}
		S.~M.~Allen and J.~W.~Cahn,
		\emph{A microscopic theory for antiphase boundary motion and its application to antiphase domain coarsening},
		Acta Metall. \textbf{27} (1979), no.~6, 1085--1095.
		\href{https://doi.org/10.1016/0001-6160(79)90196-2}{doi:10.1016/0001-6160(79)90196-2}.
		
		\bibitem{AC2000}
		L.~Ambrosio and X.~Cabr\'e,
		\emph{Entire solutions of semilinear elliptic equations in $\R^3$ and a conjecture of De Giorgi},
		J. Amer. Math. Soc. \textbf{13} (2000), no.~4, 725--739.
		\href{https://doi.org/10.1090/S0894-0347-00-00345-3}{doi:10.1090/S0894-0347-00-00345-3}.
		
		\bibitem{BC}
		P. B\'erard and P. Castillon,
		\emph{Inverse spectral positivity for surfaces}, Rev. Mat.
		Iberoam. \textbf{30} (2014), 1237--1264.
		\href{https://arxiv.org/abs/1111.5928}{arXiv:1111.5928}.
		
		\bibitem{CC}
		X.~Cabr\'e and E.~Cinti,
		\emph{Energy estimates and 1-D symmetry for nonlinear equations involving
			the half-Laplacian},
		Discrete Contin. Dyn. Syst. \textbf{28} (2010), no.~3, 1179--1206.
		\href{https://arxiv.org/abs/1004.2866}{arXiv:1004.2866}.
		
		\bibitem{CabreCinti}
		X.~Cabr\'e and E.~Cinti,
		\emph{Sharp energy estimates for nonlinear fractional diffusion equations},
		Calc. Var. Partial Differential Equations \textbf{49} (2014), 233--269.
		\href{https://arxiv.org/abs/1207.6194}{arXiv:1207.6194}.
		
		\bibitem{CCSCones}
		X.~Cabr\'e, E.~Cinti, and J.~Serra,
		\emph{Stable $s$-minimal cones in $\R^3$ are flat for $s\sim1$},
		J. Reine Angew. Math. \textbf{764} (2020), 157--180.
		\href{https://arxiv.org/abs/1710.08722}{arXiv:1710.08722}.
		
		\bibitem{CabreCintiSerra2025}
		X.~Cabr\'e, E.~Cinti, and J.~Serra,
		\emph{Stable solutions to the fractional Allen--Cahn equation in the nonlocal perimeter regime},
		Amer. J. Math. \textbf{147} (2025), no.~4, 957--1024.
		\href{https://arxiv.org/abs/2111.06285}{arXiv:2111.06285}.
		
		\bibitem{CabreErnetaFelipe2024}
		X.~Cabr\'e, I.~U.~Erneta, and J.-C.~Felipe-Navarro,
		\emph{A Weierstrass extremal field theory for the fractional Laplacian},
		Adv. Calc. Var. \textbf{17} (2024), no.~4, 1067--1093.
		\href{https://doi.org/10.1515/acv-2022-0099}{doi:10.1515/acv-2022-0099}.
		
		\bibitem{CabreSerra2016}
		X.~Cabr\'e and J.~Serra,
		\emph{An extension problem for sums of fractional Laplacians and 1-D symmetry of phase transitions},
		Nonlinear Anal. \textbf{137} (2016), 246--265.
		\href{https://doi.org/10.1016/j.na.2015.12.014}{doi:10.1016/j.na.2015.12.014}.
		
		\bibitem{CabreSire2014}
		X.~Cabr\'e and Y.~Sire,
		\emph{Nonlinear equations for fractional Laplacians, I: Regularity, maximum principles, and Hamiltonian estimates},
		Ann. Inst. H. Poincar\'e C Anal. Non Lin\'eaire \textbf{31} (2014), no.~1, 23--53.
		\href{https://arxiv.org/abs/1012.0867}{arXiv:1012.0867}.
		
		\bibitem{CabreSire2015}
		X.~Cabr\'e and Y.~Sire,
		\emph{Nonlinear equations for fractional Laplacians II: existence, uniqueness, and qualitative properties of solutions},
		Trans. Amer. Math. Soc. \textbf{367} (2015), no.~2, 911--941.
		Numbering follows the preprint version at
		\href{https://arxiv.org/abs/1111.0796v1}{arXiv:1111.0796v1}.
		
		\bibitem{CabreSola2005}
		X.~Cabr\'e and J.~Sol\`a-Morales,
		\emph{Layer solutions in a half-space for boundary reactions},
		Comm. Pure Appl. Math. \textbf{58} (2005), no.~12, 1678--1732.
		\href{https://doi.org/10.1002/cpa.20093}{doi:10.1002/cpa.20093}.
		
		\bibitem{CaffarelliCordoba1995}
		L.~A.~Caffarelli and A.~C\'ordoba,
		\emph{Uniform convergence of a singular perturbation problem},
		Comm. Pure Appl. Math. \textbf{48} (1995), no.~1, 1--12.
		\href{https://doi.org/10.1002/cpa.3160480101}{doi:10.1002/cpa.3160480101}.
		
		\bibitem{CRS2010}
		L.~Caffarelli, J.-M.~Roquejoffre, and O.~Savin,
		\emph{Nonlocal minimal surfaces},
		Comm. Pure Appl. Math. \textbf{63} (2010), no.~9, 1111--1144.
		\href{https://arxiv.org/abs/0905.1183}{arXiv:0905.1183}.
		
		\bibitem{CaffarelliSilvestre2007}
		L.~Caffarelli and L.~Silvestre,
		\emph{An extension problem related to the fractional Laplacian},
		Comm. Partial Differential Equations \textbf{32} (2007), 1245--1260.
		\href{https://arxiv.org/abs/math/0608640}{arXiv:math/0608640}.
		
		\bibitem{CaffarelliValdinoci2011}
		L.~Caffarelli and E.~Valdinoci,
		\emph{Uniform estimates and limiting arguments for nonlocal minimal surfaces},
		Calc. Var. Partial Differential Equations \textbf{41} (2011), no.~1--2, 203--240.
		\href{https://doi.org/10.1007/s00526-010-0359-6}{doi:10.1007/s00526-010-0359-6}.
		
		\bibitem{CarballeiraGalantGomezSerrano2026}
		A.~Carballeira, D.~Galant, and J.~G\'omez-Serrano,
		\emph{The energy of fractional Allen--Cahn layers in dimension one},
		preprint (2026), \href{https://arxiv.org/abs/2608.06226v1}{arXiv:2608.06226v1}.
		
		\bibitem{CaselliFloritSimonSerra}
		M.~Caselli, E.~Florit-Simon, and J.~Serra,
		\emph{Yau's conjecture for nonlocal minimal surfaces},
		J. Eur. Math. Soc. (JEMS) (2026), published online.
		\href{https://doi.org/10.4171/JEMS/1785}{doi:10.4171/JEMS/1785}.
		
		\bibitem{Ca}
		G. Catino, \emph{On conformally flat manifolds with
			constant positive scalar curvature}, Proc. Amer. Math. Soc.
		\textbf{144} (2016), 2627--2634.
		\href{https://arxiv.org/abs/1408.0902}{arXiv:1408.0902}.
		
		\bibitem{CDSV}
		H.~Chan, S.~Dipierro, J.~Serra, and E.~Valdinoci,
		\emph{Nonlocal approximation of minimal surfaces: optimal estimates from stability},
		Comm. Pure Appl. Math. (2026), \href{https://doi.org/10.1002/cpa.70063}{e70063}.
		\href{https://arxiv.org/abs/2308.06328}{arXiv:2308.06328}.
		
		\bibitem{ChanStable2026}
		H.~Chan, X.~Fern\'andez-Real, A.~Figalli, E.~Florit-Simon, and J.~Serra,
		\emph{Stable solutions of the Allen--Cahn equation in dimension three are one-dimensional},
		preprint (2026), \href{https://arxiv.org/abs/2609.30194}{arXiv:2609.30194}.
		
		\bibitem{ChanLiuWei}
		H.~Chan, Y.~Liu, and J.~Wei,
		\emph{Existence and instability of deformed catenoidal solutions for fractional Allen--Cahn equation},
		preprint (2017), \href{https://arxiv.org/abs/1711.03215}{arXiv:1711.03215}.
		
		\bibitem{ChenSongXieXie2019}
		P.~Chen, R.~Song, L.~Xie, and Y.~Xie,
		\emph{Heat kernel estimates for Dirichlet fractional Laplacian with gradient perturbation},
		J. Korean Math. Soc. \textbf{56} (2019), no.~1, 91--111.
		\href{https://doi.org/10.4134/JKMS.j180065}{doi:10.4134/JKMS.j180065}.
		
		\bibitem{CY}
		Q.~Chen and W.~Yang,
		\emph{Chern--Osserman type equality for complete surfaces in
			$\R^n$},
		J. Geom. Phys. \textbf{129} (2018), 117--124.
		\href{https://arxiv.org/abs/1703.07543}{arXiv:1703.07543}.
		
		\bibitem{ChodoshMantoulidis2020}
		O.~Chodosh and C.~Mantoulidis,
		\emph{Minimal surfaces and the Allen--Cahn equation on $3$-manifolds:
			index, multiplicity, and curvature estimates},
		Ann. of Math. (2) \textbf{191} (2020), no.~1, 213--328.
		\href{https://arxiv.org/abs/1803.02716}{arXiv:1803.02716}.
		
		\bibitem{Cinti2013}
		E.~Cinti,
		\emph{Saddle-shaped solutions of bistable elliptic equations involving the half-Laplacian},
		Ann. Sc. Norm. Super. Pisa Cl. Sci. (5) \textbf{12} (2013), no.~3, 623--664.
		\href{https://arxiv.org/abs/1107.2306}{arXiv:1107.2306}.
		
		\bibitem{Cinti2018}
		E.~Cinti,
		\emph{Saddle-shaped solutions for the fractional Allen--Cahn equation},
		Discrete Contin. Dyn. Syst. Ser. S \textbf{11} (2018), no.~3, 441--463.
		\href{https://doi.org/10.3934/dcdss.2018024}{doi:10.3934/dcdss.2018024}.
		
		\bibitem{CSV2019}
		E.~Cinti, J.~Serra, and E.~Valdinoci,
		\emph{Quantitative flatness results and $BV$-estimates for stable nonlocal minimal surfaces},
		J. Differential Geom. \textbf{112} (2019), no.~3, 447--504.
		\href{https://arxiv.org/abs/1602.00540}{arXiv:1602.00540}.
		
		\bibitem{CDV2016}
		M.~Cozzi, S.~Dipierro, and E.~Valdinoci,
		\emph{Nonlocal phase transitions in homogeneous and periodic media},
		J. Fixed Point Theory Appl. \textbf{19} (2017), no.~1, 387--405.
		\href{https://arxiv.org/abs/1605.03794}{arXiv:1605.03794}.
		
		\bibitem{CozziPassalacqua2016}
		M.~Cozzi and T.~Passalacqua,
		\emph{One-dimensional solutions of non-local Allen--Cahn-type equations with rough kernels},
		J. Differential Equations \textbf{260} (2016), no.~8, 6638--6696.
		\href{https://arxiv.org/abs/1510.02812}{arXiv:1510.02812}.
		
		\bibitem{CV2018}
		M.~Cozzi and E.~Valdinoci,
		\emph{Planelike minimizers of nonlocal Ginzburg--Landau energies and fractional perimeters in periodic media},
		Nonlinearity \textbf{31} (2018), no.~7, 3013--3056.
		\href{https://arxiv.org/abs/1802.01564}{arXiv:1802.01564}.
		
		\bibitem{DeGiorgi1979}
		E.~De Giorgi,
		\emph{Convergence problems for functionals and operators},
		in Recent Methods in Nonlinear Analysis (Rome, 1978),
		Pitagora, Bologna, 1979, 131--188.
		
		\bibitem{DPKPW2010}
		M.~del Pino, M.~Kowalczyk, F.~Pacard, and J.~Wei,
		\emph{Multiple-end solutions to the Allen--Cahn equation in $\R^2$},
		J. Funct. Anal. \textbf{258} (2010), no.~2, 458--503.
		\href{https://doi.org/10.1016/j.jfa.2009.04.020}{doi:10.1016/j.jfa.2009.04.020}.
		
		\bibitem{DPKW2011}
		M.~del Pino, M.~Kowalczyk, and J.~Wei,
		\emph{On De Giorgi's conjecture in dimension $N\geq9$},
		Ann. of Math. (2) \textbf{174} (2011), no.~3, 1485--1569.
		\href{https://doi.org/10.4007/annals.2011.174.3.3}{doi:10.4007/annals.2011.174.3.3}.
		
		\bibitem{DePasDipierroValdinoci2026}
		F.~De Pas, S.~Dipierro, and E.~Valdinoci,
		\emph{Optimal decay of heteroclinic solutions of the fractional Allen--Cahn equation with a degenerate potential},
		\href{https://arxiv.org/abs/2604.06721}{arXiv:2604.06721} (2026).
		
		\bibitem{DePhilippisFigalli2014}
		G.~De Philippis and A.~Figalli,
		\emph{The Monge--Amp\`ere equation and its link to optimal transportation},
		Bull. Amer. Math. Soc. (N.S.) \textbf{51} (2014), no.~4, 527--580.
		\href{https://doi.org/10.1090/S0273-0979-2014-01459-4}{doi:10.1090/S0273-0979-2014-01459-4}.
		
		\bibitem{DNPV2012}
		E.~Di Nezza, G.~Palatucci, and E.~Valdinoci,
		\emph{Hitchhiker's guide to the fractional Sobolev spaces},
		Bull. Sci. Math. \textbf{136} (2012), no.~5, 521--573.
		\href{https://arxiv.org/abs/1104.4345}{arXiv:1104.4345}.
		
		\bibitem{DFV2017}
		S.~Dipierro, A.~Farina, and E.~Valdinoci,
		\emph{A three-dimensional symmetry result for a phase transition equation in the genuinely nonlocal regime},
		Calc. Var. Partial Differential Equations \textbf{57} (2018), no.~1, Paper No.~15.
		\href{https://arxiv.org/abs/1705.00320}{arXiv:1705.00320}.
		
		\bibitem{DGPV2026}
		S.~Dipierro, J.~Gon\c{c}alves da Silva, G.~Poggesi, and E.~Valdinoci,
		\emph{Fractional De Giorgi conjecture in dimension 2 via complex-plane methods},
		J. Differential Equations \textbf{453} (2026), Paper No.~113816.
		\href{https://doi.org/10.1016/j.jde.2025.113816}{doi:10.1016/j.jde.2025.113816}.
		
		\bibitem{DPVV2024}
		S.~Dipierro, S.~Patrizi, E.~Valdinoci, and M.~Vaughan,
		\emph{Asymptotic expansion of a nonlocal phase transition energy},
		preprint (2024), \href{https://arxiv.org/abs/2409.06215}{arXiv:2409.06215}.
		
		\bibitem{DSTV2026}
		S.~Dipierro, J.~Serra, R.~Tsiamis, and E.~Valdinoci,
		\emph{Stable $s$-minimal hypersurfaces in dimensions seven and eight},
		preprint (2026), \href{https://arxiv.org/abs/2611.17249}{arXiv:2611.17249}.
		
		\bibitem{DipierroSerraValdinoci2020}
		S.~Dipierro, J.~Serra, and E.~Valdinoci,
		\emph{Improvement of flatness for nonlocal phase transitions},
		Amer. J. Math. \textbf{142} (2020), no.~4, 1083--1160.
		\href{https://arxiv.org/abs/1611.10105}{arXiv:1611.10105}.
		
		\bibitem{FelipeSanzOdd2020}
		J.-C.~Felipe-Navarro and T.~Sanz-Perela,
		\emph{Semilinear integro-differential equations, I: odd solutions with respect to the Simons cone},
		J. Funct. Anal. \textbf{278} (2020), no.~2, Paper No.~108309.
		\href{https://arxiv.org/abs/1903.05158}{arXiv:1903.05158}.
		
		\bibitem{FelipeSanzStable2020}
		J.-C.~Felipe-Navarro and T.~Sanz-Perela,
		\emph{Uniqueness and stability of the saddle-shaped solution to the fractional Allen--Cahn equation},
		Rev. Mat. Iberoam. \textbf{36} (2020), no.~6, 1887--1916.
		\href{https://arxiv.org/abs/1810.08483}{arXiv:1810.08483}.
		
		\bibitem{FelipeSanzLayers2021}
		J.-C.~Felipe-Navarro and T.~Sanz-Perela,
		\emph{Semilinear integro-differential equations, II: one-dimensional and saddle-shaped solutions to the Allen--Cahn equation},
		Math. Eng. \textbf{3} (2021), no.~5, 1--36.
		\href{https://arxiv.org/abs/1905.11431}{arXiv:1905.11431}.
		
		\bibitem{FS}
		A.~Figalli and J.~Serra, \emph{On stable solutions for boundary reactions:
			a De Giorgi-type result in dimension $4+1$},
		Invent. Math. \textbf{219} (2020), no.~1, 153--177.
		\href{https://arxiv.org/abs/1705.02781}{arXiv:1705.02781}.
		
		\bibitem{FL2013}
		R.~L.~Frank and E.~Lenzmann,
		\emph{Uniqueness of non-linear ground states for fractional Laplacians in $\R$},
		Acta Math. \textbf{210} (2013), no.~2, 261--318.
		\href{https://doi.org/10.1007/s11511-013-0095-9}{doi:10.1007/s11511-013-0095-9}.
		
		\bibitem{FLS2016}
		R.~L.~Frank, E.~Lenzmann, and L.~Silvestre,
		\emph{Uniqueness of radial solutions for the fractional Laplacian},
		Comm. Pure Appl. Math. \textbf{69} (2016), no.~9, 1671--1726.
		\href{https://arxiv.org/abs/1302.2652}{arXiv:1302.2652}.
		
		\bibitem{FrankSeiringer2008}
		R.~L.~Frank and R.~Seiringer,
		\emph{Non-linear ground state representations and sharp Hardy inequalities},
		J. Funct. Anal. \textbf{255} (2008), 3407--3430.
		\href{https://arxiv.org/abs/0803.0503}{arXiv:0803.0503}.
		
		\bibitem{Gaspar2020}
		P.~Gaspar,
		\emph{The second inner variation of energy and the Morse index of limit interfaces},
		J. Geom. Anal. \textbf{30} (2020), no.~1, 69--85.
		\href{https://arxiv.org/abs/1710.04719}{arXiv:1710.04719}.
		
		\bibitem{GG1998}
		N.~Ghoussoub and C.~Gui,
		\emph{On a conjecture of De Giorgi and some related problems},
		Math. Ann. \textbf{311} (1998), no.~3, 481--491.
		\href{https://doi.org/10.1007/s002080050196}{doi:10.1007/s002080050196}.
		
		\bibitem{GT}
		D.~Gilbarg and N.~S.~Trudinger,
		\emph{Elliptic Partial Differential Equations of Second Order},
		reprint of the 1998 edition, Classics in Mathematics,
		Springer, Berlin, 2001.
		
		\bibitem{Guaraco2018}
		M.~A.~M.~Guaraco,
		\emph{Min-max for phase transitions and the existence of embedded minimal hypersurfaces},
		J. Differential Geom. \textbf{108} (2018), no.~1, 91--133.
		\href{https://arxiv.org/abs/1505.06698}{arXiv:1505.06698}.
		
		\bibitem{G}
		C. Gui, J. Jin, Y. Liu, K. Wang, J. Wei and M. Zhao,
		\emph{Finite Morse index solutions of the Allen--Cahn equation I:
			Natural energy growth in every dimension},
		\href{https://arxiv.org/abs/2612.20838v1}{arXiv:2612.20838v1},
		13 December 2026.
		
		\bibitem{GuiLi2020}
		C.~Gui and Q.~Li,
		\emph{Some energy estimates for stable solutions to fractional Allen--Cahn equations},
		Calc. Var. Partial Differential Equations \textbf{59} (2020), Paper No.~49, 17~pp.
		\href{https://doi.org/10.1007/s00526-020-1701-2}{doi:10.1007/s00526-020-1701-2}.
		\href{https://arxiv.org/abs/1904.07443}{arXiv:1904.07443}.
		
		\bibitem{GWW2020}
		C.~Gui, K.~Wang, and J.~Wei,
		\emph{Axially symmetric solutions of the Allen--Cahn equation with finite Morse index},
		Trans. Amer. Math. Soc. \textbf{373} (2020), no.~5, 3649--3668.
		\href{https://doi.org/10.1090/tran/8035}{doi:10.1090/tran/8035}.
		
		\bibitem{HRSV2017}
		F.~Hamel, X.~Ros-Oton, Y.~Sire, and E.~Valdinoci,
		\emph{A one-dimensional symmetry result for a class of nonlocal semilinear equations in the plane},
		Ann. Inst. H. Poincar\'e C Anal. Non Lin\'eaire \textbf{34} (2017), no.~2, 469--482.
		\href{https://arxiv.org/abs/1507.01830}{arXiv:1507.01830}.
		
		\bibitem{Hiesmayr2018}
		F.~Hiesmayr,
		\emph{Spectrum and index of two-sided Allen--Cahn minimal hypersurfaces},
		Comm. Partial Differential Equations \textbf{43} (2018), no.~11, 1541--1565.
		\href{https://arxiv.org/abs/1704.07738}{arXiv:1704.07738}.
		
		\bibitem{Hu2026}
		Y.~Hu,
		\emph{Finite Morse index Allen--Cahn solutions in dimension three: nodal ends and energy asymptotics},
		preprint (2026), \href{https://arxiv.org/abs/2612.03210v3}{arXiv:2612.03210v3}.
		
		\bibitem{Huisken1984}
		G.~Huisken,
		\emph{Flow by mean curvature of convex surfaces into spheres},
		J. Differential Geom. \textbf{20} (1984), no.~1, 237--266.
		\href{https://doi.org/10.4310/jdg/1214438998}{doi:10.4310/jdg/1214438998}.
		
		\bibitem{HJM}
		V. M. Hur, M. A. Johnson and J. L. Martin,
		\emph{Oscillation estimates of eigenfunctions via the combinatorics
			of noncrossing partitions}, Discrete Anal. (2017), Paper No.~13.
		\href{https://arxiv.org/abs/1609.02189}{arXiv:1609.02189}.
		
		\bibitem{HutchinsonTonegawa2000}
		J.~E.~Hutchinson and Y.~Tonegawa,
		\emph{Convergence of phase interfaces in the van der Waals--Cahn--Hilliard theory},
		Calc. Var. Partial Differential Equations \textbf{10} (2000), no.~1, 49--84.
		\href{https://doi.org/10.1007/PL00013453}{doi:10.1007/PL00013453}.
		
		\bibitem{KLP2012}
		M.~Kowalczyk, Y.~Liu, and F.~Pacard,
		\emph{The space of 4-ended solutions to the Allen--Cahn equation in the plane},
		Ann. Inst. H. Poincar\'e C Anal. Non Lin\'eaire \textbf{29} (2012), no.~5, 761--781.
		\href{https://doi.org/10.1016/j.anihpc.2012.04.003}{doi:10.1016/j.anihpc.2012.04.003}.
		
		\bibitem{Kwasnicki2017}
		M.~Kwa\'snicki,
		\emph{Ten equivalent definitions of the fractional Laplace operator},
		Fract. Calc. Appl. Anal. \textbf{20} (2017), no.~1, 7--51.
		\href{https://arxiv.org/abs/1507.07356}{arXiv:1507.07356}.
		
		\bibitem{LiuStable2026}
		Y.~Liu, T.~Luo, K.~Wang, J.~Wei, Y.~Wei, and K.~Wu,
		\emph{Stable De Giorgi conjecture of the Allen--Cahn equation in $\R^3$},
		preprint (2026), \href{https://arxiv.org/abs/2609.21680}{arXiv:2609.21680}.
		
		\bibitem{LiuSheet2026}
		Y.~Liu, T.~Luo, K.~Wang, J.~Wei, Y.~Wei, and K.~Wu,
		\emph{Sheeting property and rigidity for stable solutions to the Allen--Cahn equation},
		preprint (2026), \href{https://arxiv.org/abs/2610.08499}{arXiv:2610.08499}.
		
		\bibitem{LWWW2026}
		Y.~Liu, K.~Wang, J.~Wei, and K.~Wu,
		\emph{Finite Morse index solutions of the Allen--Cahn equation in $\R^3$},
		preprint (2026), \href{https://arxiv.org/abs/2609.15688v2}{arXiv:2609.15688v2}.
		
		\bibitem{LongZou2026}
		Z.~Long and W.~Zou,
		\emph{On the Allen--Cahn equation},
		preprint (2026), \href{https://arxiv.org/abs/2610.28080v4}{arXiv:2610.28080v4}.
		
		\bibitem{Mantoulidis}
		C.~Mantoulidis,
		\emph{Allen--Cahn min-max on surfaces},
		J. Differential Geom. \textbf{117} (2021), no.~1, 93--135.
		\href{https://arxiv.org/abs/1706.05946}{arXiv:1706.05946}.
		
		\bibitem{Ma}
		P. Mattila, \emph{Rectifiability},
		Cambridge University Press, Chapter 13, pp.~115--124,
		\href{https://doi.org/10.1017/9781009288057.014}{Currents and Varifolds}.
		
		\bibitem{MichaelSimon1973}
		J.~H.~Michael and L.~M.~Simon,
		\emph{Sobolev and mean-value inequalities on generalized submanifolds of $\mathbb R^n$},
		Comm. Pure Appl. Math. \textbf{26} (1973), no.~3, 361--379.
		\href{https://doi.org/10.1002/cpa.3160260305}{doi:10.1002/cpa.3160260305}.
		
		\bibitem{MillotSireWang2019}
		V.~Millot, Y.~Sire, and K.~Wang,
		\emph{Asymptotics for the fractional Allen--Cahn equation and stationary nonlocal minimal surfaces},
		Arch. Ration. Mech. Anal. \textbf{231} (2019), no.~2, 1129--1216.
		\href{https://arxiv.org/abs/1610.07194}{arXiv:1610.07194}.
		
		\bibitem{Modica1987}
		L.~Modica,
		\emph{The gradient theory of phase transitions and the minimal interface criterion},
		Arch. Ration. Mech. Anal. \textbf{98} (1987), 123--142.
		\href{https://doi.org/10.1007/BF00251230}{doi:10.1007/BF00251230}.
		
		\bibitem{MM1977}
		L.~Modica and S.~Mortola,
		\emph{Un esempio di $\Gamma$-convergenza},
		Boll. Un. Mat. Ital. B (5) \textbf{14} (1977), 285--299.
		
		\bibitem{NP2026}
		M.~Novaga and E.~Paolini,
		\emph{Fractional minimality of the Simons cone for $s$ close to $1$},
		preprint (2026), \href{https://arxiv.org/abs/2611.32338}{arXiv:2611.32338}.
		
		\bibitem{OpenAI}
		OpenAI,
		\emph{A positive resolution of De Giorgi's conjecture in dimension eight},
		\href{https://github.com/openai/math/blob/main/preprints/De-Giorgis-conjecture-in-dimension-eight-September-26-2026/article.pdf}{preprint}, September 26, 2026.
		
		\bibitem{PW2013}
		F.~Pacard and J.~Wei,
		\emph{Stable solutions of the Allen--Cahn equation in dimension 8 and minimal cones},
		J. Funct. Anal. \textbf{264} (2013), no.~5, 1131--1167.
		\href{https://doi.org/10.1016/j.jfa.2012.03.010}{doi:10.1016/j.jfa.2012.03.010}.
		
		\bibitem{PalatucciSavinValdinoci2013}
		G.~Palatucci, O.~Savin, and E.~Valdinoci,
		\emph{Local and global minimizers for a variational energy involving a fractional norm},
		Ann. Mat. Pura Appl. (4) \textbf{192} (2013), no.~4, 673--718.
		\href{https://doi.org/10.1007/s10231-011-0243-9}{doi:10.1007/s10231-011-0243-9}.
		
		\bibitem{Picerni2025}
		M.~Picerni,
		\emph{Analysis for non-local phase transitions close to the critical exponent $s=\frac12$},
		Ric. Mat. \textbf{74} (2025), 1599--1626.
		\href{https://doi.org/10.1007/s11587-025-00967-9}{doi:10.1007/s11587-025-00967-9}.
		
		\bibitem{Savin2009}
		O.~Savin,
		\emph{Regularity of flat level sets in phase transitions},
		Ann. of Math. (2) \textbf{169} (2009), no.~1, 41--78.
		\href{https://doi.org/10.4007/annals.2009.169.41}{doi:10.4007/annals.2009.169.41}.
		
		\bibitem{Savin2016FlatSets}
		O.~Savin,
		\emph{Some remarks on the classification of global solutions with asymptotically flat level sets},
		preprint (2016), \href{https://arxiv.org/abs/1610.03448v1}{arXiv:1610.03448v1}.
		
		\bibitem{Savin2018Nonlocal}
		O.~Savin,
		\emph{Rigidity of minimizers in nonlocal phase transitions},
		Anal. PDE \textbf{11} (2018), no.~8, 1881--1900.
		Theorem numbers refer to \href{https://arxiv.org/abs/1610.09295v1}{arXiv:1610.09295v1}.
		
		\bibitem{Savin2019Half}
		O.~Savin,
		\emph{Rigidity of minimizers in nonlocal phase transitions II},
		Anal. Theory Appl. \textbf{35} (2019), no.~1, 1--27.
		\href{https://arxiv.org/abs/1802.01710}{arXiv:1802.01710}.
		
		\bibitem{SavinValdinociGamma}
		O.~Savin and E.~Valdinoci,
		\emph{$\Gamma$-convergence for nonlocal phase transitions},
		Ann. Inst. H.~Poincar\'e C Anal. Non Lin\'eaire \textbf{29} (2012), no.~4, 479--500.
		\href{https://arxiv.org/abs/1007.1725}{arXiv:1007.1725}.
		
		\bibitem{SavinValdinociDensity}
		O.~Savin and E.~Valdinoci,
		\emph{Density estimates for a variational model driven by the Gagliardo norm},
		J. Math. Pures Appl. (9) \textbf{101} (2014), no.~1, 1--26.
		\href{https://arxiv.org/abs/1007.2114}{arXiv:1007.2114}.
		
		\bibitem{SireValdinoci2009}
		Y.~Sire and E.~Valdinoci,
		\emph{Fractional Laplacian phase transitions and boundary reactions: a geometric inequality and a symmetry result},
		J. Funct. Anal. \textbf{256} (2009), no.~6, 1842--1864.
		\href{https://arxiv.org/abs/0801.2355}{arXiv:0801.2355}.
		
		\bibitem{SireValdinociTrace}
		Y.~Sire and E.~Valdinoci,
		\emph{Density estimates for phase transitions with a trace},
		Interfaces Free Bound. \textbf{14} (2012), no.~2, 153--165.
		\href{https://arxiv.org/abs/1011.6617}{arXiv:1011.6617}.
		
		\bibitem{StingaTorrea2010}
		P.~R.~Stinga and J.~L.~Torrea,
		\emph{Extension problem and Harnack's inequality for some fractional operators},
		Comm. Partial Differential Equations \textbf{35} (2010), no.~11, 2092--2122.
		\href{https://arxiv.org/abs/0910.2569}{arXiv:0910.2569}.
		
		\bibitem{TonegawaWickramasekera2012}
		Y.~Tonegawa and N.~Wickramasekera,
		\emph{Stable phase interfaces in the van der Waals--Cahn--Hilliard theory},
		J. Reine Angew. Math. \textbf{668} (2012), 191--210.
		\href{https://arxiv.org/abs/1007.2060}{arXiv:1007.2060}.
		
		\bibitem{Tsiamis2026}
		R.~Tsiamis,
		\emph{Stable $s$-minimal cones in $\R^3$ are flat for $s$ close to zero},
		preprint (2026), \href{https://arxiv.org/abs/2608.21340}{arXiv:2608.21340}.
		
		\bibitem{WWEnds2019}
		K.~Wang and J.~Wei,
		\emph{Finite Morse index implies finite ends},
		Comm. Pure Appl. Math. \textbf{72} (2019), no.~5, 1044--1119.
		\href{https://doi.org/10.1002/cpa.21812}{doi:10.1002/cpa.21812}.
		
		\bibitem{WWLayers2019}
		K.~Wang and J.~Wei,
		\emph{Second order estimate on transition layers},
		Adv. Math. \textbf{358} (2019), Paper No.~106856.
		\href{https://doi.org/10.1016/j.aim.2019.106856}{doi:10.1016/j.aim.2019.106856}.
		
		\bibitem{WWW2025}
		K.~Wang, J.~Wei, and K.~Wu,
		\emph{Quantitative stratification for the fractional Allen--Cahn equation and stationary nonlocal minimal surface},
		preprint (2025), \href{https://arxiv.org/abs/2503.16829}{arXiv:2503.16829}.
	\end{thebibliography}
\end{document}